\documentclass[12pt,oneside]{article}
\usepackage[T1]{fontenc}
\usepackage[utf8]{inputenc}
\usepackage{lmodern,amsmath,amssymb,amsthm,mathtools}
\usepackage[margin=1in]{geometry}
\usepackage{microtype,enumitem,booktabs,array,needspace}
\usepackage{tikz}
\usepackage{float}
\usepackage{indentfirst}
\usetikzlibrary{arrows.meta,positioning,calc}
\tikzset{proofbox/.style={draw,rounded corners=2pt,align=center,
 font=\footnotesize,text width=6.0cm,inner sep=6pt},
 proofarrow/.style={-{Latex[length=2mm]},thick}}
\usepackage{xcolor}
\usepackage[colorlinks=true,linkcolor=blue,citecolor=red,urlcolor=green]{hyperref}

\mathtoolsset{showonlyrefs}
\newtheorem{theorem}{Theorem}[section]
\newtheorem{hypothesis}[theorem]{Standing hypothesis}
\newtheorem{proposition}[theorem]{Proposition}

\newtheorem{lemma}[theorem]{Lemma}
\newtheorem{corollary}[theorem]{Corollary}
\theoremstyle{definition}
\newtheorem{definition}[theorem]{Definition}
\theoremstyle{remark}
\newtheorem{remark}[theorem]{Remark}
\newcommand{\R}{\mathbb R}
\newcommand{\C}{\mathbb C}
\newcommand{\Z}{\mathbb Z}

\newcommand{\Lie}{\operatorname{Lie}}

\newcommand{\rd}{\mathrm d}

\newcommand{\Corr}{\operatorname{Corr}}
\newcommand{\Var}{\operatorname{Var}}
\newcommand{\op}{\operatorname}
\newcommand{\one}{\mathbf 1}

\usepackage{mathrsfs}
\newcommand{\g}{\mathfrak g}
\newcommand{\ns}{\mathfrak n^s}
\newcommand{\nuu}{\mathfrak n^u}

\DeclareMathOperator{\Ad}{Ad}
\DeclareMathOperator{\ad}{ad}
\DeclareMathOperator{\Dom}{Dom}

\makeatletter
\newcommand{\subjclass}[2][2020]{%
  \def\@subjclassyear{#1}%
  \def\@subjclass{#2}%
}
\newcommand{\keywords}[1]{\def\@keywords{#1}}
\newcommand{\printinfo}{%
  \begingroup
    \renewcommand{\thefootnote}{}%
    \footnotetext{%
      \hspace*{-1.8em}
      \begin{minipage}[t]{\dimexpr\textwidth-1.8em\relax}
        \small
        \textbf{\@subjclassyear\ Mathematics Subject Classification.}
        \@subjclass.\\
        \textbf{Keywords.} \@keywords.
      \end{minipage}%
    }%
  \endgroup
}
\makeatother

\title{Exponential mixing for smooth time changes of partially hyperbolic homogeneous flows}
\author{Changguang Dong, Qiujie Qiao}
\date{\today}

\begin{document}

\maketitle
\printinfo

\begin{abstract}
We establish exponential mixing of all orders for every smooth
positive time change of a partially hyperbolic homogeneous flow
on a compact irreducible quotient of a connected real semisimple
Lie group without compact factors.
The invariant probability measure is the normalized smooth
measure associated with the time change.
For each fixed H\"older exponent, the exponential decay rate
is independent of the mixing order, and the constant in the
correlation estimate grows at most linearly with that order.
\end{abstract}

\tableofcontents

\section{Introduction}\label{sec:introduction}

\subsection{Main results}

\begin{hypothesis}\label{hyp:setup}
Assume the following:
\begin{enumerate}
\item[(i)] $G$ is a connected real semisimple Lie group without compact factors,
and $\Gamma<G$ is an irreducible cocompact lattice; that is, the image of $\Gamma$
in $\operatorname{Ad}(G)$ projects densely to every nonempty proper subproduct
of the simple factors of $\operatorname{Ad}(G)$. Put $M=\Gamma\backslash G$,
and let $m$ be the Haar probability measure on $M$.
\item[(ii)] $X\in\g=\Lie(G)$ is such that $\ad X$ has eigenvalues with both
positive and negative real parts, and $a_t=\exp(tX)$.
\item[(iii)] $\tau\in C^\infty(M;\R)$ is strictly positive. We set
$\tau_{\min}=\min_M\tau>0$ and $\tau_{\max}=\max_M\tau$.
\end{enumerate}
\end{hypothesis}

We keep Hypothesis \ref{hyp:setup} throughout unless a statement
specifies different assumptions.

We write $g_t x = xa_t$. Under our convention, 
$\tau(x)$ measures the rescaled time per unit of homogeneous time at $x$
(so $\phi_t$ has speed $\tau^{-1}$ relative to $g_t$).
Thus, the two time parameters and the time-changed flow are related by
\begin{align}\label{eq:time-change}
 \Theta_r(x)=\int_0^r\tau(xa_s)\,\rd s,\quad
 \Theta_{\vartheta(x,t)}(x)=t,\quad \phi_t x=xa_{\vartheta(x,t)}.
\end{align}
By the strict positivity of $\tau$ and compactness of $M$, for each
$x\in M$ the map $r\mapsto\Theta_r(x)$ is a strictly increasing
$C^\infty$ diffeomorphism of $\R$. The cocycle identity
$\Theta_{r+s}(x)=\Theta_r(x)+\Theta_s(xa_r)$ yields the flow property
for $(\phi_t)_{t\in\R}$. Its generator and smooth invariant probability
measure are given by
\begin{align}\label{eq:measure}
 Y=\tau^{-1}X,\quad \rd\mu=\frac{\tau}{m(\tau)}\,\rd m,\quad 
 m(f)=\int_M f\,\rd m,
\end{align}
since $\int_M Yf\,\rd\mu = m(Xf)/m(\tau) = 0$ for all $f\in C^1(M)$. 
For complex-valued functions $f,g\in L^2(M,\mu)$ and $t\in\R$, 
we define the {\bf correlation function} by
\[
 \Corr_\mu(f,g;t)
 :=\int_M(f\circ\phi_t)\overline g\,\rd\mu-\mu(f)\overline{\mu(g)}.
\]
For $0<\alpha\le1$, we denote by $C^\alpha(M)$ 
the space of $\alpha$-H\"older continuous functions on $M$ 
(interpreted as Lipschitz functions when $\alpha=1$). 
Inner products are conjugate-linear in the first variable
and linear in the second, and an unsubscripted $L^2$ norm refers to $m$. 
For $s\ge0$, we define the {\bf Sobolev space} $H^s(M)$ 
via spectral powers of $I+\Delta$ for a positive elliptic Laplacian $\Delta$, 
and we define $H^{-s}(M)$ by duality. 
Any two choices of smooth Riemannian metric and positive smooth density on
$M$ yield equivalent norms.

\begin{theorem}[Exponential mixing]\label{main}
Under Hypothesis \ref{hyp:setup}, there exist an integer $r\ge1$ and
constants $C,\gamma>0$ such that for all $f,g\in H^r(M)$ and $t\in\R$,
\begin{align}\label{mix}
 |\Corr_\mu(f,g;t)|\leq C e^{-\gamma |t|}\|f\|_{H^r}\|g\|_{H^r}.
\end{align}
Moreover, for each $0<\alpha\le1$, there exist constants
$C_\alpha,\gamma_\alpha>0$ such that for all $f,g\in C^\alpha(M)$ and $t\in\R$,
\[
 |\Corr_\mu(f,g;t)|\leq C_\alpha e^{-\gamma_\alpha |t|}
 \|f\|_{C^\alpha}\|g\|_{C^\alpha}.
\]
Here $r,C,\gamma$ may depend on $G,\Gamma,X,\tau$ and the choice of
norm on $H^r(M)$, while $C_\alpha,\gamma_\alpha$ may also depend on
$\alpha$ and the choice of norm on $C^\alpha(M)$. 
\end{theorem} 

For multiple correlations, 
the relevant time scale is the shortest gap between successive observations. 
The decay exponent is independent of the number of observations.

\begin{corollary}[Exponential mixing of all orders]\label{cor:multiple-mixing}
Assume Hypothesis \ref{hyp:setup} and fix $0<\alpha\le1$. There exist
constants $C_\alpha,\gamma_\alpha>0$ such that for every integer $k\ge2$,
all $t_1<\cdots<t_k$ in $\R$, and all $f_1,\ldots,f_k\in C^\alpha(M)$,
\begin{align}\label{eq:multiple-mixing-main}
 \left|\int_M\prod_{j=1}^k f_j(\phi_{t_j}x)\,d\mu(x)
                    -\prod_{j=1}^k\mu(f_j)\right|
 \leq C_\alpha(k-1)e^{-\gamma_\alpha\Delta}\prod_{j=1}^k\|f_j\|_{C^\alpha},
\end{align}
where $\Delta=\min_{1\leq j<k}(t_{j+1}-t_j)$.
\end{corollary} 

Unlike in the two-point case, exponential mixing of all orders does not
follow directly from \eqref{mix}. 
Indeed, it is tempting to apply \eqref{mix} 
by placing the product of the first $k-1$ observables into a single slot,
but the norm of that product can grow exponentially with the span of the
first $k-1$ times, even when the last gap is large. 
In Section \ref{sec:multiple-mixing}, we avoid this loss by estimating its
oscillation only along unstable plaques; backward contraction then yields
a geometric sum, uniformly in $k$.

The following consequence uses only exponential mixing \eqref{mix}. 

\begin{corollary}[Bernoulli property]\label{cor:bernoulli}
Under Hypothesis \ref{hyp:setup}, for every $s\ne0$ the map $\phi_s$ is a
Bernoulli automorphism of $(M,\mu)$.
\end{corollary}

\begin{proof}
Fix $s\ne0$. The map $T=\phi_s$ is a $C^\infty$ 
diffeomorphism of the compact manifold $M$ preserving the measure $\mu$, 
which is a smooth measure by \eqref{eq:measure}. 
Since $T^n=\phi_{ns}$, the H\"older correlation estimate
in Theorem \ref{main} implies that $T$ is exponentially mixing.
The conclusion follows from \cite[Theorem 1.1]{DKRH24}.
\end{proof} 

\smallskip\noindent
{\bf Notation.}
Throughout this paper, constants without parameter subscripts, 
such as $C,c>0$, depend only on the underlying system $(G,\Gamma,X,\tau)$;
numerical subscripts merely distinguish such constants. 
Geometric choices—including the metric, positive smooth density, Lie-algebra
bases, and coordinate charts—are fixed once for each system and are
treated as part of the underlying data. 
Parameter subscripts list all additional dependencies 
(for example, $C_\alpha$, $C_r$, or $C_{\alpha,r}$
depend on the indicated parameters in addition to the underlying data).
Here $\asymp$ means that each side is bounded above by a positive
constant times the other, and the same dependence convention applies to
the implicit constants in $O(\cdot)$ and $\asymp$. 
Constants may vary from line to line while retaining the stated dependencies.

Our notation distinguishes domain variables from the target space.
In standard notation, such as $C^\infty(M,\mathbb R)$, 
a comma separates the domain from the target.

When a function depends on several distinguished groups of
domain variables, we separate those groups with a semicolon
and precede the target space with a comma. Thus,
\[
L_y^2H_h^q(A;B,E)
\]
denotes the space of $E$-valued functions or distributions
$F(y,h)$ on $A\times B$ with $L^2$ regularity in $y$ and
Sobolev regularity of order $q$ in $h$, equipped with the norm
\[
\|F\|_{L_y^2H_h^q(A;B,E)}^2=\int_A\|F(y,\cdot)\|_{H^q(B,E)}^2\,\rd y.
\]
When the target space is clear from context, 
we omit it and write $L_y^2H_h^q(A;B)$.

Our general resolvent construction and homogeneous
cancellation estimates are formulated directly on $M$,
without a Markov partition or symbolic coding of the
time-changed flow. Markov sections enter separately in
the real hyperbolic frame argument, while the
three-dimensional Anosov case invokes \cite{TZ23}; we
discuss this distinction and its relation to earlier
methods in \S \ref{subsect:Resolvents and higher correlations}.

\subsection{Outline of the proof}\label{sec:strategy}
\label{subsec:geometry-conventions}

We work with right translations, writing $g_t x=xa_t$ and
$R_hf(x)=f(xh)$. For $V\in\g$, we denote by the same symbol the vector
field
\[
Vf(x)=\left.\frac{\rd}{\rd s}\right|_{s=0} f(x\exp(sV)).
\]
The differential of $g_t$ satisfies
\[
(Dg_t)_x V(x)=\bigl(\Ad(a_{-t})V\bigr)(g_tx),
\quad
\Ad(a_{-t})=e^{-t\ad X}.
\]
Thus, eigenvalues of $\ad X$ with positive real part correspond to
contraction in forward time, while those with negative real part
correspond to contraction in backward time.

Let $\g_{\C}=\g\otimes_{\R}\C$, 
and let $\g_{\C,\lambda}$ denote {\bf the generalized eigenspace} of $\ad X$ 
on $\g_{\C}$ corresponding to $\lambda$. We define
\[
\ns=:\g\cap\bigoplus_{\Re\lambda>0}\g_{\C,\lambda}, \quad
\g^0:=\g\cap\bigoplus_{\Re\lambda=0}\g_{\C,\lambda}, \quad
\nuu:=\g\cap\bigoplus_{\Re\lambda<0}\g_{\C,\lambda}. 
\]
These are real Lie subalgebras with
\[
\g=\ns\oplus\g^0\oplus\nuu,
\]
and they determine the stable, center, and unstable distributions of
the homogeneous flow $g_t$. Our partial hyperbolicity assumption means
that both $\ns$ and $\nuu$ are nonzero.

Let $N^s=\exp\ns$ and $N^u=\exp\nuu$, 
and let $H$ be the connected subgroup they generate. 
A simple factor of $G$ (and the corresponding simple ideal of $\g$) 
is called {\bf active} if the projection of $X_h$ to that ideal is nonzero. 
The Lie algebra of $H$ is precisely the sum of the active ideals 
(Lemma \ref{lem:active-factors}). 
The following two examples illustrate why both the Lie brackets 
inside $H$ and its position in $G$ matter. 

For $G=\mathrm{SL}_3(\R)$, take $X=\operatorname{diag}(1,1,-2)$. The
stable vector $S=E_{13}$ and the unstable vector $U=E_{32}$ have
opposite weights. 
Their bracket $[S,U]=E_{12}$ is neutral and commutes with both, so
\[
\exp(vS)\exp(wU)\exp(-vS)\exp(-wU)=\exp(vwE_{12}).
\]
Fixing the endpoint determines only the product $vw$; we exploit the
remaining freedom in Theorem \ref{thm:split-heis}.

For $G=\mathrm{PSL}_2(\R)\times\mathrm{PSL}_2(\R)$, take
$X=(\operatorname{diag}(1,-1),E_{12})$. Now $H$ is the first factor.
Every path of stable and unstable legs stays in a single $H$-orbit,
yet the second component of the flow is unipotent and the speed may
vary transversely to these orbits. Irreducibility ensures that the
$H$-action is ergodic, and the proof of
Theorem \ref{thm:all-proper-rankone} combines this ergodicity with
differentiation in the second factor.

With these conventions and examples in place, we explain
how the homogeneous evolution and the geometry of stable
and unstable paths enter the proof.

\subsubsection{Returning to homogeneous time.}

Write $R(z)=(z-Y)^{-1}$ and $P_\mu f=f-\mu(f)\one$, where
$Y=X/\tau$ generates the time-changed flow and $R(z)$ is
initially defined on $L^2(\mu)$ for $\Re z>0$. For smooth
observables $f,g$, the identity $V_t f=f\circ\phi_t$ gives
\[
\Corr_\mu(f,g;t)
=\int_M(f\circ\phi_t)\overline g\,\rd\mu-\mu(f)\overline{\mu(g)}
=\langle g,V_tP_\mu f\rangle_\mu.
\]
Consequently, the Laplace representation of $R(z)$ yields
\[
\int_0^\infty e^{-zt}\Corr_\mu(f,g;t)\,\rd t
=\left\langle g,\int_0^\infty e^{-zt}V_tP_\mu f\,\rd t\right\rangle_\mu
=\langle g,R(z)P_\mu f\rangle_\mu,
\quad \Re z>0.
\]
The proof therefore seeks a holomorphic continuation of
$R(z)P_\mu$ across the imaginary axis with polynomial bounds
on a strip of fixed positive width;
Proposition \ref{prop:strip-inversion} then converts these
bounds into exponential decay of correlations.

Recall that the homogeneous flow and its time change satisfy
\[
\phi_{\Theta_s(x)}(x)=xa_s,
\quad
\Theta_s(x)=\int_0^s\tau(xa_v)\,\rd v.
\]
Because $\tau$ is strictly positive and $M$ is compact, the
map $s\mapsto\Theta_s(x)$ is a smooth, strictly increasing
bijection of $[0,\infty)$ onto itself, with $t=\Theta_s(x)$
and $\rd t=\tau(xa_s)\,\rd s$. For smooth $f$ and $\Re z>0$,
this substitution gives
\[
R(z)f(x)
=\int_0^\infty e^{-zt}f(\phi_t(x))\,\rd t
=\int_0^\infty e^{-z\Theta_s(x)}f(xa_s)\tau(xa_s)\,\rd s
=\int_0^\infty E_z(s)(\tau f)(x)\,\rd s,
\]
where
\[
E_z(s)f(x)=e^{-z\Theta_s(x)}f(xa_s).
\]
The extension of this formula to $L^2(\mu)$ is justified in
\S\ref{sec:physical}. Thus the observable is now evaluated
along the homogeneous flow, while the time change enters only
through the weight $e^{-z\Theta_s}$ and the factor $\tau$.
The integral representation begins in $\Re z>0$ and reaches
the imaginary axis by continuation; at $z=ib$, the weight has
modulus one, so estimates for large $|b|$ rely on its
oscillation.
 
\subsubsection{Two averages and the resolvent.}
\label{subsec:method-sources}

For $n\in N^s$, contraction of $a_{-T}na_T$ as $T\to+\infty$
makes the difference $\Theta_T(xn)-\Theta_T(x)$ converge to a
function $b_n^s(x)$; for $n\in N^u$, the corresponding limit
as $T\to-\infty$ defines $b_n^u(x)$. These functions satisfy
the cocycle identity
\[
b_{nn'}^\sigma=b_n^\sigma+R_n b_{n'}^\sigma,
\quad n,n'\in N^\sigma,\quad \sigma\in\{s,u\},
\]
so the weighted translations
\[
\pi_{\sigma,z}(n)f=e^{zb_n^\sigma}R_n f
\]
form a representation of $N^\sigma$. Averaging them against
fixed smooth probability densities $k_\sigma$ of sufficiently
small compact support gives
\[
H_{\sigma,z}f
=\int_{N^\sigma}k_\sigma(n)\pi_{\sigma,z}(n)f\,\rd n,
\quad T_z=H_{u,z}H_{s,z}.
\]

The use of weighted stable and unstable translations, their
averaging operators, and the cohomological relations among
their phases relates to the framework in
\cite[Sections 5--6]{DQ}. Here the phases are determined by
the speed $\tau$, and the spectral parameter $z$ enters
through the resolvent of the time-changed generator $X/\tau$.
We link these averages to that resolvent via two exact
reconstruction identities.

Let $u=R(z)f$ for $\Re z>0$, and split its integral
representation at a time $D>0$:
\[
u=F_D(z)f+E_z(D)u,
\quad
F_D(z)f=\int_0^D E_z(s)(\tau f)\,\rd s.
\]
Set
\[
w=H_{u,z}u,\quad
J_z(D)=E_z(D)(I-H_{u,z}),\quad
e_s(z)=(I-H_{s,z})R(z).
\]
By the preceding identity and the definition of $T_z$, we
have
\[
(I-J_z(D))u=F_D(z)f+E_z(D)w,\quad
w=T_z u+H_{u,z}e_s(z)f.
\]
Lemma \ref{basic} extends $e_s(z)$ holomorphically across
the imaginary axis as an operator from $H^1(M)$ to $L^2(m)$,
while Lemma \ref{jbound} controls $J_z(D)$ on the space $V$
of negative regularity introduced there. Taking $D$
sufficiently large relative to the imaginary frequency ensures
$\|J_z(D)\|_{V\to V}<1/2$, so we may solve the first
equation for $u$ and substitute into the second. With
\[
L_z=T_z(I-J_z(D))^{-1}E_z(D),
\]
the resulting equation for $w$ is
\[
(I-L_z)w
=T_z(I-J_z(D))^{-1}F_D(z)f
+H_{u,z}e_s(z)f.
\]
This is \eqref{rec1}, an identity in $L^2(m)$; once $w$ is
found, \eqref{rec2} recovers $u$ in $V$.

The regularity gained by $T_z$ lies along the directions
tangent to the subgroup $H$ generated by $N^s$ and $N^u$.
To obtain finite-rank approximations on the full quotient,
including when $H\ne G$, we also use
\[
P_D=T_0R_{a_D}T_0,
\quad
W_z=T_zE_z(D)T_z.
\]
Here $P_D$ is an unweighted Markov average, which
\eqref{unsigned} makes exponentially close in $L^2(m)$
operator norm to the projection onto constants, whereas
$W_z$ uses the same translation paths with complex weights.
After normalizing these weights by a uniform bound on their
moduli, Lemma \ref{ess} provides the finite-rank
approximation needed for reconstruction.
Theorem \ref{thm:fixed-merom} then continues
$R(z)P_\mu:H^1(M)\to H^{-q}(M)$ meromorphically to a
half-plane $\Re z>-d$ and bounds the sum of pole orders in
each band of height two, while
Proposition \ref{prop:localstrip} shows that the centered
family is holomorphic near every bounded segment of the
imaginary axis.

At large imaginary frequencies, a sufficient additional
estimate is
\[
\|T_{ib}\|_{L^\infty(m)\to L^2(m)}
\leq C_{k_s,k_u,\epsilon,b_*}(2+|b|)^{-\epsilon},
\quad |b|\geq b_*.
\]
Near a frequency $b_0$, we set
$D=D_*+L\log(2+|b_0|)$ and hold $D$ fixed as $z$ varies in
that neighborhood. The exponential contraction in \eqref{J}
then yields a negative power of $2+|b_0|$, while the
factors $e^{\tau_{\max}|\Re z|D}$ contribute a power whose
exponent can be made arbitrarily small by narrowing the
strip. Proposition \ref{prop:physical-criterion} combines
these bounds into a polynomial estimate for the centered
resolvent on a fixed strip. In the remaining subgroup and
frame cases, the required resolvent bounds follow from the
arguments that follow, and
Proposition \ref{prop:strip-inversion} then yields
exponential decay.

\subsubsection{Paths with a common endpoint.}

The variance of the centered speed $f_0=\tau-m(\tau)$ is
\[
\operatorname{Var}_X(f_0)
=\lim_{T\to\infty}\frac1T
\left\|\int_0^T R_{a_s}f_0\,\rd s\right\|_{L^2(m)}^2.
\]
If this variance vanishes, Lemma \ref{zero} gives
$f_0=Xh$ with $h\in C^\infty(M,\R)$, and
Lemma \ref{lem:speedconj} then conjugates the time-changed
flow to the homogeneous flow at constant speed $m(\tau)$,
transferring its exponential mixing estimate. We therefore
assume $\operatorname{Var}_X(f_0)>0$.

A two-leg $su$-path follows a homogeneous stable leaf
first and then an unstable leaf; a $us$-path traverses
these directions in the reverse order. Comparing such paths
is central to the temporal-distance argument of Dolgopyat
\cite[Section 5]{Dolgopyat98}. For Anosov flows, local
comparison produces a flow-direction displacement measured
by the temporal distance, which Tsujii--Zhang
\cite[Section 3.2]{TZ23} relate to differences of return
times. Their Propositions 3.13 and 3.14 separate oscillation
on suitable spatial scales from the conversion of that
oscillation into decay of weighted transfer operators. We
follow the same strategy, extracting cancellation from the
phase difference between stable and unstable paths.

Suppose first that $S\in\ns$ and $U\in\nuu$ commute, and
set $s_v=\exp(vS)$ and $u_w=\exp(wU)$. The $su$- and
$us$-paths starting at $x$ share the same homogeneous
endpoint:
\[
xs_vu_w=xu_ws_v.
\]
Their accumulated cocycles differ by
\[
P(x,v,w)
=b_{s_v}^s(x)+b_{u_w}^u(xs_v)
-b_{u_w}^u(x)-b_{s_v}^s(xu_w),
\]
which is the rectangle integral in \eqref{rectangle}.
Consequently,
\[
\bigl(\pi_{s,ib}(s_v)\pi_{u,ib}(u_w)f\bigr)(x)
=e^{ibP(x,v,w)}
\bigl(\pi_{u,ib}(u_w)\pi_{s,ib}(s_v)f\bigr)(x).
\]
Because both sides evaluate $f$ at the same point,
comparing the two orderings introduces only the scalar
factor $e^{ibP}$ and requires no derivative of $f$. A
related use of stable--unstable loops to constrain
almost-invariant vectors for twisted translations appears in
\cite[Section 6.1]{DQ}.

Next, we need quantitative variation of $P$. When the
stable and unstable weights have equal modulus,
differentiating a single rectangle need not leave an
integrable tail, so we take a second stable difference:
\[
Q(x,v,h,w)=P(xs_h,v,w)-P(x,v,w).
\]
The two stable differences in \eqref{F} yield sufficient
decay in homogeneous time, and
\eqref{eq:commuting-Q-derivative} identifies $\partial_wQ$
with $F(xu_w,v,h)$. Positive variance forces this
derivative to be nonzero somewhere (Lemma \ref{detect});
rescaling by the homogeneous flow and quantitative
recurrence then give the small-value bound of
Lemma \ref{small}. Separating the region where the
derivative is small from the region where integration by
parts applies yields the power bound of Lemma \ref{osc},
whose time-reversal and adjoint argument also covers the
opposite ordering of the weights.

When $S$ and $U$ do not commute, swapping the two legs
changes the homogeneous endpoint. In the Heisenberg and
real $\mathfrak{sl}_2$ cases, \eqref{eq:twoword} instead
uses four-leg paths with product $h_k$, where $k=py$.
Fixing $k$ and writing $y=\varsigma e^\theta$ and
$p=k/y$ with $\varsigma\in\{1,-1\}$ varies the path while
keeping its endpoint $xh_k$ fixed, so $f$ remains
evaluated at the same point throughout.

Proposition \ref{prop:twowindow-small} bounds the measure
of the set where a directional derivative of the four-leg
phase is close to a prescribed function of the base point,
by isolating contributions from one positive and one
negative homogeneous time interval and applying the
recurrence estimate of Lemma \ref{lem:two-window-visits}.
Corollary \ref{cor:twowindow-rotate} incorporates the
compact rotations of root directions from the elliptic
part of $X$, and Lemma \ref{lem:heis-kernel} converts
these small-value bounds into cancellation for the
weighted averaging operators.

These estimates require the indicated phase derivative to
be nonzero. In the subgroup cases below, when the relevant
derivatives vanish, the signed leg integrals instead define
a real cocycle on a split subgroup.
Lemma \ref{lem:fc-fixed} then reduces failure of the
large-frequency resolvent bound to the existence of
almost-invariant unit vectors for the weighted subgroup
action. We rule out such vectors using a commuting
noncompact direction, a complementary simple factor, or
compact rotations in rank one. The table below summarizes
how each geometric case enters this alternative.

\begin{center}
\begin{minipage}{\linewidth}\centering
{\small\bfseries Geometric cases in the proof of Theorem \ref{main}}
\par\smallskip
\small
\begin{tabular}{@{}>{\raggedright\arraybackslash}p{.30\linewidth}@{\hspace{.035\linewidth}}>{\raggedright\arraybackslash}p{.635\linewidth}@{}}
\toprule
Geometry & Argument for exponential decay\\
\midrule
At least two active factors
 & Take a stable vector in one factor and an unstable vector in another; apply Theorem \ref{thm:commuting}.\\[4pt]
One active factor of rank at least two
 & Lemma \ref{lem:walltriple} yields either a commuting pair or a Heisenberg subalgebra (including on Weyl walls); use Theorem \ref{thm:commuting} or \ref{thm:split-heis}.\\[4pt]
One active rank-one factor and a complementary factor
 &  Differentiate in the complementary factor; when the relevant derivatives vanish, use the subgroup cocycle and Theorem \ref{thm:all-proper-rankone}.\\[4pt]
Simple rank one with nonreduced roots
 & After compact averaging, handle vanishing long-root phase derivatives by subgroup reconstruction and nonvanishing ones by short-root cancellation; see Corollary \ref{cor:bc-complete}.\\[4pt]
Real hyperbolic type, simple group
 & In base dimension two, invoke the three-dimensional Anosov result \cite{TZ23}; in higher dimensions, apply Corollary \ref{cor:lorentz-basic} and the full frame-space estimates below.\\
\bottomrule
\end{tabular}
\end{minipage}
\end{center}

\subsubsection{The remaining frame rotations.}

For a real hyperbolic base of dimension at least three,
Corollary \ref{cor:lorentz-basic} gives either the required
power estimate or a smooth conjugacy to a time change whose
speed is constant on the frame fibers over the unit tangent
bundle. We focus on the latter case. Although the speed
descends to the unit tangent bundle, the observables may
still depend on the frame; we therefore decompose them under
the compact group of frame rotations and seek bounds
uniform over the resulting compact types.

At high temporal frequency, a compact type whose
infinitesimal action is small relative to that frequency
varies slowly on the spatial scale used to compare return
phases, and Proposition \ref{prop:small-compact-types}
gives the corresponding estimate uniformly in the
dimension of the representation. In base dimension at
least four, the remaining large compact frequencies force
the representation dimension to be large, and
Proposition \ref{prop:high-dim} supplies the complementary
bound via the finite-rank approximation of
Lemma \ref{ess}.

In base dimension three, the frame fiber is a circle, so
all irreducible representations are one-dimensional. A
circle character contributes an additional angular phase
that can cancel part of the temporal phase, so we estimate
their sum. For two returns associated with a short unstable
segment, the leading variation contains two integrals of the
mixed derivative of the speed—one over positive time and one
over negative time—and the character shifts the forward
contribution by the same amount along every inverse branch.
When this shift is large, a bounded part of the past
suffices to separate the phases; when it is small, we
choose branches with a large backward contribution.
Lemma \ref{lem:f-long} provides this second choice for
speeds not of contact type, while Theorem \ref{thm:closedcase}
covers the contact case.

These two choices yield phase separation on a scale
depending on both the temporal frequency and the circle
character, and \eqref{eq:f-high-charge} controls the
angular error on this scale even for arbitrarily large
characters. Adapting the scale to the phase echoes the
frequency-dependent scales in
\cite[Definition 3.12 and Propositions 3.13--3.14]{TZ23},
here with uniformity in the angular frequency as well.
Proposition \ref{prop:circle-shift} records the resulting
bound for each circle type. We then recover the
correlations of the flow by estimating contributions between
successive returns on the two-sided section and summing
them. Finally, Proposition \ref{prop:fiber-tests} combines
the estimates over compact types, and
Lemma \ref{lem:speedconj} transfers the conclusion back to
the original speed.

\subsubsection{The last time gap.}

The passage from two-point to multiple mixing uses the
geometry of the time-changed flow.
Lemma \ref{lem:mm-cs-growth} supplies a smooth
center-stable foliation whose forward derivative grows at
most polynomially, and Lemma \ref{lem:mm-thickening} uses
this bound to replace a measure on an unstable plaque by a
smooth measure supported in a thin center-stable
neighborhood. Applying two-point exponential mixing to the
smooth measure and controlling the replacement error yields
the exponential equidistribution estimate of
Proposition \ref{prop:mm-plaque-equid}.

For observation times $t_1<\cdots<t_k$, invariance of $\mu$
allows us to subtract $(t_{k-1}+t_k)/2$ from every time, so
that the first $k-1$ observables are evaluated at negative
times and the last at a positive time. Backward contraction
keeps the preceding observables nearly constant on each
unstable plaque, while forward equidistribution controls
the average of the last observable there; combining the two
separates the last factor from the preceding product.
Iterating this step proves \eqref{eq:multiple-mixing-main}
in Proposition \ref{prop:mm-upgrade}, keeping the
exponential rate independent of $k$ while the accumulated
multiplicative constant grows at most linearly in $k$.
Finally, \S\ref{sec:remaining} assembles the geometric
cases and completes the proofs of Theorem \ref{main} and
Corollary \ref{cor:multiple-mixing}.

\subsection{Relation to earlier work}\label{subsec:history}

Exponential mixing gives a quantitative rate for the loss of
correlation between observables, with a uniform exponential
bound in terms of their regularity norms.
For flows and partially hyperbolic systems, the main difficulty
is to obtain this decay despite the presence of directions
in which the dynamics does not uniformly expand or contract.
The results below draw on three related approaches:
estimates for matrix coefficients in homogeneous dynamics,
cancellation between oscillatory weights along different
orbit segments, and spectral estimates for transfer operators
on suitable function spaces.

\subsubsection{Algebraic systems and homogeneous translations.}

Exponential mixing in the presence of neutral directions
already occurs for algebraic maps.
Lind proved exponential decay of correlations for regular
observables of ergodic toral automorphisms, including
automorphisms with eigenvalues on the unit circle \cite{Lind}.
Gorodnik and Spatzier established exponential mixing of all
orders for ergodic automorphisms of compact nilmanifolds \cite{GS}.
Their work also gives quantitative equidistribution of
unstable plaques and applications to limit theorems and
cohomological equations.
These results show that uniform hyperbolicity is not
necessary for exponential mixing, although their proofs
use the algebraic structure of the underlying maps.

For $\tau\equiv1$ the centered correlation is a matrix coefficient of
the right regular representation of $G$ on the mean-zero subspace of
$L^2(m)$. Ratner obtained quantitative estimates for geodesic and
horocycle flows on lattice quotients of $\mathrm{SL}(2,\R)$
\cite{Ratner87}. For a nonquasiunipotent one-parameter subgroup,
Kleinbock and Margulis deduced exponential decay in time from bounds
for smooth matrix coefficients under their spectral-gap hypothesis
\cite[Theorem 2.4.5 and Corollary 2.4.6]{KM96}.
The hypothesis on $\ad X$ implies linear escape in group distance
even when $X_h$ lies on a Weyl wall. For pointwise bounds in higher
rank see Oh \cite{Oh02}.

For semisimple translations with a strong spectral gap,
Bj\"orklund, Einsiedler and Gorodnik bound a correlation of order $k$ by
an exponential in the minimum pairwise group distance, for each
$k\ge2$ \cite[Theorem 1.1]{BEG20}. On the finite-center realization of
a compact irreducible lattice quotient, the restriction of the
mean-zero representation to each noncompact simple factor has a
spectral gap. The subgroup version is recorded immediately after that
theorem.

Directional estimates refine these bounds by requiring
regularity only along specified subgroups.
Wang develops a fractional cohomological method for such
estimates on nilmanifolds \cite{WangNil}.
In the semisimple setting, Wang gives directional regularity
estimates for two-point correlations and effective
higher-order bounds for split Cartan translations under
a strong spectral gap \cite[Theorems 1.1, 1.4 and 1.6]{Wang26}. 
In \cite{DQ}, we show that, for ergodic automorphisms
of compact nilmanifolds, partially hyperbolic homogeneous
flows on compact irreducible semisimple quotients,
and their time-one maps, the directional exponential mixing 
in that paper are equivalent to ordinary exponential mixing, 
allowing different regularity orders and decay rates.
We also refer the reader to \cite[Appendix A]{DQ}
for alternative proofs of these directional estimates. 

\subsubsection{Changes of speed and accessibility.}

The first named author proved that every positive smooth time change
of an accessible partially hyperbolic homogeneous flow on a compact
semisimple quotient remains accessible and has the Kolmogorov
property, hence is mixing of all orders
\cite[Theorems 1.1 and 1.3]{Dong}.
The map $\Gamma g\mapsto g^{-1}\Gamma$ converts the right translation
used here into the left action generated by $-X$ in that paper.
A basic geometric quantity in that argument is the change in the time
integral along a stable or unstable leg.
Summing around a closed path gives a periodic cycle functional
in the sense of Katok and Kononenko and of Damjanovi\'c and Katok \cite{KK96,DK05}.
In our argument this sum appears in the relative phase of two weighted paths.
Here accessibility of the homogeneous flow amounts to $H=G$.
For $H$ proper, each accessibility class has Haar measure zero,
even though the $H$-action is ergodic.
Theorem \ref{main} includes this case.

Quantitative mixing also appears in recent work on
perturbations of partially hyperbolic maps.
Tsujii and Zhang prove that, for a sufficiently large
integer $s$, there is a $C^s$-open and $C^\infty$-dense
class of smooth volume-preserving Anosov flows on
three-dimensional compact manifolds with the following
property.
Every sufficiently small volume-preserving $C^s$
perturbation of the time-one map is exponentially mixing
\cite[Theorem 1.4]{TZ26}.
More generally, for perturbations that need not preserve
volume, push-forwards of smooth initial probability
densities converge exponentially, when tested against
smooth functions, to a common invariant probability
\cite[Theorem 1.3]{TZ26}.
Their proof uses anisotropic Sobolev spaces and gives
stability under perturbations of the time-one map.
Our result concerns arbitrary positive smooth changes
of speed within the homogeneous class specified in
Hypothesis \ref{hyp:setup}.

A different problem arises when $X$ itself is unipotent and
nearby orbits diverge polynomially.
Forni and Ulcigrai treated smooth time changes of
compact-surface horocycle flows \cite{FU12}.
Ravotti proved polynomial decay for smooth time changes
of nontrivial unipotent flows on compact irreducible
semisimple quotients under a spectral-gap hypothesis
\cite[Theorem 1]{Ravotti22}.

\subsubsection{Anosov flows and contact geometry.}

For Anosov flows, hyperbolicity transverse to the flow
does not by itself give a quantitative estimate in
the flow direction.
Chernov obtained stretched-exponential correlation
bounds through Markov approximations and quantitative
nonintegrability estimates \cite{Chernov98}.
Dolgopyat obtained exponential mixing for the geodesic
flow of a closed negatively curved $C^7$ surface and
the equilibrium state of a H\"older potential
\cite[Theorem 1]{Dolgopyat98}.
His argument uses differences between return times
along inverse branches to produce cancellation in
transfer operators with oscillatory weights.
The corresponding geometric quantity is the temporal
displacement obtained by comparing paths that follow
stable and unstable leaves in different orders.
Liverani established exponential decay for $C^4$ contact Anosov flows
with respect to contact volume
\cite[Theorem 2.4 and Corollary 2.5]{Liverani04}.

For equilibrium states other than contact volume,
one must also control conditional measures on unstable
leaves, which need not have smooth densities.
Stoyanov obtained spectral estimates and exponential
mixing under a regularity condition on Gibbs measures
\cite{Stoyanov23}.
His later preprint states exponential mixing for every
H\"older equilibrium state of a $C^5$ contact Anosov flow
\cite[Theorem 1.1]{Stoyanov26}.
Wu proves exponential mixing of all orders for every
H\"older equilibrium state of a transitive smooth
contact Anosov flow, with additional uniformity in
the potential and in the number and grouping of
observations \cite[Theorem C]{Wu26}.

The contact hypothesis has a useful interpretation for time changes.
If $Z$ generates a contact flow with contact form $\alpha$,
normalized by $\alpha(Z)=1$ and $\iota_Zd\alpha=0$,
and if $\psi=c+\omega(Z)>0$ with $c>0$ and $\omega$ a smooth
closed one-form, then
\begin{align}
(c\alpha+\omega)(Z/\psi)=1, \quad d(c\alpha+\omega)=c\,d\alpha.
\end{align}
The second identity gives the same one-dimensional kernel,
and the first makes $c\alpha+\omega$ a contact form with
Reeb field $Z/\psi$.
Theorem \ref{thm:closedcase} treats speeds of this form on the full
semisimple quotient, where the neutral bundle can have dimension
greater than one.

Tsujii and Zhang proved exponential mixing for every H\"older
equilibrium state of a topologically mixing $C^\infty$ Anosov flow
on a compact three-manifold \cite[Theorem 1.1]{TZ23}.
Their argument does not require a contact structure.
It controls the variation of the stable and unstable
directions at scales depending on both the point and
the oscillation frequency, and converts the resulting
temporal variation into estimates for twisted transfer operators.
This gives the full result here when the Lie algebra is
$\mathfrak{sl}_2(\R)$.
A smooth positive time change remains Anosov.
Dong's qualitative result gives mixing for its full-support
smooth probability, hence topological mixing, and this probability
is the equilibrium state for the unstable geometric potential
\cite[Lemma 4.1, Theorem 5.1 and Remark 5.2]{BR75}.

For the geodesic flow of a closed real hyperbolic manifold of
dimension at least two, Khoule, Manso, Ndiaye and War prove
exponential mixing for every smooth positive speed on the unit
tangent bundle and every H\"older equilibrium state of the
changed flow \cite[Theorem A]{KMNW26}.
We use the numbering of version 2 of \cite{KMNW26},
dated November 17, 2026.
Their construction combines Dolgopyat's cancellation argument,
the point-dependent scales of Tsujii and Zhang, and a quotient
along the stable foliation inspired by Butterley and War
\cite{Dolgopyat98,TZ23,BW20}.
See also \cite[Introduction and Remark 1.4]{KMNW26}.
Our proof in Section \ref{sec:realframes} follows their
geometric approach.
We derive the temporal-distance formula, the construction of inverse
branches and the contraction estimate in the form needed for frame
observables.
The only measure used there is the smooth invariant probability.
In particular, the return argument can use the smooth transverse
density of the original geodesic section.

\subsubsection{Frame observables.}

For $G=\mathrm{SO}_0(n,1)$, the oriented frame bundle of a closed
oriented real hyperbolic manifold fibers over its unit tangent bundle
with fiber $\mathrm{SO}(n-1)$.
For $n\ge3$ a speed on the frame bundle can vary along a fiber.
Even for a speed pulled back from the unit tangent bundle,
the scalar base theorem concerns only the component of an
observable invariant under frame rotations.
The qualitative theory already shows the importance of
these additional directions.
Brin and Gromov proved ergodicity and the Bernoulli property
for frame flows in negative curvature when the dimension
of the base manifold is odd and different from seven \cite{BG80}.
Quantitative estimates must further control correlations
of observables that vary along the compact fibers.

Sarkar and Winter proved exponential mixing for the original
frame flow on the quotient by a Zariski-dense torsion-free
convex cocompact subgroup of $\mathrm{SO}_0(n,1)$,
with respect to the Bowen--Margulis--Sullivan measure,
by estimating transfer operators twisted by holonomy
\cite{SW21}.
Chow and Sarkar obtained the corresponding result for
center-free simple real algebraic groups of real rank one
\cite{CS22}.
Both works allow infinite-volume convex cocompact quotients
and use the homogeneous parametrization.
Our hypotheses impose compactness and permit an arbitrary
positive smooth speed.

Dolgopyat proved rapid mixing results for compact group extensions
of Axiom A diffeomorphisms and exponential estimates for extensions
of expanding maps under infinitesimal nonintegrability assumptions
\cite[Theorems 1.1, 3.2 and 3.3]{DolgopyatExt}.
Pollicott and Zhang obtain rapid mixing under conditions on
the hyperbolic base and the group of stable--unstable holonomies \cite{PZ25}.
Ceki\'c and Lefeuvre develop semiclassical analysis on
principal bundles and derive rapid-mixing criteria for
extensions of Anosov flows \cite{CL24}.
Here rapid mixing means decay faster than every inverse
power of time for smooth observables; this conclusion
does not by itself give an exponential rate.
Siddiqi proves exponential mixing of all orders for locally
group-accessible isometric extensions of a transitive Anosov flow.
One alternative assumes $C^1$ strong foliations and doubling
of unstable conditional measures.
The volume alternative assumes a $C^{1+\epsilon}$ strong
stable foliation \cite[Theorem A]{Siddiqi23}.

In variable negative curvature, Wu proves that the frame
flow of a closed connected oriented smooth manifold is
exponentially mixing for Liouville--Haar measure if and
only if it is ergodic for that measure.
Under this hypothesis, he also proves exponential mixing
of all orders for the Haar lift of every H\"older
equilibrium state of the geodesic flow
\cite[Theorem A and Corollary 1.1]{Wu26}.
The proof treats temporal oscillations and frame rotations
together, using cancellation along stable--unstable
rectangles without assuming transverse differentiability
of the strong foliations.
These results concern the original frame flow.
The problem considered here permits arbitrary positive
smooth changes of speed on the full homogeneous quotient.

For a general speed the changed flow need not descend to the unit
tangent bundle.
Even when it does, regularity of its strong foliations and local
accessibility for the specified group of fiber isometries require
separate arguments.
Moreover, an elliptic component can preserve the isotypic
subspaces without commuting with all frame rotations
(see the discussion after Proposition \ref{prop:fiber-tests}).
Corollary \ref{cor:rankone-full-basic} either gives decay directly or
reduces the problem to a fiber-invariant speed by a smooth conjugacy.
For such a speed, Propositions \ref{prop:small-compact-types}
and \ref{prop:circle-shift} explain how the scalar argument of
\cite{KMNW26} changes in the presence of a nontrivial representation.

\subsubsection{Resolvents and higher correlations.}
\label{subsect:Resolvents and higher correlations}

Spectral methods provide a common analytic framework
for many of these results.
For hyperbolic maps, Blank, Keller and Liverani
\cite{BKL02}, Gou\"ezel and Liverani \cite{GL06},
and Baladi and Tsujii \cite{BT07} construct function
spaces that assign different regularity to stable
and unstable directions.
On these spaces, transfer operators admit spectral
estimates that are not available on the usual
isotropic spaces.

Butterley and Liverani studied the correlation spectrum of
Anosov flows on adapted Banach spaces \cite{BL07}.
Their correction \cite{BL13} supplies the robustly invariant
families of local manifolds needed for that construction.
Faure and Sj\"ostrand used anisotropic Sobolev spaces to
obtain discreteness and a bound on the density of Ruelle
resonances for smooth Anosov flows \cite{FSRes}.
Dyatlov and Zworski used microlocal resolvent estimates
to prove meromorphic continuation of dynamical zeta
functions for Anosov flows \cite{DZ16}.

Twisted operator estimates also extend to partially
hyperbolic maps.
Castorrini and Fernando prove a Dolgopyat-type estimate
on Sobolev spaces for a class of two-dimensional
partially hyperbolic toral endomorphisms, under virtual
expansion and a quantitative transversality condition
for the cotangent dynamics of the associated extension.
Their estimates yield higher-order central and mixing
local limit expansions, and exponential mixing for
the corresponding three-dimensional circle extensions \cite{CF}.
The base maps need not be skew products.

In \cite{DQ}, the authors combine directional
exponential mixing, cumulant estimates, and
regularization by twisted stable and unstable
translations.
This gives mixing local limit theorems and Edgeworth
expansions for ergodic compact nilmanifold
automorphisms and, under the stated arithmetic
hypotheses, for partially hyperbolic homogeneous
flows and their time-one maps.
The cohomological obstructions in that argument
are expressed through sums along stable--unstable paths.
The present paper uses related weighted averages
and path comparisons to study the resolvent of
the time-changed generator $X/\tau$. 

An important distinction concerns Markov coding. In the
proofs of Dolgopyat \cite[Sections 2--4]{Dolgopyat98} and
Tsujii--Zhang \cite[Section 3]{TZ23}, Markov sections reduce
the flow to a return map together with a return-time
function, and the Laplace transform of a correlation is
analyzed via transfer operators weighted by the return
times. Wu develops a corresponding construction for frame
flows, incorporating a compact-group cocycle that records
the frame rotation between successive returns
\cite[Section 3]{Wu26}. In these arguments, coding supplies
the inverse branches and return weights on which the
cancellation estimates are carried out.

Our homogeneous averaging and resolvent reconstruction
method works directly on $M$ without any Markov coding of
the time-changed flow. We express the resolvent through the
homogeneous translations $x\mapsto xa_t$, with the speed
change entering through the weight $e^{-z\Theta_t(x)}$.
The operators $H_{s,z}$ and $H_{u,z}$ average weighted
translations along the homogeneous stable and unstable
subgroups; to obtain cancellation, we compare products of
these translations that share the same group product—and
hence the same endpoint in $M$. The input observable is
evaluated at that common endpoint while the accumulated
phases vary with the path parameters, yielding the
cancellation estimates in Lemma \ref{osc} and
Proposition \ref{prop:twowindow-small} without passing to a
symbolic return map. Together with the smoothing estimate of
Lemma \ref{basic}, the contraction estimate of
Lemma \ref{jbound}, and the exact identities \eqref{rec1}
and \eqref{rec2}, this gives the resolvent continuation of
Theorem \ref{thm:fixed-merom}. The formulation applies when
the neutral bundle has dimension greater than one or when
$H$ is a proper subgroup of $G$, requiring no symbolic
model for the dynamics in those directions.

This independence from Markov coding applies to the
homogeneous averaging and reconstruction arguments. The
separate treatment of real hyperbolic frame correlations
uses Markov sections for the original geodesic flow and
bounds the resulting return operators uniformly over the
compact representations, while the three-dimensional Anosov
case invokes the theorem of Tsujii and Zhang \cite{TZ23}.
Thus Markov sections enter these specific Anosov
reductions rather than serving as a prerequisite for the
general resolvent construction.

Our continued resolvent acts between ordinary Sobolev spaces of opposite orders.
The smoothing along $H$ comes from the finite-type Radon transform
theorem of Christ, Nagel, Stein and Wainger
\cite[Theorem 8.11]{CNSW99}.
The proof of Theorem \ref{thm:fixed-merom} uses
finite-dimensional Fredholm reduction and a determinant
bound as in \cite[Appendix C]{DZ}.

Dolgopyat deduced multiple mixing from quantitative
equidistribution of unstable domains
\cite[Theorem 2]{Dolgopyat04}.
The exponential version appears in Dolgopyat--Fayad--Liu
\cite[Theorem A.3]{DFL}.
Our proof in Section \ref{sec:multiple-mixing} follows
the same principle.
Here the homogeneous coordinates give an explicit formula
for the conditional densities of the changed flow,
so we can work directly in continuous time.
Higher-order correlation bounds also have applications
to statistical limit laws.
For example, Bj\"orklund and Gorodnik derive central
limit theorems for group actions that are exponentially
mixing of all orders \cite{BG20}.
For the finer local limit expansions in \cite{DQ},
these correlation bounds are combined with estimates
for twisted operators away from zero frequency.

\subsection*{Notation}

The following guide lists the notation used repeatedly in this paper,
together with the Lie groups and Lie algebras appearing in the
classification. Symbols defined only within individual proofs
are omitted.

\begin{itemize}[leftmargin=*,itemsep=2pt,topsep=4pt]

\item $a_t=\exp(tX)$, $g_t x=xa_t$:
the one-parameter subgroup and the homogeneous flow.

\item $B_l,D_l,E_6,E_7,E_8,F_4,G_2$:
standard types of irreducible reduced root systems,
used here to describe the restricted root systems of simple ideals. 
The subscript indicates the rank.
The notation and Euclidean realizations follow
\cite[Appendix C, \S 1--2]{Knapp} (\S \ref{sec:exp-examples}). 

\item $b_n^s$, $b_n^u$:
the stable and unstable cocycles associated with $\tau$,
for $n\in N^s$ and $n\in N^u$, respectively
(\S\ref{subsec:canonical-cocycles}).

\item $C^\alpha(M)$, $H^q(M)$:
the H\"older spaces for $0<\alpha\le1$ and the
$L^2$ Sobolev spaces of order $q\in\R$.
In the notation $C^\alpha(M)$, the endpoint $\alpha=1$
means Lipschitz regularity.

\item $\Corr_\mu(f,g;t)$:
the correlation for the time-changed flow,
\[
\Corr_\mu(f,g;t)
=\int_M(f\circ\phi_t)\overline g\,\rd\mu
-\mu(f)\overline{\mu(g)}.
\]

\item $D_f^X$, $D(f,h)$, $\Var_X(f)$:
the invariant distribution obtained by integrating
homogeneous correlations, the associated bilinear form
$D(f,h)=\langle D_f^X,h\rangle$, and the asymptotic
variance $\Var_X(f)=D(f,f)$ for real smooth
Haar-centered $f$.
The same bilinear form is also written
$\mathcal V_X(f,h)$
(\S\ref{subsec:homogeneous-variance}).

\item $\Delta$:
in the multiple correlation estimates, the smallest
successive time gap,
$\displaystyle \Delta=\min_{1\leq j<k}(t_{j+1}-t_j)$.

\item $\Dom A$: the domain of an operator $A$. 

\item $E^s$, $E^c$, $E^u$, $E^{cs}$:
the stable, center, and unstable bundles of the
homogeneous flow, and $E^{cs}=E^s\oplus E^c$.
We write $W^{cs}$ for its center-stable foliation
and $W_\tau^u$ for the strong unstable foliation of
the time-changed flow
(\S\ref{sec:multiple-mixing}).

\item $E_z(t)$, $Q_z$:
the weighted evolution in homogeneous time and its generator,
\[
E_z(t)h=e^{-z\Theta_t}R_{a_t}h,
\quad
Q_zh=Xh-z\tau h.
\]

\item $\mathcal F$, $\mathcal F_h$: the Fourier transform
and the Fourier transform in the $h$-variable, respectively. 

\item $\mathfrak f_{4(-20)}$, $F_{4(-20)}$:
the exceptional real Lie algebra of type $F_4$
and real rank one, and its corresponding connected
Lie group.
The subscript $-20$ denotes the signature of its
Killing form.
For the Lie-theoretic conventions and classification,
we refer the reader to \cite{Knapp}.

\item $G$, $\Gamma$, $M=\Gamma\backslash G$:
the connected real semisimple Lie group, the irreducible
cocompact lattice, and the compact homogeneous space.

\item $\g=\Lie(G)$, $\Ad$, $\ad$:
the Lie algebra of $G$, the adjoint representation of $G$
on $\g$, and its differential,
$\ad(V)W=[V,W]$.

\item $\g_\lambda$:
for a scalar $\lambda\in\R$, the eigenspace
$\ker(\ad X_h-\lambda I)$.
When $\lambda$ is a linear functional on a maximal split
subalgebra $\mathfrak a$, it denotes the restricted-root space
$\{V\in\g:[A,V]=\lambda(A)V\text{ for every }A\in\mathfrak a\}$.

\item $H=\langle N^s,N^u\rangle$, $P$:
$H$ is the connected subgroup generated by $N^s$ and $N^u$;
$P$ is its commuting connected normal complement in the
finite-center realization.
Thus, $G=HP$ and $H\cap P$ is finite.
Their Lie algebras are denoted by $\mathfrak h$ and
$\mathfrak p$, with
$\g=\mathfrak h\oplus\mathfrak p$
(\S\ref{sec:active-factors}).

\item $H_H^q$:
the Sobolev space of order $q$ along the right $H$-orbits,
with $L^2$ regularity in the transverse directions.
When $H=G$, its norm is equivalent to the ordinary
$H^q(M)$ norm
(\S\ref{subsec:leaf-sobolev}).

\item $\mathbb H$, $\Im\mathbb H$:
the quaternion algebra and its real subspace of
purely imaginary quaternions.
The spaces $\C^{1,1}$ and $\mathbb H^{1,1}$ carry
Hermitian forms of signature $(1,1)$ over $\C$
and $\mathbb H$, respectively.

\item $I$, $\one$:
the identity operator on its domain and the constant
function equal to one.

\item $K_{\max}$, $K$, $\mathfrak k$:
$K_{\max}$ is a chosen maximal compact subgroup;
$K=Z_{K_{\max}}(A)^0$ is the identity component of the
centralizer of $A$ in $K_{\max}$; and
$\mathfrak k=\Lie(K)$.
Here $Z_{K_{\max}}(A)=\{k\in K_{\max}:\Ad(k)A=A\}$.

\item $k_\sigma$, $H_{\sigma,z}$, $T_z$:
$k_\sigma$ is a smooth symmetric probability density
on $N^\sigma$; $H_{\sigma,z}$ is the corresponding
weighted average; and $T_z$ is their ordered product,
\[
H_{\sigma,z}
=\int_{N^\sigma}k_\sigma(n)\pi_{\sigma,z}(n)\,\rd n,
\quad
T_z=H_{u,z}H_{s,z}.
\]

\item $L^2_0(m)$:
the closed subspace of $L^2(m)$ consisting of functions
with zero Haar mean.

\item $m$, $\mu$:
$m$ is normalized Haar measure on $M$;
$\mu$ is the invariant probability measure of the
time-changed flow, given by
$\rd\mu=\tau\,\rd m/m(\tau)$.
We write $m(f)=\int_M f\,\rd m$ and
$\mu(f)=\int_M f\,\rd\mu$.

\item $\ns$, $\nuu$, $\g^0$:
the stable, unstable, and neutral Lie algebra directions,
with
$\ns=\bigoplus_{\lambda>0}\g_\lambda$,
$\nuu=\bigoplus_{\lambda<0}\g_\lambda$, and
$\g^0=\g_0$.
The signs follow from our convention of right translation.

\item $N^s=\exp\ns$, $N^u=\exp\nuu$:
the stable and unstable horospherical subgroups.

\item $P_\mu$, $\Pi$, $R(z)P_\mu$:
$P_\mu$ is the orthogonal projection in $L^2(\mu)$
onto the functions with zero $\mu$-mean, and $\Pi$
is the orthogonal projection in $L^2(m)$ onto constants:
\[
P_\mu f=f-\mu(f)\one,
\quad
\Pi f=m(f)\one.
\]
For $\Re z>0$, we call $R(z)P_\mu$ the centered
physical resolvent (\S \ref{sec:physical}). 

\item $P_\pi$, $P_K$, $\lambda_\pi$:
$P_\pi$ is the orthogonal projection onto the
$\pi$-isotypic subspace for the right $K$-action;
$P_Kf=\int_K R_kf\,\rd k$ is averaging with respect to
Haar probability on $K$; and $\lambda_\pi$ is the
eigenvalue of the chosen positive vertical Casimir
operator on the $\pi$-isotypic subspace
(\S\ref{sec:realframes}).

\item $\pi$, $d_\pi$, $d\pi$:
an irreducible unitary representation of the compact
group $K$, its dimension, and its differential.
The representation $\pi$ is distinct from the weighted
translations $\pi_{\sigma,z}$.

\item $\pi_{\sigma,z}(n)$:
the weighted translation
$\pi_{\sigma,z}(n)h=e^{zb_n^\sigma}R_nh$,
where $\sigma\in\{s,u\}$ and $n\in N^\sigma$ 
(\S \ref{subsect: Longitudinal smoothing and the contracted unstable average}).

\item $\phi_t$, $Y$:
the time-changed flow and its generator,
$\phi_t x=xa_{\vartheta(x,t)}$ and $Y=\tau^{-1}X$.

\item $\mathrm{PSL}_2(\mathbb F)$:
the quotient
$\mathrm{SL}_2(\mathbb F)/\{\pm I\}$,
where $\mathbb F=\R$ or $\C$.

\item $R_g$:
right translation on functions,
$R_gf(x)=f(xg)$.
For $V\in\g$, the same symbol $V$ denotes the differential
operator
$Vf(x)=\left.\frac{\rd}{\rd s}\right|_{s=0}f(x\exp(sV))$.

\item $\operatorname{rank}_{\R}G$:
the real rank of $G$, namely the dimension of a maximal
$\R$-split torus in $\Ad(G)$.

\item $\tau$, $\tau_{\min}$, $\tau_{\max}$:
the smooth positive function defining the time change,
its minimum, and its maximum.

\item $\Theta_r(x)$, $\vartheta(x,t)$:
the change of time and its inverse, defined by
\[
\Theta_r(x)=\int_0^r\tau(xa_s)\,\rd s,
\quad
\Theta_{\vartheta(x,t)}(x)=t.
\]

\item $\mathcal{S}(\mathbb{R}^d)$: the Schwartz function space on $\mathbb{R}^d$.

\item $\mathrm{SL}_n(\mathbb F)$,
$\mathfrak{sl}_n(\mathbb F)$:
for $\mathbb F=\R$ or $\C$, the group of
$n\times n$ matrices of determinant one and its
Lie algebra of trace-zero matrices.
The notation $\mathfrak{sl}_2(\C)_\R$ means that
$\mathfrak{sl}_2(\C)$ is regarded as a real Lie algebra.

\item $\mathrm{SO}_0(n,1)$, $\mathfrak{so}(n,1)$:
the identity component of the group of real
determinant-one matrices preserving a quadratic form
of signature $(n,1)$, and its Lie algebra.
The compact group $\mathrm{SO}(n)$ preserves the
standard positive definite quadratic form on $\R^n$.

\item $\mathrm{SU}(n,1)$, $\mathfrak{su}(n,1)$:
the group of complex determinant-one matrices
preserving a Hermitian form of signature $(n,1)$,
and its real Lie algebra.
The compact groups $\mathrm U(n)$ and $\mathrm{SU}(n)$
preserve the standard positive definite Hermitian form
on $\C^n$, with determinant one additionally required
for $\mathrm{SU}(n)$.

\item $\mathrm{Sp}(n,1)$, $\mathfrak{sp}(n,1)$:
the group of quaternionic linear transformations
preserving a quaternionic Hermitian form of signature
$(n,1)$, and its real Lie algebra.
The compact group $\mathrm{Sp}(n)$ preserves the
standard positive definite quaternionic Hermitian form
on $\mathbb H^n$.

\item $\mathrm{Spin}(4,1)$:
the connected double cover of $\mathrm{SO}_0(4,1)$.

\item $V_t$, $R(z)$:
the Koopman group $V_tf=f\circ\phi_t$ on $L^2(\mu)$
and its resolvent $R(z)=(z-Y)^{-1}$, initially defined
for $\Re z>0$
(\S\ref{sec:physical}).

\item $X=X_h+X_e+X_n$:
the additive real Jordan decomposition of the homogeneous
generator into its commuting hyperbolic, elliptic, and
nilpotent parts. In the rank-one arguments, these parts
are also denoted by $A$, $E$, and $N$.

\item $z$, $B$: the complex parameter and the frequency size
$B=2+|\Im z|$.
On the imaginary axis we write $z=ib$, with $b\in\R$. 

\item $Z(G)$:  the center of $G$. 

\item $\langle\cdot,\cdot\rangle_m$,
$\langle\cdot,\cdot\rangle_\mu$: 
the $L^2$ inner products, linear in the second variable;
for example,
$\langle f,h\rangle_m=\int_M\overline f\,h\,\rd m$. 
An unsubscripted norm $\|\cdot\|_2$ refers to $L^2(m)$.

\item $\|\cdot\|_{H_u^1}$: the graph norm on $H_u^1$ 
(\S \ref{subsect: Longitudinal smoothing and the contracted unstable average}). 
\end{itemize}

\paragraph{Organization of the paper.}
\S \ref{sec:prelim} collects the Lie-algebraic and spectral-gap
estimates, introduces the Sobolev spaces, and establishes
the homogeneous correlation bounds used to define the variance.
In \S \ref{sec:cocycles}, we relate zero variance to the smooth
cohomological equation and define the weighted evolutions
and horospherical averages.
\S \ref{reconstruct} derives the reconstruction identities
for the resolvent, proves its meromorphic continuation,
and gives a criterion for a polynomial bound on a fixed strip,
together with the inversion argument yielding exponential mixing.
In \S \ref{sec:commute}, we obtain cancellation from commuting
stable and unstable directions and describe the resulting
root-system consequences.
\S \ref{sec:noncommuting} treats noncommuting directions
by varying the parameters of paths with fixed endpoints.
In \S \ref{sec:higher}, we reconstruct cocycles on split
subgroups when the relevant phase derivatives vanish
and complete the higher-rank cases.
\S \ref{sec:rankone-angular} uses compact rotations
to obtain cancellation or reduce the rank-one problem
to speeds invariant under the relevant compact subgroups.
\S \ref{sec:nonreduced} treats the complex, quaternionic,
and exceptional rank-one quotients, while
\S \ref{sec:realframes} establishes correlation estimates
on real hyperbolic frame spaces, uniformly over compact types.
Finally, \S \ref{sec:multiple-mixing} derives equidistribution
on unstable plaques from two-point exponential mixing,
uses it to prove exponential mixing of all orders,
and completes the proofs of the main results.

\section*{Acknowledgments}
C. Dong acknowledges the National Key R\&D Program of China (No. 2024YFA1015100), the Nankai
Zhide Foundation, the Fundamental Research Funds for the Central Universities, the Tianjin
Natural Science Foundation Outstanding Youth Project (25JCJQJC00310), and NSFC 12526207.
Q. Qiao also acknowledges the Nankai Zhide Foundation.

\section{Preliminaries and cohomological estimates}\label{sec:prelim}

This section collects the algebraic and analytic estimates used
throughout the paper. We describe the adjoint action and the simple
factors generated by the stable and unstable directions, fix the
Sobolev spaces used below, and establish the matrix-coefficient
estimates that define the variance of a speed.

\subsection{The adjoint action and the spectral gap}
\label{subsec:jordan}
\label{sec:active-factors}

For a real eigenvalue $\lambda$ of $\ad X_h$, 
set $\g_\lambda=\ker(\ad X_h-\lambda I)$; 
a subscript that is not an eigenvalue denotes the zero subspace. 
Here $\lambda\in\R$ is a weight of the single operator $\ad X_h$.
For a maximal split abelian subalgebra $\mathfrak a$ containing $X_h$ and 
a linear functional $\lambda\in\mathfrak a^*$, 
$\g_\lambda$ denotes the corresponding restricted-root space
$$
\g_\lambda=\{V\in\g:[A,V]=\lambda(A)V\ \text{for all }A\in\mathfrak a\},
$$
which is $\{0\}$ if $\lambda\ne0$ is not a restricted root; see
\cite[Proposition 6.40]{Knapp}.
Distinct restricted roots may take the same value on $X_h$,
so several restricted-root spaces may correspond to the
same scalar weight of $\ad X_h$. 
For scalar weights $\lambda\in\R$, 
since the three Jordan components $X_h,X_e,X_n$ commute, we have 
$$
\ns=\bigoplus_{\lambda>0}\g_\lambda,\quad
\nuu=\bigoplus_{\lambda<0}\g_\lambda, \quad 
\g^0=\g_0.
$$
We write $\mathfrak h=\Lie(\ns,\nuu)$ for the Lie subalgebra generated
by $\ns$ and $\nuu$, and $H$ for the connected subgroup of $G$ with
Lie algebra $\mathfrak h$; this description also identifies the
directions in which the horospherical averages gain regularity in
Lemma \ref{basic}.

On $\g_\lambda$, $e^{t\ad X_h}$ is multiplication by $e^{\lambda t}$,
$e^{t\ad X_e}$ is uniformly bounded for $t\in\R$, 
and $e^{t\ad X_n}$ is a polynomial in $t$. 
Hence, for any integer $J\ge0$ with $(\ad X_n)^{J+1}=0$,
\begin{align}\label{mix:eq:jordan-bound}
 \|\Ad(a_t)|_{\g_\lambda}\|\leq C(1+|t|)^J e^{\lambda t}, \quad t\in \R.
\end{align}
We fix one such bound. In particular, for each
$0<\chi<\min_{\lambda\ne0}|\lambda|$, 
$\Ad(a_{-t})$ contracts the stable Lie algebra at rate 
$O_\chi(e^{-\chi t})$ for $t\ge0$, 
and $\Ad(a_t)$ contracts the unstable Lie algebra at the same rate. 
We use exponential coordinates $n=\exp V$ on the horospherical
groups. These groups are simply connected and nilpotent. 
Indeed, we have 
\[
[\g_\lambda,\g_\nu]\subseteq\g_{\lambda+\nu}.
\]
Thus, an iterated bracket of vectors from weight spaces
has weight equal to the sum of their weights.
Since the positive weights have a positive minimum and a finite maximum, 
any such bracket of sufficient length has total weight 
exceeding every eigenvalue of $\ad X_h$ and must therefore vanish.
By multilinearity, this proves that $\ns$ is nilpotent.
The same argument with negative weights proves that
$\nuu$ is nilpotent.
 
For $\sigma\in\{s,u\}$, the weight decomposition also
shows that $\ad V$ is nilpotent on $\g$ for every
$V\in\mathfrak n^\sigma$.
Since $\g$ is semisimple, $\ad$ is injective.
The identity
\[
\log\bigl(\Ad(\exp V)\bigr)=\ad V,
\quad V\in\mathfrak n^\sigma,
\]
therefore recovers $V$ smoothly from $\exp V$.
Thus, $\exp:\mathfrak n^\sigma\to N^\sigma$
is a diffeomorphism.
In particular, $N^\sigma$ is simply connected and
nilpotent, and hence unimodular.
We use exponential coordinates $n=\exp V$,
write $\rd n$ for Haar measure on $N^\sigma$,
and set $|n|=\|\log n\|$ near the identity.

We next identify the simple factors contained in $H$ and establish
spectral-gap estimates for its right action on functions with zero
Haar mean.

We use the right regular representation on $L^2(m)$ and write
$$
L^2_0(m)=\{v\in L^2(m):m(v)=0\}.
$$

\begin{definition}\label{def:spectral-gap}
A unitary representation $\rho$ of a locally compact
group $L$ on a Hilbert space $\mathcal H$ has a \textbf{spectral gap}
if there exist a compact subset $Q \subseteq L$ and $\varepsilon>0$ such that
\[
\sup_{g\in Q}\|\rho(g)v-v\|_{\mathcal H}
\geq \varepsilon\|v\|_{\mathcal H},\quad\text{for all } v\in\mathcal H.
\]
If $L$ is a connected semisimple Lie group,
$\rho$ has a \textbf{strong spectral gap}
if its restriction to every noncompact simple factor of $L$ has a spectral gap.
\end{definition}

\begin{definition}\label{def:accessibility}
An \textbf{accessibility class} consists of the points joined by a
finite concatenation of legs on strong stable or strong unstable leaves.
The flow is \textbf{accessible} if there is only one class,
and \textbf{essentially accessible} with respect to $m$ if every
measurable union of accessibility classes has measure $0$ or $1$.
\end{definition}

In the homogeneous setting, the accessibility classes are precisely the
right $H$-orbits. Thus, accessibility corresponds to the
bracket-generating condition $\mathfrak h=\g$ (i.e., $H=G$), whereas
essential accessibility is equivalent to ergodicity of the right
$H$-action and still holds when $H\neq G$ on an irreducible quotient
(see Lemma \ref{lem:active-factors}).

\begin{lemma}[Horospherical subgroups and accessibility]
\label{lem:active-factors}
Assume parts \textup{(i)} and \textup{(ii)} of
Hypothesis \ref{hyp:setup}. Replacing $G$ by
$G/(\Gamma\cap Z(G))$ and $\Gamma$ by its image yields a
connected semisimple Lie group with finite center without
altering the homogeneous probability space $(M,m)$ or the
homogeneous flow.

In this realization, $H$ is closed and normal and coincides
with the connected subgroup generated by $N^s$ and $N^u$.
Its Lie algebra $\mathfrak h$ is the direct sum of those
simple ideals of $\g$ on which $X_h$ has nonzero
projection. The accessibility classes of the homogeneous
flow are precisely the right $H$-orbits; moreover, the
unitary representation of $H$ on $L^2_0(m)$ has a spectral
gap, and the homogeneous flow is essentially accessible
with respect to $m$.

If $\mathfrak h\ne\g$, let $\mathfrak p$ denote the direct sum
of the remaining simple ideals of $\g$. Then $\mathfrak p$
integrates to a nontrivial closed, connected, 
semisimple normal subgroup $P$ of $G$. 
Write $Z(G)=\{z\in G:zg=gz\text{ for every }g\in G\}$ for the center of $G$. 
The subgroups $H$ and $P$ commute and satisfy
\begin{align}\label{eq:active-factors-product}
HP=G,\quad H\cap P\subseteq Z(G),
\end{align}
so $H\cap P$ is finite, and the action of $P$ on $(M,m)$ is
ergodic. When $\mathfrak h=\g$, we set $P=\{e\}$.
\end{lemma}

\begin{proof}
We first prove that $\Gamma\cap Z(G)$ has finite index
in $Z(G)$.
Since $\g$ is semisimple, its center is zero, and hence
$Z(G)$ is discrete.
Cocompactness of $\Gamma$ also makes $G/\Gamma$ compact,
so there exists a compact set $C\subset G$ such that
$G=C\Gamma$.

We claim that the centralizer $C_G(\Gamma)$ is discrete.
Its Lie algebra consists of the vectors $V\in\g$
satisfying
\begin{align}
\Ad(\gamma)V=V,\quad \gamma\in\Gamma.
\end{align}
For such a vector, the decomposition $G=C\Gamma$ gives
\begin{align}
\{\Ad(g)V:g\in G\}=\{\Ad(c)V:c\in C\}.
\end{align}
Thus, the adjoint orbit of $V$ is bounded.
Let $E\subseteq\g$ be its real linear span.
This is an $\Ad(G)$-invariant subspace. 
Since $E$ is spanned by $\{\Ad(g)V:g\in G\}$,
choose $g_1,\ldots,g_{d_E}\in G$, where $d_E=\dim E$,
such that the vectors $e_j=\Ad(g_j)V$,
$1\leq j\leq d_E$, form a basis of $E$.
Equip $E$ with the Euclidean norm defined by
\begin{align}
\left\|\sum_{j=1}^{d_E}a_je_j\right\|^2
=\sum_{j=1}^{d_E}|a_j|^2,\quad a_j\in\R,
\end{align}
and write $\|\cdot\|_{\operatorname{op}}$ for the induced operator norm.
For every $g\in G$ and $1\leq j\leq d_E$,
$\Ad(g)e_j=\Ad(gg_j)V$ belongs to the same bounded orbit.
Therefore, there exists $C_0>0$ such that
$\|\Ad(g)e_j\|\leq C_0$ for all $g$ and $j$.
For $\displaystyle W=\sum_{j=1}^{d_E}a_je_j$, 
the triangle inequality and the Cauchy--Schwarz inequality give
\begin{align}
\|\Ad(g)W\|
\leq C_0\sum_{j=1}^{d_E}|a_j|
\leq C_0\sqrt{d_E}\,\|W\|.
\end{align}
Consequently, we obtain 
\begin{align}
\sup_{g\in G}\|\Ad(g)|_E\|_{\operatorname{op}}\leq C_0\sqrt{d_E}<\infty.
\end{align} 
Since $\Ad(g)^{-1}=\Ad(g^{-1})$, the same bound applies to the inverses. 
Let $\mathrm{GL}(E)$ denote the group of invertible
real-linear maps from $E$ to itself, 
equipped with the operator-norm topology.
The uniform bounds on these operators and their
inverses imply that the closure of
$\{\Ad(g)|_E:g\in G\}$ in $\mathrm{GL}(E)$ is compact.

Let $\mathcal K$ denote the compact closure of
$\{\Ad(g)|_E:g\in G\}$, and let $\nu$ be its Haar
probability measure.
Let $\langle\cdot,\cdot\rangle_0$ be the Euclidean
inner product for which the chosen basis of $E$
is orthonormal.
Define
\begin{align}
\langle W_1,W_2\rangle_E
:=\int_{\mathcal K}
\langle AW_1,AW_2\rangle_0\,\rd\nu(A),
\quad W_1,W_2\in E.
\end{align}
The integrand is continuous on the compact group
$\mathcal K$, so the integral is well defined.
Integration preserves bilinearity and symmetry.
Moreover, every $A\in\mathcal K$ is invertible, and
hence, for $W\ne0$,
\begin{align}
\langle W,W\rangle_E
=\int_{\mathcal K}\|AW\|^2\,\rd\nu(A)>0.
\end{align}
Thus $\langle\cdot,\cdot\rangle_E$ is a positive definite inner product.
The Haar probability measure of a compact group is also right-invariant.
Therefore, for every $B\in\mathcal K$, 
the change of variables $A\mapsto AB$ gives
\begin{align}
\langle BW_1,BW_2\rangle_E
=\int_{\mathcal K}
\langle ABW_1,ABW_2\rangle_0\,\rd\nu(A)
=\int_{\mathcal K}
\langle AW_1,AW_2\rangle_0\,\rd\nu(A)
=\langle W_1,W_2\rangle_E.
\end{align}
Since $\Ad(g)|_E\in\mathcal K$ for every $g\in G$,
this inner product is $\Ad(G)$-invariant.

Write $\rho(g)=\Ad(g)|_E$.
For $W\in\g$ and $U\in E$, its differential satisfies
\begin{align}
\mathrm d\rho(W)U
=\left.\frac{\rd}{\rd t}\right|_{t=0}\Ad(\exp(tW))U
=[W,U].
\end{align}
For $W\in\g$ and $U_1,U_2\in E$, invariance of
$\langle\cdot,\cdot\rangle_E$ under $\rho(G)$ gives
\begin{align}
\langle\rho(\exp(tW))U_1,\rho(\exp(tW))U_2\rangle_E
=\langle U_1,U_2\rangle_E,
\quad t\in\R.
\end{align}
The right-hand side is independent of $t$.
Since $\rho(e)=I$ and
$\left.\frac{\rd}{\rd t}\right|_{t=0}
\rho(\exp(tW))U_i=\mathrm d\rho(W)U_i$
for $i=1,2$, differentiating at $t=0$ yields
\begin{align}
0=\left.\frac{\rd}{\rd t}\right|_{t=0}
\langle\rho(\exp(tW))U_1,\rho(\exp(tW))U_2\rangle_E
=\langle\mathrm d\rho(W)U_1,U_2\rangle_E
+\langle U_1,\mathrm d\rho(W)U_2\rangle_E.
\end{align} 
Thus, every $\mathrm d\rho(W)$ is skew-adjoint with
respect to this inner product.

Let $\mathfrak l$ be a simple ideal of $\g$.
The kernel of the Lie algebra homomorphism
$\mathrm d\rho|_{\mathfrak l}$ is an ideal of
$\mathfrak l$, so this restriction is either zero
or injective.
Suppose that it is injective.
Define a bilinear form on $\mathfrak l$ by
\begin{align}
B(U,W)
=-\operatorname{tr}_E
\bigl(\mathrm d\rho(U)\mathrm d\rho(W)\bigr).
\end{align}
Using the identity
$\operatorname{tr}_E(A_1A_2)=\operatorname{tr}_E(A_2A_1)$
and the homomorphism property of $\mathrm d\rho$, namely  
$\mathrm d\rho([Z,U])=[\mathrm d\rho(Z),\mathrm d\rho(U)]$,
we find that $B$ is symmetric and invariant:
\begin{align}
B(U,W)=B(W,U),\quad B([Z,U],W)+B(U,[Z,W])=0, \quad Z,U,W\in\mathfrak l.
\end{align} 
Since $\mathrm d\rho(U)$ is skew-adjoint and the
restriction is injective, for $U\ne0$ we have
\begin{align}
B(U,U)
=\operatorname{tr}_E
\bigl(\mathrm d\rho(U)^*\mathrm d\rho(U)\bigr)>0,
\end{align}
where the adjoint is taken with respect to
$\langle\cdot,\cdot\rangle_E$.
Hence $\mathfrak l$ admits a positive definite
invariant inner product and is a compact simple
Lie algebra, contrary to the assumption that $G$
has no compact factors.

Therefore, $\mathrm d\rho$ vanishes on every simple
ideal and hence on all of $\g$.
Since $V\in E$, the formula for $\mathrm d\rho$ gives
\begin{align}
[W,V]=\mathrm d\rho(W)V=0,\quad W\in\g.
\end{align}
The center of $\g$ is zero, and therefore $V=0$.
This proves that the centralizer $C_G(\Gamma)$ has zero Lie algebra.
As a closed subgroup of $G$, it is discrete. 
The connected regular covering
$G\to\Gamma\backslash G$ induces a surjection from
$\pi_1(\Gamma\backslash G)$ onto its deck transformation group $\Gamma$.
The compact smooth manifold $\Gamma\backslash G$ has
finitely generated fundamental group, so $\Gamma$ is finitely generated. 

Suppose now that $[Z(G):\Gamma\cap Z(G)]=\infty$. 
Choose a sequence $(z_j)_{j\geq1}$ in $Z(G)$ such that
the cosets $z_j(\Gamma\cap Z(G))$ are pairwise distinct.
Since $G=C\Gamma$, for each $j$, we write 
\begin{align}
z_j=c_j\gamma_j,\quad c_j\in C,\quad \gamma_j\in\Gamma.
\end{align}
After passing to a subsequence, we may assume that $c_j$ converges.
For every $\gamma\in\Gamma$, we have 
\begin{align}
c_j^{-1}\gamma c_j
=\gamma_jz_j^{-1}\gamma z_{j}\gamma_j^{-1}
=\gamma_j\gamma\gamma_j^{-1}\in\Gamma.
\end{align}
Since the left-hand side converges as $j\to\infty$ and 
$\Gamma$ is closed and discrete, this sequence is eventually constant.
Choose a finite generating set for $\Gamma$.
Since this set is finite, there exists an index $j_0$ such that 
\begin{align}
c_j^{-1}\gamma c_j=c_i^{-1}\gamma c_i, \quad i,j\geq j_0,
\end{align}
for every generator $\gamma$.
Multiplying this identity on the left by $c_j$
and on the right by $c_i^{-1}$ gives
\begin{align}
\gamma(c_jc_i^{-1})=(c_jc_i^{-1})\gamma.
\end{align}
Thus $c_jc_i^{-1}$ commutes with every generator,
and therefore with every element of $\Gamma$. Thus, 
\begin{align}
c_jc_i^{-1}\in C_G(\Gamma),
\quad i,j\geq j_0.
\end{align} 
Since $(c_j)$ converges, we also have
$c_jc_i^{-1}\to e$ as $i,j\to\infty$.
The identity is isolated in the discrete subgroup
$C_G(\Gamma)$, so $c_jc_i^{-1}=e$, and hence $c_j=c_i$,
for all sufficiently large $i,j$.
Then, 
\begin{align}
z_i^{-1}z_j
=(c_i\gamma_i)^{-1}(c_j\gamma_j)
=\gamma_i^{-1}c_i^{-1}c_j\gamma_j
=\gamma_i^{-1}\gamma_j\in\Gamma.
\end{align}
Since $z_i,z_j\in Z(G)$ and
$z_i^{-1}z_j\in\Gamma$, we have $z_i^{-1}z_j\in\Gamma\cap Z(G)$, 
Taking distinct sufficiently large indices $i,j$
contradicts their choice. We conclude that
\begin{align}
[Z(G):\Gamma\cap Z(G)]<\infty.
\end{align}

Set $Z_\Gamma=\Gamma\cap Z(G)$.
The quotient map $G\to G/Z_\Gamma$ identifies
\begin{align}
\Gamma\backslash G
\cong
(\Gamma/Z_\Gamma)\backslash(G/Z_\Gamma).
\end{align}
This identification preserves both the Haar probability
measure and the homogeneous flow. 

Next, we verify that $G/Z_\Gamma$ has finite center. 
Suppose that $gZ_\Gamma$ commutes with every element of $G/Z_\Gamma$.
Then, for every $x\in G$, $(gZ_\Gamma)(xZ_\Gamma)=(xZ_\Gamma)(gZ_\Gamma)$ 
and consequently 
\begin{align}
gxg^{-1}x^{-1}\in Z_\Gamma,\quad x\in G.
\end{align}
The left-hand side is continuous in $x$.
Since $G$ is connected and $Z_\Gamma$ is discrete,
it is constant, and its value at $x=e$ is $e$.
Thus $g\in Z(G)$, proving
\begin{align}
Z(G/Z_\Gamma)=Z(G)/Z_\Gamma.
\end{align}
Combining this with $[Z(G):Z_\Gamma]<\infty$, 
we conclude that the center of $G/Z_\Gamma$ 
coincides with $Z(G)/Z_\Gamma$ and is finite.
The image $\Gamma/Z_\Gamma$ is a discrete cocompact subgroup of $G/Z_\Gamma$.
It remains irreducible because the adjoint group and
the image of the lattice in that group are unchanged. 

We henceforth use $G$ and $\Gamma$ for this  finite-center realization.

By the weight decomposition and bracket relation in
Section \ref{subsec:jordan}, we have
\begin{align}
[\g_0,\ns]\subseteq\ns,\quad
[\g_0,\nuu]\subseteq\nuu.
\end{align}
Since $\mathfrak h$ is the Lie algebra generated by
$\ns$ and $\nuu$, the Jacobi identity then gives
$[\g_0,\mathfrak h]\subseteq\mathfrak h$. 
Thus, $\g_0$ normalizes $\ns$ and $\nuu$,
and hence also $\mathfrak h$, by the Jacobi identity. Therefore, 
\begin{align}
[\g,\mathfrak h]
=[\g_0,\mathfrak h]+\sum_{\lambda\ne0}[\g_\lambda,\mathfrak h]
\subseteq\mathfrak h,
\end{align}
which implies that $\mathfrak h$ is an ideal of $\g$.

Each simple ideal of $\g$ is invariant under $\ad X_h$.
Since a simple ideal has zero center, the restriction
of $\ad X_h$ to it vanishes exactly when the projection
of $X_h$ onto that ideal is zero. 
On each active simple ideal, $\ad X_h$ is nonzero
and diagonalizable over $\R$, and hence has a nonzero eigenvalue. 
Therefore, this ideal has nonzero intersection with
some $\g_\lambda$, $\lambda\ne0$.
Since $\g_\lambda\subseteq\mathfrak h$, its intersection
with $\mathfrak h$ is a nonzero ideal.
Simplicity then implies that the entire simple ideal
lies in $\mathfrak h$. 
The projections of $\ns$ and $\nuu$ vanish on every inactive
simple ideal, as does that of their generated Lie algebra.
Consequently, $\mathfrak h$ is precisely the sum of the active simple ideals. 
Let $\mathfrak p$ be the sum of the remaining simple ideals. Then, 
\begin{align}
\g=\mathfrak h\oplus\mathfrak p,\quad
[\mathfrak h,\mathfrak p]=0,\quad
\mathfrak p\subseteq\g_0.
\end{align}
The adjoint group $\Ad(G)$ is the direct product of
its adjoint simple factors.
The subproducts corresponding to $\mathfrak h$ and
$\mathfrak p$ are closed and normal. 
The identity components of the preimages of $\Ad(\mathfrak h)$ and
$\Ad(\mathfrak p)$ under $\Ad\colon G\to\Ad(G)$ are closed,
connected, normal subgroups of $G$ with Lie algebras $\mathfrak h$
and $\mathfrak p$, respectively. Because a connected subgroup is
uniquely determined by its Lie algebra, the first coincides with
the subgroup $H$; denote the second by $P$.

Since $[\mathfrak h,\mathfrak p]=0$ and both $H$ and $P$ are
connected, they commute. Because their adjoint images intersect
trivially,
\[
H\cap P\subseteq\ker\Ad=Z(G),
\]
so $H\cap P$ is finite (assuming $Z(G)$ is finite, as in the
standing reduction). The differential of the multiplication map
$H\times P\to G$ at $(e,e)$ is the linear isomorphism
\[
\mathfrak h\oplus\mathfrak p\to \g, \quad (V,W)\mapsto V+W.
\]
Since the differential of the multiplication map
$H\times P\to G$ at $(e,e)$ is an isomorphism,
the inverse function theorem shows that $HP$ contains
an open neighborhood $U$ of $e$ in $G$.
The subgroups $H$ and $P$ commute, so $HP$ is a subgroup.
For every $g\in HP$, the set $gU$ is an open neighborhood
of $g$ contained in $HP$. 
Thus, $HP$ is an open subgroup of $G$, and every left coset of $HP$ is open.
The complement $G\setminus HP$ is a union of such cosets, 
so $HP$ is also closed in $G$.
Since $G$ is connected and $HP$ is nonempty, we conclude that $HP=G$.

It remains to verify that finite products of elements
of $N^s$ and $N^u$ generate all of $H$.
Let $\mathcal W$ denote the subgroup consisting of
these finite products.
Since $\ns,\nuu\subseteq\mathfrak h$, we have
$\mathcal W\subseteq H$.
Consider the vector space
\begin{align}
\mathcal V
=\operatorname{span}_{\R}
\{\Ad(w)V:w\in\mathcal W,\ V\in\ns\cup\nuu\}.
\end{align}
It is contained in $\mathfrak h$, contains $\ns$ and
$\nuu$, and is invariant under $\Ad(\mathcal W)$. 
For $U\in\ns\cup\nuu$ and $V\in\mathcal V$,
the $\Ad(\mathcal W)$-invariance of $\mathcal V$ gives
$\Ad(\exp(tU))V\in\mathcal V$ for every $t\in\R$.
Since $\mathcal V$ is a closed linear subspace,
differentiating at $t=0$ yields
\begin{align}
[U,V]
=\left.\frac{\rd}{\rd t}\right|_{t=0}
\Ad(\exp(tU))V\in\mathcal V.
\end{align}
This implies that $[U,\mathcal V]\subseteq\mathcal V$. 
It follows that $\mathcal V$ contains every iterated
bracket of vectors from $\ns$ and $\nuu$.
Since these brackets span $\mathfrak h$, we obtain
$\mathcal V=\mathfrak h$.

Set $\ell=\dim\mathfrak h$, and choose
$w_1,\ldots,w_\ell\in\mathcal W$ and
$U_1,\ldots,U_\ell\in\ns\cup\nuu$ such that
$\Ad(w_1)U_1,\ldots$, $\Ad(w_\ell)U_\ell$ form a basis of $\mathfrak h$. 
Define
\[
F(t_1,\ldots,t_\ell)
=\prod_{j=1}^{\ell} w_j\exp(t_jU_j)w_j^{-1}.
\]
Its image lies in $\mathcal W$, $F(0)=e$, and identifying
$T_eH$ with $\mathfrak h$, the differential of $F$ at $0$ is
\[
\rd F_0(t_1,\ldots,t_\ell)
=\sum_{j=1}^{\ell}t_j\Ad(w_j)U_j,
\]
which is a linear isomorphism by the choice of basis.
By the inverse function theorem, $\mathcal W$ contains an open
neighborhood of $e$ in $H$, so it is an open subgroup of the
connected group $H$; hence $\mathcal W=H$.

The strong stable and unstable leaves of the homogeneous flow
are the right $N^s$- and $N^u$-orbits, so any finite
concatenation of stable and unstable legs remains inside a
single right $H$-orbit. Conversely, the equality $\mathcal W=H$
writes every element of $H$ as a finite product of elements of
$N^s$ and $N^u$, realizing every point of a right $H$-orbit by
such a concatenation. Hence, the accessibility classes are
precisely the right $H$-orbits.

For the spectral gap, recall that the right regular
representation of a connected semisimple group with finite
center and no compact factors on the mean-zero space of an
irreducible lattice quotient has a strong spectral gap; see \cite[\S 1.1]{BEG20}. 
This applies to the finite-center realization above. 
By part \textup{(ii)} of Hypothesis \ref{hyp:setup}, $\mathfrak h\neq 0$, 
so $H$ contains a noncompact simple factor of $G$. 
Restricting the representation on $L^2_0(m)$ to that factor yields a spectral gap. 
The same compact set and positive constant from
Definition \ref{def:spectral-gap} give a spectral gap for $H$.

If $f\in L^2(m)$ is $H$-invariant, 
then $f-m(f)\one$ is an $H$-invariant vector in $L^2_0(m)$. 
The spectral gap inequality forces this vector to vanish, 
so $f$ is constant almost everywhere. 
If $\Omega\subseteq M$ is a measurable union of accessibility classes, 
its indicator is $H$-invariant, so
\[
\mathbf 1_\Omega=m(\Omega)\one \quad\text{almost everywhere},
\]
which gives $m(\Omega)\in\{0,1\}$. 
This proves essential accessibility in the sense of Definition \ref{def:accessibility}. 
When $P$ is nontrivial, it contains a noncompact simple factor of $G$. 
The same argument shows that every $P$-invariant function in $L^2(m)$ 
is constant almost everywhere, so the action of $P$ is ergodic.

Finally, since $\mathfrak p\subseteq\g_0$,
\eqref{mix:eq:jordan-bound} yields
\[
\|\Ad(a_t)|_{\mathfrak p}\|_{\operatorname{op}}
\leq C(1+|t|)^J,\quad t\in\R,
\]
with the same exponent $J$ as in that bound. 
\end{proof}

We henceforth work with the finite-center realization
supplied by Lemma \ref{lem:active-factors}. 
For this realization of $M=\Gamma\backslash G$, 
the right translation representation on $L^2_0(m)$, 
restricted to any closed connected semisimple subgroup of $G$ without compact factors, 
has strong spectral gap; see \cite[\S 1.1]{BEG20}. 
In particular, this applies to the closed connected subgroups 
locally isomorphic to $\mathrm{SL}_2(\R)$ used below.

For $\sigma\in\{s,u\}$, fix a nonnegative, compactly
supported probability density $k_\sigma$ on $N^\sigma$, and
assume there exist an open identity neighborhood
$O_\sigma\subset N^\sigma$ and a constant $a_\sigma>0$ such
that
\[
\int_{N^\sigma}k_\sigma(n)\,\rd n=1,\quad 
k_\sigma(n)\ge a_\sigma
\quad\text{for almost every }n\in O_\sigma.
\]
We claim that there exists a constant $C_{H,k_s,k_u}>0$ such that
\begin{align}\label{eq:active-gap}
\|v-m(v)\one\|_2^2
\leq C_{H,k_s,k_u} \sum_{\sigma=s,u} \int_{N^\sigma}k_\sigma(n)\|(R_n-I)v\|_2^2\,\rd n,
\quad  v\in L^2(m).
\end{align}

We begin with a local averaging estimate for each
$\sigma\in\{s,u\}$. Choose a relatively compact symmetric
open identity neighborhood $V_\sigma\subset N^\sigma$ with
$V_\sigma V_\sigma\subset O_\sigma$; then
$V_\sigma\subset O_\sigma$ and $n_0^{-1}V_\sigma\subset O_\sigma$
for every $n_0\in V_\sigma$. Set
$\displaystyle |V_\sigma|=\int_{V_\sigma}\rd n$,
so that $0<|V_\sigma|<\infty$.

Let $\pi$ be a strongly continuous unitary representation
of $N^\sigma$ on a Hilbert space $\mathcal H$. For
$v\in\mathcal H$ and $n_0,n\in V_\sigma$, the identity
\[
(\pi(n_0)-I)v=(\pi(n)-I)v-\pi(n_0)(\pi(n_0^{-1}n)-I)v,
\]
together with unitarity and the triangle inequality, gives
\[
\|(\pi(n_0)-I)v\|_{\mathcal H}^2
\leq 2\|(\pi(n)-I)v\|_{\mathcal H}^2
+2\|(\pi(n_0^{-1}n)-I)v\|_{\mathcal H}^2.
\]
Integrating over $n\in V_\sigma$, using left invariance of
Haar measure in the second term, and bounding $k_\sigma$ from
below on $O_\sigma$ yield
\begin{align*}
|V_\sigma|\|(\pi(n_0)-I)v\|_{\mathcal H}^2
&\leq 2\int_{V_\sigma}\|(\pi(n)-I)v\|_{\mathcal H}^2\,\rd n
+2\int_{n_0^{-1}V_\sigma}\|(\pi(n)-I)v\|_{\mathcal H}^2\,\rd n\\
&\leq \frac{4}{a_\sigma}\int_{N^\sigma}k_\sigma(n)
\|(\pi(n)-I)v\|_{\mathcal H}^2\,\rd n.
\end{align*}
Taking the supremum over $n_0\in V_\sigma$ gives
\begin{align}\label{eq:overlap-averaged}
\sup_{n_0\in V_\sigma}\|(\pi(n_0)-I)v\|_{\mathcal H}^2
\leq C_\sigma\int_{N^\sigma}k_\sigma(n)
\|(\pi(n)-I)v\|_{\mathcal H}^2\,\rd n,
\quad  C_\sigma=\frac{4}{a_\sigma|V_\sigma|}.
\end{align}
The constant $C_\sigma$ is independent of the unitary
representation $\pi$ and the vector $v\in\mathcal H$. 

Next, every compact subset of $H$ can be covered by
products of $V_s\cup V_u$ of uniformly bounded length.
Since $V_\sigma$ is a symmetric open identity neighborhood
in the connected group $N^\sigma$, the open subgroup
$\bigcup_{r\ge 1}V_\sigma^r$ equals $N^\sigma$. Recall the
map from the proof of Lemma \ref{lem:active-factors},
\[
F(t_1,\ldots,t_\ell)=\prod_{j=1}^{\ell} w_j\exp(t_jU_j)w_j^{-1},
\quad  \ell=\dim\mathfrak h,
\]
where $U_j\in\ns\cup\nuu$, each $w_j$ is a finite product
of elements of $N^s\cup N^u$, and $\rd F_0$ is an
isomorphism. Each fixed $w_j$ and $w_j^{-1}$ is therefore a
finite product of elements of $V_s\cup V_u$, and for $t_j$
small enough, $\exp(t_jU_j)\in V_s\cup V_u$. Hence there
exists an integer $L\ge 1$ such that, for all parameters
near $0$, $F(t_1,\ldots,t_\ell)$ is a product of at most
$L$ elements of $V_s\cup V_u$.

By the inverse function theorem (shrinking and symmetrizing if necessary), 
there is a symmetric open identity neighborhood $\mathcal U\subset H$ 
whose elements all admit such a representation. 
Since $\mathcal U$ is a symmetric open identity neighborhood,
$\bigcup_{r\geq1}\mathcal U^r$ is an open subgroup of $H$.
Connectedness of $H$ therefore gives
\begin{align}
H=\bigcup_{r\geq1}\mathcal U^r.
\end{align} 
For any compact $Q\subset H$, 
compactness yields $r_Q\ge 1$ with $Q\subset\mathcal U^{r_Q}$, 
so every $h\in Q$ is a product of at most $N_Q:=Lr_Q$ elements of $V_s\cup V_u$.

By Lemma \ref{lem:active-factors} and
Definition \ref{def:spectral-gap}, there exist a compact
set $Q\subset H$ and $\varepsilon_H>0$ such that
\begin{align}\label{spectral gap inequality}
\varepsilon_H\|v_0\|_2 \leq \sup_{h\in Q}\|(R_h-I)v_0\|_2,
\quad  v_0\in L^2_0(m).
\end{align}
For $h=n_1\cdots n_r\in Q$ with
$r\leq N_Q$ and $n_a\in V_s\cup V_u$, telescoping gives
\[
(R_h-I)v_0=\sum_{a=1}^{r} R_{n_1\cdots n_{a-1}}(R_{n_a}-I)v_0
\]
(with the empty product taken to be $I$). 
Unitarity of right translations then implies
\begin{align*}
\|(R_h-I)v_0\|_2
\le\sum_{a=1}^{r}\|(R_{n_a}-I)v_0\|_2
\leq N_Q\max_{\sigma=s,u}\sup_{n\in V_\sigma}\|(R_n-I)v_0\|_2.
\end{align*}
Combining this with \eqref{eq:overlap-averaged} 
and \eqref{spectral gap inequality} for the right translation representation yields
\begin{align*}
\|v_0\|_2^2
&\leq \varepsilon_H^{-2}\sup_{h\in Q}\|(R_h-I)v_0\|_2^2\\
&\leq \varepsilon_H^{-2}N_Q^2
\max_{\sigma=s,u}\sup_{n\in V_\sigma}\|(R_n-I)v_0\|_2^2
\leq C_{H,k_s,k_u}\sum_{\sigma=s,u}\int_{N^\sigma}k_\sigma(n)
\|(R_n-I)v_0\|_2^2\,\rd n,
\end{align*}
where $C_{H,k_s,k_u}=\varepsilon_H^{-2}N_Q^2\max\{C_s,C_u\}$. 
For $v\in L^2(m)$, setting $v_0=v-m(v)\one\in
L^2_0(m)$ gives $(R_n-I)v_0=(R_n-I)v$ 
since right translations fix constants, 
which establishes \eqref{eq:active-gap} and completes the proof of the claim.

\subsection[Fourier analysis and Sobolev spaces]{Fourier analysis and Sobolev spaces}
\label{subsec:fourier}
\label{subsec:leaf-sobolev}

We recall our Fourier transform conventions and the basic properties
used in this paper; for background on Fourier analysis and Sobolev
spaces, see \cite{Gra-249, Gra-250}.

For $N\in\mathbb{N}$ and $f\in L^1(\R^N)$, we define its
\textbf{Fourier transform} by
\[
(\mathcal Ff)(\xi)=\int_{\R^N}e^{-ix\cdot\xi}f(x)\,\rd x.
\]
If both $f$ and $\mathcal Ff$ belong to $L^1(\R^N)$, Fourier inversion
gives
\[
f(x)=\frac{1}{(2\pi)^N}
\int_{\R^N}e^{ix\cdot\xi}(\mathcal Ff)(\xi)\,\rd\xi
\]
for almost every $x$, and at every point of continuity of $f$.
The Fourier transform extends to $L^2(\R^N)$, where Plancherel's
identity reads
\[
\|f\|_{L^2(\R^N)}^2
=\frac{1}{(2\pi)^N}
\|\mathcal Ff\|_{L^2(\R^N)}^2.
\]

For Schwartz functions $f,g\in \mathcal{S}(\R^N)$, we define their convolution by
\[
(f*g)(x)=\int_{\R^N}f(x-y)g(y)\,\rd y.
\]
Then
\[
\mathcal F(f*g)=(\mathcal Ff)(\mathcal Fg),
\quad
\mathcal F(\partial_{x_j}f)(\xi)=i\xi_j(\mathcal Ff)(\xi),
\quad 1\leq j\leq N.
\]
The convolution identity also holds for $f,g\in L^1(\R^N)$, and the
differentiation identity extends to tempered distributions. In
particular, for the Dirac mass $\delta_a$ at $a\in\R^N$,
\[
(\mathcal F\delta_a)(\xi)=e^{-ia\cdot\xi}.
\]

For $q\in\R$, we equip the Sobolev space $H^q(\R^N)$, 
defined as the completion of the Schwartz space, with the norm
\[
\|f\|_{H^q(\R^N)}^2
=\frac{1}{(2\pi)^N}
\int_{\R^N}(1+|\xi|^2)^q|(\mathcal Ff)(\xi)|^2\,\rd\xi.
\]
When $q$ is a nonnegative integer, this norm is equivalent to the
standard norm given by the $L^2$ norms of weak derivatives of order
at most $q$. For functions depending on several groups of variables,
a subscript indicates the variable in which the Fourier transform is
taken; for example, $\mathcal F_h$ denotes the Fourier transform in
$h$.

By the Riemann--Lebesgue lemma, we have
\begin{align}
(\mathcal Ff)(\xi)\to 0 
\quad\text{as }|\xi|\to\infty,
\quad f\in L^1(\R^N).
\end{align}
The same conclusion holds in norm for functions with
values in a complex Hilbert space $\mathcal H$.
More precisely, if $f:\R^N\to\mathcal H$ is strongly
measurable and
\begin{align}
\int_{\R^N}\|f(x)\|_{\mathcal H}\,\rd x<\infty,
\end{align}
then $f$ is Bochner integrable.
Its Fourier transform, defined by a Bochner integral
in $\mathcal H$, satisfies
\begin{align}
\|(\mathcal Ff)(\xi)\|_{\mathcal H}\to 0
\quad\text{as }|\xi|\to\infty.
\end{align} 
If $\psi\in C_c^\infty(\R)$ is nonnegative with $\int_{\R}\psi(x)\,\rd x=1$ 
and is positive on an open interval, then
\[
(\mathcal F\psi)(0)=1, \quad
|(\mathcal F\psi)(\xi)|<1 \quad (\xi\neq 0).
\]
 
Using these Fourier conventions, we now measure regularity only along the $H$-orbits.

Recall the commuting complementary subgroup $P$ of $H$ from Lemma \ref{lem:active-factors}.
For $q\in\R$, we define the {\bf longitudinal Sobolev space} $H_H^q$
along the right $H$-orbits as follows.

Choose finitely many product charts
\[
(y,h)\mapsto x_i yh,
\]
where $y$ and $h$ range over small identity neighborhoods
in $P$ and $H$, respectively, together with a subordinate
smooth partition of unity $\{\chi_i\}$. 
For Sobolev norms and Fourier transforms, we use fixed
exponential coordinates on these neighborhoods.
We retain the notation $y,h$ for the coordinate variables
and write $\rd y,\rd h$ for the corresponding Lebesgue measures. 
For $f\in C^\infty(M)$, we put
\[
f_i(y,h)=\chi_i(x_i yh)\,f(x_i yh),
\]
extended by zero outside the chart support. 

For $q\ge0$, define $H_H^q$ as the completion of $C^\infty(M)$
with respect to the norm
\begin{align}\label{eq:leaf-sobolev-norm}
\|f\|_{H_H^q}^2:=\sum_i\int\|f_i(y,\cdot)\|_{H_h^q}^2\,\rd y,
\quad q\ge0.
\end{align}
Here $\|f_i(y,\cdot)\|_{H_h^q}$ denotes the usual
Sobolev norm in the $h$-variable. 
Thus, this norm measures the Sobolev regularity of $f$ in the $h$-variable 
and takes the $L^2$ norm in the $y$-variable. 

We write $L^2_yH_h^q$ for the space with norm
\[
\|F\|_{L^2_yH_h^q}
=\left(\int\|F(y,\cdot)\|_{H_h^q}^2\,\rd y\right)^{1/2}.
\]
For $q=0$, the identity $H_h^0=L_h^2$ gives
\[
\|f_i\|_{L^2_yH_h^0}^2
=\int\int |f_i(y,h)|^2\,\rd h\,\rd y.
\] 
Since $m$ has a smooth positive coordinate density 
bounded above and below on the cutoff supports, 
the finite partition of unity gives
$\|f\|_{H_H^0}\asymp\|f\|_{L^2(m)}$. 
Consequently, $H_H^0=L^2(m)$ with equivalent norms. 

For $q<0$, define $H_H^q$ as the dual of $H_H^{-q}$
under the $L^2(m)$ pairing. 
When $H=G$, the subgroup $P$ is trivial and the
transverse variable $y$ is absent. In this case,
$H_H^q$ agrees with the ordinary Sobolev space
$H^q(M)$ up to equivalence of norms for every $q\in\R$. 

These spaces are independent of the choice of charts and
cutoffs up to equivalence of norms, and they form an interpolation scale.
Write $\kappa_i(y,h)=x_i yh$ for the product charts. 
Choose smooth cutoffs $\psi_i$ supported in the
corresponding charts such that
$\psi_i\equiv1$ on $\operatorname{supp}\chi_i$.

Let $N$ be the number of product charts.
We associate one copy of $L^2_yH_h^q$ with each
chart $\kappa_i$ and define
\[
\mathcal E^q
=\bigoplus_{i=1}^N L^2_yH_h^q
=\bigl\{(F_1,\ldots,F_N):
F_i\in L^2_yH_h^q,\quad 1\leq i\leq N\bigr\},
\]
with norm
\[
\|(F_1,\ldots,F_N)\|_{\mathcal E^q}^2
=\sum_{i=1}^N\|F_i\|_{L^2_yH_h^q}^2.
\]
The index $i$ labels the component associated with
the chart $\kappa_i$.
For $f\in C^\infty(M)$, the function
$f_i=(\chi_i f)\circ\kappa_i$, extended by zero,
occupies the $i$th component. 
Define the localization map by
\[
\mathcal Lf
=\bigl((\chi_1f)\circ\kappa_1,\ldots,(\chi_Nf)\circ\kappa_N\bigr), 
\]
where each component is extended by zero outside its coordinate support.
Conversely, define the reconstruction map by
\[
\mathcal R(u_1,\ldots,u_N)
=\sum_{i=1}^N\psi_i\,(u_i\circ\kappa_i^{-1}),
\]
where each summand is defined on the corresponding
chart and extended by zero to $M$. 
Since $\psi_i\chi_i=\chi_i$ and $\sum_i\chi_i=1$, we have
\[
\mathcal R\mathcal Lf
=\sum_i\psi_i\chi_i f
=\sum_i\chi_i f
=f.
\]
On the overlap of the $i$th and $j$th charts,
the coordinate change is $\kappa_j^{-1}\circ\kappa_i$.
In each chart, an $H$-plaque is described by fixing the transverse coordinate.
Thus, locally, this coordinate change has the form
\[
(\kappa_j^{-1}\circ\kappa_i)(y,h)=\bigl(y'(y),h'(y,h)\bigr).
\] 
In particular, differentiation in $h$ introduces
only derivatives in $h'$, with no derivatives in $y'$.
The transition maps and their inverses have bounded
derivatives on the relevant compact supports. 
Thus, for every nonnegative integer $q$, 
the chain rule and change of variables show that pullback by these coordinate changes, 
together with multiplication by the smooth cutoffs, 
defines bounded operators between the corresponding $L^2_yH_h^q$ spaces. 

Let $\mathcal A$ denote a localized coordinate operator of the form
\[
(\mathcal AF)(y,h)
=\zeta(y,h)\,
F\bigl((\kappa_j^{-1}\circ\kappa_i)(y,h)\bigr),
\]
where $\zeta$ is a smooth cutoff compactly supported
in the domain of the coordinate change
$\kappa_j^{-1}\circ\kappa_i$.
The resulting function is extended by zero outside
this domain.
Here $F$ is expressed in the $j$th chart, while
$\mathcal AF$ is expressed in the $i$th chart. 
For a noninteger $q>0$, write $q=\ell+\theta$, 
where $\ell\ge0$ is an integer and $0<\theta<1$. 
For a smooth compactly supported function $F$, applying
the preceding bounds at the integer orders $\ell$
and $\ell+1$ gives
\[
\|\mathcal AF\|_{L^2_yH_h^\ell}
\leq C_\ell\|F\|_{L^2_yH_h^\ell},
\quad
\|\mathcal AF\|_{L^2_yH_h^{\ell+1}}
\leq C_{\ell+1}\|F\|_{L^2_yH_h^{\ell+1}},
\]
where the constants are independent of $F$.
By density, $\mathcal A$ extends to a bounded operator
at each of these two orders. 

Let $\mathcal F_h$ denote the Fourier transform in
the $h$-variable:
\[
(\mathcal F_hF)(y,\xi)
=\int_{\mathbb R^{\dim H}}
e^{-ih\cdot\xi}F(y,h)\,\rd h.
\]
The Fourier characterization of Sobolev spaces
\cite[Section 1.3.1]{Gra-250}, together with
Plancherel's identity in the $h$-variable, gives
\[
\|F(y,\cdot)\|_{H_h^q}^2
\asymp
\int (1+|\xi|^2)^q
|(\mathcal F_hF)(y,\xi)|^2\,\rd\xi,
\]
with constants independent of $y$.
Integrating in $y$, we obtain
\begin{align}
\|F\|_{L^2_yH_h^q}^2
=\int\|F(y,\cdot)\|_{H_h^q}^2\,\rd y
\asymp \int\int (1+|\xi|^2)^q|(\mathcal F_hF)(y,\xi)|^2\,\rd\xi\,\rd y.
\end{align}
Thus, $\mathcal F_h$ identifies $L^2_yH_h^q$,
up to equivalence of norms, with 
$  L^2\bigl((1+|\xi|^2)^q\,\rd y\,\rd\xi\bigr)$. 

Set $w(\xi)=1+|\xi|^2$ and
$\widetilde{\mathcal A}=\mathcal F_h\mathcal A\mathcal F_h^{-1}$. 
For $j=\ell,\ell+1$, write $F=\mathcal F_h^{-1}u$.
The Fourier characterization and the integer-order
estimate give
\begin{align}
\|\widetilde{\mathcal A}u\|_{L^2(w^j\,\rd y\,\rd\xi)}
=\|\mathcal F_h(\mathcal AF)\|_{L^2(w^j\,\rd y\,\rd\xi)}
\leq C\|\mathcal AF\|_{L^2_yH_h^j}
\leq C_j\|F\|_{L^2_yH_h^j}
\leq C_j\|u\|_{L^2(w^j\,\rd y\,\rd\xi)}.
\end{align}
For $0<\theta<1$, set $q=\ell+\theta$.
Since $(w^\ell)^{1-\theta}(w^{\ell+1})^\theta=w^q$,
weighted $L^2$ interpolation, which follows from 
Hadamard's three-lines lemma \cite[Lemma 1.3.5]{Gra-249}, gives
\begin{align}
\|\widetilde{\mathcal A}u\|_{L^2(w^q\,\rd y\,\rd\xi)}
&\le
\|\widetilde{\mathcal A}\|_{
L^2(w^\ell\,\rd y\,\rd\xi)
\to L^2(w^\ell\,\rd y\,\rd\xi)}^{1-\theta}
\|\widetilde{\mathcal A}\|_{
L^2(w^{\ell+1}\,\rd y\,\rd\xi)
\to L^2(w^{\ell+1}\,\rd y\,\rd\xi)}^\theta
\|u\|_{L^2(w^q\,\rd y\,\rd\xi)}\\
&\leq C_\ell^{1-\theta}C_{\ell+1}^{\theta}\|u\|_{L^2(w^q\,\rd y\,\rd\xi)}
\leq C_q\|u\|_{L^2(w^q\,\rd y\,\rd\xi)}.
\end{align}
Returning to the original variables, we obtain
\begin{align}
\|\mathcal AF\|_{L^2_yH_h^q}
\leq C \|\widetilde{\mathcal A}(\mathcal F_hF)\|_{L^2(w^q\,\rd y\,\rd\xi)}
\leq C C_\ell^{1-\theta}C_{\ell+1}^{\theta}\|\mathcal F_hF\|_{L^2(w^q\,\rd y\,\rd\xi)}
\leq C_q\|F\|_{L^2_yH_h^q}.
\end{align}
Thus $\mathcal A$ is bounded on $L^2_yH_h^q$ for every real $q\ge0$. 

For $q<0$, put $r=-q>0$.
Write $\Psi=\kappa_j^{-1}\circ\kappa_i$, so that $\mathcal AF=\zeta(F\circ\Psi)$.
We first compute the adjoint of $\mathcal A$
with respect to Lebesgue measure in the local coordinates.
Let $F,G$ be smooth compactly supported functions
in the respective coordinate domains.
Since the inner product is linear in its second variable,
the change of variables $(y',h')=\Psi(y,h)$ gives
\begin{align}
\langle\mathcal AF,G\rangle
&=\int
\overline{\zeta(y,h)F(\Psi(y,h))}
G(y,h)\,\rd y\,\rd h\\
&=\int
\overline{F(y',h')}
(\overline\zeta G)(\Psi^{-1}(y',h'))
|\det D\Psi^{-1}(y',h')|
\,\rd y'\,\rd h'.
\end{align}
Therefore,
\[
\mathcal A^*G
=(\overline\zeta\circ\Psi^{-1})
|\det D\Psi^{-1}|\,
(G\circ\Psi^{-1}),
\]
with zero extension outside the image of the
coordinate overlap.

The multiplier $(\overline\zeta\circ\Psi^{-1})|\det D\Psi^{-1}|$
is smooth and supported in the fixed compact set
$\Psi(\operatorname{supp}\zeta)$.
Its derivatives are bounded on this set. 
Moreover, $\Psi^{-1}$ maps local pieces of $H$-orbits
to local pieces of $H$-orbits in the corresponding coordinates. 
Thus, $\mathcal A^*$ acts by composition with 
$\Psi^{-1}$ followed by multiplication by the smooth
compactly supported function $(\overline\zeta\circ\Psi^{-1})|\det D\Psi^{-1}|$.
Applying the preceding Sobolev estimate at order $r>0$
with coordinate change $\Psi^{-1}$ and multiplier
$(\overline\zeta\circ\Psi^{-1})|\det D\Psi^{-1}|$, we obtain
\[
\|\mathcal A^*G\|_{L^2_yH_h^r}
\leq C_r\|G\|_{L^2_yH_h^r}.
\]
The duality between $L^2_yH_h^{-r}$ and
$L^2_yH_h^r$, with respect to the local $L^2$
pairing, now yields
\begin{align}
|\langle\mathcal AF,G\rangle|
=|\langle F,\mathcal A^*G\rangle|
\leq \|F\|_{L^2_yH_h^{-r}}\|\mathcal A^*G\|_{L^2_yH_h^r}
\leq C_r\|F\|_{L^2_yH_h^{-r}}\|G\|_{L^2_yH_h^r}.
\end{align}
Taking the supremum over smooth compactly supported
$G$ with $\|G\|_{L^2_yH_h^r}\le1$, and using the
dual norm, gives
\begin{align}
\|\mathcal AF\|_{L^2_yH_h^{-r}}
=\sup_{\substack{G\in C_c^\infty\\
\|G\|_{L^2_yH_h^r}\le1}}|\langle\mathcal AF,G\rangle|
\leq C_r\|F\|_{L^2_yH_h^{-r}}.
\end{align}
Since smooth compactly supported functions are dense
in these local Sobolev spaces, $\mathcal A$ extends
uniquely to a bounded operator between the corresponding $L^2_yH_h^{-r}$ spaces.
Combining this with the bounds for nonnegative orders, we obtain
\[
\|\mathcal AF\|_{L^2_yH_h^q}\leq C_q\|F\|_{L^2_yH_h^q},
\quad q\in\R.
\] 
Applying the preceding coordinate estimates to
$\mathcal L$ and $\mathcal R$, with the smooth
coordinate densities of $m$ included in the
multipliers, gives, for every $q\in\R$,
\[
\|\mathcal Lf\|_{\mathcal E^q}
\leq C_q\|f\|_{H_H^q},
\quad
\|\mathcal R u\|_{H_H^q}
\leq C_q\|u\|_{\mathcal E^q}.
\]
The identity $\mathcal R\mathcal L=I$ extends
by continuity to each $H_H^q$.

Applying the same coordinate estimates to two
different choices of charts and cutoffs bounds
each resulting norm by a constant times the other
for $q\ge0$.
Duality gives the corresponding equivalence for $q<0$.
This proves independence of the choices.

To formulate the interpolation property of the spaces
$H_H^q$, we recall the definition of complex interpolation in \cite[\S 4.1]{BL76}.
Let $X_0,X_1$ be complex Banach spaces continuously
embedded in a common Hausdorff topological vector space. Set
\[
S=\{z\in\mathbb C:0<\Re z<1\}.
\]
Let $\mathscr F(X_0,X_1)$ consist of the bounded continuous
functions $f:\overline S\to X_0+X_1$ that are holomorphic on $S$ 
and whose boundary maps $t\mapsto f(j+it)$ are bounded and continuous in $X_j$ for $j=0,1$.
Equip this space with the norm
\[
\|f\|_{\mathscr F}
=\max\left\{\sup_{t\in\mathbb R}\|f(it)\|_{X_0},
\sup_{t\in\mathbb R}\|f(1+it)\|_{X_1}\right\}.
\]
For $0<\theta<1$, the complex interpolation space is
\[
[X_0,X_1]_\theta=\{f(\theta):f\in\mathscr F(X_0,X_1)\},
\]
with norm
\[
\|u\|_{[X_0,X_1]_\theta}
=\inf_{\substack{f\in\mathscr F(X_0,X_1)\\f(\theta)=u}}\|f\|_{\mathscr F}.
\]  

We now establish the interpolation property of $H_H^q$.
Fix $q_0,q_1\in\R$ with $q_0<q_1$, and let
\[
q=(1-\theta)q_0+\theta q_1,
\quad 0<\theta<1.
\]
By the preceding Fourier characterization,
$\mathcal F_h$ identifies each local space
$L^2_yH_h^{q_j}$ with
$L^2(w^{q_j}\,\rd y\,\rd\xi)$, up to equivalence
of norms, where $w(\xi)=1+|\xi|^2$ and $j=0,1$.
The complex interpolation identity for weighted
$L^2$ spaces (\cite[Theorem 5.5.3]{BL76}) gives 
\begin{align}
[L^2(w^{q_0}\,\rd y\,\rd\xi),L^2(w^{q_1}\,\rd y\,\rd\xi)]_\theta
=L^2\bigl((w^{q_0})^{1-\theta}(w^{q_1})^\theta\,\rd y\,\rd\xi\bigr)
=L^2(w^q\,\rd y\,\rd\xi).
\end{align}
Applying $\mathcal F_h^{-1}$ therefore yields
\[
[L^2_yH_h^{q_0},L^2_yH_h^{q_1}]_\theta=L^2_yH_h^q
\]
with equivalent norms.
The same argument applies to the finite direct sum
defining $\mathcal E^q$, by viewing its components
as functions on a finite disjoint union.
Thus, we conclude that 
\[
[\mathcal E^{q_0},\mathcal E^{q_1}]_\theta=\mathcal E^q
\]
with equivalent norms.

The preceding estimates show that $\mathcal L$ and
$\mathcal R$ are bounded operators
\[
\mathcal L:H_H^{q_j}\to\mathcal E^{q_j},\quad
\mathcal R:\mathcal E^{q_j}\to H_H^{q_j},\quad j=0,1.
\] 
Interpolating these two pairs of operator bounds
and using the identity for $\mathcal E^q$, we obtain
bounded maps
\[
\mathcal L:
[H_H^{q_0},H_H^{q_1}]_\theta
\to \mathcal E^q,
\quad
\mathcal R:
\mathcal E^q
\to [H_H^{q_0},H_H^{q_1}]_\theta.
\]
We verify both inclusions in the desired identity.
If $f\in[H_H^{q_0},H_H^{q_1}]_\theta$, then
$\mathcal Lf\in\mathcal E^q$.
Since $\mathcal R:\mathcal E^q\to H_H^q$ is bounded
and $\mathcal R\mathcal Lf=f$, we have $f\in H_H^q$
and
\[
\|f\|_{H_H^q}
=\|\mathcal R\mathcal Lf\|_{H_H^q}
\leq C\|\mathcal Lf\|_{\mathcal E^q}
\leq C\|f\|_{[H_H^{q_0},H_H^{q_1}]_\theta}.
\]
Conversely, if $f\in H_H^q$, then
$\mathcal Lf\in\mathcal E^q$.
The interpolated bound for $\mathcal R$ gives
$f=\mathcal R\mathcal Lf
\in[H_H^{q_0},H_H^{q_1}]_\theta$ and
\[
\|f\|_{[H_H^{q_0},H_H^{q_1}]_\theta}
=\|\mathcal R\mathcal Lf\|_{[H_H^{q_0},H_H^{q_1}]_\theta}
\leq C\|\mathcal Lf\|_{\mathcal E^q}
\leq C\|f\|_{H_H^q}.
\]
Consequently, 
\begin{align}\label{eq:leaf-interpolation}
[H_H^{q_0},H_H^{q_1}]_\theta=H_H^{(1-\theta)q_0+\theta q_1}, \quad 0<\theta<1,
\end{align}
with equivalent norms.

We next compare these spaces with the ordinary Sobolev spaces on $M$.

Fix $q\ge0$ and take $f\in C^\infty(M)$. For each chart, let
\[
f_i=(\chi_i f)\circ\kappa_i,
\]
extended by zero to the full Euclidean coordinate space. 
Recall that $\mathcal F_hf_i$ denotes the Fourier
transform in the $h$-variable, while $\mathcal Ff_i$
denotes the Fourier transform in both variables.
Thus, 
\[
\mathcal Ff_i(\eta,\xi)
=\int_{\R^{\dim P}}
e^{-iy\cdot\eta}(\mathcal F_hf_i)(y,\xi)\,\rd y.
\]
For each fixed $\xi$, Plancherel's identity in the
$y$-variable gives
\[
\int_{\R^{\dim P}}
|(\mathcal F_hf_i)(y,\xi)|^2\,\rd y
=\frac{1}{(2\pi)^{\dim P}}
\int_{\R^{\dim P}}
|\mathcal Ff_i(\eta,\xi)|^2\,\rd\eta.
\]
Combining this identity with the Fourier
characterization of the Sobolev norm in the
$h$-variable, we obtain
\begin{align}
\|f_i\|_{L^2_yH_h^q}^2
&=\int\|f_i(y,\cdot)\|_{H_h^q}^2\,\rd y\\
&\leq C_q \int (1+|\xi|^2)^q
\left(\int|(\mathcal F_hf_i)(y,\xi)|^2\,\rd y\right)\,\rd\xi\\
&\leq C_q \int\!\!\int (1+|\xi|^2)^q
|\mathcal Ff_i(\eta,\xi)|^2\,\rd\eta\,\rd\xi\\
&\leq C_q\int\!\!\int (1+|\eta|^2+|\xi|^2)^q
|\mathcal Ff_i(\eta,\xi)|^2\,\rd\eta\,\rd\xi
\leq C_q\|f_i\|_{H^q(\R^{\dim M})}^2.
\end{align}
Summing over the finite chart cover and using the
equivalence
\[
\|f\|_{H^q(M)}^2
\asymp
\sum_i\|(\chi_i f)\circ\kappa_i\|_{H^q(\R^{\dim M})}^2,
\]
where each localized function is extended by zero
outside its coordinate domain, we obtain 
\begin{align}
\|f\|_{H_H^q}^2
=\sum_i\|f_i\|_{L^2_yH_h^q}^2
\leq C_q\sum_i\|f_i\|_{H^q(\R^{\dim M})}^2
\leq C_q\|f\|_{H^q(M)}^2.
\end{align}
By density of $C^\infty(M)$ in $H^q(M)$, this
estimate extends to every $f\in H^q(M)$ and proves
the continuous inclusion $H^q(M)\hookrightarrow H_H^q$.

For the corresponding negative-order inclusion,
fix $q>0$ and let $u\in H_H^{-q}$. 
By the definition of $H_H^{-q}$ and the preceding
estimate, every $f\in C^\infty(M)$ satisfies
\begin{align}
|\langle u,f\rangle_m|
\leq \|u\|_{H_H^{-q}}\|f\|_{H_H^q}
\leq C_q\|u\|_{H_H^{-q}}\|f\|_{H^q(M)}.
\end{align}
Thus, the pairing with $u$ extends continuously to $H^q(M)$. 
Using the dual norm on $H^{-q}(M)$ induced by
the $L^2(m)$ pairing, we obtain
\begin{align}
\|u\|_{H^{-q}(M)}
=\sup_{\substack{f\in C^\infty(M)\\\|f\|_{H^q(M)}\leq1}}
|\langle u,f\rangle_m|
\leq \|u\|_{H_H^{-q}}
\sup_{\substack{f\in C^\infty(M)\\\|f\|_{H^q(M)}\leq1}}\|f\|_{H_H^q}
\leq C_q\|u\|_{H_H^{-q}}.
\end{align}
The supremum can be taken over smooth functions
because $C^\infty(M)$ is dense in $H^q(M)$. 
The case $q=0$ follows from $H_H^0=L^2(m)$ with equivalent norms. 
Therefore, we obtain the following continuous inclusions
\begin{align}\label{eq:leaf-inclusions}
H^q(M)\hookrightarrow H_H^q,\quad
H_H^{-q}\hookrightarrow H^{-q}(M),\quad q\ge0.
\end{align}

\subsection{Matrix coefficients and the variance of a speed}
\label{subsec:homogeneous-variance}

We work under Hypothesis \ref{hyp:setup}(i)--(ii),
unless a statement specifies different assumptions.
By Lemma \ref{lem:active-factors}, we may assume that
$G$ has finite center without changing the quotient
$M$ or the homogeneous flow.

Let $d$ be a left-invariant Riemannian distance on $G$
that is also right invariant under a fixed maximal
compact subgroup.
The strong spectral gap established in
Lemma \ref{lem:active-factors}, applied to each simple factor, 
allows us to use \cite[Theorem 1.1]{BEG20}.
Thus, there exist an integer $r_0\ge1$ and constants $c,C>0$ such that
\begin{align}\label{coeff}
|\langle R_gf,h\rangle_m|
\leq Ce^{-c d(e,g)}
\|f\|_{H^{r_0}(M)}\|h\|_{H^{r_0}(M)},
\quad g\in G,
\end{align}
for all $f,h\in C^\infty(M,\mathbb C)$ satisfying $m(f)=m(h)=0$.

Equip $\g=T_eG$ with the norm induced by the fixed
left-invariant Riemannian metric, 
and use the corresponding operator norm on $\operatorname{End}(\g)$.
Since $\ad:\g\to\operatorname{End}(\g)$ is linear, there is
$C>0$ such that $\|\ad V\|\leq C\|V\|$ for every $V\in\g$.

Let $\gamma:[0,1]\to G$ be a piecewise $C^1$ path from $e$
to $g$, and write
$\xi(t)=(dL_{\gamma(t)^{-1}})_{\gamma(t)}\dot\gamma(t)$,
where $L_h$ denotes left translation by $h$.
At every point where $\gamma$ is differentiable, we have 
\begin{align}
\frac{\rd}{\rd t}\Ad(\gamma(t))=\Ad(\gamma(t))\ad(\xi(t)).
\end{align}
Since $\Ad(\gamma(0))=I$, integration gives
\begin{align}
\|\Ad(\gamma(t))\| \leq 1+C\int_0^t \|\Ad(\gamma(s))\|\,\|\xi(s)\|\,\rd s.
\end{align}
Gronwall's inequality and left invariance of the metric
therefore imply
\begin{align}
\|\Ad(g)\|
\leq \exp\left(C\int_0^1\|\xi(t)\|\,\rd t\right)
=e^{C\operatorname{length}(\gamma)}.
\end{align}
Taking the infimum over all such paths yields
\begin{align}\label{eq:adjoint-distance}
\|\Ad(g)\|\leq e^{C d(e,g)},\quad g\in G.
\end{align} 

Let $\sigma(\ad X)$ denote the set of complex eigenvalues of
$\ad X$, and set
\begin{align}
\lambda_+=\max_{\lambda\in\sigma(\ad X)}\Re\lambda>0, \quad 
\lambda_- =-\min_{\lambda\in\sigma(\ad X)}\Re\lambda>0.
\end{align}
The eigenvalues of $\Ad(a_t)=e^{t\ad X}$ are
$e^{t\lambda}$ with $\lambda\in\sigma(\ad X)$.
Consequently, its spectral radius satisfies
\begin{align}
\operatorname{spr}(\Ad(a_t))
=\max_{\lambda\in\sigma(\ad X)}e^{t\Re\lambda}
=\begin{cases}
e^{\lambda_+t}, & t\geq0,\\
e^{\lambda_-|t|}, & t<0.
\end{cases}
\end{align}
Setting $c_0=\min\{\lambda_+,\lambda_-\}>0$,
using the fact that the spectral radius is bounded above
by the operator norm, and applying
\eqref{eq:adjoint-distance}, we obtain
\begin{align}
e^{c_0|t|}
\leq \operatorname{spr}(\Ad(a_t))
\leq \|\Ad(a_t)\|
\leq e^{C d(e,a_t)},
\quad t\in\R.
\end{align}
Taking logarithms therefore gives
\begin{align}\label{eq:homogeneous-escape}
d(e,a_t)\geq c|t|,
\quad t\in\R,
\end{align}
where $c=c_0/C>0$ depends only on the underlying system. 
In particular, \eqref{coeff} yields
\begin{align}\label{eq:homogeneous-correlation}
|\langle R_{a_t}f,h\rangle_m|
\leq Ce^{-c|t|}
\|f\|_{H^{r_0}(M)}\|h\|_{H^{r_0}(M)},
\quad t\in\R,
\end{align}
for all $f,h\in C^\infty(M,\mathbb C)$ satisfying $m(f)=m(h)=0$.

Let $0\ne V\in\g_\lambda$ with $\lambda\ne0$.
Since $V$ belongs to either $\ns$ or $\nuu$,
Section \ref{subsec:jordan} shows that $\ad V$ is nilpotent on $\g$.
Moreover, $\ad V\ne0$ because $\ad$ is injective and $V\ne0$. 
If $J_V\ge1$ is the largest integer for which $(\ad V)^{J_V}\ne0$, then
\begin{align}
\Ad(\exp(vV))=\sum_{j=0}^{J_V}\frac{v^j}{j!}(\ad V)^j.
\end{align}
Hence, $\|\Ad(\exp(vV))\|\geq c_V|v|^{J_V}$ for sufficiently large $|v|$.
Using \eqref{eq:adjoint-distance}, we obtain
\begin{align}\label{eq:unipotent-escape}
d(e,\exp(vV)) \geq c_V\log(1+|v|)-C_V, \quad v\in\R.
\end{align}
Thus \eqref{coeff} gives polynomial decay in $|v|$
along each such one-parameter subgroup.

The proof of the following lemma uses the
representation-theoretic matrix coefficient estimate in
\cite[Section 3.4, equation (3.2)]{KM99}.
The erratum \cite{KM99err} corrects the approximation
statement in \cite[Lemma 4.2]{KM99}; 
it does not alter this matrix coefficient estimate. 

\begin{lemma}[Exponential decay in leafwise Sobolev norms]
\label{lem:homogeneous-leafwise-mixing}
For every $q>0$, there exist constants $C_q,c_q>0$ such that
\begin{align}\label{longmix}
|\langle R_{a_t}f,h\rangle_m|
\leq C_qe^{-c_q|t|}
\|f\|_{H_H^q}\|h\|_{H_H^q},
\quad t\in\R,
\end{align}
whenever $f,h\in H_H^q$ and $m(f)=m(h)=0$. 
\end{lemma}

\begin{proof}
We first prove the estimate at an integer order and then use interpolation.

Choose an active simple factor $H_1$ of $G$ and put $\g_1=\Lie(H_1)$.
Let $\g_2$ be the sum of the remaining simple ideals of $\g$.
Then $\g=\g_1\oplus\g_2$ and $[\g_1,\g_2]=0$.
Write $X=X_1+X_2$, where $X_i\in\g_i$, and define
\begin{align}
a_t^{(1)}=\exp(tX_1),\quad
a_t^{(2)}=\exp(tX_2).
\end{align}
Since $[X_1,X_2]=0$, we obtain
\begin{align}
a_t=\exp(tX)
=\exp(tX_1)\exp(tX_2)
=a_t^{(1)}a_t^{(2)}.
\end{align} 
Since $H_1$ is active, the hyperbolic Jordan component
$X_{1,h}$ of $X_1$ is nonzero.
Let $d_{H_1}$ denote the distance induced by a fixed
left-invariant Riemannian metric on $H_1$.
Applying the argument proving \eqref{eq:homogeneous-escape}
to $X_1\in\g_1$ and $a_t^{(1)}=\exp(tX_1)$ gives
\begin{align}
d_{H_1}(e,a_t^{(1)})\geq c|t|,
\quad t\in\R,
\end{align}
for some constant $c>0$. 
Let $K_1$ be a maximal compact subgroup of $H_1$.
Equip $\Lie(K_1)$ with an inner product preserved by
$\Ad(k)$ for every $k\in K_1$, and choose an orthonormal
basis $Z_1,\ldots,Z_{\dim K_1}$ with respect to this inner product. 
For a nonnegative integer $j$ and
$v\in C^\infty(M,\mathbb C)$, set
\begin{align}
\mathcal S_j(v)^2
=\sum_{\ell=0}^j
\sum_{i_1,\ldots,i_\ell=1}^{\dim K_1}
\|Z_{i_1}\cdots Z_{i_\ell}v\|_{L^2(m)}^2,
\end{align}
where the term with $\ell=0$ is $\|v\|_{L^2(m)}^2$.
Define
\begin{align}
\Upsilon_1=I-\sum_{i=1}^{\dim K_1}Z_i^2.
\end{align} 
Let $\rho_1$ denote the unitary representation of $H_1$
on $L^2_0(m)$ given by
\begin{align}
\rho_1(g)v=R_gv, \quad g\in H_1,\quad v\in L^2_0(m).
\end{align}
This representation has spectral gap by Lemma \ref{lem:active-factors}.

We apply the theorem in
\cite[Section 3.4, equation (3.2)]{KM99}
to the singleton family $\Pi=\{\rho_1\}$.
In that theorem, the ambient group $G$ and its maximal
compact subgroup $K$ correspond here to $H_1$ and $K_1$,
respectively, and the representation space is $L^2_0(m)$.
The orthonormal basis used there is our basis $(Z_i)$,
so its differential operator $\Upsilon$ is precisely
$\Upsilon_1$.
We take its group element $g$ to be $a_t^{(1)}$
and its smooth vectors to be
$v,w\in C^\infty(M,\mathbb C)$ with $m(v)=m(w)=0$.
Since $H_1$ is simple, the spectral gap hypothesis
of that theorem is exactly the one supplied by Lemma \ref{lem:active-factors}.
Thus, there exist an integer $l\geq1$ and constants $C,c>0$ such that
\begin{align}
|\langle R_{a_t^{(1)}}v,w\rangle_m|
\leq Ce^{-c|t|}
\|\Upsilon_1^l v\|_{L^2(m)}
\|\Upsilon_1^l w\|_{L^2(m)},
\quad t\in\R.
\end{align}
To compare these norms with $\mathcal S_j$, we expand
\begin{align}
\Upsilon_1^l
=\left( I-\sum_{i=1}^{\dim K_1}Z_i^2 \right)^l
=\sum_{p=0}^l(-1)^p\binom lp
\sum_{i_1,\ldots,i_p=1}^{\dim K_1}
Z_{i_1}^2\cdots Z_{i_p}^2,
\end{align}
where the term with $p=0$ is the identity operator.
Every summand is a product of at most $2l$ of the fields
$Z_i$. The triangle inequality and Cauchy--Schwarz therefore give
\begin{align}
\|\Upsilon_1^l v\|_{L^2(m)}
\leq C_l\mathcal S_{2l}(v).
\end{align}
Consequently, taking $j=2l$, 
for $v,w\in C^{\infty}(M,\mathbb{C})$ with $m(v)=m(w)=0$, we have 
\begin{align}\label{subsec:homogeneous-variance-(1)}
|\langle R_{a_t^{(1)}}v,w\rangle_m|
\leq C_j e^{-c|t|}\mathcal S_j(v)\mathcal S_j(w), \quad t\in\R.
\end{align}

Since $K_1\subseteq H_1$, we have $\Lie(K_1)\subseteq\Lie(H_1)=\g_1$.
By Lemma \ref{lem:active-factors}, $\mathfrak h$ is the
direct sum of the simple ideals corresponding to active factors.
Since $H_1$ is active, $\g_1\subseteq\mathfrak h$. 
Let $\Phi_\nu(y,h)=x_\nu yh$ be the product charts used in
\eqref{eq:leaf-sobolev-norm}, and write
\begin{align}
v_\nu=(\chi_\nu v)\circ\Phi_\nu.
\end{align}
Since $Z_i\in\mathfrak h$, right translation by
$\exp(sZ_i)$ acts in the product chart by
\begin{align}
\Phi_\nu(y,h)\exp(sZ_i)
=x_\nu yh\exp(sZ_i)
=\Phi_\nu(y,h\exp(sZ_i))
\end{align}
for sufficiently small $s$.
Thus, the transverse coordinate $y$ remains fixed,
and only the $H$-coordinate changes.
Writing this curve in the fixed exponential coordinates
on $H$, we obtain, for every $u\in C^\infty(M,\mathbb C)$,
\begin{align}
(Z_i u)(\Phi_\nu(y,h))
=\left.\frac{\rd}{\rd s}\right|_{s=0}(u\circ\Phi_\nu)(y,h\exp(sZ_i))
=\sum_{a=1}^{\dim H} b_{i,a}^{(\nu)}(h)
\frac{\partial}{\partial h_a}(u\circ\Phi_\nu)(y,h).
\end{align}
Here $b_{i,a}^{(\nu)}(h)$ are the components, 
in the chosen coordinates on $H$, 
of the derivative at $s=0$ of the curve $s\mapsto h\exp(sZ_i)$. 
These coefficients are smooth and independent of $y$. 

The coefficients are smooth, with uniformly bounded
derivatives of each fixed order on the cutoff supports.
By repeated application of the product rule,
every product $D=Z_{i_1}\cdots Z_{i_\ell}$ with
$0\leq\ell\leq j$ is therefore a differential operator
of order at most $j$ in the $h$-variables.
Since $D$ involves only $h$-derivatives of order at most $j$,
and both its coefficients and the coordinate density of $m$
are bounded on the cutoff support, we obtain
\begin{align}
\|D(\chi_\nu v)\|_{L^2(m)}^2
\leq C_j\sum_{|\beta|\leq j}
\int\!\!\int |\partial_h^\beta v_\nu(y,h)|^2\,\rd h\,\rd y
\leq C_j\int \|v_\nu(y,\cdot)\|_{H_h^j}^2\,\rd y.
\end{align}
Here $\beta$ ranges over multi-indices in the $h$-variables, 
and $D=I$ when $\ell=0$. 

Since $v=\sum_\nu\chi_\nu v$, we have $Dv=\sum_\nu D(\chi_\nu v)$.
Since the partition of unity contains only finitely many
functions, for each product $D$ of order at most $j$, we obtain 
\begin{align}
\|Dv\|_{L^2(m)}^2
=\int\left|\sum_\nu D(\chi_\nu v)\right|^2\,\rd m
\leq C\sum_\nu\|D(\chi_\nu v)\|_{L^2(m)}^2
\leq C_j\sum_\nu\int
\|v_\nu(y,\cdot)\|_{H_h^j}^2\,\rd y.
\end{align}
Here the constant in the first inequality depends only
on the number of functions in the fixed partition of unity.
there exist
$\sum_{\ell=0}^j(\dim K_1)^\ell$
products occurring in the definition of $\mathcal S_j$.
Summing the preceding bound over these products and absorbing
their number into $C_j$, we obtain
\begin{align}\label{subsec:homogeneous-variance-(2)}
\mathcal S_j(v)^2
=\sum_{\ell=0}^j \sum_{i_1,\ldots,i_\ell=1}^{\dim K_1}
\|Z_{i_1}\cdots Z_{i_\ell}v\|_{L^2(m)}^2
\leq C_j\sum_\nu\int \|v_\nu(y,\cdot)\|_{H_h^j}^2\,\rd y
=C_j\|v\|_{H_H^j}^2. 
\end{align}
Taking square roots and setting $r_1=j=2l\geq1$ gives
\begin{align}
\mathcal S_j(v)\leq C_j\|v\|_{H_H^{r_1}}.
\end{align} 
Let $f,h\in C^\infty(M,\mathbb C)$ satisfy $m(f)=m(h)=0$.
Since $a_t^{(2)}$ commutes with $H_1$, the operator
$R_{a_t^{(2)}}$ commutes with every $Z_i$ and hence with
every product of these fields.
Together with the unitarity of $R_{a_t^{(2)}}$, this gives
\begin{align}
\mathcal S_j(R_{a_t^{(2)}}f)^2
=\sum_{\ell=0}^j \sum_{i_1,\ldots,i_\ell=1}^{\dim K_1}
\|R_{a_t^{(2)}}Z_{i_1}\cdots Z_{i_\ell}f\|_{L^2(m)}^2
=\mathcal S_j(f)^2.
\end{align}
Moreover, $R_{a_t^{(2)}}f$ is smooth and has Haar mean zero.
Using $a_t=a_t^{(1)}a_t^{(2)}$, \eqref{subsec:homogeneous-variance-(1)}, 
and \eqref{subsec:homogeneous-variance-(2)}, we obtain
\begin{align}
|\langle R_{a_t}f,h\rangle_m|
&=|\langle R_{a_t^{(1)}}R_{a_t^{(2)}}f,h\rangle_m|
\leq C_j e^{-c|t|} \mathcal S_j(R_{a_t^{(2)}}f)\mathcal S_j(h)\nonumber\\
&=C_j e^{-c|t|}\mathcal S_j(f)\mathcal S_j(h)
\leq C_j e^{-c|t|} \|f\|_{H_H^{r_1}}\|h\|_{H_H^{r_1}},
\quad t\in\R. \label{eq:longmix-integer}
\end{align}
Let $f,h\in H_H^{r_1}$ satisfy $m(f)=m(h)=0$.
Since smooth functions are dense in $H_H^{r_1}$,
and the mean functional is continuous on this space,
we may subtract the means of smooth approximations to obtain 
$f_n,h_n\in C^\infty(M,\mathbb C)$ such that
\begin{align}
m(f_n)=m(h_n)=0,\quad 
\|f_n-f\|_{H_H^{r_1}}+\|h_n-h\|_{H_H^{r_1}} \to 0.
\end{align}
The continuous inclusion $H_H^{r_1}\hookrightarrow L^2(m)$
and the unitarity of $R_{a_t}$ imply, for each fixed $t\in\R$,
\begin{align}
|\langle R_{a_t}f_n,h_n\rangle_m -\langle R_{a_t}f,h\rangle_m|
\leq \|f_n-f\|_{L^2(m)}\|h_n\|_{L^2(m)}+\|f\|_{L^2(m)}\|h_n-h\|_{L^2(m)}
\to 0.
\end{align}
Applying \eqref{eq:longmix-integer} to $f_n,h_n$
and passing to the limit proves the same estimate
for all centered $f,h\in H_H^{r_1}$, with the same constants.

Recall that $\Pi f=m(f)\one$.
The projection $I-\Pi$ is bounded on $H_H^{r_1}$
and is an orthogonal projection on $L^2(m)$.
Using the dual definition of $H_H^{-r_1}$,
\eqref{eq:longmix-integer} gives
\begin{align}
\|R_{a_t}(I-\Pi)\|_{H_H^{r_1}\to H_H^{-r_1}}
\leq Ce^{-c|t|},
\quad
\|R_{a_t}(I-\Pi)\|_{L^2(m)\to L^2(m)}
\leq1.
\end{align}
For $0<q<r_1$, interpolate these two bounds using
\eqref{eq:leaf-interpolation} and
$H_H^0=L^2(m)$ with equivalent norms.
With $\theta=q/r_1$, this yields
\begin{align}
\|R_{a_t}(I-\Pi)\|_{H_H^q\to H_H^{-q}}
\leq C_qe^{-c\theta|t|}.
\end{align}
Pairing with $h\in H_H^q$ proves \eqref{longmix}
in this range.
For $q\ge r_1$, the inclusion
$H_H^q\hookrightarrow H_H^{r_1}$ follows directly
from the local Fourier norms, so
\eqref{eq:longmix-integer} again gives \eqref{longmix}.
\end{proof}

The estimate used here is the representation-theoretic
statement in \cite[Section 3.4]{KM99}.
The erratum \cite{KM99err} corrects the approximation
statement in \cite[Lemma 4.2]{KM99}; it does not
alter this matrix coefficient estimate.

\section{The time change and its horospherical averages}\label{sec:cocycles} 

We compare the evolution generated by $X/\tau$ on $L^2(\mu)$
with a weighted homogeneous evolution on $L^2(m)$.
The variance criterion and the smooth conjugacy lemma identify
the speeds that are smoothly cohomologous to a constant.
We then define the stable and unstable cocycles and the weighted
averages, and record their covariance with the weighted evolution.

\subsection{The two evolutions}\label{sec:physical}
Under Hypothesis \ref{hyp:setup}, 
the operators $V_t f=f\circ\phi_t$ form a strongly continuous unitary group on $L^2(\mu)$. 
Its skew-adjoint generator $Y$ acts on smooth functions as $\tau^{-1}X$.
For $\Re z>0$ and $f\in L^2(\mu)$, unitarity implies that
\[
u:=\int_0^\infty e^{-zt}V_t f\,\rd t
\]
converges in $L^2(\mu)$ and satisfies $\|u\|_{L^2(\mu)}\le(\Re z)^{-1}\|f\|_{L^2(\mu)}$.
Then, 
\[
\frac{V_hu-u}{h}
=\frac{e^{zh}-1}{h}u
-\frac{e^{zh}}{h}\int_0^h e^{-zt}V_t f\,\rd t
\to zu-f 
\quad \text{ in } \, L^2(\mu) \, \text{ as }  h\to0. 
\]
Thus, $u\in\Dom Y$ and $(z-Y)u=f$. 
Since $Y^*=-Y$, we have $\Re\langle Yv,v\rangle=0$ for every $v\in\Dom Y$.
Thus, if $(z-Y)v=0$, then
\[
0=\Re\langle(z-Y)v,v\rangle=(\Re z)\|v\|_{L^2(\mu)}^2.
\]
Since $\Re z>0$, this implies $v=0$. Therefore, $z-Y$ is injective. 
Since $f\in L^2(\mu)$ was arbitrary, 
the identity $(z-Y)u=f$ shows that $z-Y$ is surjective.
Thus, $z-Y:\Dom Y\to L^2(\mu)$ is bijective.
Its inverse $R(z)=(z-Y)^{-1}$ therefore satisfies
\[
R(z)f=u=\int_0^\infty e^{-zt}V_tf\,\rd t, \quad f\in L^2(\mu).
\]
By unitarity of $V_t$ and the triangle inequality,
\begin{align}
\|R(z)f\|_{L^2(\mu)}
\leq \int_0^\infty e^{-(\Re z)t}\|V_tf\|_{L^2(\mu)}\,\rd t
=\|f\|_{L^2(\mu)} \int_0^\infty e^{-(\Re z)t}\,\rd t
=\frac{1}{\Re z}\|f\|_{L^2(\mu)}.
\end{align}
Thus, $R(z)$ is bounded and
\[
\|R(z)\|_{L^2(\mu)\to L^2(\mu)}\leq(\Re z)^{-1}, \quad \Re z>0.
\] 
 
We call $R(z)$ the \textbf{physical resolvent}
of the time-changed flow and $R(z)P_\mu$ its
\textbf{centered physical resolvent},
where $P_\mu f=f-\mu(f)\one$ denotes the orthogonal
projection onto the $\mu$-centered functions. 
In contrast, $\Pi f=m(f)\one$ denotes averaging with respect to 
the homogeneous probability measure $m$. We write $B=2+|\Im z|$.

For $t\in\R$, we define the {\bf weighted evolution} on $L^2(m)$ by
\begin{align}\label{mix:eq:weighted-evolution}
 E_z(t)h=e^{-z\Theta_t} R_{a_t}h,\quad Q_z=X-z\tau .
\end{align}
The additive identity for $\Theta$ in \eqref{eq:time-change} 
gives the group law $E_z(t+u)=E_z(t)E_z(u)$, with generator $Q_z$ on $\Dom X$. 
For fixed $t$, this is a family of bounded operators in $z$, 
since $\Theta_t$ is a bounded multiplier operator. 
For $t\ge0$, the $L^2(m)$ operator norm of $E_z(t)$ is 
at most $e^{-(\Re z)\tau_{\min}t}$ if $\Re z\ge0$ 
and at most $e^{|\Re z|\tau_{\max}t}$ otherwise. 
For smooth $f$, substitute $s=\Theta_t(x)$ in the Laplace integral for
$R(z)$ to obtain
\begin{align}\label{loc:eq:ana-physical-resolvent}
 R(z)f=\int_0^\infty E_z(t)(\tau f)\,\rd t,\quad \Re z>0.
\end{align}
The preceding bound and equivalence of $L^2(m)$ and $L^2(\mu)$ extend this identity to all $f\in
L^2(\mu)$. 
For $D>0$, the substitution $t=D+s$ and the group law
in \eqref{mix:eq:weighted-evolution} give
\begin{align}
\int_D^\infty E_z(t)(\tau f)\,\rd t
=\int_0^\infty E_z(D+s)(\tau f)\,\rd s
=\int_0^\infty E_z(D)E_z(s)(\tau f)\,\rd s
=E_z(D)R(z)f.
\end{align}
Splitting that integral at $D$ therefore gives
\begin{align}\label{eq:finite-time-resolvent}
R(z)f=\int_0^D E_z(t)(\tau f)\,\rd t+E_z(D)R(z)f.
\end{align}
For $u=R(z)f$, subtract $u$ from \eqref{eq:finite-time-resolvent}, divide by $D$, and let $D\to 0$.
Strong continuity of $t\mapsto E_z(t)(\tau f)$ at $t=0$ gives 
$(E_z(D)u-u)/D\to-\tau f$ in $L^2(m)$. 
Thus, we obtain 
$$
u\in\Dom Q_z=\Dom X \quad \text{ and }\quad Q_z u=-\tau f. 
$$
Since $\mu$ is invariant under $\phi_t$, we have
\[
\mu(V_tf)=\int_M f\circ\phi_t\,\rd\mu=\mu(f).
\]
Applying $\mu$ to the Laplace integral for $u=R(z)f$ gives
\begin{align}
\mu(u)
=\int_0^\infty e^{-zt}\mu(V_tf)\,\rd t
=\mu(f)\int_0^\infty e^{-zt}\,\rd t
=z^{-1}\mu(f).
\end{align}

\subsection{Variance and cohomological equations}
\label{subsec:variance-cohomology}

We work under Hypothesis \ref{hyp:setup}(i)--(ii),
unless a statement specifies different assumptions. 

For $f\in C^\infty(M,\mathbb C)$ with $m(f)=0$,
define the distribution $D_f^X$ by
\begin{align}\label{eq:correlation-distribution}
\langle D_f^X,k\rangle
=\int_{\R}\int_M(R_{a_t}f)(x)k(x)\,\rd m(x)\,\rd t,
\quad k\in C^\infty(M,\mathbb C).
\end{align}
This is a bilinear distributional pairing, distinct
from the sesquilinear inner product $\langle\cdot,\cdot\rangle_m$.
Since $m(R_{a_t}f)=0$, replacing $k$ by $k-m(k)$
does not change \eqref{eq:correlation-distribution}.
Applying \eqref{eq:homogeneous-correlation} gives 
\begin{align}
\int_{\R} \left|\int_M(R_{a_t}f)k\,\rd m\right|\,\rd t
\leq C\|f\|_{H^{r_0}(M)}\|k\|_{H^{r_0}(M)}.
\end{align}
Thus, the integral converges absolutely and defines
a distribution.

For every $u\in\R$, Haar invariance and a change
of the time variable give
\begin{align}
\langle D_f^X,R_{a_u}k\rangle
=\int_{\R}\int_M (R_{a_t}f)(R_{a_u}k)\,\rd m\,\rd t
=\int_{\R}\int_M (R_{a_{t-u}}f)k\,\rd m\,\rd t
=\langle D_f^X,k\rangle.
\end{align}
Hence $D_f^X$ is invariant under the homogeneous
flow.
Differentiating this identity at $u=0$ gives
$\langle D_f^X,Xk\rangle=0$, and therefore
$XD_f^X=0$ in the distributional sense.

For centered real functions
$f,h\in C^\infty(M,\R)$, write
\begin{align}\label{eq:variance-definition}
D(f,h):=\langle D_f^X,h\rangle, \quad
\Var_X(f):=D(f,f), \quad
I_Tf:=\int_0^T R_{a_t}f\,\rd t.
\end{align}
For $T>0$, Haar invariance and Fubini's theorem yield
\begin{align}
\frac1T\langle I_Tf,I_Th\rangle_m
&=\frac1T\int_0^T\int_0^T
\langle R_{a_t}f,R_{a_u}h\rangle_m\,\rd u\,\rd t\nonumber \\
&=\int_{-T}^T \left(1-\frac{|t|}{T}\right)
\langle R_{a_t}f,h\rangle_m\,\rd t \to  D(f,h).\label{eq:variance-limit} 
\end{align}
The limit follows by dominated convergence and \eqref{eq:homogeneous-correlation}.

Each form $T^{-1}\langle I_Tf,I_Th\rangle_m$
is symmetric and positive semidefinite on real functions. 
For smooth real-valued $f,h$ with $m(f)=m(h)=0$,
the preceding limit formula gives
\begin{align}
D(f,h)=D(h,f),\quad
D(f,f)=\lim_{T\to\infty}
\frac{1}{T}\|I_Tf\|_{L^2(m)}^2\geq0.
\end{align}
Thus, the bilinear form $(f,h)\mapsto D(f,h)$
is symmetric and positive semidefinite.
Applying the Cauchy--Schwarz inequality and then passing to the limit,
we obtain
\begin{align}
|D(f,h)|^2
&=\lim_{T\to\infty} \left|\frac{1}{T}\langle I_Tf,I_Th\rangle_m\right|^2\nonumber\\
&\leq\lim_{T\to\infty} \left(\frac{1}{T}\|I_Tf\|_{L^2(m)}^2\right)
\left(\frac{1}{T}\|I_Th\|_{L^2(m)}^2\right)
=D(f,f)D(h,h). \label{eq:variance-cs}
\end{align}  
If $\Var_X(f)=0$, then $\langle D_f^X,h\rangle=0$ 
for every centered smooth real $h$.
The distribution also vanishes on constants, so it
vanishes on all smooth real functions and hence,
by complex linearity, on all smooth complex functions.
Conversely, testing $D_f^X=0$ against $f$ gives
$\Var_X(f)=0$.
Thus, for every centered $f\in C^\infty(M,\R)$,
\begin{align}\label{eq:variance-distribution}
\Var_X(f)=0
\quad\Longleftrightarrow\quad
D_f^X=0.
\end{align}
In particular, \eqref{eq:variance-limit} identifies
$\Var_X(f)$ with the asymptotic variance of the
ergodic integrals, without requiring a limit theorem.

\begin{lemma}[Cohomologous positive speeds]
\label{lem:speedconj}
Let $M=\Gamma\backslash G$ be a compact lattice
quotient of a connected Lie group, and let $m$
be its normalized right-invariant measure.
Let $a_t=\exp(tX)$, with $X$ also denoting the
generator of right translation.
Suppose that $\tau,\tau_0\in C^\infty(M,(0,\infty))$
and $\tau-\tau_0=Xh$ for some $h\in C^\infty(M,\R)$.
Then, the flows generated by $X/\tau$ and
$X/\tau_0$ are smoothly conjugate.
The conjugacy sends $\tau\,\rd m/m(\tau)$ to $\tau_0\,\rd m/m(\tau_0)$.
Consequently, an exponential mixing estimate of
the form \eqref{mix} transfers in either direction. 

Moreover, for any $a,b\in\R$, a holomorphic or
meromorphic continuation of the resolvent of either
generator as an operator from $H^a(M)$ to $H^b(M)$
induces such a continuation for the other generator on the same domain.
Polynomial bounds transfer without changing their growth exponent. 
\end{lemma}

\begin{proof}
For each $x\in M$, the function
$r\mapsto\int_0^r\tau_0(xa_t)\,\rd t$
is strictly increasing, has derivative at least
$\min_M\tau_0>0$, and tends to $\pm\infty$
as $r\to\pm\infty$.
Therefore there exists a unique $s(x)\in\R$ satisfying
\begin{align}\label{eq:conjugacy-displacement}
\int_0^{s(x)}\tau_0(xa_t)\,\rd t=h(x).
\end{align}
The implicit function theorem gives $s\in C^\infty(M,\R)$.
At the point $xa_v$, equation
\eqref{eq:conjugacy-displacement} becomes
\begin{align}
\int_v^{v+s(xa_v)}\tau_0(xa_t)\,\rd t=h(xa_v).
\end{align}
Define $F(x):=xa_{s(x)}$. Differentiating at $v=0$ gives
\begin{align}
\tau_0(F(x))(1+Xs(x))-\tau_0(x)
=Xh(x)=\tau(x)-\tau_0(x).
\end{align}
Consequently,
\begin{align}\label{eq:conjugacy-jacobian}
1+Xs(x)=\frac{\tau(x)}{\tau_0(F(x))}>0,
\quad
DF_xX_x=(1+Xs(x))X_{F(x)}.
\end{align}
In particular,
\begin{align}
DF_x\left(\frac{X_x}{\tau(x)}\right)
=\frac{X_{F(x)}}{\tau_0(F(x))}.
\end{align}

We next verify that $F$ is a diffeomorphism. 
Recall that $a_t=\exp(tX)$, so the curve $t\mapsto ya_t$
is the flow curve of $X$ through $y$.
Fix $x\in M$ and let
\begin{align}
r_x(y)=ya_{s(x)},\quad y\in M,
\end{align}
where $s(x)$ is held fixed as $y$ varies.
Thus $r_x(x)=F(x)$, and
$(Dr_x)_x:T_xM\to T_{F(x)}M$ is a linear isomorphism.
Since $F(x)=xa_{s(x)}$, the chain rule gives
\begin{align}
DF_x(v)=(Dr_x)_x(v)+ds_x(v)X_{F(x)},
\quad v\in T_xM.
\end{align}
Moreover, since $a_r$ and $a_{s(x)}$ belong to the same
one-parameter subgroup,
\begin{align}
(Dr_x)_x(X_x)
=\left.\frac{\rd}{\rd r}\right|_{r=0}xa_r a_{s(x)}
=\left.\frac{\rd}{\rd r}\right|_{r=0}F(x)a_r
=X_{F(x)}.
\end{align}
Applying the inverse linear map
$((Dr_x)_x)^{-1}:T_{F(x)}M\to T_xM$ therefore gives
\begin{align}
((Dr_x)_x)^{-1}DF_x(v)=v+ds_x(v)X_x.
\end{align}
Consequently,
\begin{align}
((Dr_x)_x)^{-1}\circ DF_x=I+ds_x\otimes X_x,
\end{align}
where $I$ is the identity on $T_xM$ and 
$(ds_x\otimes X_x)(v)=ds_x(v)X_x$ for every $v\in T_xM$.
The determinant identity
$\det(I+\alpha\otimes u)=1+\alpha(u)$,
together with \eqref{eq:conjugacy-jacobian}, gives
\begin{align}
\det(I+ds_x\otimes X_x)
=1+ds_x(X_x)=1+Xs(x)
=\frac{\tau(x)}{\tau_0(F(x))}>0.
\end{align}
It follows that $DF_x$ is invertible at every point.
Each $r_x$ preserves orientation, since it is a fixed-time
map of the flow generated by $X$.
Thus, $F$ is an orientation-preserving local diffeomorphism.

Each fixed right translation $r_x$ preserves $m$.
Hence, the Jacobian of $F$ with respect to $m$ equals
the positive determinant computed above, namely $1+Xs$.
Using \eqref{eq:conjugacy-jacobian}, we obtain
\begin{align}\label{eq:conjugacy-measure}
F^*(\tau_0\,\rd m)
=(\tau_0\circ F)(1+Xs)\,\rd m
=\tau\,\rd m.
\end{align}

The maps $x\mapsto xa_{v s(x)}$, $0\leq v\leq1$,
give a smooth homotopy from the identity to $F$.
By the homotopy invariance of degree
\cite[Corollary 8.2.15]{KH95}, the degree of $F$ satisfies 
\begin{align}
\deg F=\deg(\operatorname{id}_M)=1.
\end{align}
Since $F$ is an orientation-preserving covering,
its degree equals the number of sheets of the covering;
see \cite[Definitions 8.2.7 and 8.2.11]{KH95}.
The covering therefore has exactly one sheet,
and hence $F$ is a diffeomorphism. 
Since Haar invariance gives $m(Xh)=0$, 
integrating $\tau-\tau_0=Xh$ yields
\begin{align}
m(\tau)=m(\tau_0).
\end{align} 
Combining this with \eqref{eq:conjugacy-measure}, 
we conclude that $F$ sends $\tau\,\rd m$ to $\tau_0\,\rd m$. 

Let $\phi_t^\tau$ and $\phi_t^{\tau_0}$ denote the flows
generated by $X/\tau$ and $X/\tau_0$, respectively.
Fix $x\in M$ and set $\gamma(t)=F(\phi_t^\tau(x))$.
By the chain rule and \eqref{eq:conjugacy-jacobian},
\begin{align}
\frac{\rd}{\rd t}\gamma(t)
=DF_{\phi_t^\tau(x)}
\left(\frac{X_{\phi_t^\tau(x)}}{\tau(\phi_t^\tau(x))}\right)
=\frac{X_{\gamma(t)}}{\tau_0(\gamma(t))},
\quad \gamma(0)=F(x).
\end{align}
Thus, $\gamma$ is an integral curve of $X/\tau_0$
starting at $F(x)$.
The curve $t\mapsto\phi_t^{\tau_0}(F(x))$ satisfies
the same differential equation with the same initial value.
Uniqueness of solutions therefore gives
$F(\phi_t^\tau(x))=\phi_t^{\tau_0}(F(x))$.
Since $x$ is arbitrary and both flows are defined for all
$t\in\R$, we conclude that
\begin{align}
F\circ\phi_t^\tau=\phi_t^{\tau_0}\circ F,
\quad t\in\R.
\end{align} 
Correlations consequently transfer by replacing
each observable with its composition with $F^{-1}$.
Composition with a fixed smooth diffeomorphism is
bounded on each fixed-order Sobolev space.
This proves the assertion about \eqref{mix}.

For later use, we write 
\begin{align}
C_Fv=v\circ F,\quad C_F^{-1}v=v\circ F^{-1},\quad 
\rd\mu_\tau=\frac{\tau\,\rd m}{m(\tau)}, \quad
\rd\mu_{\tau_0}=\frac{\tau_0\,\rd m}{m(\tau_0)}.
\end{align}
Since $F$ sends $\mu_\tau$ to $\mu_{\tau_0}$,
$C_F$ is a unitary isomorphism from $L^2(\mu_{\tau_0})$
to $L^2(\mu_\tau)$.

For $\sigma\in\{\tau,\tau_0\}$, let
$V_t^\sigma v=v\circ\phi_t^\sigma$ be the corresponding
Koopman group.
The conjugacy of the flows gives
\begin{align}
V_t^\tau C_Fv
=v\circ F\circ\phi_t^\tau
=v\circ\phi_t^{\tau_0}\circ F
=C_FV_t^{\tau_0}v.
\end{align}
Thus, $V_t^\tau=C_FV_t^{\tau_0}C_F^{-1}$. 
For $\sigma\in\{\tau,\tau_0\}$, let $Y_\sigma$
denote the skew-adjoint generator of $V_t^\sigma$
on $L^2(\mu_\sigma)$.
On smooth functions, it acts as
\begin{align}
Y_\sigma f=\frac{Xf}{\sigma},
\quad f\in C^\infty(M,\mathbb C).
\end{align}
We denote its resolvent by
\begin{align}
R_\sigma(z):=(z-Y_\sigma)^{-1}:
L^2(\mu_\sigma)\to L^2(\mu_\sigma),
\quad \Re z>0.
\end{align}
Thus, $R_\tau(z)$ is the operator denoted by $R(z)$
in Section \ref{sec:physical}.
Applying the Laplace representation established there
to each of the two flows gives
\begin{align}
R_\sigma(z)f
=\int_0^\infty e^{-zt}V_t^\sigma f\,\rd t,
\quad f\in L^2(\mu_\sigma),\quad \Re z>0,
\end{align}
where the integral is taken in $L^2(\mu_\sigma)$. 
These integrals converge in $L^2(\mu_\sigma)$
by the unitarity of $V_t^\sigma$.
Since $C_F$ is bounded, it can be taken outside the integral, giving
\begin{align}\label{eq:conjugacy-resolvent}
R_\tau(z)=C_FR_{\tau_0}(z)C_F^{-1}, \quad \Re z>0.
\end{align}

We next explain the action of these composition operators
on Sobolev spaces of negative order.
Let $J_{F^{-1}}$ be the smooth positive function defined by
\begin{align}
(F^{-1})^*(\rd m)=J_{F^{-1}}\,\rd m.
\end{align}
For $u,v\in C^\infty(M,\mathbb C)$, the change of
variables $y=F(x)$ gives
\begin{align}\label{eq:conjugacy-pairing}
\langle v,C_Fu\rangle_m
&=\int_M\overline{v(x)}u(F(x))\,\rd m(x) \nonumber\\
&=\int_M J_{F^{-1}}(y)\overline{v(F^{-1}(y))}u(y)\,\rd m(y)
=\left\langle J_{F^{-1}}(v\circ F^{-1}),u \right\rangle_m.
\end{align}
For $r>0$ and $u\in H^{-r}(M)$,
identity \eqref{eq:conjugacy-pairing}, interpreted
by duality against $v\in H^r(M)$, defines
$C_Fu\in H^{-r}(M)$.
Indeed, for every $v\in H^r(M)$, we have 
\begin{align}
|\langle v,C_Fu\rangle_m|
\leq \|J_{F^{-1}}(v\circ F^{-1})\|_{H^r(M)} \|u\|_{H^{-r}(M)}
\leq C_{F,r}\|v\|_{H^r(M)}\|u\|_{H^{-r}(M)}. 
\end{align} 
Taking the supremum over $\|v\|_{H^r(M)}\leq1$ gives
\begin{align}
\|C_Fu\|_{H^{-r}(M)}
\leq C_{F,r}\|u\|_{H^{-r}(M)}.
\end{align}
The same argument with $F^{-1}$ in place of $F$
applies to $C_F^{-1}$.
Thus, $C_F$ is a bounded isomorphism on $H^a(M)$
for every $a\in\R$.

Now suppose that $R_{\tau_0}(z)$ admits a holomorphic
or meromorphic continuation to a domain $\Omega$
as an operator from $H^a(M)$ to $H^b(M)$.
Since $C_F$ and $C_F^{-1}$ are bounded on these spaces
and independent of $z$, the right-hand side of
\eqref{eq:conjugacy-resolvent} defines a continuation
of $R_\tau(z)$ with the same property.
At every point where the continued family is holomorphic,
\begin{align}
\|R_\tau(z)\|_{H^a(M)\to H^b(M)}
&\leq
\|C_F\|_{H^b(M)\to H^b(M)}
\|R_{\tau_0}(z)\|_{H^a(M)\to H^b(M)}
\|C_F^{-1}\|_{H^a(M)\to H^a(M)}\\
&\leq C_{F,a,b}
\|R_{\tau_0}(z)\|_{H^a(M)\to H^b(M)}.
\end{align}
Since the constant is independent of $z$, any polynomial
bound for $R_{\tau_0}(z)$ yields a polynomial bound for
$R_\tau(z)$ with the same growth exponent.
Applying the same argument with $F^{-1}$ in place of $F$
proves the converse.
This proves the assertion about the resolvent
continuations and their polynomial bounds,
and completes the proof. 
\end{proof}

\begin{lemma}[Zero variance and the smooth cohomological equation]
\label{zero}
Assume Hypothesis \ref{hyp:setup}(i)--(ii).
Let $f\in C^\infty(M,\R)$ satisfy $m(f)=0$,
and let $\Var_X(f)$ be defined by
\eqref{eq:variance-definition}.
Then
\begin{align}
\Var_X(f)=0 \quad\Longleftrightarrow\quad
f=Xh \ \text{for some }h\in C^\infty(M,\R).
\end{align}
In particular, if
$\tau\in C^\infty(M,(0,\infty))$ satisfies
$\Var_X(\tau-m(\tau))=0$, then the flow generated
by $X/\tau$ is smoothly conjugate to
$x\mapsto xa_{t/m(\tau)}$ and satisfies
\eqref{mix}.
\end{lemma}

\begin{proof}
We first assume that $f=Xh$ for some  $h\in C^\infty(M,\R)$. 

Recall from \eqref{eq:variance-definition} that
$I_Tf=\int_0^T R_{a_t}f\,\rd t$. Then, we obtain 
\begin{align}
I_Tf=R_{a_T}h-h,
\quad
\|I_Tf\|_2\leq2\|h\|_2.
\end{align}
Equation \eqref{eq:variance-limit}, with $h=f$
there, gives
\begin{align}
\Var_X(f)
=\lim_{T\to\infty}\frac1T\|I_Tf\|_2^2=0.
\end{align}

Next, we assume $\Var_X(f)=0$. 
We will use the spectral theorem to construct an $L^2(m)$
solution of $Xh=f$ and then prove its smoothness.

The strongly continuous unitary group
$(R_{a_t})_{t\in\R}$ has skew-adjoint generator $X$.
Thus $A:=-iX$ is self-adjoint and $R_{a_t}=e^{itA}$. 
Let $E_A$ be the projection-valued measure of $A$
given by the spectral theorem; see \cite[Theorem VIII.6]{RS72}. 
For every Borel set $B\subseteq\R$, we define
\begin{align}
\nu_f(B)
:=\langle f,E_A(B)f\rangle_m
=\|E_A(B)f\|_{L^2(m)}^2.
\end{align}
This is the scalar spectral measure of $A$
associated with $f$.
It is a finite positive Borel measure on $\R$, 
with  $\nu_f(\R)=\|f\|_{L^2(m)}^2$. 
The spectral functional calculus gives
\begin{align}
\langle f,R_{a_t}f\rangle_m
=\langle f,e^{itA}f\rangle_m
=\int_{\R}e^{it\xi}\,\rd\nu_f(\xi), \quad t\in\R.
\end{align}
By \eqref{eq:homogeneous-correlation}, the function
$t\mapsto\langle f,R_{a_t}f\rangle_m$ belongs to
$L^1(\R)$.
Fourier inversion for finite measures therefore
implies that $\nu_f$ is absolutely continuous
with respect to Lebesgue measure, with continuous
density
\begin{align}\label{eq:variance-spectral-density}
w(\xi)
=\frac1{2\pi}\int_{\R}
e^{-it\xi}\langle f,R_{a_t}f\rangle_m\,\rd t.
\end{align}
Thus, we have $\rd\nu_f(\xi)=w(\xi)\,\rd\xi$, $w(\xi) \geq0$ for $\xi\in\R$ and
\begin{align}
\int_{\R}w(\xi)\,\rd\xi =\nu_f(\R)=\|f\|_{L^2(m)}^2,\quad 
\langle f,R_{a_t}f\rangle_m =\int_{\R}e^{it\xi}w(\xi)\,\rd\xi,
\quad t\in\R. 
\end{align} 
The exponential bound
\eqref{eq:homogeneous-correlation} also gives
\begin{align}
\int_{\R}(1+|t|^2)
|\langle f,R_{a_t}f\rangle_m|\,\rd t<\infty.
\end{align}
Thus, differentiation under the integral in
\eqref{eq:variance-spectral-density} shows that $w\in C^2(\R)$. 

Since $f$ is real, evaluating \eqref{eq:variance-spectral-density} at
$\xi=0$ and using \eqref{eq:variance-definition}
and the assumption $\Var_X(f)=0$, we obtain
\begin{align}
2\pi w(0)
=\int_{\R}\langle f,R_{a_t}f\rangle_m\,\rd t 
=\int_{\R}\int_M f(x)f(xa_t)\,\rd m(x)\,\rd t
=\Var_X(f)=0.
\end{align}
Nonnegativity makes $0$ a minimum of $w$,
so $w'(0)=0$.
Taylor's theorem gives $w(\xi)=O(\xi^2)$ near zero.
Consequently,
\begin{align}
\int_{\R\setminus\{0\}}\frac{w(\xi)}{\xi^2}\,\rd\xi
=\int_{0<|\xi|\leq1} \frac{w(\xi)}{\xi^2}\,\rd\xi
+\int_{|\xi|>1}\frac{w(\xi)}{\xi^2}\,\rd\xi
<\infty.
\end{align}

Let $\displaystyle  
\mathcal H_f:=\overline{\operatorname{span}
\{R_{a_t}f:t\in\R\}}^{\,L^2(m)}$
be the cyclic subspace generated by $f$.
The spectral theorem gives a unitary map
$\mathcal U:\mathcal H_f\to L^2(\nu_f)$ such that
\begin{align}
\mathcal Uf=1,\quad 
\mathcal U(R_{a_t}u)(\xi)=e^{it\xi}(\mathcal Uu)(\xi),
\quad u\in\mathcal H_f.
\end{align}
For $u\in\mathcal H_f\cap\Dom X$, the definition
of the generator gives
\begin{align}
\frac{R_{a_t}u-u}{t}\to Xu
\quad\text{in }L^2(m)
\end{align}
as $t\to0$.
Since $\mathcal U$ is unitary, applying $\mathcal U$ yields
\begin{align}
\mathcal U\left(\frac{R_{a_t}u-u}{t}\right)(\xi)
=\frac{e^{it\xi}-1}{t}(\mathcal Uu)(\xi)
\to\mathcal U(Xu)(\xi)
\end{align}
in $L^2(\nu_f)$.
The domain condition $\xi\mapsto\xi(\mathcal Uu)(\xi)\in L^2(\nu_f)$
allows us to apply the dominated convergence theorem, giving
\begin{align}
\frac{e^{it\xi}-1}{t}(\mathcal Uu)(\xi)
\to i\xi(\mathcal Uu)(\xi)
\quad\text{in }L^2(\nu_f).
\end{align}
Uniqueness of the limit implies
\begin{align}
\mathcal U(Xu)(\xi)=i\xi(\mathcal Uu)(\xi)
\quad\text{for }\nu_f\text{-almost every }\xi.
\end{align}

Define the measurable function
\begin{align}
g(\xi):=
\begin{cases}
(i\xi)^{-1},&\xi\ne0,\\
0,&\xi=0.
\end{cases}
\end{align}
Since $\rd\nu_f(\xi)=w(\xi)\,\rd\xi$, the integrability
established above gives
\begin{align}
\|g\|_{L^2(\nu_f)}^2
=\int_{\R\setminus\{0\}}
\frac{w(\xi)}{\xi^2}\,\rd\xi<\infty.
\end{align}
We may therefore define $h:=\mathcal U^{-1}g\in\mathcal H_f$. 
Moreover, absolute continuity of $\nu_f$ gives
$\nu_f(\{0\})=0$, so $i\xi g(\xi)=1$ for $\nu_f$-almost every $\xi$. 
The preceding estimate therefore gives
\begin{align}
\int_{\R}|\xi(\mathcal Uh)(\xi)|^2\,\rd\nu_f(\xi)
=\int_{\R}|\xi g(\xi)|^2\,\rd\nu_f(\xi)
=\nu_f(\R)=\|f\|_{L^2(m)}^2<\infty. 
\end{align}
Thus, $\xi\mapsto\xi(\mathcal Uh)(\xi)$ belongs to
$L^2(\nu_f)$, which is precisely the condition
for $h\in\mathcal H_f$ to belong to $\Dom X$. 
Consequently, the formula for $X$ in the spectral
representation gives
\begin{align}
(\mathcal U(Xh))(\xi)
=i\xi(\mathcal Uh)(\xi)
=i\xi g(\xi)
=1
=(\mathcal Uf)(\xi)
\end{align}
for $\nu_f$-almost every $\xi$.
Since $\mathcal U$ is unitary, it follows that
\begin{align}
\|Xh-f\|_{L^2(m)}
=\|\mathcal U(Xh)-\mathcal Uf\|_{L^2(\nu_f)}
=0.
\end{align}
This implies that $Xh=f$ in $L^2(m)$. 

Right translations commute with taking real parts.
Taking real parts in the $L^2(m)$ limit defining $Xh$
therefore shows that $\Re h\in\Dom X$ and
\begin{align}
X(\Re h)=\Re(Xh)=f.
\end{align}
Replacing $h$ by $\Re h$, we may assume that $h$ is real.
For each fixed $t\in\R$, the group law and $Xh=f$ give
\begin{align}
\frac{R_{a_{t+r}}h-R_{a_t}h}{r}
&=R_{a_t}\frac{R_{a_r}h-h}{r}
\to R_{a_t}f
\quad\text{in }L^2(m)
\end{align}
as $r\to0$.
Since $t\mapsto R_{a_t}f$ is continuous in $L^2(m)$,
the fundamental theorem of calculus yields
\begin{align}\label{eq:cohomological-flow-identity}
R_{a_t}h-h=\int_0^t R_{a_v}f\,\rd v,
\quad t\in\R.
\end{align}
The integral is a Bochner integral in $L^2(m)$;
for $t<0$, it denotes
$-\int_t^0 R_{a_v}f\,\rd v$. 

It remains to show that the solution $h\in L^2(m)$
constructed above has a representative in $C^\infty(M,\R)$.
We begin by establishing its regularity in the
stable and unstable directions. 

Fix $n\in N^s$.
Applying $R_n-I$ to \eqref{eq:cohomological-flow-identity}, with $t=T>0$, gives
\begin{align}
(R_n-I)h = (R_n-I)R_{a_T}h-\int_0^T(R_n-I)R_{a_t}f\,\rd t.
\end{align}
The identity $R_{g_1}R_{g_2}=R_{g_1g_2}$ and the
factorization $na_T=a_T(a_{-T}na_T)$ give
\begin{align}
(R_n-I)R_{a_T}h=R_{a_T}(R_{a_{-T}na_T}-I)h.
\end{align}
Since $n\in N^s$, we have $a_{-T}na_T\to e$
as $T\to\infty$.
Strong continuity of the right translation
representation means that, for the fixed
$h\in L^2(m)$, the map $g\mapsto R_gh$ is
continuous with values in $L^2(m)$.
Hence $R_{a_{-T}na_T}h\to h$ in $L^2(m)$.
Using the unitarity of $R_{a_T}$, we derive 
\begin{align}
\|(R_n-I)R_{a_T}h\|_{L^2(m)}
=\|R_{a_T}(R_{a_{-T}na_T}-I)h\|_{L^2(m)}
=\|(R_{a_{-T}na_T}-I)h\|_{L^2(m)} \to 0, \quad T\to\infty. 
\end{align}

Recall from Section \ref{subsec:jordan}
that $X_h$ is the hyperbolic Jordan component of $X$,
that $\lambda$ ranges over the real eigenvalues of $\ad X_h$,
and that $\g_\lambda=\ker(\ad X_h-\lambda I)$. 
Choose $0<\chi<\min_{\lambda\ne0}|\lambda|$.
For $n$ in a fixed compact subset of $N^s$,
\eqref{mix:eq:jordan-bound} shows that for $t\geq 0$, 
\begin{align}
\|(R_n-I)R_{a_t}f\|_\infty
=\|(R_{a_{-t}na_t}-I)f\|_\infty
\leq C\|\log(a_{-t}na_t)\|\|f\|_{C^1(M)}
\leq Ce^{-\chi t}.
\end{align}
The integral thus converges uniformly in $x$,
and passage to the limit gives
\begin{align}\label{transfer}
(R_n-I)h
=-\int_0^\infty(R_n-I)R_{a_t}f\,\rd t,
\quad n\in N^s.
\end{align}
The same argument with $T\to-\infty$ gives
\begin{align}\label{eq:unstable-transfer}
(R_n-I)h
=\int_{-\infty}^0(R_n-I)R_{a_t}f\,\rd t,
\quad n\in N^u.
\end{align}

For $V\in\ns$ or $V\in\nuu$, put
$V_t=\Ad(a_{-t})V$.
The identity $R_{\exp(vV)}R_{a_t}=R_{a_t}R_{\exp(vV_t)}$
shows that the $k$th derivative in $v$ of the
integrand is bounded in supremum norm by
$C_{k,V,f}e^{-k\chi|t|}$
in the corresponding contracting time direction,
uniformly for $v$ in compact intervals.
We may therefore differentiate
\eqref{transfer} and \eqref{eq:unstable-transfer}
under their integrals.
At $v=0$, this gives
\begin{align}\label{eq:cohomological-directional-derivatives}
V^kh=-\int_0^\infty R_{a_t}V_t^kf\,\rd t,\quad V\in\ns,\quad 
V^kh=\int_{-\infty}^0 R_{a_t}V_t^kf\,\rd t,\quad V\in\nuu,
\end{align}
for every integer $k\ge1$. 
At this stage, $h$ is only known to lie in $L^2(m)$, so
$V^k h$ in these identities is understood in the sense of distributions. 
For each fixed $V$ and $k$, the integrals on the right-hand sides, 
truncated to finite time intervals,
are continuous on $M$ and converge uniformly there as the
intervals exhaust the corresponding half-lines. 
Their limits are therefore continuous functions on $M$, 
so each distributional derivative $V^k h$ is represented by the
corresponding improper integral. 

Recall from Lemma \ref{lem:active-factors}
that $H$ is the connected subgroup generated by $N^s$ and $N^u$,
with Lie algebra $\mathfrak h=\Lie(\ns,\nuu)$.
If $H=G$, the complementary Lie algebra is trivial. 
Otherwise, let $P$ be the complementary subgroup
from Lemma \ref{lem:active-factors}, and write
$\mathfrak p=\Lie(P)$.

Fix $Z\in\mathfrak p$ and an integer $k\ge1$. 
Let $J\geq0$ be the fixed integer
in \eqref{mix:eq:jordan-bound}, chosen so that $(\ad X_n)^{J+1}=0$, 
where $X_n$ is the nilpotent Jordan component of $X$. 

To differentiate the integrals in \eqref{transfer}
and \eqref{eq:unstable-transfer} in the direction $Z$,
we first estimate the growth of $\Ad(a_{-t})Z$.
By Lemma \ref{lem:active-factors}, we have
$X_h\in\mathfrak h$ and $[\mathfrak h,\mathfrak p]=0$.
Hence $[X_h,Z]=0$ for every $Z\in\mathfrak p$,
which means that $\mathfrak p\subseteq\g_0$.
Applying \eqref{mix:eq:jordan-bound} with $\lambda=0$
therefore gives
\begin{align}
\|\Ad(a_{-t})Z\|
\leq C_Z(1+|t|)^J,
\quad t\in\R.
\end{align}
Write $Z_t=\Ad(a_{-t})Z$ and
$n_t=a_{-t}na_t$.
Since $P$ commutes with $H$, differentiation of
the smooth integrands gives
\begin{align}
Z^k\bigl((R_n-I)R_{a_t}f\bigr)
=R_{a_t}(R_{n_t}-I)Z_t^kf.
\end{align}
Consequently, in the contracting time direction
for $n\in N^\sigma$, $\sigma\in\{s,u\}$,
\begin{align}\label{eq:cohomological-integrand-bound}
\bigl\|Z^k\bigl((R_n-I)R_{a_t}f\bigr)\bigr\|_\infty
\leq C\|\log n_t\|\|Z_t^kf\|_{C^1(M)}
\leq C_{Z,k,f}(1+|t|)^{kJ}e^{-\chi|t|}.
\end{align}
The bound is integrable and is uniform when $n$
ranges over a fixed compact subset of $N^\sigma$.
It follows from \eqref{transfer} and
\eqref{eq:unstable-transfer} that
$Z^k((R_n-I)h)$ is continuous and uniformly bounded
on such parameter sets.

Let $k_s$ and $k_u$ denote the fixed nonnegative, 
compactly supported probability densities
on $N^s$ and $N^u$, respectively, used in \eqref{eq:active-gap}. 
We use \eqref{eq:active-gap} to recover
$Z^kh$ itself.
For $v\in\R\setminus\{0\}$, set
\begin{align}
w_v
=\left(\frac{R_{\exp(vZ)}-I}{v}\right)^kh.
\end{align}
This is an $L^2(m)$ function with $m(w_v)=0$.
Since $Z$ commutes with $N^s$ and $N^u$, we have 
\begin{align}
(R_n-I)w_v
=\left(\frac{R_{\exp(vZ)}-I}{v}\right)^k
(R_n-I)h.
\end{align}
Repeated application of the fundamental theorem
of calculus along the $Z$-orbits gives
\begin{align}
(R_n-I)w_v
=\int_{[0,1]^k}
R_{\exp(v(\theta_1+\cdots+\theta_k)Z)}
Z^k((R_n-I)h)
\,\rd\theta_1\cdots\rd\theta_k.
\end{align}
Using the integral formula for $(R_n-I)w_v$,
the triangle inequality, and the unitarity of
right translations, we obtain
\begin{align}
\|(R_n-I)w_v\|_{L^2(m)}
&\leq \int_{[0,1]^k} \left\|R_{\exp(v(\theta_1+\cdots+\theta_k)Z)}
Z^k((R_n-I)h)\right\|_{L^2(m)}\,\rd\theta_1\cdots\rd\theta_k\\
&=\|Z^k((R_n-I)h)\|_{L^2(m)}.
\end{align}
Here the equality uses that $[0,1]^k$ has
Lebesgue measure one.
Since $m$ is a probability measure,
\eqref{transfer}, \eqref{eq:unstable-transfer},
and \eqref{eq:cohomological-integrand-bound} give
\begin{align}
\|Z^k((R_n-I)h)\|_{L^2(m)}
\leq \|Z^k((R_n-I)h)\|_\infty 
\leq C_{Z,k,f} \int_0^\infty(1+t)^{kJ}e^{-\chi t}\,\rd t
\leq C_{Z,k,f}.
\end{align}
For $n\in N^u$, the integral estimate follows
by changing variables $t\mapsto-t$ in
\eqref{eq:unstable-transfer}.
These bounds are uniform for $0<|v|\leq1$ and
$n\in\operatorname{supp}k_\sigma$,
$\sigma\in\{s,u\}$, because these supports are compact. 
Since $m(w_v)=0$, applying \eqref{eq:active-gap}
to $w_v$ and using the preceding uniform bound
and the normalization of $k_s$ and $k_u$, we obtain
\begin{align}
\|w_v\|_{L^2(m)}^2
&\leq C_{H,k_s,k_u}\sum_{\sigma=s,u}
\int_{N^\sigma}k_\sigma(n)
\|(R_n-I)w_v\|_{L^2(m)}^2\,\rd n \nonumber\\
&\leq C_{Z,k_s,k_u,k,f}\sum_{\sigma=s,u}
\int_{N^\sigma}k_\sigma(n)\,\rd n
\leq C_{Z,k_s,k_u,k,f},
\quad 0<|v|\leq1.
\end{align} 

For every $\psi\in C^\infty(M,\mathbb C)$,
unitarity also gives
\begin{align}
\langle w_v,\psi\rangle_m
=\left\langle h,
\left(\frac{R_{\exp(-vZ)}-I}{v}\right)^k \psi\right\rangle_m
\to \langle h,(-Z)^k\psi\rangle_m
=\langle Z^kh,\psi\rangle_m.
\end{align}
Thus $w_v\to Z^kh$ distributionally.
The uniform $L^2$ bound and weak compactness show
that $Z^kh\in L^2(m)$.

Choose bases of $\ns$, $\nuu$, and $\mathfrak p$,
omitting the last when $P$ is trivial.
By \eqref{eq:cohomological-directional-derivatives}
and the preceding argument, every pure derivative
of $h$ of positive integer order along each of
these fields belongs to $L^2(m)$. 
Let $V$ be a vector field induced by one of the
chosen basis vectors, and let $a\in C^\infty(M,\R)$.
For every integer $k\geq1$, repeated application
of the product rule expresses $(aV)^kh$ as a finite
sum of smooth coefficients multiplying $V^jh$, $1\leq j\leq k$.
These coefficients are bounded because $M$ is compact,
and each $V^jh$ belongs to $L^2(m)$.
Hence $(aV)^kh\in L^2(m)$. 
Apply \cite[Theorem 2.1]{KS23} to the
one-dimensional distributions spanned by these individual fields.
Their iterated brackets span $\g$ because
$\ns$ and $\nuu$ generate $\mathfrak h$ and
\begin{align}
\mathfrak h\oplus\mathfrak p=\g
\end{align}
by Lemma \ref{lem:active-factors}.
For each bracket length, the span has constant
dimension on $M$: all these fields and their
brackets are induced by fixed elements of $\g$,
and evaluation identifies $\g$ with each tangent
space of $\Gamma\backslash G$. 
These are precisely the bracket-generating and
constant-rank hypotheses of the cited theorem.
It follows that $h\in C^\infty(M,\R)$.

It remains to prove the assertion concerning positive speeds.
Let $\tau\in C^\infty(M,(0,\infty))$ satisfy
$\Var_X(\tau-m(\tau))=0$, and set $f=\tau-m(\tau)$.
Then $m(f)=0$, so the equivalence established above
gives $\tau-m(\tau)=Xh$ for some $h\in C^\infty(M,\R)$.

Since $m(\tau)>0$, Lemma \ref{lem:speedconj},
applied with the constant speed $\tau_0=m(\tau)$,
provides a smooth conjugacy from the flow generated
by $X/\tau$ to the homogeneous flow
\begin{align}
x\mapsto xa_{t/m(\tau)}.
\end{align}
This conjugacy sends the invariant probability
$\tau\,\rd m/m(\tau)$ to $m$.
Applying \eqref{eq:homogeneous-correlation}
with $t$ replaced by $t/m(\tau)$ gives exponential
mixing for this homogeneous flow.
The transfer statement in Lemma \ref{lem:speedconj}
then yields \eqref{mix} for the flow generated by
$X/\tau$.

We have thus proved both the equivalence between
zero variance and the smooth cohomological equation
and its consequence for positive speeds.
This completes the proof. 
\end{proof}

\subsection{Canonical cocycles and weighted averages}
\label{subsec:canonical-cocycles}
\label{subsec:weighted-averages}

Let $\tau\in C^\infty(M,\R)$.
We define the {\bf stable cocycle} $b_n^s:M\to\R$ for $n\in N^s$ 
and the {\bf unstable cocycle} $b_n^u:M\to\R$ for $n\in N^u$ by 
\begin{align}\label{core:eq:stable unstable-cocycle}
 b_n^s(x)=\int_0^\infty \bigl(\tau(g_t(xn))-\tau(g_tx)\bigr)\,\rd t,\quad 
 b_n^u(x)=-\int_{-\infty}^0 \bigl(\tau(g_t(xn))-\tau(g_tx)\bigr)\,\rd t.
\end{align}
These cocycles are continuous-time stable and unstable path functionals. 
For their periodic-cycle interpretation 
and applications to homogeneous time changes, see \cite{KK96,DK05,Dong}.
We use the sign convention in \eqref{core:eq:stable unstable-cocycle} throughout.

\begin{lemma}[Regularity and identities for canonical cocycles]
\label{core:lem:cocycle-regularity}
Let $g_t(x)=x\exp(tX)$ be a partially hyperbolic homogeneous flow on
$\Gamma\backslash G$, where $G$ is a connected semisimple real Lie group
and $\Gamma<G$ is a cocompact lattice, and let
$\tau\in C^\infty(\Gamma\backslash G;\R)$ with $\Theta_t=\int_0^t \tau\circ g_s\,\rd s$
defined for signed $\tau$ as well. 

For $\sigma\in\{s,u\}$ and $n\in N^\sigma$, the integrals in 
\eqref{core:eq:stable unstable-cocycle} converge absolutely. 
There exists $\alpha\in(0,1)$, depending only on the flow,
such that $b_n^\sigma$ depends smoothly on
$n\in N^\sigma$ in the $C^\alpha(M)$ norm.
For every compact set $K\subset N^\sigma$,
the derivatives with respect to $n$ of each fixed order
have uniformly bounded $C^\alpha(M)$ norms for $n\in K$. 
For all $n_1,n_2\in N^\sigma$ and $x\in M$,
\begin{align}\label{core:eq:cocycle-identity}
 b_{n_1n_2}^\sigma(x)=b_{n_1}^\sigma(x)+b_{n_2}^\sigma(xn_1).
\end{align}
For every $t\in\R$, $n\in N^\sigma$, and $x\in M$, one also has
\begin{align}\label{eq:hol-cov}
 b_n^\sigma(x)-b_{a_{-t}na_t}^\sigma(xa_t)
     =\Theta_t(xn)-\Theta_t(x).
\end{align}
\end{lemma}

\begin{proof}
We verify their regularity and
covariance under the right-action convention used here.

Recall that $\lambda$ ranges over the real eigenvalues of $\ad X_h$.
Fix $0<\kappa<\min_{\lambda\ne0}|\lambda|$ and choose constants
$\Lambda,C>0$ such that
\[
\sup_{x\in M}\|D_xg_t\|\leq Ce^{\Lambda|t|},\quad t\in\R,
\]
where $D_xg_t:T_xM\to T_{g_tx}M$ is the differential of $g_t$, with
operator norm taken with respect to a fixed Riemannian metric on $M$.

For $n=\exp V$, write $V_t=\Ad(a_{-t})V$ for the transported parameter.
By \eqref{mix:eq:jordan-bound}, $\|V_t\|\leq Ce^{-\kappa|t|}\|V\|$ in the
contracting time regime ($t\ge0$ for $\sigma=s$, and $t\le0$ for
$\sigma=u$). Set
\[
F_t(y,V_t)=\tau(y\exp V_t)-\tau(y),
\]
so that the integrand is $F_t(g_tx,V_t)$. On each compact $V$-set,
smoothness of $\tau$ and vanishing at $V_t=0$ imply that both
$F_t(y,V_t)$ and its first $y$-derivative are $O(e^{-\kappa|t|})$.
Because $V\mapsto V_t$ is linear, the chain rule transfers the same
bounds to every higher-order $V$-derivative. 

Composing with $g_t$ therefore controls the supremum norm by
$Ce^{-\kappa|t|}$ and the Lipschitz norm by $Ce^{-\kappa|t|}e^{\Lambda|t|}$,
uniformly after any fixed number of $V$-derivatives. Choosing
$\alpha\in(0,1)$ with $\alpha\Lambda<\kappa$, 
the $C^\alpha$ majorant $Ce^{-(\kappa-\alpha\Lambda)|t|}$ is integrable, 
which justifies differentiating in $V$ under the integral 
in the $C^\alpha$ norm.

Adding and subtracting $\tau(g_t(xn_1))$ proves \eqref{core:eq:cocycle-identity}. 
In the second cocycle on the left-hand side of \eqref{eq:hol-cov}, the change of
variables $v\mapsto t+v$ shifts the integration interval by $t$;
subtracting (with the corresponding sign for $\sigma=u$) leaves the
integral of $\tau(g_v(xn))-\tau(g_vx)$ from $0$ to $t$, which is the
right-hand side.
\end{proof}

Haar invariance and the preceding regularity give
\[
 \int_M b_n^\sigma \,\rd m=0,\quad
 \|b_n^\sigma \|_{C^\alpha}\leq C\|\log n\|
 \quad(n\text{ near }e),\quad \sigma\in\{s,u\}.
\]
The first identity follows from Haar invariance at each finite
integration time and dominated convergence. 
For the second estimate, set $V=\log n$.
Since $b_e^\sigma=0$, we have
\[
b_n^\sigma
=\int_0^1\frac{\rd}{\rd v}b_{\exp(vV)}^\sigma\,\rd v.
\]
The uniform bound for the first derivative with respect
to $V$ and the chain rule give
\[
\left\|\frac{\rd}{\rd v}b_{\exp(vV)}^\sigma\right\|_{C^\alpha}\leq C\|V\|,
\quad 0\leq v\le1.
\] 
Consequently,
\[
\|b_n^\sigma\|_{C^\alpha}
\leq \int_0^1\left\|\frac{\rd}{\rd v}b_{\exp(vV)}^\sigma\right\|_{C^\alpha}\,\rd v
\leq C\|V\|=C\|\log n\|.
\]

The cocycle identity now allows us to weight right translations
and form the stable and unstable averaging operators.

For $\sigma\in\{s,u\}$, $n\in N^\sigma$, and $z\in\mathbb C$, define
\[
 \pi_{\sigma,z}(n)h=e^{z b_n^\sigma}R_nh .
\]
By \eqref{core:eq:cocycle-identity}, we have
\[
\pi_{\sigma,z}(n_1n_2) =\pi_{\sigma,z}(n_1)\pi_{\sigma,z}(n_2), \quad
\pi_{\sigma,z}(e)=I.
\]
Thus $\pi_{\sigma,z}$ is a representation of $N^\sigma$ on $L^2(m)$.
On compact sets of $n$, it is strongly continuous on $L^2(m)$ 
by the regularity of $b_n^\sigma$ and strong continuity of $R_n$.
For imaginary $z$, each $\pi_{\sigma,z}(n)$ is unitary on $L^2(m)$ 
and isometric on $L^\infty(m)$. 
For every $z\in\C$, the adjoint of $\pi_{\sigma,z}(n)$ with respect to the $L^2(m)$ inner product is
\[
\pi_{\sigma,z}(n)^*
=\pi_{\sigma,-\bar z}(n^{-1}).
\] 
Using \eqref{eq:hol-cov} and the definitions of 
$E_z(t)$ and $\pi_{\sigma,z}(n)$, we obtain
\begin{align}\label{cov}
E_z(t)\pi_{\sigma,z}(n)E_z(-t)=\pi_{\sigma,z}(a_tna_{-t}).
\end{align} 

For $\sigma\in \{s,u\}$, let $k_\sigma$ be a nonnegative smooth 
compactly supported probability density with respect to Haar measure on $N^\sigma$, 
symmetric in the sense $k_\sigma(n)=k_\sigma(n^{-1})$. 
In each argument, the support will be chosen 
in a sufficiently small neighborhood of the identity.  
For each $f\in L^2(m)$, define
\begin{align}\label{mix:eq:averages}
H_{\sigma,z}f
=\int_{N^\sigma} k_\sigma(n)\pi_{\sigma,z}(n)f\,\rd n, \quad
T_z=H_{u,z}H_{s,z}.
\end{align}
For each fixed $f$, the map
$n\mapsto k_\sigma(n)\pi_{\sigma,z}(n)f$
is continuous in the $L^2(m)$ norm and has compact support.
Its integral is taken in this norm and defines
$H_{\sigma,z}f\in L^2(m)$. 

At $z=0$, we have $\pi_{\sigma,0}(n)=R_n$, so
\[
H_{\sigma,0}f(x)=\int_{N^\sigma}k_\sigma(n)f(xn)\,\rd n.
\]
Thus, $H_{\sigma,0}$ averages right translates of $f$
with respect to the probability density $k_\sigma$.
Haar invariance and $\int_{N^\sigma}k_\sigma(n)\,\rd n=1$
give
\[
m(H_{\sigma,0}f)
=\int_{N^\sigma}k_\sigma(n)m(R_nf)\,\rd n
=m(f).
\]
Also, $H_{\sigma,0}\one=\one$.
Consequently, $T_0=H_{u,0}H_{s,0}$ satisfies 
$m(T_0f)=m(f)$ and $T_0\one=\one$ as well.

For $z=ib$ ($b\in\R$), each $H_{\sigma,ib}$ is a self-adjoint contraction 
on $L^2(m)$ and a contraction on $L^\infty(m)$. 
To ensure that $H_{\sigma,ib}$ is positive, in the sense that
\[
\langle H_{\sigma,ib}f,f\rangle_{L^2(m)}\ge0,
\quad f\in L^2(m),
\]
choose a nonnegative smooth compactly supported probability
density $\zeta_\sigma$ on $N^\sigma$ and set
\[
\check\zeta_\sigma(n)=\zeta_\sigma(n^{-1}),
\quad
k_\sigma=\check\zeta_\sigma*\zeta_\sigma.
\] 
By unimodularity, $H_{\sigma,ib}=Z_\sigma^*Z_\sigma$, 
where $Z_\sigma=\int\zeta_\sigma(n)\pi_{\sigma,ib}(n)\,\rd n$. 
This choice also ensures $k_\sigma>0$ near the identity. 
For $|\Re z|\leq d$, the $L^2$ operator norms of \eqref{mix:eq:averages} are
uniformly bounded in $\Im z$ because the cocycles are real and bounded on the kernel supports.
Expanding $e^{z b_n^\sigma}$ in powers of $z$ and integrating term by term 
gives a power series for $H_{\sigma,z}$ that converges in operator norm,
uniformly on compact subsets of $\C$.
Thus, $H_{\sigma,z}$ and $T_z=H_{u,z}H_{s,z}$ 
depend holomorphically on $z\in\C$ in operator norm. 

\section{The resolvent on a fixed strip}\label{reconstruct}

The stable and unstable averages yield the reconstruction identities
\eqref{rec2} and \eqref{rec1}, which reduce continuation of the resolvent
to an operator problem on $L^2(m)$.
Theorem \ref{thm:fixed-merom} gives meromorphic continuation, and
Proposition \ref{prop:localstrip} treats bounded imaginary frequencies
after centering. Proposition \ref{prop:physical-criterion} identifies
the additional estimate on the weighted averages needed at large
frequencies. We also prove the inversion statement that converts a
polynomial strip bound into exponential mixing, and treat speeds
defined by closed one-forms.

\subsection{Longitudinal smoothing and the contracted unstable average}
\label{subsect: Longitudinal smoothing and the contracted unstable average}

Write $B=2+|\Im z|$. Use the weighted translations $\pi_{\sigma,z}(n)=e^{zb_n^\sigma}R_n$, the
averages $H_{\sigma,z}$ and their product $T_z=H_{u,z}H_{s,z}$ of Section \ref{subsec:weighted-averages}. The densities
on $N^s,N^u$ may be selected to fit each geometric argument, provided they are smooth symmetric
probabilities with sufficiently small supports. For the evolution \eqref{mix:eq:weighted-evolution}
we use the covariance identity \eqref{cov}. For $\Re z>0$, write $e_s(z)=(I-H_{s,z})R(z)$ for the
stable averaging defect. Its analytic continuation will enter the first reconstruction identity.

We recall the finite-type curvature condition of
Christ, Nagel, Stein, and Wainger \cite{CNSW99}. 
Among its equivalent characterizations, 
we adopt the Lie-algebraic criterion phrased in terms of 
the vector fields generated by the family.

\begin{definition}[\cite{CNSW99}, Definition 8.6]
\label{common:def:finite-type}
Fix a basepoint $x_0\in\R^m$ and 
let $U\subset\R^k$ be an open neighborhood of ${\bf 0}$. 
Consider a smooth family of local diffeomorphisms $\{\gamma_t\}_{t\in U}$ of $\R^m$ with
$\gamma_0=\operatorname{id}$. According to \cite[Theorem 8.5]{CNSW99},
there is a unique collection of smooth vector fields
$\{X_\alpha\}_{\alpha\in\Z_{\ge0}^k\setminus\{{\bf 0}\}}$ such that,
for every integer $N\ge1$,
\[
\gamma_t(x)
=\exp\left(\sum_{0<|\alpha|<N}
\frac{t^\alpha}{\alpha!}X_\alpha\right)(x)+O_{\gamma,N,x_0}(|t|^N)
\]
uniformly for $x$ in a neighborhood of $x_0$, where $\exp(X)$
stands for the time-$1$ flow of $X$,
$t^\alpha=t_1^{\alpha_1}\cdots t_k^{\alpha_k}$, and
$\alpha!=\alpha_1!\cdots\alpha_k!$.

The family $\gamma_t$ satisfies the \textbf{finite-type curvature
condition} at $x_0$ if the Lie algebra generated by these
fields saturates the tangent space at $x_0$:
\[
\operatorname{span}\left\{Y(x_0):Y\in\operatorname{Lie}
\{X_\alpha:\alpha\in\Z_{\ge0}^k\setminus\{0\}\}\right\}
=T_{x_0}\R^m.
\]
\end{definition}

\begin{remark}
In the notation of \cite{CNSW99}, the bracket-spanning condition above is $(C_g)$. 
By \cite[Theorem 8.8]{CNSW99},
it is equivalent to two further criteria: $(C_M)$, ruling out
any positive-codimension smooth submanifold tangent to the
$\gamma_t$-orbits to infinite order at $x_0$; and $(C_J)$,
requiring a suitable derivative of the Jacobian determinant of
iterated compositions of $\gamma_t$ not to vanish. All three
are grouped under condition $(C)$ in \cite[Definition 8.9]{CNSW99}.
\end{remark}

For smooth amplitudes, \cite[Theorem 8.11]{CNSW99} deduces a
positive Sobolev gain from condition $(C)$ for the associated
averaging operators. In the next step, we pass from smooth
cutoffs to H\"older-regular amplitudes.
 
\begin{lemma}[Smoothing and the unsigned return]\label{basic}
Assume Hypothesis \ref{hyp:setup}, and let $Y$ and $\mu$
be as in \eqref{eq:measure}.
Let $H$ be the connected subgroup generated by $N^s,N^u$.
We use the Sobolev spaces $H_H^q$, $q\in\R$, along the
right $H$-orbits defined in Section \ref{subsec:leaf-sobolev}. 
The estimate \eqref{unsigned} will provide finite-rank
approximations for the weighted operators. 
 
Let $H_{s,z}$ and $H_{u,z}$ be the averaging operators in \eqref{mix:eq:averages}, 
with smooth symmetric probability densities $k_s,k_u$
supported sufficiently close to the identity and fixed independently of $z$. 
Put
\[
T_z=H_{u,z}H_{s,z},\quad
B=2+|\Im z|,\quad
\Pi f=m(f)\one.
\]
For $\Re z>0$, set
\[
e_s(z)=(I-H_{s,z})R(z).
\]
There exist $\rho,d,C,\gamma_0>0$ and $k\ge0$ such that
$T_z:H_H^{-\rho}\to L^2(m)$ depends holomorphically on $z$ 
in operator norm on $|\Re z|<d$, and $e_s(z):H^1(M)\to L^2(m)$
extends holomorphically to the same strip, with
\begin{align}
\|T_z\|_{H_H^{-\rho}\to L^2(m)} \leq C_{k_s,k_u}B^k,
\|e_s(z)\|_{H^1(M)\to L^2(m)} \leq C_{k_s,k_u}B.
\end{align}
Moreover, the unweighted averages satisfy
\begin{align}\label{unsigned}
\|T_0R_{a_D}T_0-\Pi\|_{L^2(m)\to L^2(m)}
\leq C_{k_s,k_u}e^{-\gamma_0D},
\quad D\geq0.
\end{align}
The parameters $\rho,d,\gamma_0,k$ and the constants
in these estimates may depend on the chosen averaging
densities, but are independent of $z$ and $D$. 
\end{lemma}

\begin{proof}
Throughout this proof, constants may also depend on the
fixed averaging densities $k_s,k_u$.
We suppress this dependence in the notation.
Unless otherwise indicated, these constants are independent
of $z,t,D$ and of the functions being estimated. 

We first prove the Sobolev estimates for $T_z$
and its holomorphic dependence on $z$.
For the Sobolev estimates, we initially take
$f\in C^\infty(M,\mathbb C)$.

In the product charts of Section \ref{subsec:leaf-sobolev}, 
write $x=x_i yh$, with $y\in P$ and $h\in H$.
Right translation by an element of $H$ leaves $y$
unchanged. Thus the averaging family in the $h$-variable is
\[
\gamma_{v,w}(h)=h\exp(v)\exp(w),
\quad v\in\mathfrak n^u,\quad w\in\mathfrak n^s.
\]
Its inverse is
\[
\gamma_{v,w}^{-1}(h)=h\exp(-w)\exp(-v).
\]
The first parameter derivatives at $(v,w)=(0,0)$
give the vector fields associated with
$\mathfrak n^u$ and $\mathfrak n^s$, with opposite
signs for the inverse family.
Since these Lie algebras generate $\mathfrak h$,
their iterated brackets span all tangent directions in the $h$-variable.
Thus, both families satisfy the finite-type curvature condition. 

Choose a finite product-chart cover and a subordinate
smooth partition of unity.
Refine the charts and choose relatively compact identity
neighborhoods $U_u\subset N^u$ and $U_s\subset N^s$
sufficiently small that all relevant translations
remain in the corresponding charts.
We also require that, in each chart, the projection
of the cutoff support onto the $h$-coordinates, together with
$\log\overline{U_u}\times\log\overline{U_s}$,
lies in a fixed compact set $K_i$ contained in an
admissible neighborhood of \cite[Lemma 5.3]{DQ}.
The charts, cutoffs, and sets $K_i$ are fixed before
choosing the averaging densities supported in $U_u,U_s$.

By the definitions of the weighted averages,
\[
T_zf(x)
=\int_{N^u}\int_{N^s}k_u(n_u)k_s(n_s)
e^{z[b_{n_u}^u(x)+b_{n_s}^s(xn_u)]}
f(xn_un_s)\,\rd n_s\,\rd n_u.
\]
Write
\[
n_u=\exp(v),\quad v\in\mathfrak n^u,
\quad
n_s=\exp(w),\quad w\in\mathfrak n^s.
\]
In the $i$th product chart, a point has the form
$x=x_i yh$, and right multiplication by $n_un_s$
changes only the $H$-coordinate:
\[
xn_un_s
=x_i yh\exp(v)\exp(w)
=x_i y\gamma_{v,w}(h).
\]
After multiplying the input and output by the chart
cutoffs and expressing the Haar measures on $N^u$ and
$N^s$ in the coordinates $v$ and $w$, the resulting
operator is
\[
\mathcal T_{i,z}f(y,h)
=\int_{\mathfrak n^u}\int_{\mathfrak n^s}A_{i,z}(y,h,v,w)
f\bigl(y,\gamma_{v,w}(h)\bigr)\,\rd w\,\rd v,
\]
where 
\[
A_{i,z}(y,h,v,w)=a_i(y,h,v,w)e^{z\beta_i(y,h,v,w)}. 
\]
Here $a_i$ is smooth and independent of $z$.
It contains the chart cutoffs, the densities
$k_u(\exp v)$ and $k_s(\exp w)$, and the Jacobian
factors arising from exponential coordinates.
Its support in $(h,v,w)$ is contained in $K_i$.
Moreover,
\[
\beta_i(y,h,v,w)=b_{\exp(v)}^u(x_i yh)+b_{\exp(w)}^s(x_i yh\exp(v)).
\]
Since the stable and unstable cocycles are real-valued,
$\beta_i$ is real-valued.

Let $\alpha\in(0,1)$ be the exponent supplied by
Lemma \ref{core:lem:cocycle-regularity}.
That lemma and smoothness of the coordinate maps
give uniform bounds for the joint $C^\alpha$ norms
of $\beta_i$ in $(h,v,w)$, uniformly in $y$.  
Since, for real numbers $a,b$ and $|\Re z|\leq1$,
\[
|e^{za}-e^{zb}|\leq |z|e^{\max\{|a|,|b|\}}|a-b|,
\]
the uniform $C^\alpha$ bounds and uniform boundedness
of $\beta_i$, together with the smoothness of $a_i$,
imply that, for some $k\geq1$, 
\[
\sup_y\|A_{i,z}(y,\cdot,\cdot,\cdot)\|_{C^\alpha_{h,v,w}} \leq CB^k,
\quad |\Re z|\leq1.
\]
Moreover, the support of $A_{i,z}(y,\cdot,\cdot,\cdot)$ 
is contained in $K_i$, uniformly in $y$ and $z$. 

For each $K_i$, \cite[Lemma 5.3]{DQ} supplies
an exponent $\rho_{*,i}>0$.
Choose and fix $0<\rho<\min_i\rho_{*,i}$. 
The transverse-parameter version of that lemma gives
\begin{align}\label{basic-(1)}
\|\mathcal T_{i,z}\|_{L^2_{y,h}\to L^2_yH_h^\rho}
+\|\mathcal T_{i,z}\|_{L^2_yH_h^{-\rho}\to L^2_{y,h}}
\leq CB^k.
\end{align}
Recall from Section \ref{subsec:leaf-sobolev} that
$\displaystyle \mathcal E^q=\bigoplus_i L^2_yH_h^q$
and that the maps $\mathcal L$ and $\mathcal R$ satisfy
\[
\|\mathcal Lf\|_{\mathcal E^q}
\leq C_q\|f\|_{H_H^q},
\quad
\|\mathcal Ru\|_{H_H^q}
\leq C_q\|u\|_{\mathcal E^q},
\quad
\mathcal R\mathcal L=I.
\]
Using $\mathcal R\mathcal L=I$ and the definition
of $\mathcal R$ in Section \ref{subsec:leaf-sobolev},
we have
\[
f
=\mathcal R\mathcal Lf
=\mathcal R(f_1,\ldots,f_N)
=\sum_{j=1}^N\psi_j(f_j\circ\kappa_j^{-1}).
\]
For each $1\leq i\leq N$, the definition of
$\mathcal L$ and the linearity of $T_z$ therefore give
\begin{align}
(\mathcal LT_zf)_i
=(\chi_i T_zf)\circ\kappa_i
=\sum_{j=1}^N \left[\chi_i T_z\bigl(
\psi_j(f_j\circ\kappa_j^{-1})\bigr)\right]\circ\kappa_i
=\sum_{j=1}^N\mathcal T_{ij,z}f_j,
\end{align}
where $(\mathcal LT_zf)_i$ denotes the $i$th component
of $\mathcal LT_zf$, and 
\[
\mathcal T_{ij,z}F
=\left[\chi_i T_z\bigl(
\psi_j(F\circ\kappa_j^{-1})\bigr)\right]\circ\kappa_i.
\] 
As before, the input is extended by zero to $M$,
and the output is extended by zero outside the $i$th coordinate domain.
Each $\mathcal T_{ij,z}$ is obtained from the preceding
local averaging operators by multiplication by smooth
cutoffs, coordinate changes, and finite summation.
Thus \eqref{basic-(1)}, together with the bounds for
these coordinate operations in
Section \ref{subsec:leaf-sobolev}, gives
\[
\|\mathcal T_{ij,z}F\|_{L^2_yH_h^\rho}
\leq CB^k\|F\|_{L^2_yH_h^0}, \quad
\|\mathcal T_{ij,z}F\|_{L^2_yH_h^0}
\leq CB^k\|F\|_{L^2_yH_h^{-\rho}},
\]
where we have used $L^2_{y,h}=L^2_yH_h^0$.
Since there exist finitely many pairs $(i,j)$,
the constants $C,k$ can be chosen uniformly in $i,j$.
Using the Cauchy--Schwarz inequality, we obtain
\begin{align}
\|\mathcal LT_zf\|_{\mathcal E^\rho}^2
=\sum_{i=1}^N \left\|\sum_{j=1}^N\mathcal T_{ij,z}f_j
\right\|_{L^2_yH_h^\rho}^2
&\leq N\sum_{i,j=1}^N
\|\mathcal T_{ij,z}f_j\|_{L^2_yH_h^\rho}^2\\
&\leq NC^2B^{2k}\sum_{i,j=1}^N
\|f_j\|_{L^2_yH_h^0}^2
=N^2C^2B^{2k}\|\mathcal Lf\|_{\mathcal E^0}^2,\\
\|\mathcal LT_zf\|_{\mathcal E^0}^2
=\sum_{i=1}^N
\left\|\sum_{j=1}^N\mathcal T_{ij,z}f_j
\right\|_{L^2_yH_h^0}^2
&\leq N\sum_{i,j=1}^N
\|\mathcal T_{ij,z}f_j\|_{L^2_yH_h^0}^2\\
&\leq NC^2B^{2k}\sum_{i,j=1}^N
\|f_j\|_{L^2_yH_h^{-\rho}}^2
=N^2C^2B^{2k}\|\mathcal Lf\|_{\mathcal E^{-\rho}}^2.
\end{align}
Taking square roots and absorbing the fixed number
$N$ into $C$, we conclude that
\[
\|\mathcal LT_zf\|_{\mathcal E^\rho}
\leq CB^k\|\mathcal Lf\|_{\mathcal E^0},
\quad
\|\mathcal LT_zf\|_{\mathcal E^0}
\leq CB^k\|\mathcal Lf\|_{\mathcal E^{-\rho}}.
\]
Using $\mathcal R\mathcal L=I$ and the boundedness of
$\mathcal L$ and $\mathcal R$, we therefore obtain
\begin{align}
\|T_zf\|_{H_H^\rho}
&=\|\mathcal R\mathcal LT_zf\|_{H_H^\rho}
\leq C\|\mathcal LT_zf\|_{\mathcal E^\rho}
\leq CB^k\|\mathcal Lf\|_{\mathcal E^0}
\leq CB^k\|f\|_{L^2(m)},\\
\|T_zf\|_{L^2(m)}
&\leq C\|\mathcal LT_zf\|_{\mathcal E^0}
\leq CB^k\|\mathcal Lf\|_{\mathcal E^{-\rho}}
\leq CB^k\|f\|_{H_H^{-\rho}}.
\end{align}
By density of $C^\infty(M,\mathbb C)$ in
$L^2(m)$ and $H_H^{-\rho}$, these estimates give
bounded extensions satisfying
\begin{align}\label{basic-(2)}
\|T_z\|_{L^2(m)\to H_H^\rho}
+\|T_z\|_{H_H^{-\rho}\to L^2(m)}
\leq CB^k,\quad |\Re z|\leq1.
\end{align} 

The exponential power series shows that
$z\mapsto A_{i,z}$ is holomorphic with respect to
the norm $\sup_y\|\cdot\|_{C^\alpha_{h,v,w}}$.
For each fixed chart, the integral formula defining
$\mathcal T_{i,z}$ gives a linear map from amplitudes
supported in $K_i$ to averaging operators, sending
$A_{i,z}$ to $\mathcal T_{i,z}$.
By \cite[Lemma 5.3]{DQ}, this map is bounded from
the amplitude norm above to the operator norm
for maps $L^2_yH_h^{-\rho}\to L^2_{y,h}$.
Consequently, $z\mapsto\mathcal T_{i,z}$ is holomorphic
in this operator norm.
Since the cutoffs and coordinate changes, as well as
$\mathcal L$ and $\mathcal R$, are independent of $z$,
the preceding finite-chart construction shows that
$z\mapsto T_z$ is holomorphic in the operator norm
from $H_H^{-\rho}$ to $L^2(m)$ on $|\Re z|<1$. 
We will choose $0<d\leq1$ below so that the integral
defining the continuation of $e_s(z)$ also converges on $|\Re z|<d$. 

We next prove \eqref{unsigned}.
At $z=0$, the exponential weight in $\pi_{\sigma,z}(n)$ equals one, so
\[
H_{\sigma,0}f(x)
=\int_{N^\sigma}k_\sigma(n)f(xn)\,\rd n,
\quad \sigma\in\{s,u\}.
\]
Here $k_\sigma\geq0$ and
$\int_{N^\sigma}k_\sigma(n)\,\rd n=1$.
Since each right translation $x\mapsto xn$ preserves
the Haar probability measure $m$, we obtain
\[
H_{\sigma,0}\one=\one, \quad
m(H_{\sigma,0}f)=\int_{N^\sigma}k_\sigma(n)m(f(\cdot n))\,\rd n=m(f).
\] 
Hence, both $T_0$ and $T_0^*$ preserve constants and Haar integrals.
For $f,g\in L^2(m)$, we set
\[
f_0:=f-\Pi f=f-m(f)\one,\quad g_0:=g-\Pi g=g-m(g)\one.
\]
Since both $T_0$ and $R_{a_D}$ preserve constants, we have
\begin{align}
(T_0R_{a_D}T_0-\Pi)f
=T_0R_{a_D}T_0\bigl(f_0+m(f)\one\bigr)-m(f)\one
=T_0R_{a_D}T_0f_0.
\end{align}
Both operators also preserve Haar integrals, so
\[
m(T_0R_{a_D}T_0f_0)
=m(R_{a_D}T_0f_0)
=m(T_0f_0)
=m(f_0)=0.
\]
In particular, $T_0f_0$ is centered.
Since $T_0\one=\one$, the adjoint identity gives
\[
m(T_0^*g_0)
=\langle\one,T_0^*g_0\rangle_m
=\langle T_0\one,g_0\rangle_m
=m(g_0)=0,
\]
so $T_0^*g_0$ is centered as well.
Evaluating \eqref{basic-(2)} at $z=0$ 
and absorbing the fixed factor $2^k$ into $C$, we obtain
\[
\|T_0\|_{L^2(m)\to H_H^\rho}
+\|T_0\|_{H_H^{-\rho}\to L^2(m)}
\leq C.
\] 
This implies that $T_0:L^2(m)\to H_H^\rho$.
By duality, the bound $T_0:H_H^{-\rho}\to L^2(m)$ also gives
$T_0^*:L^2(m)\to H_H^\rho$.
Consequently, both functions belong to $H_H^\rho$,
with
\[
\|T_0f_0\|_{H_H^\rho}\leq C\|f_0\|_2, \quad
\|T_0^*g_0\|_{H_H^\rho}\leq C\|g_0\|_2.
\] 
Applying \eqref{longmix} with Sobolev exponent $\rho$,
we obtain
\begin{align}
\left|\langle(T_0R_{a_D}T_0-\Pi)f,g\rangle_m\right|
&=\left|\langle R_{a_D}T_0f_0,T_0^*g_0\rangle_m\right|
\leq Ce^{-\gamma_0D} \|T_0f_0\|_{H_H^\rho}\|T_0^*g_0\|_{H_H^\rho}\\
&\leq Ce^{-\gamma_0D}\|f_0\|_2\|g_0\|_2
\leq Ce^{-\gamma_0D}\|f\|_2\|g\|_2
\end{align}
for some $\gamma_0>0$.
Taking the supremum over unit vectors $f,g$
proves \eqref{unsigned}.

Finally, we prove the holomorphic continuation and the stated bound for $e_s(z)$.
For $t\ge0$, set $H_{s,z,t}=E_z(-t)H_{s,z}E_z(t)$. 
By \eqref{cov}, we have 
\[
H_{s,z,t}h
=\int_{N^s}k_s(n)\pi_{s,z}(n_t)h\,\rd n,
\quad n_t=a_{-t}na_t.
\]
For $n\in\operatorname{supp}k_s$, conjugation gives
\[
n_t=a_{-t}na_t
=\exp\bigl(\Ad(a_{-t})\log n\bigr),
\quad
V_t=\log n_t=\Ad(a_{-t})\log n.
\]
The stable contraction estimate from
\eqref{mix:eq:jordan-bound} therefore yields, for some
$\chi>0$,
\[
\|V_t\|
\leq Ce^{-\chi t}\|\log n\|
\leq Ce^{-\chi t},
\quad t\geq0,
\]
where the last bound is uniform because
$\operatorname{supp}k_s$ is compact.
The vectors $rV_t$, with $0\leq r\leq1$, remain in
a fixed compact subset of $\mathfrak n^s$.
Lemma \ref{core:lem:cocycle-regularity} bounds the
parameter derivatives on this set.
Since $b_e^s=0$, we obtain
\begin{align}
\|b_{n_t}^s\|_\infty
=\left\|\int_0^1\frac{\rd}{\rd r}b_{\exp(rV_t)}^s\,\rd r\right\|_\infty
\leq \int_0^1 \left\|\frac{\rd}{\rd r} b_{\exp(rV_t)}^s\right\|_\infty\,\rd r
\leq C\|V_t\|
\leq Ce^{-\chi t}.
\end{align}
Consequently, uniformly for $n\in\operatorname{supp}k_s$, 
\[
\|V_t\|+\|b_{n_t}^s\|_\infty \leq Ce^{-\chi t},
\quad t\geq0.
\]
Since right translations preserve $m$, 
for every $h\in C^\infty(M,\mathbb C)$, we have 
\[
\|R_{n_t}h-h\|_2
=\left\|\int_0^1R_{\exp(rV_t)}(V_th)\,\rd r\right\|_2
\leq \|V_th\|_2
\leq C\|V_t\|\|h\|_{H^1(M)}
\leq Ce^{-\chi t}\|h\|_{H^1(M)}.
\]
For any $h\in H^1(M,\mathbb C)$, choose
$h_j\in C^\infty(M,\mathbb C)$ converging to $h$
in $H^1(M)$.
Then $h_j\to h$ in $L^2(m)$, and unitarity of
$R_{n_t}$ gives
$R_{n_t}h_j-h_j\to R_{n_t}h-h$ in $L^2(m)$.
Passing to the limit in the preceding estimate
proves the same bound for $h$. 

For $b\in\R$ and $|\Re z|\leq1$, we have
\begin{align}
|e^{zb}-1|
=\left|zb\int_0^1e^{rzb}\,\rd r\right|
\leq |z||b|\int_0^1e^{r(\Re z)b}\,\rd r
\leq |z|e^{|b|}|b|.
\end{align}
Since $b_{n_t}^s$ is real-valued,
$\|b_{n_t}^s\|_\infty\leq Ce^{-\chi t}$, and
$|z|\leq1+|\Im z|\leq B$ on this strip, it follows that
\begin{align}
\|e^{zb_{n_t}^s}-1\|_\infty
\leq |z|e^{\|b_{n_t}^s\|_\infty} \|b_{n_t}^s\|_\infty
\leq CB e^{-\chi t},
\end{align}
uniformly for $t\geq0$ and $n\in\operatorname{supp}k_s$. 
For $h\in H^1(M,\mathbb C)$, the definition of $\pi_{s,z}(n_t)$ gives
\begin{align}
(\pi_{s,z}(n_t)-I)h
=e^{zb_{n_t}^s}R_{n_t}h-h
=(R_{n_t}h-h)+(e^{zb_{n_t}^s}-1)R_{n_t}h.
\end{align}
Combining this with $\|R_{n_t}h\|_2=\|h\|_2$, we obtain
\begin{align}
\|(\pi_{s,z}(n_t)-I)h\|_2
&\leq \|R_{n_t}h-h\|_2 +\|e^{zb_{n_t}^s}-1\|_\infty \|R_{n_t}h\|_2\\
&\leq Ce^{-\chi t}\|h\|_{H^1(M)} +CB e^{-\chi t}\|h\|_2
\leq CB e^{-\chi t}\|h\|_{H^1(M)}.
\end{align}
Since $\int_{N^s}k_s(n)\,\rd n=1$, for any $t\geq0$ and $|\Re z|\leq1$, we have 
\begin{align}
\|(I-H_{s,z,t})h\|_2
&=\left\| \int_{N^s}k_s(n)(I-\pi_{s,z}(n_t))h\,\rd n \right\|_2
\leq \int_{N^s}k_s(n)
\|(I-\pi_{s,z}(n_t))h\|_2\,\rd n\\
&\leq CB e^{-\chi t}\|h\|_{H^1(M)}
\int_{N^s}k_s(n)\,\rd n
=CB e^{-\chi t}\|h\|_{H^1(M)}. 
\end{align}

Choose $0<d\le1$ such that
$d\tau_{\max}<\chi/2$.
For $0<\Re z<d$ and $f\in H^1(M)$,
the identity \eqref{loc:eq:ana-physical-resolvent} and 
$(I-H_{s,z})E_z(t)=E_z(t)(I-H_{s,z,t})$ yield
\begin{align}\label{eq:stable-defect-integral}
e_s(z)f=(I-H_{s,z})R(z)f
=\int_0^\infty E_z(t)(I-H_{s,z,t})(\tau f)\,\rd t.
\end{align}
Since $R_{a_t}$ is unitary on $L^2(m)$ and
$0\leq\Theta_t(x)\leq\tau_{\max}t$ for $t\geq0$, we obtain
\begin{align}
\|E_z(t)\|_{L^2(m)\to L^2(m)}
=\|e^{-z\Theta_t}\|_\infty
\leq e^{d\tau_{\max}t}, 
\quad t\geq0,\quad |\Re z|<d.
\end{align} 
Since multiplication by $\tau$ is bounded on $H^1(M)$,
\begin{align}
\|E_z(t)(I-H_{s,z,t})(\tau f)\|_2
\leq CB e^{-(\chi-d\tau_{\max})t} \|\tau f\|_{H^1(M)}
\leq CB e^{-\chi t/2}\|f\|_{H^1(M)}.
\end{align}
Thus the integral in \eqref{eq:stable-defect-integral}
converges in $L^2(m)$ for every $f\in H^1(M)$,
and its tails converge to zero in operator norm,
locally uniformly in $z$ on $|\Re z|<d$.

For each fixed $t\geq0$, the functions $\Theta_t$
and $b_{n_t}^s$, with $n\in\operatorname{supp}k_s$,
are uniformly bounded in $x$ and $n$.
The power series for their exponential weights therefore
converge in the supremum norm, uniformly for $z$
in compact subsets of $\mathbb C$.
The formulas for $E_z(t)$ and $H_{s,z,t}$ consequently show that
\begin{align}
z\mapsto \bigl[f\mapsto E_z(t)(I-H_{s,z,t})(\tau f)\bigr]
\end{align}
is holomorphic as an operator from $H^1(M)$ to $L^2(m)$;
that is, its complex derivative exists in this operator norm.

For every compact subset $K$ of the strip
$\{z\in\mathbb C:|\Re z|<d\}$, the quantity
$B=2+|\Im z|$ is bounded on $K$.
The preceding estimate therefore gives
\begin{align}
\sup_{z\in K}
\bigl\|E_z(t)(I-H_{s,z,t})(\tau\,\cdot)\bigr\|_
{H^1(M)\to L^2(m)}
\leq C_K e^{-\chi t/2}.
\end{align}
For $L>0$, the truncated integral
\begin{align}
f\mapsto
\int_0^L E_z(t)(I-H_{s,z,t})(\tau f)\,\rd t
\end{align}
is holomorphic in the same operator norm.
Since $\int_L^\infty e^{-\chi t/2}\,\rd t\to0$,
these truncated integrals converge in operator norm
uniformly on every such compact set $K$.
Their limit, given by
\eqref{eq:stable-defect-integral}, is therefore
holomorphic on $|\Re z|<d$.

By \eqref{eq:stable-defect-integral}, the operator
defined by this integral agrees with
$e_s(z)=(I-H_{s,z})R(z)$ on $0<\Re z<d$. 
It thus provides the claimed holomorphic continuation of $e_s(z)$.
Moreover, for $f\in H^1(M,\mathbb C)$, 
\begin{align}
\|e_s(z)f\|_2
&\leq \int_0^\infty \|E_z(t)(I-H_{s,z,t})(\tau f)\|_2\,\rd t\\
&\leq CB\|f\|_{H^1(M)} \int_0^\infty e^{-\chi t/2}\,\rd t
=\frac{2CB}{\chi}\|f\|_{H^1(M)}
\leq CB\|f\|_{H^1(M)}.
\end{align}
This completes the proof of this lemma. 
\end{proof} 

We retain the averaging operators $H_{s,z},H_{u,z}$,
their product $T_z$, and the exponent $\rho>0$
from Lemma \ref{basic}.
Choose a basis $U_1,\ldots,U_{d_u}$ of
$\mathfrak n^u$, where $d_u=\dim\mathfrak n^u$. 
Let $H_u^1$ consist of the functions in $L^2(m)$ whose
weak derivatives along $U_1,\ldots,U_{d_u}$ also
belong to $L^2(m)$; explicitly,
\begin{align}
H_u^1
=\{f\in L^2(m):U_jf\in L^2(m)
\text{ for every }1\leq j\leq d_u\}.
\end{align} 
We equip $H_u^1$ with the {\bf graph norm}
\begin{align}
\|f\|_{H_u^1}:=\|f\|_2+\sum_{j=1}^{d_u}\|U_jf\|_2.
\end{align} 
Fix $0<q<\min\{1,\rho\}$ and $S_q=[L^2(m),H_u^1]_q$. 
Set $V=S_q'$, where $S_q'$ denotes the dual space
of $S_q$ with respect to the $L^2(m)$ pairing.
Since our inner product is linear in its second
variable, we take dual functionals to be conjugate-linear
and identify each $u\in L^2(m)$ with
\begin{align}
v\mapsto\langle v,u\rangle_m,\quad v\in S_q.
\end{align}
Under this identification, the dual norm on $L^2(m)$ is given by
\begin{align}
\|f\|_V 
=\sup_{\substack{g\in S_q\\\|g\|_{S_q}\leq1}}
|\langle g,f\rangle_m|.
\end{align}
The graph norm on $H_u^1$ is equivalent to the Hilbert norm
\begin{align}
\left(\|f\|_2^2+\sum_{j=1}^{d_u}\|U_jf\|_2^2\right)^{1/2}.
\end{align}
Since complex interpolation preserves the Hilbert-space
structure up to equivalence of norms, $S_q$ also has
an equivalent Hilbert norm.
Moreover, interpolation gives the continuous inclusions
\begin{align}
H_u^1\hookrightarrow S_q\hookrightarrow L^2(m).
\end{align}
Because $C^\infty(M,\mathbb C)\subset H_u^1$ is dense
in $L^2(m)$, the embedding $S_q\hookrightarrow L^2(m)$
has dense image.
Since $S_q$ is reflexive, duality then implies that
the image of $L^2(m)$ under the preceding identification is dense in $V=S_q'$. 
Consequently, $V$ is the completion of $L^2(m)$
with respect to this norm, and the following inclusions are continuous and dense: 
\begin{align}
S_q\hookrightarrow L^2(m)\hookrightarrow V. 
\end{align}
Since each $U_j$ is tangent to the $H$-orbits,
the definition \eqref{eq:leaf-sobolev-norm}
gives $H_H^1\hookrightarrow H_u^1$.
Interpolating this inclusion with
$H_H^0=L^2(m)$ and using
\eqref{eq:leaf-interpolation}, we obtain
$H_H^q\hookrightarrow S_q$.
Combining this with $H_H^\rho\hookrightarrow H_H^q$ 
and \eqref{eq:leaf-inclusions}, this gives
\begin{align}\label{eq:unstable-positive-inclusions}
H_H^\rho\hookrightarrow H_H^q\hookrightarrow S_q,
\quad
H^q(M)\hookrightarrow H_H^q\hookrightarrow S_q.
\end{align}
Taking duals with respect to the $L^2(m)$ pairing
therefore yields
\begin{align}\label{eq:unstable-negative-inclusions}
V\hookrightarrow H_H^{-\rho}, \quad
V\hookrightarrow H^{-q}(M).
\end{align}

Let $d>0$ be the strip width in Lemma \ref{basic}.
That lemma gives a family
$T_z:H_H^{-\rho}\to L^2(m)$ that is holomorphic
in operator norm for $|\Re z|<d$.
Composing these operators with the continuous inclusion
$V\hookrightarrow H_H^{-\rho}$, which is independent of $z$,
gives a holomorphic family $T_z:V\to L^2(m)$ on the same strip.
Moreover, for every $f\in V$, Lemma \ref{basic} gives
\begin{align}
\|T_zf\|_{L^2(m)}
\leq C_{k_s,k_u}B^k\|f\|_{H_H^{-\rho}}
\leq C_{k_s,k_u}B^k\|f\|_V,
\quad |\Re z|<d,\quad B=2+|\Im z|.
\end{align} 

\begin{lemma}[Contraction in a negative Sobolev space]
\label{jbound}
Assume Hypothesis \ref{hyp:setup}, and retain the averaging
operators and spaces fixed above. 
For $D\ge 1$, on $L^2(m)$, we define
\[
J_z(D)=E_z(D)(I-H_{u,z}),
\]
where $E_z(D)$ is defined in \eqref{mix:eq:weighted-evolution}. 
After shrinking the strip width $d>0$ from Lemma \ref{basic} if necessary, 
$J_z(D)$ extends uniquely to a bounded operator on $V$ for
$|\Re z|<d$, and for each fixed $D\ge 1$ this extension is
holomorphic in $z$ with respect to the $V\to V$ operator norm. 

Moreover, there exist $\chi>0$ and $C_{q,k_s,k_u}>0$ such that
\begin{align}\label{J}
\|J_z(D)\|_{V\to V}
\leq C_{q,k_s,k_u}B^{2q}
e^{(\tau_{\max}|\Re z|-q\chi)D},
\quad |\Re z|<d,\quad D\geq1.
\end{align}
Here $\chi$ depends only on the underlying system,
and $C_{q,k_s,k_u}$ is independent of $z$ and $D$. 
\end{lemma}

\begin{proof}
Throughout this proof, $q$ and $k_s,k_u$ are fixed.
Constants may depend on these choices in addition to
the underlying data, and we suppress this dependence
in the notation.
Unless otherwise indicated, they are independent of
$z,D$ and of the functions being estimated.

Decrease $d$ if necessary so that $0<d\leq1$.
Fix $|\Re z|<d$ and $D\geq1$, and put $\zeta=-\bar z$.
Thus, $|\Re\zeta|=|\Re z|$ and
$2+|\Im\zeta|=B$. 

We first estimate the Haar adjoint of $J_z(D)$ on $L^2(m)$ and $H_u^1$. 
Let $E_z(D)^*$ denote the adjoint of $E_z(D)$
with respect to the $L^2(m)$ inner product. 
All adjoints below are taken with respect to this inner product.
Since $R_{a_D}$ is unitary, \eqref{mix:eq:weighted-evolution} 
and $\Theta_{-D}(x)=-\Theta_D(xa_{-D})$ implies 
\begin{align}
E_z(D)^*f(x)
=e^{-\bar z\Theta_D(xa_{-D})}f(xa_{-D})
=e^{\bar z\Theta_{-D}(x)}f(xa_{-D})
=E_\zeta(-D)f(x).
\end{align}
Let $H_{u,z}^*$ denote the adjoint of $H_{u,z}$
with respect to the $L^2(m)$ inner product.
Since $k_u$ is real-valued, taking adjoints in
\eqref{mix:eq:averages} and using
$\pi_{u,z}(n)^*=\pi_{u,\zeta}(n^{-1})$,
where $\zeta=-\bar z$, gives 
\begin{align}
H_{u,z}^*
=\int_{N^u}k_u(n) \pi_{u,\zeta}(n^{-1})\,\rd n
=\int_{N^u}k_u(n^{-1}) \pi_{u,\zeta}(n)\,\rd n
=H_{u,\zeta}.
\end{align}
Here we used unimodularity of $N^u$ and the
symmetry $k_u(n^{-1})=k_u(n)$.
Consequently,
\begin{align}\label{eq:jbound-adjoint}
J_z(D)^*=(I-H_{u,\zeta})E_\zeta(-D).
\end{align}
Since the cocycles are real-valued and uniformly bounded
on the fixed kernel support, we conclude that 
 $\|H_{u,\zeta}\|_{L^2(m)\to L^2(m)}\leq C$,
uniformly for $|\Re\zeta|\leq1$.
We also have 
\begin{align}
\|E_\zeta(-D)\|_{L^2(m)\to L^2(m)}
\leq e^{|\Theta_{-D}(x)||\Re\zeta|}
\leq e^{\tau_{\max}|\Re z|D}.
\end{align}
It follows that
\begin{align}\label{eq:jbound-L2}
\|J_z(D)^*\|_{L^2(m)\to L^2(m)}
\leq Ce^{\tau_{\max}|\Re z|D}.
\end{align}

We next estimate $J_z(D)^*$ on $H_u^1$.
For this purpose, we differentiate the weighted translations
along one-parameter subgroups of $N^u$. 
For $U\in\mathfrak n^u$, we define
\begin{align}\label{jbound-(1)}
D_{U,\zeta}f
:=\left.\frac{\rd}{\rd r}\right|_{r=0} \pi_{u,\zeta}(\exp(rU))f
=Uf+\zeta\left(\left.\frac{\rd}{\rd r}\right|_{r=0}b_{\exp(rU)}^u\right)f.
\end{align}
For $f\in\Dom U$, the derivative in the definition of
$D_{U,\zeta}f$ is taken in the $L^2(m)$ norm. 
Lemma \ref{core:lem:cocycle-regularity} shows that
the coefficient multiplying $\zeta f$ is bounded with
\begin{align}
\left\|\left.\frac{\rd}{\rd r}\right|_{r=0}b_{\exp(rU)}^u\right\|_\infty 
\leq C\|U\|.
\end{align} 

We first observe that $D_{U,\zeta}$ and $U$ have the same
domain in $L^2(m)$, where both domains are defined by
convergence of the corresponding difference quotients
in the $L^2(m)$-norm. 
The cocycle identity gives
\[
b_{\exp((r+s)U)}^u(x)=b_{\exp(rU)}^u(x)+b_{\exp(sU)}^u(x\exp(rU)).
\]
Differentiating with respect to $s$ at $s=0$, we obtain
\[
\frac{\rd}{\rd r}b_{\exp(rU)}^u(x)=c_U(x\exp(rU)),\quad 
c_U(x):=\left.\frac{\rd}{\rd r}\right|_{r=0}b_{\exp(rU)}^u(x).
\]
It follows from the bound on $c_U$ that
\[
|b_{\exp(rU)}^u|_\infty \leq C\|U\||r|.
\]
Consequently, for fixed $U$ and $\zeta$, the quotient
$\displaystyle \frac{e^{\zeta b_{\exp(rU)}^u}-1}{r}$
is uniformly bounded in $L^\infty$ for $0<|r|\leq1$.
Fix $x\in M$. Since $b_e^u(x)=0$, the definition of $c_U$ gives
\begin{align}
 \lim_{r\to0}\frac{b_{\exp(rU)}^u(x)}{r}
 =\left.\frac{\rd}{\rd r}b_{\exp(rU)}^u(x)\right|_{r=0}
 =c_U(x).
\end{align}
Since $b_{\exp(rU)}^u(x)\to0$ as $r\to0$ and 
$e^z-1=z\int_0^1e^{sz}\,\rd s$, we obtain
\begin{align}
 \frac{e^{\zeta b_{\exp(rU)}^u(x)}-1}{r}
 =\zeta\frac{b_{\exp(rU)}^u(x)}{r}
 \int_0^1 e^{s\zeta b_{\exp(rU)}^u(x)}\,\rd s
 \to \zeta c_U(x)
 \quad\text{as }r\to0. 
\end{align}
By dominated convergence and the strong continuity
of the translations, for every $f\in L^2(m)$, 
\[
\frac{\pi_{u,\zeta}(\exp(rU))f-R_{\exp(rU)}f}{r}
=\frac{e^{\zeta b_{\exp(rU)}^u}-1}{r} R_{\exp(rU)}f
\to \zeta c_Uf
\]
in $L^2(m)$ as $r\to0$.
Thus, the difference quotient defining $D_{U,\zeta}f$
converges in $L^2(m)$ if and only if the difference
quotient defining $Uf$ does.
In particular, $\Dom(D_{U,\zeta})=\Dom(U)$, and hence
\[
\bigcap_{j=1}^{d_u}\Dom(D_{U_j,\zeta})=\bigcap_{j=1}^{d_u}\Dom(U_j)=H_u^1.
\]
For $f\in H_u^1$, we define
\begin{align}
\|f\|_{u,\zeta}:=\|f\|_{L^2(m)}+\sum_{j=1}^{d_u}\|D_{U_j,\zeta}f\|_{L^2(m)}.
\end{align}
By \eqref{jbound-(1)} and the bound on $c_{U_j}$,
we have
\begin{align}
\|D_{U_j,\zeta}f\|_{L^2(m)} \leq \|U_jf\|_{L^2(m)}+C|\zeta|\|f\|_{L^2(m)},\quad 
\|U_jf\|_{L^2(m)} \leq \|D_{U_j,\zeta}f\|_{L^2(m)}+C|\zeta|\|f\|_{L^2(m)}.
\end{align}
Summing over $j$ and including the $L^2$ term, we obtain
\begin{align}
\|f\|_{u,\zeta} \leq C(1+|\zeta|)\|f\|_{H_u^1},\quad 
\|f\|_{H_u^1} \leq C(1+|\zeta|)\|f\|_{u,\zeta}.
\end{align}
Since $|\zeta|=|z|\leq B$ and $B\geq2$, it follows that
\begin{align}\label{eq:jbound-graph-comparison}
\|f\|_{u,\zeta}\leq CB\|f\|_{H_u^1}, \quad
\|f\|_{H_u^1}\leq CB\|f\|_{u,\zeta}.
\end{align}
Thus, for each fixed $\zeta$, the norm $\|\cdot\|_{u,\zeta}$
is equivalent to the graph norm on $H_u^1$.
In particular, $H_u^1$ is complete with respect to
$\|\cdot\|_{u,\zeta}$.

For $\displaystyle U=\sum_{j=1}^{d_u}u_jU_j\in\mathfrak n^u$,
linearity of the differentiated representation gives
\begin{align}
D_{U,\zeta}f
=\sum_{j=1}^{d_u}u_jD_{U_j,\zeta}f,
\quad f\in H_u^1.
\end{align} 
Indeed, there exist $\varepsilon_U>0$ and smooth functions
$t_j:(-\varepsilon_U,\varepsilon_U)\to\mathbb R$,
$1\leq j\leq d_u$, such that
\begin{align}
\exp(rU)=\exp(t_1(r)U_1)\cdots\exp(t_{d_u}(r)U_{d_u}),
\quad |r|<\varepsilon_U,
\end{align}
with $t_j(0)=0$ and $t_j'(0)=u_j$.
Here $t_1(r),\ldots,t_{d_u}(r)$ are the coordinates of
$\exp(rU)$ in the local product coordinates determined
by the basis $U_1,\ldots,U_{d_u}$. 
By $\displaystyle \sum_{j=1}^{d_u}|u_j|\leq C\|U\|$, we obtain 
\begin{align}\label{eq:jbound-derived-linearity}
\|D_{U,\zeta}f\|_{L^2(m)}
\leq C\|U\| \sum_{j=1}^{d_u}\|D_{U_j,\zeta}f\|_{L^2(m)},
\quad U\in\mathfrak n^u.
\end{align}

We next estimate $I-H_{u,\zeta}$ with respect to
the norm $\|\cdot\|_{u,\zeta}$.
For $f\in H_u^1$ and $n\in\operatorname{supp}k_u$,
the map $r\mapsto\pi_{u,\zeta}(\exp(r\log n))f$ 
is continuously differentiable with values in $L^2(m)$, 
with derivative $\pi_{u,\zeta}(\exp(r\log n))D_{\log n,\zeta}f$. 
Integrating over $r\in[0,1]$, we obtain
\begin{align}
(\pi_{u,\zeta}(n)-I)f
=\int_0^1\pi_{u,\zeta}(\exp(r\log n))D_{\log n,\zeta}f\,\rd r.
\end{align}
For $n\in\operatorname{supp}k_u$, the uniform
$L^2(m)$-bound on $\pi_{u,\zeta}(\exp(r\log n))$,
$0\leq r\leq1$, and \eqref{eq:jbound-derived-linearity} give
\begin{align}
\|(\pi_{u,\zeta}(n)-I)f\|_{L^2(m)}
&\leq \int_0^1 \|\pi_{u,\zeta}(\exp(r\log n))
D_{\log n,\zeta}f\|_{L^2(m)}\,\rd r
\leq C\|D_{\log n,\zeta}f\|_{L^2(m)}\\
&\leq C\|\log n\| \sum_{j=1}^{d_u}\|D_{U_j,\zeta}f\|_{L^2(m)}
\leq C\sum_{j=1}^{d_u} \|D_{U_j,\zeta}f\|_{L^2(m)},
\end{align}
where the last inequality follows from the compactness
of $\operatorname{supp}k_u$. 
Using the normalization of $k_u$ and
\eqref{eq:jbound-derived-linearity}, we obtain
\begin{align}\label{eq:jbound-average-L2}
\|(I-H_{u,\zeta})f\|_{L^2(m)}
\leq\int_{N^u}|k_u(n)| \|(\pi_{u,\zeta}(n)-I)f\|_{L^2(m)}\,\rd n
\leq C\sum_{j=1}^{d_u}\|D_{U_j,\zeta}f\|_{L^2(m)}.
\end{align}

Since $\pi_{u,\zeta}$ is a representation and 
$n^{-1}\exp(rU)n=\exp(r\Ad(n^{-1})U)$, we obtain 
\begin{align}
\pi_{u,\zeta}(\exp(rU))\pi_{u,\zeta}(n)
&=\pi_{u,\zeta}(\exp(rU)n)\\
&=\pi_{u,\zeta}\bigl(n\exp(r\Ad(n^{-1})U)\bigr)
=\pi_{u,\zeta}(n)\pi_{u,\zeta}(\exp(r\Ad(n^{-1})U)).
\end{align} 
For $f\in H_u^1$, the preceding identity gives
\begin{align}
\frac{\pi_{u,\zeta}(\exp(rU))\pi_{u,\zeta}(n)f-\pi_{u,\zeta}(n)f}{r}
&= \pi_{u,\zeta}(n)\frac{\pi_{u,\zeta}(\exp(r\Ad(n^{-1})U))f-f}{r}\\
&\to \pi_{u,\zeta}(n)D_{\Ad(n^{-1})U,\zeta}f, 
\quad\text{in }L^2(m)\text{ as }r\to0.
\end{align}
Here the convergence follows from the differentiability
of $f$ in every direction of $\mathfrak n^u$, established
above, together with $\Ad(n^{-1})U\in\mathfrak n^u$ and
the boundedness of $\pi_{u,\zeta}(n)$ on $L^2(m)$. 
Since $\pi_{u,\zeta}(n)$ is bounded on $L^2(m)$,
the difference quotient on the left-hand side of the
preceding identity converges in $L^2(m)$ to
$\pi_{u,\zeta}(n)D_{\Ad(n^{-1})U,\zeta}f$.
By the definition of $D_{U,\zeta}$, 
this proves that $\pi_{u,\zeta}(n)f\in\Dom(D_{U,\zeta})$ and
\begin{align}\label{jbound-(2)}
D_{U,\zeta}\pi_{u,\zeta}(n)f=\pi_{u,\zeta}(n)D_{\Ad(n^{-1})U,\zeta}f.
\end{align}
Since the intersection of the domains of
$D_{U_1,\zeta},\ldots,D_{U_{d_u},\zeta}$ is $H_u^1$,
this proves that $\pi_{u,\zeta}(n)$ preserves $H_u^1$. 
Indeed, the definition of $\|\cdot\|_{u,\zeta}$ 
\eqref{eq:jbound-derived-linearity}, and \eqref{jbound-(2)} give
\begin{align}
\|\pi_{u,\zeta}(n)f\|_{u,\zeta}
&=\|\pi_{u,\zeta}(n)f\|_{L^2(m)}
+\sum_{j=1}^{d_u}
\|\pi_{u,\zeta}(n)
D_{\Ad(n^{-1})U_j,\zeta}f\|_{L^2(m)}\\
&\leq C\|f\|_{L^2(m)}
+C\sum_{j=1}^{d_u}
\|D_{\Ad(n^{-1})U_j,\zeta}f\|_{L^2(m)}\\
&\leq C\|f\|_{L^2(m)}
+C\left(\sum_{j=1}^{d_u}\|\Ad(n^{-1})U_j\|\right)
\sum_{\ell=1}^{d_u}\|D_{U_\ell,\zeta}f\|_{L^2(m)}\\
&\leq C\left(\|f\|_{L^2(m)}
+\sum_{\ell=1}^{d_u}\|D_{U_\ell,\zeta}f\|_{L^2(m)}\right)
=C\|f\|_{u,\zeta}.
\end{align}

For each $f\in H_u^1$, the strong continuity of
$\pi_{u,\zeta}$ on $L^2(m)$, the continuity of
$n\mapsto\Ad(n^{-1})U_j$, and the linearity in
\eqref{eq:jbound-derived-linearity} show that both
\begin{align}
n\mapsto\pi_{u,\zeta}(n)f
\quad\text{and}\quad
n\mapsto D_{U_j,\zeta}\pi_{u,\zeta}(n)f
\end{align}
are continuous with values in $L^2(m)$.
By the definition of $\|\cdot\|_{u,\zeta}$, this means
that $n\mapsto\pi_{u,\zeta}(n)f$ is continuous with
respect to $\|\cdot\|_{u,\zeta}$, and hence, by
\eqref{eq:jbound-graph-comparison}, with respect
to $\|\cdot\|_{H_u^1}$.

Fix $f\in H_u^1$ and $\zeta$, and set
$K=\operatorname{supp}k_u$.
The continuity established above shows that
$n\mapsto k_u(n)\pi_{u,\zeta}(n)f$ is a continuous
$H_u^1$-valued function with compact support.
In particular, it is strongly measurable.
Moreover, since $K$ is compact,
\begin{align}
\int_{N^u}\|k_u(n)\pi_{u,\zeta}(n)f\|_{H_u^1}\,\rd n
\leq \left(\sup_{n\in K}\|\pi_{u,\zeta}(n)f\|_{H_u^1}\right)
\int_K |k_u(n)|\,\rd n 
<\infty.
\end{align}
Since $H_u^1$ is a Banach space, these properties
ensure that $\displaystyle \int_{N^u}k_u(n)\pi_{u,\zeta}(n)f\,\rd n$ 
exists as an $H_u^1$-valued Bochner integral.
The continuous inclusion $H_u^1\hookrightarrow L^2(m)$
ensures that this integral agrees with $H_{u,\zeta}f$
as originally defined in $L^2(m)$.
In particular, $H_{u,\zeta}f\in H_u^1$. 

By the definition of $\|\cdot\|_{u,\zeta}$ and
\eqref{eq:jbound-graph-comparison}, we have 
\begin{align}
\|D_{U_j,\zeta}g\|_{L^2(m)}
\leq \|g\|_{u,\zeta}
\leq CB\|g\|_{H_u^1},
\quad g\in H_u^1.
\end{align}
Thus, for each fixed $\zeta$,
$D_{U_j,\zeta}:H_u^1\to L^2(m)$ is a bounded linear operator.
Since bounded linear operators commute with Bochner
integration, we may apply $D_{U_j,\zeta}$ to the
$H_u^1$-valued integral obtained above.
Using \eqref{jbound-(2)}, we obtain
\begin{align}
D_{U_j,\zeta}(I-H_{u,\zeta})f
&=D_{U_j,\zeta}f-\int_{N^u}k_u(n)
D_{U_j,\zeta}\pi_{u,\zeta}(n)f\,\rd n\nonumber \\
&=D_{U_j,\zeta}f-\int_{N^u}k_u(n)\pi_{u,\zeta}(n)
D_{\Ad(n^{-1})U_j,\zeta}f\,\rd n, \label{jbound-(3)}
\end{align}
where both integrals are taken in $L^2(m)$. 
On the fixed support of $k_u$, the operators
$\pi_{u,\zeta}(n)$ are uniformly bounded on $L^2(m)$
for $|\Re\zeta|\leq1$, and the linear maps
$\Ad(n^{-1})$ are uniformly bounded on $\mathfrak n^u$.
Thus, the triangle inequality and
\eqref{eq:jbound-derived-linearity} give
\begin{align}
&\sum_{j=1}^{d_u} \|D_{U_j,\zeta}(I-H_{u,\zeta})f\|_{L^2(m)}\\
\leq & \sum_{j=1}^{d_u}\|D_{U_j,\zeta}f\|_{L^2(m)}
+\int_{N^u}|k_u(n)|\sum_{j=1}^{d_u}\|\pi_{u,\zeta}(n)
D_{\Ad(n^{-1})U_j,\zeta}f\|_{L^2(m)}\,\rd n\\
\leq & C\sum_{j=1}^{d_u}\|D_{U_j,\zeta}f\|_{L^2(m)}.
\end{align} 
Combining this with \eqref{eq:jbound-average-L2} 
and the definition of $\|\cdot\|_{u,\zeta}$, we obtain
\begin{align}
\|(I-H_{u,\zeta})f\|_{u,\zeta}
&=\|(I-H_{u,\zeta})f\|_{L^2(m)}+\sum_{j=1}^{d_u}\|D_{U_j,\zeta} (I-H_{u,\zeta})f\|_{L^2(m)}\nonumber \\
&\leq C\sum_{j=1}^{d_u}
\|D_{U_j,\zeta}f\|_{L^2(m)},
\quad f\in H_u^1. \label{eq:jbound-average}
\end{align} 

We now apply this estimate to $E_\zeta(-D)f$. 
Applying \eqref{cov}, we obtain
\begin{align}
\pi_{u,\zeta}(\exp(rU))E_\zeta(-D)
=E_\zeta(-D) \pi_{u,\zeta}\bigl(a_D\exp(rU)a_{-D}\bigr)
=E_\zeta(-D) \pi_{u,\zeta}\bigl(\exp(r\Ad(a_D)U)\bigr).
\end{align}
For $f\in H_u^1$, we therefore have
\begin{align}
\frac{\pi_{u,\zeta}(\exp(rU))-I}{r}
E_\zeta(-D)f
=
E_\zeta(-D)
\frac{\pi_{u,\zeta}(\exp(r\Ad(a_D)U))-I}{r}f.
\end{align}
Since $E_\zeta(-D)$ is bounded on $L^2(m)$ and
$\Ad(a_D)U\in\mathfrak n^u$, the right-hand side
converges in $L^2(m)$ as $r\to0$.
It follows that
$E_\zeta(-D)f\in\Dom(D_{U,\zeta})$ and
\begin{align}\label{eq:jbound-derived-covariance}
D_{U,\zeta}E_\zeta(-D)f
=
E_\zeta(-D)D_{\Ad(a_D)U,\zeta}f.
\end{align}
Applying this argument to each $U_j$, we conclude
that $E_\zeta(-D)$ preserves $H_u^1$.

The contraction estimate on $\mathfrak n^u$ in \eqref{mix:eq:jordan-bound} 
shows that there exists $\chi>0$ such that 
\begin{align}
\left\|\left.\Ad(a_D)\right|_{\mathfrak n^u}\right\|_{\operatorname{op}}
\leq Ce^{-\chi D}, \quad D\geq0.
\end{align}
Combining this with \eqref{eq:jbound-derived-linearity}
and \eqref{eq:jbound-derived-covariance}, we obtain
\begin{align}
\sum_{j=1}^{d_u}
\|D_{U_j,\zeta}E_\zeta(-D)f\|_{L^2(m)}
&\leq e^{\tau_{\max}|\Re z|D}
\sum_{j=1}^{d_u}\|D_{\Ad(a_D)U_j,\zeta}f\|_{L^2(m)}\\
&\leq Ce^{(\tau_{\max}|\Re z|-\chi)D}
\sum_{j=1}^{d_u}\|D_{U_j,\zeta}f\|_{L^2(m)}.
\end{align}

Using \eqref{eq:jbound-adjoint},
\eqref{eq:jbound-graph-comparison}, and
\eqref{eq:jbound-average}, we therefore have
\begin{align}
\|J_z(D)^*f\|_{H_u^1}
&\leq CB \|(I-H_{u,\zeta})E_\zeta(-D)f\|_{u,\zeta}
\leq CB\sum_{j=1}^{d_u}\|D_{U_j,\zeta}E_\zeta(-D)f\|_{L^2(m)}\\
&\leq CB e^{(\tau_{\max}|\Re z|-\chi)D}
\sum_{j=1}^{d_u}\|D_{U_j,\zeta}f\|_{L^2(m)}
\leq CB^2e^{(\tau_{\max}|\Re z|-\chi)D} \|f\|_{H_u^1}.
\end{align}
Hence, we conclude that 
\begin{align}\label{eq:jbound-Hu1}
\|J_z(D)^*\|_{H_u^1\to H_u^1} \leq CB^2e^{(\tau_{\max}|\Re z|-\chi)D}.
\end{align}
Interpolating \eqref{eq:jbound-L2} and
\eqref{eq:jbound-Hu1}, with
$S_q=[L^2(m),H_u^1]_q$, gives
\begin{align}\label{eq:jbound-positive}
\|J_z(D)^*\|_{S_q\to S_q}
\leq \|J_z(D)^*\|_{L^2(m)\to L^2(m)}^{1-q} \|J_z(D)^*\|_{H_u^1\to H_u^1}^{q}
\leq CB^{2q} e^{(\tau_{\max}|\Re z|-q\chi)D}.
\end{align}
For $f\in L^2(m)$ and $g\in S_q$, we have 
\begin{align}
|\langle g,J_z(D)f\rangle_m|
=|\langle J_z(D)^*g,f\rangle_m|
\leq \|J_z(D)^*g\|_{S_q}\|f\|_V
\leq CB^{2q} e^{(\tau_{\max}|\Re z|-q\chi)D} \|g\|_{S_q}\|f\|_V.
\end{align}
Taking the supremum over $\|g\|_{S_q}\leq1$, we obtain
\begin{align}
\|J_z(D)f\|_V
\leq CB^{2q}
e^{(\tau_{\max}|\Re z|-q\chi)D}\|f\|_V.
\end{align}
Since $L^2(m)$ is dense in $V$, $J_z(D)$ has a
unique bounded extension to $V$.
This proves \eqref{J}.

Finally, fix $D\geq1$.
The function $\Theta_D$ is bounded, and the functions
$b_n^u$ are uniformly bounded for
$n\in\operatorname{supp}k_u$.
The exponential power series in
\eqref{mix:eq:weighted-evolution} and
\eqref{mix:eq:averages} therefore show that
$z\mapsto J_z(D)$ is holomorphic in the
$L^2(m)\to L^2(m)$ operator norm.
The bound \eqref{J} is locally uniform in $z$ on $|\Re z|<d$.
For $f\in V$, choose $f_j\in L^2(m)$ with $f_j\to f$ in $V$.
For every compact subset $K$ of this strip,
\begin{align}
\sup_{z\in K}\|J_z(D)f_j-J_z(D)f\|_V \leq C_{K,D}\|f_j-f\|_V\to0.
\end{align}
Since the embedding $L^2(m)\hookrightarrow V$ is continuous,
each map $z\mapsto J_z(D)f_j$ is holomorphic with values in $V$.
The convergence $J_z(D)f_j\to J_z(D)f$ is uniform
on every compact subset of the strip $|\Re z|<d$.
Thus, $z\mapsto J_z(D)f$ is holomorphic with values in $V$ for every $f\in V$.

To establish holomorphy in the operator norm,
fix $z_0$ in this strip and choose $R>0$ such that
the closed disk $|z-z_0|\leq R$ is contained in the strip. 
For $|\xi-z_0|=R$, we have 
$|\Im\xi|\leq|\Im z_0|+R$ and $|\Re\xi|\leq|\Re z_0|+R$.
Since $D$ is fixed, \eqref{J} therefore gives
\begin{align}
\sup_{|\xi-z_0|=R} \|J_\xi(D)\|_{V\to V}
\leq C_{q,k_s,k_u}(2+|\Im z_0|+R)^{2q}
e^{(\tau_{\max}(|\Re z_0|+R)-q\chi)D}
=C_{z_0,R,D}<\infty.
\end{align} 
For each integer $k\geq0$, we define
\begin{align}
A_k f:=\frac{1}{2\pi i}\int_{|\xi-z_0|=R}
\frac{J_\xi(D)f}{(\xi-z_0)^{k+1}}\,\rd\xi,\quad f\in V,
\end{align}
where the circle is positively oriented and the integral
is a $V$-valued Bochner integral.
Each $A_k$ is a bounded linear operator on $V$, with
\begin{align}
\|A_k\|_{V\to V}
\leq C_{z_0,R,D}R^{-k}.
\end{align}
Consequently, the series
$\sum_{k=0}^{\infty}(z-z_0)^kA_k$
converges in the $V\to V$ operator norm,
uniformly on every smaller closed disk.
For each $f\in V$, the vector-valued Cauchy integral
formula identifies this series applied to $f$ with $J_z(D)f$.
Thus, we obtain 
\begin{align}
J_z(D)=\sum_{k=0}^{\infty}(z-z_0)^kA_k,
\quad |z-z_0|<R,
\end{align}
with convergence in the operator norm.
Since $z_0$ was arbitrary, $z\mapsto J_z(D)$ is
holomorphic in the $V\to V$ operator norm
throughout the strip.
This completes the proof. 
\end{proof}

\subsection{Two exact reconstruction identities}
\label{subsec:fixed-identities}

Retain the space $V$, the exponent $q$, and the constant
$\chi>0$ from Lemma \ref{jbound}, and let $d>0$ be a common
strip width for Lemmas \ref{basic} and \ref{jbound}.
Choose a constant $C_{q,k_s,k_u}\geq\max\{1,\tau_{\max}\}$
such that \eqref{J} reads
\begin{align}
\|J_z(D)\|_{V\to V}
\leq C_{q,k_s,k_u}B^{2q}e^{(\tau_{\max}|\Re z|-q\chi)D},
\quad |\Re z|<d,\quad D\geq1.
\end{align}
Fix $d_1>0$ sufficiently small that
\begin{align}
2d_1<d,\quad
2d_1(C_{q,k_s,k_u}+2\tau_{\max})\leq\frac{q\chi}{2},
\end{align}
and set $c=q\chi/2$.
For $b_0\in\R$, we put
\begin{align}
B_0=2+|b_0|,\quad 
\Omega_{b_0}=\{z\in\C:|\Re z|<2d_1,\ |\Im z-b_0|<1\},
\quad D=D_*+L\log B_0,
\end{align}
where $L,D_*\geq1$ will be chosen independently of $b_0$;
for each fixed $b_0$, $D$ is held fixed as $z$ varies in
$\Omega_{b_0}$.
On $\overline{\Omega_{b_0}}$, we have
\begin{align}
\frac12B_0
\leq |b_0|+1
\leq B=2+|\Im z|
\leq |b_0|+3
\leq\frac32B_0.
\end{align}
Since $2d_1<d$, every $z\in\overline{\Omega_{b_0}}$
satisfies $|\Re z|\leq2d_1<d$.
Thus, \eqref{J} applies throughout
$\overline{\Omega_{b_0}}$.
Using $B\leq\frac32B_0$ and the choice of $d_1$,
which ensures $2\tau_{\max}d_1-q\chi\leq-c$, we obtain
\begin{align}
\|J_z(D)\|_{V\to V}
\leq C_{q,k_s,k_u}
\left(\frac32B_0\right)^{2q}
e^{(2\tau_{\max}d_1-q\chi)D}
\leq C_{q,k_s,k_u}B_0^{2q}e^{-cD}
=C_{q,k_s,k_u}e^{-cD_*}B_0^{2q-cL}.
\end{align}
Choose $L$ so that $cL\geq2q$, and then choose $D_*$ sufficiently large that
\begin{align}
\sup_{z\in\overline{\Omega_{b_0}}}\|J_z(D)\|_{V\to V}<\frac12
\end{align}
for every $b_0\in\R$.
We may increase $L$ and $D_*$ below without losing this bound. Therefore,
\begin{align}
(I-J_z(D))^{-1}=\sum_{j=0}^{\infty}J_z(D)^j
\end{align}
converges uniformly in the operator norm on $V$, and
\begin{align}
\|(I-J_z(D))^{-1}\|_{V\to V}\leq2.
\end{align}
Since $J_z(D)$ is holomorphic on $\Omega_{b_0}$, the
inverse is also holomorphic there in operator norm.

The continuous inclusions
$L^2(m)\hookrightarrow V\hookrightarrow H_H^{-\rho}$,
Lemma \ref{basic}, and
\eqref{mix:eq:weighted-evolution} give
\begin{align}
\|T_z\|_{V\to L^2(m)}
&\leq C_{q,k_s,k_u}B_0^k,\\
\|E_z(D)\|_{L^2(m)\to L^2(m)}
+\|E_z(D)\|_{L^2(m)\to V}
&\leq C_{q,k_s,k_u}e^{\tau_{\max}|\Re z|D}.
\end{align}
Thus, the following operators are well defined:
\begin{align}
L_z&=T_z(I-J_z(D))^{-1}E_z(D): L^2(m)\to L^2(m),\\
W_z&=T_zE_z(D)T_z:L^2(m)\to L^2(m),\\
F_D(z)f&=\int_0^D E_z(t)(\tau f)\,\rd t, \quad f\in L^2(m).
\end{align}
Here, the inverse in $L_z$ acts on $V$, and the integral
defining $F_D(z)f$ is taken in $L^2(m)$.
In particular, we have
\begin{align}
\|L_z\|_{L^2(m)\to L^2(m)}+\|T_zE_z(D)\|_{L^2(m)\to L^2(m)}
&\leq C_{q,k_s,k_u}B_0^k e^{\tau_{\max}|\Re z|D},\\
\|F_D(z)\|_{L^2(m)\to L^2(m)}
&\leq \tau_{\max} \int_0^D e^{\tau_{\max}|\Re z|t}\,\rd t
\leq \tau_{\max}D e^{\tau_{\max}|\Re z|D}.
\end{align}
The families $L_z$ and $W_z$ are holomorphic in the
$L^2(m)\to L^2(m)$ operator norm on $\Omega_{b_0}$,
by the holomorphy of $T_z$ from Lemma \ref{basic},
of $E_z(D)$ from the exponential formula
\eqref{mix:eq:weighted-evolution}, and of
$(I-J_z(D))^{-1}$ established above, together with
the preceding continuous inclusions. 

We define a bounded linear operator $A_D(z)$ on $L^2(m)$ by
\begin{align}
A_D(z)f:=-\int_0^D \Theta_t E_z(t)(\tau f)\,\rd t,
\end{align}
where multiplication by $\Theta_t$ is understood
pointwise and the integral is taken in $L^2(m)$.
Since $|\Theta_t(x)|\leq D\tau_{\max}$, the Taylor
remainder estimate for the exponential gives
\begin{align}
\left|e^{-h\Theta_t(x)}-1+h\Theta_t(x)\right|
\leq \frac12|h|^2(D\tau_{\max})^2 e^{|h|D\tau_{\max}},
\quad 0\leq t\leq D.
\end{align}
Combining this with the unitarity of $R_{a_t}$, 
and $\|\tau f\|_{L^2(m)}\leq\tau_{\max}\|f\|_{L^2(m)}$,
we obtain, for every compact set $K\subset\C$,
\begin{align}
\|F_D(z+h)-F_D(z)-hA_D(z)\|_{L^2(m)\to L^2(m)}
\leq C_{D,K}|h|^2,
\quad z\in K,\quad |h|\leq1.
\end{align}
Thus, $F_D$ is differentiable in operator norm, with
\begin{align}
\frac{\rd}{\rd z}F_D(z)f
=-\int_0^D\Theta_t E_z(t)(\tau f)\,\rd t.
\end{align}
In particular, $F_D$ is holomorphic in operator norm
on $\Omega_{b_0}$. 

We next compare $L_z$ with $T_zE_z(D)$. 
Using the preceding bounds and \eqref{J}, we obtain
\begin{align}
\|L_z-T_zE_z(D)\|_{L^2(m)\to L^2(m)}
&\leq \|T_z(I-J_z(D))^{-1}E_z(D)-T_zE_z(D)\|_{L^2(m)\to L^2(m)}\\
&=\|T_z(I-J_z(D))^{-1}J_z(D)E_z(D)\|_{L^2(m)\to L^2(m)}\\
&\leq 2\|T_z\|_{V\to L^2(m)}\|J_z(D)\|_{V\to V}\|E_z(D)\|_{L^2(m)\to V}\\
&\leq C_{q,k_s,k_u}B_0^{k+2q}
e^{((C_{q,k_s,k_u}+\tau_{\max})|\Re z|-q\chi)D}.
\end{align}
By $W_zE_z(D)=(T_zE_z(D))^2$ and the following identity 
\begin{align}
L_z^2-W_zE_z(D)
=L_z\bigl(L_z-T_zE_z(D)\bigr)+\bigl(L_z-T_zE_z(D)\bigr)T_zE_z(D),
\end{align}
we deduce 
\begin{align}
\|L_z^2-W_zE_z(D)\|_{L^2(m)\to L^2(m)}
&\leq C_{q,k_s,k_u}B_0^{2k+2q}
e^{((C_{q,k_s,k_u}+2\tau_{\max})|\Re z|-q\chi)D}.
\end{align}
By our choice of $d_1$, both exponential factors above
are bounded by $e^{-cD}$ on $\overline{\Omega_{b_0}}$.
Setting $k'=2k+2q$, increasing $L$ so that $cL\geq k'$,
and then increasing $D_*$ gives
\begin{align}
C_{q,k_s,k_u}B_0^{k'}e^{-cD}
=C_{q,k_s,k_u}e^{-cD_*}B_0^{k'-cL}
<\frac1{32}
\end{align}
uniformly in $b_0$.
Consequently,
\begin{align}\label{approx}
\|L_z-T_zE_z(D)\|_{L^2(m)\to L^2(m)}+\|L_z^2-W_zE_z(D)\|_{L^2(m)\to L^2(m)}
\leq C_{q,k_s,k_u}B_0^{k'}e^{-cD}<\frac1{32},
\end{align}
and this bound can be made arbitrarily small by increasing $D_*$.

Let $f\in H^1(M)$ and $z\in\Omega_{b_0}$ with $\Re z>0$,
and set
\begin{align}
u=R(z)f,\quad w=H_{u,z}u.
\end{align}
Since $m$ and $\mu$ have equivalent $L^2$ norms, both $u$
and $w$ belong to $L^2(m)$, and hence to $V$.
Using \eqref{eq:finite-time-resolvent} and
$u=(I-H_{u,z})u+w$, we obtain
\begin{align}
u&=F_D(z)f+E_z(D)u
=F_D(z)f+E_z(D)(I-H_{u,z})u+E_z(D)H_{u,z}u\\
&=F_D(z)f+E_z(D)(I-H_{u,z})u+E_z(D)w
=F_D(z)f+J_z(D)u+E_z(D)w. 
\end{align} 
This implies that
\begin{align}\label{rec2}
u=(I-J_z(D))^{-1}
\bigl(F_D(z)f+E_z(D)w\bigr),
\quad\text{in }V.
\end{align}
On the other hand, the definition
$e_s(z)=(I-H_{s,z})R(z)$ gives
\begin{align}
w&=H_{u,z}H_{s,z}u+H_{u,z}(I-H_{s,z})u
=T_z u+H_{u,z}e_s(z)f\\
&=T_z(I-J_z(D))^{-1}\bigl(F_D(z)f+E_z(D)w\bigr)+H_{u,z}e_s(z)f\\
&=L_z w+T_z(I-J_z(D))^{-1}F_D(z)f+H_{u,z}e_s(z)f.
\end{align}
Thus,
\begin{align}\label{rec1}
(I-L_z)w
=T_z(I-J_z(D))^{-1}F_D(z)f
+H_{u,z}e_s(z)f,
\quad\text{in }L^2(m).
\end{align} 

The averaging operator $H_{u,z}$ satisfies 
$\|H_{u,z}\|_{L^2(m)\to L^2(m)}\leq C_{k_u}$
throughout the strip $\{z\in\C:|\Re z|<d\}$.
Since $2d_1<d$, this bound holds in particular
for all $z\in\overline{\Omega_{b_0}}$. 
Combined this with Lemma \ref{basic} and the preceding estimates, we conclude that 
\begin{align}
&\bigl\|T_z(I-J_z(D))^{-1}F_D(z)+H_{u,z}e_s(z)\bigr\|_{H^1(M)\to L^2(m)}\\
\leq &
C_q\|T_z\|_{V\to L^2(m)}
\|(I-J_z(D))^{-1}\|_{V\to V}
\|F_D(z)\|_{L^2(m)\to L^2(m)}\\
&\quad+
\|H_{u,z}\|_{L^2(m)\to L^2(m)}
\|e_s(z)\|_{H^1(M)\to L^2(m)}
\leq  C_{q,k_s,k_u}
\bigl(B_0^k D e^{2d_1\tau_{\max}D}+B_0\bigr), 
\end{align}
and 
\begin{align}
\|(I-J_z(D))^{-1}F_D(z)\|_{H^1(M)\to V}
&\leq  C_q\|(I-J_z(D))^{-1}\|_{V\to V}
\|F_D(z)\|_{L^2(m)\to L^2(m)}\\
&\leq C_{q,k_s,k_u}D e^{2d_1\tau_{\max}D},\\
\|(I-J_z(D))^{-1}E_z(D)\|_{L^2(m)\to V}
&\leq  \|(I-J_z(D))^{-1}\|_{V\to V}
\|E_z(D)\|_{L^2(m)\to V}\\
&\leq C_{q,k_s,k_u}e^{2d_1\tau_{\max}D}.
\end{align}
Since $D=D_*+L\log B_0$ and $B_0\geq2$,
\begin{align}
D e^{2d_1\tau_{\max}D}
=e^{2d_1\tau_{\max}D_*}(D_*+L\log B_0)B_0^{2d_1\tau_{\max}L}
\leq C_{d_1,L,D_*}B_0^{1+2d_1\tau_{\max}L}.
\end{align}
Hence all three operator norms are bounded by
$C_{q,k_s,k_u,d_1,L,D_*}B_0^{k''}$
for some fixed $k''\geq0$, with
$C_{q,k_s,k_u,d_1,L,D_*}$ and $k''$ independent of
$b_0$ and $z\in\Omega_{b_0}$. 

The holomorphy of $(I-J_z(D))^{-1}$, $E_z(D)$,
and $F_D(z)$ has been established above. 
Together with Lemma \ref{basic} for $T_z$ and $e_s(z)$
and the weighted-average formula \eqref{mix:eq:averages}
for $H_{u,z}$, this shows that every factor in the
three operators above is holomorphic in its
respective operator norm. 
The continuous inclusions $H^1(M)\hookrightarrow L^2(m)\hookrightarrow V$
allow these factors to be composed with the indicated domains and ranges.
Thus, taking their sums and compositions, all three
operators are holomorphic in their respective operator
norms throughout $\Omega_{b_0}$.

\subsection{Meromorphic continuation and pole orders}
\label{sec:fixed-merom}

The following lemma does not require the joint distribution
of the two endpoints to be absolutely continuous with
respect to product measure.
This is particularly useful when $H$ is a proper subgroup
of $G$.

For an operator-valued meromorphic family, the order of
a pole $z_*$ is the largest integer $j\geq1$ for which
the coefficient of $(z-z_*)^{-j}$ in its Laurent expansion
is nonzero.

Let $(\mathcal X,m)$ be a standard Borel probability space.
A {\bf Markov kernel} $P(x,\rd y)$ on $\mathcal X$ assigns
a probability measure $P(x,\cdot)$ to each $x\in\mathcal X$,
with $x\mapsto P(x,A)$ measurable for every Borel set
$A\subset\mathcal X$.
We say that $P$ preserves $m$ if
\begin{align}
\int_{\mathcal X}P(x,A)\,\rd m(x)=m(A)
\quad\text{for every Borel set }A\subset\mathcal X.
\end{align}
In this case, we use the same symbol $P$ for the {\bf Markov operator} 
on $L^2(m)$ defined by
\begin{align}
(Pf)(x)=\int_{\mathcal X}f(y)\,P(x,\rd y),
\quad f\in L^2(m),
\end{align}
where the integral is defined for $m$-almost every $x$.
Jensen's inequality and the invariance of $m$ give
\begin{align}
\|Pf\|_{L^2(m)}^2
\leq
\int_{\mathcal X}\int_{\mathcal X}
|f(y)|^2\,P(x,\rd y)\,\rd m(x)
=\|f\|_{L^2(m)}^2.
\end{align}
Thus, $P$ is a contraction on $L^2(m)$.

Next, we introduce the definition of the essential norm. 
For further results on the essential norm of a bounded operator on a Banach space, 
we refer the reader to \cite[Section IV.1.20]{EN00}. 

\begin{definition}
Let $(E,\|\cdot\|_E)$ and $(F,\|\cdot\|_F)$ be Banach spaces.
Denote by $\mathcal L(E,F)$ the space of bounded linear
operators from $E$ to $F$, equipped with the operator norm
\begin{align}
\|T\|_{E\to F}:=\sup_{\|u\|_E\leq1}\|Tu\|_F,
\quad T\in\mathcal L(E,F).
\end{align}
Let $\mathcal K(E,F)\subset\mathcal L(E,F)$ be the subspace
of compact operators, namely those operators for which
the image of the closed unit ball of $E$ has compact
closure in $F$.
For $A\in\mathcal L(E,F)$, its {\bf essential norm} is defined by
\begin{align}
\|A\|_{\mathrm{ess}}
:=\inf_{K\in\mathcal K(E,F)}
\|A-K\|_{E\to F}.
\end{align}
Thus, $\|A\|_{\mathrm{ess}}$ is the distance from $A$
to $\mathcal K(E,F)$ in the operator norm.
\end{definition} 

\begin{lemma}[Finite-rank approximation for weighted paths]
\label{ess}
Let $(\mathcal X,m)$ be a standard Borel probability space,
and let $P(x,\rd y)$ be a Markov kernel preserving $m$.
Set
\begin{align}
\Pi f=m(f)\one, \quad p(\rd x,\rd y)=m(\rd x)P(x,\rd y).
\end{align}
Suppose that
\begin{align}
\|P-\Pi\|_{L^2(m)\to L^2(m)}\leq r, \quad 0\leq r\leq1.
\end{align}
Let $w$ be a measurable function with $|w|\leq1$
almost everywhere with respect to $p$, 
and define a bounded linear operator $A:L^2(m)\to L^2(m)$ by 
\begin{align}
\langle g,Af\rangle_m
=\int_{\mathcal X\times\mathcal X}
w(x,y)\overline{g(x)}f(y)\,p(\rd x,\rd y),
\quad f,g\in L^2(m).
\end{align}
There is a constant $C_0>0$ such that, for
every two orthonormal families $f_1,\ldots,f_n$ and
$g_1,\ldots,g_n$ in $L^2(m)$,
\begin{align}\label{eq:rank-paths}
\frac1n\sum_{j=1}^n |\langle g_j,Af_j\rangle_m|
\leq n^{-1/2}+C_0r^{1/4}.
\end{align}
For every $\varepsilon>2C_0r^{1/4}$, there is a
finite-rank operator $K$ such that
\begin{align}
\operatorname{rank}K\leq4\varepsilon^{-2}, \quad
\|A-K\|_{L^2(m)\to L^2(m)}\leq\varepsilon.
\end{align}
In particular, the essential norm of $A$ satisfies 
$\|A\|_{\mathrm{ess}}\leq 2C_0r^{1/4}$.
\end{lemma} 

\begin{proof}
For every measurable set $E\subset\mathcal X$, we have
\begin{align}
p(E\times\mathcal X)
&=\int_E P(x,\mathcal X)\,m(\rd x)=m(E),\\
p(\mathcal X\times E)
&=\int_{\mathcal X}P(x,E)\,m(\rd x)=m(E),
\end{align}
where the first equality uses the fact that
$P(x,\mathcal X)=1$, and the second uses the assumption
that $P$ preserves $m$.
Thus, both marginals of $p$ equal $m$, and
the Cauchy--Schwarz inequality gives
\begin{align}
|\langle g,Af\rangle_m|
\leq \left(\int |g(x)|^2\,p(\rd x,\rd y)\right)^{1/2}
\left(\int |f(y)|^2\,p(\rd x,\rd y)\right)^{1/2}
=\|g\|_{L^2(m)}\|f\|_{L^2(m)}.
\end{align}
Thus, $A$ is a well-defined contraction on $L^2(m)$. 

Fix an integer $n\geq1$, and let
$f_1,\ldots,f_n$ and $g_1,\ldots,g_n$
be two orthonormal families in $L^2(m)$.
Thus, we have 
\begin{align}
\langle f_i,f_j\rangle_m=\langle g_i,g_j\rangle_m=\delta_{ij},
\quad 1\leq i,j\leq n,
\end{align}
where $\delta_{ij}=1$ if $i=j$ and $\delta_{ij}=0$ otherwise. 
Multiplying each $g_j$ by a scalar of modulus one,
we may assume that $\langle g_j,Af_j\rangle_m$ is nonnegative. Set
\begin{align}
F(y)=(f_1(y),\ldots,f_n(y)),\quad G(x)=(g_1(x),\ldots,g_n(x)).
\end{align}
Then, we have $\int \|F\|^2\,\rd m
=\int \|G\|^2\,\rd m=n$, and
\begin{align}
\sum_{j=1}^n|\langle g_j,Af_j\rangle_m|
=\left|\int w(x,y)\sum_{j=1}^n
f_j(y)\overline{g_j(x)}\,p(\rd x,\rd y)\right|
\leq \int |\langle G(x),F(y)\rangle_{\mathbb C^n}|\,p(\rd x,\rd y).
\end{align}
For $R>0$, truncate the lengths of these vectors by setting
\begin{align}
F_R(y)=\min\{1,R/\|F(y)\|\}\,F(y),\quad 
G_R(x)=\min\{1,R/\|G(x)\|\}\,G(x),
\end{align}
where $\|\cdot\|$ denotes the Euclidean norm 
and the multiplier is defined to be one when the
corresponding vector is zero. 
Define the nonnegative functions $d_F$ and $d_G$ by
\begin{align}
d_F(y):=\|F(y)-F_R(y)\|,\quad 
d_G(x):=\|G(x)-G_R(x)\|.
\end{align} 
Then we obtain 
\begin{align}
\|d_F\|_{L^1(m)}
&=\int \|F(y)-F_R(y)\|\,\rd m(y)
\leq\frac1R\int \|F(y)\|^2\,\rd m(y)=\frac nR,\\
\|d_F\|_{L^2(m)}
&=\left(\int \|F(y)-F_R(y)\|^2\,\rd m(y)\right)^{1/2}
\leq\left(\int \|F(y)\|^2\,\rd m(y)\right)^{1/2}
=\sqrt n.
\end{align}
The same bounds hold for $d_G$.
For nonnegative $a,b\in L^2(m)$, the hypothesis on $P$ gives 
\begin{align}
\int b(x)a(y)\,p(\rd x,\rd y)
&=\int b(x)\left(\int a(y)\,P(x,\rd y)\right)m(\rd x)
=\langle b,Pa\rangle_m \nonumber \\
&=m(b)m(a)+\langle b,(P-\Pi)a\rangle_m\nonumber \\
&\leq m(b)m(a)+\|P-\Pi\|_{L^2(m)\to L^2(m)}\|b\|_{L^2(m)}\|a\|_{L^2(m)}\nonumber \\
&\leq m(b)m(a)+r\|b\|_{L^2(m)}\|a\|_{L^2(m)}. \label{ess-(1)}
\end{align} 
Moreover, we have 
\begin{align} 
\left|\langle G(x),F(y)\rangle_{\mathbb C^n}
-\langle G_R(x),F_R(y)\rangle_{\mathbb C^n}\right|
&\leq \|G(x)\|\|F(y)-F_R(y)\|+\|G(x)-G_R(x)\|\|F_R(y)\|\notag\\
&= \|G(x)\|d_F(y)+\|F_R(y)\|d_G(x)\\
&\leq \|G(x)\|d_F(y)+\|F(y)\|d_G(x).
\end{align} 
Since $m$ is a probability measure, the Cauchy--Schwarz
inequality gives
\begin{align}
\int \|F(y)\|\,\rd m(y)
&\leq \left(\int \|F(y)\|^2\,\rd m(y)\right)^{1/2} =\sqrt n,\\
\int \|G(x)\|\,\rd m(x)
&\leq \left(\int \|G(x)\|^2\,\rd m(x)\right)^{1/2} =\sqrt n.
\end{align} 
Applying the preceding estimate with
$(a,b)=(d_F,\|G\|)$ and $(a,b)=(\|F\|,d_G)$,
and using the bounds established above, we obtain
\begin{align}
\sum_{j=1}^n|\langle g_j,Af_j\rangle_m|
&\leq \int |\langle G(x),F(y)\rangle_{\mathbb C^n}|
\,p(\rd x,\rd y) \nonumber\\
&\leq \int |\langle G_R(x),F_R(y)\rangle_{\mathbb C^n}|
\,p(\rd x,\rd y) \nonumber\\
&\quad+\int \|G(x)\|d_F(y)\,p(\rd x,\rd y)
+\int d_G(x)\|F(y)\|\,p(\rd x,\rd y) \nonumber\\
&\leq \int |\langle G_R(x),F_R(y)\rangle_{\mathbb C^n}|\,p(\rd x,\rd y)
+2\left(\sqrt n\,\frac nR+r\sqrt n\,\sqrt n\right)
\nonumber\\
&= \int |\langle G_R(x),F_R(y)\rangle_{\mathbb C^n}|\,p(\rd x,\rd y)
+\frac{2n^{3/2}}R+2rn.\label{eq:weighted-path-clipping}
\end{align} 

We next estimate the integral involving $F_R$ and $G_R$.
Write
\begin{align}
F_R(y)&=(F_{R,1}(y),\ldots,F_{R,n}(y)),\quad 
G_R(x)&=(G_{R,1}(x),\ldots,G_{R,n}(x))
\end{align}
for their coordinate representations.
For every $a=(a_1,\ldots,a_n)\in\mathbb C^n$,
the definition of $F_R$ and the orthonormality of
$f_1,\ldots,f_n$ give
\begin{align}
\int\left|\sum_{j=1}^n a_jF_{R,j}(y)\right|^2 \,\rd m(y)
\leq \int\left|\sum_{j=1}^n a_jf_j(y)\right|^2 \,\rd m(y)
=\sum_{j=1}^n|a_j|^2.
\end{align} 
Applying this with $a_j=\overline{G_{R,j}(x)}$
and then integrating in $x$ yields
\begin{align}
\int\!\!\int
|\langle G_R(x),F_R(y)\rangle_{\mathbb C^n}|^2
\,\rd m(y)\,\rd m(x)
\leq\int \|G_R\|^2\,\rd m\leq n.
\end{align}
Since $\|F_R(y)\|\leq R$ and $\int\|F_R(y)\|^2\,\rd m(y)\leq n$, we have
\begin{align}
\sum_{i,j=1}^n
\|F_{R,i}\overline{F_{R,j}}\|_{L^2(m)}^2
&=\int\sum_{i,j=1}^n
|F_{R,i}(y)|^2|F_{R,j}(y)|^2\,\rd m(y)\\
&=\int\|F_R(y)\|^4\,\rd m(y)
\leq R^2\int\|F_R(y)\|^2\,\rd m(y)
\leq R^2n.
\end{align}
The same estimate holds for $G_R$.
Expanding the square and using
$\|P-\Pi\|_{L^2(m)\to L^2(m)}\leq r$,
we therefore obtain
\begin{align}
&\left| \int |\langle G_R(x),F_R(y)\rangle_{\mathbb C^n}|^2\,p(\rd x,\rd y)
-\int\!\!\int |\langle G_R(x),F_R(y)\rangle_{\mathbb C^n}|^2 \,\rd m(y)\,\rd m(x)
\right| \nonumber\\
= & \left|\sum_{i,j=1}^n \left\langle G_{R,i}\overline{G_{R,j}},
(P-\Pi)(F_{R,i}\overline{F_{R,j}}) \right\rangle_m \right| 
\leq r\sum_{i,j=1}^n
\|G_{R,i}\overline{G_{R,j}}\|_{L^2(m)}
\|F_{R,i}\overline{F_{R,j}}\|_{L^2(m)} \nonumber\\
\leq & r\left(\sum_{i,j=1}^n
\|G_{R,i}\overline{G_{R,j}}\|_{L^2(m)}^2\right)^{1/2}
\left(\sum_{i,j=1}^n
\|F_{R,i}\overline{F_{R,j}}\|_{L^2(m)}^2\right)^{1/2}
\nonumber \leq rR^2n.
\end{align} 
For complex-valued $a,b\in L^2(m)$, the same calculation
as in \eqref{ess-(1)} gives
\begin{align}
\left|\int \overline{b(x)}a(y)\,p(\rd x,\rd y)
-\overline{m(b)}m(a)\right|
=|\langle b,(P-\Pi)a\rangle_m|
\leq r\|b\|_{L^2(m)}\|a\|_{L^2(m)}.
\end{align}
Applying this with
$a=F_{R,i}\overline{F_{R,j}}$
and $b=G_{R,i}\overline{G_{R,j}}$,
expanding the square, and using the preceding bounds,
we obtain
\begin{align}
&\int |\langle G_R(x),F_R(y)\rangle_{\mathbb C^n}|^2 \,p(\rd x,\rd y) \\
\leq & \int\!\!\int |\langle G_R(x),F_R(y)\rangle_{\mathbb C^n}|^2
\,\rd m(y)\,\rd m(x) 
+r\sum_{i,j=1}^n \|G_{R,i}\overline{G_{R,j}}\|_{L^2(m)}
\|F_{R,i}\overline{F_{R,j}}\|_{L^2(m)} \nonumber\\
\leq & n+r \left(\sum_{i,j=1}^n
\|G_{R,i}\overline{G_{R,j}}\|_{L^2(m)}^2\right)^{1/2}
\left(\sum_{i,j=1}^n \|F_{R,i}\overline{F_{R,j}}\|_{L^2(m)}^2\right)^{1/2}
\leq n+rR^2n.
\end{align} 
Since $p$ is a probability measure, the Cauchy--Schwarz
inequality and \eqref{eq:weighted-path-clipping} yield
\begin{align}
\frac1n\sum_{j=1}^n|\langle g_j,Af_j\rangle_m|
&\leq \frac1n\int |\langle G_R(x),F_R(y)\rangle_{\mathbb C^n}|\,p(\rd x,\rd y)
+\frac{2\sqrt n}R+2r \nonumber\\
&\leq \frac1n \left(
\int |\langle G_R(x),F_R(y)\rangle_{\mathbb C^n}|^2\,p(\rd x,\rd y)
\right)^{1/2} +\frac{2\sqrt n}R+2r \nonumber\\
&\leq \frac{\sqrt{n+rR^2n}}n +\frac{2\sqrt n}R+2r 
\leq n^{-1/2}+\frac{\sqrt r\,R}{\sqrt n}+\frac{2\sqrt n}R+2r.
\end{align}
For $0<r\leq1$, choosing $R=\sqrt n\,r^{-1/4}$ gives
\begin{align}
\frac1n\sum_{j=1}^n|\langle g_j,Af_j\rangle_m|
\leq n^{-1/2}+3r^{1/4}+2r
\leq n^{-1/2}+5r^{1/4}.
\end{align}
For $r=0$, letting $R\to\infty$ in the preceding
estimate gives the desired bound $n^{-1/2}$.
Thus, \eqref{eq:rank-paths} holds with $C_0=5$. 

To obtain a finite-rank approximation, write
$A=U|A|$ for the polar decomposition of $A$.
Here $|A|=(A^*A)^{1/2}$ is the unique nonnegative
self-adjoint square root of $A^*A$, 
where $A^*$ denotes the adjoint of $A$ on $L^2(m)$.
The operator $U:L^2(m)\to L^2(m)$ is a partial isometry:
it vanishes on $\ker A$ and restricts to an isometry
from $(\ker A)^\perp$ onto
$\overline{\operatorname{ran}A}$, 
where $\operatorname{ran}A=\{Af:f\in L^2(m)\}$. 
We set
\begin{align}
Q_\varepsilon:=\mathbf 1_{(\varepsilon,\infty)}(|A|).
\end{align}
Here $Q_\varepsilon$ is the orthogonal spectral projection
of $|A|$ corresponding to $(\varepsilon,\infty)$.
Its complement $I-Q_\varepsilon$ projects onto the spectral
subspace corresponding to $[0,\varepsilon]$, on which
$|A|$ has operator norm at most $\varepsilon$. 
If $f_1,\ldots,f_n$ is an orthonormal family in
$\operatorname{ran}Q_\varepsilon$, then
$Uf_1,\ldots,Uf_n$ is also orthonormal, and
\begin{align}
\langle Uf_j,Af_j\rangle_m
=\langle f_j,|A|f_j\rangle_m>\varepsilon.
\end{align}
For every $\varepsilon>2C_0r^{1/4}$, applying \eqref{eq:rank-paths} to these two families gives
\begin{align}
\varepsilon
<n^{-1/2}+C_0r^{1/4}
<n^{-1/2}+\frac{\varepsilon}{2}.
\end{align}
This implies that $n<4\varepsilon^{-2}$.
Since this holds for every finite orthonormal family
in $\operatorname{ran}Q_\varepsilon$, that space has
dimension at most $4\varepsilon^{-2}$.

Since $K=AQ_\varepsilon$, the preceding dimension estimate gives
$\operatorname{rank}K
\leq\operatorname{rank}Q_\varepsilon
\leq4\varepsilon^{-2}$. 
Moreover, $|A|$ is nonnegative and
$I-Q_\varepsilon=\mathbf 1_{[0,\varepsilon]}(|A|)$.
The spectral theorem (see \cite[Theorem VIII.6]{RS72}) therefore gives
\begin{align}
\bigl\|\,|A|(I-Q_\varepsilon)\,\bigr\|_{L^2(m)\to L^2(m)}
\leq\sup_{0\leq t\leq\varepsilon}t
=\varepsilon.
\end{align}
Using $A=U|A|$ and
$\|U\|_{L^2(m)\to L^2(m)}\leq1$, we conclude that
\begin{align}
\|A-K\|_{L^2(m)\to L^2(m)}
&=\|A(I-Q_\varepsilon)\|_{L^2(m)\to L^2(m)}
=\bigl\|U|A|(I-Q_\varepsilon)\bigr\|_{L^2(m)\to L^2(m)}\\
&\leq \|U\|_{L^2(m)\to L^2(m)}
\bigl\|\,|A|(I-Q_\varepsilon)\,\bigr\|_{L^2(m)\to L^2(m)}
\leq\varepsilon.
\end{align}  
Letting $\varepsilon\to2C_0r^{1/4}$ proves the assertion about the essential norm.
\end{proof}

\begin{theorem}[Continuation and local pole count]
\label{thm:fixed-merom}
Assume Hypothesis \ref{hyp:setup}, and let $Y$ and $\mu$ be as in \eqref{eq:measure}.
There exist $q,d,C_{q,k_s,k_u}>0$ and $k\geq0$ such that
\begin{align}
(z-Y)^{-1}P_\mu:H^1(M)\to H^{-q}(M)
\end{align}
has a meromorphic continuation from $\Re z>0$ to $\Re z>-d$. 
At every pole, each coefficient of a negative power
in the operator-valued Laurent expansion is a bounded
linear operator with finite-dimensional range. 
For every $b\in\R$, the sum of the orders of its poles in
\begin{align}
-d<\Re z\leq0,
\quad |\Im z-b|<1
\end{align}
is at most $C_{q,k_s,k_u}(2+|b|)^k$.
The same assertions hold for the uncentered family
$R(z)=(z-Y)^{-1}$.
\end{theorem}

\begin{proof}
Fix the exponent $q$ and the space $V$ from
Lemma \ref{jbound}.
In particular, $V$ is continuously embedded in $H^{-q}(M)$.
We first construct the continuation of the uncentered
family $R(z)$.

Let $d_1$ be the constant chosen in the construction
of \eqref{approx}.
Fix $b_0\in\R$ and set
\begin{align}
B_0=2+|b_0|,
\quad z_0=\delta+ib_0,
\quad D=D_*+L\log B_0,
\end{align}
where $\delta>0$ will be chosen independently of $b_0$.
Throughout this proof, $D$ is fixed as $z$ varies.
Choose $\delta$ sufficiently small that
\begin{align}
4\delta<1,
\quad 5\delta<2d_1.
\end{align}

Recall from Section \ref{subsec:fixed-identities} that
$\Omega_{b_0}=\{z\in\C:|\Re z|<2d_1,\ |\Im z-b_0|<1\}$.
For $|z-z_0|\leq4\delta$, we have
$|\Re z|\leq5\delta<2d_1$ and
$|\Im z-b_0|\leq4\delta<1$.
Thus the closed disk is contained in $\Omega_{b_0}$,
where $L_z$, $W_z$, and $F_D(z)$ are holomorphic
in their respective operator norms.
The reconstruction identities \eqref{rec1} and \eqref{rec2}
hold on the part of this disk where $\Re z>0$.

Put $P_D:=T_0R_{a_D}T_0$. 
Recall that $T_0=H_{u,0}H_{s,0}$ and $\Pi f=m(f)\one$. 
Recall that, for $\sigma\in\{s,u\}$,
\begin{align}
H_{\sigma,0}f(x)
=\int_{N^\sigma}k_\sigma(n)f(xn)\,\rd n,
\quad f\in L^2(m).
\end{align}
Since $k_\sigma\geq0$, the operator $H_{\sigma,0}$
maps nonnegative functions to nonnegative functions.
The normalization of $k_\sigma$ gives
\begin{align}
H_{\sigma,0}\one
=\left(\int_{N^\sigma}k_\sigma(n)\,\rd n\right)\one
=\one.
\end{align}
Moreover, right invariance of $m$ and Fubini's theorem yield
\begin{align}
m(H_{\sigma,0}f)
=\int_{N^\sigma}k_\sigma(n)\left(\int_M f(xn)\,\rd m(x)\right)\,\rd n 
=\int_{N^\sigma}k_\sigma(n)m(f)\,\rd n
=m(f).
\end{align}
Thus $H_{\sigma,0}$ is a Markov operator preserving $m$. 
Likewise, $R_{a_D}f(x)=f(xa_D)$ preserves nonnegativity,
and right invariance of $m$ gives
\begin{align}
R_{a_D}\one=\one,
\quad m(R_{a_D}f)=m(f).
\end{align}
Since these properties are preserved under composition,
$T_0=H_{u,0}H_{s,0}$ and $P_D=T_0R_{a_D}T_0$
are also Markov operators preserving $m$. 
By \eqref{unsigned}, we have 
\begin{align}\label{eq:fixed-merom-markov-gap}
r_D:=\|P_D-\Pi\|_{L^2(m)\to L^2(m)}
\leq C_{k_s,k_u} e^{-\gamma_0D}.
\end{align}
We take $D_*$ sufficiently large that $r_D\leq1$.

Recall that $T_z=H_{u,z}H_{s,z}$.
By the definitions of the averaging operators,
$P_Df(x)$ is obtained by integrating
$f(xn_1n_2a_Dn_3n_4)$ over
$n_1,n_3\in N^u$ and $n_2,n_4\in N^s$
against the probability measure
\begin{align}
k_u(n_1)k_s(n_2)k_u(n_3)k_s(n_4)
\,\rd n_1\,\rd n_2\,\rd n_3\,\rd n_4.
\end{align}
For $W_zf(x)=T_zE_z(D)T_zf(x)$, the same integrand
is multiplied by $e^{z\Psi_D(x;n_1,n_2,n_3,n_4)}$, where
\begin{align}
\Psi_D(x;n_1,n_2,n_3,n_4)
=b_{n_1}^u(x)+b_{n_2}^s(xn_1)-\Theta_D(xn_1n_2) 
+b_{n_3}^u(xn_1n_2a_D)+b_{n_4}^s(xn_1n_2a_Dn_3).
\end{align}
The first two cocycle terms come from the left copy
of $T_z$, and the last two come from the right copy.
The term $-\Theta_D(xn_1n_2)$ comes from the factor
$e^{-z\Theta_D}$ in $E_z(D)$. 
The cocycle terms are uniformly bounded on the fixed
kernel supports, and $0\leq\Theta_D\leq D\tau_{\max}$. 
Each path weight is of the form $e^{z\Psi}$,
where $\Psi$ is real and
$|\Psi|\leq C_{1,k_s,k_u}(D+1)$ for a constant
$C_{1,k_s,k_u}>0$ independent of $b_0$ and $D$.
Since $|\Re z|\leq5\delta$ on the disk,
$|e^{z\Psi}|=e^{(\Re z)\Psi}$ is at most
\begin{align}\label{eq:fixed-merom-weight-bound}
M_D=\exp\bigl(5C_{1,k_s,k_u}\delta(D+1)\bigr)
\end{align}
on $|z-z_0|\leq4\delta$.
Enlarging $C_{1,k_s,k_u}$ if necessary, we also have
\begin{align}\label{eq:fixed-merom-evolution-bound}
\|E_z(D)\|_{L^2(m)\to L^2(m)}\leq M_D.
\end{align}
To apply Lemma \ref{ess}, let $P_D(x,\rd y)$ be the
Markov kernel representing $P_D$, so that
\begin{align}
(P_Df)(x)=\int_M f(y)\,P_D(x,\rd y)
\end{align}
for every bounded measurable function $f:M\to\mathbb C$.
Here $P_D(x,\rd y)$ is a probability measure on $M$
for each $x\in M$.
We set
\begin{align}
p_D(\rd x,\rd y)=m(\rd x)P_D(x,\rd y).
\end{align} 
Write $\mathbf n=(n_1,n_2,n_3,n_4)$ and let $\kappa$
be the probability measure on
$\mathcal N=N^u\times N^s\times N^u\times N^s$ given by
\begin{align}
\rd\kappa(\mathbf n)
=k_u(n_1)k_s(n_2)k_u(n_3)k_s(n_4)
\,\rd n_1\,\rd n_2\,\rd n_3\,\rd n_4.
\end{align}
For a starting point $x\in M$, the corresponding endpoint is
\begin{align}
y_D(x,\mathbf n)=xn_1n_2a_Dn_3n_4.
\end{align}
Thus, when $x$ is distributed according to $m$ and
$\mathbf n$ according to $\kappa$, the joint distribution
of the starting point and the endpoint is $p_D$.
More precisely, for every Borel set $B\subseteq M\times M$,
\begin{align}
p_D(B)
=\int_{M\times\mathcal N}
\mathbf 1_B\bigl(x,y_D(x,\mathbf n)\bigr)
\,\rd(m\otimes\kappa)(x,\mathbf n).
\end{align}
We define a complex measure $\nu_z$ on $M\times M$ by
inserting the normalized weight into this integral:
\begin{align}
\nu_z(B)
=\int_{M\times\mathcal N}
\mathbf 1_B\bigl(x,y_D(x,\mathbf n)\bigr)
M_D^{-1}e^{z\Psi_D(x;\mathbf n)}
\,\rd(m\otimes\kappa)(x,\mathbf n).
\end{align}
The bound $|M_D^{-1}e^{z\Psi_D(x;\mathbf n)}|\leq1$ gives
\begin{align}
|\nu_z(B)|
\leq
\int_{M\times\mathcal N}
\mathbf 1_B\bigl(x,y_D(x,\mathbf n)\bigr)
\bigl|M_D^{-1}e^{z\Psi_D(x;\mathbf n)}\bigr|
\,\rd(m\otimes\kappa)(x,\mathbf n) 
\leq p_D(B).
\end{align}
Applying this inequality to the members of any finite
Borel partition of $B$ and taking the supremum over
such partitions yields
$|\nu_z|(B)\leq p_D(B)$, where $|\nu_z|$ denotes
the total variation measure of $\nu_z$.
In particular, $\nu_z$ is absolutely continuous
with respect to $p_D$.
The Radon--Nikodym theorem therefore provides a
measurable function $\omega_z$ such that
\begin{align}
\rd\nu_z=\omega_z\,\rd p_D,
\quad
|\omega_z|\leq1
\quad\text{$p_D$-almost everywhere}.
\end{align}
By the integral formula for $W_z$, for bounded measurable
functions $f,g:M\to\mathbb C$ we have
\begin{align}
\langle g,M_D^{-1}W_zf\rangle_m
&=\int_{M\times M}\overline{g(x)}f(y)
\,\nu_z(\rd x,\rd y) \nonumber\\
&=\int_{M\times M}
\omega_z(x,y)\overline{g(x)}f(y)
\,p_D(\rd x,\rd y).
\end{align}
Since both marginals of $p_D$ equal $m$, the
Cauchy--Schwarz inequality gives
\begin{align}
\int_{M\times M}|g(x)||f(y)|\,p_D(\rd x,\rd y)
\leq \|g\|_{L^2(m)}\|f\|_{L^2(m)}.
\end{align}
Consequently, the preceding pairing identity extends
by density to all $f,g\in L^2(m)$.
Thus $M_D^{-1}W_z$ has exactly the weighted-kernel
representation required in Lemma \ref{ess}, with
underlying Markov operator $P_D$ and $r=r_D$. 

Decrease $\delta$, if necessary, so that
$\displaystyle 10C_{1,k_s,k_u}\delta<\frac{\gamma_0}{4}$,
and set $\displaystyle \varepsilon_D=\frac1{64M_D^2}$.
Let $C_0$ be the constant in Lemma \ref{ess}.
By \eqref{eq:fixed-merom-markov-gap} and 
\eqref{eq:fixed-merom-weight-bound}, we have 
\begin{align}
\frac{2C_0r_D^{1/4}}{\varepsilon_D}
=128C_0M_D^2r_D^{1/4}
\leq C_{k_s,k_u,\delta}\exp
\left(\left(10C_{1,k_s,k_u}\delta-\frac{\gamma_0}{4}\right)D\right).
\end{align}
The last expression tends to zero as $D\to\infty$.
Increasing $D_*$ therefore ensures that
\begin{align}\label{eq:fixed-merom-admissible-tolerance}
\varepsilon_D>2C_0r_D^{1/4}\quad \text{ uniformly in }\quad b_0.
\end{align}
We increase $L$ and $D_*$, if necessary, so that
both the estimate
$\|J_z(D)\|_{V\to V}<\frac12$, obtained from \eqref{J},
and the estimates in \eqref{approx} hold throughout
$|z-z_0|\leq4\delta$. 

Recall that $z_0=\delta+ib_0$.
For $\sigma\in\{s,u\}$, the cocycle $b_n^\sigma$
is real-valued and satisfies
$\|b_n^\sigma\|_{L^\infty(m)}\leq C_{k_\sigma}$
for $n\in\operatorname{supp}k_\sigma$.
Consequently, the exponential factor in the definition
of $H_{\sigma,z_0}$ satisfies
\begin{align}
\left|e^{z_0b_n^\sigma(x)}\right|
=e^{\delta b_n^\sigma(x)}
\leq e^{\delta C_{k_\sigma}},
\quad n\in\operatorname{supp}k_\sigma,\quad x\in M.
\end{align}
This bound is independent of $b_0$.
Combining it with the unitarity of $R_n$ on $L^2(m)$
and the averaging formula \eqref{mix:eq:averages}, we obtain 
\begin{align}
\|T_{z_0}\|_{L^2(m)\to L^2(m)}\leq C_{k_s,k_u,\delta},
\end{align}
independently of $b_0$.
Since $\Re z_0=\delta>0$ and
$\Theta_D\geq D\tau_{\min}$,
\begin{align}
\|E_{z_0}(D)\|_{L^2(m)\to L^2(m)}
\leq e^{-\delta\tau_{\min}D}.
\end{align}
The first estimate in \eqref{approx} consequently gives
\begin{align}\label{eq:fixed-merom-center-contraction}
\|L_{z_0}\|_{L^2(m)\to L^2(m)}
\leq \|T_{z_0}E_{z_0}(D)\|_{L^2(m)\to L^2(m)} +\frac1{32}
\leq C_{k_s,k_u,\delta}e^{-\delta\tau_{\min}D}+\frac1{32}
<\frac14
\end{align}
after a further increase of $D_*$.
We now fix these choices of $\delta$, $L$, and $D_*$.
They depend only on $q,k_s,k_u$ and the underlying system,
and are independent of $b_0$.

For each $z$ with $|z-z_0|\leq4\delta$,
\eqref{eq:fixed-merom-admissible-tolerance} allows us to apply
Lemma \ref{ess} to $M_D^{-1}W_z$.
It gives a finite-rank operator
$\widetilde K_z:L^2(m)\to L^2(m)$ such that
\begin{align}
\operatorname{rank}\widetilde K_z \leq4\varepsilon_D^{-2},\quad 
\|M_D^{-1}W_z-\widetilde K_z\|_{L^2(m)\to L^2(m)} \leq\varepsilon_D.
\end{align}
We define $K_z:=M_D\widetilde K_zE_z(D)$. Then
\begin{align}
\|W_zE_z(D)-K_z\|_{L^2(m)\to L^2(m)}
\leq M_D\varepsilon_D \|E_z(D)\|_{L^2(m)\to L^2(m)}
\leq M_D^2\varepsilon_D
=\frac1{64}.
\end{align}
Combining this with \eqref{approx}, we obtain
\begin{align}
\|L_z^2-K_z\|_{L^2(m)\to L^2(m)}
&\leq \|L_z^2-W_zE_z(D)\|_{L^2(m)\to L^2(m)}
+\|W_zE_z(D)-K_z\|_{L^2(m)\to L^2(m)} \nonumber\\
&<\frac1{32}+\frac1{64}<\frac1{16}.\label{eq:fixed-merom-finite-rank}
\end{align}
Moreover, Lemma \ref{ess} also gives 
\begin{align}\label{eq:fixed-merom-approximant-rank}
\operatorname{rank}K_z
\leq4\varepsilon_D^{-2}
\leq C_3 M_D^4
\leq C_{q,k_s,k_u,\delta,L,D_*} B_0^{k_1}
\end{align}
for a fixed $k_1\geq0$.
Indeed, \eqref{eq:fixed-merom-weight-bound} and
$D=D_*+L\log B_0$ give
\begin{align}
M_D^4=e^{20C_{1,k_s,k_u}\delta(D_*+1)}
B_0^{20C_{1,k_s,k_u}\delta L},
\end{align}
so we may take $k_1=20C_{1,k_s,k_u}\delta L$. 
Here and below, constants may depend on the fixed choices
of $\delta$, $L$, and $D_*$, but not on $b_0$ or $z$.
No continuity of $K_z$ in $z$ is asserted or needed.

We next place the ranges of finitely many such
approximants in one fixed finite-dimensional space.
The family $L_z^2$ is holomorphic in operator norm
on a neighborhood of the closed disk of radius $4\delta$.
The first estimate in \eqref{approx}, 
the uniform $L^2(m)$ bounds for $T_z$, 
and \eqref{eq:fixed-merom-evolution-bound} give 
\begin{align}\label{eq:fixed-merom-square-bound}
\sup_{|z-z_0|\leq4\delta}
\|L_z^2\|_{L^2(m)\to L^2(m)}
\leq C_{k_s,k_u,\delta} M_D^2
\leq C_{q,k_s,k_u,\delta,L,D_*} B_0^{k_2}
\end{align}
for some fixed $k_2\geq0$. 
For $|z-z_0|\leq3\delta$, the circle $|\xi-z|=\delta$
lies in $|\xi-z_0|\leq4\delta$.
The operator-valued Cauchy integral formula and
\eqref{eq:fixed-merom-square-bound} therefore yield
\begin{align}\label{eq:fixed-merom-derivative-bound}
\sup_{|z-z_0|\leq3\delta}
\left\|\frac{\rd}{\rd z}L_z^2\right\|_{L^2(m)\to L^2(m)}
\leq\frac1\delta
\sup_{|\xi-z_0|\leq4\delta}\|L_\xi^2\|_{L^2(m)\to L^2(m)} 
\leq C_{q,k_s,k_u,\delta,L,D_*}B_0^{k_2}.
\end{align}

Choose a finite net $\mathcal Z$ in the closed disk
$|z-z_0|\leq3\delta$ such that every point is within
$c_{q,k_s,k_u,\delta,L,D_*}B_0^{-k_2}$ of a point of $\mathcal Z$.
Integrating the derivative along the line segment from $w$ to $z$
and using \eqref{eq:fixed-merom-derivative-bound}, we obtain
\begin{align}\label{eq:fixed-merom-net-error}
\|L_z^2-L_w^2\|_{L^2(m)\to L^2(m)}
&\leq |z-w|\sup_{0\leq t\leq1}
\left\|\left.\frac{\rd}{\rd\xi}L_\xi^2
\right|_{\xi=w+t(z-w)}\right\|_{L^2(m)\to L^2(m)} \nonumber\\
&\leq C_{q,k_s,k_u,\delta,L,D_*}B_0^{k_2}|z-w|
<\frac1{16}
\end{align}
whenever $w\in\mathcal Z$ satisfies
$|z-w|\leq c_{q,k_s,k_u,\delta,L,D_*}B_0^{-k_2}$,
provided $c_{q,k_s,k_u,\delta,L,D_*}>0$
is chosen sufficiently small. 

To construct such a finite set $\mathcal Z$, we put
\begin{align}
h=c_{q,k_s,k_u,\delta,L,D_*}B_0^{-k_2}.
\end{align}
Choose $\mathcal Z$ to be maximal among subsets of
the disk whose distinct points have distance at least $h$.
By maximality, every point $z$ of the disk satisfies
$|z-w|\leq h$ for some $w\in\mathcal Z$;
otherwise, $z$ could be added to $\mathcal Z$.
The open disks of radius $h/2$ centered at the points
of $\mathcal Z$ are pairwise disjoint and lie in a
fixed larger disk. Comparing their areas gives 
\begin{align}
\#\mathcal Z\leq C_{q,k_s,k_u,\delta,L,D_*}(1+B_0^{2k_2}).
\end{align}
Let $Q$ be the orthogonal projection in $L^2(m)$
onto the finite-dimensional space
$\displaystyle \sum_{w\in\mathcal Z}\operatorname{ran}K_w$. 
The projection $Q$ may depend on $b_0$, but is fixed as $z$ varies.
By \eqref{eq:fixed-merom-approximant-rank} and the bound for
$\#\mathcal Z$, we may take $k_3=k_1+2k_2$ and obtain 
\begin{align}\label{eq:fixed-merom-common-rank}
n:=\operatorname{rank}Q
\leq\sum_{w\in\mathcal Z}\operatorname{rank}K_w
\leq C_{q,k_s,k_u,\delta,L,D_*} B_0^{k_3}.
\end{align}
Since $(I-Q)K_w=0$ and
$\|I-Q\|_{L^2(m)\to L^2(m)}\leq1$,
\eqref{eq:fixed-merom-net-error} and \eqref{eq:fixed-merom-finite-rank},
with $w\in\mathcal Z$ chosen so that $|z-w|\leq h$, give 
\begin{align}
\|(I-Q)L_z^2\|_{L^2(m)\to L^2(m)}
&\leq
\|L_z^2-L_w^2\|_{L^2(m)\to L^2(m)}
+\|L_w^2-K_w\|_{L^2(m)\to L^2(m)}\\
&<\frac{1}{16}+\frac{1}{16}<\frac14,
\quad |z-z_0|\leq3\delta.
\label{eq:fixed-merom-common-range}
\end{align}

Define 
\begin{align}
J'(z)=\bigl(I-(I-Q)L_z^2\bigr)^{-1}.
\end{align}
Here the prime is part of the notation and does not denote
differentiation of $J_z(D)$.
By \eqref{eq:fixed-merom-common-range}, the Neumann series
\begin{align}
J'(z)=\sum_{\ell=0}^\infty\bigl((I-Q)L_z^2\bigr)^\ell
\end{align}
converges uniformly in operator norm on $|z-z_0|\leq3\delta$.
Thus $J'$ is holomorphic on $|z-z_0|<3\delta$, continuous
on the closed disk, and satisfies
\begin{align}\label{eq:fixed-merom-neumann-bound}
\|J'(z)\|_{L^2(m)\to L^2(m)}
\leq\sum_{\ell=0}^\infty4^{-\ell}=\frac43.
\end{align}
On the fixed space $\operatorname{ran}Q$, define
\begin{align}
\mathcal M(z) =I_{\operatorname{ran}Q}
-\left.Q L_z^2J'(z)\right|_{\operatorname{ran}Q},\quad 
\Delta(z)=\det_{\operatorname{ran}Q}\mathcal M(z).
\end{align}
We equip $\operatorname{ran}Q$ with the inner product inherited
from $L^2(m)$. Since $Q$ is fixed, $\mathcal M$ and $\Delta$
are holomorphic on $|z-z_0|<3\delta$.
When $n=0$, we set $\Delta(z)=1$.

The identity
\begin{align}
I-L_z^2
=\bigl(I-Q L_z^2J'(z)\bigr)(J'(z))^{-1}
\end{align}
reduces inversion to the finite-dimensional operator
$\mathcal M(z)$.
Indeed, $Q L_z^2J'(z)$ has range in
$\operatorname{ran}Q$.
Whenever $\Delta(z)\ne0$, the equation
$(I-Q L_z^2J'(z))v=h$ implies $v-h\in\operatorname{ran}Q$.
Writing $v=h+u$ with $u\in\operatorname{ran}Q$ reduces it to
$\mathcal M(z)u=Q L_z^2J'(z)h$.
Conversely, a solution of this finite-dimensional equation
gives a solution of the original equation. Hence
\begin{align}
v=h+\mathcal M(z)^{-1}Q L_z^2J'(z)h,
\end{align}
where $\operatorname{ran}Q$ is identified with its
subspace in $L^2(m)$.
Consequently,
\begin{align}\label{eq:fixed-merom-inverse}
(I-L_z^2)^{-1}
=J'(z)+J'(z)\mathcal M(z)^{-1}Q L_z^2J'(z).
\end{align}

For $n\geq1$, the adjugate formula gives
\begin{align}
\mathcal M(z)^{-1}
=\frac{\operatorname{adj}\mathcal M(z)}{\Delta(z)}.
\end{align}
Thus, provided $\Delta$ is not identically zero,
\eqref{eq:fixed-merom-inverse} is meromorphic.
Its pole order at a zero of $\Delta$ is at most the
multiplicity of that zero.
Every coefficient of a negative Laurent power has
finite rank: the singular term in
\eqref{eq:fixed-merom-inverse} factors through the fixed
finite-dimensional space $\operatorname{ran}Q$,
and each negative Laurent coefficient is a finite sum of such factorizations.
If $n=0$, the inverse is holomorphic. 
Also, wherever $\Delta(z)\ne0$,
\begin{align}\label{eq:fixed-merom-first-inverse}
(I-L_z)^{-1}=(I+L_z)(I-L_z^2)^{-1}.
\end{align}
This follows because $I-L_z$ and $I+L_z$ commute
and their product is $I-L_z^2$.
Hence the same meromorphic and finite-rank conclusions
hold for $(I-L_z)^{-1}$.
This is the finite-dimensional reduction underlying
analytic Fredholm theory; see
\cite[Theorem C.8]{DZ}.

We now verify that $\Delta$ is nonzero at $z_0$
and estimate its zeros.
The orthogonal projection $Q$ has norm at most one, so
\eqref{eq:fixed-merom-center-contraction} and
\eqref{eq:fixed-merom-neumann-bound} give
\begin{align}
\|Q L_{z_0}^2J'(z_0)\|_{L^2(m)\to L^2(m)}
\leq\frac1{16}\frac43=\frac1{12}.
\end{align}
It follows that
\begin{align}
\|\mathcal M(z_0)v\|_{L^2(m)}
&=\|v-Q L_{z_0}^2J'(z_0)v\|_{L^2(m)} \nonumber\\
&\geq\|v\|_{L^2(m)}-\|Q L_{z_0}^2J'(z_0)v\|_{L^2(m)}
\geq\frac{11}{12}\|v\|_{L^2(m)},
\quad v\in\operatorname{ran}Q.
\end{align}
All singular values of $\mathcal M(z_0)$ are therefore
at least $11/12$, so
\begin{align}\label{eq:fixed-merom-determinant-lower}
|\Delta(z_0)|\geq(11/12)^n,
\quad
\log|\Delta(z_0)|\geq n\log(11/12).
\end{align}
In particular, $\Delta(z_0)\ne0$.

On the disk $|z-z_0|\leq3\delta$, the determinant
bound by the product of singular values gives
\begin{align}
|\Delta(z)|
\leq \|\mathcal M(z)\|_{\operatorname{ran}Q \to\operatorname{ran}Q}^{\,n}
\leq \left(1+\frac43 \|L_z^2\|_{L^2(m)\to L^2(m)}\right)^n
\leq(C_{q,k_s,k_u,\delta,L,D_*}B_0^{k_2})^n.
\end{align}
Consequently,
\begin{align}\label{eq:fixed-merom-determinant-upper}
\log|\Delta(z)|\leq C_{q,k_s,k_u,\delta,L,D_*}n\log B_0.
\end{align}

Since $\Delta(z_0)\ne0$, its zeros are isolated and there
are only finitely many in $|z-z_0|\leq5\delta/2$.
We may therefore choose a radius $R\in(2\delta,5\delta/2)$ such that
$\Delta$ has no zeros on $|z-z_0|=R$. 
Writing $m_\zeta$ for the multiplicity of a zero
$\zeta$ of $\Delta$, Jensen's formula
\cite[(D.1.9)]{DZ}, together with
\eqref{eq:fixed-merom-determinant-lower} and
\eqref{eq:fixed-merom-determinant-upper}, gives
\begin{align}
\sum_{|\zeta-z_0|<R}
m_\zeta\log\frac{R}{|\zeta-z_0|}
&= \frac1{2\pi}\int_0^{2\pi}
\log|\Delta(z_0+Re^{i\theta})|\,\rd\theta
-\log|\Delta(z_0)|\\
&\leq C_{q,k_s,k_u,\delta,L,D_*}n\log B_0.
\end{align}
For $|\zeta-z_0|<3\delta/2$ and $R>2\delta$, we have
$\log(R/|\zeta-z_0|)\geq\log(4/3)$.
The other summands in Jensen's formula are nonnegative.
Dividing the preceding estimate by $\log(4/3)$ and using
\eqref{eq:fixed-merom-common-rank}, we obtain
\begin{align}\label{eq:fixed-merom-zero-count}
\sum_{|\zeta-z_0|<3\delta/2}m_\zeta
\leq C_{q,k_s,k_u,\delta,L,D_*}n\log B_0
\leq C_{q,k_s,k_u,\delta,L,D_*} B_0^{k_3}\log B_0.
\end{align}

We use \eqref{rec1} and \eqref{rec2} to transfer these
conclusions to the resolvent $R(z)=(z-Y)^{-1}$,
initially defined for $\Re z>0$.
For $\Delta(z)\ne0$ and $f\in H^1(M)$, define
\begin{align}\label{eq:fixed-merom-local-reconstruction}
w_z(f)
&=(I-L_z)^{-1}\left(T_z(I-J_z(D))^{-1}F_D(z)f+H_{u,z}e_s(z)f\right),\\
R_{b_0}(z)f
&=(I-J_z(D))^{-1}\left(F_D(z)f+E_z(D)w_z(f)\right).
\end{align}
By the estimates and holomorphy established in
Section \ref{subsec:fixed-identities}, the three families
\begin{align}
T_z(I-J_z(D))^{-1}F_D(z)+H_{u,z}e_s(z)
&:H^1(M)\to L^2(m),\\
(I-J_z(D))^{-1}F_D(z)&:H^1(M)\to V,\\
(I-J_z(D))^{-1}E_z(D)&:L^2(m)\to V
\end{align}
are holomorphic in their respective operator norms on $\Omega_{b_0}$.
Thus \eqref{eq:fixed-merom-local-reconstruction} is well defined
when $\Delta(z)\ne0$, with $w_z(f)\in L^2(m)$ and
$R_{b_0}(z)f\in V$.
It follows that
\begin{align}
R_{b_0}(z):H^1(M)\to V
\end{align}
extends meromorphically to $|z-z_0|<3\delta$.
All its negative Laurent coefficients have finite rank,
and its pole order at any point is at most the
multiplicity of the corresponding zero of $\Delta$.
Indeed, the only possibly singular factor in
\eqref{eq:fixed-merom-local-reconstruction} is $(I-L_z)^{-1}$,
whose pole orders and negative Laurent coefficients are controlled
by \eqref{eq:fixed-merom-inverse} and
\eqref{eq:fixed-merom-first-inverse}.
Multiplication by the other, holomorphic factors does not
increase a pole order. Each resulting negative Laurent coefficient
is a finite sum of compositions of bounded operators with
finite-rank operators, and therefore still has finite rank.

By \eqref{eq:fixed-merom-center-contraction} and
the operator-norm continuity of $z\mapsto L_z$,
there exists an open disk $\mathcal U$ centered at $z_0$
on which $I-L_z$ is invertible.
Since $\Re z_0=\delta>0$, we may shrink $\mathcal U$
so that $\mathcal U\subset\{z:\Re z>0\}$.
Moreover, $\Delta$ is continuous and $\Delta(z_0)\ne0$,
so, after shrinking $\mathcal U$ further, we have
\begin{align}
|\Delta(z)-\Delta(z_0)|<\frac12|\Delta(z_0)|,
\quad z\in\mathcal U.
\end{align}
The triangle inequality then gives
\begin{align}
|\Delta(z)|
\geq|\Delta(z_0)|-|\Delta(z)-\Delta(z_0)|
>\frac12|\Delta(z_0)|>0,
\quad z\in\mathcal U.
\end{align}

For $z\in\mathcal U$ and $f\in H^1(M)$, set
$u=R(z)f$ and $w=H_{u,z}u$.
Equation \eqref{rec1} and the invertibility of $I-L_z$
give $w=w_z(f)$.
Substituting this identity into \eqref{rec2}
and using the definition of $R_{b_0}(z)$, we obtain
\begin{align}
R_{b_0}(z)f=R(z)f,
\quad z\in\mathcal U,\quad f\in H^1(M).
\end{align} 
Recall that $R(z)=(z-Y)^{-1}$ is defined for $\Re z>0$
as a bounded operator on $L^2(\mu)$, and depends
holomorphically on $z$ in the $L^2(\mu)\to L^2(\mu)$
operator norm.
Since the $L^2(\mu)$ and $L^2(m)$ norms are equivalent,
the continuous inclusions
$H^1(M)\hookrightarrow L^2(m)\hookrightarrow V$
also give continuous inclusions
\begin{align}
H^1(M)\hookrightarrow L^2(\mu)\hookrightarrow V.
\end{align}
Composing $R(z)$ with these fixed inclusions shows
that $z\mapsto R(z)$ is holomorphic in the
$H^1(M)\to V$ operator norm on $\Re z>0$.

The family $R_{b_0}(z)$ is meromorphic on
$\{|z-z_0|<3\delta\}$ and agrees with $R(z)$
on the open neighborhood $\mathcal U$ constructed above.
The identity theorem for meromorphic operator families
therefore extends this equality throughout the connected set
\begin{align}
\{z\in\C:|z-z_0|<3\delta\}\cap\{z\in\C:\Re z>0\}.
\end{align}
Since $R(z)$ is holomorphic on this intersection,
any apparent poles of $R_{b_0}(z)$ in the intersection are removable.

As $b_0$ varies, these local continuations agree on
overlapping disks.
Indeed, the disks all have radius $3\delta$ and centers
on the line $\Re z=\delta$.
A nonempty intersection is connected and contains
a neighborhood of the midpoint of the two centers,
which lies in $\Re z>0$.
The local families agree there with the physical
resolvent, and hence agree throughout the intersection
by the identity theorem.
They therefore define a meromorphic continuation,
which we continue to denote by $R(z)$.

Set $d=\delta/4$. If $-d<\Re z\leq0$ and $|\Im z-b_0|\leq\delta/2$, then
\begin{align}
|z-z_0|^2
\leq(5\delta/4)^2+(\delta/2)^2
=\frac{29}{16}\delta^2
<\left(\frac{3\delta}{2}\right)^2.
\end{align}
Thus, \eqref{eq:fixed-merom-zero-count} bounds the sum of
the pole orders in this rectangle by
$C_{q,k_s,k_u,\delta,L,D_*}B_0^{k_3}\log B_0$. 
These rectangles, together with the original right
half-plane, give a continuation to $\Re z>-d$.

For a fixed $b\in\R$, the interval $|\Im z-b|<1$
can be covered by a number of intervals
$|\Im z-b_\nu|\leq\delta/2$ depending only on $\delta$.
Their centers can be chosen with $|b_\nu-b|\leq2$, so
\begin{align}
\frac12(2+|b|)\leq2+|b_\nu|\leq2(2+|b|).
\end{align}
Summing the local estimates and using
$\log(2+|b|)\leq2+|b|$ gives the following bound with $k=k_3+1$.
Since $\delta,L,D_*$ have been fixed in terms of
$q,k_s,k_u$ and the underlying system, we absorb their
dependence into $C_{q,k_s,k_u}$: 
\begin{align}
\sum_{\substack{z_*\text{ a pole of }R\\
-d<\Re z_*\leq0,\ |\Im z_*-b|<1}}
\operatorname{ord}_{z_*}R
\leq C_{q,k_s,k_u}(2+|b|)^k.
\end{align}
The continuous inclusion $V\hookrightarrow H^{-q}(M)$
preserves the asserted meromorphic continuation
and the finite-rank property of the singular coefficients.

Finally, recall that $P_\mu f=f-\mu(f)\one$.
The density of $\mu$ with respect to $m$ is smooth,
so $f\mapsto\mu(f)$ is a bounded functional on $L^2(m)$.
Since $H^1(M)\hookrightarrow L^2(m)$ and $\one\in H^1(M)$,
$P_\mu:H^1(M)\to H^1(M)$ is bounded.
Composing the continued family $R(z)$ with this fixed
operator therefore gives the continuation of $R(z)P_\mu$.
Such composition does not increase pole orders
and preserves finite rank of the negative Laurent coefficients.
This proves the theorem.
\end{proof}  

\subsection{Eigenfunctions and removal of imaginary-axis poles}

\begin{proposition}[Bounded physical frequencies]\label{prop:localstrip}
Assume Hypothesis \ref{hyp:setup}, and let $Y$ and $\mu$
be as in \eqref{eq:measure}.
Put $P_\mu f=f-\mu(f)\one$ and $R(z)=(z-Y)^{-1}$
for $\Re z>0$.
Let $q>0$ be the output Sobolev exponent in
Theorem \ref{thm:fixed-merom}.
For every $B_0\geq0$, the centered resolvent
$R(z)P_\mu$ extends holomorphically, in the operator norm
from $H^1(M)$ to $H^{-q}(M)$, to an open neighborhood of
$i[-B_0,B_0]$.
Moreover, the only eigenvalue of $Y$ on $L^2(\mu)$ is $0$,
and its eigenspace consists of the constant functions.
\end{proposition}

\begin{proof}
We first determine the $L^2(\mu)$ eigenfunctions of $Y$.
By \eqref{eq:homogeneous-correlation}, density of smooth
functions in $L^2(m)$, and unitarity of $R_{a_t}$,
the homogeneous flow is mixing and therefore ergodic. 
We will use the following consequence of distributional
differentiation. If $v,F\in L^2(m)$ and $Xv=F$ in distributions,
then, for every $\psi\in C^\infty(M,\C)$,
\begin{align}
\frac{\rd}{\rd t}\langle\psi,R_{a_t}v\rangle_m
&=-\langle X R_{a_{-t}}\psi,v\rangle_m
=\langle\psi,R_{a_t}F\rangle_m.
\end{align}
Integrating in $t$ and using density of smooth test functions gives
\begin{align}\label{eq:eigenfunction-weak-flow}
R_{a_t}v-v=\int_0^t R_{a_s}F\,\rd s
\quad\text{in }L^2(m),\quad t\in\R.
\end{align}
The integral is an $L^2(m)$-valued Bochner integral, with signed
orientation for $t<0$. By continuity of $s\mapsto R_{a_s}F$,
division by $t\ne0$ and passage to $t=0$ show that $v$ belongs
to the generator domain and that its generator derivative is $F$.

Now suppose that $v\in L^2(\mu)$ is invariant under $\phi_t$.
Then $v\in\Dom Y$ and $Yv=0$, so $Xv=\tau Yv=0$ in distributions.
The smooth positive density in \eqref{eq:measure} makes the
$L^2(m)$ and $L^2(\mu)$ norms equivalent.
Thus \eqref{eq:eigenfunction-weak-flow}, with $F=0$, gives
$R_{a_t}v=v$ for every $t\in\R$.
Ergodicity of the homogeneous flow implies that $v$ is constant.
Thus, the time-changed flow is also ergodic.

The Koopman group $f\mapsto f\circ\phi_t$ is strongly
continuous and unitary on $L^2(\mu)$, so its generator $Y$
is skew-adjoint. Hence any eigenvalue has the form $ib$
with $b\in\R$.
Suppose that $Yu=ibu$ for a nonzero $u\in\operatorname{Dom}Y$.
Then $u\circ\phi_t=e^{ibt}u$ in $L^2(\mu)$ for every $t$,
so $|u|$ is invariant. By ergodicity and $u\ne0$, its
almost-everywhere value is a positive constant.
After multiplying $u$ by the reciprocal of this constant,
we may assume that $|u|=1$ almost everywhere.
In particular, $\|u\|_{L^2(m)}=1$.
The equation $Xu=ib\tau u$ holds in distributions and has
an $L^2(m)$ right-hand side.
Applying \eqref{eq:eigenfunction-weak-flow} with $v=u$
and $F=ib\tau u$ shows that $u$ belongs to the domain
of the generator of $R_{a_t}$.
Differentiating $e^{-ib\Theta_t}R_{a_t}u$ in $L^2(m)$ gives
\begin{align}
\frac{\rd}{\rd t}\bigl(e^{-ib\Theta_t}R_{a_t}u\bigr)
&=e^{-ib\Theta_t}
\bigl(R_{a_t}Xu-ib(\tau\circ g_t)R_{a_t}u\bigr)=0.
\end{align}
Evaluating at $t=0$, we obtain
\begin{align}\label{eq:eigenfunction-homogeneous}
R_{a_t}u=e^{ib\Theta_t}u,\quad t\in\R.
\end{align}

Fix $n\in N^s$ and put $n_t=a_{-t}na_t$.
By $na_t=a_tn_t$, we obtain 
$(R_n-I)R_{a_t}=R_{a_t}(R_{n_t}-I)$.
The unitarity of $R_{a_t}$ therefore gives
\begin{align}\label{eq:eigenfunction-contracted-leg}
\|(R_n-I)R_{a_t}u\|_{L^2(m)}
&=\|R_{a_t}(R_{n_t}-I)u\|_{L^2(m)}
=\|(R_{n_t}-I)u\|_{L^2(m)}\to 0
\end{align}
as $t\to+\infty$, because $n_t\to e$ and right
translations are strongly continuous on $L^2(m)$.
By \eqref{eq:eigenfunction-homogeneous},
\begin{align}
(R_n-I)R_{a_t}u
=e^{ib\Theta_t}\bigl(e^{ib(R_n\Theta_t-\Theta_t)}R_nu-u\bigr).
\end{align}
Since $|e^{ib\Theta_t}|=1$, equation
\eqref{eq:eigenfunction-contracted-leg} shows that the expression
in parentheses tends to zero in $L^2(m)$.
By \eqref{core:eq:stable unstable-cocycle} and
Lemma \ref{core:lem:cocycle-regularity},
$R_n\Theta_t-\Theta_t\to b_n^s$ uniformly on $M$.
Moreover, $|e^{ibx}-e^{iby}|\leq |b||x-y|$ for $x,y\in \mathbb{R}$, so
\begin{align}
\bigl\|\bigl(e^{ib(R_n\Theta_t-\Theta_t)}-e^{ib b_n^s}\bigr)R_nu
\bigr\|_{L^2(m)}
\leq |b|\|R_n\Theta_t-\Theta_t-b_n^s\|_\infty
\to 0.
\end{align}
Thus, $e^{ib b_n^s}R_nu=u$ in $L^2(m)$. 
For fixed $n\in N^u$ and $t<0$, the identity
$R_{a_t}u=e^{ib\Theta_t}u$ and the relation
$R_nR_{a_t}=R_{a_t}R_{a_{-t}na_t}$ give
\begin{align}
\left\|R_nu-e^{-ib(R_n\Theta_t-\Theta_t)}u \right\|_{L^2(m)}
&=\left\|R_nR_{a_t}u-R_{a_t}u\right\|_{L^2(m)}\\
&=\left\|R_{a_t}(R_{a_{-t}na_t}-I)u\right\|_{L^2(m)}
=\left\|(R_{a_{-t}na_t}-I)u\right\|_{L^2(m)}.
\end{align}
Since $a_{-t}na_t\to e$ as $t\to-\infty$,
continuity of right translation in $L^2(m)$ shows that
the last expression tends to zero.
On the other hand, the uniform convergence
$R_n\Theta_t-\Theta_t\to b_n^u$ gives
\begin{align}
\left\|
e^{-ib(R_n\Theta_t-\Theta_t)}u-e^{-ib b_n^u}u
\right\|_{L^2(m)}
&\leq
|b|\left\|R_n\Theta_t-\Theta_t-b_n^u\right\|_{L^\infty(m)}
\|u\|_{L^2(m)}
\to 0.
\end{align}
Consequently, $R_nu=e^{-ib b_n^u}u$ in $L^2(m)$.
Therefore, for each fixed $n$, we have 
\begin{align}\label{eq:eigenfunction-leg}
R_nu=e^{-ib b_n^\sigma}u,\quad
n\in N^\sigma,\quad \sigma\in\{s,u\}.
\end{align} 

We next prove that $u\in H^1(M)$, first in the $H$-directions
and then in the complementary directions when $H\ne G$.
For $V\in\mathfrak n^\sigma$,
Lemma \ref{core:lem:cocycle-regularity} implies that
$r\mapsto b_{\exp(rV)}^\sigma$ is smooth with values in $C^\alpha(M)$.
Consequently, $r\mapsto e^{-ib b_{\exp(rV)}^\sigma}u$
is smooth with values in $L^\infty(m)$, since $|u|=1$.
Differentiating \eqref{eq:eigenfunction-leg} for $n=\exp(rV)$
therefore identifies every distributional derivative $V^ju$:
\begin{align}\label{eq:eigenfunction-pure-derivatives}
V^ju
=\left.\frac{\rd^j}{\rd r^j}
e^{-ib b_{\exp(rV)}^\sigma}\right|_{r=0}u,
\quad
\|V^ju\|_{L^\infty(m)}\leq C_{b,V,j},
\quad j\geq1.
\end{align}

Choose fixed bases of $\mathfrak n^s$ and $\mathfrak n^u$,
and denote their union by $V_1,\ldots,V_\ell$.
Their brackets generate $\mathfrak h$ by
Lemma \ref{lem:active-factors}.
In a product chart $x=x_i yh$, the fields $V_j$ act
only on $h$, and their expressions are independent of $y$.
At each bracket length, the span of their brackets has
constant dimension, since these are homogeneous fields.
Apply \cite[Theorem 2.1]{KS23} to the one-dimensional
distributions spanned by the individual fields $V_j$ on a local
$H$-orbit. Their brackets span its tangent space, and the constant
dimensions just noted verify condition \textup{(*)} in that theorem.
Every smooth field tangent to one of these distributions is
$a(h)V_j$. By the product rule, each power $(a(h)V_j)^p$ is a
finite sum of smooth coefficients times $V_j^a$, $1\leq a\leq p$.
Thus local $L^2$ bounds for all these pure derivatives suffice
for the regularity theorem; no mixed derivatives are assumed.

We also need the resulting estimate to be uniform in $y$.
Fix domains $O'\Subset O$ in the $h$-coordinates and a
smooth cutoff $\kappa$ supported in a compact subset $K\subset O$,
with $\kappa=1$ on a neighborhood of $\overline{O'}$.
These choices are fixed as part of the coordinate data.
Let $\mathcal E_K$ be the space of distributions $v$ supported in $K$
such that $v$ and $V_j^av$ belong to $L^2(O,\rd h)$ for every
$j$ and every integer $a\geq1$.
The seminorms
\begin{align}
p_N(v):=\|v\|_{L^2(O,\rd h)}
+\sum_{j=1}^{\ell}\sum_{a=1}^{N}
\|V_j^av\|_{L^2(O,\rd h)},\quad N\geq1,
\end{align}
make this a Fr\'echet space: completeness follows from
closedness of distributional differentiation.
The regularity theorem just applied shows that every
$v\in\mathcal E_K$ is smooth on $O$.
Hence restriction defines a linear map
$\mathcal E_K\to H^1(O')$.
If $v_n\to v$ in $\mathcal E_K$ and
$v_n|_{O'}\to w$ in $H^1(O')$, both limits hold in distributions
on $O'$, so $w=v|_{O'}$. This proves that the graph is closed.
The closed graph theorem makes the restriction map continuous.
Since the seminorms $p_N$ are increasing, this continuity gives
one integer $N\geq1$ and a constant $C>0$ such that
\begin{align}\label{eq:eigenfunction-plaque-estimate}
\|v\|_{H^1(O')}
\leq Cp_N(v)
=C\left(\|v\|_{L^2(O,\rd h)}
+\sum_{j=1}^{\ell}\sum_{a=1}^{N}
\|V_j^av\|_{L^2(O,\rd h)}\right),
\quad v\in\mathcal E_K.
\end{align}
The fields, domains, and cutoff in this estimate do not depend on $y$.
Write $\widetilde u_i(y,h)=u(x_i yh)$ in this chart,
and let $A$ be a fixed relatively compact transverse coordinate domain.
Because the fields $V_j$ act only in $h$, Fubini's theorem
applied to the distributional identities
\eqref{eq:eigenfunction-pure-derivatives} gives the corresponding
identities on almost every $h$-slice, simultaneously for all $j,a$.
For such $y$, put $v_y(h)=\kappa(h)\widetilde u_i(y,h)$.
The product rule gives
\begin{align}
V_j^a v_y(h)
=\sum_{p=0}^a\binom ap
(V_j^{a-p}\kappa)(h)(V_j^pu)(x_i yh).
\end{align}
Thus $v_y\in\mathcal E_K$ for almost every $y$.
Applying \eqref{eq:eigenfunction-plaque-estimate}, squaring,
and integrating in $y$, we obtain
\begin{align}
\int_A\|\widetilde u_i(y,\cdot)\|_{H^1(O')}^2\,\rd y
&\leq C\int_A p_N(v_y)^2\,\rd y \nonumber\\
&\leq C\left(\|u\|_{L^2(m)}^2
+\sum_{j=1}^{\ell}\sum_{a=1}^N
\|V_j^a u\|_{L^2(m)}^2\right)<\infty.
\end{align}
Here the smooth coordinate density of $m$ is bounded above
and below on the fixed chart supports.
Choose the smaller charts to cover $M$ and use a subordinate
smooth partition of unity. Multiplication by these cutoffs
preserves the displayed local $H^1$ bounds.
The norm definition \eqref{eq:leaf-sobolev-norm}, together with
approximation by smooth functions in these local Sobolev norms,
therefore gives $u\in H_H^1$.

If $H=G$, this already proves $u\in H^1(M)$.
Otherwise, let $Z\in\mathfrak p$, where $\mathfrak p$
is the commuting complementary ideal from
Lemma \ref{lem:active-factors}.
We first bound the derivatives $Zb_n^\sigma$, without
assuming any differentiability of $u$ in the $Z$-direction.
Fix a compact set $K_\sigma\subset N^\sigma$ and put
$Z_t=\Ad(a_{-t})Z$ and $n_t=a_{-t}na_t$.
By Lemma \ref{lem:active-factors}, $[\mathfrak h,\mathfrak p]=0$
and the projection of $X_h$ to $\mathfrak p$ is zero.
Thus, \eqref{mix:eq:jordan-bound} gives
$$
\|Z_t\|\leq C_Z(1+|t|)^J
$$ 
for a fixed integer $J\geq0$.
The identities $ZR_{a_t}=R_{a_t}Z_t$ and
$(R_n-I)R_{a_t}=R_{a_t}(R_{n_t}-I)$, together with
commutation of $Z$ with $R_n$, give
\begin{align}\label{eq:eigenfunction-transverse-integrand}
Z\bigl((R_n-I)R_{a_t}\tau\bigr)
&=(R_n-I)R_{a_t}(Z_t\tau)
=R_{a_t}(R_{n_t}-I)(Z_t\tau).
\end{align}
Fix a contraction rate $\chi>0$ as in \S \ref{subsec:jordan}.
In the contracting time direction,
$\|\log n_t\|\leq C_{K_\sigma}e^{-\chi|t|}$ uniformly for
$n\in K_\sigma$.
Integrating along $s\mapsto x\exp(s\log n_t)$, $0\leq s\leq1$,
and using smoothness of $\tau$, we obtain
\begin{align}
\bigl\|Z\bigl((R_n-I)R_{a_t}\tau\bigr)\bigr\|_\infty
\leq C\|\log n_t\|\|Z_t\tau\|_{C^1(M)} 
\leq C_{Z,K_\sigma}(1+|t|)^J e^{-\chi|t|},
\end{align}
where $t\geq0$ for $\sigma=s$ and $t\leq0$ for $\sigma=u$.
This is an integrable bound, uniform in $x$ and $n\in K_\sigma$.
We may therefore differentiate the integrals in
\eqref{core:eq:stable unstable-cocycle} along $Z$:
\begin{align}
Zb_n^s&=\int_0^\infty Z\bigl((R_n-I)R_{a_t}\tau\bigr)\,\rd t,
\quad n\in N^s,\\
Zb_n^u&=-\int_{-\infty}^0 Z\bigl((R_n-I)R_{a_t}\tau\bigr)\,\rd t,
\quad n\in N^u.
\end{align}
The integrals converge uniformly and give continuous functions.
In particular,
\begin{align}\label{eq:eigenfunction-transverse-phase}
\sup_{n\in K_\sigma}\|Zb_n^\sigma\|_\infty
\leq C_{Z,K_\sigma}<\infty.
\end{align}

For $r\in\R$, set
$w_r=(R_{\exp(rZ)}u)\overline u$.
Then $|w_r|=1$ almost everywhere.
Since $\exp(rZ)$ commutes with $n\in N^\sigma$,
equation \eqref{eq:eigenfunction-leg} gives
\begin{align}\label{eq:eigenfunction-phase-ratio}
R_nw_r
=R_{\exp(rZ)}(R_nu)\,\overline{R_nu} 
=e^{-ib(R_{\exp(rZ)}b_n^\sigma-b_n^\sigma)}w_r.
\end{align}
Fix probability densities $k_s,k_u$ satisfying the assumptions
of \eqref{eq:active-gap}, and now take
$K_\sigma=\operatorname{supp}k_\sigma$.
By \eqref{eq:eigenfunction-transverse-phase} and the
fundamental theorem of calculus along $\exp(rZ)$,
\begin{align}
R_{\exp(rZ)}b_n^\sigma-b_n^\sigma
=\int_0^r R_{\exp(sZ)}(Zb_n^\sigma)\,\rd s.
\end{align}
Using $|w_r|=1$ and $|e^{i\theta}-1|\leq|\theta|$ in
\eqref{eq:eigenfunction-phase-ratio}, 
for $n\in K_\sigma$ and $|r|\leq1$, we therefore obtain
\begin{align}\label{eq:eigenfunction-transverse-difference}
\|(R_n-I)w_r\|_{L^2(m)}
\leq |b|\|R_{\exp(rZ)}b_n^\sigma-b_n^\sigma\|_\infty 
\leq |b||r|\|Zb_n^\sigma\|_\infty
\leq C_{b,Z,k_s,k_u}|r|. 
\end{align}
Since $m(w_r)=\langle u,R_{\exp(rZ)}u\rangle_m$ and
$\|w_r\|_{L^2(m)}=1$, applying \eqref{eq:active-gap} to $w_r$
and then \eqref{eq:eigenfunction-transverse-difference} gives
\begin{align}\label{eq:eigenfunction-transverse-variance}
1-\left|\langle u,R_{\exp(rZ)}u\rangle_m\right|^2
&=1-|m(w_r)|^2
=\|w_r-m(w_r)\one\|_{L^2(m)}^2 \nonumber\\
&\leq C_{k_s,k_u}\sum_{\sigma=s,u}
\int_{N^\sigma}k_\sigma(n)\|(R_n-I)w_r\|_{L^2(m)}^2\,\rd n \nonumber\\
&\leq C_{b,Z,k_s,k_u}r^2,
\quad |r|\leq1.
\end{align}
Here we used $\int_{N^\sigma}k_\sigma(n)\,\rd n=1$;
the dependence on $H$ is part of the underlying system.

We now use \eqref{eq:eigenfunction-transverse-variance}
to prove differentiability of $u$ along $Z$.
The strongly continuous unitary group
$r\mapsto R_{\exp(rZ)}$ on $L^2(m)$ has a skew-adjoint
generator, also denoted by $Z$.
Let $E_Z$ be the projection-valued spectral measure of $-iZ$,
and define the scalar measure
\begin{align}
\nu(B)=\langle u,E_Z(B)u\rangle_m,
\quad B\subset\R\text{ a Borel set}.
\end{align}
Since $\|u\|_{L^2(m)}=1$, this is a probability measure. 
Since $-iZ$ is self-adjoint, the spectral theorem gives
\begin{align}
R_{\exp(rZ)}
=e^{ir(-iZ)}
=\int_\R e^{ir\xi}\,\rd E_Z(\xi).
\end{align}
Taking the $L^2(m)$ pairing with $u$ and recalling that
$\nu(B)=\langle u,E_Z(B)u\rangle_m$, we obtain
\begin{align}
\langle u,R_{\exp(rZ)}u\rangle_m
=\int_\R e^{ir\xi}\,\rd\nu(\xi).
\end{align}
By Fubini's theorem, the squared modulus of this integral is
the integral of $e^{ir(\xi-\eta)}$ against $\nu\otimes\nu$.
Its imaginary part vanishes by interchange of $\xi$ and $\eta$.
Consequently,
\begin{align}\label{eq:eigenfunction-spectral-variance}
1-\left|\int_\R e^{ir\xi}\,\rd\nu(\xi)\right|^2
=\int_\R\int_\R
\bigl(1-\cos(r(\xi-\eta))\bigr)
\,\rd\nu(\xi)\,\rd\nu(\eta).
\end{align}
For $r\ne0$, the integrand divided by $r^2$ is nonnegative
and converges to $(\xi-\eta)^2/2$ as $r\to0$.
Fatou's lemma, \eqref{eq:eigenfunction-spectral-variance}, and
\eqref{eq:eigenfunction-transverse-variance} therefore give
\begin{align}
\frac12\int_\R\int_\R(\xi-\eta)^2
\,\rd\nu(\xi)\,\rd\nu(\eta)
\leq\liminf_{r\to0,\,r\ne0}
\frac{1-|\langle u,R_{\exp(rZ)}u\rangle_m|^2}{r^2} 
\leq C_{b,Z,k_s,k_u}.
\end{align}
Fubini's theorem provides $\eta_0\in\R$ for which
$\int(\xi-\eta_0)^2\,\rd\nu(\xi)<\infty$. Hence, we obtain 
\begin{align}
\int_\R \xi^2\,\rd\nu(\xi)
\leq
2\int_\R(\xi-\eta_0)^2\,\rd\nu(\xi)+2\eta_0^2
<\infty.
\end{align}
Since $\int_\R\xi^2\,\rd\nu(\xi)<\infty$, the spectral integral
\begin{align}
v_Z:=\int_\R i\xi\,\rd E_Z(\xi)u
\end{align}
defines an element of $L^2(m)$.
The inequality $|e^{ir\xi}-1|\leq |r\xi|$ and dominated
convergence give
\begin{align}
\left\|
\frac{R_{\exp(rZ)}u-u}{r}-v_Z
\right\|_{L^2(m)}^2
&=\int_\R
\left|\frac{e^{ir\xi}-1}{r}-i\xi\right|^2
\,\rd\nu(\xi)
\to0
\quad\text{as }r\to0.
\end{align}
By the definition of the generator domain, this proves
$u\in\Dom Z$ and $Zu=v_Z$. In particular,
\begin{align}
\|Zu\|_{L^2(m)}^2
=\int_\R\xi^2\,\rd\nu(\xi)<\infty.
\end{align}
This generator derivative agrees with the distributional
derivative along $Z$. Indeed, for every
$\varphi\in C^\infty(M,\mathbb C)$, unitarity gives
\begin{align}
\langle\varphi,Zu\rangle_m
&=\lim_{r\to0}
\left\langle
\frac{R_{\exp(-rZ)}\varphi-\varphi}{r},u
\right\rangle_m
=-\langle Z\varphi,u\rangle_m.
\end{align}
Applying this argument to a fixed basis of $\mathfrak p$
gives $L^2(m)$ derivatives of $u$ in all these directions.
The already proved inclusion $u\in H_H^1$ gives the same
conclusion for a fixed basis of $\mathfrak h$.
Since $\mathfrak g=\mathfrak h\oplus\mathfrak p$, the
combined basis defines homogeneous vector fields
$V_1,\ldots,V_d$, where $d=\dim M$, which form a basis
of $T_xM$ at every $x\in M$.

In a coordinate chart with coordinates $x_1,\ldots,x_d$,
we can therefore write
\begin{align}
\frac{\partial}{\partial x_a}
=\sum_{j=1}^d c_{aj}V_j,
\quad a=1,\ldots,d,
\end{align}
with smooth coefficients $c_{aj}$.
For a smooth cutoff $\chi$ supported compactly in this
chart, the distributional product rule gives
\begin{align}
\partial_{x_a}(\chi u)
=(\partial_{x_a}\chi)u
+\chi\sum_{j=1}^d c_{aj}V_ju.
\end{align}
All coefficients on the right-hand side are bounded
on the cutoff support, and $u,V_1u,\ldots,V_du$ belong to $L^2(m)$.
Since $m$ has a smooth positive density, its $L^2$ norm
is equivalent to the coordinate Lebesgue $L^2$ norm on this support.
Thus $\chi u$ has square-integrable first weak coordinate derivatives.
Applying this argument to a finite partition of unity proves $u\in H^1(M)$.

Since $u\in H^1(M)$ and $|u|=1$, its weak differential
$\rd u$ is square-integrable and
$\omega=-i\overline u\,\rd u$ is a well-defined $L^2$ one-form.
Write $u=v+iw$, with real-valued $v,w\in H^1(M)\cap L^\infty(m)$.
The identity $v^2+w^2=1$ and the Sobolev chain rule give, almost everywhere,
\begin{align}
v\,\rd v+w\,\rd w=0,\quad
\omega=v\,\rd w-w\,\rd v,\quad
\rd v=-w\omega,\quad \rd w=v\omega.
\end{align}
Thus $\omega$ is real-valued and
$\rd v\wedge\rd w=0$ almost everywhere.
Choose real-valued smooth functions $v_n,w_n$ converging
to $v,w$ in $H^1(M)$, and put
$\omega_n=v_n\,\rd w_n-w_n\,\rd v_n$.
For these smooth forms,
$\rd\omega_n=2\,\rd v_n\wedge\rd w_n$.
The $H^1$ convergence and the Cauchy--Schwarz inequality give
$\omega_n\to\omega$ and
$\rd v_n\wedge\rd w_n\to\rd v\wedge\rd w$ in $L^1$.
Passing to distributions and using
$\rd v\wedge\rd w=(-w\omega)\wedge(v\omega)=0$ yields
\begin{align}\label{eq:eigenfunction-closed-form}
\rd\omega=2\,\rd v\wedge\rd w=0.
\end{align} 

For vector fields $V,W\in\mathfrak g$,
equation \eqref{eq:eigenfunction-closed-form} gives
\begin{align}\label{eq:eigenfunction-closed-components}
V(\omega(W))-W(\omega(V))-\omega([V,W])=0
\end{align}
in the sense of distributions. 
Since $m$ is invariant under right translations, we have 
\begin{align} 
\int_M\varphi(x\exp(tV))\,\rd m(x)
=\int_M\varphi(x)\,\rd m(x),
\quad \varphi\in C^\infty(M,\mathbb C).
\end{align}
Differentiating at $t=0$ gives
$\int_M V\varphi\,\rd m=0$.
Consequently, for $F\in L^1(m)$, its distributional
derivative along $V$ satisfies
\begin{align}
\langle\varphi,VF\rangle_m
=-\int_M\overline{V\varphi}\,F\,\rd m,
\quad \varphi\in C^\infty(M,\mathbb C),
\end{align}
where the pairing on the left is understood
distributionally.
Taking $\varphi=1$ and using $V1=0$ gives
$\langle1,VF\rangle_m=0$.
The same argument applies to $W$.

Since $\omega(V),\omega(W)\in L^2(m)\subseteq L^1(m)$,
we may apply these identities to the first two terms
of \eqref{eq:eigenfunction-closed-components}.
Testing that equation against $1$ therefore yields
\begin{align}
0=\langle1,V(\omega(W))\rangle_m
-\langle1,W(\omega(V))\rangle_m
-\int_M\omega([V,W])\,\rd m 
=-\int_M\omega([V,W])\,\rd m.
\end{align}
Define a linear functional on $\mathfrak g$ by
\begin{align}
\ell(V):=\int_M\omega(V)\,\rd m.
\end{align}
We have just proved that $\ell([V,W])=0$ for every
$V,W\in\mathfrak g$.
Since $\mathfrak g$ is semisimple,
$\mathfrak g=[\mathfrak g,\mathfrak g]$:
every element of $\mathfrak g$ is a finite sum of brackets.
By linearity, $\ell$ therefore vanishes on all of
$\mathfrak g$, and in particular $\ell(X)=0$. 
On the other hand, the definition
$\omega=-i\overline u\,\rd u$, together with
$Xu=ib\tau u$ and $|u|=1$, gives
\begin{align}
\omega(X)=-i\overline u\,Xu=b\tau
\end{align}
almost everywhere. It follows that 
\begin{align}
0=\ell(X)=\int_M\omega(X)\,\rd m=b\,m(\tau).
\end{align}
Since $\tau>0$, we conclude that $b=0$.
The eigenfunction equation then gives $Xu=0$, and hence
$R_{a_t}u=u$ for every $t\in\R$.
By ergodicity of the homogeneous flow, $u$ is constant
$m$-almost everywhere.
Conversely, every constant function is an eigenfunction at zero. 
Thus, the eigenspace at zero consists precisely of the constant functions. 

We now remove the imaginary-axis poles.
For $b\in\R$, let $P_b$ be the orthogonal projection in
$L^2(\mu)$ onto $\ker(Y-ib)$. 
Let $E_Y$ be the spectral measure of the self-adjoint operator
$-iY$, so that $P_b=E_Y(\{b\})$.
For $a>0$, the spectral theorem represents $R(a+ib)$
by the multiplier $(a+i(b-\xi))^{-1}$.
Its modulus is at most $a^{-1}$.
Moreover, $a/(a+i(b-\xi))$ has modulus at most one
and converges pointwise to $\mathbf1_{\{b\}}(\xi)$ as $a\to 0$.
Dominated convergence with respect to the scalar spectral measure
of each $f\in L^2(\mu)$ therefore gives
\begin{align}\label{abel}
\|R(a+ib)\|_{L^2(\mu)\to L^2(\mu)}&\leq a^{-1},\quad a>0,\\
aR(a+ib)f&\to  P_bf, \quad\text{in }L^2(\mu), \quad \text{ as }a\to 0,
\quad f\in L^2(\mu).
\end{align}
The continuous inclusions
$H^1(M)\hookrightarrow L^2(\mu)\hookrightarrow H^{-q}(M)$ also give
\begin{align}\label{eq:eigenfunction-resolvent-bound}
\|R(a+ib)\|_{H^1(M)\to H^{-q}(M)}
\leq C_q\|R(a+ib)\|_{L^2(\mu)\to L^2(\mu)}
\leq C_q a^{-1},\quad a>0.
\end{align}
By Theorem \ref{thm:fixed-merom}, $R(z)$ is meromorphic
near $ib$.
If its Laurent expansion had a nonzero leading term
$A_{-j}(z-ib)^{-j}$ with $j\geq2$, then
$a^jR(a+ib)\to A_{-j}$ in the norm from $H^1(M)$ to $H^{-q}(M)$.
But \eqref{eq:eigenfunction-resolvent-bound} gives
\begin{align}
\|a^jR(a+ib)\|_{H^1(M)\to H^{-q}(M)}
\leq C_q a^{j-1}\to 0
\quad\text{as }a\to 0,
\end{align}
contradicting $A_{-j}\ne0$.
Thus every possible pole at $ib$ is simple.
Let $A_{-1}$ denote the coefficient of $(z-ib)^{-1}$,
with $A_{-1}=0$ if the family is holomorphic there.
The Laurent expansion gives $aR(a+ib)f\to A_{-1}f$ in $H^{-q}(M)$.
For the same $f\in H^1(M)$, equation \eqref{abel} gives convergence
to $P_bf$ in $L^2(\mu)$ and hence in $H^{-q}(M)$.
Uniqueness of the limit therefore yields
\begin{align}\label{eq:eigenfunction-residue}
A_{-1}f=P_bf,\quad f\in H^1(M).
\end{align}

We have proved that $P_b=0$ for $b\ne0$ and $P_0f=\mu(f)\one$.
By \eqref{eq:eigenfunction-residue}, the residue at $ib\ne0$
vanishes, so every such possible pole is removable.
At zero the residue is $P_0$, and
\begin{align}
P_0P_\mu f=\mu\bigl(f-\mu(f)\one\bigr)\one=0.
\end{align}
The projection $P_\mu$ is bounded on $H^1(M)$, so composition
of the Laurent expansion with $P_\mu$ removes the singular term
at zero as well.
The centered continuation is holomorphic near every
point of $i[-B_0,B_0]$.
A finite cover of this compact segment gives the
asserted open neighborhood.
\end{proof}

\subsection{Contraction at large frequencies and inversion}

We first prove that a holomorphic continuation of the
centered resolvent, with a polynomial bound on a fixed
strip, implies exponential decay of correlations.

\begin{proposition}[Inversion of a polynomially bounded resolvent]
\label{prop:strip-inversion}
Let $M$ be a compact smooth manifold, and let $Y$ be a
smooth vector field whose flow $\phi_t$ preserves a
probability measure $\mu$ with a smooth positive density.
Put $P_\mu f=f-\mu(f)\one$.
Suppose that
$R(z)P_\mu=(z-Y)^{-1}P_\mu$ extends holomorphically
to a neighborhood of the closed strip $|\Re z|\leq d_3$
and satisfies
\begin{align}
\|R(z)P_\mu\|_{H^{a_0}(M)\to H^{-q}(M)}
\leq C_{a_0,q,k_3,d_3}(2+|\Im z|)^{k_3},
\quad |\Re z|\leq d_3,
\end{align}
for some $a_0,q,k_3\geq0$ and $C_{a_0,q,k_3,d_3}>0$.
Let $N$ be an integer with $N>k_3+2$, and let $r$ be
an integer with $r\geq\max\{N+a_0,q\}$.
For every $0<d_4<\min\{1,d_3\}$, there exists $C'_{a_0,q,k_3,N,r,d_3,d_4}>0$
such that
\begin{align}
|\Corr_\mu(f,g;t)|
\leq C'_{a_0,q,k_3,N,r,d_3,d_4}e^{-d_4|t|}
\|f\|_{H^r(M)}\|g\|_{H^r(M)},
\quad t\in\R,
\end{align}
for all $f,g\in H^r(M)$.
The Sobolev norms may be defined using any fixed smooth
metric and smooth positive reference density.
\end{proposition}

\begin{proof}
We first take $f,g\in C^\infty(M,\mathbb C)$ with
$\mu(f)=0$.
Write $V_tf=f\circ\phi_t$. 
For $\Re z>0$, the Laplace representation
$R(z)f=\int_0^\infty e^{-zt}V_tf\,\rd t$
is an integral in $L^2(\mu)$.
Applying the continuous linear functional
$v\mapsto\langle g,v\rangle_\mu$ gives
\begin{align}
\int_0^\infty e^{-zt}\Corr_\mu(f,g;t)\,\rd t
=\int_0^\infty e^{-zt}\langle g,V_tf\rangle_\mu\,\rd t
=\langle g,R(z)f\rangle_\mu.
\end{align}
For a smooth function $v$ and $\Re z>0$, the identity
$R(z)(z-Y)v=v$ gives
\begin{align}
R(z)(1+Y)v
=R(z)\bigl((1+z)v-(z-Y)v\bigr)
=(1+z)R(z)v-v.
\end{align}
Applying this equality successively to $v=f,(1+Y)f,\ldots,(1+Y)^{N-1}f$ yields
\begin{align}\label{invert}
R(z)f=\sum_{j=0}^{N-1}\frac{(1+Y)^jf}{(1+z)^{j+1}}
+\frac{R(z)(1+Y)^Nf}{(1+z)^N}.
\end{align}
For a smooth function $v$, invariance of $\mu$ gives
\begin{align}
\mu(Yv)=\left.\frac{\rd}{\rd t}\right|_{t=0}
\int_M v\circ\phi_t\,\rd\mu=0.
\end{align}
Hence $\mu((1+Y)v)=\mu(v)$.
Since $\mu(f)=0$, induction shows that
\begin{align}\label{eq:inversion-centered-derivatives}
\mu((1+Y)^jf)=0,\quad
P_\mu(1+Y)^jf=(1+Y)^jf,\quad 0\leq j\leq N.
\end{align}
Fix $0<a<d_3$ and $0<d_4<\min\{1,d_3\}$, and define
\begin{align}
F_N(z)
=\frac{\langle g,R(z)P_\mu(1+Y)^Nf\rangle_\mu}
{(1+z)^N}.
\end{align}
For $z$ in the domain of continuation, the expression
$R(z)P_\mu(1+Y)^Nf$ belongs to $H^{-q}(M)$ and need
not belong to $L^2(\mu)$.
We therefore explain how the pairing in the definition
of $F_N(z)$ extends to such distributions.

Let $m_0$ be the fixed smooth positive measure used
to define the Sobolev duality.
We write $\langle v,u\rangle_{m_0}$ for the dual pairing
of $v\in H^q(M)$ with $u\in H^{-q}(M)$, which agrees
with $\int_M\overline v u\,\rd m_0$ when both functions
are smooth.
Since $\mu$ also has a smooth strictly positive density,
there is a smooth positive function $\rho_\mu$ such that
\begin{align}
\rd\mu=\rho_\mu\,\rd m_0,
\quad
\rho_\mu=\frac{\rd\mu}{\rd m_0}
\in C^\infty(M,(0,\infty)).
\end{align}
For smooth $g,u$, we have 
\begin{align}
\langle g,u\rangle_\mu
=\int_M\overline{g}\,u\,\rd\mu
=\int_M\rho_\mu\overline{g}\,u\,\rd m_0
=\langle\rho_\mu g,u\rangle_{m_0},
\end{align}
where the last equality uses that $\rho_\mu$ is real. 
Multiplication by the smooth function $\rho_\mu$ is
bounded on $H^q(M)$.
Consequently, for every $g\in H^q(M)$ and
$u\in H^{-q}(M)$, we can define
\begin{align}
\langle g,u\rangle_\mu
:=\langle\rho_\mu g,u\rangle_{m_0}.
\end{align}
This extends the usual $L^2(\mu)$ pairing and satisfies
\begin{align}\label{eq:inversion-dual-pairing}
|\langle g,u\rangle_\mu|
\leq \|\rho_\mu g\|_{H^q(M)}\|u\|_{H^{-q}(M)}
\leq C_q\|g\|_{H^q(M)}\|u\|_{H^{-q}(M)}.
\end{align}
Thus, $F_N$ is holomorphic on a neighborhood of
$-d_4\leq\Re z\leq a$: the numerator is holomorphic
by the assumed operator-norm continuation, and
$z=-1$ lies outside this strip because $d_4<1$.

The differential operator $(1+Y)^N$ has order at most $N$
and smooth coefficients, so
\begin{align}
\|(1+Y)^Nf\|_{H^{a_0}(M)}
\leq C_{a_0,N}\|f\|_{H^{a_0+N}(M)}.
\end{align}
Also, for $-d_4\leq\Re z\leq a$, we have 
\begin{align}
|1+z|^2
=(1+\Re z)^2+|\Im z|^2
\geq (1-d_4)^2+|\Im z|^2 
\geq\frac{(1-d_4)^2}{2}(1+|\Im z|)^2.
\end{align}
Combining these estimates with
\eqref{eq:inversion-dual-pairing},
\eqref{eq:inversion-centered-derivatives}, and the
assumed resolvent bound gives
\begin{align}\label{eq:regularized-laplace-bound}
|F_N(z)|
\leq C_{a_0,q,k_3,N,d_3,d_4}(1+|\Im z|)^{k_3-N}
\|f\|_{H^{a_0+N}(M)}\|g\|_{H^q(M)},
\quad -d_4\leq\Re z\leq a.
\end{align}
In particular, $F_N$ is absolutely integrable on each
vertical line in this strip.

For $j\geq0$ and $\Re z>0$, direct integration gives
\begin{align}
\int_0^\infty e^{-zt}e^{-t}\frac{t^j}{j!}\,\rd t
=\frac1{(1+z)^{j+1}}.
\end{align}
For $t\geq0$, define
\begin{align}
G_a(t)=e^{-at}\left(
\Corr_\mu(f,g;t)
-e^{-t}\sum_{j=0}^{N-1}\frac{t^j}{j!}
\langle g,(1+Y)^jf\rangle_\mu\right),
\end{align}
and set $G_a(t)=0$ for $t<0$.
The unitarity of $V_t$ bounds the correlation by
$\|f\|_{L^2(\mu)}\|g\|_{L^2(\mu)}$.
Since $a>0$, this implies $G_a\in L^1(\R,\rd t)$.
Taking the pairing with $g$ in \eqref{invert} and using
\eqref{eq:inversion-centered-derivatives}, we obtain
\begin{align}
\widehat G_a(b)
:=\int_\R e^{-ibt}G_a(t)\,\rd t
=F_N(a+ib).
\end{align}
By \eqref{eq:regularized-laplace-bound} and $N>k_3+2$,
this Fourier transform belongs to $L^1(\R,\rd b)$.
Moreover, $G_a$ is continuous for $t>0$.
Fourier inversion therefore gives, for every $t>0$,
\begin{align}\label{eq:regularized-laplace-inversion}
\Corr_\mu(f,g;t)
=e^{-t}\sum_{j=0}^{N-1}\frac{t^j}{j!}\langle g,(1+Y)^jf\rangle_\mu 
+\frac1{2\pi} \int_\R e^{(a+ib)t}F_N(a+ib)\,\rd b.
\end{align}
We now move the line of integration in
\eqref{eq:regularized-laplace-inversion} from
$\Re z=a$ to $\Re z=-d_4$.
For fixed $t>0$, the function $z\mapsto e^{zt}F_N(z)$
is holomorphic on a neighborhood of the rectangle
with vertices $a\pm iT$ and $-d_4\pm iT$.
On either horizontal side,
\eqref{eq:regularized-laplace-bound} gives
\begin{align}
&\left|\int_{-d_4}^a e^{(s\pm iT)t}F_N(s\pm iT)\,\rd s\right| \nonumber\\
\leq{}& C_{a_0,q,k_3,N,d_3,d_4}(a+d_4)e^{at}
(1+T)^{k_3-N}
\|f\|_{H^{a_0+N}(M)}\|g\|_{H^q(M)}
\to 0
\end{align}
as $T\to\infty$, since $k_3-N<0$.
Cauchy's theorem and absolute convergence on the two
vertical lines therefore give
\begin{align}
\int_\R e^{(a+ib)t}F_N(a+ib)\,\rd b
=\int_\R e^{(-d_4+ib)t}F_N(-d_4+ib)\,\rd b.
\end{align}
Hence, we obtain 
\begin{align}
\left|\frac1{2\pi}
\int_\R e^{(-d_4+ib)t}F_N(-d_4+ib)\,\rd b\right| 
\leq{}& C_{a_0,q,k_3,N,d_3,d_4}e^{-d_4t}
\|f\|_{H^{a_0+N}(M)}\|g\|_{H^q(M)}
\int_\R(1+|b|)^{k_3-N}\,\rd b \nonumber\\
\leq{}& C_{a_0,q,k_3,N,r,d_3,d_4}e^{-d_4t}
\|f\|_{H^r(M)}\|g\|_{H^r(M)}.
\end{align}
The integral is finite by the choice of $N$.
For $0\leq j<N$, the Cauchy--Schwarz inequality and
the differential-operator estimate give
\begin{align}
|\langle g,(1+Y)^jf\rangle_\mu|
&\leq\|g\|_{L^2(\mu)}\|(1+Y)^jf\|_{L^2(\mu)}
\leq C_{N,r}\|f\|_{H^r(M)}\|g\|_{H^r(M)},
\end{align}
where we used $r\geq N+a_0\geq j$.
Since $d_4<1$ and $j<N$,
$e^{-t}t^j\leq C_{j,d_4}e^{-d_4t}$ for $t\geq0$.
This proves the desired estimate for $t>0$.

For general smooth $f$, replace it by $P_\mu f$,
which does not change the correlation and is bounded
in $H^r(M)$ by $C_r\|f\|_{H^r(M)}$.
Invariance gives
\begin{align}
\Corr_\mu(f,g;-t)
=\overline{\Corr_\mu(g,f;t)},
\end{align}
so the same bound holds for negative time.
The case $t=0$ follows by continuity or Cauchy--Schwarz.
Finally, approximate $f,g\in H^r(M)$ by smooth functions
in the $H^r(M)$ norm.
The inclusion $H^r(M)\hookrightarrow L^2(\mu)$ and
the unitarity of $V_t$ imply convergence of the correlations
for each fixed $t$.
Passing to the limit in the estimate for smooth functions
proves the stated bound for all $f,g\in H^r(M)$
and all $t\in\R$. This completes the proof.
\end{proof}

We now verify the assumptions of
Proposition \ref{prop:strip-inversion}
for the physical resolvent, using a large-frequency
estimate for the averaging operator $T_{ib}$.

\begin{proposition}[A fixed-strip criterion for the physical resolvent]
\label{prop:physical-criterion}
Assume Hypothesis \ref{hyp:setup}, and let $Y$ and $\mu$
be as in \eqref{eq:measure}.
Let $H_{s,z},H_{u,z}$ be the averages in Lemma \ref{basic},
with fixed smooth symmetric probability densities of
sufficiently small compact support, and put
$T_z=H_{u,z}H_{s,z}$.
Suppose that there exist $C_{k_s,k_u,\epsilon,b_*},\epsilon,b_*>0$ such that
\begin{align}\label{eq:physical-high-frequency-assumption}
\|T_{ib}\|_{L^\infty(m)\to L^2(m)}
\leq C_{k_s,k_u,\epsilon,b_*}(2+|b|)^{-\epsilon},\quad |b|\geq b_*.
\end{align}
Let $q>0$ be chosen as in Lemma \ref{jbound}.
Then there exist $d_3,C'_{q,k_s,k_u,\epsilon,b_*}>0$ and $k_3\geq0$ such that
the centered resolvent $R(z)P_\mu$ is holomorphic,
in the operator norm from $H^1(M)$ to $H^{-q}(M)$,
on a neighborhood of the closed strip $|\Re z|\leq d_3$, 
and satisfies
\begin{align}
\|R(z)P_\mu\|_{H^1(M)\to H^{-q}(M)}
\leq C'_{q,k_s,k_u,\epsilon,b_*}(2+|\Im z|)^{k_3},
\quad |\Re z|\leq d_3.
\end{align} 
In particular, the time-changed flow satisfies
the exponential correlation estimate \eqref{mix}.
\end{proposition}

\begin{proof}
For $D\geq1$, retain the notation
$W_z=T_zE_z(D)T_z$.
We first prove
\begin{align}\label{physreturn}
\|W_{ib}\|_{L^2(m)\to L^2(m)}
\leq C_{k_s,k_u,\epsilon,b_*}B^{-\epsilon/2}+C_{k_s,k_u}e^{-\gamma_0D},
\quad B=2+|b|,\quad |b|\geq\max(1,b_*).
\end{align}
Fix $f\in L^2(m)$ with $\|f\|_{L^2(m)}=1$.
For $A\geq1$, define
\begin{align}
f_A=f\min\{1,A/|f|\},\quad h_A=f-f_A,
\end{align}
with $f_A=0$ wherever $f=0$.
Thus $h_A=0$ on $\{|f|\leq A\}$ and
$|h_A|=|f|-A$ on $\{|f|>A\}$, so
\begin{align}\label{eq:physical-truncation}
\|f_A\|_{L^\infty(m)}&\leq A,\quad
\|h_A\|_{L^2(m)}\leq\|f\|_{L^2(m)}=1,\\
\|h_A\|_{L^1(m)}
&=\int_{\{|f|>A\}}(|f|-A)\,\rd m
\leq A^{-1}\int_{\{|f|>A\}}|f|^2\,\rd m
\leq A^{-1}.
\end{align}
For $\sigma\in\{s,u\}$, the functions $b_n^\sigma$
are real-valued, so multiplication by $e^{ib b_n^\sigma}$
preserves the $L^2(m)$ norm.
The unitarity of $R_n$, the nonnegativity of $k_\sigma$,
and $\int k_\sigma\,\rd n=1$ therefore give
\begin{align}
\|H_{\sigma,ib}v\|_{L^2(m)}
&\leq\int_{N^\sigma}k_\sigma(n)
\|e^{ib b_n^\sigma}R_nv\|_{L^2(m)}\,\rd n
=\|v\|_{L^2(m)},\quad v\in L^2(m).
\end{align}
Hence $T_{ib}$ is a contraction on $L^2(m)$.
Also, $E_{ib}(D)=e^{-ib\Theta_D}R_{a_D}$ is unitary
because $\Theta_D$ is real-valued.
Using \eqref{eq:physical-high-frequency-assumption}, we obtain
\begin{align}\label{eq:physical-bounded-part}
\|W_{ib}f_A\|_{L^2(m)}
&=\|T_{ib}E_{ib}(D)T_{ib}f_A\|_{L^2(m)}
\leq\|T_{ib}f_A\|_{L^2(m)} \nonumber\\
&\leq C_{k_s,k_u,\epsilon,b_*}B^{-\epsilon}
\|f_A\|_{L^\infty(m)}
\leq C_{k_s,k_u,\epsilon,b_*}B^{-\epsilon}A.
\end{align}
Since $b_n^\sigma$ and $\Theta_D$ are real-valued,
the exponential weights in $H_{\sigma,ib}$ and
$E_{ib}(D)$ have modulus one.
Thus, using $k_\sigma\geq0$, we obtain, for every
$v\in L^2(m)$ and for $m$-almost every $x$,
\begin{align}
|(H_{\sigma,ib}v)(x)|
&=\left|\int_{N^\sigma}k_\sigma(n)e^{ib b_n^\sigma(x)}v(xn)\,\rd n \right| 
\leq\int_{N^\sigma}k_\sigma(n)|v(xn)|\,\rd n=(H_{\sigma,0}|v|)(x),\\
|(E_{ib}(D)v)(x)|
&=\left|e^{-ib\Theta_D(x)}v(xa_D)\right|
=|v(xa_D)|
=(R_{a_D}|v|)(x).
\end{align}
Since $H_{s,0},H_{u,0}$ and $R_{a_D}$ preserve
nonnegative functions, applying these inequalities
successively to the factors of $W_{ib}$ yields 
\begin{align}\label{eq:physical-pointwise-domination}
|W_{ib}h_A|
&=|H_{u,ib}H_{s,ib}E_{ib}(D)T_{ib}h_A|
\leq H_{u,0}H_{s,0}|E_{ib}(D)T_{ib}h_A| \nonumber\\
&=T_0R_{a_D}|H_{u,ib}H_{s,ib}h_A|
\leq T_0R_{a_D}H_{u,0}H_{s,0}|h_A|
=T_0R_{a_D}T_0|h_A|.
\end{align} 
Recall that $\Pi v=m(v)\one$ and $m(M)=1$.
In particular, $\|\Pi|h_A|\|_{L^2(m)}=\|h_A\|_{L^1(m)}$.
Combining \eqref{eq:physical-pointwise-domination},
\eqref{unsigned}, and \eqref{eq:physical-truncation}, we obtain
\begin{align}
\|W_{ib}h_A\|_{L^2(m)}
&\leq
\|(T_0R_{a_D}T_0-\Pi)|h_A|\|_{L^2(m)}
+\|\Pi|h_A|\|_{L^2(m)} \nonumber\\
&\leq C_{k_s,k_u}e^{-\gamma_0D}\|h_A\|_{L^2(m)}
+\|h_A\|_{L^1(m)}
\leq C_{k_s,k_u}e^{-\gamma_0D}+A^{-1}.
\end{align}
Together with \eqref{eq:physical-bounded-part} and
$f=f_A+h_A$, this gives
\begin{align}
\|W_{ib}f\|_{L^2(m)}
\leq C_{k_s,k_u,\epsilon,b_*}B^{-\epsilon}A
+A^{-1}+C_{k_s,k_u}e^{-\gamma_0D}.
\end{align}
Taking $A=B^{\epsilon/2}$ and then taking the supremum
over unit vectors proves \eqref{physreturn}.

Choose $d_1,L,D_*$ as in the construction of
\eqref{approx}, independently of $b_0$.
For $|b_0|\geq2\max\{1,b_*\}$, we put
\begin{align}\label{eq:physical-log-time}
B_0=2+|b_0|,\quad D=D_*+L\log B_0.
\end{align}
In the following argument, $D$ is held fixed as $z$ varies.
Recall that on
$$
\Omega_{b_0}=\{z:|\Re z|<2d_1,\ |\Im z-b_0|<1\}
$$
these choices give $\|J_z(D)\|_{V\to V}<1/2$
by \eqref{J}, and also give \eqref{approx}.
If $|b-b_0|\leq|b_0|/2$, then $|b|\geq\max\{1,b_*\}$ and
\begin{align}
\frac12B_0\leq 2+|b|\leq\frac32B_0.
\end{align}
Thus, \eqref{physreturn}, the unitarity of $E_{ib}(D)$,
and $e^{-\gamma_0D}=e^{-\gamma_0D_*}B_0^{-\gamma_0L}$ give
\begin{align}\label{eq:physical-imaginary-axis}
\|W_{ib}E_{ib}(D)\|_{L^2(m)\to L^2(m)}
\leq C_{k_s,k_u,\epsilon,b_*}B_0^{-\epsilon/2}
+C_{k_s,k_u}e^{-\gamma_0D_*}B_0^{-\gamma_0L} 
\leq C_{k_s,k_u,\epsilon,b_*,L}B_0^{-\eta},
\end{align}
where $\eta=\min\{\epsilon/2,\gamma_0L\}>0$. 
For all other real $b$, the same operator has norm
at most one by contractivity.

For unit vectors $f,g\in L^2(m)$, define
\begin{align}
F_{f,g}(z)
=e^{(z-ib_0)^2}\langle g,W_zE_z(D)f\rangle_m.
\end{align}
For fixed $D$, the formulas \eqref{mix:eq:averages}
and \eqref{mix:eq:weighted-evolution} show that
$H_{s,z},H_{u,z}$ and $E_z(D)$ are entire in the
$L^2(m)\to L^2(m)$ operator norm.
Indeed, the cocycles are uniformly bounded on the
fixed supports of $k_s,k_u$, and
$|\Theta_D|\leq D\tau_{\max}$.
The exponential power series in these formulas therefore
converge locally uniformly in operator norm.
Consequently, $W_zE_z(D)$ is entire as well.
Since the inner product is linear in its second variable,
$F_{f,g}$ is an entire scalar-valued function.

For real $a,b$, the additional exponential factor satisfies
\begin{align}\label{eq:physical-gaussian-modulus}
\left|e^{(a+i(b-b_0))^2}\right|
=e^{a^2-(b-b_0)^2}.
\end{align}
On the part of the imaginary axis where
$|b-b_0|\leq|b_0|/2$, use
\eqref{eq:physical-imaginary-axis} and
$e^{-(b-b_0)^2}\leq1$.
On the remaining part, use
$\|W_{ib}E_{ib}(D)\|_{L^2(m)\to L^2(m)}\leq1$
and $e^{-(b-b_0)^2}\leq e^{-b_0^2/4}$.
It follows that
\begin{align}\label{eq:physical-three-lines-inner}
\sup_{b\in\R}|F_{f,g}(ib)|
&\leq\max\{C_{k_s,k_u,\epsilon,b_*,L}B_0^{-\eta},
e^{-b_0^2/4}\}
\leq C_{k_s,k_u,\epsilon,b_*,L}B_0^{-\eta}.
\end{align}

For $|\Re z|\leq d_1$, recall that $b_n^\sigma$ is
real-valued and uniformly bounded for
$n\in\operatorname{supp}k_\sigma$, and that
$|\Theta_D(x)|\leq D\tau_{\max}$.
Thus, $|e^{z b_n^\sigma(x)}|=e^{(\Re z)b_n^\sigma(x)}$
and $|e^{-z\Theta_D(x)}|=e^{-(\Re z)\Theta_D(x)}$.
Using the definitions of $H_{\sigma,z}$ and $E_z(D)$,
the unitarity of right translations, and the triangle
inequality for the integral defining $H_{\sigma,z}$, we obtain 
\begin{align}
\|H_{\sigma,z}\|_{L^2(m)\to L^2(m)}
&\leq\int_{N^\sigma}k_\sigma(n)
e^{d_1\|b_n^\sigma\|_{L^\infty(m)}}\,\rd n
\leq C_{k_\sigma,d_1},\quad \sigma\in\{s,u\},\\
\|E_z(D)\|_{L^2(m)\to L^2(m)}
&\leq e^{\tau_{\max}|\Re z|D}.
\end{align}
there exist two factors $T_z$ and two factors $E_z(D)$
in $W_zE_z(D)=T_zE_z(D)T_zE_z(D)$.
Combining these bounds with
\eqref{eq:physical-gaussian-modulus} and
\eqref{eq:physical-log-time}, we obtain
\begin{align}\label{eq:physical-three-lines-outer}
\sup_{b\in\R}|F_{f,g}(\pm d_1+ib)|
&\leq C_{k_s,k_u,d_1}e^{2\tau_{\max}d_1D}
\leq C_{k_s,k_u,d_1,D_*}B_0^{2\tau_{\max}d_1L}.
\end{align}
The same estimates show that $F_{f,g}$ is bounded
on both closed strips $0\leq\Re z\leq d_1$
and $-d_1\leq\Re z\leq0$.
Applying Hadamard's three lines theorem (\cite[Lemma 1.3.5]{Gra-249}) 
separately to these strips, with boundary bounds
\eqref{eq:physical-three-lines-inner} and
\eqref{eq:physical-three-lines-outer}, gives
\begin{align}\label{eq:physical-three-lines-interior}
|F_{f,g}(a+ib)|
&\leq C_{k_s,k_u,\epsilon,b_*,L,D_*,d_1}
B_0^{-\eta(1-|a|/d_1)+2\tau_{\max}L|a|} \nonumber\\
&=C_{k_s,k_u,\epsilon,b_*,L,D_*,d_1}
B_0^{-\eta+|a|(\eta/d_1+2\tau_{\max}L)},
\quad |a|\leq d_1,\quad b\in\R.
\end{align}

Choose $0<d_2<d_1$, independently of $b_0$, such that
\begin{align}
d_2(\eta/d_1+2\tau_{\max}L)\leq\eta/2.
\end{align}
We also choose $d_2$ small enough that $|\Re z|<d_2$
lies in the strip of meromorphic continuation from
Theorem \ref{thm:fixed-merom}.
If $|a|\leq d_2$ and $|b-b_0|\leq1$, then
\eqref{eq:physical-gaussian-modulus} gives
$|e^{(a+i(b-b_0))^2}|\geq e^{-1}$.
Dividing \eqref{eq:physical-three-lines-interior}
by this factor and taking the supremum over
$\|f\|_{L^2(m)}=\|g\|_{L^2(m)}=1$ yields
\begin{align}\label{eq:physical-nearby-contraction}
\|W_zE_z(D)\|_{L^2(m)\to L^2(m)}
\leq C_{k_s,k_u,\epsilon,b_*,L,D_*,d_1}B_0^{-\eta/2},
\quad |\Re z|\leq d_2,\quad |\Im z-b_0|\leq1.
\end{align}
Choose $b_{\mathrm h}\geq2\max\{1,b_*\}$ sufficiently
large that the right-hand side of
\eqref{eq:physical-nearby-contraction} is at most $1/4$
whenever $|b_0|\geq b_{\mathrm h}$.
On each rectangle
\begin{align}
\mathcal U_{b_0}
=\{z\in\C:|\Re z|<d_2,\ |\Im z-b_0|<1\},
\quad |b_0|\geq b_{\mathrm h},
\end{align}
we may combine this estimate with \eqref{approx},
since $\mathcal U_{b_0}\subset\Omega_{b_0}$.
We obtain
\begin{align}\label{eq:physical-square-contraction}
\|L_z^2\|_{L^2(m)\to L^2(m)}
&\leq\|L_z^2-W_zE_z(D)\|_{L^2(m)\to L^2(m)}
+\|W_zE_z(D)\|_{L^2(m)\to L^2(m)} \nonumber\\
&<\frac1{32}+\frac14<\frac12.
\end{align}
Thus the series
$(I-L_z^2)^{-1}=\sum_{j=0}^\infty L_z^{2j}$
converges uniformly in operator norm on $\mathcal U_{b_0}$,
defines a holomorphic family, and has norm at most $2$.
The identity $(I-L_z)(I+L_z)=I-L_z^2=(I+L_z)(I-L_z)$
then gives
\begin{align}
(I-L_z)^{-1}&=(I+L_z)(I-L_z^2)^{-1},\label{eq:physical-inverse-bound-(1)}\\
\|(I-L_z)^{-1}\|_{L^2(m)\to L^2(m)}
&\leq2\bigl(1+\|L_z\|_{L^2(m)\to L^2(m)}\bigr).\label{eq:physical-inverse-bound-(2)}
\end{align}
This inverse is holomorphic on $\mathcal U_{b_0}$.

The auxiliary parameters $d_1,L,D_*,\eta,d_2,b_{\mathrm h}$
have now been fixed in terms of $q,k_s,k_u,\epsilon,b_*$
and the underlying system.
We absorb their dependence into $C_{q,k_s,k_u,\epsilon,b_*}$
in the following estimates.
Recall that $L_z=T_z(I-J_z(D))^{-1}E_z(D)$,
where $(I-J_z(D))^{-1}$ acts on $V$ and has norm at most $2$.
Lemma \ref{basic}, the inclusion $L^2(m)\hookrightarrow V$,
and \eqref{mix:eq:weighted-evolution} give
\begin{align}\label{eq:physical-L-polynomial}
\|L_z\|_{L^2(m)\to L^2(m)}
&\leq2\|T_z\|_{V\to L^2(m)}
\|E_z(D)\|_{L^2(m)\to V} \nonumber\\
&\leq C_{q,k_s,k_u,\epsilon,b_*}B_0^k
e^{\tau_{\max}d_2D}
\leq C_{q,k_s,k_u,\epsilon,b_*}B_0^{k+\tau_{\max}d_2L}.
\end{align}
Here $k$ is the exponent from Lemma \ref{basic}.

For $f\in H^1(M)$ and $z\in\mathcal U_{b_0}$, define
\begin{align}
w_z(f)
&=(I-L_z)^{-1}\bigl[T_z(I-J_z(D))^{-1}F_D(z)+H_{u,z}e_s(z)\bigr]f,
\label{eq:physical-explicit-continuation-(1)}\\
\mathcal R_{b_0}(z)f 
&=(I-J_z(D))^{-1} \bigl(F_D(z)f+E_z(D)w_z(f)\bigr).
\label{eq:physical-explicit-continuation-(2)}
\end{align}
The mapping properties and holomorphy of all the factors
except $(I-L_z)^{-1}$ were established in
Section \ref{subsec:fixed-identities}.
The inverse in \eqref{eq:physical-inverse-bound-(1)} is
holomorphic in the $L^2(m)\to L^2(m)$ operator norm.
Consequently, $z\mapsto w_z$ and $z\mapsto\mathcal R_{b_0}(z)$
are holomorphic in the $H^1(M)\to L^2(m)$ and
$H^1(M)\to V$ operator norms, respectively.
For $\Re z>0$, equations \eqref{rec1} and \eqref{rec2}
show that $w_z(f)=H_{u,z}R(z)f$ and
$\mathcal R_{b_0}(z)f=R(z)f$.

By \eqref{eq:physical-inverse-bound-(2)}, 
\eqref{eq:physical-L-polynomial}, 
\eqref{eq:physical-explicit-continuation-(1)},
and the estimates in \S \ref{subsec:fixed-identities}
with $|\Re z|\leq d_2$, we obtain
\begin{align}
\|w_z(f)\|_{L^2(m)} 
&\leq 2\bigl(1+\|L_z\|_{L^2(m)\to L^2(m)}\bigr)
\left\| \bigl[T_z(I-J_z(D))^{-1}F_D(z)+H_{u,z}e_s(z)\bigr]f
\right\|_{L^2(m)} \nonumber\\
&\leq C_{q,k_s,k_u,\epsilon,b_*}
\bigl(1+\|L_z\|_{L^2(m)\to L^2(m)}\bigr)
\bigl(B_0^kD e^{\tau_{\max}d_2D}+B_0\bigr)
\|f\|_{H^1(M)}\\
&\leq C_{q,k_s,k_u,\epsilon,b_*}
\bigl(1+B_0^k e^{\tau_{\max}d_2D}\bigr)
\bigl(B_0^kD e^{\tau_{\max}d_2D}+B_0\bigr)
\|f\|_{H^1(M)}.
\end{align}
Next, combining \eqref{eq:physical-explicit-continuation-(2)}
with $\|(I-J_z(D))^{-1}\|_{V\to V}\leq2$ and 
the estimates for $F_D(z)$ and $E_z(D)$ in
\S \ref{subsec:fixed-identities}, we conclude that 
\begin{align}
\|\mathcal R_{b_0}(z)f\|_V
&\leq
\|(I-J_z(D))^{-1}\|_{V\to V}
\bigl(\|F_D(z)f\|_V+\|E_z(D)w_z(f)\|_V\bigr)
\nonumber\\
&\leq
2\bigl(
\|F_D(z)\|_{H^1(M)\to V}\|f\|_{H^1(M)}
+\|E_z(D)\|_{L^2(m)\to V}\|w_z(f)\|_{L^2(m)}
\bigr)
\nonumber\\
&\leq C_{q,k_s,k_u,\epsilon,b_*}
e^{\tau_{\max}d_2D}
\bigl(D\|f\|_{H^1(M)}+\|w_z(f)\|_{L^2(m)}\bigr).
\end{align}
Since $D\leq C_{q,k_s,k_u}B_0$ and
$e^{\tau_{\max}d_2D}
\leq C_{q,k_s,k_u,\epsilon,b_*}B_0^{\tau_{\max}d_2L}$,
the inclusion $V\hookrightarrow H^{-q}(M)$ yields
\begin{align}\label{eq:physical-large-frequency-bound}
\|\mathcal R_{b_0}(z)\|_{H^1(M)\to H^{-q}(M)}
\leq C_{q,k_s,k_u,\epsilon,b_*}B_0^\kappa,
\quad \kappa=2k+3\tau_{\max}d_2L+1.
\end{align}
All constants and the width $d_2$ are independent of $b_0$.

By the choice of $d_2$, every rectangle $\mathcal U_{b_0}$
lies in the strip supplied by Theorem \ref{thm:fixed-merom}.
Each $\mathcal R_{b_0}(z)$ agrees with its meromorphic family
on the part of $\mathcal U_{b_0}$ where $\Re z>0$.
Uniqueness of meromorphic continuation therefore shows
that they agree throughout $\mathcal U_{b_0}$.
In particular, these local holomorphic continuations
agree on their overlaps.
Taking $b_0=\Im z$ shows that they define a holomorphic
continuation on $|\Re z|<d_2$, $|\Im z|>b_{\mathrm h}$,
with the bound \eqref{eq:physical-large-frequency-bound}
and $B_0=2+|\Im z|$. 
Recall that $P_\mu f=f-\mu(f)\one$.
Since $\mu$ is a probability measure with a smooth positive
density, Cauchy--Schwarz and the continuous inclusion
$H^1(M)\hookrightarrow L^2(\mu)$ give
\begin{align}
|\mu(f)|
&\leq \|f\|_{L^2(\mu)}
\leq C\|f\|_{H^1(M)},\nonumber\\
\|P_\mu f\|_{H^1(M)}
&\leq \|f\|_{H^1(M)}
+|\mu(f)|\|\one\|_{H^1(M)}
\leq C\|f\|_{H^1(M)}.
\end{align}
Thus, $P_\mu$ is bounded on $H^1(M)$ and is independent of $z$.
For each rectangle $\mathcal U_{b_0}$, the composition
$z\mapsto\mathcal R_{b_0}(z)P_\mu$ is therefore holomorphic
from $H^1(M)$ to $H^{-q}(M)$.
For $\Re z>0$, it agrees with $R(z)P_\mu$. 
The families $\mathcal R_{b_0}(z)$ agree on their overlaps,
so their compositions with $P_\mu$ also agree.
They consequently define a holomorphic continuation of
the centered resolvent on
$|\Re z|<d_2$, $|\Im z|>b_{\mathrm h}$.
At each point in this region, take $b_0=\Im z$.
By \eqref{eq:physical-large-frequency-bound}, we have  
\begin{align}
\|R(z)P_\mu\|_{H^1(M)\to H^{-q}(M)}
&\leq
\|\mathcal R_{b_0}(z)\|_{H^1(M)\to H^{-q}(M)}
\|P_\mu\|_{H^1(M)\to H^1(M)}
\nonumber\\
&\leq C_{q,k_s,k_u,\epsilon,b_*}
(2+|\Im z|)^\kappa,
\quad |\Re z|<d_2,\quad |\Im z|>b_{\mathrm h}.
\end{align} 

The preceding argument gives the required continuation
and polynomial bound for $|\Im z|>b_{\mathrm h}$.
It remains to treat the bounded frequencies
$|\Im z|\leq b_{\mathrm h}$.
To obtain a continuation that overlaps with the one
already constructed, apply Proposition \ref{prop:localstrip}
to the larger segment $i[-b_{\mathrm h}-2,b_{\mathrm h}+2]$. 
The resulting continuation of $R(z)P_\mu$ is
holomorphic on an open neighborhood of this compact segment.
Hence there exists $d_\ell>0$ such that the compact rectangle
$|\Re z|\leq d_\ell$, $|\Im z|\leq b_{\mathrm h}+1$
lies in that neighborhood.
The operator norm of this continuation is bounded
on the rectangle by continuity and compactness.
It agrees with the centered large-frequency continuation
on their overlaps, since both agree with the centered
meromorphic family of Theorem \ref{thm:fixed-merom}.
Choosing $0<d_3<\min\{d_2,d_\ell\}$ gives an open
neighborhood of the entire closed strip
$|\Re z|\leq d_3$ on which the two continuations agree.
Combining the bound on the compact rectangle with
\eqref{eq:physical-large-frequency-bound} proves
\eqref{strip}, with $k_3=\kappa$ and an enlarged constant.
Thus, for some $d_3,C_{q,k_s,k_u,\epsilon,b_*}>0$ and $k_3\geq0$, the centered
resolvent is holomorphic on a neighborhood of the closed
strip $|\Re z|\leq d_3$ and satisfies
\begin{align}\label{strip}
\|R(z)P_\mu\|_{H^1(M)\to H^{-q}(M)}
\leq C_{q,k_s,k_u,\epsilon,b_*}(2+|\Im z|)^{k_3},
\quad |\Re z|\leq d_3.
\end{align}
Finally, choose integers $N>k_3+2$ and
$r\geq\max\{N+1,q\}$, and take
$0<d_4<\min\{1,d_3\}$.
Proposition \ref{prop:strip-inversion}, applied with
$a_0=1$, then gives \eqref{mix} with exponential rate $d_4$.
\end{proof}

In the proof above, the continuations at bounded and large
frequencies act between the same Sobolev spaces.
We now explain how to combine these continuations when
their Sobolev orders are different.

Suppose that, for some $a_h,q_h,k_h\geq0$, a continuation
$\mathcal R_h(z)$ of $R(z)P_\mu$ is holomorphic from
$H^{a_h}(M)$ to $H^{-q_h}(M)$ on
$|\Re z|<d_h$, $|\Im z|>b_*$, and satisfies
\begin{align}\label{eq:common-orders-high-bound}
\|\mathcal R_h(z)\|_{H^{a_h}(M)\to H^{-q_h}(M)}
\leq C_{a_h,q_h,k_h,d_h,b_*}(2+|\Im z|)^{k_h}.
\end{align}
Apply Proposition \ref{prop:localstrip} to
$i[-b_*-2,b_*+2]$, and denote the resulting continuation
by $\mathcal R_\ell(z)$.
For some $q_\ell>0$, this family is holomorphic from
$H^1(M)$ to $H^{-q_\ell}(M)$ on a neighborhood
of that segment.
Put $a=\max\{1,a_h\}$ and $q=\max\{q_\ell,q_h\}$.
The continuous inclusions
\begin{align}
H^a(M)\hookrightarrow H^1(M)\cap H^{a_h}(M),
\quad
H^{-q_\ell}(M),H^{-q_h}(M)\hookrightarrow H^{-q}(M)
\end{align}
allow us to regard both centered continuations as
holomorphic families from $H^a(M)$ to $H^{-q}(M)$.

By compactness of $i[-b_*-1,b_*+1]$, we can choose
$0<d<d'<d_h$ so that $\mathcal R_\ell$ is defined
on a neighborhood of the closed rectangle
$|\Re z|\leq d'$, $|\Im z|\leq b_*+1$.
We restrict $\mathcal R_\ell$ and $\mathcal R_h$
to the respective open sets
\begin{align}
\Omega_\ell
&=\{z\in\mathbb C:|\Re z|<d',\ |\Im z|<b_*+1\},\\
\Omega_h
&=\{z\in\mathbb C:|\Re z|<d',\ |\Im z|>b_*\}.
\end{align}
Their intersection has two connected components,
namely the rectangles
\begin{align}
\Omega_\pm
=\{z\in\mathbb C:|\Re z|<d',
\ b_*<\pm\Im z<b_*+1\}.
\end{align}

Fix $f,g\in C^\infty(M,\mathbb C)$.
On each of $\Omega_+$ and $\Omega_-$, the scalar function
\begin{align}
z\mapsto
\left\langle
g,\bigl(\mathcal R_h(z)-\mathcal R_\ell(z)\bigr)f
\right\rangle_m
\end{align}
is holomorphic, with the pairing interpreted by duality
between $H^q(M)$ and $H^{-q}(M)$.
When $\Re z>0$, both continuations equal $R(z)P_\mu$,
so this scalar function vanishes on a nonempty open subset of each rectangle.
The identity theorem therefore makes it identically zero on both rectangles. 
Since this holds for every smooth test function $g$, we obtain 
\begin{align}
\mathcal R_h(z)f=\mathcal R_\ell(z)f
\quad\text{in }H^{-q}(M),
\quad z\in\Omega_+\cup\Omega_-.
\end{align}
Approximating any $f\in H^a(M)$ by smooth functions and
using boundedness of both operators extends this equality
to every input in $H^a(M)$.
We may therefore define $\mathcal R(z)$ by
$\mathcal R_\ell(z)$ on $\Omega_\ell$ and by
$\mathcal R_h(z)$ on $\Omega_h$.
The equality on the overlaps makes this definition
consistent and holomorphic on
\begin{align}
\Omega_\ell\cup\Omega_h
=\{z\in\mathbb C:|\Re z|<d'\},
\end{align}
which contains the closed strip $|\Re z|\leq d$.

It remains to bound this continuation on the closed strip.
On the compact rectangle
$|\Re z|\leq d$, $|\Im z|\leq b_*$,
we have $\mathcal R(z)=\mathcal R_\ell(z)$.
Continuity in operator norm therefore gives a uniform bound.
For $|\Re z|\leq d$ and $|\Im z|>b_*$, the Sobolev
inclusions and \eqref{eq:common-orders-high-bound} give
\begin{align}
\|\mathcal R(z)\|_{H^a(M)\to H^{-q}(M)}
\leq C_{a_h,q_h,q_\ell}
\|\mathcal R_h(z)\|_{H^{a_h}(M)\to H^{-q_h}(M)}
\leq C_{a_h,q_h,q_\ell,k_h,d_h,b_*} (2+|\Im z|)^{k_h}.
\end{align}
Combining these two bounds, and using $k_h\geq0$, yields
\begin{align}
\|\mathcal R(z)\|_{H^a(M)\to H^{-q}(M)}
\leq C_{a_h,q_h,q_\ell,k_h,d_h,b_*,d}
(2+|\Im z|)^{k_h},
\quad |\Re z|\leq d.
\end{align}
Thus the centered resolvent satisfies the assumptions of
Proposition \ref{prop:strip-inversion} with
$a_0=a$, $d_3=d$, and $k_3=k_h$.

\subsection{Speeds defined by closed one-forms}
\label{sec:closedcase}

\begin{theorem}[Speeds defined by closed forms]\label{thm:closedcase}
Assume Hypothesis \ref{hyp:setup}.
Suppose that
\begin{align}
\tau=c+\omega(X)>0,
\end{align}
where $c\in\R$ and $\omega$ is a smooth closed real
one-form on $M$.
Then the flow generated by $Y=X/\tau$ satisfies
\eqref{mix} with respect to
$\rd\mu=\tau\,\rd m/m(\tau)$.
\end{theorem}

\begin{proof}
For homogeneous vector fields $V,W\in\mathfrak g$,
closedness gives
\begin{align}
0=\rd\omega(V,W)
=V(\omega(W))-W(\omega(V))-\omega([V,W]).
\end{align}
For any homogeneous vector field $V$ and any smooth function $h$,
right invariance of $m$ gives
\begin{align}
m(Vh)
=\left.\frac{\rd}{\rd t}\right|_{t=0}
\int_M h(x\exp(tV))\,\rd m(x)=0.
\end{align}
Integrating the preceding identity for $\rd\omega(V,W)$
therefore yields $m(\omega([V,W]))=0$.
The map $V\mapsto m(\omega(V))$ is a real linear functional
on $\mathfrak g$. Since $\mathfrak g$ is semisimple,
$[\mathfrak g,\mathfrak g]=\mathfrak g$, where the left-hand
side is the linear span of all brackets $[V,W]$.
Thus $m(\omega(V))=0$ for every $V\in\mathfrak g$,
including $V=X$.
In particular,
\begin{align}\label{eq:closedcase-positive-mean}
c=m(\tau)>0.
\end{align}

Let $\widetilde G$ be the universal covering group of $G$,
with covering homomorphism $p:\widetilde G\to G$.
An element $\ell\in\widetilde G$ is represented by a
piecewise smooth path $\gamma:[0,1]\to G$ from $e$ to $p(\ell)$,
up to homotopy with the endpoints fixed.
For $x\in M$, define
\begin{align}
\omega_\ell(x)
=\int_0^1
\omega_{x\gamma(s)}
\left(\frac{\rd}{\rd s}(x\gamma(s))\right)\,\rd s.
\end{align}
Since $\rd\omega=0$, Stokes' theorem shows that this integral
is unchanged when the representing path is deformed
with its endpoints fixed.
It therefore depends only on $x$ and $\ell$.
We write $x\ell=xp(\ell)$.
Representing the product $\ell_1\ell_2$ by concatenating
a path for $\ell_1$ with the left translate by $p(\ell_1)$
of a path for $\ell_2$ gives
\begin{align}\label{eq:closedcase-path-cocycle}
\omega_{\ell_1\ell_2}(x)
=\omega_{\ell_1}(x)+\omega_{\ell_2}(x\ell_1).
\end{align}
We use the same construction and notation for any other
smooth closed real one-form.

The groups $N^s,N^u$ are simply connected, as established
in \S \ref{subsec:jordan}; their inclusions into $G$
therefore lift uniquely to homomorphisms into $\widetilde G$.
We also lift $t\mapsto a_t$ to its one-parameter subgroup
in $\widetilde G$, and use the same symbols for these lifts.
Integrating $\tau=c+\omega(X)$ along $s\mapsto xa_s$ gives
\begin{align}\label{eq:closedcase-time-integral}
\Theta_t(x)=ct+\omega_{a_t}(x),\quad t\in\R,
\end{align}
with the integral from $0$ to $t$ interpreted with its
usual sign when $t<0$.

For $n\in N^\sigma$, put $n_t=a_{-t}na_t$.
The identity $na_t=a_tn_t$ also holds for the chosen lifts:
both sides are continuous lifts of the same path in $G$
and agree at $t=0$.
Applying \eqref{eq:closedcase-path-cocycle} to the two
products, and then using \eqref{eq:closedcase-time-integral}, gives
\begin{align}
\omega_n(x)+\omega_{a_t}(xn)
&=\omega_{a_t}(x)+\omega_{n_t}(xa_t),\\
\Theta_t(xn)-\Theta_t(x)
&=\omega_{n_t}(xa_t)-\omega_n(x).
\end{align}
For $V\in\mathfrak n^\sigma$, integration along
$s\mapsto x\exp(sV)$ yields
\begin{align}
\omega_{\exp V}(x)=\int_0^1\omega(V)(x\exp(sV))\,\rd s,
\quad
\|\omega_{\exp V}\|_{L^\infty(m)}\leq C_\omega\|V\|.
\end{align}
Thus $\omega_{n_t}\to0$ uniformly on $M$ as $t\to+\infty$
for $n\in N^s$, and as $t\to-\infty$ for $n\in N^u$.
By the definitions in \eqref{core:eq:stable unstable-cocycle},
the corresponding limits of $\Theta_t(xn)-\Theta_t(x)$
are $b_n^s(x)$ and $b_n^u(x)$, respectively.
We conclude that
\begin{align}\label{eq:closedcase-cocycles}
b_n^\sigma=-\omega_n,\quad
n\in N^\sigma,\quad \sigma\in\{s,u\}.
\end{align}
Let $b_1=\dim H^1(M,\R)$.
Fix smooth closed real one-forms $\eta_1,\ldots,\eta_{b_1}$
whose cohomology classes form a $\Z$-basis of the image
of $2\pi H^1(M,\Z)$ in $H^1(M,\R)$.
This image is a full lattice, so these classes also form
a real basis of $H^1(M,\R)$.
The representatives are fixed once for $M$ and treated
as part of the underlying data.
Write $[\omega]=\sum_{j=1}^{b_1}a_j[\eta_j]$.
For each $b\in\R$, choose integers $n_j(b)$ such that
$ba_j-n_j(b)\in[0,1)$, and set
\begin{align}
\theta_b=\sum_{j=1}^{b_1}(ba_j-n_j(b))\eta_j.
\end{align}
These forms lie in the compact set
\begin{align}
\left\{\sum_{j=1}^{b_1}t_j\eta_j:0\leq t_j\leq1\right\}
\end{align}
in the finite-dimensional span of the $\eta_j$.
Moreover,
$[b\omega-\theta_b]=\sum_j n_j(b)[\eta_j]$.
Consequently, the integral of $b\omega-\theta_b$ around
every closed piecewise smooth curve belongs to $2\pi\Z$.

Fix a base point $x_*\in M$.
For each $x\in M$, choose a piecewise smooth path
$\gamma_x$ from $x_*$ to $x$ and define
\begin{align}
v_b(x)=\exp\left(i\int_{\gamma_x}(b\omega-\theta_b)\right).
\end{align}
Two choices of $\gamma_x$ change the integral by an
element of $2\pi\Z$, so $v_b$ is well defined and $|v_b|=1$.
Locally, the closed form $b\omega-\theta_b$ has a smooth
real primitive $h$, and $v_b$ is a constant of modulus one
times $e^{ih}$. Hence $v_b:M\to S^1$ is smooth and
\begin{align}\label{eq:closedcase-gauge}
v_b^{-1}\rd v_b=i(b\omega-\theta_b).
\end{align}
All sums are interpreted as empty when $b_1=0$;
in that case $\theta_b=0$ and the same construction applies.
In local coordinates, \eqref{eq:closedcase-gauge} reads
$\partial_a v_b=i(b\omega_a-(\theta_b)_a)v_b$.
The coefficients of $\theta_b$ and all their derivatives
are bounded uniformly in $b$.
Repeated differentiation and the product rule therefore
give, by induction on $j$, the bound below for $v_b$;
the same bound holds for $v_b^{-1}=\overline{v_b}$.
Thus, for every integer $j\geq0$,
\begin{align}\label{eq:closedcase-multiplier}
\|v_b\|_{C^j(M)}+\|v_b^{-1}\|_{C^j(M)}
\leq C_{j,\omega}(2+|b|)^j.
\end{align}
Let $M_{v_b}$ denote multiplication by $v_b$ and put $B=2+|b|$.
Since $|v_b|=1$, both $M_{v_b}$ and $M_{v_b}^{-1}$
are unitary on $L^2(m)$.
The product rule and \eqref{eq:closedcase-multiplier} give
\begin{align}\label{eq:closedcase-multiplier-H1}
\|M_{v_b}^{\pm1}\|_{H^1(M)\to H^1(M)}
+\|M_{v_b}^{\pm1}\|_{H_u^1\to H_u^1}
\leq C_\omega B.
\end{align}
For the unstable norm, this follows by applying
$U_j(v_b f)=(U_jv_b)f+v_bU_jf$ to each fixed basis field
$U_j\in\mathfrak n^u$; the same argument applies to $v_b^{-1}$.
More generally, the product rule at integer orders,
interpolation, and duality give polynomial bounds on
every fixed ordinary Sobolev space.

For any admissible exponent $q$ in Lemma \ref{jbound},
recall that $S_q=[L^2(m),H_u^1]_q$ and that $V$ is
the dual space of $S_q$ with respect to the $L^2(m)$ pairing.
Interpolating \eqref{eq:closedcase-multiplier-H1}
with the unitary $L^2(m)$ bound gives
\begin{align}\label{eq:closedcase-multiplier-V}
\|M_{v_b}^{\pm1}\|_{S_q\to S_q}
+\|M_{v_b}^{\pm1}\|_{V\to V}
\leq C_{q,\omega}B^q.
\end{align}
Here the bound on $V$ follows by duality, since the
$L^2(m)$ adjoint of $M_{v_b}$ is $M_{v_b}^{-1}$.

For a smooth closed real one-form $\theta$, put
\begin{align}
\pi_\theta(\ell)f
=e^{-i\theta_\ell}R_\ell f,\quad \ell\in\widetilde G,
\end{align}
where $R_\ell$ denotes right translation by its
projection to $G$.
Equation \eqref{eq:closedcase-path-cocycle}, applied to $\theta$, shows that
\begin{align}
\pi_\theta(\ell_1)\pi_\theta(\ell_2)
=\pi_\theta(\ell_1\ell_2).
\end{align}
Since $\theta_\ell$ is real-valued and right translations
preserve $m$, each $\pi_\theta(\ell)$ is unitary on $L^2(m)$.
As $\ell\to e$, the function $\theta_\ell$ tends uniformly
to zero, and right translation is strongly continuous
on $L^2(m)$.
Thus, $\pi_\theta$ is a strongly continuous unitary representation.
For $z=ib+\xi$, we hold $b$, $\theta_b$, and $v_b$
fixed as the complex variable $\xi$ varies.
No continuity of the chosen representatives in $b$
is needed.
Conjugation by this fixed multiplier gives
\begin{align}\label{eq:closedcase-conjugated-operators}
M_{v_b}^{-1}\pi_{\sigma,ib+\xi}(n)M_{v_b}
=e^{-\xi\omega_n}\pi_{\theta_b}(n),\quad 
M_{v_b}^{-1}E_{ib+\xi}(t)M_{v_b}
=e^{-ibct}e^{-\xi\Theta_t}\pi_{\theta_b}(a_t).
\end{align}
Indeed, integration of \eqref{eq:closedcase-gauge}
along a path representing $\ell$ gives
\begin{align}\label{eq:closedcase-multiplier-ratio}
\frac{v_b(x\ell)}{v_b(x)}
=e^{i(b\omega_\ell(x)-(\theta_b)_\ell(x))}.
\end{align}
For the first identity in \eqref{eq:closedcase-conjugated-operators},
the scalar factor after conjugation is
\begin{align}
e^{-(ib+\xi)\omega_n(x)}\frac{v_b(xn)}{v_b(x)}
=e^{-\xi\omega_n(x)-i(\theta_b)_n(x)}.
\end{align}
For the second identity, use \eqref{eq:closedcase-time-integral}
to obtain
\begin{align}
e^{-(ib+\xi)\Theta_t(x)}\frac{v_b(xa_t)}{v_b(x)}
=e^{-ibct}e^{-\xi\Theta_t(x)-i(\theta_b)_{a_t}(x)}.
\end{align}
These are precisely the factors in the two asserted identities.
We choose the two horospherical densities as convolution
squares of nonnegative smooth probability densities
with sufficiently small compact supports.
We also choose a nonnegative smooth compactly supported
probability density $\psi$ on $\R$ of the same form.
Thus
\begin{align}
k_\sigma=\check\zeta_\sigma*\zeta_\sigma,\quad
\psi=\check\zeta*\zeta,
\end{align}
where reflection means inversion on $N^\sigma$ and
$\check\zeta(t)=\zeta(-t)$ on $\R$.
Since $k_\sigma(e)=\int_{N^\sigma}\zeta_\sigma(n)^2\,\rd n>0$,
continuity implies that $k_\sigma$ is bounded below by
a positive constant on an identity neighborhood.
Thus these densities satisfy the hypotheses of
\eqref{eq:active-gap}.
For real $b$, define
\begin{align}
A_bf=\int_\R\psi(t)E_{ib}(t)f\,\rd t,
\quad f\in L^2(m),
\end{align}
where the integral is taken in $L^2(m)$.
Define also
\begin{align}
Z_{\sigma,b}f =\int_{N^\sigma}\zeta_\sigma(n)\pi_{\sigma,ib}(n)f\,\rd n,\quad 
Z_bf=\int_\R\zeta(t)E_{ib}(t)f\,\rd t.
\end{align}
The representation laws and the definitions of convolution
and reflection give
\begin{align}
H_{\sigma,ib}=Z_{\sigma,b}^*Z_{\sigma,b},
\quad A_b=Z_b^*Z_b.
\end{align}
Each $Z_{\sigma,b}$ and $Z_b$ has operator norm at most one,
because it averages unitary operators against a probability density.
Consequently, $H_{s,ib},H_{u,ib}$ and $A_b$ are positive
self-adjoint contractions on $L^2(m)$.
We claim that there exist $\varepsilon,b_*>0$ such that
\begin{align}\label{eq:closedcase-combined-gap}
\|T_{ib}A_b\|_{L^2(m)\to L^2(m)}
\leq1-\varepsilon,\quad |b|\geq b_*.
\end{align}
If \eqref{eq:closedcase-combined-gap} fails, there exist
$|b_j|\to\infty$ and $f_j\in L^2(m)$ with
$\|f_j\|_{L^2(m)}=1$ such that
\begin{align}
\|H_{u,ib_j}H_{s,ib_j}A_{b_j}f_j\|_{L^2(m)}\to 1.
\end{align}
For a positive self-adjoint contraction $C$ on $L^2(m)$,
the spectral theorem gives $C^2\leq C$, and hence
\begin{align}\label{eq:closedcase-positive-contraction}
\|(I-C)v\|_{L^2(m)}^2
=\|v\|_{L^2(m)}^2-2\langle v,Cv\rangle_m +\|Cv\|_{L^2(m)}^2 
\leq \|v\|_{L^2(m)}^2-\|Cv\|_{L^2(m)}^2.
\end{align}

Put $g_j=A_{b_j}f_j$ and $h_j=H_{s,ib_j}g_j$.
Applying \eqref{eq:closedcase-positive-contraction}
to $A_{b_j}$ acting on $f_j$, to $H_{s,ib_j}$ acting
on $g_j$, and to $H_{u,ib_j}$ acting on $h_j$, respectively, gives
\begin{align}
\|f_j-g_j\|_{L^2(m)}^2
&\leq \|f_j\|_{L^2(m)}^2-\|g_j\|_{L^2(m)}^2,\\
\|g_j-h_j\|_{L^2(m)}^2
&\leq \|g_j\|_{L^2(m)}^2-\|h_j\|_{L^2(m)}^2,\\
\|h_j-H_{u,ib_j}h_j\|_{L^2(m)}^2
&\leq \|h_j\|_{L^2(m)}^2
-\|H_{u,ib_j}h_j\|_{L^2(m)}^2.
\end{align}
Combining this with $\|f_j\|_{L^2(m)}=1$, we obtain
\begin{align}
\|f_j-g_j\|_{L^2(m)}^2
+\|g_j-h_j\|_{L^2(m)}^2
+\|h_j-H_{u,ib_j}h_j\|_{L^2(m)}^2
\leq 1-\|H_{u,ib_j}h_j\|_{L^2(m)}^2 \to 0,
\end{align}
where the limit follows from
$H_{u,ib_j}h_j=H_{u,ib_j}H_{s,ib_j}A_{b_j}f_j$
and the choice of the sequence $(b_j,f_j)$.
Thus each of these three differences tends to zero.
Since $\|I-H_{\sigma,ib_j}\|_{L^2(m)\to L^2(m)}\leq2$,
\begin{align}
\|(I-H_{s,ib_j})f_j\|_{L^2(m)}
&\leq2\|f_j-g_j\|_{L^2(m)}+\|g_j-h_j\|_{L^2(m)},\\
\|(I-H_{u,ib_j})f_j\|_{L^2(m)}
&\leq2\|f_j-h_j\|_{L^2(m)}
+\|h_j-H_{u,ib_j}h_j\|_{L^2(m)}.
\end{align}
We therefore obtain
\begin{align}\label{eq:closedcase-nearly-fixed}
\|(I-A_{b_j})f_j\|_{L^2(m)}
+\sum_{\sigma=s,u}
\|(I-H_{\sigma,ib_j})f_j\|_{L^2(m)}\to 0.
\end{align}
Pass to a subsequence for which $\theta_{b_j}\to\theta$
in the finite-dimensional span of the $\eta_j$, and put
$u_j=M_{v_{b_j}}^{-1}f_j$.
These vectors have $L^2(m)$ norm one.
For a unitary representation $\pi$ and a probability density $k$,
the operator $Hf=\int k(n)\pi(n)f\,\rd n$ satisfies
\begin{align}\label{eq:closedcase-average-difference}
\int k(n)\|\pi(n)u-u\|_{L^2(m)}^2\,\rd n
=2\|u\|_{L^2(m)}^2-2\Re\langle u,Hu\rangle_m 
=2\Re\langle u,(I-H)u\rangle_m.
\end{align}
Apply this to the conjugates of $H_{s,ib_j}$ and $H_{u,ib_j}$.
Equations \eqref{eq:closedcase-conjugated-operators}
and \eqref{eq:closedcase-nearly-fixed} imply
\begin{align}
\sum_{\sigma=s,u}\int_{N^\sigma}k_\sigma(n)
\|\pi_{\theta_{b_j}}(n)u_j-u_j\|_{L^2(m)}^2\,\rd n
\to 0.
\end{align}
For later use, also define the contraction
\begin{align}\label{eq:closedcase-time-average}
\mathcal A_jv
=\int_\R\psi(t)e^{-ib_jct}\pi_{\theta_{b_j}}(a_t)v\,\rd t.
\end{align}
The assertion about $A_{b_j}$ in \eqref{eq:closedcase-nearly-fixed}
becomes
\begin{align}\label{eq:closedcase-conjugated-time-difference}
\|u_j-\mathcal A_ju_j\|_{L^2(m)}\to 0.
\end{align}

Convergence of the forms in their finite-dimensional span
implies convergence in every smooth norm.
Their integrals along the paths representing $n$ therefore
converge uniformly for $x\in M$ and
$n\in\operatorname{supp}k_\sigma$.
In particular,
\begin{align}\label{eq:closedcase-phase-convergence}
\|\pi_{\theta_{b_j}}(n)-\pi_\theta(n)\|_{L^2(m)\to L^2(m)}
&\leq\|(\theta_{b_j})_n-\theta_n\|_{L^\infty(m)}
\to 0
\end{align}
uniformly on these supports; here we used
$|e^{ir}-e^{is}|\leq|r-s|$ for real $r,s$.
The triangle inequality and $\|u_j\|_{L^2(m)}=1$ now give
\begin{align}\label{eq:closedcase-common-twist}
\sum_{\sigma=s,u}\int_{N^\sigma}k_\sigma(n)
\|\pi_\theta(n)u_j-u_j\|_{L^2(m)}^2\,\rd n
\to 0.
\end{align}
Since $|\pi_\theta(n)u_j|=R_n|u_j|$, the elementary
inequality $\bigl||z_1|-|z_2|\bigr|\leq|z_1-z_2|$ gives
\begin{align}
\bigl|R_n|u_j|-|u_j|\bigr|
\leq|\pi_\theta(n)u_j-u_j|
\end{align}
almost everywhere with respect to $m$.
Applying \eqref{eq:active-gap} to $|u_j|$ and using
\eqref{eq:closedcase-common-twist}, we obtain
\begin{align}
\bigl\||u_j|-m(|u_j|)\one\bigr\|_{L^2(m)}^2
\leq C_{k_s,k_u}\sum_{\sigma=s,u}\int_{N^\sigma}k_\sigma(n)
\|\pi_\theta(n)u_j-u_j\|_{L^2(m)}^2\,\rd n
\to 0.
\end{align}
Because $m(M)=1$ and $\|u_j\|_{L^2(m)}=1$, the left-hand
side equals $1-m(|u_j|)^2$.
Also $m(|u_j|)\geq0$, so $m(|u_j|)\to1$, and
\begin{align}\label{eq:closedcase-modulus-one}
\bigl\||u_j|-1\bigr\|_{L^2(m)}^2
=2-2m(|u_j|)\to 0.
\end{align}
Let $E_j=\{x:u_j(x)=0\}$, and define $p_j=u_j/|u_j|$
on $M\setminus E_j$ and $p_j=0$ on $E_j$. Then, 
\begin{align}
m(E_j)&\leq\bigl\||u_j|-1\bigr\|_{L^2(m)}^2\to 0,\quad 
|p_j|\leq1,\quad \|p_j\|_{L^2(m)}^2=1-m(E_j)\to 1\\
\|p_j-u_j\|_{L^2(m)}^2
&=\int_{M\setminus E_j}(|u_j|-1)^2\,\rd m
\leq\bigl\||u_j|-1\bigr\|_{L^2(m)}^2\to 0. \label{eq:closedcase-normalization}
\end{align}
For every $n$, we have 
\begin{align}
\|\pi_\theta(n)p_j-p_j\|_{L^2(m)}
&\leq\|\pi_\theta(n)u_j-u_j\|_{L^2(m)}
+2\|p_j-u_j\|_{L^2(m)},\\
\|p_j-\mathcal A_jp_j\|_{L^2(m)}
&\leq\|u_j-\mathcal A_ju_j\|_{L^2(m)}
+2\|p_j-u_j\|_{L^2(m)}.
\end{align}
Consequently, \eqref{eq:closedcase-common-twist} and
\eqref{eq:closedcase-conjugated-time-difference} remain valid
with $p_j$ in place of $u_j$.
In particular, put
\begin{align}
\varepsilon_j
=\sum_{\sigma=s,u}\int_{N^\sigma}k_\sigma(n)
\|\pi_\theta(n)p_j-p_j\|_{L^2(m)}^2\,\rd n
\to 0.
\end{align}
For $h_{jk}=p_j\overline{p_k}$, the two exponential factors
in $\pi_\theta(n)p_j\,\overline{\pi_\theta(n)p_k}$ cancel.
Thus
\begin{align}
R_nh_{jk}-h_{jk}
&=(\pi_\theta(n)p_j-p_j)\overline{\pi_\theta(n)p_k}
+p_j\,\overline{\pi_\theta(n)p_k-p_k}.
\end{align}
Since $|p_j|\leq1$ and $|\pi_\theta(n)p_k|\leq1$,
\begin{align}
\|(R_n-I)h_{jk}\|_{L^2(m)}
&\leq\|\pi_\theta(n)p_j-p_j\|_{L^2(m)}
+\|\pi_\theta(n)p_k-p_k\|_{L^2(m)},\\
\sum_{\sigma=s,u}\int_{N^\sigma}k_\sigma(n)
\|(R_n-I)h_{jk}\|_{L^2(m)}^2\,\rd n
&\leq2(\varepsilon_j+\varepsilon_k).
\end{align}
A second application of \eqref{eq:active-gap} gives
\begin{align}\label{eq:closedcase-products-constant}
\|h_{jk}-m(h_{jk})\one\|_{L^2(m)}^2
\leq C_{k_s,k_u}(\varepsilon_j+\varepsilon_k).
\end{align}
On the other hand, $|h_{jk}|=1$ outside $E_j\cup E_k$
and is zero on $E_j\cup E_k$, so
\begin{align}
\|h_{jk}\|_{L^2(m)}^2
=1-m(E_j\cup E_k)\geq1-m(E_j)-m(E_k).
\end{align}
Using the orthogonal decomposition into constants and
functions of mean zero, we conclude that
\begin{align}
|m(h_{jk})|^2
&=\|h_{jk}\|_{L^2(m)}^2
-\|h_{jk}-m(h_{jk})\one\|_{L^2(m)}^2 \nonumber\\
&\geq1-m(E_j)-m(E_k)-C_{k_s,k_u}(\varepsilon_j+\varepsilon_k).
\end{align}
Since $|m(h_{jk})|\leq1$, it follows that
\begin{align}\label{eq:closedcase-pairwise-inner-products}
|\langle p_k,p_j\rangle_m|=|m(h_{jk})|\to 1
\quad\text{as }j,k\to\infty.
\end{align}
All the bounds depend on $j,k$ only through quantities
that tend to zero separately, so this convergence holds
uniformly for $j,k$ sufficiently large. 
For sufficiently large $j$, define
$\widehat p_j=p_j/\|p_j\|_{L^2(m)}$.
By \eqref{eq:closedcase-normalization},
$\|\widehat p_j-p_j\|_{L^2(m)}\to0$.
For these unit vectors,
\begin{align}
\inf_{|\zeta|=1}
\|\widehat p_j-\zeta\widehat p_k\|_{L^2(m)}^2
=2-2|\langle\widehat p_j,\widehat p_k\rangle_m|.
\end{align}
The right-hand side tends to zero by
\eqref{eq:closedcase-pairwise-inner-products}.
We may therefore choose a subsequence $j_\ell$ and constants
$\lambda_\ell\in\C$ with $|\lambda_\ell|=1$ such that
\begin{align}
\|\lambda_{\ell+1}\widehat p_{j_{\ell+1}}
-\lambda_\ell\widehat p_{j_\ell}\|_{L^2(m)}\leq2^{-\ell}.
\end{align}
The triangle inequality and the convergence of
$\sum_\ell2^{-\ell}$ show that this sequence is Cauchy
in $L^2(m)$.
After passing to this subsequence and relabeling both
the vectors and the parameters $b_j$, denote the adjusted
vectors again by $u_j$.
They converge in $L^2(m)$ to a vector $u$ of norm one.
The replacements by $p_j$ and $\widehat p_j$ change the
relevant differences by quantities tending to zero;
multiplication by a constant of modulus one does not change their norms.
Thus, \eqref{eq:closedcase-conjugated-time-difference}
still holds for the adjusted vectors, namely
\begin{align}
\left\|u_j-\int_\R\psi(t)e^{-ib_jct}
\pi_{\theta_{b_j}}(a_t)u_j\,\rd t\right\|_{L^2(m)}
\to 0.
\end{align}

The argument for \eqref{eq:closedcase-phase-convergence}
also gives operator-norm convergence
$\pi_{\theta_{b_j}}(a_t)\to\pi_\theta(a_t)$ uniformly for
$t\in\operatorname{supp}\psi$.
Consequently,
\begin{align}
&\left\|\mathcal A_ju_j-
\int_\R\psi(t)e^{-ib_jct}\pi_\theta(a_t)u\,\rd t
\right\|_{L^2(m)} \nonumber\\
\leq{}&\|u_j-u\|_{L^2(m)}
+\sup_{t\in\operatorname{supp}\psi}
\|\pi_{\theta_{b_j}}(a_t)-\pi_\theta(a_t)\|_{L^2(m)\to L^2(m)}
\|u\|_{L^2(m)}
\to 0.
\end{align}
The function $t\mapsto\psi(t)\pi_\theta(a_t)u$ is continuous
with compact support and takes values in $L^2(m)$.
It can therefore be approximated in the norm
$\int_\R\|F(t)\|_{L^2(m)}\,\rd t$ by finite sums of
functions $\mathbf1_{[\alpha,\beta]}(t)v$.
For such a function and $\lambda\ne0$,
\begin{align}
\left\|\int_\alpha^\beta e^{-i\lambda t}v\,\rd t
\right\|_{L^2(m)}
\leq\frac{2}{|\lambda|}\|v\|_{L^2(m)}.
\end{align}
The error in the oscillatory integral is at most the
approximation error in the displayed integral norm.
It follows that
\begin{align}
\left\|\int_\R\psi(t)e^{-ib_jct}\pi_\theta(a_t)u\,\rd t
\right\|_{L^2(m)}\to 0,
\end{align}
because $c>0$ by \eqref{eq:closedcase-positive-mean}
and $|b_j|\to\infty$.
Together with \eqref{eq:closedcase-conjugated-time-difference}
and the preceding comparison, this would imply
$\|u_j\|_{L^2(m)}\to0$, contradicting $\|u_j\|_{L^2(m)}=1$.
This proves \eqref{eq:closedcase-combined-gap}.
We fix the resulting $\varepsilon,b_*>0$, with $0<\varepsilon<1$.
It remains to use this gap in the reconstruction
identities.
For fixed real $b$ and complex $\xi$, write
\begin{align}
\widetilde H_{\sigma,b,\xi}&=M_{v_b}^{-1}H_{\sigma,ib+\xi}M_{v_b},\quad 
\widetilde T_{b,\xi} =M_{v_b}^{-1}T_{ib+\xi}M_{v_b},\\
\widetilde E_{b,\xi}(t)
&=M_{v_b}^{-1}E_{ib+\xi}(t)M_{v_b},\quad 
\widetilde J_{b,\xi}(D')=\widetilde E_{b,\xi}(D')
(I-\widetilde H_{u,b,\xi}).
\end{align}
Choose the smoothing exponent $\rho$ and
$0<q<\min\{1,\rho\}$ as in Lemmas \ref{basic} and \ref{jbound}
for the fixed densities just selected.
Retain $S_q=[L^2(m),H_u^1]_q$ and its dual space $V$
with respect to the $L^2(m)$ pairing.
The multiplier bounds \eqref{eq:closedcase-multiplier-H1}
and \eqref{eq:closedcase-multiplier-V} apply to these spaces.
They show that the conjugations, initially defined on
$L^2(m)$, extend to the operator spaces used below.
These extensions agree with the original formulas on
the dense subspaces where both are defined.

Fix $d_0>0$ small enough that $|\Re z|\leq d_0$ lies
inside the strips of Lemmas \ref{basic} and \ref{jbound}, and
\begin{align}\label{eq:closedcase-small-width}
2\tau_{\max}d_0\leq\frac{q\chi}{2}.
\end{align}
Here $\chi$ is the contraction exponent from Lemma \ref{jbound}.
For $|\xi|\leq d_0$, all derivatives of any fixed order
of the functions $e^{-\xi\omega_n-i(\theta_b)_n(x)}$
are bounded uniformly in $b$, for $x\in M$ and $n$
in the fixed supports of the averaging densities.
Indeed, $\omega_n(x)$ is smooth in these variables,
and $\theta_b$ lies in a fixed compact finite-dimensional
set of smooth forms.
The proof of Lemma \ref{basic} uses only finitely many
such derivative bounds at each fixed Sobolev order.
Applying that proof to the conjugated averages gives
\begin{align}\label{eq:closedcase-uniform-smoothing}
\|\widetilde T_{b,\xi}f\|_{L^2(m)}
\leq C_{q,k_s,k_u,\omega,d_0}\|f\|_{H_H^{-\rho}}
\leq C_{q,k_s,k_u,\omega,d_0}\|f\|_V,
\quad b\in\R,\quad |\xi|\leq d_0.
\end{align}
The last inequality uses $V\hookrightarrow H_H^{-\rho}$.
The same exponents $\rho$ and $q$ are admissible because
the averaging maps and their supports have not changed.
We next check that the estimates for $\widetilde J_{b,\xi}(D')$
are also uniform in $b$.
For $U\in\mathfrak n^u$, differentiation of the first identity
in \eqref{eq:closedcase-conjugated-operators} gives
\begin{align}\label{eq:closedcase-derived-operator}
\widetilde D_{U,b,\xi}f
=Uf-\xi\omega(U)f-i\theta_b(U)f.
\end{align}
The last two terms are bounded multiplication operators,
uniformly for $b\in\R$ and $|\xi|\leq d_0$.
Thus this operator has the same $L^2(m)$ domain as $U$.
For the fixed basis $U_1,\ldots,U_{d_u}$ of $\mathfrak n^u$, put
\begin{align}
\|f\|_{b,\xi}
=\|f\|_{L^2(m)}
+\sum_{j=1}^{d_u}\|\widetilde D_{U_j,b,\xi}f\|_{L^2(m)}.
\end{align}
The product formula \eqref{eq:closedcase-derived-operator}
gives the uniform comparison
\begin{align}\label{eq:closedcase-graph-comparison}
C_{\omega,d_0}^{-1}\|f\|_{H_u^1}
\leq\|f\|_{b,\xi}
\leq C_{\omega,d_0}\|f\|_{H_u^1},\quad f\in H_u^1.
\end{align}

Set $\xi^\sharp=-\overline\xi$.
Since $M_{v_b}$ is unitary on $L^2(m)$,
the adjoint identity \eqref{eq:jbound-adjoint} becomes
\begin{align}\label{eq:closedcase-adjoint}
\widetilde J_{b,\xi}(D')^*
=(I-\widetilde H_{u,b,\xi^\sharp})
\widetilde E_{b,\xi^\sharp}(-D').
\end{align}
The estimate \eqref{eq:jbound-average}, applied to the
conjugated representation and the norm in
\eqref{eq:closedcase-graph-comparison}, gives
\begin{align}
\|(I-\widetilde H_{u,b,\xi^\sharp})f\|_{b,\xi^\sharp}
\leq C_{k_u,\omega,d_0}
\sum_{j=1}^{d_u}\|\widetilde D_{U_j,b,\xi^\sharp}f\|_{L^2(m)}.
\end{align}
Its constant is uniform because the conjugated translations
are uniformly bounded on the fixed kernel support and the
maps $\Ad(n^{-1})$ are uniformly bounded on that support.
Conjugating \eqref{eq:jbound-derived-covariance} gives
\begin{align}
\widetilde D_{U,b,\xi^\sharp}
\widetilde E_{b,\xi^\sharp}(-D')f
=\widetilde E_{b,\xi^\sharp}(-D')
\widetilde D_{\Ad(a_{D'})U,b,\xi^\sharp}f.
\end{align}
By \eqref{eq:closedcase-conjugated-operators},
\begin{align}
\|\widetilde E_{b,\xi^\sharp}(-D')\|_{L^2(m)\to L^2(m)}
\leq e^{\tau_{\max}d_0D'}.
\end{align}
Combining this with the contraction
$\|\Ad(a_{D'})|_{\mathfrak n^u}\|\leq Ce^{-\chi D'}$,
linearity of \eqref{eq:closedcase-derived-operator} in $U$,
and \eqref{eq:closedcase-graph-comparison}, we obtain
\begin{align}\label{eq:closedcase-adjoint-bounds}
\|\widetilde J_{b,\xi}(D')^*\|_{L^2(m)\to L^2(m)}
&\leq C_{k_u,\omega,d_0}e^{\tau_{\max}d_0D'},\\
\|\widetilde J_{b,\xi}(D')^*\|_{H_u^1\to H_u^1}
&\leq C_{k_u,\omega,d_0}e^{(\tau_{\max}d_0-\chi)D'},
\quad D'\geq1.
\end{align}
In particular, the two graph-norm comparisons introduce
no powers of $B=2+|b|$.
The factor $e^{-ibcD'}$ in the evolution has modulus one
and likewise contributes no growth in $b$.
Interpolating the two estimates in
\eqref{eq:closedcase-adjoint-bounds} on
$S_q=[L^2(m),H_u^1]_q$, and then taking the dual with
respect to the $L^2(m)$ pairing, as in
\eqref{eq:jbound-positive}, gives
\begin{align}\label{eq:closedcase-uniform-J}
\|\widetilde J_{b,\xi}(D')\|_{V\to V}
\leq C_{q,k_u,\omega,d_0}
e^{-(q\chi-\tau_{\max}d_0)D'}.
\end{align}
The inclusion $L^2(m)\hookrightarrow V$ also gives
\begin{align}\label{eq:closedcase-uniform-E}
\|\widetilde E_{b,\xi}(D')\|_{L^2(m)\to V}
\leq C_q e^{\tau_{\max}d_0D'}.
\end{align}
For fixed $b,D'$, all these families are holomorphic
in $\xi$ in the indicated operator norms.
Indeed, they are conjugates, by multipliers independent
of $\xi$, of the holomorphic families in
Lemmas \ref{basic} and \ref{jbound} and
\eqref{mix:eq:weighted-evolution}.

By \eqref{eq:closedcase-small-width},
$q\chi-\tau_{\max}d_0>0$.
For all sufficiently large $D'$, uniformly in $b$ and $|\xi|\leq d_0$,
\eqref{eq:closedcase-uniform-J} is less than $1/2$.
Define
\begin{align}
\widetilde L_{b,\xi}(D')
=\widetilde T_{b,\xi}
(I-\widetilde J_{b,\xi}(D'))^{-1}
\widetilde E_{b,\xi}(D').
\end{align}
The inverse acts on $V$, is given by the convergent series
$\sum_{j=0}^\infty(\widetilde J_{b,\xi}(D'))^j$,
and has norm at most $2$.
It also gives an inverse for the original operator:
\begin{align}\label{eq:closedcase-original-inverse}
(I-J_{ib+\xi}(D'))^{-1}
=M_{v_b}(I-\widetilde J_{b,\xi}(D'))^{-1}M_{v_b}^{-1}
\quad\text{on }V.
\end{align}
This conclusion does not require the norm of
$J_{ib+\xi}(D')$ itself to be less than one.
Using \eqref{eq:closedcase-uniform-smoothing},
\eqref{eq:closedcase-uniform-J}, and
\eqref{eq:closedcase-uniform-E}, we obtain
\begin{align}\label{eq:closedcase-L-comparison}
&\|\widetilde L_{b,\xi}(D')
-\widetilde T_{b,\xi}\widetilde E_{b,\xi}(D')\|_{L^2(m)\to L^2(m)} \nonumber\\
={}&\|\widetilde T_{b,\xi}
(I-\widetilde J_{b,\xi}(D'))^{-1}
\widetilde J_{b,\xi}(D')\widetilde E_{b,\xi}(D')
\|_{L^2(m)\to L^2(m)} \nonumber\\
\leq{}&C_{q,k_s,k_u,\omega,d_0}
e^{-(q\chi-2\tau_{\max}d_0)D'}
\leq C_{q,k_s,k_u,\omega,d_0}e^{-\kappa D'},
\quad \kappa=q\chi/2>0.
\end{align}
Choose $T_\psi>0$ with $\operatorname{supp}\psi\subset[-T_\psi,T_\psi]$.
Fix $D$ sufficiently large that, for every
$D'\in[D-T_\psi,D+T_\psi]$, we have $D'\geq1$,
$\|\widetilde J_{b,\xi}(D')\|_{V\to V}<1/2$, and the
last bound in \eqref{eq:closedcase-L-comparison} is less than
$\varepsilon/4$.
These choices are independent of $b$ and $|\xi|\leq d_0$,
and apply in particular to $D'=D$ and $D'=D+t$
for $t\in\operatorname{supp}\psi$.
At $\xi=0$, the group law
$E_{ib}(D+t)=E_{ib}(t)E_{ib}(D)$ gives
\begin{align}
\int_\R\psi(t)\widetilde T_{b,0}
\widetilde E_{b,0}(D+t)\,\rd t 
=M_{v_b}^{-1}T_{ib}
\left(\int_\R\psi(t)E_{ib}(t)\,\rd t\right)
E_{ib}(D)M_{v_b}
=M_{v_b}^{-1}T_{ib}A_bE_{ib}(D)M_{v_b}.
\end{align}
Since $M_{v_b}$ and $E_{ib}(D)$ are unitary,
\eqref{eq:closedcase-combined-gap} implies
\begin{align}\label{eq:closedcase-time-averaged-contraction}
\left\|\int_\R\psi(t)\widetilde T_{b,0}
\widetilde E_{b,0}(D+t)\,\rd t\right\|_{L^2(m)\to L^2(m)}
\leq1-\varepsilon,\quad |b|\geq b_*.
\end{align}
The time integrals are defined after
applying the operators to a vector in the stated domain.
The integrals in the last two displays exist in $L^2(m)$
by strong continuity in $t$ and
the uniform bounds for $t$ in the compact support of $\psi$.

For real $s$ and complex $\xi$,
\begin{align}
|e^{-\xi s}-1|\leq|\xi|\,|s|e^{|\xi||s|}.
\end{align}
In \eqref{eq:closedcase-conjugated-operators}, apply this
inequality to $s=\omega_n(x)$ on the kernel supports
and to $s=\Theta_{D+t}(x)$.
These functions are uniformly bounded for the fixed $D$
and $t\in\operatorname{supp}\psi$.
Expanding the difference of the products into differences
of their individual factors therefore gives
\begin{align}
\sup_{t\in\operatorname{supp}\psi}
\|\widetilde T_{b,\xi}\widetilde E_{b,\xi}(D+t)
-\widetilde T_{b,0}\widetilde E_{b,0}(D+t)\|_{L^2(m)\to L^2(m)} 
\leq C_{D,k_s,k_u,\omega,d_0,\psi}|\xi|,
\quad |\xi|\leq d_0.
\end{align}
Choose $0<d<d_0$ such that
$C_{D,k_s,k_u,\omega,d_0,\psi}d<\varepsilon/4$,
and small enough that $|\Re z|<d$ lies in the strip
of Theorem \ref{thm:fixed-merom}.
Combining this with \eqref{eq:closedcase-time-averaged-contraction},
and \eqref{eq:closedcase-L-comparison}, we have 
\begin{align}\label{eq:closedcase-averaged-L}
\left\|\int_\R\psi(t)\widetilde L_{b,\xi}(D+t)\,\rd t
\right\|_{L^2(m)\to L^2(m)}
\leq1-\varepsilon+\frac{\varepsilon}{4}+\frac{\varepsilon}{4}
=1-\frac{\varepsilon}{2},
\quad |b|\geq b_*,\quad |\xi|<d.
\end{align}
Write
\begin{align}\label{eq:closedcase-bar-L}
\overline L_{b,\xi}v
=\int_\R\psi(t)\widetilde L_{b,\xi}(D+t)v\,\rd t.
\end{align}
To justify this integral, first note that
$D'\mapsto\widetilde J_{b,\xi}(D')v$ is continuous in
$L^2(m)$ for $v\in L^2(m)$, by the evolution formula.
The inclusion $L^2(m)\hookrightarrow V$, density of $L^2(m)$
in $V$, and \eqref{eq:closedcase-uniform-J} extend this
continuity to every $v\in V$, with convergence in $V$.
The identity 
$$
A^{-1}-B^{-1}=A^{-1}(B-A)B^{-1}
$$ 
and the uniform bound on the inverses give the same continuity
for $(I-\widetilde J_{b,\xi}(D'))^{-1}v$.
For $v\in L^2(m)$, the vector $\widetilde E_{b,\xi}(D')v$
is continuous in $L^2(m)$, and hence in $V$.
Combining these facts with the boundedness of
$\widetilde T_{b,\xi}:V\to L^2(m)$ proves continuity
of $t\mapsto\widetilde L_{b,\xi}(D+t)v$ in $L^2(m)$.
The integral in \eqref{eq:closedcase-bar-L} is therefore
well defined and gives a bounded operator on $L^2(m)$.
The integrands are holomorphic in $\xi$ in operator norm,
with bounds uniform for $t\in\operatorname{supp}\psi$
and $\xi$ in compact subsets of $\{|\xi|<d\}$.
Cauchy's integral formula gives uniform bounds for
their derivatives and Taylor remainders on smaller disks.
Integrating these remainders shows that
$\xi\mapsto\overline L_{b,\xi}$ is holomorphic in operator norm.
By \eqref{eq:closedcase-averaged-L},
\begin{align}\label{eq:closedcase-bar-inverse}
(I-\overline L_{b,\xi})^{-1}
=\sum_{j=0}^\infty(\overline L_{b,\xi})^j,
\quad
\|(I-\overline L_{b,\xi})^{-1}\|_{L^2(m)\to L^2(m)}
\leq2/\varepsilon.
\end{align}
This inverse is holomorphic for $|\xi|<d$.
To apply \eqref{rec1}, define, for $D'\in[D-T_\psi,D+T_\psi]$,
\begin{align}
\mathcal S_{D'}(z)
=T_z(I-J_z(D'))^{-1}F_{D'}(z)+H_{u,z}e_s(z),
\end{align}
as an operator from $H^1(M)$ to $L^2(m)$.
The inverse exists by \eqref{eq:closedcase-original-inverse}.
The algebra proving \eqref{rec1} and \eqref{rec2} uses
only this invertibility and the finite-time identity
\eqref{eq:finite-time-resolvent}, so it applies to every such $D'$.
For $\Re\xi>0$, $z=ib+\xi$, and $f\in H^1(M)$, put
\begin{align}
u=R(z)f,\quad w=H_{u,z}u,\quad
\widetilde f=M_{v_b}^{-1}f,\quad
\widetilde w=M_{v_b}^{-1}w.
\end{align}
The vector $w$ is independent of $D'$.
Define also
\begin{align}
\widetilde{\mathcal S}_{b,\xi,D'}
=M_{v_b}^{-1}\mathcal S_{D'}(ib+\xi)M_{v_b},\quad 
\widetilde F_{b,\xi,D'}
=M_{v_b}^{-1}F_{D'}(ib+\xi)M_{v_b},\quad 
\widetilde e_{s,b,\xi}
=M_{v_b}^{-1}e_s(ib+\xi)M_{v_b}.
\end{align}
Conjugating \eqref{rec1} and averaging against $\psi(t)\,\rd t$
therefore gives the exact identity
\begin{align}\label{eq:closedcase-averaged-reconstruction}
(I-\overline L_{b,\xi})\widetilde w
=\int_\R\psi(t)\widetilde{\mathcal S}_{b,\xi,D+t}
\widetilde f\,\rd t.
\end{align}

Since multiplication by $\tau$ commutes with $M_{v_b}$,
\begin{align}
\widetilde F_{b,\xi,D'}v
=\int_0^{D'}\widetilde E_{b,\xi}(s)(\tau v)\,\rd s,\quad 
\|\widetilde F_{b,\xi,D'}\|_{L^2(m)\to L^2(m)}
\leq\tau_{\max}D'e^{\tau_{\max}d_0D'}
\leq C_{D,d_0,\psi}.
\end{align}
Here $D'$ ranges over the fixed compact interval above.
By $B=2+|b|$, Lemma \ref{basic}, \eqref{eq:closedcase-multiplier-H1},
and the unitarity of $M_{v_b}$ on $L^2(m)$,
\begin{align}\label{eq:closedcase-es-bound}
\|\widetilde e_{s,b,\xi}\|_{H^1(M)\to L^2(m)}
\leq\|e_s(ib+\xi)\|_{H^1(M)\to L^2(m)}
\|M_{v_b}\|_{H^1(M)\to H^1(M)} 
\leq C_{k_s,k_u,\omega,d_0}B^2. 
\end{align}
We used $2+|\Im(ib+\xi)|\leq C_{d_0}B$.
Consequently, the identity
\begin{align}
\widetilde{\mathcal S}_{b,\xi,D'}
=\widetilde T_{b,\xi}
(I-\widetilde J_{b,\xi}(D'))^{-1}\widetilde F_{b,\xi,D'}
+\widetilde H_{u,b,\xi}\widetilde e_{s,b,\xi}
\end{align}
and the uniform bounds already established imply
\begin{align}\label{eq:closedcase-S-bound}
\|\widetilde{\mathcal S}_{b,\xi,D'}\|_{H^1(M)\to L^2(m)}
\leq C_{q,k_s,k_u,\omega,d_0,D,\psi}B^2.
\end{align}
All the factors in this identity are holomorphic in $\xi$
in the operator norms needed for the displayed compositions.
The same argument used for \eqref{eq:closedcase-bar-L}
therefore shows that
\begin{align}
\overline{\mathcal S}_{b,\xi}v
=\int_\R\psi(t)\widetilde{\mathcal S}_{b,\xi,D+t}v\,\rd t
\end{align}
defines a family $\xi\mapsto\overline{\mathcal S}_{b,\xi}$
that is holomorphic in the $H^1(M)\to L^2(m)$ operator norm
and satisfies the bound \eqref{eq:closedcase-S-bound}.

For every $|\xi|<d$, define bounded linear operators
on inputs $v\in H^1(M)$ by
\begin{align}\label{eq:closedcase-continued-solutions}
\mathcal W_b(\xi)v
&=(I-\overline L_{b,\xi})^{-1}
\overline{\mathcal S}_{b,\xi}v,\\
\mathcal U_b(\xi)v
&=(I-\widetilde J_{b,\xi}(D))^{-1}
\bigl(\widetilde F_{b,\xi,D}v
+\widetilde E_{b,\xi}(D)\mathcal W_b(\xi)v\bigr).
\end{align}
They are holomorphic in the $H^1(M)\to L^2(m)$ and
$H^1(M)\to V$ operator norms, respectively.
For $\Re\xi>0$, \eqref{eq:closedcase-averaged-reconstruction}
and \eqref{eq:closedcase-bar-inverse} give
$\widetilde w=\mathcal W_b(\xi)\widetilde f$.
The conjugate of \eqref{rec2} at the fixed time $D$ then gives
\begin{align}
M_{v_b}^{-1}R(ib+\xi)f=\mathcal U_b(\xi)M_{v_b}^{-1}f.
\end{align}
Hence, $R_b(ib+\xi)=M_{v_b}\mathcal U_b(\xi)M_{v_b}^{-1}$
defines a holomorphic continuation of $R(z)$ from $H^1(M)$
to $V$ on $|z-ib|<d$, for every $|b|\geq b_*$.

All auxiliary choices $\rho,q,d_0,D,d,\varepsilon,b_*$
are fixed independently of $b$.
Absorbing their dependence into the constants, the bounds
\eqref{eq:closedcase-bar-inverse}, \eqref{eq:closedcase-S-bound},
and \eqref{eq:closedcase-uniform-E} imply
\begin{align}
\|\mathcal W_b(\xi)\|_{H^1(M)\to L^2(m)}
+\|\mathcal U_b(\xi)\|_{H^1(M)\to V}
\leq C_{q,k_s,k_u,\omega,\psi}B^2.
\end{align}
Using \eqref{eq:closedcase-multiplier-H1},
\eqref{eq:closedcase-multiplier-V}, and
$V\hookrightarrow H^{-q}(M)$, we conclude that
\begin{align}\label{eq:closedcase-resolvent-polynomial}
\|R_b(ib+\xi)\|_{H^1(M)\to H^{-q}(M)}
&\leq C_q\|M_{v_b}\|_{V\to V}
\|\mathcal U_b(\xi)\|_{H^1(M)\to V}
\|M_{v_b}^{-1}\|_{H^1(M)\to H^1(M)} \nonumber\\
&\leq C_{q,k_s,k_u,\omega,\psi}(2+|b|)^{3+q}.
\end{align}

Each disk $|z-ib|<d$ lies in the strip of
Theorem \ref{thm:fixed-merom} by the choice of $d$.
On its intersection with $\Re z>0$, the family $R_b(z)$
agrees with the resolvent $R(z)=(z-Y)^{-1}$.
The identity theorem for meromorphic operator families
therefore identifies $R_b(z)$ with the continuation
from Theorem \ref{thm:fixed-merom} throughout the disk.
In particular, these holomorphic families agree on overlaps.
Choosing $b=\Im z$ in \eqref{eq:closedcase-resolvent-polynomial}
gives the corresponding polynomial bound on
$|\Re z|<d$, $|\Im z|>b_*$.
The same bound holds after composing with
$P_\mu:H^1(M)\to H^1(M)$.

Apply Proposition \ref{prop:localstrip} to
$i[-b_*-2,b_*+2]$.
It supplies a holomorphic continuation of $R(z)P_\mu$
to an open neighborhood of this compact segment.
Choose $0<d_3<d$ sufficiently small that the compact rectangle
$|\Re z|\leq d_3$, $|\Im z|\leq b_*+1$ lies in that neighborhood.
The continued operator norm is bounded on this rectangle
by continuity and compactness.
This continuation agrees with the centered families
already constructed, since both coincide with the same
meromorphic continuation.
Together they are holomorphic on a neighborhood of
$|\Re z|\leq d_3$, and satisfy \eqref{strip}, for example
with $k_3=3+q$ and an enlarged constant.
Finally, choose integers $N>k_3+2$ and
$r\geq\max\{N+1,q\}$ and any $0<d_4<\min\{1,d_3\}$.
Proposition \ref{prop:strip-inversion}, with $a_0=1$,
gives the exponential correlation estimate \eqref{mix}
for the flow generated by $Y=X/\tau$ and its invariant
probability measure $\mu$. This completes the proof.
\end{proof}

\section{Cancellation for commuting opposite weights}\label{sec:commute}

For commuting stable and unstable directions, interchanging two legs
preserves the endpoint. The difference between the corresponding
time integrals is a periodic cycle functional \cite{KK96,DK05}.
Following the cancellation principle of
\cite[Sections 4--8]{Dolgopyat98}, we use variation of this difference
to estimate the complex weights.

Positive variance supplies a nonzero phase derivative in
Lemma \ref{detect}. Lemma \ref{small} controls the measure of its
small values, and Lemma \ref{osc} converts this control into a power
bound for the weighted averages. The root-system consequences and
matrix examples at the end identify generators to which this
argument applies.

\begin{theorem}[Commuting opposite weights]\label{thm:commuting}
Assume Hypothesis \ref{hyp:setup}, and let $Y$ and $\mu$
be as in \eqref{eq:measure}. Write $X_h$ for the hyperbolic
component of the real Jordan decomposition of $X$.
If there exist nonzero real vectors $S,U\in\g$ and numbers $\alpha,\beta>0$
such that
\begin{align}\label{pair}
 [X_h,S]=\alpha S,\quad [X_h,U]=-\beta U,\quad [S,U]=0,
\end{align}
then the time change generated by $X/\tau$ satisfies the exponential correlation bound \eqref{mix}
on the full quotient. Both equal and unequal absolute weights are allowed, with arbitrary commuting
elliptic and nilpotent Jordan components.
\end{theorem}

We first prove the estimate for positive variance, namely
$\Var_X(\tau-m(\tau))>0$. The zero-variance case will be treated
at the end of the proof of Theorem \ref{thm:commuting}.
For the derivative estimates assume $0<\beta\leq\alpha$ and put
$\varrho=\beta/\alpha$. Here $\varrho$ denotes the ratio of the two
weights. Lemma \ref{osc} explains how time reversal gives the
operator estimate in the original order when $\alpha<\beta$.

We may choose the commuting vectors in \eqref{pair} to be
annihilated by $\ad X_n$. Indeed, let $j_S,j_U$ be the largest
nonnegative integers such that
$(\ad X_n)^{j_S}S\ne0$ and $(\ad X_n)^{j_U}U\ne0$.
The leading coefficients of the two polynomials
$e^{t\ad X_n}S$ and $e^{t\ad X_n}U$ are
\begin{align}
S_0=\frac{(\ad X_n)^{j_S}S}{j_S!},\quad
U_0=\frac{(\ad X_n)^{j_U}U}{j_U!}.
\end{align}
They are nonzero by the definition of $j_S,j_U$.
Their images under $\ad X_n$ vanish because the next powers
of $\ad X_n$ applied to $S,U$ are zero.
Thus $S_0,U_0\in\ker\ad X_n$.
Since $\ad X_h$ commutes with $\ad X_n$, their respective
$X_h$-weights are still $\alpha$ and $-\beta$.
Moreover,
\begin{align}
 [e^{t\ad X_n}S,e^{t\ad X_n}U]
 =e^{t\ad X_n}[S,U]=0.
\end{align}
The coefficient of $t^{j_S+j_U}$ is $[S_0,U_0]$, so these
leading coefficients commute.

Put $K_t=\Ad(\exp(-tX_e))$.
Since $X_e$ is the elliptic Jordan component, the closure
$\mathcal K$ of $\{K_t:t\in\R\}$ in $\mathrm{GL}(\g)$
is a compact group.
Starting from an inner product on $\g$, integrate it over
$\mathcal K$ against its Haar probability measure.
The resulting inner product makes every $K\in\mathcal K$
an isometry. Normalize $S_0,U_0$ in this norm and let
\begin{align}
\mathcal O=\overline{\{(K_tS_0,K_tU_0):t\in\R\}}.
\end{align}
The operators $K_t$ preserve Lie brackets and commute with
$\ad X_h$ and $\ad X_n$.
Consequently, every $(S,U)\in\mathcal O$ consists of
commuting unit vectors in $\ker\ad X_n$, of weights
$\alpha$ and $-\beta$, respectively.
The commuting Jordan decomposition therefore gives
\begin{align}\label{eq:commuting-transport}
\Ad(a_{-t})S=e^{-\alpha t}K_tS,\quad
\Ad(a_{-t})U=e^{\beta t}K_tU.
\end{align}
For the pair currently under consideration, write
$s_v=\exp(vS)$ and $u_w=\exp(wU)$.
The relation $[S,U]=0$ implies $s_vu_w=u_ws_v$ for all
$v,w\in\R$.
All estimates below on fixed bounded parameter sets are uniform
over the compact set $\mathcal O$. 
We use $b_n^\sigma$ for the signed integrals in
\eqref{core:eq:stable unstable-cocycle}, and
$\pi_{\sigma,z}(n)=e^{zb_n^\sigma}R_n$. Lemma \ref{core:lem:cocycle-regularity} gives the cocycle
identity, joint H\"older regularity and smooth dependence on the leg parameter. In particular
$\pi_{\sigma,ib}$ is a unitary representation on $L^2(m)$.

\subsection{The derivative that detects oscillation}

Let $\Delta_v=R_{s_v}-I$ and $\nabla_w=R_{u_w}-I$.
The phases of the two words $s_vu_w$ and $u_ws_v$ are
$b^s_{s_v}(x)+b^u_{u_w}(xs_v)$ and
$b^u_{u_w}(x)+b^s_{s_v}(xu_w)$.
Their difference is
\begin{align}\label{eq:commuting-phase-difference}
\Delta_v b^u_{u_w}(x)-\nabla_w b^s_{s_v}(x).
\end{align}
Substituting the signed integrals from
\eqref{core:eq:stable unstable-cocycle}, and using the
commutation of $\Delta_v$ and $\nabla_w$, gives
\begin{align}\label{rectangle}
P(x,v,w)=-\int_\R\Delta_v\nabla_w R_{a_t}\tau(x)\,\rd t.
\end{align}
The endpoints agree because $s_vu_w=u_ws_v$.
For $|v|,|w|\leq R$, the fundamental theorem of calculus
and \eqref{eq:commuting-transport} give
\begin{align}
\|\Delta_v\nabla_w R_{a_t}\tau\|_{L^\infty(m)}
&\leq C_{\mathcal O,R}e^{-\alpha t},\quad t\geq0,\\
\|\Delta_v\nabla_w R_{a_t}\tau\|_{L^\infty(m)}
&\leq C_{\mathcal O,R}e^{\beta t},\quad t\leq0.
\end{align}
For the first bound, estimate the unstable difference by twice
the supremum norm and integrate one stable derivative.
For the second, interchange the roles of the two differences.
These bounds prove absolute convergence in \eqref{rectangle}.

Differentiating one unstable leg introduces a factor $e^{\beta t}$.
One stable difference then gives decay $e^{-(\alpha-\beta)t}$
as $t\to+\infty$ when $\alpha>\beta$, but no decay when
$\alpha=\beta$.
We use a second stable difference to treat both cases together.
We define 
\begin{align}
Q(x,v,h,w)&=P(xs_h,v,w)-P(x,v,w),\label{eq:commuting-Q-definition} \\
F(x,v,h)&=-\int_\R\Delta_h\Delta_v U R_{a_t}\tau(x)\,\rd t.\label{F}
\end{align}
For a smooth function $H$, two applications of the fundamental
theorem of calculus give
\begin{align}\label{eq:commuting-double-difference}
\Delta_h\Delta_v UH
=\int_0^h\int_0^v R_{s_{r+r'}}S^2UH\,\rd r'\,\rd r.
\end{align}
The integrals have their usual oriented meaning for negative $v$ or $h$.
Applying \eqref{eq:commuting-transport} to $S^2UR_{a_t}\tau$ yields
\begin{align}\label{eq:commuting-F-tails}
\|\Delta_h\Delta_v UR_{a_t}\tau\|_{L^\infty(m)}
&\leq C_{\mathcal O}|vh|e^{(\beta-2\alpha)t},\quad t\geq0,\\
\|\Delta_h\Delta_v UR_{a_t}\tau\|_{L^\infty(m)}
&\leq4\|UR_{a_t}\tau\|_{L^\infty(m)}
\leq C_{\mathcal O}e^{\beta t},\quad t\leq0.
\end{align}
Both bounds are integrable since $0<\beta\leq\alpha$.
They remain valid with the base point replaced by $xu_w$.
Differentiation under the integral defining $Q$ is therefore
justified by dominated convergence and gives
\begin{align}\label{eq:commuting-Q-derivative}
\partial_wQ(x,v,h,w)=F(xu_w,v,h).
\end{align}
In particular, $Q$ is continuously differentiable in $w$.

We will need uniform H\"older continuity of this derivative.
Put $\chi_1=\min\{\beta,2\alpha-\beta\}>0$.
On a box $|v|,|h|,|w|\leq R$, the integral outside $[-T,T]$
in \eqref{F} is bounded by $C_{\mathcal O,R}e^{-\chi_1T}$.
On $[-T,T]$, the integrand is smooth in the base point,
the parameters, and the pair $(S,U)$.
The derivatives of right translation by $a_t$ grow at most
exponentially, while all other group parameters range over
compact sets. Thus the integral over $[-T,T]$ has first
derivatives bounded by $C_{\mathcal O,R}e^{CT}$.
At two arguments at distance $0<d\leq1/2$, the difference
of $F$, or of the function in \eqref{eq:commuting-Q-derivative},
is consequently at most
\begin{align}
C_{\mathcal O,R}\bigl(de^{CT}+e^{-\chi_1T}\bigr).
\end{align}
Taking $T=\log(1/d)/(C+\chi_1)$ proves a uniform
$C^\theta$ bound for some $0<\theta<1$ on every such box,
jointly with the pair in $\mathcal O$.

\begin{lemma}[Positive variance detects a nonzero rectangle derivative]\label{detect}
Under the assumptions and normalization above, for every
$(S,U)\in\mathcal O$ the function $F_{S,U}$ defined by
\eqref{F} is continuous and is not identically zero on
$M\times\mathbb R^2$.
\end{lemma}

\begin{proof}
The estimates \eqref{eq:commuting-F-tails} and the uniform
continuity just proved show that $F_{S,U}$ is well defined
and continuous for every pair in $\mathcal O$.
Fix one pair and put $f=\tau-m(\tau)$.
Suppose, for a contradiction, that its function $F$ is
identically zero.
By \eqref{eq:commuting-Q-derivative}, $Q$ is independent of $w$.
Since \eqref{rectangle} gives $Q(x,v,h,0)=0$, it follows
that $Q$ is identically zero.

Recall that, for smooth centered real functions,
\begin{align}
D(f,k)=\int_\R\langle R_{a_t}f,k\rangle_m\,\rd t,
\quad D(f,f)=\Var_X(f)>0,
\end{align}
as in \eqref{eq:variance-definition}.
The constant part of $\tau$ disappears under each difference.
Pairing $Q=0$ with a smooth centered real function $k$,
and moving translations to $k$ by Haar invariance, therefore gives
\begin{align}
0=-\int_\R \langle\Delta_h\Delta_v\nabla_w R_{a_t}f,k\rangle_m\,\rd t
=-D(f,\Delta_{-v}\Delta_{-h}\nabla_{-w}k).
\end{align}
Here $\Delta_v^*=\Delta_{-v}$ and $\nabla_w^*=\nabla_{-w}$,
and the differences commute.
The interchange of the integrals is justified by the tail
bounds above; equivalently, after transferring the differences,
\eqref{eq:homogeneous-correlation} gives absolute convergence.
Replacing the three parameters by their negatives yields
\begin{align}\label{eq:detect-annihilation}
D(f,\Delta_v\Delta_h\nabla_w k)=0,
\quad v,h,w\in\R.
\end{align}

We approximate $f$ by averages of the functions occurring
in \eqref{eq:detect-annihilation}.
For $T\geq2$, define bounded operators on $L^2(m)$ by
\begin{align}
A_Tg=\frac1T\int_0^T R_{s_v}g\,\rd v,
\quad C_Tg=\frac1T\int_0^T R_{u_w}g\,\rd w.
\end{align}
Both integrals are taken in $L^2(m)$.
The operators are contractions, commute with each other,
and preserve Haar mean.
By \eqref{eq:unipotent-escape} and \eqref{coeff}, there is
$\epsilon_0>0$ such that
\begin{align}\label{eq:detect-line-correlation}
|\langle R_{s_v}f,f\rangle_m|
+|\langle R_{u_v}f,f\rangle_m|
\leq C_{\mathcal O}(1+|v|)^{-\epsilon_0}.
\end{align}
The constants can be chosen uniformly over $\mathcal O$:
the pairs are obtained from the fixed pair by a compact
group of Lie algebra automorphisms, so the polynomial
adjoint estimates used in \eqref{eq:unipotent-escape}
have uniform constants on this family.
Unitarity and Fubini's theorem now give
\begin{align}
\|A_Tf\|_{L^2(m)}^2
&=\frac1{T^2}\int_0^T\int_0^T
\langle R_{s_{v-v'}}f,f\rangle_m\,\rd v\,\rd v' \\
&\leq\frac{2C_{\mathcal O}}{T^2}
\int_0^T(T-u)(1+u)^{-\epsilon_0}\,\rd u 
\leq\frac{2C_{\mathcal O}}T\int_0^T(1+u)^{-\epsilon_0}\,\rd u.
\end{align}
The last integral is bounded by a constant times
$T^{1-\epsilon_0}$ if $\epsilon_0<1$, by $\log T$ if
$\epsilon_0=1$, and by a constant if $\epsilon_0>1$.
The same calculation applies to $C_Tf$.
Thus, for $\epsilon=\frac14\min\{1,\epsilon_0\}$,
\begin{align}\label{eq:detect-average-decay}
\|A_Tf\|_{L^2(m)}+\|C_Tf\|_{L^2(m)}
\leq C_{\mathcal O}T^{-\epsilon}.
\end{align}

Set $e_T=f-(I-A_T)^2(I-C_T)f$.
Expanding the product gives
\begin{align}
e_T=2A_Tf-A_T^2f+C_Tf-2A_TC_Tf+A_T^2C_Tf.
\end{align}
Contractivity and \eqref{eq:detect-average-decay} imply
\begin{align}
\|e_T\|_{L^2(m)}
\leq3\|A_Tf\|_{L^2(m)}+4\|C_Tf\|_{L^2(m)}
\leq C_{\mathcal O}T^{-\epsilon}.
\end{align}
To control its Sobolev norm, recall the fixed integer $r_0$
from \eqref{coeff}.
Differentiating a translation uses
$ZR_g=R_g(\Ad(g^{-1})Z)$.
The matrices $\Ad(s_v)$ and $\Ad(u_w)$ are polynomials
in $v,w$, with coefficients uniformly bounded over $\mathcal O$.
It follows, by applying this identity to products of at most
$r_0$ fixed basis fields, that for some fixed $K\geq0$,
\begin{align}
\sup_{0\leq v\leq2T,\ 0\leq w\leq T}
\|R_{s_vu_w}f\|_{H^{r_0}(M)}\leq C_{\mathcal O}T^K.
\end{align}
Every term defining $e_T$ is an average of such translates.
Since all translations preserve centering, we obtain
\begin{align}\label{eq:detect-error}
\|e_T\|_{L^2(m)}\leq C_{\mathcal O}T^{-\epsilon},\quad
\|e_T\|_{H^{r_0}(M)}\leq C_{\mathcal O}T^K,\quad m(e_T)=0.
\end{align}

Split the integral defining $D(e_T,e_T)$ at $|t|=L\log T$.
On the middle interval, unitarity gives
\begin{align}
\int_{|t|\leq L\log T} |\langle R_{a_t}e_T,e_T\rangle_m|\,\rd t
\leq 2L\log T\,\|e_T\|_{L^2(m)}^2 
\leq C_{\mathcal O,L}(\log T)T^{-2\epsilon}.
\end{align}
On the complement, \eqref{eq:homogeneous-correlation} and
\eqref{eq:detect-error} imply
\begin{align}
\int_{|t|>L\log T}
|\langle R_{a_t}e_T,e_T\rangle_m|\,\rd t
\leq C_{\mathcal O}T^{2K}\int_{|t|>L\log T}e^{-c|t|}\,\rd t
\leq C_{\mathcal O}T^{2K-cL}.
\end{align}
Choose $L>2K/c$. Both bounds then tend to zero, so $D(e_T,e_T)\to 0$. 

Finally, the definitions of $A_T,C_T$ give
\begin{align}
(I-A_T)^2(I-C_T)f
=-\frac1{T^3}\int_{[0,T]^3}
\Delta_v\Delta_h\nabla_w f\,\rd v\,\rd h\,\rd w.
\end{align}
At fixed $T$, these smooth functions have bounded Sobolev
norms on the parameter box, so
\eqref{eq:homogeneous-correlation} justifies interchanging
the parameter integrals with the time integral defining $D$. 
By \eqref{eq:detect-annihilation}, we obtain 
\begin{align}
D(f,(I-A_T)^2(I-C_T)f)=0,\quad D(f,f)=D(f,e_T).
\end{align}
The Cauchy--Schwarz inequality \eqref{eq:variance-cs} therefore gives
\begin{align}
D(f,f)^2=|D(f,e_T)|^2\leq D(f,f)D(e_T,e_T).
\end{align}
Since $D(f,f)>0$, division by $D(f,f)$ followed by
$D(e_T,e_T)\to 0$ is a contradiction.
This proves the assertion for the chosen pair, and the argument
applies to every pair in $\mathcal O$.
\end{proof}

We next estimate the measure of the set on which $F$ is small.
The identity $\Delta_{v+v'}=\Delta_v+R_{s_v}\Delta_{v'}$
implies additivity in each of its two parameters, with a
corresponding translation of the base point.
In particular,
\begin{align}\label{eq:commuting-F-additivity}
F(x,v+v',h)&=F(x,v,h)+F(xs_v,v',h),\\
F(x,v,h+h')&=F(x,v,h)+F(xs_h,v,h').
\end{align}
For $0<\delta\leq1$, set $t=(\log\delta)/\alpha$.
Applying these identities successively gives
\begin{align}
&F(x,v+\delta p,h+\delta q)-F(x,v+\delta p,h)
-F(x,v,h+\delta q)+F(x,v,h) \nonumber\\
={}&F(xs_{v+h},\delta p,\delta q) 
=\delta^\varrho F_{K_tS,K_tU}(xs_{v+h}a_t,p,q).\label{scale}
\end{align}
For the last equality, the identity
$R_nR_{a_t}=R_{a_t}R_{a_{-t}na_t}$ and its differentiated
version transport the two stable differences and the unstable
derivative in \eqref{F}.
Their factors in \eqref{eq:commuting-transport} are
$e^{-\alpha t}$ and $e^{\beta t}$, respectively.
After shifting the integration variable by $t$, this gives
\begin{align}
F_{S,U}(y,v,h)
=e^{\beta t}F_{K_tS,K_tU}
(ya_t,e^{-\alpha t}v,e^{-\alpha t}h).
\end{align}
Since $e^{-\alpha t}\delta=1$ and
$e^{\beta t}=\delta^\varrho$, the identity \eqref{scale} follows.

\begin{lemma}[Sublevel estimate for the rectangle derivative]\label{small}
Under the assumptions and normalization preceding
\eqref{rectangle}, let $F_{S,U}$ be defined by \eqref{F}.
For every bounded interval $I\subset\mathbb R$ there exist
$C_{\mathcal O,I},\eta>0$, independent of $(S,U)\in\mathcal O$, such that
$F=F_{S,U}$ satisfies
\begin{align}
 (m\times dv\,dh)\{(x,v,h)\in M\times I^2:|F(x,v,h)|\leq r\}\leq C_{\mathcal O,I} r^\eta,
 \quad 0<r<1 .
\end{align}
\end{lemma}

\begin{proof}
We use \eqref{coeff} to estimate returns to a finite family
of open sets, and \eqref{scale} to turn each such return
into a square on which $|F|>r$.
Counting these excluded squares will give the required power bound.
Fix an initial pair in $\mathcal O$ and write $F=F_{S,U}$.
The pair obtained by applying $K_t$ at each scale is determined
by this initial pair and the scale, independently of the base point.

We first choose the finite family of open sets.
By Lemma \ref{detect}, $F$ is nonzero somewhere.
Since $F(x,0,h)=F(x,v,0)=0$, both parameters of a nonzero
value must be nonzero.
Reversing one difference gives
\begin{align}
F(x,-p,q)=-F(xs_{-p},p,q),\quad
F(x,p,-q)=-F(xs_{-q},p,q).
\end{align}
Thus in each of the four open sign quadrants there exist
parameters $(p,q)$ and a base point $y$ with $F(y,p,q)\ne0$.

We can choose a single base point that works for all four quadrants.
Indeed, \eqref{eq:unipotent-escape} and \eqref{coeff}, followed
by density in $L^2(m)$, imply mixing of $x\mapsto xs_v$
as $|v|\to\infty$.
In particular, $x\mapsto xs_1$ and its inverse are ergodic.
Apply the ergodic theorem to a countable basis of open sets
of $M$, each of positive Haar measure.
There is a point $z$ whose positive and negative integer
$s_1$-orbits are both dense.
If $F(z,p,q)$ vanished throughout one sign quadrant,
\eqref{eq:commuting-F-additivity} would give
\begin{align}
F(zs_d,p,q)=F(z,d+p,q)-F(z,d,q)=0
\end{align}
whenever $d,p$ have the first sign of that quadrant and
$q$ has its second sign.
Taking integers $d$ of the indicated sign, density and continuity
would imply $F(y,p,q)=0$ for every base point $y$ and every
$(p,q)$ in that quadrant, a contradiction.

Choose at $z$ one nonzero value in each quadrant.
Joint continuity in the base point and the pair in $\mathcal O$
gives an open set $B$ around $z$, a neighborhood of the pair
in $\mathcal O$, and a positive lower bound for all four
magnitudes on these neighborhoods.
Shrinking the neighborhoods and taking a finite cover of
$\mathcal O$, we obtain open sets $\mathcal U_1,\ldots,\mathcal U_J$
covering $\mathcal O$, nonempty open sets $B_1,\ldots,B_J\subset M$,
and parameters $(p_{j,\epsilon},q_{j,\epsilon})$ for each
$\epsilon\in\{-,+\}^2$, with the prescribed signs, such that
\begin{align}\label{eq:commuting-targets}
|F_{S',U'}(y,p_{j,\epsilon},q_{j,\epsilon})|\geq d_0>0,
\quad (S',U')\in\mathcal U_j,\quad y\in B_j.
\end{align}
The same $d_0$ works for this finite list, and all its
parameters have absolute value at most a fixed $R_0$.

We next control variation in the two stable parameters.
Let $\mathcal Q$ be a square of side $0<\ell\leq1$ and
write $a=(v,h)$ for its coordinates.
For fixed $x$, split \eqref{F} at $t_0=(\log\ell)/\alpha$,
writing $F(x,a)=F^+(x,a)+F^-(x,a)$ for the integrals over
$[t_0,\infty)$ and $(-\infty,t_0)$.
Two parameter derivatives of the first part satisfy
\begin{align}\label{eq:commuting-parameter-hessian}
\sup_a\|\partial_a^2F^+(x,a)\|
\leq C_{\mathcal O}\int_{t_0}^\infty
e^{(\beta-2\alpha)t}\,\rd t
\leq C_{\mathcal O}\ell^{\varrho-2}.
\end{align}
For a mixed derivative, each difference contributes one stable
derivative. For a pure second derivative, differentiate one
translation twice and bound the other difference by twice
the supremum norm. The transported derivative is $S^2U$
in both cases. The first derivatives also converge: on the
positive tail the remaining difference supplies a second
stable derivative by \eqref{eq:commuting-double-difference}.
These observations justify differentiation of $F^+$.

Let $L\in\R^2$ be the gradient of $F^+(x,a)$ at the center
of $\mathcal Q$.
For $a,a'\in\mathcal Q$ and $d=\|a-a'\|_\infty\leq\ell$,
\eqref{eq:commuting-parameter-hessian} and integration along
the segment from $a$ to $a'$ give
\begin{align}
|F^+(x,a')-F^+(x,a)-L\cdot(a'-a)|
\leq C_{\mathcal O}\ell^{\varrho-1}d.
\end{align}
For the lower part, changing either stable parameter by at
most $d$ and using the fundamental theorem of calculus gives
\begin{align}
|F^-(x,a')-F^-(x,a)|
\leq C_{\mathcal O}\int_{-\infty}^{t_0}
e^{\beta t}\min\{1,de^{-\alpha t}\}\,\rd t
\leq C_{\mathcal O}
\begin{cases}
d^\varrho+d\ell^{\varrho-1},&0<\varrho<1,\\
d\bigl(1+\log(\ell/d)\bigr),&\varrho=1,\notag
\end{cases}
\end{align}
where for $d>0$ the last estimate follows by splitting at
$(\log d)/\alpha$; the difference is zero if $d=0$.
We set 
\begin{align}
\omega(u):=
\begin{cases}
u+u^\varrho,&0<\varrho<1,\\
u(1+|\log u|),&\varrho=1,
\end{cases}
\quad 0<u\leq1,\quad \omega(0)=0.
\end{align}
Combining the two estimates proves
\begin{align}\label{aff}
|F(x,a')-F(x,a)-L\cdot(a'-a)|
\leq C_{\mathcal O}\ell^\varrho\omega(d/\ell).
\end{align}
In particular, the constant is uniform in the pair, base point,
and square. The vector $L$ itself need not be uniformly bounded.

We now prove the return estimate needed for the sets $B_j$.
Put $h_t=a_{-t}$.
there exist $T_0>0$, $0<q<1$, and $c_{\{B_j\}}>0$ such that, for every
fixed $T\geq T_0$, every deterministic sequence of indices
$j_0,j_1,\ldots$ in $\{1,\ldots,J\}$, and every $N\geq1$,
\begin{align}\label{return}
m\{y:\#\{0\leq n<N:yh_{nT}\in B_{j_n}\}<qN\}
\leq C_{\{B_j\}}e^{-c_{\{B_j\}}N}.
\end{align}
All constants here are independent of the index sequence.
Choose smooth functions $0\leq g_j\leq1$, supported in $B_j$
and positive on a nonempty open set, and put $\varphi_j=e^{-g_j}$.
Then
\begin{align}
q_*:=\max_{1\leq j\leq J}m(\varphi_j)<1.
\end{align}

We first show that, for a fixed sufficiently small
$\varepsilon>0$, averaging along a small piece of $N^s$
and then translating by $h_T$ gives
\begin{align}\label{eq:commuting-small-average}
\sup_{x\in M,\ 1\leq j\leq J}
\left|\int_{N^s}\varphi_j(xu h_T)\,\rd\nu_\varepsilon(u)
-m(\varphi_j)\right|\to 0
\quad\text{as }T\to\infty.
\end{align}
Here $\nu_\varepsilon$ is a smooth probability density supported
in $\{\exp V:V\in\mathfrak n^s,\ \|V\|<\varepsilon\}$,
obtained by rescaling a fixed smooth density in exponential
coordinates.
We give the details so that the uniformity in $x$ is explicit.
Use the direct sum
$\g=\mathfrak n^s\oplus(\g^0\oplus\mathfrak n^u)$ from \S \ref{subsec:jordan}.
The map $(V,Z)\mapsto\exp V\exp Z$ is a local coordinate
map near $(0,0)$ in this direct sum, since its differential
there is $(V,Z)\mapsto V+Z$.
Compactness of $M$ gives a common coordinate radius for its
translates at all base points.

Average additionally over $Z\in\g^0\oplus\mathfrak n^u$
using a smooth probability density of radius $e^{-\delta T}$,
where $\delta>0$ will be fixed below. 
The map $(u,Z)\mapsto xu\exp Z$ sends this probability
measure to a probability measure on $M$ with a smooth
density $\rho_{x,\varepsilon,T}$ with respect to $m$.
Differentiation in the fixed coordinate charts and the scaling
of the additional density give, for a fixed integer $K\geq1$,
\begin{align}
\|\rho_{x,\varepsilon,T}\|_{H^{r_0}(M)}
\leq C_\varepsilon e^{K\delta T},
\end{align}
uniformly in $x$.
On $\g^0\oplus\mathfrak n^u$, the Jordan bound
\eqref{mix:eq:jordan-bound} gives
\begin{align}
\|\Ad(a_T)Z\|\leq C(1+T)^{J_0}\|Z\|,
\quad T\geq0,
\end{align}
for a fixed integer $J_0$.
Since
\begin{align}
xu\exp(Z)h_T=xu h_T\exp(\Ad(a_T)Z),
\end{align}
the extra averaging changes the integral of $\varphi_j$
by at most $C_{\{g_j\}}(1+T)^{J_0}e^{-\delta T}$.
Apply \eqref{eq:homogeneous-correlation} to
$\varphi_j-m(\varphi_j)$ and $\rho_{x,\varepsilon,T}-1$.
This bounds the difference between the additionally averaged
integral and $m(\varphi_j)$ by
$C_{\varepsilon,\{g_j\}}e^{-(c-K\delta)T}$.
Choosing $0<\delta<c/(2K)$ proves \eqref{eq:commuting-small-average}.

For $n\geq1$, define the positive function
\begin{align}
W_n(x)=\prod_{i=0}^{n-1}
\varphi_{j_{n-1-i}}(xh_{-iT}).
\end{align}
For $u=\exp V$ in the support of $\nu_\varepsilon$,
$xu h_{-iT}=xh_{-iT}\exp(\Ad(a_{-iT})V)$. 
The stable contraction from Section \ref{subsec:jordan}
and the bounded first derivatives of the finitely many $g_j$
therefore imply
\begin{align}\label{eq:commuting-past-product}
|\log W_n(xu)-\log W_n(x)|
&\leq C_{\{g_j\}}\varepsilon
\sum_{i=0}^{n-1}e^{-\chi iT}
\leq C_{\{g_j\}}\varepsilon,\quad T\geq1.
\end{align}
Here $\chi>0$ is any fixed admissible stable contraction rate.
In particular,
$W_n(xu)\leq e^{C_{\{g_j\}}\varepsilon}W_n(x)$.

Put
$\displaystyle 
I_N=\int_M\prod_{n=0}^{N-1}
\varphi_{j_n}(yh_{nT})\,\rd m(y)$. 
The change of variables $x=yh_{(n-1)T}$ gives
\begin{align}
I_n=\int_MW_n(x)\,\rd m(x),\quad
I_{n+1}=\int_MW_n(x)\varphi_{j_n}(xh_T)\,\rd m(x).
\end{align}
For each fixed $u$, Haar invariance permits replacing $x$ by
$xu$ in the second integral.
Average this identity against $\nu_\varepsilon$ and use
\eqref{eq:commuting-past-product} and
\eqref{eq:commuting-small-average} to obtain
\begin{align}
I_{n+1}
\leq e^{C_{\{g_j\}}\varepsilon} \int_M W_n(x)
\left(\int_{N^s}\varphi_{j_n}(xu h_T)\,\rd\nu_\varepsilon(u)\right)\,\rd m(x) 
\leq e^{C_{\{g_j\}}\varepsilon}(q_*+o(1))I_n.
\end{align}
The error tends to zero as $T\to\infty$, uniformly in the
indices and in $n$.
Choose $\varepsilon$ sufficiently small and then $T_0$ sufficiently
large that the last coefficient is at most a fixed $q_0<1$
for every $T\geq T_0$.
Iteration, starting from $I_1\leq1$, gives
\begin{align}\label{eq:commuting-return-moment}
\int_M\exp\left(-\sum_{n=0}^{N-1}
g_{j_n}(yh_{nT})\right)\,\rd m(y)
=I_N\leq q_0^{N-1}.
\end{align}
If fewer than $qN$ of the points $yh_{nT}$ lie in $B_{j_n}$,
then the sum in the exponential is less than $qN$.
Consequently,
\begin{align}
m\{y:\#\{0\leq n<N:yh_{nT}\in B_{j_n}\}<qN\}
&\leq e^{qN}I_N
\leq q_0^{-1}(e^qq_0)^N.
\end{align}
Choose $0<q<\min\{1,-\log q_0\}$ and set
$c_{\{B_j\}}=-\log q_0-q>0$.
This proves \eqref{return}; the functions $g_j$ and all
auxiliary choices are now fixed for the finite family $\{B_j\}$.

We next explain how a return excludes a square from the set
where $|F|\leq r$.
Consider a square $\mathcal Q$ of side $\ell\leq1$ and a point
$a=(v,h)\in\mathcal Q$ with $|F(x,a)|\leq r$.
Choose $0<c_0\leq1$ so that $c_0R_0\leq1/2$, and put
$\delta=c_0\ell$ and $t_\delta=(\log\delta)/\alpha$.
Choose $j$ with $(K_{t_\delta}S,K_{t_\delta}U)\in\mathcal U_j$.
Suppose that
\begin{align}\label{eq:commuting-useful-return}
xs_{v+h}a_{t_\delta}\in B_j.
\end{align}
In each coordinate of $\mathcal Q$, choose the sign in which
the distance from $a$ to the boundary is at least $\ell/2$.
The corresponding parameters in \eqref{eq:commuting-targets}
give four corners
\begin{align}
a,\quad a+(\delta p_{j,\epsilon},0),\quad
a+(0,\delta q_{j,\epsilon}),\quad
a+(\delta p_{j,\epsilon},\delta q_{j,\epsilon})
\end{align}
in the closure of $\mathcal Q$.
By \eqref{scale} and \eqref{eq:commuting-targets}, the absolute
value of their alternating sum of $F$-values is at least
$d_0\delta^\varrho$.
Thus at least one corner $a_*$ satisfies
\begin{align}
|F(x,a_*)|\geq\frac{d_0c_0^\varrho}{4}\ell^\varrho.
\end{align}

We next show that $\mathcal Q$ contains a square whose
side length is a fixed positive multiple of $\ell$
and on which $|F(x,\cdot)|>r$.
For this purpose, assume that $r$ is sufficiently small
relative to $\ell^\varrho$, in the precise sense that
\begin{align}\label{eq:commuting-scale-threshold}
r<\frac{d_0c_0^\varrho}{16}\ell^\varrho.
\end{align} 
Let $L$ be the vector in \eqref{aff} for this square.
Fix a large constant $A>0$, to be specified below.
If $\|L\|_\infty\leq A\ell^{\varrho-1}$, every point $a'$
within distance $c_1\ell$ of $a_*$ inside the square satisfies
\begin{align}
|F(x,a')-F(x,a_*)|
\leq\ell^\varrho
\bigl(2Ac_1+C_{\mathcal O}\omega(c_1)\bigr).
\end{align}
After $A$ is fixed, choose $c_1>0$ so small that the
parenthesis is less than $d_0c_0^\varrho/8$.
An axis-parallel square of side $c_1\ell$ can be placed
inside $\mathcal Q$ next to $a_*$. 
For every point $a'$ in this square, the lower bound for
$|F(x,a_*)|$, the choice of $c_1$, and
\eqref{eq:commuting-scale-threshold} give
\begin{align}
|F(x,a')|
\geq |F(x,a_*)|-|F(x,a')-F(x,a_*)| 
\geq \frac{d_0c_0^\varrho}{4}\ell^\varrho
-\frac{d_0c_0^\varrho}{8}\ell^\varrho 
=\frac{d_0c_0^\varrho}{8}\ell^\varrho
>2r>r.
\end{align}

If $\|L\|_\infty>A\ell^{\varrho-1}$, choose
$i\in\{1,2\}$ such that $|L_i|=\|L\|_\infty$,
and let $e_i$ be the corresponding standard basis vector.
Choose $\sigma\in\{-1,1\}$ so that
$a+s\sigma e_i\in\overline{\mathcal Q}$ for
$0\leq s\leq\ell/2$, and set
\begin{align}
a_1=a+\sigma\frac{\ell}{3}e_i.
\end{align}
For $c_1\leq1/24$ and $\|a'-a_1\|_\infty\leq c_1\ell$,
the triangle inequality gives
\begin{align}
|L\cdot(a'-a)|
&\geq |L\cdot(a_1-a)|-|L\cdot(a'-a_1)| \\
&\geq \frac{\ell}{3}|L_i|
-\sum_{j=1}^2|L_j|\,|a'_j-(a_1)_j| 
\geq \left(\frac13-2c_1\right)\ell\|L\|_\infty
\geq\frac{\ell}{4}\|L\|_\infty.
\end{align} 
Since $\omega$ is bounded on $[0,1]$, \eqref{aff} gives
\begin{align}
|F(x,a')|\geq\frac{\ell}{4}\|L\|_\infty-r-C_{\mathcal O}\ell^\varrho.
\end{align}
Choose $A$ so large that
$A/4-C_{\mathcal O}>d_0c_0^\varrho/8$.
Then this lower bound exceeds $r$ under
\eqref{eq:commuting-scale-threshold}.
A square of side $c_1\ell$ next to $a_1$ can again be
placed inside $\mathcal Q$.
Fix $A$ first and then $c_1$ satisfying both cases.
We have proved that \eqref{eq:commuting-useful-return}
excludes a square of a fixed relative side length from the
set $|F|\leq r$ in $\mathcal Q$.

Cover $I^2$ by finitely many unit squares in a fixed grid.
Choose an integer $K$ so large that every excluded square
contains one of the $K^2$ children in a subdivision into
equal squares, and so that
$T=(\log K)/\alpha\geq T_0$ in \eqref{return}.
At depth $n$, put $\ell_n=K^{-n}$ and
\begin{align}
t_n=\frac{\log c_0}{\alpha}-nT.
\end{align}
Choose $j_n$ to be the first index with
$(K_{t_n}S,K_{t_n}U)\in\mathcal U_{j_n}$.
This is a deterministic sequence for the fixed initial pair.
For every fixed $(v,h)$, the variable
$y=xs_{v+h}a_{(\log c_0)/\alpha}$ has distribution $m$
when $x$ has distribution $m$, and
\begin{align}
xs_{v+h}a_{t_n}=yh_{nT}.
\end{align}
Let $\mathcal Q_0$ be any initial unit square, and define
the number of useful returns by
\begin{align}
\mathcal N_N(x,v,h)
:=\#\{0\leq n<N:xs_{v+h}a_{t_n}\in B_{j_n}\}.
\end{align}
For each fixed $(v,h)\in\mathcal Q_0$, the change of variables
$y=xs_{v+h}a_{(\log c_0)/\alpha}$ preserves $m$.
Since $xs_{v+h}a_{t_n}=yh_{nT}$, applying \eqref{return}
to the fixed index sequence $(j_n)$ gives
\begin{align}
m\{x\in M:\mathcal N_N(x,v,h)<qN\}
&=m\{y\in M:\#\{0\leq n<N:yh_{nT}\in B_{j_n}\}<qN\}
\notag\\
&\leq C_{\{B_j\}}e^{-c_{\{B_j\}}N}.
\end{align}
This bound is uniform in $(v,h)$.
Integrating over $\mathcal Q_0$, Fubini's theorem and
the fact that $\mathcal Q_0$ has area one yield
\begin{align}\label{eq:commuting-return-product-measure}
&(m\times\rd v\,\rd h)
\{(x,v,h)\in M\times\mathcal Q_0:
\mathcal N_N(x,v,h)<qN\}\notag\\
={}&\int_{\mathcal Q_0}
m\{x\in M:\mathcal N_N(x,v,h)<qN\}\,\rd v\,\rd h
\notag\\
\leq{}&C_{\{B_j\}}e^{-c_{\{B_j\}}N}
\int_{\mathcal Q_0}\rd v\,\rd h
=C_{\{B_j\}}e^{-c_{\{B_j\}}N}.
\end{align} 

We first choose the number of subdivisions so that
\eqref{eq:commuting-scale-threshold} holds at every depth
used in the argument.
Set $r_*=d_0c_0^\varrho/16$.
For $0<r<1$ satisfying $r\leq r_*K^{-\varrho}$, put
\begin{align}
N=\left\lfloor
\frac{\log(r_*/r)}{\varrho\log K}
\right\rfloor\geq1.
\end{align}
Then, for every $0\leq n<N$,
\begin{align}
r
\leq r_*K^{-\varrho N}
<r_*K^{-\varrho n}
=\frac{d_0c_0^\varrho}{16}\ell_n^\varrho.
\end{align}
Thus \eqref{eq:commuting-scale-threshold} holds at all
depths $0,\ldots,N-1$.

Fix $x\in M$ and an initial unit square $\mathcal Q_0$.
Let $\mathcal B$ be the union of the boundaries of all
grid squares at all subdivision depths.
This is a countable union of line segments and therefore
has zero planar Lebesgue measure.
For the counting argument, set
\begin{align}
E_x=\{a\in\mathcal Q_0\setminus\mathcal B:
|F(x,a)|\leq r\}.
\end{align}
If $E_x$ is empty, there is nothing to estimate.
Otherwise, retain precisely those grid squares that meet
$E_x$.
Every retained square contains at least one square
in the next subdivision that meets $E_x$,
because each point of $E_x$ belongs to exactly one
square in that subdivision.

For counting purposes, assign mass one to $\mathcal Q_0$.
If exactly $b$ squares in the subdivision of a retained
square $\mathcal Q$ meet $E_x$, assign to each of these
$b$ squares $1/b$ times the mass assigned to $\mathcal Q$.
Write $w_x(\mathcal Q)$ for the mass assigned to a
retained square $\mathcal Q$.
By construction, the masses of all retained squares
at each fixed depth sum to one.

Let $\mathscr G_N(x)$ be the collection of retained
squares at depth $N$ that contain at least one point
$a\in E_x$ with $\mathcal N_N(x,a)\geq qN$.
Fix $\mathcal Q\in\mathscr G_N(x)$ and choose such a point
$a=(v,h)$.
For $0\leq n<N$, let $\mathcal Q_n$ be the unique grid
square at depth $n$ containing $a$.
Let $b_n$ be the number of grid squares at depth $n+1$
that are contained in $\mathcal Q_n$ and meet $E_x$.
At each depth for which
$xs_{v+h}a_{t_n}\in B_{j_n}$, the construction above
produces a square inside $\mathcal Q_n$ on which $|F|>r$.
By the choice of $K$, this excluded square contains
at least one grid square at depth $n+1$ in the subdivision
of $\mathcal Q_n$.
Since $|F|>r$ throughout that square, it does not meet $E_x$.
Thus at most $K^2-1$ of the $K^2$ squares in this subdivision
meet $E_x$, which gives $b_n\leq K^2-1$.
At every other depth, we have $b_n\leq K^2$.
Consequently,
\begin{align}
w_x(\mathcal Q)
&=\prod_{n=0}^{N-1}b_n^{-1}
\geq (K^2-1)^{-\mathcal N_N(x,a)}
(K^2)^{-(N-\mathcal N_N(x,a))}\notag\\
&=K^{-2N}(1-K^{-2})^{-\mathcal N_N(x,a)}
\geq K^{-2N}(1-K^{-2})^{-qN}.
\end{align}
Since the masses of all retained squares at depth $N$
sum to one,
\begin{align}
\#\mathscr G_N(x)\, K^{-2N}(1-K^{-2})^{-qN}
&\leq\sum_{\mathcal Q\in\mathscr G_N(x)}w_x(\mathcal Q)
\leq 1.
\end{align}
It follows that $\#\mathscr G_N(x) \leq K^{2N}(1-K^{-2})^{qN}$.

Write $\operatorname{Leb}_2$ for Lebesgue measure on $\mathbb R^2$. 
Every point of $E_x$ with at least $qN$ useful returns
belongs to a square in $\mathscr G_N(x)$, and each such
square has area $K^{-2N}$.
Therefore,
\begin{align}\label{eq:commuting-many-returns-area}
\operatorname{Leb}_2
\{a\in E_x:\mathcal N_N(x,a)\geq qN\}
\leq K^{-2N}\#\mathscr G_N(x)
\leq(1-K^{-2})^{qN}.
\end{align}
Only one point with at least $qN$ useful returns is needed
to obtain the mass bound for each square.
No return condition is imposed on the other points
in that square.

We now split $E_x$ according to whether
$\mathcal N_N(x,a)\geq qN$ or $\mathcal N_N(x,a)<qN$.
Integrating \eqref{eq:commuting-many-returns-area} in $x$
controls the first set.
For the second set, Fubini's theorem and
\eqref{eq:commuting-return-product-measure} give
\begin{align}
\int_M\operatorname{Leb}_2
\{a\in E_x:\mathcal N_N(x,a)<qN\}\,\rd m(x)
\leq C_{\{B_j\}}e^{-c_{\{B_j\}}N}.
\end{align}
It follows that 
\begin{align}
\int_M\operatorname{Leb}_2(E_x)\,\rd m(x)
\leq (1-K^{-2})^{qN}+C_{\{B_j\}}e^{-c_{\{B_j\}}N}.
\end{align}
Restoring the grid boundaries does not change this measure.
Summing over the finitely many initial squares covering
$I^2$, we obtain
\begin{align}
(m\times\rd v\,\rd h)
\{(x,v,h)\in M\times I^2:|F(x,v,h)|\leq r\}
\leq C_{\mathcal O,I}\bigl(e^{-c_{\{B_j\}}N}+(1-K^{-2})^{qN}\bigr).
\end{align}
To express this bound in terms of $r$, we put
\begin{align}
\beta=-q\log(1-K^{-2})>0,\quad
\eta= \frac{\min\{c_{\{B_j\}},\beta\}}{\varrho\log K}>0.
\end{align}
The definition of $N$ implies
$\displaystyle N>\frac{\log(r_*/r)}{\varrho\log K}-1$.
Since $0<r/r_*<1$, we therefore have 
\begin{align}
e^{-c_{\{B_j\}}N}+(1-K^{-2})^{qN}
=e^{-c_{\{B_j\}}N}+e^{-\beta N}
\leq \bigl(e^{c_{\{B_j\}}}+e^\beta\bigr) (r/r_*)^\eta 
\leq C_{\mathcal O}r^\eta.
\end{align}
The argument above proves that
\begin{align}
(m\times\rd v\,\rd h)
\{(x,v,h)\in M\times I^2:|F(x,v,h)|\leq r\}
\leq C_{\mathcal O,I}r^\eta
\end{align}
whenever $0<r<1$ and $r\leq r_*K^{-\varrho}$.
It remains to prove the same estimate for
$r_*K^{-\varrho}<r<1$, if this interval is nonempty.
Since $m$ is a probability measure, the measure of the
sublevel set is at most the measure of $M\times I^2$,
which equals $\operatorname{Leb}_2(I^2)$.
Moreover, $r>r_*K^{-\varrho}$ implies
\begin{align}
1\leq (r_*K^{-\varrho})^{-\eta}r^\eta.
\end{align}
Consequently,
\begin{align}
(m\times\rd v\,\rd h)
\{(x,v,h)\in M\times I^2:|F(x,v,h)|\leq r\}
\leq \operatorname{Leb}_2(I^2)
\leq \operatorname{Leb}_2(I^2) (r_*K^{-\varrho})^{-\eta}r^\eta.
\end{align}
Thus, after increasing $C_{\mathcal O,I}$ to include
$\operatorname{Leb}_2(I^2)(r_*K^{-\varrho})^{-\eta}$,
the required estimate holds for every $0<r<1$.
All choices above use the same finite family of targets
and the same uniform bounds over $\mathcal O$.
In particular, $K$, $r_*$, and $\eta>0$ can be chosen
independently of the initial pair in $\mathcal O$.
The enlargement of $C_{\mathcal O,I}$ just made preserves
this uniformity.
Hence both the constant $C_{\mathcal O,I}$ and the
exponent $\eta$ are independent of the initial pair in $\mathcal O$.
This completes the proof. 
\end{proof}

\subsection{From the rectangle to an operator bound}
We now implement the cancellation argument of
\cite[Sections 5, 7 and 8]{Dolgopyat98} for homogeneous averages.
Fixing the endpoint of a four-leg word removes the endpoint
observable from the phase comparison. Two applications of
Cauchy--Schwarz reduce the operator estimate to a scalar
oscillatory integral, which we bound using Lemma \ref{small}.

Choose nonnegative smooth compactly supported probability
densities $\rho_u,\rho_s$ on $\R$, each of the form
$\rho_\sigma=\check\zeta_\sigma*\zeta_\sigma$, where
$\zeta_\sigma$ is a nonnegative smooth probability density
and $\check\zeta_\sigma(t)=\zeta_\sigma(-t)$.
For real $b$, define
\begin{align}\label{eq:commuting-line-averages}
Af=\int_\R\rho_u(p)\pi_{u,ib}(u_p)f\,\rd p,\quad 
B_1f=\int_\R\rho_s(v)\pi_{s,ib}(s_v)f\,\rd v.
\end{align}
The dependence of $A,B_1$ on $b$ is suppressed in the notation.
Each is of the form $D^*D$, where $D$ is the corresponding
average with density $\zeta_\sigma$ in place of $\rho_\sigma$.
Thus $A,B_1$ are positive self-adjoint contractions on $L^2(m)$.
They also contract $L^\infty(m)$, since their weights have
modulus one and their densities have integral one.

Choose nonnegative smooth compactly supported probability
densities $\kappa_u,\kappa_s$ on the full groups $N^u,N^s$,
symmetric under inversion, and define
\begin{align}
K_\sigma f=\int_{N^\sigma}\kappa_\sigma(n)
\pi_{\sigma,ib}(n)f\,\rd n,\quad \sigma\in\{s,u\}.
\end{align}
These operators contract both $L^2(m)$ and $L^\infty(m)$.
Use the full averages
\begin{align}\label{full}
H_{u,ib}=AK_uA,\quad H_{s,ib}=B_1K_sB_1,\quad
T_{ib}=H_{u,ib}H_{s,ib}.
\end{align}
Define functions $k_u$ on $N^u$ and $k_s$ on $N^s$ by
\begin{align}
k_u(n)
&:=\int_{\R^2}\rho_u(p)\rho_u(q)
\kappa_u(u_{-p}nu_{-q})\,\rd p\,\rd q,
\quad n\in N^u,\\
k_s(n)
&:=\int_{\R^2}\rho_s(v)\rho_s(w)
\kappa_s(s_{-v}ns_{-w})\,\rd v\,\rd w,
\quad n\in N^s.
\end{align}
Since $N^u$ and $N^s$ are unimodular, left and right
translations preserve their Haar measures.
Using the representation identity
$\pi_{\sigma,ib}(n_1)\pi_{\sigma,ib}(n_2)
=\pi_{\sigma,ib}(n_1n_2)$ and changing variables in
the middle group integral, we obtain
\begin{align}
AK_uAf
&=\int_{N^u}k_u(n)\pi_{u,ib}(n)f\,\rd n
=H_{u,ib}f,\\
B_1K_sB_1f
&=\int_{N^s}k_s(n)\pi_{s,ib}(n)f\,\rd n
=H_{s,ib}f,
\quad f\in L^2(m).
\end{align}
Thus, $k_u$ and $k_s$ are the densities defining
$H_{u,ib}$ and $H_{s,ib}$ in \eqref{full}. 

The formulas for $k_u,k_s$ show that they are nonnegative.
All derivatives in $n$ may be passed under the integrals,
because the line parameters range over fixed compact sets
and $\kappa_u,\kappa_s$ are smooth.
Their supports are contained in the products of the three
compact supports used in their definitions.
Hence $k_\sigma\in C_c^\infty(N^\sigma,[0,\infty))$.
Moreover, invariance of Haar measure and the normalization
of $\rho_\sigma,\kappa_\sigma$ give
\begin{align}
\int_{N^\sigma}k_\sigma(n)\,\rd n
&=\left(\int_\R\rho_\sigma(t)\,\rd t\right)^2
\int_{N^\sigma}\kappa_\sigma(n)\,\rd n
=1,
\quad \sigma\in\{s,u\}.
\end{align}
Since $\rho_\sigma(-t)=\rho_\sigma(t)$ and
$\kappa_\sigma(n^{-1})=\kappa_\sigma(n)$,
we can check symmetry directly. Indeed, 
\begin{align}
k_u(n^{-1})
=\int_{\R^2}\rho_u(p)\rho_u(q)
\kappa_u(u_{-p}n^{-1}u_{-q})\,\rd p\,\rd q 
=\int_{\R^2}\rho_u(p)\rho_u(q)
\kappa_u(u_qnu_p)\,\rd p\,\rd q
=k_u(n),
\end{align}
where the last equality uses the substitution
$(p,q)\mapsto(-q,-p)$.
For $k_s$, the substitution $(v,w)\mapsto(-w,-v)$
in its defining integral gives the same conclusion.
Thus, we obtain 
\begin{align}
k_\sigma(n^{-1})=k_\sigma(n),
\quad n\in N^\sigma,\quad \sigma\in\{s,u\}.
\end{align}

Choose the supports of $\rho_\sigma$ and $\kappa_\sigma$
sufficiently small that the resulting support of $k_\sigma$
lies in the neighborhood required by Lemma \ref{basic}.
The densities $k_s,k_u$ then satisfy the smoothness,
nonnegativity, normalization, symmetry, and support
requirements in Lemmas \ref{basic} and \ref{jbound}
and Proposition \ref{prop:physical-criterion}.
They depend only on the chosen densities
$\rho_\sigma,\kappa_\sigma$ and are independent of $b$.
We use these same densities when replacing $ib$ by $z$.

For real $b$, the symmetry of $k_\sigma$ makes
$H_{\sigma,ib}$ self-adjoint on $L^2(m)$, and its
probability normalization gives the contraction bounds
on $L^2(m)$ and $L^\infty(m)$.
In the estimates below, positivity as an operator on
$L^2(m)$ is used only for $A$ and $B_1$.
For $H_{u,ib}$ and $H_{s,ib}$, we use their
self-adjointness and contraction bounds. 

\begin{lemma}[Power decay for the weighted average]\label{osc}
Assume Hypothesis \ref{hyp:setup}, the commuting-weight condition
\eqref{pair}, and $\Var_X(\tau-m(\tau))>0$.
Recall that the fixed unit vectors $S_0,U_0$ constructed
at the beginning of this section satisfy
\begin{align}
[X_h,S_0]=\alpha S_0,\quad
[X_h,U_0]=-\beta U_0,\quad [S_0,U_0]=0,\quad 
[X_n,S_0]=[X_n,U_0]=0,
\end{align}
where $\alpha,\beta>0$ are the weights in \eqref{pair}.
Writing $X_e$ for the elliptic component of $X$, recall the compact set
\begin{align}
\mathcal O
=\overline{\{(K_tS_0,K_tU_0):t\in\R\}},
\quad K_t=\Ad(\exp(-tX_e)), 
\end{align}
where the closure is taken in $\g\times\g$. 
Every pair $(S,U)\in\mathcal O$ satisfies the bracket
conditions stated above for $(S_0,U_0)$, with the same
positive weights $\alpha$ and $\beta$. 

Fix $(S,U)\in\mathcal O$ and put
$s_v=\exp(vS)$ and $u_w=\exp(wU)$.
Let $A$ and $B_1$ be the averages along $u_w$ and $s_v$,
respectively, defined in \eqref{eq:commuting-line-averages}
using the fixed densities $\rho_u$ and $\rho_s$.

Choose smooth nonnegative compactly supported probability
densities $\kappa_u$ on $N^u$ and $\kappa_s$ on $N^s$,
symmetric under inversion.
Using these densities and the line averages $A,B_1$,
construct $H_{u,ib}$ and $H_{s,ib}$ as in \eqref{full},
and put $T_{ib}=H_{u,ib}H_{s,ib}$.
Choose all supports sufficiently small for Lemma \ref{basic},
and keep all densities independent of $b$.

Then there exist $C_{\mathcal O,\rho_s,\rho_u}>0$
and $\epsilon>0$ such that
\begin{align}\label{eq:commuting-weighted-decay}
\|T_{ib}\|_{L^\infty(m)\to L^2(m)}
\leq C_{\mathcal O,\rho_s,\rho_u}(2+|b|)^{-\epsilon},
\quad b\in\R,\quad |b|\geq1.
\end{align}
The estimate is uniform over $(S,U)\in\mathcal O$.
Both $C_{\mathcal O,\rho_s,\rho_u}$ and $\epsilon$
are independent of $b$ and of the choice of
$\kappa_s,\kappa_u$ satisfying the stated conditions.
\end{lemma} 

\begin{proof}
Fix $(S,U)\in\mathcal O$ and the densities specified in the lemma.
Write $s_v=\exp(vS)$ and $u_w=\exp(wU)$, and let
$A,B_1,K_u,K_s$ be the corresponding operators in
\eqref{eq:commuting-line-averages} and \eqref{full}.
Their dependence on $b$ is suppressed in the notation.
We will obtain bounds uniform over $(S,U)\in\mathcal O$;
the densities $\rho_s,\rho_u$ remain fixed throughout.
Put $M_b=\|AB_1AB_1\|_{L^\infty(m)\to L^1(m)}$.
We first prove a power bound for $M_b$ and then use positivity
of $A,B_1$ to recover the required $L^\infty(m)\to L^2(m)$ estimate.
Initially assume $\alpha\geq\beta$.
Then $0<\varrho=\beta/\alpha\leq1$, so the derivative
estimates and Lemma \ref{small} established above apply
to every pair in $\mathcal O$.

In the four averages $AB_1AB_1$, use parameters $(p,v,c-p,a-v)$, respectively.
This is a change of variables of determinant one from the original four line parameters.
Since $[S,U]=0$, the one-parameter subgroups $s_v,u_w$ commute, and the endpoint is 
\begin{align}
xu_ps_vu_{c-p}s_{a-v}=xu_cs_a,
\end{align}
which is independent of $p,v$.
The phase of the reference word $u_cs_a$ is
\begin{align}
\Phi(x,c,a)=b^u_{u_c}(x)+b^s_{s_a}(xu_c).
\end{align}
Interchanging the middle two legs and using
\eqref{eq:commuting-phase-difference} shows that the phase
of the four-leg word is
$\Phi(x,c,a)+P(xu_p,v,c-p)$.
The cocycle identity in the unstable parameter gives
\begin{align}\label{eq:commuting-P-additivity}
P(x,v,w+w')=P(x,v,w)+P(xu_w,v,w'),
\end{align}
and hence $\displaystyle P(xu_p,v,c-p)=P(x,v,c)-P(x,v,p)$.

Set $\displaystyle k(p,v,c,a)=\rho_u(p)\rho_s(v)\rho_u(c-p)\rho_s(a-v)$,
and define the scalar integral
\begin{align}
\mathcal I_b(x,v,c,a)
=\int_\R k(p,v,c,a)e^{-ibP(x,v,p)}\,\rd p.
\end{align}
For every bounded measurable $f$, the preceding identities give
\begin{align}\label{eq:commuting-four-leg-integral}
(AB_1AB_1f)(x)
=\int_{\R^3} e^{ib(\Phi(x,c,a)+P(x,v,c))}
\mathcal I_b(x,v,c,a)f(xu_cs_a)\,\rd v\,\rd c\,\rd a.
\end{align}
Thus, taking the absolute value of the internal integral removes
the endpoint function from the subsequent phase estimates:
\begin{align}
M_b\leq\int_{M\times\R^3}
|\mathcal I_b(x,v,c,a)|\,\rd m(x)\,\rd v\,\rd c\,\rd a.
\end{align}
All parameter supports are compact and fixed. 
Therefore, the Cauchy--Schwarz inequality gives
\begin{align}\label{eq:commuting-first-cs}
M_b^2\leq C_{\rho_s,\rho_u}J_b,\quad
J_b:=\int_{M\times\R^3}
|\mathcal I_b(x,v,c,a)|^2\,\rd m(x)\,\rd v\,\rd c\,\rd a.
\end{align}

Expand the square in $J_b$ using two parameters $p,p'$.
Its phase is $P(x,v,p')-P(x,v,p)$, which equals
$P(xu_p,v,p'-p)$ by \eqref{eq:commuting-P-additivity}.
Make the substitutions $y=xu_p$ and $w=p'-p$.
Haar invariance and Fubini's theorem give
\begin{align}\label{eq:commuting-first-scalar}
J_b=\int_{M\times\R^2}
e^{ibP(x,v,w)}\omega(v,w)\,\rd m(x)\,\rd v\,\rd w,
\end{align}
where
\begin{align}
\omega(v,w)=\int_{\R^3}
k(p,v,c,a)k(p+w,v,c,a)\,\rd p\,\rd c\,\rd a.
\end{align}
This function is smooth, nonnegative, and compactly supported.
Although the expression in \eqref{eq:commuting-first-scalar}
is complex in form, $J_b$ is real and nonnegative by its
definition in \eqref{eq:commuting-first-cs}.

Fix a nonnegative smooth probability density $\vartheta$
supported in $[-1,1]$.
Haar invariance permits inserting the average over
$x\mapsto xs_z$ into \eqref{eq:commuting-first-scalar}:
\begin{align}
J_b=\int_{M\times\R^2}\omega(v,w)
\left(\int_\R\vartheta(z)e^{ibP(xs_z,v,w)}\,\rd z\right)
\,\rd m(x)\,\rd v\,\rd w.
\end{align}
Apply Cauchy--Schwarz with respect to the finite measure
$\omega(v,w)\,\rd m(x)\,\rd v\,\rd w$.
On expanding the square, set $h=z-z'$ and replace $x$ by
$xs_{z'}$. By \eqref{eq:commuting-Q-definition}, the phase
becomes $Q(x,v,h,w)$.
Thus, with
\begin{align}
k_0(h)=\int_\R\vartheta(z')\vartheta(z'+h)\,\rd z',\quad
\Omega(v,h,w)=\omega(v,w)k_0(h),
\end{align}
we have
\begin{align}\label{eq:commuting-second-cs}
|J_b|^2\leq C_\omega J_{Q,b},\quad 
J_{Q,b}:=\int_{M\times\R^3}
e^{ibQ(x,v,h,w)}\Omega(v,h,w)
\,\rd m(x)\,\rd v\,\rd h\,\rd w\geq0.
\end{align}
The last nonnegativity follows from the expanded square.
In particular, \eqref{eq:commuting-first-cs} gives
\begin{align}\label{eq:commuting-scalar-reduction}
M_b^4\leq C_{\rho_s,\rho_u}J_{Q,b}.
\end{align}
The density $\vartheta$, and hence $k_0$, is fixed once for
this argument, independently of $b$, $(S,U)$, and $\kappa_s,\kappa_u$.

It remains to bound this scalar integral.
Let $I$ be a bounded interval such that $\operatorname{supp}\Omega
\subset I^3$, with a further margin of size one in the $w$-variable.
Since $\Omega$ depends only on $\rho_s,\rho_u$ and the fixed
density $\vartheta$, the same interval $I$ works for all
$(S,U)\in\mathcal O$ and all choices of $\kappa_s,\kappa_u$.
Write
\begin{align}
D(x,v,h,w)=\partial_wQ(x,v,h,w)=F(xu_w,v,h),\quad
\rd\Lambda=\rd m(x)\,\rd v\,\rd h\,\rd w.
\end{align}
By Lemma \ref{small} and Haar invariance under $x\mapsto xu_w$,
\begin{align}\label{eq:commuting-small-derivative}
\Lambda\{(x,v,h,w)\in M\times I^3:|D(x,v,h,w)|\leq2\lambda\}
\leq C_{\mathcal O,I}\lambda^\eta,
\quad 0<\lambda<1/2.
\end{align}
The exponent $\eta>0$ and the constant in
\eqref{eq:commuting-small-derivative} are uniform over
$(S,U)\in\mathcal O$, by Lemma \ref{small}.
The derivative $D$ is uniformly $C^\theta$ on a slightly larger
box, with the same exponent $0<\theta\leq1$ for all these pairs,
by the estimates following \eqref{eq:commuting-Q-derivative}.
We smooth $D$ only in $w$.
Fix a nonnegative smooth probability density $\varphi$ supported
in $[-1,1]$ and, for $0<h_0<1$, put
\begin{align}
D_0(x,v,h,w)=\int_\R\varphi(r)D(x,v,h,w-h_0r)\,\rd r.
\end{align}
H\"older continuity and the identity $\int\varphi'=0$ give
\begin{align}\label{eq:commuting-mollified-derivative}
\sup_{M\times I^3}|D-D_0|
\leq C_{\mathcal O,I}h_0^\theta,\quad
\sup_{M\times I^3}|\partial_wD_0|
\leq C_{\mathcal O,I}h_0^{\theta-1}.
\end{align}

Choose a smooth function $0\leq\chi\leq1$ on $\R$ that
vanishes for $|r|\leq1$ and equals one for $|r|\geq3/2$.
Assume $C_{\mathcal O,I}h_0^\theta<\lambda/2$.
Where $1-\chi(D_0/\lambda)$ is nonzero, $|D|<2\lambda$.
The part of $J_{Q,b}$ discarded by this cutoff is therefore
bounded by $C_{\mathcal O,\omega,k_0}\lambda^\eta$, by
\eqref{eq:commuting-small-derivative}.
On the support of the retained cutoff, $|D_0|\geq\lambda$ and
\begin{align}
e^{ibQ}=(ibD_0)^{-1}\partial_w(e^{ibQ})
+(1-D/D_0)e^{ibQ}.
\end{align}
Integrating the first term by parts in $w$ produces no
boundary term because $\Omega$ is compactly supported.
This step needs only that $Q$ is continuously differentiable
in $w$: for each fixed $(x,v,h)$, the coefficient
$\Omega\chi(D_0/\lambda)/D_0$ is smooth in $w$ when
defined as zero where $D_0=0$.
Using \eqref{eq:commuting-mollified-derivative}, we obtain
\begin{align}
\left|\int e^{ibQ}\Omega\chi(D_0/\lambda)\,\rd\Lambda\right|
&\leq |b|^{-1}\int
\left|\partial_w\left(\frac{\Omega\chi(D_0/\lambda)}{D_0}\right)\right|
\,\rd\Lambda
+C_{\mathcal O,\omega,k_0}h_0^\theta/\lambda \nonumber\\
&\leq C_{\mathcal O,\omega,k_0}
\left(|b|^{-1}(\lambda^{-1}+\lambda^{-2}h_0^{\theta-1})
+h_0^\theta/\lambda\right).
\end{align}
Combining the retained and discarded parts proves
\begin{align}\label{eq:commuting-oscillatory-bound}
|J_{Q,b}|\leq C_{\mathcal O,\omega,k_0}
\left(\lambda^\eta+h_0^\theta/\lambda
+|b|^{-1}(\lambda^{-1}+\lambda^{-2}h_0^{\theta-1})\right).
\end{align}
Take $h_0=|b|^{-1/4}$ and $\lambda=|b|^{-\theta/8}$.
The condition $C_{\mathcal O,I}h_0^\theta<\lambda/2$ then
holds for sufficiently large $|b|$.
The four terms in \eqref{eq:commuting-oscillatory-bound} are
bounded by constants times
\begin{align}
|b|^{-\theta\eta/8},\quad |b|^{-\theta/8},\quad
|b|^{-1+\theta/8},\quad |b|^{-3/4},
\end{align}
respectively.
Since $0<\theta\leq1$, their minimum decay exponent
\begin{align}
\kappa=\min\{\theta\eta/8,\theta/8,1-\theta/8,3/4\}
\end{align}
is positive.
By \eqref{eq:commuting-scalar-reduction}, we have 
\begin{align}\label{eq:commuting-fourfold-decay}
M_b\leq C_{\mathcal O,\rho_s,\rho_u}|b|^{-\kappa/4}.
\end{align}
Here $k$ and $\omega$ depend only on $\rho_s,\rho_u$,
and $k_0$ is determined by the fixed density $\vartheta$.
The auxiliary functions $\vartheta,\varphi,\chi$ are chosen
once and independently of $b$, $(S,U)$, and $\kappa_s,\kappa_u$.
Since the derivative and sublevel estimates are uniform over
$\mathcal O$, the exponent $\kappa>0$ and the constant in
\eqref{eq:commuting-fourfold-decay} are uniform over this set.
Neither depends on $\kappa_s$ or $\kappa_u$.
We may therefore choose $b_0\geq1$, depending only on
$\mathcal O,\rho_s,\rho_u$ and the underlying system,
so that all preceding frequency estimates hold for $|b|\geq b_0$. 
Increasing the constant handles $1\leq|b|\leq b_0$,
because $M_b\leq1$ on this compact range.

If $\alpha<\beta$, apply the preceding calculation to $-X$
with the pair $(U,S)$ and the densities $\rho_s,\rho_u$
in place of $(S,U)$ and $\rho_u,\rho_s$, respectively.
The positive and negative weights for this pair are
$\beta$ and $-\alpha$, and both vectors are annihilated
by $\ad(-X_n)$.
Since the elliptic component of $-X$ is $-X_e$, the compact
family used for the reversed flow is
\begin{align}
\mathcal O^-=\{(U',S'):(S',U')\in\mathcal O\}.
\end{align}
Thus uniformity on $\mathcal O^-$ gives uniformity over the
original pairs $(S,U)\in\mathcal O$.
The variance is unchanged under $t\mapsto-t$ in its full-line
integral. The stable group for $-X$ is the original unstable
group, and conversely.
The definitions \eqref{core:eq:stable unstable-cocycle} give
\begin{align}
b^{s,-X}_n=-b^{u,X}_n\quad(n\in N^u),\quad
b^{u,-X}_n=-b^{s,X}_n\quad(n\in N^s),
\end{align}
where the additional superscript specifies the generator.
Thus, at frequency $-b$, the reversed line averages are
exactly $B_1,A$, in that order.
The calculation gives the bound
\eqref{eq:commuting-fourfold-decay} for $B_1AB_1A$.
For any bounded operator $D$ on $L^2(m)$,
\begin{align}
\|D\|_{L^\infty(m)\to L^1(m)}
=\sup_{\substack{\|v\|_{L^\infty(m)},\\\|w\|_{L^\infty(m)}\leq1}}
|\langle w,Dv\rangle_m|
=\|D^*\|_{L^\infty(m)\to L^1(m)}.
\end{align}
Indeed, the first equality is $L^1$--$L^\infty$ duality,
and the second follows by taking the adjoint and interchanging
the two test functions; bounded functions belong to $L^2(m)$
because $m$ is a probability measure.
Since $(AB_1AB_1)^*=B_1AB_1A$, the same bound for $M_b$
holds in either ordering of the weights.

Now let $w\in L^\infty(m)$ with $\|w\|_{L^\infty(m)}\leq1$.
Then $\|w\|_{L^2(m)}\leq1$.
The spectral theorem for the positive contractions $A,B_1$
gives $A^2\leq A$ and $B_1^2\leq B_1$.
Consequently,
\begin{align}\label{eq:commuting-positive-averages}
\|AB_1w\|_{L^2(m)}^2
&=\langle B_1w,A^2B_1w\rangle_m
\leq\langle w,B_1AB_1w\rangle_m
\leq\|B_1AB_1w\|_{L^2(m)},\\
\|B_1AB_1w\|_{L^2(m)}^2
&=\langle AB_1w,B_1^2AB_1w\rangle_m
\leq\langle B_1w,AB_1AB_1w\rangle_m
\leq\|AB_1AB_1w\|_{L^1(m)}.
\end{align}
The intermediate quadratic forms are real and nonnegative.
The final inequalities use Cauchy--Schwarz in the first line
and $\|B_1w\|_{L^\infty(m)}\leq1$ in the second.
Squaring the first line and using the second gives
\begin{align}
\|AB_1w\|_{L^2(m)}^4
\leq\|B_1AB_1w\|_{L^2(m)}^2
\leq\|AB_1AB_1w\|_{L^1(m)}\leq M_b.
\end{align}
Taking the supremum over these $w$ proves
\begin{align}\label{eq:commuting-twofold-decay}
\|AB_1\|_{L^\infty(m)\to L^2(m)}\leq M_b^{1/4}.
\end{align}
By \eqref{full}, we have $T_{ib}=AK_u(AB_1)K_sB_1$. 
The unitarity of $\pi_{u,ib}$ and the normalization of
$\kappa_u$ give
\begin{align}
\|K_u\|_{L^2(m)\to L^2(m)}
\leq\int_{N^u}\kappa_u(n)\,\rd n=1.
\end{align}
Likewise, $|e^{ib b_n^s(x)}|=1$ and the normalization of
$\kappa_s$ give
\begin{align}
\|K_s\|_{L^\infty(m)\to L^\infty(m)}
\leq\int_{N^s}\kappa_s(n)\,\rd n=1.
\end{align}
Both bounds are independent of $b$ and of the choice of
$\kappa_s,\kappa_u$.
Since $A$ contracts $L^2(m)$ and $B_1$ contracts $L^\infty(m)$,
\eqref{eq:commuting-twofold-decay} gives, for every
$w\in L^\infty(m)$,
\begin{align}
\|T_{ib}w\|_{L^2(m)}
\leq\|AB_1(K_sB_1w)\|_{L^2(m)} 
\leq M_b^{1/4}\|K_sB_1w\|_{L^\infty(m)}
\leq M_b^{1/4}\|w\|_{L^\infty(m)}.
\end{align}
Taking the supremum over $\|w\|_{L^\infty(m)}\leq1$
and using \eqref{eq:commuting-fourfold-decay}, we obtain
\begin{align}
\|T_{ib}\|_{L^\infty(m)\to L^2(m)}
&\leq M_b^{1/4}
\leq C_{\mathcal O,\rho_s,\rho_u}|b|^{-\kappa/16},
\quad |b|\geq1.
\end{align}
Set $\epsilon=\kappa/16>0$.
Since $2+|b|\leq3|b|$ for $|b|\geq1$, increasing the
constant gives \eqref{eq:commuting-weighted-decay}.
The scalar estimates, including their exponents, are uniform
over $(S,U)\in\mathcal O$ and do not involve $\kappa_s,\kappa_u$.
These two densities enter only through the bounds by one for
$K_u$ and $K_s$ displayed above.
Thus, both $C_{\mathcal O,\rho_s,\rho_u}$ and $\epsilon$ have
the independence asserted in the lemma.
This completes the proof.
\end{proof}

Now, we are ready to prove Theorem \ref{thm:commuting}. 

\begin{proof}[Proof of Theorem \ref{thm:commuting}]
Set $f=\tau-m(\tau)$.
The variance $\Var_X(f)$ is nonnegative by \eqref{eq:variance-limit}. 

If $\Var_X(f)=0$, Lemma \ref{zero} gives
$\tau-m(\tau)=Xh$ for some $h\in C^\infty(M,\R)$.
Since $m(\tau)>0$, Lemma \ref{lem:speedconj}, with
$\tau_0=m(\tau)$, conjugates the changed flow to
$x\mapsto xa_{t/m(\tau)}$ and identifies their invariant
probability measures.
Applying \eqref{eq:homogeneous-correlation} with time
$t/m(\tau)$ gives exponential mixing for this constant
rescaling. Lemma \ref{lem:speedconj} transfers that estimate
to the original changed flow, proving \eqref{mix} in this case.

Suppose now that $\Var_X(f)>0$.
Choose a pair $(S,U)\in\mathcal O$ and the averaging operators
$H_{u,ib},H_{s,ib}$ as in Lemma \ref{osc}, with all densities
fixed independently of $b$.
That lemma gives \eqref{eq:commuting-weighted-decay},
which is precisely the high-frequency assumption
\eqref{eq:physical-high-frequency-assumption} with $b_*=1$.
This conclusion holds for either ordering of $\alpha$ and $\beta$,
by the time-reversal argument included in Lemma \ref{osc}.
The defining densities $k_u,k_s$ are smooth nonnegative
probability densities, symmetric under inversion and
supported in the neighborhoods required by Lemma \ref{basic}.
Thus, Proposition \ref{prop:physical-criterion} applies
and yields the exponential correlation estimate \eqref{mix}.
Together with the zero-variance case proved above,
this completes the proof.
\end{proof}

\subsection{Root-system consequences and examples}\label{sec:exp-examples}

The coordinate realizations used below are given in

\cite[\S II.8 and Appendix C, \S 1--2]{Knapp}.
The dynamical conclusion in each corollary follows from
Theorem \ref{thm:commuting} once its algebraic hypothesis \eqref{pair} is verified.
In this subsection, fix a maximal split abelian subalgebra
$\mathfrak a$ containing $X_h$.
The indices in $\g_\lambda$ are restricted roots
$\lambda\in\mathfrak a^*$, as in Section \ref{subsec:jordan}.
For $V\in\g_\lambda$, its scalar weight under $\ad X_h$
is $\lambda(X_h)$.

\begin{corollary}[Distinct positive simple roots]\label{root} 

Assume Hypothesis \ref{hyp:setup}, and let $Y$ and $\mu$ be as in \eqref{eq:measure}. 
Choose a maximal split abelian subalgebra $\mathfrak a\subset\g$
containing $X_h$ and a system $\Sigma^+$ of positive restricted
roots such that $\alpha(X_h)\geq0$ for every $\alpha\in\Sigma^+$. 
If at least two distinct simple restricted roots take positive values on $X_h$, 
then \eqref{mix} holds for every positive smooth $\tau$. 
In particular it holds for every regular $X_h$ in real rank at least
two, and whenever $X_h$ is nonzero in at least two simple ideals.
\end{corollary}

\begin{proof}
Let $\lambda_i,\lambda_j$ be distinct simple restricted roots
for the chosen positive system $\Sigma^+$, with
$\lambda_i(X_h)>0$ and $\lambda_j(X_h)>0$. 
Every root has either all nonnegative or all nonpositive
coefficients when expanded in the simple roots.
The difference $\lambda_i-\lambda_j$ has one positive and
one negative coefficient, so it is neither zero nor a root.
The bracket inclusion therefore gives
\begin{align}
[\g_{\lambda_i},\g_{-\lambda_j}]
\subseteq\g_{\lambda_i-\lambda_j}=\{0\}.
\end{align}
Choose nonzero real vectors $S\in\g_{\lambda_i}$ and
$U\in\g_{-\lambda_j}$.
They satisfy \eqref{pair} with
$\alpha=\lambda_i(X_h)>0$ and $\beta=\lambda_j(X_h)>0$.
Theorem \ref{thm:commuting} applies.

If $X_h$ is regular and lies in the chosen closed positive
chamber, every simple restricted root takes a positive value
on $X_h$. Real rank at least two supplies two distinct such roots.
For the last assertion, consider each simple ideal on which
the projection of $X_h$ is nonzero.
All simple roots of that factor have nonnegative values in
the chosen chamber. At least one value is positive, since
the simple roots span the dual of its split Cartan subalgebra.
Two distinct such ideals therefore supply two distinct
positive simple roots, as required.
\end{proof}

\begin{corollary}[Matrix-unit examples]\label{sl}
Let $n\ge2$, let $\Gamma<\mathrm{SL}(n,\R)$ be a cocompact lattice, and let
$M=\Gamma\backslash\mathrm{SL}(n,\R)$ have Haar probability $m$. 
For a hyperbolic Jordan component $X_h\in\mathfrak{sl}(n,\R)$ 
with at least three distinct eigenvalues, or exactly two eigenvalues
both of multiplicity at least two, 
\eqref{mix} holds for every positive smooth $\tau$ and every $X$
with that hyperbolic component.
\end{corollary}

\begin{proof}
Choose a real eigenbasis for $X_h$ and order the eigenvalues
as $d_1\geq\cdots\geq d_n$.
In this basis, let $E_{ij}$ be the matrix with entry one
in position $(i,j)$ and all other entries zero.
Then
\begin{align}
[X_h,E_{ij}]=(d_i-d_j)E_{ij}.
\end{align}
The simple roots for the chosen chamber take the values
$d_i-d_{i+1}$, $1\leq i<n$.
If there exist at least three distinct eigenvalues, there exist
at least two strict drops among the $d_i$.
Thus, Corollary \ref{root} applies.

If there exist exactly two eigenvalues $a>b$, each of
multiplicity at least two, choose distinct indices $i,i'$
in the $a$-eigenspace and distinct indices $j,j'$ in the
$b$-eigenspace. Set $S=E_{ij}$ and $U=E_{j'i'}$.
Their weights are $a-b$ and $-(a-b)$.
The identity $E_{ab}E_{cd}=\delta_{bc}E_{ad}$ gives
\begin{align}
[E_{ij},E_{j'i'}]
=\delta_{jj'}E_{ii'}-\delta_{i'i}E_{j'j}=0,
\end{align}
because $j\ne j'$ and $i'\ne i$.
They therefore satisfy \eqref{pair}, and
Theorem \ref{thm:commuting} applies to every $X$ with the
specified hyperbolic component. 
\end{proof}

The following examples illustrate the two eigenvalue
conditions in Corollary \ref{sl}.
The regular element $\op{diag}(1,0,-1)\in\mathfrak{sl}(3,\R)$
has three distinct eigenvalues and satisfies the first condition.
The singular element
$\op{diag}(1,1,-1,-1)\in\mathfrak{sl}(4,\R)$
has exactly two eigenvalues, each of multiplicity two,
and satisfies the second condition. 

We use the standard notation for irreducible root systems
in \cite[Appendix C, \S 1--2]{Knapp}.
The symbols $B_l,C_l,D_l$ denote classical reduced types,
and $E_6,E_7,E_8,F_4,G_2$ denote exceptional reduced types;
the subscript indicates the rank.
We write $BC_l$ for the nonreduced root system denoted
by $(BC)_l$ in \cite[\S II.8]{Knapp}.

For a simple ideal $\g_1\subseteq\g$, let $X_{h,1}$ denote
the projection of $X_h$ onto $\g_1$.
Choose a maximal split abelian subalgebra
$\mathfrak a_1\subseteq\g_1$ containing $X_{h,1}$,
and let $\Sigma_1\subset\mathfrak a_1^*$ be its restricted
root system.
Choose a set $\Delta_1$ of simple restricted roots such that
$X_{h,1}$ belongs to the closed positive Weyl chamber
\begin{align}
\overline{\mathcal C}_1
=\{A\in\mathfrak a_1:
\lambda(A)\geq0\text{ for every }\lambda\in\Delta_1\}.
\end{align}
A point $A\in\overline{\mathcal C}_1$ lies on a wall precisely
when $\lambda(A)=0$ for at least one $\lambda\in\Delta_1$.
Equivalently, it lies on the boundary
$\partial\overline{\mathcal C}_1$, taken in $\mathfrak a_1$.

For types $B_l,C_l,BC_l$, choose coordinate functionals
$e_1,\ldots,e_l\in\mathfrak a_1^*$ in which
\begin{align}
\Sigma_1
&=\{\pm e_i\pm e_j:1\leq i<j\leq l\}
  \cup\{\pm e_i:1\leq i\leq l\},
  \quad\text{in type }B_l,\\
\Sigma_1
&=\{\pm e_i\pm e_j:1\leq i<j\leq l\}
  \cup\{\pm2e_i:1\leq i\leq l\},
  \quad\text{in type }C_l,\\
\Sigma_1
&=\{\pm e_i\pm e_j:1\leq i<j\leq l\}
  \cup\{\pm e_i,\pm2e_i:1\leq i\leq l\},
  \quad\text{in type }BC_l.
\end{align}
The signs in $\pm e_i\pm e_j$ are independent.
We write $x_i=e_i(X_{h,1})$ for the coordinates of
$X_{h,1}$ in these realizations.

\begin{corollary}[Further Weyl-wall cases]\label{walls}
Assume Hypothesis \ref{hyp:setup}, and let $Y$ and $\mu$
be as in \eqref{eq:measure}.
Suppose that a simple ideal $\g_1$ has $X_{h,1}\ne0$,
and use the notation introduced above.
If $\Sigma_1$ has one of the types
\begin{align}
B_l\ (l\ge3),\quad D_l\ (l\ge4),\quad
E_6,\ E_7,\ E_8,\ F_4,\quad\text{or}\quad G_2,
\end{align}
then \eqref{mix} holds for every positive smooth speed.
This conclusion holds for every nonzero $X_{h,1}$,
including those in $\partial\overline{\mathcal C}_1$.

If $\Sigma_1$ has type $C_l$ or $BC_l$, the same conclusion
holds provided that $x_i x_j\ne0$ for some distinct
indices $i,j$.
If $\Sigma_1$ has type $B_2$, the same conclusion holds
provided that $|x_1|\ne|x_2|$.
\end{corollary} 

\begin{proof}
Retain the notation $\g_1,\mathfrak a_1,\Sigma_1,X_{h,1}$ introduced before.
For a nonzero $\eta\in\mathfrak a_1^*$, write
\begin{align}
(\g_1)_\eta
=\{V\in\g_1:[A,V]=\eta(A)V
\text{ for every }A\in\mathfrak a_1\}.
\end{align}
This space is zero when $\eta\notin\Sigma_1$.
All statements about orthogonality and root lengths below
refer to a fixed Weyl-invariant Euclidean inner product
on $\mathfrak a_1^*$.

It suffices to find two orthogonal roots
$\lambda,\nu\in\Sigma_1$ such that
\begin{align}
\lambda(X_{h,1})\ne0,\quad
\nu(X_{h,1})\ne0,\quad
\lambda+\nu\notin\Sigma_1,\quad
\lambda-\nu\notin\Sigma_1.
\end{align}
Choose signs $\epsilon_1,\epsilon_2\in\{1,-1\}$ so that
\begin{align}
\alpha:=\epsilon_1\lambda(X_{h,1})>0,\quad
\beta:=-\epsilon_2\nu(X_{h,1})>0.
\end{align}
Orthogonality implies that
$\epsilon_1\lambda+\epsilon_2\nu\ne0$.
This sum is also not a root, because it equals one of
$\pm(\lambda+\nu)$ and $\pm(\lambda-\nu)$.
The restricted-root bracket inclusion therefore gives
\begin{align}
[(\g_1)_{\epsilon_1\lambda},
 (\g_1)_{\epsilon_2\nu}]
\subseteq
(\g_1)_{\epsilon_1\lambda+\epsilon_2\nu}
=\{0\}.
\end{align}
Choose nonzero real vectors
$S\in(\g_1)_{\epsilon_1\lambda}$ and
$U\in(\g_1)_{\epsilon_2\nu}$.
Since distinct simple ideals commute, the component
$X_h-X_{h,1}$ commutes with $\g_1$.
Consequently,
\begin{align}
[X_h,S]=\alpha S,\quad
[X_h,U]=-\beta U,\quad
[S,U]=0,
\end{align}
so these vectors satisfy \eqref{pair}.
We verify the required root pairs in the usual Euclidean
realizations
\cite[Section II.8 and Appendix C, \S 1--2]{Knapp}.

First suppose that $\Sigma_1$ contains a subsystem
$\Psi$ of type $D_4$, consisting of roots of maximal
length in $\Sigma_1$, and that
$\gamma(X_{h,1})\ne0$ for at least one $\gamma\in\Psi$.
Choose mutually orthogonal vectors
$\widetilde e_1,\ldots,\widetilde e_4$ of equal length
in $\mathfrak a_1^*$ such that
\begin{align}
\Psi=\{\pm\widetilde e_i\pm\widetilde e_j:1\leq i<j\leq4\}.
\end{align}
Put $y_i=\widetilde e_i(X_{h,1})$.
The assumption on $\Psi$ implies that
$(y_1,\ldots,y_4)\ne0$.
If $|y_i|\ne|y_j|$ for some pair of indices, take
\begin{align}
\lambda=\widetilde e_i+\widetilde e_j,\quad
\nu=\widetilde e_i-\widetilde e_j.
\end{align}
These roots are orthogonal because
$\|\widetilde e_i\|=\|\widetilde e_j\|$.
Their evaluations $y_i+y_j$ and $y_i-y_j$ are both nonzero.
Otherwise all four absolute values are equal, and their
common value is positive.
Choose the signs in
\begin{align}
\lambda=\widetilde e_1\pm\widetilde e_2,\quad
\nu=\widetilde e_3\pm\widetilde e_4
\end{align}
so that the two summands in each evaluation have the same
sign. Both evaluations are then nonzero.
These roots are again orthogonal.
In either case, both roots have the maximal root length
in the ambient root system.
Orthogonality gives
\begin{align}
\|\lambda\pm\nu\|^2
=\|\lambda\|^2+\|\nu\|^2,
\end{align}
which is strictly larger than the square of that maximal
length. Thus neither sum nor difference is a root.

Such a long-root $D_4$ subsystem exists in $D_l$ and $B_l$
for $l\geq4$ by using four coordinate directions.
In $E_6,E_7,E_8$, the branching node and its three neighbors
in the Dynkin diagram give a $D_4$ subsystem; all roots
have the same length in these systems.
In $F_4$, the long roots $\pm e_i\pm e_j$ form a $D_4$ system.

We now show that the subsystem can be chosen so that at
least one of its roots has nonzero evaluation on $X_{h,1}$.
Let $W_1$ be the Weyl group of $\Sigma_1$, and start with
any of the subsystems $\Psi$ just described.
The space
\begin{align}
V_\Psi
=\operatorname{span}_{\R}
\left(\bigcup_{w\in W_1}w\Psi\right)
\end{align}
is nonzero and invariant under $W_1$.
Since $\Sigma_1$ is irreducible, the action of $W_1$
on $\mathfrak a_1^*$ is irreducible, and hence
$V_\Psi=\mathfrak a_1^*$.
If every root in every $w\Psi$ vanished on $X_{h,1}$,
then every element of $\mathfrak a_1^*$ would vanish
on $X_{h,1}$, contradicting $X_{h,1}\ne0$.
Thus some $w\Psi$ has the required nonzero evaluation.
Weyl group elements preserve root lengths, so this
replacement still consists entirely of roots of maximal
length. The preceding construction therefore applies.

For the remaining classical types, use the coordinates
$x_i=e_i(X_{h,1})$ defined before the corollary.
For $B_3$, if two coordinates have different absolute values,
the pair $e_i+e_j,e_i-e_j$ works by the same calculation.
If all three absolute values agree, their common value is
positive. Choose $\lambda=e_1\pm e_2$ with nonzero evaluation
and take $\nu=e_3$.
They are orthogonal and both evaluate nontrivially.
The roots of $B_3$ have either one nonzero coordinate or
two nonzero coordinates, whereas $\lambda\pm\nu$ have three.
Thus neither is a root.
In $B_2$, the assumed inequality $|x_1|\ne|x_2|$ makes
$e_1+e_2,e_1-e_2$ a valid pair; their sum and difference
are $2e_1,2e_2$, which are not roots of $B_2$.

For $C_l$ and $BC_l$, choose distinct indices $i,j$ for
which $x_i,x_j\ne0$, and take
$\lambda=2e_i$, $\nu=2e_j$.
These roots are orthogonal and have nonzero evaluations.
By the root lists given before the corollary,
a root with two nonzero coordinates has coefficients $\pm1$ in both positions.
Thus, $2e_i\pm2e_j$ is not a root in either system.

Finally, the long roots of $G_2$ determine three distinct
lines, and each has a perpendicular line of short roots.
Let $v\in\mathfrak a_1^*$ represent evaluation at $X_{h,1}$
under the chosen Euclidean inner product:
\begin{align}
\eta(X_{h,1})=\langle\eta,v\rangle,
\quad \eta\in\mathfrak a_1^*.
\end{align}
Since $X_{h,1}\ne0$, we have $v\ne0$. 
Among the three long-root lines, at most one is perpendicular
to that vector and at most one is parallel to it.
Choose a remaining line and a long root $\lambda$ on it,
and let $\nu$ be a perpendicular short root.
The chosen line is not perpendicular to $v$, so
$\lambda(X_{h,1})=\langle\lambda,v\rangle\ne0$.
It is also not parallel to $v$.
Since $\nu$ is perpendicular to $\lambda$ in this
two-dimensional space, this implies
$\nu(X_{h,1})=\langle\nu,v\rangle\ne0$.
Since the two roots are orthogonal,
$\|\lambda\pm\nu\|^2=\|\lambda\|^2+\|\nu\|^2$
exceeds the square of the long-root length.
Their sum and difference are therefore absent from $G_2$.

For the types in the first assertion, the construction
requires only $X_{h,1}\ne0$ and therefore also applies
when $X_{h,1}\in\partial\overline{\mathcal C}_1$.
For $C_l,BC_l$ and $B_2$, it applies under the respective
coordinate conditions in the statement.
In every case, we obtaine nonzero vectors $S,U$ satisfying \eqref{pair}.
Theorem \ref{thm:commuting} therefore gives \eqref{mix}
for every positive smooth speed, proving the corollary.
\end{proof}

\section{Noncommuting root directions and fixed endpoints}\label{sec:noncommuting}

We now obtain cancellation from paths built from noncommuting
stable and unstable directions. Several leg lengths must vary
together while their product remains fixed.
Proposition \ref{prop:twowindow-small} estimates the small values
of the relevant phase derivatives, and Lemma \ref{lem:heis-kernel}
converts these estimates into an operator bound. We then apply
these results to a Heisenberg pair of opposite weights.

If $n_1,\ldots,n_l$ are stable or unstable legs, set
$g_0=e$ and $g_i=n_1\cdots n_i$. The path starting at $x$
ends at $xg_l$ and accumulates the signed time
\begin{align}
 \sum_{i=1}^l b_{n_i}^{\sigma_i}(xg_{i-1}),
 \quad \sigma_i\in\{s,u\},
\end{align}
with the orientations of \eqref{core:eq:stable unstable-cocycle}.
The endpoint map sends
$(n_1,\ldots,n_l)\in N^{\sigma_1}\times\cdots\times N^{\sigma_l}$
to the group element $n_1\cdots n_l$.
For a fixed $g\in G$, its fiber over $g$ is the set
\begin{align}
\left\{
(n_1,\ldots,n_l)\in
N^{\sigma_1}\times\cdots\times N^{\sigma_l}:
n_1\cdots n_l=g
\right\}.
\end{align}
Varying the factors within this set keeps the endpoint $xg$
fixed, while the signed cocycle sum above may change.
Denote this sum by $\Phi$.
In a product of weighted averages, the integrand contains
$e^{ib\Phi}f(xg)$, where $b\in\R$.
Thus, along a fiber, the exponential weight may vary even
though the argument of $f$ remains unchanged.

For the four-leg paths constructed below, we estimate
centered second differences of the cocycle sum and its
derivatives in $x$, with respect to a parameter that varies
the factors while keeping their product fixed.
We split the defining time integrals into two bounded
intervals, one in positive time and one in negative time,
and the remaining portions.
The contributions from the two intervals give the terms
used to detect variation; the remaining portions satisfy
explicit uniform error bounds.

Under the nonvanishing assumptions stated below, these
estimates give measure bounds for the sets where a phase
derivative is close to a prescribed measurable function of $x$.
We then apply the Cauchy--Schwarz inequality and integration by parts to
prove that the $L^\infty(m)\to L^2(m)$ norms of the products
of stable and unstable weighted averages considered below
decay as a negative power of $2+|b|$.

\subsection{A two-window estimate on the fibers of the endpoint map}
\label{sec:twowindow}
Write $a_t=\exp(tX)$, $R_g h(x)=h(xg)$, $s_y=\exp(yS)$ and $u_p=\exp(pU)$. Normalize the time
parameter so that $[X,S]=S$ and $[X,U]=-U$. 
The formulas below use the stable phase $\int_0^\infty
(R_s-I)R_{a_t}\tau\,\rd t$ 
and the unstable phase $-\int_{-\infty}^0(R_u-I)R_{a_t}\tau\,\rd t$.
Simultaneous sign reversal has no effect on the estimates.
For smooth $g$ of Haar mean zero, define the distribution
$D_g=\int_{\R}R_{a_t}g\,\rd t$ by
\begin{align}\label{eq:two-distribution}
\langle \varphi,D_g\rangle_m
&:=\int_{\R}\langle \varphi,R_{a_t}g\rangle_m\,\rd t,
\quad \varphi\in C^\infty(M,\mathbb C).
\end{align}
The constant part of $\varphi$ contributes zero because $m(g)=0$.
The remaining integral converges absolutely by
\eqref{eq:homogeneous-correlation}.
Changing the variable of integration shows that
$R_{a_s}D_g=D_g$ for every $s\in\R$.

Set $k=py$.
We consider two specific configurations of the Lie algebra
generated by $S$ and $U$.
In each case, we construct a product of four stable and
unstable factors whose value depends only on $k$.
Thus, varying $p$ and $y$ while keeping $py$ fixed will
preserve the endpoint.

First suppose that
\begin{align}
Z:=[S,U]\ne0,\quad [Z,S]=[Z,U]=0.
\end{align}
These relations mean that $S,U,Z$ span a three-dimensional
Heisenberg Lie algebra: $S$ and $U$ do not commute, but
their bracket $Z$ commutes with both.
We refer to this configuration as the Heisenberg case.
Put $v=1$ and $h_k=\exp(kZ)$.
Since $[U,S]=-Z$ and $[U,Z]=0$, we have
\begin{align}
\Ad(u_{-p})S=e^{-p\ad U}S=S+pZ.
\end{align}
Conjugation and the relation $[S,Z]=0$ therefore give
\begin{align}
u_{-p}s_yu_p
=\exp\bigl(y\Ad(u_{-p})S\bigr)
=\exp(yS+pyZ)
=\exp(yS)\exp(kZ)
=s_yh_k.
\end{align}

The second configuration is modeled on
$\mathfrak{sl}(2,\R)$ and will be called the split
$\mathrm{SL}_2$ case.
We use the standard upper and lower triangular
one-parameter subgroups of $\mathrm{SL}(2,\R)$ and set
\begin{align}
s_y=\begin{pmatrix}1&y\\0&1\end{pmatrix},\quad
u_p=\begin{pmatrix}1&0\\p&1\end{pmatrix},\quad
v=1+k,\quad h_k=\operatorname{diag}(v,v^{-1}),
\end{align}
with the parameters restricted so that $v>0$.

In the split $\mathrm{SL}_2$ case, matrix multiplication gives
\begin{align}
u_{-p/v}s_yu_p
=\begin{pmatrix}1&0\\-p/v&1\end{pmatrix}
\begin{pmatrix}1+py&y\\p&1\end{pmatrix}
=\begin{pmatrix}v&y\\0&v^{-1}\end{pmatrix}
=h_ks_{y/v},
\end{align}
where we used $v=1+py$.
In the Heisenberg case, the preceding calculation gives
$u_{-p}s_yu_p=s_yh_k$.
Since $s_y=\exp(yS)$, $h_k=\exp(kZ)$ and $[S,Z]=0$,
the elements $s_y$ and $h_k$ commute.
Recalling that $v=1$ in this case, we obtain
\begin{align}
u_{-p/v}s_yu_p
=u_{-p}s_yu_p=s_yh_k
=h_ks_y=h_ks_{y/v}.
\end{align}
Thus, in both cases, $u_{-p/v}s_yu_p=h_ks_{y/v}$.
Multiplying on the right by $s_{-y/v}$ gives 
\begin{align}\label{eq:twoword}
u_{-p/v}s_yu_ps_{-y/v}=h_k.
\end{align} 

Restrict the parameters to a sufficiently small connected
neighborhood of $(p,y)=(0,0)$ on which $v>1/2$.
The Heisenberg calculation uses only the stated bracket
relations and hence already holds in $G$.
For the split $\mathrm{SL}_2$ case, the matrix identity
also holds in the simply connected covering group of
$\mathrm{SL}(2,\R)$.
Indeed, choose the continuous lifts of the factors and
of $h_k$ that equal the identity at $(p,y)=(0,0)$.
The product on the left of \eqref{eq:twoword}, multiplied
by the inverse of the lifted $h_k$, lies in the discrete
kernel of the covering map.
It depends continuously on $(p,y)$ and equals the identity
at $(0,0)$, so it is the identity throughout this neighborhood.
The Lie-algebra homomorphism sending the standard generators
to $S,U$ integrates to a group homomorphism from this simply
connected group to $G$.
Applying that homomorphism proves \eqref{eq:twoword} in $G$.
We use the same notation for the resulting group elements.

On each of the sets $y>0$ and $y<0$, fix the sign
$\varepsilon\in\{1,-1\}$ and introduce the coordinates
\begin{align}
k=py,\quad \theta=\log|y|.
\end{align}
The inverse change of coordinates is
\begin{align}
y=\varepsilon e^\theta,\quad
p=\frac{k}{y}=\varepsilon k e^{-\theta}.
\end{align}
Differentiating these formulas gives
\begin{align}
\frac{\partial(p,y)}{\partial(k,\theta)}
=\begin{pmatrix}1/y&-p\\0&y\end{pmatrix},
\quad
\left|\det\frac{\partial(p,y)}{\partial(k,\theta)}\right|=1.
\end{align}
Thus Lebesgue measure transforms according to
\begin{align}
\rd p\,\rd y=\rd k\,\rd\theta.
\end{align}
For fixed $k$, both $v$ and $h_k$ are fixed.
Equation \eqref{eq:twoword} therefore shows that varying
$\theta$ changes the four factors while preserving their
product $h_k$ and the endpoint $xh_k$.

Let $\gamma_k(x,\theta)$ denote the sum of the signed
cocycles along these four factors.
They are, in order, unstable, stable, unstable and stable.
Evaluating each cocycle at the starting point of its
factor gives
\begin{align}\label{eq:two-phase-definition}
\gamma_k(x,\theta)
=b^u_{u_{-p/v}}(x)+b^s_{s_y}(xu_{-p/v})
+b^u_{u_p}(xu_{-p/v}s_y)+b^s_{s_{-y/v}}(xh_ks_{y/v}).
\end{align}
Here we used $xu_{-p/v}s_yu_p=xh_ks_{y/v}$ for the starting point
of the fourth factor.

Let $Q\in\g$ satisfy
\begin{align}
[Q,X]=[Q,S]=[Q,U]=0,
\end{align}
and also write $Q$ for the corresponding homogeneous
vector field on $M$.
Its flow commutes with right translation by $a_t,s_y,u_p$
and by every partial product of the four factors.
Consequently, differentiating a cocycle integrand along
$Q$ amounts to replacing $\tau$ by $Q\tau$.

To justify repeated differentiation under the time integrals,
fix a nonnegative integer $j$.
The conjugation identities
\begin{align}
a_{-t}s_ra_t=s_{re^{-t}},\quad
a_{-t}u_ra_t=u_{re^t}
\end{align}
and the fundamental theorem of calculus give
\begin{align}
(R_{s_r}-I)R_{a_t}Q^j\tau
&=R_{a_t}(R_{s_{re^{-t}}}-I)Q^j\tau
=R_{a_t}\int_0^{re^{-t}}
R_{s_\xi}(SQ^j\tau)\,\rd\xi,\\
(R_{u_r}-I)R_{a_t}Q^j\tau
&=R_{a_t}(R_{u_{re^t}}-I)Q^j\tau
=R_{a_t}\int_0^{re^t}
R_{u_\xi}(UQ^j\tau)\,\rd\xi.
\end{align}
Indeed, the derivatives of
$Q^j\tau(xs_\xi)$ and $Q^j\tau(xu_\xi)$ with respect
to $\xi$ are $(SQ^j\tau)(xs_\xi)$ and
$(UQ^j\tau)(xu_\xi)$, respectively.
Since every right translation is an isometry on
$L^\infty(m)$, the norm of each integral is bounded
by the length of its integration interval times the
norm of the corresponding derivative.
Thus,
\begin{align}
\|(R_{s_r}-I)R_{a_t}Q^j\tau\|_{L^\infty(m)}
&\leq |r|e^{-t}\|SQ^j\tau\|_{L^\infty(m)}, \quad t\geq0,\nonumber\\
\|(R_{u_r}-I)R_{a_t}Q^j\tau\|_{L^\infty(m)}
&\leq |r|e^t\|UQ^j\tau\|_{L^\infty(m)}, \quad t\leq0.
\end{align}
The translations by the preceding factors preserve the
$L^\infty(m)$ norm, so the same bounds apply to the
four cocycle integrands in \eqref{eq:two-phase-definition}.
Since $p,y,p/v,y/v$ remain bounded on the chosen parameter
supports, these bounds are integrable in time and uniform
over those parameters.
They justify differentiation under the integrals.
Thus, for every fixed $j$, applying $Q^j$ to $\gamma_k$
replaces $\tau$ by $Q^j\tau$ in each of its four cocycles.

In particular, put
\begin{align}
g=Q\tau,\quad G_k=Q\gamma_k.
\end{align}
Then $G_k$ is the sum of the same four signed cocycle
integrals with $g$ in place of $\tau$.
The function $g$ has Haar mean zero:
invariance of $m$ under right translation gives
$m(R_{\exp(rQ)}\tau)=m(\tau)$, and differentiation at
$r=0$ yields $m(Q\tau)=0$.

In the Heisenberg case, we may take $Q=Z$.
The relations $[Z,S]=[Z,U]=0$ are part of the assumptions,
and the Jacobi identity gives
\begin{align}
[X,Z]=[X,[S,U]]=[[X,S],U]+[S,[X,U]]=[S,U]-[S,U]=0.
\end{align}
Thus, $Z$ commutes with all three fields $X,S,U$, as required.

Before estimating the variation of $G_k$, we prove a
quantitative return estimate for pairs of homogeneous
orbit points, one followed forward in time and the other backward.
It bounds the measure of initial points for which too few
of the sampled pairs enter two prescribed open sets.
This estimate will be used in the proof of
Proposition \ref{prop:twowindow-small}.

\begin{lemma}[Visits at two observation times]\label{lem:two-window-visits}
Assume parts (i) and (ii) of Hypothesis \ref{hyp:setup}. 
Choose nonempty open balls
$B_i',B_i\subset M$ with $\overline{B_i'}\subset B_i$, $i=1,2$,
and write $\mathcal B=(B_1',B_1,B_2',B_2)$.
there exist constants $T_{\mathcal B},q_{\mathcal B},c_{\mathcal B},
C_{\mathcal B}>0$ such that, for $T\geq T_{\mathcal B}$ and $N\geq1$,
the product flow $H_t=(a_t,a_{-t})$ satisfies
\begin{align}\label{eq:twold}
m^2\left\{z:\#\{0\leq j<N:zH_{jT}\in B_1'\times B_2'\}
<q_{\mathcal B}N\right\}
\leq C_{\mathcal B}e^{-c_{\mathcal B}N},
\end{align}
where $m^2=m\otimes m$ and $z=(x_1,x_2)\in M\times M$.

Fix $C_{\rm time}>0$. there exist a neighborhood $\mathcal U$ of
the identity in $G$, a constant $C_{\mathcal B,C_{\rm time}}>0$,
and an exponent $L_{\rm ret}\geq0$ such that the following
additional estimate holds. Let $T\geq T_{\mathcal B}$,
$B\geq2$, and $b_+,b_-\in\mathcal U$,
and put $t_j^+=t_0^++jT$, $t_j^-=t_0^--jT$, where
\begin{align}
0\leq t_j^+\leq C_{\rm time}\log B,\quad
-C_{\rm time}\log B\leq t_j^-\leq0,
\quad 0\leq j<N.
\end{align}
Then
\begin{align}\label{eq:graph-two-visits}
&m\left\{x:\#\left\{0\leq j<N:
(xb_+a_{t_j^+},xb_-a_{t_j^-})\in B_1\times B_2\right\}
<q_{\mathcal B}N\right\}\nonumber\\
\leq{}& C_{\mathcal B,C_{\rm time}}
(1+\log B)^{L_{\rm ret}}e^{-c_{\mathcal B}N}.
\end{align}
These constants are independent of $B,N,T,b_+,b_-$ 
and the initial times in the stated ranges. 
The same conclusions hold for a deterministic sequence of
target pairs drawn from a fixed finite family, with
successive time gaps at least $T_{\mathcal B}$, provided
that the two time coordinates advance by opposite gaps and
stay within the displayed ranges. 
In this extension, $\mathcal B$ denotes the collection
of all larger and smaller target balls in the finite family. 

By \emph{deterministic}, we mean that the target pairs
and observation times do not depend on the initial point
$z\in M\times M$ or $x\in M$ in the respective estimates.
These choices may depend on fixed external parameters;
for each fixed finite family, the constants are uniform
over all choices satisfying the stated conditions.
For product Haar measure, no upper bound on the observation times is needed.
If $X$ is split semisimple, we may take $L_{\mathrm{ret}}=0$.
\end{lemma}

\begin{proof}
We first prove the exponential return bound for product Haar
measure and then transfer it to the pairs arising from a single
$x$ by adding independent small displacements in complementary
directions. Product mixing alone would not justify applying a
product-measure estimate to such pairs.

Choose a smooth function $0\leq g_0\leq1$ supported in
$B_1'\times B_2'$ and positive somewhere, and set
$\varphi=e^{-g_0}$. Thus $m^2(\varphi)<1$.
Let $\sigma_\rho$ be a smooth probability measure supported in a
small neighborhood of radius $\rho$ in the expanding horospherical
subgroup of $H_t$; this subgroup is $N^u\times N^s$ with our
conventions. We claim that
\begin{align}\label{eq:two-patch-average}
\sup_{z\in M\times M}
\left|\int\varphi(znH_T)\,\rd\sigma_\rho(n)
-m^2(\varphi)\right|\to 0
\quad\text{as }T\to \infty.
\end{align}
Here $\rho>0$ is fixed.
To prove this, on each copy of $M$ add, on the right of the
expanding factor, a smooth probability measure in the complementary
contracting and neutral directions of radius $e^{-aT}$.
The expanding directions and these complementary directions form
a local product coordinate system. Its Jacobian and inverse
Jacobian are bounded on a fixed small box, uniformly in the
basepoint. The resulting probability density has
$H^{r_0}(M)$ norm at most $C_\rho e^{C aT}$, where $r_0$ is the
order in \eqref{eq:homogeneous-correlation}.
After translation by time $T$, the added displacement has size at
most $C(1+T)^J e^{-aT}$ by \eqref{mix:eq:jordan-bound}.
For $a>0$ sufficiently small, the correlation bound therefore
shows that the original expanding average converges uniformly
to Haar integration. Apply this argument separately to each
factor. It proves \eqref{eq:two-patch-average} first for products
of smooth functions of the two coordinates, and then for
$\varphi$ by uniform approximation. No irreducibility assumption
on the product lattice is used.

Put $W_n(z)=\prod_{j=0}^{n-1}\varphi(zH_{-jT})$.
If $n_0$ belongs to the support of $\sigma_\rho$, then
the displacement between $zn_0H_{-jT}$ and $zH_{-jT}$ is at most
$C\rho e^{-\chi jT}$, for a fixed $\chi>0$.
Since $\log\varphi=-g_0$ is Lipschitz, summing this geometric
series gives
\begin{align}\label{eq:two-past-distortion}
e^{-C_{\mathcal B}\rho}W_n(z)
\leq W_n(zn_0)\leq e^{C_{\mathcal B}\rho}W_n(z),
\quad T\geq1.
\end{align}
Insert the average over $n_0$ using Haar invariance, then use
\eqref{eq:two-past-distortion} and \eqref{eq:two-patch-average}:
\begin{align}
\int W_n(z)\varphi(zH_T)\,\rd m^2(z)
&=\int\!\int W_n(zn_0)\varphi(zn_0H_T)
\,\rd\sigma_\rho(n_0)\,\rd m^2(z)\nonumber\\
&\leq e^{C_{\mathcal B}\rho}
\bigl(m^2(\varphi)+o_{T\to\infty}(1)\bigr)
\int W_n\,\rd m^2. \label{eq:two-return-step}
\end{align}
Choose $\rho$ small and then $T_{\mathcal B}$ large so that
the multiplier is at most a fixed $\lambda_{\mathcal B}<1$ for
every $T\geq T_{\mathcal B}$. Translating the variable $z$ at
each step and iterating \eqref{eq:two-return-step} gives
\begin{align}\label{eq:two-return-moment}
\int\exp\left(-\sum_{j=0}^{N-1}g_0(zH_{jT})\right)
\,\rd m^2(z)\leq\lambda_{\mathcal B}^{N-1}.
\end{align}
Fewer than $q_{\mathcal B}N$ visits to $B_1'\times B_2'$
imply $\sum_jg_0(zH_{jT})\leq q_{\mathcal B}N$.
Choose $0<q_{\mathcal B}<\min\{1,-\log\lambda_{\mathcal B}\}$
and set $c_{\mathcal B}:=-\log\lambda_{\mathcal B}-q_{\mathcal B}>0$.
Let $E_N$ denote the set of points having fewer than
$q_{\mathcal B}N$ visits to $B_1'\times B_2'$ at the
times $0,T,\ldots,(N-1)T$. 
Since $0\leq g_0\leq1$ and $g_0$ vanishes outside
$B_1'\times B_2'$, the definition of $E_N$ gives
\begin{align}
\sum_{j=0}^{N-1}g_0(zH_{jT})
\leq \#\{0\leq j<N:zH_{jT}\in B_1'\times B_2'\}
<q_{\mathcal B}N, \quad z\in E_N.
\end{align}
Applying Markov's inequality to this nonnegative function
and then using \eqref{eq:two-return-moment}, we obtain
\begin{align}
m^2(E_N)
\leq e^{q_{\mathcal B}N}
\int_{M\times M}\exp\left(-\sum_{j=0}^{N-1}g_0(zH_{jT})\right)\,\rd m^2(z)
\leq e^{q_{\mathcal B}N}\lambda_{\mathcal B}^{N-1}
=\lambda_{\mathcal B}^{-1}e^{-c_{\mathcal B}N}.
\end{align}
This proves \eqref{eq:twold} with $C_{\mathcal B}=\lambda_{\mathcal B}^{-1}$.

For the estimate involving a single $x$, write
$\mathfrak p_+=\g^0\oplus\ns$ and
$\mathfrak p_-=\nuu$, using Section \ref{subsec:jordan}.
They are complementary Lie subalgebras of $\g$.
For $V_1\in\mathfrak p_+$ and $V_2\in\mathfrak p_-$
near zero, consider
\begin{align}\label{eq:two-thickening-map}
\Psi_{b_+,b_-}(x,V_1,V_2)
=(xb_+\exp V_1,xb_-\exp V_2).
\end{align}
At $b_+=b_-=e$ and $V_1=V_2=0$, its differential, expressed
using the homogeneous vector fields, is
\begin{align}
(V,W_1,W_2)\longmapsto(V+W_1,V+W_2).
\end{align}
Its kernel is zero because
$\mathfrak p_+\cap\mathfrak p_-=\{0\}$, and its domain and
range both have dimension $2\dim G$.
The differential is therefore invertible.
After restricting $b_+,b_-$ to a sufficiently small neighborhood
$\mathcal U$, it remains invertible on a fixed neighborhood of
the zero section, uniformly in $x$ and $b_+,b_-$.

Choose normalized smooth densities in $V_1,V_2$ supported in
balls of radius $r$, bounded by
$C r^{-\dim\mathfrak p_+}$ and
$C r^{-\dim\mathfrak p_-}$, respectively.
The pushforward of their product with $m$ under
\eqref{eq:two-thickening-map} has a density at most
$C r^{-D}$ with respect to $m^2$, where $D=\dim G$.
Indeed, the local change-of-variables formula gives this bound
on each coordinate neighborhood. Compactness permits a finite
cover by such neighborhoods, so the sum of their density bounds
has the same form.

For $t\geq0$, $\Ad(a_{-t})$ is bounded by $C(1+t)^J$ on
$\mathfrak p_+$; for $t\leq0$, it is bounded on
$\mathfrak p_-$. These statements follow from
\eqref{mix:eq:jordan-bound}.
Choose an integer $J_1>J$ and
$r=c_{\mathcal B,C_{\rm time}}(1+\log B)^{-J_1}$.
Taking $c_{\mathcal B,C_{\rm time}}$ sufficiently small ensures
that all added displacements stay smaller than the distances
from $\overline{B_i'}$ to $M\setminus B_i$ at every allowed
observation time. Consequently, a visit of a displaced pair to
$B_1'\times B_2'$ implies a visit of the original pair to
$B_1\times B_2$.

If the original pair has fewer than $q_{\mathcal B}N$ visits
to the larger target, every displaced pair has fewer than
$q_{\mathcal B}N$ visits to the smaller target.
Integrating over the normalized displacements and then over $x$
therefore bounds the exceptional measure by
$C r^{-D}$ times the exceptional product Haar measure.
The initial translations by $a_{t_0^+},a_{t_0^-}$ preserve $m^2$,
so \eqref{eq:twold} gives
\begin{align}
m\{\text{exceptional }x\}
\leq C_{\mathcal B}r^{-D}e^{-c_{\mathcal B}N}
\leq C_{\mathcal B,C_{\rm time}} (1+\log B)^{J_1D}e^{-c_{\mathcal B}N}.
\end{align}
This proves \eqref{eq:graph-two-visits} with $L_{\rm ret}=J_1D$.
If $X$ is split semisimple, the neutral directions are bounded
under these conjugations, so one may take $r$ fixed and
$L_{\rm ret}=0$.

For a finite family of targets, choose one function $g_0$ for
each smaller product ball. Use their common Lipschitz bound and
the largest of the numbers $m^2(e^{-g_0})$, which is still
strictly less than one. For variable gaps, the distortion sum
in \eqref{eq:two-past-distortion} is bounded by the geometric
series corresponding to the minimum gap $T_{\mathcal B}$.
The expanding averages converge uniformly for all gaps at least
$T_{\mathcal B}$. Thus the same iteration proves
\eqref{eq:two-return-moment} for the selected functions and
times. The displacement argument uses only the upper bounds on
the observation times and the minimum distance between the
smaller and larger target boundaries. 
Consequently, \eqref{eq:twold} and \eqref{eq:graph-two-visits}
also hold for deterministic sequences of target pairs
from the fixed finite family and observation times
satisfying the stated conditions.
The constants are uniform over all such choices.
Together with the preceding argument for
$L_{\mathrm{ret}}=0$ when $X$ is split semisimple,
this proves all assertions of the lemma.
\end{proof}

\begin{proposition}[Sublevel estimates on fibers of the endpoint map]\label{prop:twowindow-small}
Let $M=\Gamma\backslash G$, where $G$ is a connected real semisimple
group with finite center and without compact factors, and $\Gamma$ is
an irreducible cocompact lattice. Write $m$ for Haar probability and
$a_t=\exp(tX)$.  
  Assume $[X,S]=S$, $[X,U]=-U$, and suppose that
$S,U$ either generate a Heisenberg algebra with central
$Z=[S,U]\ne0$, or are the two normalized unipotent generators of a
real $\mathfrak{sl}_2$ triple as in \eqref{eq:twoword}. 
Let $g\in C^\infty(M,\mathbb R)$ have zero Haar mean,
and write $D_g:=D_g^X$, where $D_g^X$ is the distribution
defined in \eqref{eq:correlation-distribution}. 
Define $G_k(x,\theta)$ by the formula for
$\gamma_k(x,\theta)$ in \eqref{eq:two-phase-definition},
with $\tau$ replaced by $g$ in the time integrals
defining each $b_n^\sigma$, $\sigma\in\{s,u\}$.

Suppose that at least one of the distributions
$U^2S D_g$ and $S^2U D_g$ is nonzero.
Fix $0<\nu<1/2$.
There exist $r_0,\epsilon,\eta,C_{S,U,g,\nu}>0$
such that the following estimate holds.

For $B\geq2$, $k\ne0$ and a fixed sign $\varsigma\in\{1,-1\}$, 
we write $y=\varsigma e^\theta$, $p=k/y$, and define
\begin{align}
I_k
=\left\{\theta\in\mathbb R:
B^{-\epsilon}\leq |y|\leq r_0,\quad
B^{-\epsilon}\leq |p|\leq r_0\right\}.
\end{align}
For every measurable function $h:M\to\mathbb R$,
the function $G_k$ on this sign component satisfies
\begin{align}\label{eq:twosmall}
\int_{I_k}
m\left\{x\in M:
|G_k(x,\theta)-h(x)|\leq B^{-\nu}\right\}
\,\rd\theta
\leq C_{S,U,g,\nu}B^{-\eta}.
\end{align}
The constants $r_0,\epsilon,\eta$ and $C_{S,U,g,\nu}$
depend only on the underlying system and on $S,U,g,\nu$.
They are independent of $B,k,h$ and $\varsigma$.
In particular, the same exponent $\epsilon$ is used
for every $B$ and $k$. 

For the application to $\gamma_k$, let
$\tau\in C^\infty(M,\mathbb R)$ and $Q\in\g$ satisfy
$$
[Q,X]=[Q,S]=[Q,U]=0.
$$
Then $g=Q\tau$ has zero Haar mean.
For this choice of $g$, the function $G_k$ defined
using \eqref{eq:two-phase-definition} satisfies
\begin{align}
G_k(x,\theta)=(Q\gamma_k)(x,\theta),
\end{align}
where $Q$ differentiates in the $x$-variable,
with $k$ and $\theta$ fixed.
Thus \eqref{eq:twosmall} applies to $Q\gamma_k$
whenever at least one of the distributions
$U^2S D_{Q\tau}$ and $S^2U D_{Q\tau}$ is nonzero.
\end{proposition}

\begin{proof}
We first prove \eqref{eq:twosmall} for the given function $g$.
Fix $k\ne0$ and $\varsigma\in\{1,-1\}$, and write
$y=\varsigma e^\theta$ and $p=k/y$.
Recall that $v=1$ in the Heisenberg case and $v=1+k$
in the split $\mathrm{SL}_2$ case.
We take $0<r_0<1/4$, to be decreased below, and use
the formulas on the larger parameter region
$|p|,|y|\leq2r_0$.
In both cases $1/2<v<2$ on this region.
All estimates below are uniform over the two choices of
$\varsigma$ and both signs of $k$.

Starting from \eqref{eq:twoword}, we express $G_k$ as two
time integrals. We then estimate its centered second
differences and apply Lemma \ref{lem:two-window-visits}
to obtain lower bounds for these differences at
sufficiently many scales.

Write $b_+=u_{-p/v}$ and $b_-=h_ks_{y/v}$.
By \eqref{eq:twoword}, the four successive endpoints are
$xb_+$, $xb_+s_y$, $xb_-$ and $xh_k$.
The stable contributions to the phase are therefore
$R_{b_+}(R_{s_y}-I)R_{a_t}g$ and
$R_{b_-}(R_{s_{-y/v}}-I)R_{a_t}g$ for $t\geq0$.
Since $b_-s_{-y/v}=h_k$, the latter equals
$R_{h_k}(I-R_{s_{y/v}})R_{a_t}g$.
For $t\leq0$, the minus sign in the unstable cocycle gives
$(I-R_{b_+})R_{a_t}g$ and
$R_{b_+s_y}(I-R_{u_p})R_{a_t}g$.
Since $b_+s_y=b_-u_{-p}$, the latter equals
$R_{b_-}(R_{u_{-p}}-I)R_{a_t}g$.
Thus
\begin{align}\label{eq:two-phase-integrals}
G_k(x,\theta)
=\int_0^\infty L_+(t)(x)\,\rd t
+\int_{-\infty}^0 L_-(t)(x)\,\rd t,
\end{align}
where
\begin{align}\label{eq:twophases}
L_+(t)
&=\{R_{b_+}(R_{s_y}-I)+R_{h_k}(I-R_{s_{y/v}})\}R_{a_t}g,\\
L_-(t)
&=\{I-R_{u_{-p/v}}+R_{b_-}(R_{u_{-p}}-I)\}R_{a_t}g.
\end{align}
Here $L_+(t)$ and $L_-(t)$ also depend on $k,\theta$;
this dependence is suppressed in the notation.
The factors $h_k$ and $v$ are fixed when $\theta$ varies,
because $k=py$ is held constant. 
In particular, $\partial_\theta y=y$ and $\partial_\theta p=-p$.
In $L_+$ only the term with prefix $b_+$ has a basepoint
displacement that expands in positive time; in $L_-$ this is
the term with prefix $b_-$ in negative time.
Set $P=|p|$ and $Y=|y|$.
Uniformly for $j=0,1,2$,
\begin{align}\
\|\partial_\theta^jL_+(t)\|_{L^\infty(m)}
&\leq C_{S,U,g}Ye^{-t}(1+Pe^t)^j,
\quad t\geq0,\label{eq:twoder-(1)}\\
\|\partial_\theta^jL_-(t)\|_{L^\infty(m)}
&\leq C_{S,U,g}Pe^t(1+Ye^{-t})^j,
\quad t\leq0.\label{eq:twoder-(2)}
\end{align}
For example, the identities
\begin{align}\label{eq:two-transport}
(R_{s_y}-I)R_{a_t}g
=R_{a_t}(R_{s_{ye^{-t}}}-I)g
=R_{a_t}\int_0^{ye^{-t}}R_{s_r}Sg\,\rd r,
\Ad(a_{-t})U=e^tU
\end{align}
give a factor $Ye^{-t}$ for the stable difference and a factor
at most $C_{S,U}Pe^t$ whenever a derivative falls on the
preceding prefix $b_+$.
Derivatives of the contracted length retain the factor $Ye^{-t}$.
For $j\leq2$, the remaining derivatives act on a fixed finite
number of smooth derivatives of $g$ along bounded legs.
This proves \eqref{eq:twoder-(1)}.
For the second estimate, use
$a_{-t}u_ra_t=u_{re^t}$ and
$\Ad(a_{-t})S=e^{-t}S$ for $t\leq0$.
The unstable difference contributes $Pe^t$, and each
derivative of the prefix $b_-$ contributes at most
$C_{S,U}Ye^{-t}$.
This gives the estimate in \eqref{eq:twoder-(2)}.
These estimates remain valid on a fixed small enlargement of
the parameter supports.

Define
\begin{align}\label{eq:two-profiles}
F_+=(R_{u_1}+R_{u_{-1}}-2I)SD_g,\quad 
F_-=(R_{s_1}+R_{s_{-1}}-2I)UD_g.
\end{align}
Although these expressions are initially distributions, they
represent continuous functions.
Indeed, the integrand for $F_+$ is
\begin{align}
e^{-t}R_{a_t}(R_{u_{e^t}}+R_{u_{-e^t}}-2I)Sg.
\end{align}
For $t\geq0$, its $L^\infty(m)$ norm is at most
$4e^{-t}\|Sg\|_{L^\infty(m)}$.
For $t\leq0$, the second-order Taylor formula along the $U$-flow
bounds it by $e^t\|U^2Sg\|_{L^\infty(m)}$.
The integral therefore converges uniformly in $x$.
For $F_-$ the corresponding integrand is
\begin{align}
e^tR_{a_t}(R_{s_{e^{-t}}}+R_{s_{-e^{-t}}}-2I)Ug.
\end{align}
Its norm is at most $4e^t\|Ug\|_{L^\infty(m)}$ for
$t\leq0$ and $e^{-t}\|S^2Ug\|_{L^\infty(m)}$ for
$t\geq0$.
Thus this integral also converges uniformly in $x$.
Testing these integrals against a smooth function and using
Fubini identifies them with the distributions in
\eqref{eq:two-profiles}.
Each integrand has Haar mean zero, so $m(F_+)=m(F_-)=0$.

If $F_+=0$, apply $R_{a_t}$ to this equality.
A change of the time variable in
\eqref{eq:correlation-distribution} gives
$R_{a_t}D_g=D_g$.
Using this invariance and the conjugation relations, we obtain
\begin{align}
0=e^t(R_{u_{e^{-t}}}+R_{u_{-e^{-t}}}-2I)SD_g,
\quad t\in\R.
\end{align}
Thus, the centered second difference of $SD_g$ vanishes for
every positive step.
Dividing by the square of the step and letting it tend to zero
in distributions gives $U^2SD_g=0$.
Similarly, if $F_-=0$, then
\begin{align}
0=e^{-t}(R_{s_{e^t}}+R_{s_{-e^t}}-2I)UD_g,
\quad t\in\mathbb R.
\end{align}
After removing the nonzero scalar factor $e^{-t}$,
divide by $e^{2t}$ and let $t\to-\infty$ in distributions
to obtain $S^2UD_g=0$.
The hypothesis therefore implies that at least one of
$F_+,F_-$ is nonzero.
Hence, for each of the four possible values of
$(\operatorname{sgn}(y),\operatorname{sgn}(p))$,
there exist nonempty open balls $B_1,B_2$ and $d_0>0$
such that
\begin{align}\label{eq:twoprofsep}
|\operatorname{sgn}(y)F_+(z_1)
-\operatorname{sgn}(p)F_-(z_2)|>4d_0
\quad ((z_1,z_2)\in B_1\times B_2).
\end{align}
Indeed, if the difference vanished on all of $M\times M$,
fixing $z_2$ would make $F_+$ constant, and fixing $z_1$ would
make $F_-$ constant.
Their zero means would then make both identically zero,
contrary to the detector hypothesis.
A point where the difference is nonzero has a product
neighborhood on which its absolute value is bounded away
from zero by continuity.
Shrinking that neighborhood gives the balls in
\eqref{eq:twoprofsep}.
there exist only four sign choices, so taking the minimum
of the four positive constants allows us to use the
same $d_0$ for all of them.

For $0<\delta<1/10$, put
\begin{align}\label{eq:two-window-times}
T_+=\log\frac{v}{\delta P},\quad
T_-=\log\frac{\delta Y}{v},\quad
\Delta_\delta^2G_k(x,\theta)
=G_k(x,\theta+\delta)+G_k(x,\theta-\delta)-2G_k(x,\theta).
\end{align}
For any fixed $R>1$, provided $T_+>R$ and $T_-<-R$, we claim
\begin{align}\label{eq:twowindows}
\frac{v\Delta_\delta^2G_k(x,\theta)}{\delta|k|}
&=\operatorname{sgn}(y)F_+(xb_+a_{T_+})
-\operatorname{sgn}(p)F_-(xb_-a_{T_-})
+\mathcal E,\nonumber\\
|\mathcal E|
&\leq C_{S,U,g}e^{-R}+C_{R,S,U,g}\delta
+C_{S,U,g}\delta(P^{-1}+Y^{-1}+T_+-T_-).
\end{align}
All constants are uniform on the chosen parameter box.

We prove this first for the positive-time integral in
\eqref{eq:two-phase-integrals}.
For $t>T_++R$, use the $j=0$ estimate in \eqref{eq:twoder-(1)}.
For $0<t<T_+-R$, use the centered second-difference formula
and the $j=2$ estimate.
Since $e^{T_+}=v/(\delta P)$, these two parts satisfy
\begin{align}\label{eq:two-window-tails}
\frac{v}{\delta|k|}
\int_{T_++R}^\infty
|\Delta_\delta^2 L_+(t)(x)|\,\rd t
&\leq C_{S,U,g}e^{-R},\nonumber\\
\frac{v}{\delta|k|}
\int_0^{T_+-R}|\Delta_\delta^2 L_+(t)(x)|\,\rd t
&\leq C_{S,U,g}\frac{\delta}{P}
\int_0^{T_+-R}(e^{-t}+2P+P^2e^t)\,\rd t\nonumber\\
&\leq C_{S,U,g}(e^{-R}+\delta/P+\delta T_+).
\end{align}
Values of $P,Y$ at $\theta\pm\delta$ differ from their middle
values by bounded factors, so the same constants apply.

On the remaining interval, write $t=T_++s$ with $|s|\leq R$.
The contracted stable leg has length
\begin{align}
ye^{-T_+-s}
=\frac{\delta|k|}{v}\operatorname{sgn}(y)e^{-s}.
\end{align}
Taylor expansion to first order in this length, followed by
division by $\delta|k|/v$, has error at most
$C_{R,S,U,g}\delta$.
The prefixes at $\theta\pm\delta$, relative to the middle
prefix and measured at time $T_+$, are
\begin{align}
a_{-T_+}b_+^{-1}b_+(\theta\pm\delta)a_{T_+}
&=u_{(p/v)e^{T_+}(1-e^{\mp\delta})}
=u_{\pm\operatorname{sgn}(p)+O(\delta)}.
\end{align}
The stable lengths change by factors $e^{\pm\delta}=1+O(\delta)$.
Thus the normalized difference of the term with prefix $b_+$
is, up to $C_{R,S,U,g}\delta$, the integrand defining
$\operatorname{sgn}(y)F_+(xb_+a_{T_+})$ for $|s|\leq R$.
The term with fixed prefix $h_k$ has no expanding displacement;
its normalized second difference on this interval is bounded
by $C_{R,S,U,g}\delta$.
The omitted tails of the profile have norm at most
$C_{S,U,g}e^{-R}$ by the bounds following
\eqref{eq:two-profiles}.

For the negative-time integral, write $t=T_-+s$.
The contracted unstable length and relative prefixes are
\begin{align}
-pe^{T_-+s}
&=-\frac{\delta|k|}{v}\operatorname{sgn}(p)e^s,\nonumber\\
a_{-T_-}b_-^{-1}b_-(\theta\pm\delta)a_{T_-}
&=s_{(y/v)e^{-T_-}(e^{\pm\delta}-1)}
=s_{\pm\operatorname{sgn}(y)+O(\delta)}.
\end{align}
The same estimates, now with $P,Y$ interchanged and time
reversed, give the second profile with its minus sign and the
error
$C_{S,U,g}(e^{-R}+\delta/Y-\delta T_-)
+C_{R,S,U,g}\delta$.
Combining the two parts proves \eqref{eq:twowindows}.

We next control the variation of $G_k$ after subtracting
a linear function of $\theta$.
Let $J$ be an interval of length $0<\ell<1/10$ meeting
$I_k$, with $\ell\leq\min(P,Y)/10$ throughout $J$ and
$|p|,|y|\leq2r_0$ on $J$.
There is a real number $L=L(x,J,k)$ such that, for
$\theta_1,\theta_2\in J$ with
$d=|\theta_2-\theta_1|>0$, we have
\begin{align}\label{eq:twoaffine}
|G_k(x,\theta_2)-G_k(x,\theta_1)-L(\theta_2-\theta_1)|
\leq C_{S,U,g}|k|d\{1+\log(\ell/d)\}.
\end{align}
Let $\theta_0$ be the midpoint of $J$, and define
$T_{\ell,+},T_{\ell,-}$ by \eqref{eq:two-window-times}
with $\delta=\ell$ and $P,Y$ evaluated at $\theta_0$.
These cutoffs remain fixed while $\theta$ varies in $J$.
Split the two integrals in \eqref{eq:two-phase-integrals}
at $T_{\ell,-}$ and $T_{\ell,+}$, and set
\begin{align}
L=\left.\frac{\partial}{\partial\theta}\right|_{\theta=\theta_0}
\left(
\int_{T_{\ell,-}}^0 L_-(t)(x,\theta)\,\rd t
+\int_0^{T_{\ell,+}} L_+(t)(x,\theta)\,\rd t
\right).
\end{align}
The derivative exists because these are integrals over
fixed finite time intervals of smooth functions.
Since $P,Y$ vary by bounded factors on $J$, \eqref{eq:twoder-(1)}
gives, on its positive half,
\begin{align}
\int_0^{T_{\ell,+}}
\|\partial_\theta^2L_+(t)\|_{L^\infty(m)}\,\rd t
&\leq C_{S,U,g}Y(1+PT_{\ell,+}+P^2e^{T_{\ell,+}})
\leq C_{S,U,g}\frac{|k|}{\ell}.
\end{align}
Here $P$ is evaluated at $\theta_0$.
We used $\ell\leq P/10$,
$e^{T_{\ell,+}}=v/(\ell P)$ and
$T_{\ell,+}\leq\log(2/(10\ell^2))$.
In particular, $\ell T_{\ell,+}$ is uniformly bounded.
The negative half has the same bound with $P,Y$ interchanged.
The derivative of the middle integral consequently differs
from $L$ by at most $C_{S,U,g}|k|$ throughout $J$.
Its contribution to the error in \eqref{eq:twoaffine} is at
most $C_{S,U,g}|k|d$.

For the positive tail, using the smaller of the $j=0$ bound
and $d$ times the $j=1$ bound in \eqref{eq:twoder-(1)}, we obtain 
\begin{align}
\int_{T_{\ell,+}}^\infty
|L_+(t)(x,\theta_2)-L_+(t)(x,\theta_1)|\,\rd t
&\leq C_{S,U,g}Y\int_{T_{\ell,+}}^\infty
e^{-t}\min\{1,d(1+Pe^t)\}\,\rd t\nonumber\\
&\leq C_{S,U,g}|k|d\bigl(1+\log(\ell/d)\bigr).
\end{align}
For the last inequality, split at $\log(1/(dP))$;
bounded changes in the splitting point affect only the constant.
The interval between the two cutoffs has length at most
$C+\log(\ell/d)$, and the remaining exponential tail is
bounded by $C|k|d$.
The negative tail is estimated in the same way.
This proves \eqref{eq:twoaffine}.

Apply Lemma \ref{lem:two-window-visits} to the balls in
\eqref{eq:twoprofsep}, choosing smaller balls whose
closures lie inside them.
The four sign choices give a fixed finite family of targets.
Write $\mathcal B$ for this family, including the smaller
balls, and put $q_*=q_{\mathcal B}$ and $c_*=c_{\mathcal B}$.
Decrease $r_0$ so that $b_+$ and $b_-$ belong to the
neighborhood required by that lemma whenever
$|p|,|y|\leq r_0$.
All these choices depend only on the underlying system
and on $S,U,g$.

Choose $R>1$ so that the term $C_{S,U,g}e^{-R}$ in
\eqref{eq:twowindows} is less than $d_0/3$.
Fix
\begin{align}
0<a_*<\min\{1/16,q_*/64\},\quad 0<\epsilon<\nu/10.
\end{align}
We will choose an integer $K\geq2$ below, independently
of $B,k,h$ and the signs.
All requirements that $B$ be sufficiently large will
be imposed after this fixed choice of $K$.

If $I_k$ is empty, \eqref{eq:twosmall} is immediate.
Otherwise, the definitions of $p$ and $y$ give
\begin{align}
I_k=[-\epsilon\log B,\log r_0]
\cap[\log(|k|/r_0),\log|k|+\epsilon\log B].
\end{align}
Thus $I_k$ is an interval of length at most
$\epsilon\log B$.
Cover it by the intervals with integer endpoints and
length one that meet it.
Their number is at most $C_\nu(1+\log B)$.
Subdivide each of these intervals into $K^j$ equal
intervals at level $j$.
The subdivision endpoints form a set of Lebesgue
measure zero and will be omitted.

Use the consecutive levels $j_0,\ldots,j_1$, where
\begin{align}\label{eq:two-usable-levels}
j_0=\left\lceil\frac{2\epsilon\log B}{\log K}\right\rceil,
\quad
j_1=\left\lfloor\frac{(\nu-3\epsilon)\log B}{\log K}\right\rfloor,
\quad N=j_1-j_0+1.
\end{align}
Since $\nu-5\epsilon>0$, for sufficiently large $B$,
\begin{align}\label{eq:two-number-levels}
\frac{\nu-5\epsilon}{2\log K}\log B
\leq N
\leq\frac{\nu-5\epsilon}{\log K}\log B+1.
\end{align}
At a selected level, put $\ell=K^{-j}$ and
$\delta=a_*\ell$.
For $\theta\in I_k$, we have $P,Y\geq B^{-\epsilon}$
and $|k|=PY$, so
\begin{align}\label{eq:two-scale-comparison}
\ell/P,\ell/Y\leq B^{-\epsilon},\quad
|k|\ell\geq B^{-2\epsilon}B^{-\nu+3\epsilon}
=B^{-\nu+\epsilon}.
\end{align}
The same smallness condition needed for
\eqref{eq:twoaffine} holds throughout every interval
of this level meeting $I_k$, once $B$ is sufficiently large.
Indeed, $P$ and $Y$ change by factors between
$e^{-\ell}$ and $e^\ell$ within such an interval.
The parameters also remain in $|p|,|y|\leq2r_0$.

For fixed $k,\theta$, the times in
\eqref{eq:two-window-times} are
\begin{align}
T_+(j)=\log\frac{v}{a_*P}+j\log K,
\quad
T_-(j)=\log\frac{a_*Y}{v}-j\log K.
\end{align}
Their successive increments are $\log K$ and $-\log K$.
For all selected levels and sufficiently large $B$,
they satisfy
\begin{align}
R<T_+(j)\leq C_{S,U,g,\nu}\log B,
\quad
-C_{S,U,g,\nu}\log B\leq T_-(j)<-R.
\end{align}
In \eqref{eq:twowindows}, the remaining errors tend
to zero uniformly: by \eqref{eq:two-scale-comparison},
$\delta/P,\delta/Y\leq a_*B^{-\epsilon}$, and
$\delta(T_+-T_-)\leq C_{S,U,g,\nu}B^{-2\epsilon}\log B$.
Hence $|\mathcal E|<d_0$ for all selected levels
when $B$ is sufficiently large.

Fix $x$ and a point $\theta\in I_k$ with
$|G_k(x,\theta)-h(x)|\leq B^{-\nu}$.
Suppose that at a selected level
\begin{align}
(xb_+a_{T_+(j)},xb_-a_{T_-(j)})\in B_1\times B_2.
\end{align}
Then \eqref{eq:twoprofsep} and \eqref{eq:twowindows},
together with $v<2$, give
\begin{align}\label{eq:two-large-difference}
|\Delta_\delta^2G_k(x,\theta)|
\geq d_0|k|\delta.
\end{align}
Let $J$ be the subdivision interval of length $\ell$
containing $\theta$.
Assume also that $\theta$ has distance at least
$2a_*\ell$ from both endpoints of $J$.
The points $\theta\pm\delta$ then belong to $J$
and have distance at least $a_*\ell$ from its endpoints.
Since
\begin{align}
\Delta_\delta^2G_k(x,\theta)
=(G_k(x,\theta+\delta)-h(x))
+(G_k(x,\theta-\delta)-h(x))
-2(G_k(x,\theta)-h(x)),
\end{align}
at least one of these points, denoted by $\theta_*$,
satisfies
\begin{align}\label{eq:two-displaced-value}
|G_k(x,\theta_*)-h(x)|
\geq\frac{d_0a_*}{2}|k|\ell-B^{-\nu}
\geq\frac{d_0a_*}{4}|k|\ell.
\end{align}
The last inequality follows from
$B^{-\nu}/(|k|\ell)\leq B^{-\epsilon}$ for large $B$.
Here we use that $h(x)$ is independent of $\theta$.

We claim that $J$ contains an interval of length at
least $\rho\ell$ disjoint from
\begin{align}
E_x=\{\theta\in I_k:
|G_k(x,\theta)-h(x)|\leq B^{-\nu}\},
\end{align}
where $\rho>0$ is independent of $B,k,x,h$ and the signs.
Let $L=L(x,J,k)$ be given by \eqref{eq:twoaffine}.
Choose a fixed number $M_*>0$ sufficiently large
in terms of its constant $C_{S,U,g}$.
If $|L|\leq M_*|k|$, then for
$|\theta'-\theta_*|\leq c_2\ell$,
\eqref{eq:twoaffine} gives
\begin{align}
|G_k(x,\theta')-G_k(x,\theta_*)|
\leq |k|\ell
\bigl(M_*c_2+C_{S,U,g}c_2(1+\log(1/c_2))\bigr).
\end{align}
Choose $0<c_2<a_*$ so small that the expression
in parentheses is less than $d_0a_*/8$.
By \eqref{eq:two-displaced-value}, this neighborhood
lies in $J$ and is disjoint from $E_x$ for large $B$.
If $|L|>M_*|k|$, choose a direction from $\theta$
in which the distance to the endpoint of $J$ is at
least $\ell/2$.
For displacements between $\ell/4$ and $\ell/3$
in this direction, \eqref{eq:twoaffine} gives
\begin{align}
|G_k(x,\theta')-h(x)|
\geq |L|\ell/4-C_{S,U,g}|k|\ell-B^{-\nu}
>B^{-\nu},
\end{align}
by the choice of $M_*$ and then sufficiently large $B$.
This supplies an interval of length $\ell/12$
disjoint from $E_x$.
Thus the claim holds with
$\rho=\min\{c_2,1/12\}$.

We now fix $K$ sufficiently large that
\begin{align}
3/K<\rho,\quad \log K\geq T_{\mathcal B},
\quad 4a_*+4/K\leq q_*/8.
\end{align}
Every interval of length at least $\rho\ell$ in $J$
then contains a full subdivision interval of length
$\ell/K$.
Consequently, under the two conditions used above,
at most $K-1$ of the $K$ intervals into which $J$
is subdivided meet $E_x$.
The choice of $K$ depends only on the underlying
system and $S,U,g$.
All preceding lower bounds on $B$ can now be
imposed simultaneously, uniformly in $k,h$ and the signs.

We next estimate the number of levels at which a point
is too close to a subdivision endpoint.
Within each interval of length $\ell$, the portions
at distance less than $2a_*\ell$ from its endpoints
meet at most $4a_*K+4$ of its $K$ equal subintervals.
Let $\mathcal D_\partial\subset\{0,\ldots,K-1\}$
be the corresponding set of indices.
Its relative size satisfies
\begin{align}
p_\partial:=\frac{\#\mathcal D_\partial}{K}
\leq4a_*+4/K\leq q_*/8.
\end{align}
On any of the initial unit intervals, write
$\beta_j(\theta)=1$ if the $(j+1)$st base-$K$
digit of its relative coordinate belongs to
$\mathcal D_\partial$, and $\beta_j(\theta)=0$ otherwise.
Outside the omitted subdivision endpoints, being in
one of the boundary portions at level $j$ implies
$\beta_j(\theta)=1$.
Under Lebesgue measure on the unit interval these
digits are independent and uniform, so
\begin{align}
\int \exp\left(\sum_{j=j_0}^{j_1}\beta_j(\theta)\right)\,\rd\theta
=(1-p_\partial+p_\partial e)^N
\leq\exp\bigl(p_\partial(e-1)N\bigr).
\end{align}
Markov's inequality therefore bounds the measure
of points lying in boundary portions at at least
$q_*N/2$ selected levels by
\begin{align}
e^{-c_\partial N},\quad
c_\partial:=q_*/2-(q_*/8)(e-1)>0.
\end{align}

For each fixed $k,\theta$, the translations $b_+,b_-$
and the observation times are independent of $x$.
They satisfy the conditions of
Lemma \ref{lem:two-window-visits}, with a fixed
$C_{\mathrm{time}}$ as supplied by the bounds above.
Thus \eqref{eq:graph-two-visits} bounds the measure
of $x$ with fewer than $q_*N$ target visits by
\begin{align}
C_{S,U,g,\nu}(1+\log B)^{L_{\mathrm{ret}}}e^{-c_*N}.
\end{align}
Integrating over $\theta\in I_k$, summing the boundary
estimate over the initial unit intervals, and using
$m(M)=1$, we obtain an exceptional set of product
measure at most
\begin{align}\label{eq:two-exceptional-levels}
C_{S,U,g,\nu}(1+\log B)^{L_{\mathrm{ret}}+1}
e^{-c_{S,U,g,\nu}N}.
\end{align}
Outside this set, every point $(x,\theta)$ with
$\theta\in E_x$ has at least $q_*N/2$ selected levels
at which it visits the target and is at distance
at least $2a_*\ell$ from the subdivision endpoints.
At each such level, the interval containing $\theta$
has at least one subinterval at the next level
disjoint from $E_x$.
No independence between the return events and the
boundary events is required.

Fix $x$ and retain, at each level, precisely the
subdivision intervals that meet $E_x$.
Give each retained interval at level $j_0$ mass
equal to its length.
For every $j_0\leq j\leq j_1$, distribute the mass
of a retained interval equally among the retained
intervals of level $j+1$ contained in it.
The total mass is at most the total length of the
initial unit intervals, hence at most
$C_\nu(1+\log B)$.
Consider a retained interval at level $j_1+1$
containing a point $\theta\in E_x$ for which
$(x,\theta)$ lies outside the exceptional set.
Its length is $\ell_{\mathrm{end}}=K^{-(j_1+1)}$.
Among its containing intervals at levels
$j_0,\ldots,j_1$, at least $q_*N/2$ are subdivided
into at most $K-1$ retained intervals; at every other
level there exist at most $K$.
The mass assigned to this final interval is therefore
at least
\begin{align}
\ell_{\mathrm{end}}(1-1/K)^{-q_*N/2}.
\end{align}
Summing the masses shows that the total length of
these final intervals is at most
\begin{align}
C_\nu(1+\log B)(1-1/K)^{q_*N/2}.
\end{align}
Only one such point of $E_x$ in each final interval
is needed for this argument.

Integrating this length bound in $x$ and adding
\eqref{eq:two-exceptional-levels}, Fubini's theorem gives
\begin{align}
\int_{I_k}m\{x:|G_k(x,\theta)-h(x)|\leq B^{-\nu}\}
\,\rd\theta
&\leq C_{S,U,g,\nu}(1+\log B)^{L_{\mathrm{ret}}+1}
e^{-c_{S,U,g,\nu}N}\nonumber\\
&\quad+C_{S,U,g,\nu}(1+\log B)
(1-1/K)^{q_*N/2}.
\end{align}
By \eqref{eq:two-number-levels}, both exponential
factors are bounded by a fixed negative power of $B$.
Reducing that positive exponent absorbs the powers
of $1+\log B$ and proves \eqref{eq:twosmall} for
sufficiently large $B$.
For $B$ in the remaining bounded range, the left-hand
side is at most the length of $I_k$, hence at most
$\epsilon\log B$.
Increasing $C_{S,U,g,\nu}$ therefore proves the estimate
for every $B\geq2$.
All choices were independent of $k,h$ and the signs,
and $\epsilon$ was fixed before selecting the levels.

Finally, suppose $g=Q\tau$ with
$[Q,X]=[Q,S]=[Q,U]=0$.
Haar invariance gives
\begin{align}
m(Q\tau)
=\left.\frac{\rd}{\rd s}\right|_{s=0}
\int_M\tau(x\exp(sQ))\,\rd m(x)=0.
\end{align}
The commutation relations allow $Q$ to pass through
each right translation in \eqref{eq:two-phase-definition}.
The $j=0$ bounds in \eqref{eq:twoder-(1)} and \eqref{eq:twoder-(2)}, applied with
$g=Q\tau$, provide integrable bounds for the differentiated
integrands in \eqref{eq:two-phase-integrals}.
Thus differentiation under the time integrals is justified.
Thus $Q\gamma_k$ is exactly the function $G_k$
formed with $g=Q\tau$.
Applying the estimate just proved under the stated
nonvanishing assumption gives the final assertion
of the proposition.
\end{proof}

For the following corollary and its proof, we write
\begin{align}
A=X_h,\quad E=X_e,\quad N=X_n,
\quad X=A+E+N.
\end{align}
These are the commuting hyperbolic, elliptic, and nilpotent
components of the additive real Jordan decomposition.
Thus $\ad A$ is diagonalizable over $\mathbb R$,
$\ad E$ is diagonalizable over $\mathbb C$ with purely
imaginary eigenvalues, and $\ad N$ is nilpotent. 

\begin{corollary}[Compact rotations of the two root directions]
\label{cor:twowindow-rotate}
Let $M=\Gamma\backslash G$ be a compact quotient of a connected
semisimple real group with finite center and without compact factors
by an irreducible lattice. With its Haar probability $m$, consider
the right translation by $a_t=\exp(tX)$.
Use the notation $X=A+E+N$ introduced above.
Fix nonzero vectors $S,U\in\g$ in either of the
Heisenberg or real $\mathfrak{sl}_2$ configurations
used in \eqref{eq:twoword}, and assume that
\begin{align}
[A,S]=S,\quad [A,U]=-U,\quad [N,S]=[N,U]=0.
\end{align}
Let $\mathcal C=\overline{\{\Ad(\exp(-tE)):t\in\mathbb R\}}$.
The closure is taken in $\operatorname{GL}(\g)$.
Since $E$ is elliptic, $\mathcal C$ is a compact group
of Lie algebra automorphisms.
For $O\in\mathcal C$ and $V\in\g$, write $V_O=OV$.

Fix $f\in C^\infty(M,\mathbb R)$ with $m(f)=0$,
and write $D_f:=D_f^X$ for the distribution defined
in \eqref{eq:correlation-distribution}.
Take either $Q=I$, the identity operator on functions
and distributions, or $Q\in\g$ satisfying
\begin{align}
[A,Q]=[N,Q]=[S,Q]=[U,Q]=0.
\end{align}
In the first case put $Q_O=I$.
In the second put $Q_O=OQ$.

Let $\gamma_k^f(x,\theta)$ be the function defined by
\eqref{eq:two-phase-definition}, with $\tau$ replaced
by $f$ in the time integrals defining the four cocycles,
and set $G_k(x,\theta)=Q\gamma_k^f(x,\theta)$.
When $Q\in\g$, the derivative is taken in the
$x$-variable, with $k$ and $\theta$ fixed.
Assume that, for at least one $O\in\mathcal C$,
\begin{align}\label{eq:tworotdetect}
U_O^2S_OQ_OD_f\ne0
\quad\text{or}\quad
S_O^2U_OQ_OD_f\ne0.
\end{align}
Fix $0<\nu<1/2$.
There exist $0<r_0<1/2$ and
$\epsilon,\eta,C_{S,U,Q,f,\nu}>0$
such that the following estimate holds.
For $B\geq2$, $k\in\mathbb R\setminus\{0\}$ and
$\varsigma\in\{1,-1\}$, write
$y=\varsigma e^\theta$, $p=k/y$, and set
\begin{align}
I_k
=\left\{\theta\in\mathbb R:
B^{-\epsilon}\leq |y|\leq r_0,\quad
B^{-\epsilon}\leq |p|\leq r_0\right\}.
\end{align}
Then, for every measurable function $h:M\to\mathbb R$,
\begin{align}
\int_{I_k}
m\left\{x\in M:
|G_k(x,\theta)-h(x)|\leq B^{-\nu}\right\}
\,\rd\theta
\leq C_{S,U,Q,f,\nu}B^{-\eta}.
\end{align}
Thus \eqref{eq:twosmall} holds for this choice of $G_k$.

The constants $r_0,\epsilon,\eta$ and $C_{S,U,Q,f,\nu}$
depend only on the underlying system and on $S,U,Q,f,\nu$.
They are independent of $B,k,h$ and $\varsigma$.
Moreover, the same constants work after simultaneously
replacing $S,U$ by $O_0S,O_0U$ and, when $Q\in\g$,
replacing $Q$ by $O_0Q$, for any $O_0\in\mathcal C$.
Here $f$ remains fixed, $Q=I$ remains unchanged in the
identity case, and $G_k$ is defined using the replaced directions.
\end{corollary}

\begin{proof}
We adapt the proof of Proposition \ref{prop:twowindow-small}.
We first establish the estimates for the rotated directions,
and then choose the observation times so that one of the
corresponding functions is uniformly nonconstant.

Recall that $P=|p|$, $Y=|y|$, $b_+=u_{-p/v}$ and
$b_-=h_ks_{y/v}$, with $k=py$ fixed when $\theta$ varies.
We work on $|p|,|y|\leq2r_0$, initially with $0<r_0<1/4$,
and decrease $r_0$ below when necessary.
In this proof, $L_+(t)$ and $L_-(t)$ denote the expressions
in \eqref{eq:twophases} with $R_{a_t}g$ replaced by
$QR_{a_t}f$.
For $Q\in\g$, the relations $[Q,S]=[Q,U]=0$ imply that
$Q$ commutes with right translation by every product of
the elements $s_y,u_p$, and hence by $b_+,b_-,h_k$.
Thus these expressions are the $Q$ derivatives of the
integrands defining $\gamma_k^f$.

Put $O_t=\Ad(\exp(-tE))$.
Every $O\in\mathcal C$ fixes $A,E,N$ and commutes with
$O_t$. The commuting Jordan decomposition gives
\begin{align}\label{eq:two-rotating-transport}
\Ad(a_{-t})S_O=e^{-t}S_{O_tO},\quad
\Ad(a_{-t})U_O=e^tU_{O_tO},\quad 
Q_OR_{a_t}=R_{a_t}Q_{O_tO}.
\end{align}
The last identity also holds when $Q=I$.
Indeed, for $Q\in\g$ the covariance of homogeneous
derivatives gives
$Q_OR_{a_t}=R_{a_t}(\Ad(a_{-t})Q_O)$, and
$[A,Q_O]=[N,Q_O]=0$ implies
$\Ad(a_{-t})Q_O=Q_{O_tO}$.

The fields $S_O,U_O$ and, when $Q\in\g$, $Q_O$ range
over compact subsets of $\g$.
Repeating the differentiation used to prove
\eqref{eq:twoder-(1)} and \eqref{eq:twoder-(2)}, using
\eqref{eq:two-rotating-transport}, therefore gives,
for $j=0,1,2$,
\begin{align}
\|\partial_\theta^jL_+(t)\|_{L^\infty(m)}
&\leq C_{S,U,Q,f}Ye^{-t}(1+Pe^t)^j,
\quad t\geq0,\label{eq:two-rotating-derivative-positive}\\
\|\partial_\theta^jL_-(t)\|_{L^\infty(m)}
&\leq C_{S,U,Q,f}Pe^t(1+Ye^{-t})^j,
\quad t\leq0.\label{eq:two-rotating-derivative-negative}
\end{align}
All constants are uniform under an initial rotation
$O_0\in\mathcal C$.
For $j=0$, these bounds are integrable on the respective
time intervals. They justify differentiating the phase
integrals in the $Q$ direction and show that
\eqref{eq:two-phase-integrals} holds for the present $G_k$.
When $Q=I$, this is simply the original integral formula.

For a homogeneous field $V$ and $r\in\mathbb R$, write
\begin{align}
\mathcal D_V(r)=R_{\exp(rV)}+R_{\exp(-rV)}-2I.
\end{align}
The two families of functions needed below are initially
defined as distributions by
\begin{align}\label{eq:two-rotating-profiles}
F_{+,O}=\mathcal D_{U_O}(1)S_OQ_OD_f,\quad 
F_{-,O}=\mathcal D_{S_O}(1)U_OQ_OD_f,
\quad O\in\mathcal C.
\end{align}
Using \eqref{eq:two-rotating-transport}, their time
integrands can be written as
\begin{align}
\mathcal I_{+,O}(t)
=e^{-t}R_{a_t}\mathcal D_{U_{O_tO}}(e^t)
S_{O_tO}Q_{O_tO}f,\quad 
\mathcal I_{-,O}(t)
=e^tR_{a_t}\mathcal D_{S_{O_tO}}(e^{-t})
U_{O_tO}Q_{O_tO}f.
\end{align}
For a smooth function $w$, the integral form of the
second-order Taylor formula gives
\begin{align}
\|\mathcal D_V(r)w\|_{L^\infty(m)}
\leq\min\{4\|w\|_{L^\infty(m)},
r^2\|V^2w\|_{L^\infty(m)}\}.
\end{align}
For $\mathcal I_{+,O}$, use the first bound when $t\geq0$
and the second when $t\leq0$.
For $\mathcal I_{-,O}$, use them in the opposite order.
Compactness of $\mathcal C$ then gives
\begin{align}\label{eq:two-rotating-profile-bound}
\|\mathcal I_{+,O}(t)\|_{L^\infty(m)}
+\|\mathcal I_{-,O}(t)\|_{L^\infty(m)}
\leq C_{S,U,Q,f}e^{-|t|},
\quad t\in\mathbb R,\quad O\in\mathcal C.
\end{align}
The integrands are jointly continuous in $(x,O,t)$.
Their time integrals therefore converge uniformly in
$(x,O)$ and define jointly continuous real functions
$F_{+,O}(x),F_{-,O}(x)$.
Testing against smooth functions identifies these
integrals with \eqref{eq:two-rotating-profiles}.
Each integrand has Haar mean zero, so
$m(F_{+,O})=m(F_{-,O})=0$ for every $O\in\mathcal C$.

We next verify the analogue of \eqref{eq:twowindows}.
Use the observation times $T_+,T_-$ defined in
\eqref{eq:two-window-times}.
In the positive observation interval, write $t=T_++s$.
Equation \eqref{eq:two-rotating-transport} gives
\begin{align}
S_{O_{T_+}}Q_{O_{T_+}}R_{a_s}f
&=e^{-s}R_{a_s}S_{O_{T_++s}}Q_{O_{T_++s}}f,\nonumber\\
U_{O_{T_-}}Q_{O_{T_-}}R_{a_s}f
&=e^sR_{a_s}U_{O_{T_-+s}}Q_{O_{T_-+s}}f.
\end{align}
Moreover, the relative translations of the prefixes satisfy
\begin{align}
a_{-T_+}b_+(\theta)^{-1}b_+(\theta\pm\delta)a_{T_+}
&=\exp\bigl((\pm\operatorname{sgn}(p)+O(\delta))
U_{O_{T_+}}\bigr),\nonumber\\
a_{-T_-}b_-(\theta)^{-1}b_-(\theta\pm\delta)a_{T_-}
&=\exp\bigl((\pm\operatorname{sgn}(y)+O(\delta))
S_{O_{T_-}}\bigr).
\end{align}
Consequently, the Taylor expansions on the two observation
intervals give the integrands of $F_{+,O_{T_+}}$ and
$F_{-,O_{T_-}}$ at $xb_+a_{T_+}$ and $xb_-a_{T_-}$,
with the same coefficients as in \eqref{eq:twowindows}.
For the parts outside these intervals, use
\eqref{eq:two-rotating-derivative-positive} and
\eqref{eq:two-rotating-derivative-negative} with $j=0,2$.
The omitted parts of the two profile integrals are
controlled by \eqref{eq:two-rotating-profile-bound}.
Thus, for $R>1$, $T_+>R$ and $T_-<-R$,
\begin{align}\label{eq:two-rotating-windows}
\frac{v\Delta_\delta^2G_k(x,\theta)}{\delta|k|}
=\operatorname{sgn}(y)F_{+,O_{T_+}}(xb_+a_{T_+})
-\operatorname{sgn}(p)F_{-,O_{T_-}}(xb_-a_{T_-})+\mathcal E,
\end{align}
where
\begin{align}\label{eq:two-rotating-window-error}
|\mathcal E|
\leq C_{S,U,Q,f}e^{-R}+C_{R,S,U,Q,f}\delta
+C_{S,U,Q,f}\delta(P^{-1}+Y^{-1}+T_+-T_-).
\end{align}
An initial rotation $O_0$ replaces the indices $O_{T_+}$
and $O_{T_-}$ by $O_{T_+}O_0$ and $O_{T_-}O_0$.
The constants in \eqref{eq:two-rotating-window-error}
remain unchanged.

The proof of \eqref{eq:twoaffine} uses the derivative
bounds with $j=0,1,2$, integrated over the finite middle
interval and the two tails.
Using \eqref{eq:two-rotating-derivative-positive} and
\eqref{eq:two-rotating-derivative-negative} in those
integrations gives the same conclusion for the present
$G_k$, with $C_{S,U,Q,f}$ in place of $C_{S,U,g}$.
In particular, for every interval $J$ satisfying the
conditions stated before \eqref{eq:twoaffine}, there is
$L=L(x,J,k)$ such that, for $\theta_1,\theta_2\in J$
and $d=|\theta_2-\theta_1|>0$,
\begin{align}\label{eq:two-rotating-affine}
|G_k(x,\theta_2)-G_k(x,\theta_1)-L(\theta_2-\theta_1)|
\leq C_{S,U,Q,f}|k|d\bigl(1+\log(\ell/d)\bigr),
\end{align}
where $\ell$ is the length of $J$.
This bound is also uniform in $O_0$.

At least one of the families in
\eqref{eq:two-rotating-profiles} contains a nonzero function.
To prove this, first note that
\eqref{eq:correlation-distribution}, by a change of the
time variable, gives $R_{a_t}D_f=D_f$.
Conjugating \eqref{eq:two-rotating-profiles} therefore yields
\begin{align}
R_{a_{-t}}F_{+,O}
&=e^{-t}\mathcal D_{U_{O_tO}}(e^t)
S_{O_tO}Q_{O_tO}D_f,\nonumber\\
R_{a_{-t}}F_{-,O}
&=e^t\mathcal D_{S_{O_tO}}(e^{-t})
U_{O_tO}Q_{O_tO}D_f.
\end{align}
Suppose that both families vanish identically.
For each fixed $t$, the map $O\mapsto O_tO$ is a
bijection of $\mathcal C$.
Since $e^t$ and $e^{-t}$ each range over $(0,\infty)$,
the preceding identities imply, for every $O\in\mathcal C$
and $r>0$,
\begin{align}
\mathcal D_{U_O}(r)S_OQ_OD_f=0,\quad
\mathcal D_{S_O}(r)U_OQ_OD_f=0.
\end{align}
Divide by $r^2$ and let $r\to0$ in distributions.
The second-order Taylor formula on smooth test functions
then gives $U_O^2S_OQ_OD_f=S_O^2U_OQ_OD_f=0$ for every
$O$, contradicting \eqref{eq:tworotdetect}.

Suppose first that the positive family contains a nonzero
function.
Choose a nonempty open set $\mathcal V\subset\mathcal C$
and $d_0>0$ such that
\begin{align}
\max_{x\in M}F_{+,O}(x)-\min_{x\in M}F_{+,O}(x)
\geq16d_0,\quad O\in\overline{\mathcal V}.
\end{align}
This is possible by joint continuity, since a nonzero
centered continuous function is not constant.
For $O_+\in\overline{\mathcal V}$, $O_-\in\mathcal C$
and $\sigma_+,\sigma_-\in\{1,-1\}$, we have
\begin{align}
\sup_{z_1,z_2\in M}
|\sigma_+F_{+,O_+}(z_1)-\sigma_-F_{-,O_-}(z_2)|
\geq8d_0.
\end{align}
Indeed, for any fixed $z_2$, the two values obtained at
a maximum and a minimum of $F_{+,O_+}$ differ by at
least $16d_0$.
Continuity and compactness of the parameter set therefore
give finitely many pairs of nonempty open balls such that
each parameter choice admits a pair $B_1,B_2$ with
\begin{align}\label{eq:two-rotating-targets}
|\sigma_+F_{+,O_+}(z_1)-\sigma_-F_{-,O_-}(z_2)|
>4d_0,\quad (z_1,z_2)\in B_1\times B_2.
\end{align}
Choose smaller balls $B_i'$ with
$\overline{B_i'}\subset B_i$ for each pair.
Write $\mathcal B$ for this finite collection of larger
and smaller balls, and put
$q_*=q_{\mathcal B}$, $c_*=c_{\mathcal B}$, as in
Lemma \ref{lem:two-window-visits}.
Order the finitely many parameter neighborhoods used in
this construction. Choosing the first neighborhood
containing the given parameters makes the selection of
the target pair measurable.

there exist a finite set $\mathcal T\subset[0,\infty)$
and $M_0\geq\max\mathcal T$ such that, for every
$O\in\mathcal C$, some $r\in\mathcal T$ satisfies
$O_rO\in\mathcal V$.
Indeed, the positive semiorbit of $O_t$ is dense in its
compact group closure $\mathcal C$.
To see this, choose a convergent subsequence $O_{n_j}$
with $n_{j+1}-n_j\to\infty$.
Then $t_j=n_{j+1}-n_j$ satisfies $t_j\to\infty$ and
$O_{t_j}=O_{n_{j+1}}O_{n_j}^{-1}\to I$.
For every $s>0$, we consequently have
$O_{t_j-s}\to O_{-s}$, so every negative-time rotation
is a limit of positive-time rotations.
It follows that the sets $O_{-r}\mathcal V$, $r\geq0$,
cover $\mathcal C$.
A finite subcover supplies $\mathcal T$ and $M_0$.
The same argument applies with $O_{-t}$ in place of $O_t$.

We now allow an arbitrary initial rotation $O_0\in\mathcal C$.
In the remainder of the proof, $G_k,b_+,b_-$ refer to
this rotated configuration; the families $F_{\pm,O}$
remain those defined in \eqref{eq:two-rotating-profiles}.
Decrease $r_0$ so that all these prefixes lie in the
neighborhood required by Lemma \ref{lem:two-window-visits}
with $C_{\mathrm{time}}=2$.
This can be done uniformly in $O_0$ by compactness.
Choose $R>1$ so that
$C_{S,U,Q,f}e^{-R}<d_0/3$, and fix
\begin{align}
0<a_*<\min\{1/16,q_*/64\},\quad 0<\epsilon<\nu/10.
\end{align}
The integer $K\geq2$ will be fixed below.

For fixed $k,\theta,O_0$ and a subdivision level $j$,
put $\ell=K^{-j}$ and define
\begin{align}
\overline T_+(j)=\log\frac{v}{a_*P}+j\log K,\quad
\overline T_-(j)=\log\frac{a_*Y}{v}-j\log K.
\end{align}
Choose the first $r_j\in\mathcal T$ for which
$O_{\overline T_+(j)+r_j}O_0\in\mathcal V$, and set
\begin{align}\label{eq:two-adjusted-scales}
\delta_j=a_*e^{-r_j}\ell,\quad
a_*e^{-M_0}\ell\leq\delta_j\leq a_*\ell.
\end{align}
The observation times associated with $\delta_j$ are
\begin{align}\label{eq:two-adjusted-times}
T_+(j)&=\overline T_+(j)+r_j,\quad
T_-(j)=\overline T_-(j)-r_j,\nonumber\\
T_+(j)+T_-(j)&=\log(Y/P),\nonumber\\
T_+(j+1)-T_+(j)
&=\log K+r_{j+1}-r_j\geq\log K-M_0,\nonumber\\
T_-(j+1)-T_-(j)&=-\bigl(T_+(j+1)-T_+(j)\bigr).
\end{align}
Select a target pair satisfying
\eqref{eq:two-rotating-targets} for
$O_+=O_{T_+(j)}O_0$, $O_-=O_{T_-(j)}O_0$ and the
signs of $y,p$.
Both selections depend measurably on $k,\theta,O_0,j$
and are independent of $x$.

If instead the negative family is the one known to
contain a nonzero function, construct $\mathcal V$ and
the targets using the oscillation of $F_{-,O}$.
Use a finite set of nonnegative shifts for the reverse
rotation, and choose $r_j$ so that
$O_{\overline T_-(j)-r_j}O_0\in\mathcal V$.
Equations \eqref{eq:two-adjusted-scales} and
\eqref{eq:two-adjusted-times} are unchanged.
The remaining argument therefore applies in both cases.

We use the levels $j_0,\ldots,j_1$ from
\eqref{eq:two-usable-levels}, with
$N=j_1-j_0+1$.
If $I_k$ is empty, the desired estimate is immediate.
Otherwise, for $\theta\in I_k$ and all selected levels,
\eqref{eq:two-scale-comparison} and
\eqref{eq:two-adjusted-scales} give
\begin{align}
\delta_j/P,\delta_j/Y\leq a_*B^{-\epsilon},\quad 
|k|\delta_j\geq a_*e^{-M_0}B^{-\nu+\epsilon}.
\end{align}
Since $0\leq r_j\leq M_0$, the time bounds used in the
proof of Proposition \ref{prop:twowindow-small} also give,
for sufficiently large $B$,
\begin{align}
R<T_+(j)\leq2\log B,\quad
-2\log B\leq T_-(j)<-R.
\end{align}
Here and below, the lower bound on $B$ may depend on the
fixed $K$, but is independent of $k,h,\varsigma,O_0$.
The error in \eqref{eq:two-rotating-window-error} is less
than $d_0$: its first term was fixed above, while the
remaining terms tend uniformly to zero, using
$\delta_j\leq a_*B^{-2\epsilon}$ and these time bounds.

Fix $x$, and set
\begin{align}
E_x=\{\theta\in I_k:
|G_k(x,\theta)-h(x)|\leq B^{-\nu}\}.
\end{align}
Suppose that $\theta\in E_x$ visits its selected target
pair at level $j$.
Equations \eqref{eq:two-rotating-targets} and
\eqref{eq:two-rotating-windows}, with $v<2$, imply
\begin{align}
|\Delta_{\delta_j}^2G_k(x,\theta)|
\geq d_0|k|\delta_j
\geq d_0a_*e^{-M_0}|k|\ell.
\end{align}
Let $J$ be the subdivision interval of length $\ell$
containing $\theta$, and suppose that $\theta$ has
distance at least $2a_*\ell$ from its endpoints.
Then $\theta\pm\delta_j$ lie in $J$ and have distance
at least $a_*\ell$ from its endpoints.
At least one of them, denoted by $\theta_*$, satisfies
\begin{align}\label{eq:two-rotating-displaced-value}
|G_k(x,\theta_*)-h(x)|
\geq\frac{d_0a_*e^{-M_0}}2|k|\ell-B^{-\nu}
\geq\frac{d_0a_*e^{-M_0}}4|k|\ell
\end{align}
for sufficiently large $B$.
The last step uses
$B^{-\nu}/(|k|\ell)\leq B^{-\epsilon}$.

The two cases in the interval-exclusion argument following
\eqref{eq:twoaffine} now apply, with
\eqref{eq:two-rotating-affine} and
\eqref{eq:two-rotating-displaced-value}.
More explicitly, if $|L|\leq M_*|k|$ for a sufficiently
large fixed $M_*$, then
\begin{align}
|G_k(x,\theta')-G_k(x,\theta_*)|
\leq |k|\ell\bigl(M_*c_2+
C_{S,U,Q,f}c_2(1+\log(1/c_2))\bigr)
\end{align}
whenever $|\theta'-\theta_*|\leq c_2\ell$.
Choose $0<c_2<a_*$ so that the expression in parentheses
is less than $d_0a_*e^{-M_0}/8$.
This neighborhood is disjoint from $E_x$ for large $B$.
If $|L|>M_*|k|$, use displacements from $\theta$ between
$\ell/4$ and $\ell/3$ in a direction with at least
$\ell/2$ available inside $J$.
Equation \eqref{eq:two-rotating-affine} gives
\begin{align}
|G_k(x,\theta')-h(x)|
\geq |L|\ell/4-C_{S,U,Q,f}|k|\ell-B^{-\nu}
>B^{-\nu}
\end{align}
after choosing $M_*$ sufficiently large.
Thus in both cases $J$ contains an interval of length
at least $\rho\ell$ disjoint from $E_x$, for a fixed
$\rho>0$ independent of $B,k,h,\varsigma,O_0$.

We now fix $K$ large enough that
\begin{align}
3/K<\rho,\quad
\log K-M_0\geq T_{\mathcal B},\quad
4a_*+4/K\leq q_*/8.
\end{align}
The excluded interval then contains a full subdivision
interval of length $\ell/K$.
Consequently, at a target visit satisfying the distance
condition above, at most $K-1$ of the $K$ intervals at
the next level contained in $J$ meet $E_x$.

For each fixed $k,\theta,O_0$, the prefixes, selected
target pairs and observation times are independent of $x$.
Their time gaps satisfy \eqref{eq:two-adjusted-times},
and their times lie in the required ranges with
$C_{\mathrm{time}}=2$.
The finite-family and variable-gap assertion of
Lemma \ref{lem:two-window-visits} therefore gives
\begin{align}
m\{x:\text{fewer than }q_*N\text{ selected target visits}\}
\leq C_{S,U,Q,f,\nu}(1+\log B)^{L_{\mathrm{ret}}}
e^{-c_*N}.
\end{align}
The boundary estimate in the proof of
Proposition \ref{prop:twowindow-small} depends only on
the subdivision and the inequality
$4a_*+4/K\leq q_*/8$.
It therefore still bounds the measure of $\theta$ lying
within distance $2a_*\ell$ of subdivision endpoints at
at least $q_*N/2$ selected levels by $e^{-c_\partial N}$
on each initial unit interval, with $c_\partial>0$.

The interval $I_k$ has length at most $\epsilon\log B$
and meets at most $C_\nu(1+\log B)$ initial unit intervals.
Integrating the return estimate in $\theta$ and adding
the boundary estimates gives, as in
\eqref{eq:two-exceptional-levels}, an exceptional set of
product measure at most
\begin{align}
C_{S,U,Q,f,\nu}(1+\log B)^{L_{\mathrm{ret}}+1}
e^{-c_{S,U,Q,f,\nu}N}.
\end{align}
Outside this set, every $(x,\theta)$ with $\theta\in E_x$
has at least $q_*N/2$ selected levels at which the
containing interval has a subdivision interval at the
next level disjoint from $E_x$.

Apply the mass assignment from the proof of
Proposition \ref{prop:twowindow-small}: at level $j_0$,
give each interval meeting $E_x$ mass equal to its length,
and distribute that mass equally among its subdivision
intervals meeting $E_x$ at the next level.
A final interval at level $j_1+1$ containing a point of
$E_x$ outside the exceptional set has mass at least
its length times $(1-1/K)^{-q_*N/2}$.
Since the total assigned mass is at most
$C_\nu(1+\log B)$, the total length of these final
intervals is at most
$C_\nu(1+\log B)(1-1/K)^{q_*N/2}$.
Integrating in $x$ and adding the exceptional measure yields
\begin{align}
&\int_{I_k}m\{x:|G_k(x,\theta)-h(x)|\leq B^{-\nu}\}
\,\rd\theta\nonumber\\
\leq{}&C_{S,U,Q,f,\nu}(1+\log B)^{L_{\mathrm{ret}}+1}
e^{-c_{S,U,Q,f,\nu}N}\nonumber\\
&+C_{S,U,Q,f,\nu}(1+\log B)(1-1/K)^{q_*N/2}.
\end{align}
By \eqref{eq:two-number-levels}, $N$ is bounded below
by a positive constant times $\log B$ for sufficiently
large $B$.
Both terms are therefore at most
$C_{S,U,Q,f,\nu}B^{-\eta}$ for some $\eta>0$, after
decreasing the exponent to absorb the logarithmic factors.
For the remaining bounded range of $B\geq2$, the integral
is at most the length of $I_k$, hence at most
$\epsilon\log B$; increasing $C_{S,U,Q,f,\nu}$ gives
the same estimate throughout that range.

Every choice above was made using the fixed compact group
$\mathcal C$, the original $S,U,Q,f$, and the fixed
finite family of targets.
Thus $r_0,\epsilon,\eta$ and $C_{S,U,Q,f,\nu}$ are
independent of $B,k,h,\varsigma,O_0$.
This proves \eqref{eq:twosmall} and the asserted uniformity
under simultaneous rotation of the initial directions.
\end{proof}

\subsection{A Heisenberg pair of opposite split weights}

Let $M=\Gamma\backslash G$ be a compact quotient of a connected semisimple
real Lie group with finite center and no compact factors by an irreducible
lattice. Write $m$ for Haar probability, $R_gv(x)=v(xg)$, and write $Vv(x)=\left.\frac{\rd}{\rd r}\right|_{r=0}v(x\exp(rV))$ for the corresponding right-translation vector field. Write the
commuting real Jordan parts of the generator as $X=X_h+X_e+X_n$, with
$X_h$ hyperbolic, $X_e$ elliptic, and $X_n$ nilpotent. Suppose that, after a
positive constant rescaling of time, there exist $S,U,Z\in\mathfrak g$ with
\begin{align}\label{eq:split-heis-algebra}
[X_h,S]=S,\quad [X_h,U]=-U,\quad [S,U]=Z\ne0,
\quad [S,Z]=[U,Z]=0,\nonumber\\
[X_n,S]=[X_n,U]=0,\quad \ad Z\text{ is nilpotent}.
\end{align}
The Jacobi identity gives $[X_h,Z]=[X_n,Z]=0$. Write $a_t=\exp(tX)$ and
$s_y=\exp(yS),\ u_p=\exp(pU),\ z_r=\exp(rZ)$. Put
$\mathcal K=\overline{\{\operatorname{Ad}(\exp(tX_e)):t\in\mathbb R\}}$,
a compact group of automorphisms of $\mathfrak g$. For smooth $g$ with $m(g)=0$
define $D_g$ by \eqref{eq:two-distribution}.
As explained after that formula, its pairings converge
absolutely by \eqref{eq:homogeneous-correlation}, and
$R_{a_t}D_g=D_g$ for every $t\in\R$.
For real $g$, \eqref{eq:variance-definition} also gives
$\langle g,D_g\rangle_m=\Var_X(g)$.

\begin{lemma}[Nonvanishing for a central commutator]\label{lem:heis-detector}
Let $G$ be connected real semisimple with finite center and no compact
factors, $\Gamma<G$ an irreducible cocompact lattice, and $m$ Haar
probability on $M=\Gamma\backslash G$.
Write $X=X_h+X_e+X_n$ for its commuting hyperbolic, elliptic and nilpotent
Jordan components. Assume
\begin{align}
[X_h,S]=S,\quad [X_h,U]=-U,\quad [S,U]=Z\ne0,\nonumber\\
[S,Z]=[U,Z]=[X_n,S]=[X_n,U]=0,
\quad \ad Z\text{ is nilpotent}.
\end{align}
Let $f\in C^\infty(M,\mathbb R)$ have $m(f)=0$, put
$D_f=\int_{\R}R_{\exp(tX)}f\,\rd t$ distributionally, and suppose
$\langle D_f,f\rangle>0$. Set
$\mathcal K=\overline{\{\Ad(\exp(tX_e)):t\in\R\}}$.
For $O\in\mathcal K$, put $S_O=OS$, $U_O=OU$ and $Z_O=OZ$.
At some $O\in\mathcal K$, at least one of the distributions
\begin{align}\label{eq:heis-profiles}
F_{+,O}&=(R_{\exp U_O}+R_{\exp(-U_O)}-2I)S_OZ_OD_f,\nonumber\\
F_{-,O}&=(R_{\exp S_O}+R_{\exp(-S_O)}-2I)U_OZ_OD_f
\end{align}
is nonzero.
Both expressions represent continuous functions of
$(x,O)\in M\times\mathcal K$, of Haar mean zero at each $O$.
In particular, $U_O^2S_OZ_OD_f$ or $S_O^2U_OZ_OD_f$ is
nonzero for some $O\in\mathcal K$.
\end{lemma}

\begin{proof}
We first show that the distributions $F_{+,O}$ and $F_{-,O}$
in \eqref{eq:heis-profiles} are represented by continuous
functions, jointly continuous in $(x,O)$.
We then prove that these functions cannot both vanish
identically for every $O\in\mathcal K$, since this would
imply $D_f=0$ and contradict $\langle D_f,f\rangle>0$.
The argument below applies \eqref{coeff} to the smooth
functions inside the integrals defining the distributions.
Ergodicity on $L^2(m)$ alone would not rule out invariant distributions.

Fix $O\in\mathcal K$ and write
$V(t)=\Ad(\exp(-tX_e))V_O$ for $V=S,U,Z$.
The Jacobi identity gives $[X_h,Z]=[X_n,Z]=0$, so
\eqref{eq:two-rotating-transport} applies with $Q=Z$.
The integrand representing $F_{+,O}$ is
\begin{align}\label{eq:heis-profile-integrand}
e^{-t}R_{a_t}
\bigl(R_{\exp(e^tU(t))}+R_{\exp(-e^tU(t))}-2I\bigr)
S(t)Z(t)f.
\end{align}
For $t<0$, Taylor's formula along the flow generated
by $U(t)$ gives
\begin{align}
\left\|
\bigl(R_{\exp(e^tU(t))}+R_{\exp(-e^tU(t))}-2I\bigr)
S(t)Z(t)f
\right\|_{L^\infty(m)}
\leq e^{2t}\|U(t)^2S(t)Z(t)f\|_{L^\infty(m)}
\leq C_{S,U,f}e^{2t}.
\end{align}
For $t\geq0$, the same expression is bounded by
$4\|S(t)Z(t)f\|_{L^\infty(m)}\leq C_{S,U,f}$.
Multiplying by $e^{-t}$ and using the invariance of the
$L^\infty(m)$ norm under $R_{a_t}$ shows that the integrand
in \eqref{eq:heis-profile-integrand} has norm at most
$C_{S,U,f}e^{-|t|}$.

For $F_{-,O}$, the corresponding integrand is
\begin{align}
e^tR_{a_t}
\bigl(R_{\exp(e^{-t}S(t))}+R_{\exp(-e^{-t}S(t))}-2I\bigr)
U(t)Z(t)f.
\end{align}
For $t\leq0$, bound the expression inside $R_{a_t}$
by $4\|U(t)Z(t)f\|_{L^\infty(m)}$.
For $t>0$, apply Taylor's formula along $S(t)$.
After multiplication by $e^t$, these estimates again
give the bound $C_{S,U,f}e^{-|t|}$.

All constants are uniform over $O\in\mathcal K$
because $\mathcal K$ is compact.
Here $Z=[S,U]$ is determined by $S,U$ and introduces
no additional parameter.
The integrands depend continuously on $(x,O,t)$,
and the integrable bounds above imply uniform convergence
of their time integrals in $(x,O)$.
Thus both $F_{+,O}(x)$ and $F_{-,O}(x)$ are jointly
continuous in $(x,O)$.
Haar invariance shows that each integrand has mean zero,
and hence $m(F_{+,O})=m(F_{-,O})=0$ for every $O$.

Suppose that $F_{+,O}=F_{-,O}=0$ for every
$O\in\mathcal K$.
Put $O_t=\Ad(\exp(-tX_e))$.
For each $t\in\mathbb R$, take $O=O_t^{-1}$.
Using \eqref{eq:two-rotating-transport} with $Q=Z$
and the identity $R_{a_{-t}}D_f=D_f$, we obtain
\begin{align}
0=R_{a_{-t}}F_{+,O_t^{-1}}
&=e^{-t}
\bigl(R_{\exp(e^tU)}+R_{\exp(-e^tU)}-2I\bigr)SZD_f,
\nonumber\\
0=R_{a_{-t}}F_{-,O_t^{-1}}
&=e^t
\bigl(R_{\exp(e^{-t}S)}+R_{\exp(-e^{-t}S)}-2I\bigr)UZD_f.
\end{align}
Since $e^t$ and $e^{-t}$ each range over $(0,\infty)$,
it follows that, for every $r>0$,
\begin{align}
\bigl(R_{\exp(rU)}+R_{\exp(-rU)}-2I\bigr)SZD_f&=0,
\nonumber\\
\bigl(R_{\exp(rS)}+R_{\exp(-rS)}-2I\bigr)UZD_f&=0.
\end{align}
Pair these identities with an arbitrary smooth test
function, divide by $r^2$, and let $r\to0$.
Taylor's formula for the translated test function gives
\begin{align}\label{eq:heis-vanishing-derivatives}
U^2SZD_f=0,\quad S^2UZD_f=0.
\end{align}
Write $u_r=\exp(rU)$, $s_r=\exp(rS)$ and $z_r=\exp(rZ)$.
For every $\varphi\in C^\infty(M,\mathbb C)$,
\eqref{eq:heis-vanishing-derivatives} gives
\begin{align}
\frac{\rd}{\rd r}\langle\varphi,R_{u_r}USZD_f\rangle_m
&=\langle\varphi,R_{u_r}U^2SZD_f\rangle_m=0,
\nonumber\\
\frac{\rd}{\rd r}\langle\varphi,R_{s_r}SUZD_f\rangle_m
&=\langle\varphi,R_{s_r}S^2UZD_f\rangle_m=0.
\end{align}
These pairings are therefore constant in $r$.
Evaluating at $r=0$ shows that
\begin{align}\label{eq:heis-derivative-invariance}
R_{u_r}USZD_f=USZD_f,\quad
R_{s_r}SUZD_f=SUZD_f,\quad r\in\mathbb R.\notag
\end{align}

For the original vectors $V=S,U,Z$, now write
$V(t)=\Ad(\exp(-tX_e))V$.
The relations
$[X_h,U]=-U$, $[X_h,S]=S$, $[X_h,Z]=0$
and $[X_n,S]=[X_n,U]=[X_n,Z]=0$ give
\begin{align}
UR_{a_t}=e^tR_{a_t}U(t),\quad
SR_{a_t}=e^{-t}R_{a_t}S(t),\quad
ZR_{a_t}=R_{a_t}Z(t).
\end{align}
The factors $e^t$ and $e^{-t}$ cancel when these
identities are applied successively. Consequently,
\begin{align}
USZR_{a_t}f&=R_{a_t}\bigl(U(t)S(t)Z(t)f\bigr),
\nonumber\\
SUZR_{a_t}f&=R_{a_t}\bigl(S(t)U(t)Z(t)f\bigr).
\end{align}
Applying these identities in the integral defining
$D_f$ gives
\begin{align}\label{eq:heis-balanced-integrals}
USZD_f&=\int_{\R}R_{a_t}\bigl(U(t)S(t)Z(t)f\bigr)\,\rd t,
\nonumber\\
SUZD_f&=\int_{\R}R_{a_t}\bigl(S(t)U(t)Z(t)f\bigr)\,\rd t.
\end{align}
Both identities hold after pairing with smooth tests.
The functions inside the translations are centered and
uniformly bounded in every fixed Sobolev norm, because
the fields vary in a compact set.

Let $r_0$ be the Sobolev order in \eqref{coeff}.
We claim more generally that, if $h_t$ is a measurable
family of smooth centered functions uniformly bounded
in $H^{r_0}(M)$, then the distribution
$\mathcal D=\int_{\R}R_{a_t}h_t\,\rd t$ satisfies
\begin{align}\label{eq:heis-weak-decay}
\langle\varphi,R_{v_r}\mathcal D\rangle_m
\to0\quad\text{as }|r|\to\infty,
\quad v_r\in\{u_r,s_r,z_r\},
\end{align}
for every smooth $\varphi$.
The defining integral converges in each pairing by
\eqref{eq:homogeneous-correlation}.

To prove the claim, first note that $S,U,Z$ are nonzero
and their adjoint operators are nilpotent.
For $S,U$ this follows from their nonzero $X_h$ weights,
as in Section \ref{subsec:jordan}; for $Z$ it is an assumption.
Since $\g$ is semisimple, its adjoint representation is
injective at the Lie algebra level.
Thus $\Ad(v_r)$ is a nonconstant polynomial in $r$ whose
norm tends to infinity as $|r|\to\infty$.
For each fixed $t$, the element $v_ra_t$ therefore escapes
every compact subset of $G$.

We also need a bound uniform in $r$.
Decompose $\g$ into $X_h$ weight spaces $\g_\chi$.
The bracket relations give
\begin{align}
(\ad U)\g_\chi\subseteq\g_{\chi-1},\quad
(\ad S)\g_\chi\subseteq\g_{\chi+1},\quad
(\ad Z)\g_\chi\subseteq\g_\chi.
\end{align}
Since $\Ad(a_t)$ preserves each $\g_\chi$,
$\Ad(v_ra_t)$ is block triangular when the weight
spaces are ordered by their weights.
On a diagonal block of weight
$\chi$ and dimension $d_\chi$, its determinant has modulus
$e^{\chi t d_\chi}$.
Indeed, the hyperbolic factor contributes this determinant;
the elliptic factor has determinant of modulus one, and
the nilpotent factor has determinant one.
The diagonal blocks of $\Ad(u_r),\Ad(s_r)$ are identities,
while those of $\Ad(z_r)$ are unipotent.
Since both weights $1$ and $-1$ occur, the norm of the
whole operator is at least $c e^{|t|}$.
Equation \eqref{eq:adjoint-distance} now gives
\begin{align}\label{eq:heis-uniform-escape}
d(e,v_ra_t)\geq c|t|-C,
\quad r,t\in\R.
\end{align}
Subtract the Haar mean of $\varphi$, which does not affect
its pairing with $R_{v_ra_t}h_t$.
By \eqref{coeff} and \eqref{eq:heis-uniform-escape},
\begin{align}
|\langle\varphi,R_{v_ra_t}h_t\rangle_m|
\leq C e^{-c|t|}
\|\varphi-m(\varphi)\one\|_{H^{r_0}(M)}
\sup_s\|h_s\|_{H^{r_0}(M)}.
\end{align}
This bound is integrable in $t$ and independent of $r$.
For each fixed $t$, the same matrix-coefficient estimate
and escape of $v_ra_t$ show that the pairing tends to zero
as $|r|\to\infty$.
Dominated convergence proves \eqref{eq:heis-weak-decay}.

Apply \eqref{eq:heis-weak-decay} to the two families
in \eqref{eq:heis-balanced-integrals}.
By \eqref{eq:heis-derivative-invariance}, every
$\varphi\in C^\infty(M,\mathbb C)$ satisfies
\begin{align}
\langle\varphi,USZD_f\rangle_m
&=\langle\varphi,R_{u_r}USZD_f\rangle_m
\to0,\nonumber\\
\langle\varphi,SUZD_f\rangle_m
&=\langle\varphi,R_{s_r}SUZD_f\rangle_m
\to0
\quad\text{as }|r|\to\infty.
\end{align}
The left-hand sides are independent of $r$,
so both are zero for every smooth test function.
Therefore $USZD_f=SUZD_f=0$ as distributions.
Subtracting and using $[U,S]=-Z$ yields
\begin{align}\label{eq:heis-central-second-derivative}
0=(US-SU)ZD_f=-Z^2D_f.
\end{align}
For $\varphi\in C^\infty(M,\mathbb C)$, set
\begin{align}
\psi_\varphi(r)=\langle\varphi,R_{z_r}D_f\rangle_m.
\end{align}
Equation \eqref{eq:heis-central-second-derivative} gives
\begin{align}
\psi_\varphi''(r)
=\langle\varphi,R_{z_r}Z^2D_f\rangle_m=0.
\end{align}
Integrating this identity twice yields
\begin{align}
\psi_\varphi(r)=\psi_\varphi(0)+r\psi_\varphi'(0).
\end{align}
On the other hand, \eqref{eq:heis-weak-decay}, applied
with $h_t=f$, gives $\psi_\varphi(r)\to0$ as
$|r|\to\infty$.
The displayed formula therefore forces
$\psi_\varphi'(0)=\psi_\varphi(0)=0$.
In particular, $\langle\varphi,D_f\rangle_m=0$
for every smooth test function $\varphi$.
Thus $D_f=0$, contradicting $\langle D_f,f\rangle>0$.

Finally, applying the second-order Taylor formula after pairing
with an arbitrary smooth test function gives the
distributional identity
\begin{align}
&\bigl(R_{\exp(U_O)}+R_{\exp(-U_O)}-2I\bigr)S_OZ_OD_f
\nonumber\\
={}&\int_{-1}^1(1-|r|)
R_{\exp(rU_O)}U_O^2S_OZ_OD_f\,\rd r.
\end{align}
Thus $U_O^2S_OZ_OD_f=0$ implies $F_{+,O}=0$.
Interchanging $S_O$ and $U_O$ shows that
$S_O^2U_OZ_OD_f=0$ implies $F_{-,O}=0$.
Since $F_{+,O}$ or $F_{-,O}$ is nonzero for some
$O\in\mathcal K$, at least one of
$U_O^2S_OZ_OD_f$ and $S_O^2U_OZ_OD_f$
is nonzero for that $O$.
This proves the lemma.
\end{proof}

The next lemma converts a sublevel estimate into an operator bound.
The target $h(x)$ must be arbitrary, since it will be the derivative
of the second phase when two copies of the integral are compared.
The Cauchy--Schwarz inequality removes the bounded function evaluated at the
endpoint; integration by parts can then be applied to the phase,
following the principle in \cite{Dolgopyat98}.
We will use the lemma both for Heisenberg words and for later
endpoint comparisons.

\begin{lemma}[Cancellation on an endpoint fiber]
\label{lem:heis-kernel}
Let $M$ be a compact smooth manifold without boundary,
with a smooth probability measure $m$.
Suppose that a Lie group $G$ acts smoothly on $M$ on
the right and preserves $m$.
For each $b\in\mathbb R$,
let $A_b,B_b$ be positive self-adjoint contractions
on $L^2(m)$, also contractions on $L^\infty(m)$.
Put $B=2+|b|$.

Assume that there exist bounded linear operators
$\mathcal T_b^{\rm ret},\mathcal T_b^{\rm dis}:
L^\infty(m)\to L^1(m)$ such that
\begin{align}\label{eq:heis-retained-decomposition}
A_bB_bA_bB_b =\mathcal T_b^{\rm ret}+\mathcal T_b^{\rm dis},\quad 
\|\mathcal T_b^{\rm dis}\|_{L^\infty(m)\to L^1(m)}
\leq C_{\mathrm{kernel},a_0}B^{-a_0}
\end{align}
for some $a_0>0$.
Suppose that there is a fixed positive integer $J$,
independent of $b$, such that
\begin{align}
\mathcal T_b^{\rm ret}
=\sum_{j=1}^{J}\mathcal T_{b,j},
\end{align}
where each $\mathcal T_{b,j}$ is a bounded linear
operator from $L^\infty(m)$ to $L^1(m)$. 
For each $j$, assume that $\mathcal T_{b,j}$ has the
integral representation described below.
The parameter sets and functions in this representation
may depend on $j$; we omit this index from their notation.

Let $E$ be a bounded measurable subset of a
finite-dimensional Euclidean space, equipped with a
nonnegative measure $\lambda$ whose density with respect
to Lebesgue measure is uniformly bounded.
For each $e\in E$, let $I_e\subset\mathbb R$ be an interval,
let $g_e\in G$, and let $\mathcal E_e:M\to M$ be a
measurable map.
The interval $I_e$ may depend on $b$; this dependence
is suppressed in the notation. 
For every bounded measurable function $w:M\to\mathbb C$,
the operator $\mathcal T_{b,j}$ is given by
\begin{align}\label{eq:heis-retained-kernel}
(\mathcal T_{b,j}w)(x)
&=\int_E
\omega_b(x,e)w(\mathcal E_e(x))K_b(x,e)
\,\rd\lambda(e),
\nonumber\\
K_b(x,e)
&=\int_{I_e}
e^{ib\beta_e(xg_e,\theta)}q_b(e,\theta)
\,\rd\theta.
\end{align}
The scalar function $K_b(x,e)$ is defined by the second
line, where $\beta_e:M\times I_e\to\mathbb R$ is a real
phase and $q_b(e,\theta)$ is a complex weight independent of $x$.
The complex weight $\omega_b(x,e)$ and the point
$\mathcal E_e(x)$ are independent of $\theta$.
All maps and functions in these integrals are jointly
measurable in their variables.
Assume that
\begin{align}
|I_e|\leq C_{\mathrm{kernel}}\log B,\quad
|q_b(e,\theta)|\leq C_{\mathrm{kernel}},\quad
|\omega_b(x,e)|\leq1.
\end{align}
The right action ensures that $x\mapsto xg_e$
preserves $m$.
All these bounds are uniform in $b,e$ and $j$.
The subscript $\mathrm{kernel}$ records the fixed
parameter sets, densities, the number $J$ of summands,
and the uniform bounds in this representation. 

Let $Q$ be a smooth real vector field whose flow
preserves $m$.
Suppose that $Q\beta_e$ and $Q^2\beta_e$ exist and are
continuous along its orbits, with
\begin{align}
\sup_{e,\theta}
\|Q^2\beta_e(\cdot,\theta)\|_{L^\infty(m)}
\leq C_{\mathrm{kernel},Q}.
\end{align}
Here $Q$ differentiates in the $x$-variable, with
$e,\theta$ fixed, and the bound holds uniformly
in $b$ and in the summand $j$.
Assume that, for some $\eta>0$ and $0<\nu<1/2$,
for every summand, every $b\in\mathbb R$, every $e\in E$,
and every measurable function $h:M\to\mathbb R$, we have
\begin{align}\label{eq:heis-operator-sublevel}
\int_{I_e}
m\left\{x\in M:
|Q\beta_e(x,\theta)-h(x)|\leq2B^{-\nu}\right\}
\,\rd\theta
\leq C_{\mathrm{kernel},Q,\eta,\nu}B^{-\eta}.
\end{align}
Then, for every
\begin{align}
0<\rho<\min\{a_0/4,\eta/8,(1-2\nu)/8\},
\end{align}
there exists a constant
$C_{\mathrm{kernel},Q,a_0,\eta,\nu,\rho}>0$,
independent of $b$, such that
\begin{align}
\|A_bB_b\|_{L^\infty(m)\to L^2(m)}
\leq
C_{\mathrm{kernel},Q,a_0,\eta,\nu,\rho}B^{-\rho},
\quad b\in\mathbb R.
\end{align}
\end{lemma} 

\begin{proof}
Put $M_b=\|A_bB_bA_bB_b\|_{L^\infty(m)\to L^1(m)}$
and $r=B^{-\nu}$.
We first assume $|b|\geq1$.
Fix $j\in\{1,\ldots,J\}$ and estimate $\mathcal T_{b,j}$
using its representation in \eqref{eq:heis-retained-kernel}.
All constants below are independent of $j$.

Let $w\in L^\infty(m)$ satisfy
$\|w\|_{L^\infty(m)}\leq1$, and choose a measurable
representative satisfying $|w(x)|\leq1$ for every $x\in M$.
Then
$|\omega_b(x,e)w(\mathcal E_e(x))|\leq1$.
Since $m(M)=1$ and $\lambda(E)\leq C_{\mathrm{kernel}}$,
the triangle inequality and the Cauchy--Schwarz inequality give
\begin{align}\label{eq:heis-kernel-cs}
\|\mathcal T_{b,j}w\|_{L^1(m)}
&\leq
\int_E\int_M|K_b(x,e)|\,\rd m(x)\,\rd\lambda(e),
\nonumber\\
\left(
\int_E\int_M|K_b(x,e)|\,\rd m(x)\,\rd\lambda(e)
\right)^2
&\leq
\lambda(E)
\int_E\int_M|K_b(x,e)|^2\,\rd m(x)\,\rd\lambda(e)
\nonumber\\
&\leq C_{\mathrm{kernel}}
\int_E\int_M|K_b(x,e)|^2\,\rd m(x)\,\rd\lambda(e).
\end{align}

Expand the square and make the measure-preserving change $xg_e\mapsto x$.
By Fubini's theorem, the resulting integral is taken over
$e\in E$, $\theta,\theta'\in I_e$ and $x\in M$,
with integrand
\begin{align}\label{eq:heis-phase-difference}
e^{ib\Delta\beta_e(x,\theta,\theta')}
q_b(e,\theta)\overline{q_b(e,\theta')},
\quad
\Delta\beta_e(x,\theta,\theta')
=\beta_e(x,\theta)-\beta_e(x,\theta').
\end{align}
In particular, the remaining amplitude is independent of $x$.

Choose a smooth function $0\leq\chi\leq1$ on $\R$ which
equals one on $[-1,1]$ and vanishes outside $[-2,2]$.
Split \eqref{eq:heis-phase-difference} using
$\chi(Q\Delta\beta_e/r)$ and its complement.
For fixed $e,\theta'$, apply \eqref{eq:heis-operator-sublevel}
with the explicit target
\begin{align}
h(x)=Q\beta_e(x,\theta').
\end{align}
Since $\chi(Q\Delta\beta_e/r)$ vanishes unless
$|Q\Delta\beta_e|\leq2r$, and the weights $q_b$ are
uniformly bounded, we obtain
\begin{align}
&\int_{I_e}\int_M
\chi(Q\Delta\beta_e/r)
|q_b(e,\theta)\overline{q_b(e,\theta')}|
\,\rd m(x)\,\rd\theta
\nonumber\\
\leq{}& C_{\mathrm{kernel}}
\int_{I_e} m\left\{x:|Q\beta_e(x,\theta)-Q\beta_e(x,\theta')|
\leq2B^{-\nu}\right\} \,\rd\theta
\leq C_{\mathrm{kernel},Q,\eta,\nu}B^{-\eta}.
\end{align}
Integrating this bound over $\theta'\in I_e$ and $e\in E$
shows that the absolute value of the contribution
containing $\chi$ is at most
$C_{\mathrm{kernel},Q,\eta,\nu}B^{-\eta}\log B$.
Only one factor $\log B$ occurs here because the sublevel
estimate already includes integration over $\theta$.

For the complementary part, put
\begin{align}
d_e=Q\Delta\beta_e,\quad
\psi_e=\frac{1-\chi(d_e/r)}{d_e},
\end{align}
where $\psi_e$ is set equal to zero when $d_e=0$.
For fixed $e,\theta,\theta'$, the function $\psi_e$
is continuously differentiable along the flow of $Q$:
the numerator vanishes on $|d_e|\leq r$, so division
by $d_e$ causes no singularity.
Moreover, $|\psi_e|\leq r^{-1}$.
The quotient rule gives
\begin{align}\label{eq:heis-ibp-coefficient}
|Q\psi_e|
\leq C r^{-2}|Q^2\Delta\beta_e|
\leq C_{\mathrm{kernel},Q}r^{-2}.
\end{align}

To justify integration by parts under the stated
directional regularity, let $\phi_s^Q$ denote the flow
generated by $Q$.
For fixed $e,\theta,\theta'$, define
\begin{align}
F(x)=\psi_e(x)e^{ib\Delta\beta_e(x,\theta,\theta')}.
\end{align}
The product rule and the identity
$d_e\psi_e=1-\chi(d_e/r)$ give
\begin{align}
QF
=\bigl(Q\psi_e+ib(1-\chi(d_e/r))\bigr)
e^{ib\Delta\beta_e}.
\end{align}
Thus $F$ and $QF$ are bounded, with
\begin{align}
\|F\|_{L^\infty(m)}\leq r^{-1},
\quad
\|QF\|_{L^\infty(m)}
\leq C_{\mathrm{kernel},Q}r^{-2}+|b|.
\end{align}
Since $\phi_s^Q$ preserves $m$,
\begin{align}
\int_M F(\phi_s^Q(x))\,\rd m(x)
=\int_M F(x)\,\rd m(x).
\end{align}
The fundamental theorem of calculus along the flow,
together with the bound on $QF$, permits differentiation
of this identity at $s=0$ and yields
$\int_M QF\,\rd m=0$.
Consequently,
\begin{align}\label{eq:heis-integration-by-parts}
\int_M(1-\chi(d_e/r))e^{ib\Delta\beta_e}\,\rd m
=\frac1{ib}\int_M
\psi_e Q(e^{ib\Delta\beta_e})\,\rd m
=-\frac1{ib}\int_M
(Q\psi_e)e^{ib\Delta\beta_e}\,\rd m.
\end{align}
The amplitude in \eqref{eq:heis-phase-difference}
is independent of $x$, so its derivative contributes nothing.
Thus \eqref{eq:heis-integration-by-parts} has modulus at
most $C_{\mathrm{kernel},Q}|b|^{-1}r^{-2}$.
Integration in the two internal parameters contributes
at most $C_{\mathrm{kernel}}(\log B)^2$.
Combining the two contributions gives
\begin{align}
\int_E\int_M|K_b(x,e)|^2\,\rd m(x)\,\rd\lambda(e)
\leq C_{\mathrm{kernel},Q,\eta,\nu}
\left(
B^{-\eta}\log B
+|b|^{-1}r^{-2}(\log B)^2
\right).
\end{align}
Taking the supremum over $w$ in
\eqref{eq:heis-kernel-cs}, we obtain
\begin{align}
\|\mathcal T_{b,j}\|_{L^\infty(m)\to L^1(m)}
\leq C_{\mathrm{kernel},Q,\eta,\nu}
\left(
B^{-\eta}\log B
+|b|^{-1}r^{-2}(\log B)^2
\right)^{1/2}.
\end{align}
This bound is uniform in $j$.
Using
$\mathcal T_b^{\rm ret}=\sum_{j=1}^{J}\mathcal T_{b,j}$
and \eqref{eq:heis-retained-decomposition}, we therefore have
\begin{align}\label{eq:heis-fourfold-bound}
M_b
&\leq \|\mathcal T_b^{\rm dis}\|_{L^\infty(m)\to L^1(m)}
+\sum_{j=1}^{J} \|\mathcal T_{b,j}\|_{L^\infty(m)\to L^1(m)}\nonumber\\
&\leq C_{\mathrm{kernel},a_0}B^{-a_0}
+C_{\mathrm{kernel},Q,\eta,\nu}
\left(B^{-\eta}\log B+B^{-1+2\nu}(\log B)^2\right)^{1/2}.
\end{align}
Here we used $r=B^{-\nu}$ and $|b|\asymp B$ for
$|b|\geq1$, and absorbed the fixed number $J$ into
the constant.

It remains to pass from the fourfold product to $A_bB_b$.
Positivity and contractivity imply $A_b^2\leq A_b$ and
$B_b^2\leq B_b$ as quadratic forms.
For $\|w\|_{L^\infty(m)}\leq1$, the probability normalization
of $m$ gives $\|w\|_{L^2(m)}\leq1$.
Combining this with $\|B_bw\|_{L^\infty(m)}\leq1$, we obtain
\begin{align}\label{eq:heis-positive-contractions}
\|A_bB_bw\|_{L^2(m)}^2
&=\langle B_bw,A_b^2B_bw\rangle_m
\leq\langle w,B_bA_bB_bw\rangle_m
\leq\|B_bA_bB_bw\|_{L^2(m)},
\nonumber\\
\|B_bA_bB_bw\|_{L^2(m)}^2
&=\langle A_bB_bw,B_b^2A_bB_bw\rangle_m
\leq\langle B_bw,A_bB_bA_bB_bw\rangle_m
\leq\|A_bB_bA_bB_bw\|_{L^1(m)}.
\end{align}
The quadratic-form pairings are real and nonnegative;
their upper bounds follow from the absolute-value
Cauchy--Schwarz and $L^\infty$--$L^1$ inequalities.
Taking the supremum over $w$ yields
\begin{align}\label{eq:heis-twofold-bound}
\|A_bB_b\|_{L^\infty(m)\to L^2(m)}^4\leq M_b.
\end{align}

Taking fourth roots in \eqref{eq:heis-fourfold-bound}
and using \eqref{eq:heis-twofold-bound}, we obtain
\begin{align}
\|A_bB_b\|_{L^\infty(m)\to L^2(m)}
&\leq C_{\mathrm{kernel},Q,a_0,\eta,\nu}
\bigl(B^{-a_0/4}
+B^{-\eta/8}(\log B)^{1/8}
+B^{-(1-2\nu)/8}(\log B)^{1/4}\bigr).
\end{align}
Fix $0<\rho<\min\{a_0/4,\eta/8,(1-2\nu)/8\}$.
Each term on the right is bounded by a constant
times $B^{-\rho}$, since the strict inequalities leave
a positive power of $B$ to dominate the logarithmic
factors.
Hence
\begin{align}
\|A_bB_b\|_{L^\infty(m)\to L^2(m)}
\leq C_{\mathrm{kernel},Q,a_0,\eta,\nu,\rho}B^{-\rho},
\quad |b|\geq1.
\end{align}

For $|b|<1$, contractivity and $m(M)=1$ give
\begin{align}
\|A_bB_b\|_{L^\infty(m)\to L^2(m)}
\leq1\leq3^\rho B^{-\rho}.
\end{align}
Increasing the constant therefore proves the stated
estimate for every $b\in\mathbb R$.
This completes the proof.
\end{proof}

\begin{theorem}[A pair generating a Heisenberg algebra]\label{thm:split-heis}
Let $G$ be a connected semisimple real Lie group with finite center and
no compact factors, $\Gamma$ an irreducible cocompact lattice, and
$M=\Gamma\backslash G$ with Haar probability $m$. Suppose the
commuting real Jordan components $X_h,X_e,X_n$ of $X=X_h+X_e+X_n\in\mathfrak g$
are hyperbolic, elliptic, and nilpotent respectively. Assume
$\mathfrak g$ contains $S,U,Z$ with $[X_h,S]=\lambda S$ and
$[X_h,U]=-\lambda U$ for some $\lambda>0$, 
$$
[X_n,S]=[X_n,U]=0,\quad [S,U]=Z\ne0,\quad 
[S,Z]=[U,Z]=0, \text{ and } \, \operatorname{ad}Z\, \text{ nilpotent}.
$$
For every positive
$\tau\in C^\infty(M)$, the flow $\phi_t$ generated by $X/\tau$
is exponentially mixing for the probability $\mu=\tau m/m(\tau)$.
More precisely, there exist $d>0$, $C<\infty$, and an integer $r\geq1$,
which may depend on $G,\Gamma,X,\tau$, such that
\begin{align}
 |\Corr_\mu(v,w;t)|
 \leq C e^{-d|t|}\|v\|_{H^r(M)}\|w\|_{H^r(M)}
\end{align}
for smooth complex observables $v,w$ and every $t\in\mathbb R$.
\end{theorem}

\begin{proof}
After replacing $X$ by $X/\lambda$, the common absolute
weight is one. The flow generated by the original $X/\tau$
at time $t$ equals the flow generated by
$(X/\lambda)/\tau$ at time $\lambda t$.
It therefore suffices to prove the assertion for the
rescaled generator.
Throughout the proof, we continue to write $X$ for this
generator, $X_h,X_e,X_n$ for its Jordan components, and
$a_t=\exp(tX)$.

Put $f=\tau-m(\tau)$ and write $D_f=D_f^X$ for the
distribution defined in \eqref{eq:correlation-distribution}.
By \eqref{eq:variance-definition} and
\eqref{eq:variance-limit}, we have 
\begin{align}
\langle D_f,f\rangle=\Var_X(f)\geq0.
\end{align}
If this quantity is zero, Lemma \ref{zero} gives
$f=Xh$ with $h\in C^\infty(M,\R)$.
Lemma \ref{lem:speedconj}, with $\tau_0=m(\tau)$,
then conjugates the time-changed flow to
$x\mapsto xa_{t/m(\tau)}$ and identifies the invariant
probabilities.
Applying \eqref{eq:homogeneous-correlation} at time
$t/m(\tau)$ gives exponential decay for this homogeneous
flow. Composition with the smooth conjugacy and its
inverse is bounded on the relevant Sobolev spaces, so
the same conclusion holds for the time-changed flow.

We may therefore assume positive variance.
Lemma \ref{lem:heis-detector} gives a rotation $O$ at which
$U_O^2S_OZ_OD_f$ or $S_O^2U_OZ_OD_f$ is nonzero.
The Jacobi identity gives $[X_h,Z]=[X_n,Z]=0$, and the
hypotheses give $[S,Z]=[U,Z]=0$.
Thus Corollary \ref{cor:twowindow-rotate} applies with
$Q=Z$.
The compact rotation groups in the lemma and corollary
coincide, since $t$ ranges over all of $\mathbb R$.

Apply that corollary with $\nu_0=1/4$, and denote its
support radius, clipping exponent and sublevel exponent
by $r_0,\epsilon_0,\eta$, respectively.
These constants are fixed before choosing the averaging
densities below.
For $b\in\mathbb R$, put $B=2+|b|$.

Choose nonnegative smooth compactly supported probability
densities $\zeta_u,\zeta_s$ on $\mathbb R$, and set
\begin{align}
\check\zeta_\sigma(r)=\zeta_\sigma(-r),\quad
\rho_\sigma=\check\zeta_\sigma*\zeta_\sigma,
\quad \sigma\in\{s,u\}.
\end{align}
Choose their supports sufficiently small that
$\operatorname{supp}\rho_u,\operatorname{supp}\rho_s
\subset(-r_0,r_0)$ and that the full averages constructed
below have the small supports required by Lemma \ref{basic}.
All these densities are independent of $b$.
Define
\begin{align}
A_bw=\int_{\mathbb R}\rho_u(p)\pi_{u,ib}(u_p)w\,\rd p,\quad 
B_bw =\int_{\mathbb R}\rho_s(y)\pi_{s,ib}(s_y)w\,\rd y.
\end{align}
If $C_{u,b}$ and $C_{s,b}$ denote the same averages with
$\zeta_u$ and $\zeta_s$ in place of $\rho_u$ and $\rho_s$,
the representation identities and unitarity give
\begin{align}
A_b=C_{u,b}^*C_{u,b},\quad
B_b=C_{s,b}^*C_{s,b}.
\end{align}
Hence $A_b$ and $B_b$ are positive self-adjoint
contractions on $L^2(m)$.
Here positivity means that
$\langle w,A_bw\rangle_m,\langle w,B_bw\rangle_m\geq0$.
Since the weights have modulus one, we also have
\begin{align}
|A_bw|\leq A_0|w|,\quad |B_bw|\leq B_0|w|.
\end{align}
The unweighted averages are probability averages,
so $A_b$ and $B_b$ are contractions on $L^\infty(m)$.

We now estimate $A_bB_bA_bB_b$.
For $w\in L^\infty(m)$, write the four integration
parameters as $(c-p,y,p,a-y)$.
The change from the original four parameters to
$(c,y,p,a)$ has Jacobian one, and
\begin{align}\label{eq:heis-four-leg-endpoint}
u_{c-p}s_yu_ps_{a-y}
&=u_c(u_{-p}s_yu_ps_{-y})s_a
=u_cz_ks_a,\quad k=py.
\end{align}
Let $\beta_k$ be the function $\gamma_k$ in
\eqref{eq:two-phase-definition} for the Heisenberg
configuration, so that $v=1$ and $h_k=z_k$.
The group laws for the twisted $U$- and $S$-actions give
the following expression for the corresponding integrand:
\begin{align}\label{eq:heis-factored-integrand}
e^{ib\Phi(x,a,c,k)}e^{ib\beta_k(xu_c,\theta)}w(xu_cz_ks_a),\quad 
\Phi(x,a,c,k)=b^u_{u_c}(x)+b^s_{s_a}(xu_cz_k).
\end{align}
Here $y$ has a fixed sign, $\theta=\log|y|$ and $p=k/y$.
Both $\Phi$ and the endpoint $xu_cz_ks_a$ are independent
of $\theta$ when $a,c,k$ are fixed.
The density in the original variables is
\begin{align}\label{eq:heis-four-leg-amplitude}
q(a,c,p,y)
=\rho_u(c-p)\rho_s(y)\rho_u(p)\rho_s(a-y).
\end{align}
It is bounded, compactly supported, and independent of $x$.

Set $a_0=\epsilon_0$ and discard the parameters satisfying
$|p|<B^{-\epsilon_0}$ or $|y|<B^{-\epsilon_0}$.
Their Lebesgue measure in the original bounded parameter
box is at most $C_{\rho_s,\rho_u}B^{-\epsilon_0}$.
Since all exponential weights have modulus one, the
contribution of these parameters defines an operator
$\mathcal T_b^{\rm dis}$ satisfying
\begin{align}
\|\mathcal T_b^{\rm dis}w\|_{L^1(m)}
\leq C_{\rho_s,\rho_u}B^{-\epsilon_0}
\|w\|_{L^\infty(m)}.
\end{align}

On each of the two components $y>0$ and $y<0$,
the change of variables $(p,y)\mapsto(k,\theta)$ gives
$\rd p\,\rd y=\rd k\,\rd\theta$.
For each fixed $k\ne0$, the retained internal parameter
therefore lies in
\begin{align}
I_k
=\left\{\theta\in\mathbb R:
B^{-\epsilon_0}\leq |y|\leq r_0,\quad
B^{-\epsilon_0}\leq |p|\leq r_0\right\}.
\end{align}
The retained operator is the sum of two expressions
of the form \eqref{eq:heis-retained-kernel}, one for each
sign of $y$, with
\begin{align}
e=(a,c,k),\quad
g_e=u_c,\quad
\mathcal E_e(x)=xu_cz_ks_a,\quad
\omega_b(x,e)=e^{ib\Phi(x,a,c,k)}.
\end{align}
Its internal phase is $\beta_e=\beta_k$, and its
amplitude is \eqref{eq:heis-four-leg-amplitude}
expressed in $(a,c,k,\theta)$.
The outer parameters lie in a fixed bounded set,
and the amplitude is independent of $x$ and bounded
uniformly in $B$.
Moreover, the condition on $y$ gives
\begin{align}
|I_k|
\leq\max\{0,\log r_0+\epsilon_0\log B\}
\leq C_{\epsilon_0,r_0}\log B.
\end{align}
An empty interval contributes zero.
The map $x\mapsto xu_c$ preserves $m$, and
$|\omega_b(x,e)|=1$.
Thus the required integral representation and all
its parameter bounds have been verified.

We next check the directional regularity required by
Lemma \ref{lem:heis-kernel}.
The flow of $Z$ is $x\mapsto x\exp(rZ)$ and preserves
Haar measure.
Since $[Z,S]=[Z,U]=0$, the field $Z$ commutes with
every translation occurring in the four cocycles
defining $\beta_k$.
Write
\begin{align}
V(t)=\Ad(\exp(-tX_e))V,\quad V=S,U,Z.
\end{align}
The relations $[X_h,Z]=[X_n,Z]=0$ imply
\begin{align}
Z^jR_{a_t}\tau=R_{a_t}(Z(t)^j\tau),
\quad j=1,2.
\end{align}
Furthermore,
\begin{align}
a_{-t}s_ra_t=\exp(re^{-t}S(t)),\quad 
a_{-t}u_ra_t=\exp(re^tU(t)).
\end{align}
Consequently, the fundamental theorem of calculus along
these one-parameter subgroups gives, for $j=1,2$,
\begin{align}
\|Z^j(R_{s_r}-I)R_{a_t}\tau\|_{L^\infty(m)}
&\leq |r|e^{-t} \|S(t)Z(t)^j\tau\|_{L^\infty(m)}
\leq C_{S,U}|r|e^{-t}, \quad t\geq0,\nonumber\\
\|Z^j(R_{u_r}-I)R_{a_t}\tau\|_{L^\infty(m)}
&\leq |r|e^t \|U(t)Z(t)^j\tau\|_{L^\infty(m)}
\leq C_{S,U}|r|e^t, \quad t\leq0.
\end{align}
The constants are uniform in $t$ because the rotated
fields range over a compact set.
The preceding translations in each cocycle commute
with $Z$ and preserve the $L^\infty(m)$ norm.
Thus the same estimates apply to all four terms
defining $\beta_k$.

These bounds are integrable on the respective half-lines
and uniform for $|p|,|y|\leq r_0$.
They justify differentiation under the time integrals
and show that $Z\beta_k$ and $Z^2\beta_k$ are continuous.
In particular,
\begin{align}\label{eq:heis-second-phase-bound}
\|Z^2\beta_k(\cdot,\theta)\|_{L^\infty(m)}
\leq C_{S,U},
\quad |p|,|y|\leq r_0.
\end{align}

The phase formed with $f=\tau-m(\tau)$ equals that
formed with $\tau$, since a constant contributes zero
to every cocycle difference.
The application of Corollary \ref{cor:twowindow-rotate}
made above therefore gives
\begin{align}\label{eq:heis-phase-sublevel}
\int_{I_k}
m\{x:|Z\beta_k(x,\theta)-h(x)|\leq B^{-1/4}\}
\,\rd\theta
\leq C_{S,U}B^{-\eta}
\end{align}
for every measurable real function $h$,
uniformly in $k\ne0$ and in the sign of $y$.
Here $f,\nu_0$ and $Q=Z$ are determined by the
underlying system and the chosen pair $S,U$.

In Lemma \ref{lem:heis-kernel}, take $\nu=3/8$.
For sufficiently large $B$, we have
$2B^{-3/8}\leq B^{-1/4}$, so
\eqref{eq:heis-phase-sublevel} implies
\eqref{eq:heis-operator-sublevel}.
All hypotheses of that lemma have now been verified.
Since $a_0=\epsilon_0$ and
$(1-2\nu)/8=1/32$, it gives
\begin{align}\label{eq:heis-line-cancellation}
\|A_bB_b\|_{L^\infty(m)\to L^2(m)}
\leq C_{S,U,\rho_s,\rho_u,\rho}B^{-\rho},
\quad
0<\rho<\min\{\epsilon_0/4,\eta/8,1/32\}.
\end{align}
Fix one such $\rho$.
Contractivity gives the same estimate for the remaining
bounded values of $B$ after increasing the constant.

For the full horospherical averages, choose smooth
nonnegative compactly supported probability densities
$\kappa_u,\kappa_s$ on $N^u,N^s$, symmetric under
inversion and positive near the identity.
Let $K_u,K_s$ be their weighted averages:
\begin{align}
K_\sigma w
=\int_{N^\sigma}\kappa_\sigma(n)
\pi_{\sigma,ib}(n)w\,\rd n,
\quad \sigma\in\{s,u\}.
\end{align}
The dependence of $K_\sigma$ on $b$ is suppressed
in the notation.

Use the construction in \eqref{full}: on each group,
convolve the corresponding line probability measure
with $\kappa_\sigma$ and then with the same line measure.
The resulting densities $k_u,k_s$ are smooth,
nonnegative, symmetric under inversion, and have integral
one. They are also positive near the identity.
Choose the supports of $\kappa_u,\kappa_s$ sufficiently
small that, together with the line supports chosen above,
the resulting supports satisfy Lemma \ref{basic}.
Keep all these densities fixed independently of $b$.

The representation identities give
\begin{align}\label{eq:heis-full-factorization}
H_{u,ib}=A_bK_uA_b,\quad
H_{s,ib}=B_bK_sB_b,\quad
T_{ib}=A_bK_u(A_bB_b)K_sB_b.
\end{align}
Every factor is a contraction on $L^2(m)$ and on
$L^\infty(m)$.
Applying the right factors on $L^\infty(m)$,
then \eqref{eq:heis-line-cancellation},
and finally the left factors on $L^2(m)$ gives
\begin{align}\label{eq:heis-full-cancellation}
\|T_{ib}\|_{L^\infty(m)\to L^2(m)}
&\leq
\|A_bK_u\|_{L^2(m)\to L^2(m)}
\|A_bB_b\|_{L^\infty(m)\to L^2(m)}
\|K_sB_b\|_{L^\infty(m)\to L^\infty(m)}
\nonumber\\
&\leq C_{S,U,\rho_s,\rho_u,\rho}B^{-\rho}.
\end{align}
This verifies \eqref{eq:physical-high-frequency-assumption}
with $\epsilon=\rho$ and fixed averaging densities.
Proposition \ref{prop:physical-criterion} therefore gives
a polynomial bound for the centered resolvent on a fixed
pole-free strip.
Proposition \ref{prop:strip-inversion} converts this bound
into the asserted exponential correlation estimate.

Finally, return to the original time variable.
The original flow at time $t$ is the rescaled flow
at time $\lambda t$, so the positive exponential rate
is multiplied by $\lambda$.
The zero-variance and positive-variance cases together
prove the theorem.
All auxiliary directions and averaging densities have
been fixed for the given system, so the constants in
the resulting correlation estimate have exactly the
dependence stated in the theorem.
\end{proof}

\section{Reconstruction on a subgroup and the higher-rank cases}\label{sec:higher}

When the phase derivatives used to obtain cancellation vanish,
the signed leg integrals can instead define a real cocycle on a
split subgroup. Lemma \ref{lem:fc-fixed} identifies the almost-invariant
vectors that would prevent the required resolvent bound.
We exclude these vectors using a noncompact commuting direction
or a complementary simple factor, and combine the resulting cases
with the commuting-weight argument to complete the higher-rank
reduction.

The unweighted action of the subgroup has a spectral gap
\cite[discussion following Theorem 1.1]{BEG20}.
The reconstruction argument also controls representations twisted
by the cocycle, with estimates acting on functions on the full quotient $M$.

\subsection{Reconstruction for a real long-root cocycle}\label{sec:magnetic}

\begin{lemma}[Reconstruction using the two long-root lines]\label{lem:fc-fixed}
Let $G$ be a connected semisimple real Lie group with finite center
and no compact factors, $\Gamma<G$ an irreducible cocompact lattice,
$M=\Gamma\backslash G$, and $m$ Haar probability. Let $L<G$ be a
closed connected subgroup locally isomorphic to $\mathrm{SL}_2(\mathbb R)$,
and let $S,A,U$ span its Lie algebra with $[A,S]=\rho S$,
$[A,U]=-\rho U$ and $[S,U]$ a nonzero multiple of $A$, with
$\rho>0$. Put $a_t=\exp(tA)$ in this lemma, and let $X=A+J$ where
$K_J=\overline{\exp(\mathbb RJ)}$ is compact and centralizes $L$.
Let $\tau=c+f\in C^\infty(M,(0,\infty))$ be $K_J$-invariant, where
$c=m(\tau)$ and $m(f)=0$. 

Let $\widetilde L$ be the simply connected covering group
of $L$, acting on $M$ through the covering homomorphism
$\widetilde L\to L$.
For $\ell\in\widetilde L$, write $R_\ell$ for right
translation by its image in $L$.
Assume that $p:\widetilde L\times M\to\mathbb R$
is continuous, and write $p_\ell(x)=p(\ell,x)$.
Suppose that
\begin{align}
p_{\ell h}=p_\ell+R_\ell p_h,
\quad \ell,h\in\widetilde L.
\end{align}

Write $s_r=\exp(rS)$ and $u_r=\exp(rU)$.
We use the same notation for the unique lifts of
$s_r$, $u_r$, and $a_t=\exp(tA)$ to $\widetilde L$
that start at the identity.
Assume that
\begin{align}
p_{s_r}(x)=-b^s_{s_r}(x),\quad
p_{u_r}(x)=-b^u_{u_r}(x),
\quad x\in M,\quad r\in\mathbb R,
\end{align}
where the cocycles $b^s$ and $b^u$ are defined by
the canonical time-integral formulas using
$a_t=\exp(tA)$ and replacing $\tau$ by $f$.
Assume also that the derivatives
\begin{align}
\frac{\partial}{\partial r}p_{s_r}(x),
\quad
\frac{\partial}{\partial r}p_{u_r}(x)
\end{align}
exist and are continuous as functions of
$(x,r)\in M\times\mathbb R$.
For every fixed $R>0$, both derivatives are assumed
to be bounded uniformly over $x\in M$ and $|r|\leq R$.
Along the one-parameter subgroup generated by $A$,
assume that
\begin{align}
p_{a_t}(x)=\int_0^t f(xa_s)\,\rd s,
\quad x\in M,\quad t\in\mathbb R.
\end{align}

For $b\in\mathbb R$ and $\ell\in\widetilde L$, define
the operator $\pi_b(\ell)$ on $L^2(m)$ by
\begin{align}
\pi_b(\ell)v=e^{-ibp_\ell}R_\ell v,
\quad v\in L^2(m).
\end{align}
We call a nonzero vector $v\in L^2(m)$ a $J$-mode
of frequency $\eta\in\mathbb R$ if
\begin{align}
R_{\exp(tJ)}v=e^{i\eta t}v
\quad\text{in }L^2(m),\quad t\in\mathbb R.
\end{align}
If the fixed-strip resolvent estimate at large imaginary
frequencies, specified below, fails, then there exist
$b_j\to+\infty$, real frequencies $\eta_j$, and unit
vectors $v_j\in L^2(m)$, each a $J$-mode of frequency
$\eta_j$, satisfying 
\begin{align}\label{eq:fc-seq}
\eta_j-b_jc\to0,\quad
\sup_{\ell\in C}\|\pi_{b_j}(\ell)v_j-v_j\|_{L^2(m)}\to0
\quad(C\subset\widetilde L\text{ compact}),
\end{align}
where $\|v_j\|_{L^2(m)}=1$. 
More precisely, the estimate whose failure is assumed
asserts that there exist constants $r,q,d,b_0,C_{S,U,p}>0$ and
$k\geq0$ with the following property.
The resolvent $R(z)=(z-Y)^{-1}$, where $Y=X/\tau$,
is initially defined for $\Re z>0$.
It extends to a family of bounded operators from
$H^r(M)$ to $H^{-q}(M)$, holomorphic in operator norm on
\begin{align}
 |\Re z|<d,\quad |\Im z|>b_0,
\end{align}
and has norm at most $C_{S,U,p}(2+|\Im z|)^k$ throughout this region.

All these constants and Sobolev orders are independent of $z$.

Moreover, let $K<G$ be a compact subgroup that centralizes
$L$, contains $\exp(\mathbb RJ)$, and satisfies
$R_kf=f$ for every $k\in K$.
The vectors $v_j$ satisfying \eqref{eq:fc-seq} may also
be chosen so that each $v_j$ belongs to a single
isotypic component of the right $K$-action on $L^2(m)$.
The component may depend on $j$.
\end{lemma}

\begin{remark}
For the right $K$-action on $L^2(m)$, an isotypic
component is the closed linear span of all
finite-dimensional $K$-invariant subspaces on which
the action is equivalent to one fixed irreducible
unitary representation of $K$.
\end{remark}

\begin{proof}
We first show that failure of a uniform norm bound strictly
smaller than one for a product of three averages produces
\eqref{eq:fc-seq}. We then prove that such a norm bound,
when it holds, gives the fixed-strip resolvent estimate in
the statement. This order avoids imposing any Sobolev
regularity on the almost-invariant vectors.

Recall $u_r=\exp(rU)$ and $s_r=\exp(rS)$, with the
lifts specified in the statement. For $z\in\mathbb C$, define
\begin{align}\label{eq:subgroup-representations}
\Pi_z(\ell)&=e^{-zp_\ell}R_\ell,\quad \Pi_{ib}=\pi_b,\nonumber\\
E_z(t)&=e^{-z\Theta_t}R_{\exp(tX)},\quad
\Theta_t(x)=\int_0^t\tau(x\exp(sX))\,\rd s.
\end{align}
For each fixed $\ell$ or $t$, these are bounded operators
on $L^2(m)$. Since $p$ is continuous and $M$ is compact,
the operators $\Pi_z(\ell)$ are strongly continuous in
$\ell$; the operators $E_z(t)$ are strongly continuous in $t$.

The cocycle identity implies $p_e=0$ and gives
\begin{align}
\Pi_z(\ell)\Pi_z(h)
&=e^{-z(p_\ell+R_\ell p_h)}R_{\ell h}
=\Pi_z(\ell h).
\end{align}
The additive orbit-integral identity \eqref{eq:time-change}
similarly gives $E_z(t+s)=E_z(t)E_z(s)$.
Both are unitary representations when $z=ib$, because
their phases are real and right translations preserve $m$.

Fix smooth compactly supported probability densities
$k_u,k_s$ on $\mathbb R$, positive near zero,
each of the form $\vartheta*\check\vartheta$, where
$\check\vartheta(r)=\vartheta(-r)$ and $\vartheta$ is
a nonnegative smooth probability density.
Choose their supports sufficiently small that the group
products used below lie in one covering chart.
Define
\begin{align}
H_{u,z}v=\int_{\mathbb R}k_u(r)\Pi_z(u_r)v\,\rd r,\quad 
H_{s,z}v=\int_{\mathbb R}k_s(r)\Pi_z(s_r)v\,\rd r,
\quad T_z=H_{u,z}H_{s,z}.
\end{align}
Choose a smooth compactly supported probability density
$\psi$ of the same form on $\mathbb R$, positive near zero,
and set
\begin{align}\label{eq:subgroup-three-averages}
\mathcal A_bv=\int_{\mathbb R}\psi(t)E_{ib}(t)v\,\rd t,
\quad \mathcal B_b=T_{ib}\mathcal A_b.
\end{align}
These integrals are taken in $L^2(m)$ for each input $v$.
The three densities remain fixed throughout the proof.
Every integral here defines a bounded operator on $L^2(m)$.
At imaginary parameters each factor in $\mathcal B_b$
is a positive self-adjoint contraction, since an average
with density $\vartheta*\check\vartheta$ is of the form
$C^*C$ for a contraction $C$.

The formulas for $p_{s_r}$ and $p_{u_r}$ show that both
functions are $K_J$-invariant: $K_J$ commutes with
$s_r,u_r,a_t$ and preserves $f$.
The cocycle identity extends this invariance to products
of the two root subgroups. These subgroups generate
$\widetilde L$, as verified below, so every $p_\ell$ is
$K_J$-invariant.
Moreover, $[A,J]=0$ and the $K_J$-invariance of $f$ give
\begin{align}\label{eq:subgroup-evolution-factorization}
\Theta_t(x)=ct+p_{a_t}(x),\quad 
E_z(t)=e^{-zct}\Pi_z(a_t)R_{\exp(tJ)}.
\end{align}
Consequently, all three factors of $\mathcal B_b$
preserve the character spaces of the compact abelian
group $K_J$. These spaces form an orthogonal direct sum
equal to $L^2(m)$. On a character space whose restriction
to $\exp(\mathbb RJ)$ has frequency $\eta$, we have
\begin{align}\label{eq:subgroup-mode-evolution}
E_z(t)=e^{i\eta t-zct}\Pi_z(a_t),\quad 
E_{ib}(t)=e^{i(\eta-bc)t}\pi_b(a_t).
\end{align}

If the additional compact group $K$ in the statement is
specified, the same cocycle argument gives
$R_kp_\ell=p_\ell$ for every $k\in K$.
Thus $\Pi_z(\ell)$ commutes with every $R_k$ and hence
with the orthogonal projections onto the $K$-isotypic
components. Each such projection also commutes with
$R_{\exp(tJ)}$, because $\exp(tJ)\in K$.
Equation \eqref{eq:subgroup-evolution-factorization}
therefore shows that these projections commute with
$E_z(t)$ and with all three averages.
They also commute with the projections onto the $J$-modes.
The intersections of the $K$-isotypic components with
the $J$-modes consequently give an orthogonal decomposition
preserved by $\mathcal B_b$.

Suppose there are no $\delta_1>0$ and $b_*>0$ such that
$\|\mathcal B_b\|_{L^2(m)\to L^2(m)}\leq1-\delta_1$
for all $|b|\geq b_*$.
Since $\mathcal B_b$ is a contraction, we can choose
$|b_j|\to\infty$ and unit vectors $v_j$ such that
$\|\mathcal B_{b_j}v_j\|_{L^2(m)}\to1$.
The norm of an operator preserving an orthogonal direct
sum is the supremum of its norms on the summands.
For each $j$, choose a summand whose restricted operator
norm is within $1/j$ of this supremum, and then a unit
vector whose image norm is within $1/j$ of that restricted
norm. This gives $v_j$ in a $J$-mode of frequency
$\eta_j$, and, when $K$ is specified, in a single
$K$-isotypic component, while preserving the preceding limit.
Complex conjugation changes $(b_j,\eta_j,v_j)$ to
$(-b_j,-\eta_j,\overline{v_j})$ and changes a $K$-isotypic
component to its conjugate component.
We may therefore assume $b_j\to+\infty$.

For a positive contraction $B_0$ on $L^2(m)$,
the spectral theorem gives
\begin{align}\label{eq:subgroup-positive-defect}
\|(I-B_0)v\|_{L^2(m)}^2
\leq\|v\|_{L^2(m)}^2-\|B_0v\|_{L^2(m)}^2,
\end{align}
since $(1-t)^2\leq1-t^2$ for $0\leq t\leq1$.
For each $j$, write
$B_{1,j}=H_{u,ib_j}$, $B_{2,j}=H_{s,ib_j}$ and
$B_{3,j}=\mathcal A_{b_j}$.
The identity
\begin{align}
1-\|B_{1,j}B_{2,j}B_{3,j}v_j\|_{L^2(m)}^2
=1&-\|B_{3,j}v_j\|_{L^2(m)}^2
+\|B_{3,j}v_j\|_{L^2(m)}^2
-\|B_{2,j}B_{3,j}v_j\|_{L^2(m)}^2\nonumber\\
&+\|B_{2,j}B_{3,j}v_j\|_{L^2(m)}^2
-\|B_{1,j}B_{2,j}B_{3,j}v_j\|_{L^2(m)}^2
\end{align}
is a sum of three nonnegative terms tending to zero.
Applying \eqref{eq:subgroup-positive-defect} to each
term gives
\begin{align}
\|(I-B_{3,j})v_j\|_{L^2(m)}&\to0,\nonumber\\
\|(I-B_{2,j})B_{3,j}v_j\|_{L^2(m)}&\to0,\nonumber\\
\|(I-B_{1,j})B_{2,j}B_{3,j}v_j\|_{L^2(m)}&\to0.
\end{align}
The first two limits imply that 
$B_{2,j}B_{3,j}v_j-v_j\to0$ in $L^2(m)$.
Applying $\|I-B_{i,j}\|_{L^2(m)\to L^2(m)}\leq2$, we obtain
\begin{align}
\|(I-B_{2,j})v_j\|_{L^2(m)}
&\leq2\|v_j-B_{3,j}v_j\|_{L^2(m)}
+\|(I-B_{2,j})B_{3,j}v_j\|_{L^2(m)}\to0,\nonumber\\
\|(I-B_{1,j})v_j\|_{L^2(m)}
&\leq2\|v_j-B_{2,j}B_{3,j}v_j\|_{L^2(m)}
+\|(I-B_{1,j})B_{2,j}B_{3,j}v_j\|_{L^2(m)}\to0.
\end{align}
Thus, each of the three averages maps $v_j$ to a vector
whose $L^2(m)$ distance from $v_j$ tends to zero.

For the unstable average, expansion of the square gives
\begin{align}\label{eq:fc-displacement}
\int_{\R}k_u(r)\|\pi_{b_j}(u_r)v_j-v_j\|_{L^2(m)}^2\,\rd r
&=2\|v_j\|_{L^2(m)}^2
-2\Re\langle v_j,H_{u,ib_j}v_j\rangle_m\to0.
\end{align}
Put $q_j(r)=\|\pi_{b_j}(u_r)v_j-v_j\|_{L^2(m)}$.
Unitarity and the representation law imply
$q_j(r)\leq q_j(r-t)+q_j(t)$.
Since $k_u$ is bounded below on some $I=[-a,a]$,
\eqref{eq:fc-displacement} gives $\int_Iq_j(t)^2\,\rd t\to0$.
For $|r|\leq a$, the intersection $I\cap(r-I)$ has
length at least $a$. Hence
\begin{align}\label{eq:subgroup-line-uniform}
a q_j(r)^2
\leq2\int_{I\cap(r-I)}(q_j(r-t)^2+q_j(t)^2)\,\rd t
\leq4\int_Iq_j(t)^2\,\rd t\to0.
\end{align}
This convergence is uniform for $|r|\leq a$.
For $|r|\leq R$, choose an integer $n\geq R/a$ and
use $q_j(r)\leq n q_j(r/n)$.
The stable line satisfies the identical argument.

We now pass from the two root subgroups to compact
subsets of $\widetilde L$.
Write $[S,U]=(2\gamma/\rho)A$, where $\gamma\ne0$.
In a matrix realization of these relations, $S$ and $U$
correspond to the upper and lower elementary nilpotent
matrices, with lower entry $\gamma$ for $U$.
The corresponding product in $\mathrm{SL}_2(\mathbb R)$ is
\begin{align}\label{eq:subgroup-word-map}
s_vu_ts_w
=\begin{pmatrix}1+\gamma vt&v+w+\gamma vtw\\
\gamma t&1+\gamma tw\end{pmatrix}.
\end{align}
When $t\ne0$, the entries recover the parameters by
$t=g_{21}/\gamma$, $v=(g_{11}-1)/g_{21}$ and
$w=(g_{22}-1)/g_{21}$.
The map $(v,t,w)\mapsto s_vu_ts_w$ therefore has
invertible differential at such points.
This local statement also holds in $\widetilde L$,
because the covering maps are local diffeomorphisms.
Choose a small parameter box around one such point.
Its image contains a neighborhood of the corresponding
word. Multiplying this neighborhood by the inverse of
that word gives a neighborhood of the identity consisting
of products of a fixed number of root elements, with
parameters in fixed compact intervals.
Choose a symmetric identity neighborhood inside it.
Its powers cover the connected group $\widetilde L$,
and each compact subset lies in one of these powers.
This also proves that the two root subgroups generate
$\widetilde L$.
Finally, unitarity and the representation law give
\begin{align}\label{eq:subgroup-word-defect}
\|\pi_b(\ell_1\cdots\ell_n)v-v\|_{L^2(m)}
\leq\sum_{i=1}^n\|\pi_b(\ell_i)v-v\|_{L^2(m)}.
\end{align}
Applying this inequality to the bounded-length products
just described, and using the uniform convergence on
compact root-parameter intervals, proves the second
limit in \eqref{eq:fc-seq}.

Define $\widehat\psi(s)=\int_\R\psi(t)e^{-ist}\,\rd t$.
On the mode containing $v_j$, \eqref{eq:subgroup-mode-evolution}
and compact-uniform almost invariance give
\begin{align}\label{eq:subgroup-detuning}
\|\mathcal A_{b_j}v_j
-\widehat\psi(b_jc-\eta_j)v_j\|_{L^2(m)}
\leq\sup_{t\in\operatorname{supp}\psi}
\|\pi_{b_j}(a_t)v_j-v_j\|_{L^2(m)}\to0.
\end{align}
Since $\mathcal A_{b_j}v_j-v_j\to0$, we have
$\widehat\psi(b_jc-\eta_j)\to1$.
The probability density $\psi$ is positive on an interval,
so $|\widehat\psi(s)|<1$ for $s\ne0$; equality in the
triangle inequality would otherwise make $e^{-ist}$
constant on that interval.
Moreover $\widehat\psi(s)\to0$ as $|s|\to\infty$.
Continuity now implies $b_jc-\eta_j\to0$, completing
the derivation of \eqref{eq:fc-seq} from failure of the norm gap.

We next prove that a uniform bound
$\|\mathcal B_b\|_{L^2(m)\to L^2(m)}\leq1-\delta_1$
at large $|b|$ gives the required resolvent estimate.
The reconstruction time will be fixed independently of $b$.
For fixed $b\in\mathbb R$, let $D_b$ be the skew-adjoint
generator of the strongly continuous unitary group
$r\mapsto\pi_b(u_r)$, and put
\begin{align}\label{eq:subgroup-graph-spaces}
\mathcal D_b=\Dom(D_b),\quad
\|v\|_{\mathcal D_b}^2=\|v\|_{L^2(m)}^2+\|D_bv\|_{L^2(m)}^2,\quad 
S_b=[L^2(m),\mathcal D_b]_q.
\end{align}

Here $0<q<1$ will be fixed below, independently of $b$.
Let $V_b$ be the space of continuous conjugate-linear
functionals on $S_b$, using the $L^2(m)$ pairing to
identify $u\in L^2(m)$ with $v\mapsto\langle v,u\rangle_m$.
The graph norm in \eqref{eq:subgroup-graph-spaces} gives
continuous dense inclusions
\begin{align}
S_b\hookrightarrow L^2(m)\hookrightarrow V_b
\end{align}
with inclusion norms at most one.
We will prove, for $|z-ib|\leq d_0\leq1$ and $D\geq0$,
\begin{align}\label{eq:fc-mag}
\|T_z\|_{V_b\to L^2(m)}
&\leq C_{q,S,U,p,k_s,k_u},\nonumber\\
\|J_z(D)\|_{V_b\to V_b}
&\leq C_{q,U,p,k_u}e^{(\tau_{\max}d_0-q\rho)D},
\quad J_z(D)=E_z(D)(I-H_{u,z}).
\end{align}
For the first estimate, put $z'=-\bar z$.
The cocycle identity and Haar invariance give
$\Pi_z(\ell)^*=\Pi_{z'}(\ell^{-1})$.
Since the line densities are symmetric,
\begin{align}
T_z^*=H_{s,z'}H_{u,z'}=\Pi_{z'}(\nu),
\end{align}
where $\nu$ is the convolution of the stable and unstable
line probability measures, in that order.
We estimate differences of this average in the $U$ direction
by comparing with convolution on the covering group.

Let $R^{\rm reg}$ be right translation on
$L^2(\widetilde L,\rd\ell)$, where $\rd\ell$ is Haar
measure. For every finite measure $\sigma$ supported in
a fixed compact set $K_0\subset\widetilde L$,
\begin{align}\label{eq:subgroup-regular-comparison}
\|\Pi_{z'}(\sigma)\|_{L^2(m)\to L^2(m)}
\leq C_{p,K_0}
\|R^{\rm reg}(\sigma)\|_{L^2(\widetilde L,\rd\ell)
\to L^2(\widetilde L,\rd\ell)}.
\end{align}
To see this, fix a relatively compact open set $\Omega$
of positive Haar measure and a smooth compactly supported
$\chi$ equal to one on $\Omega K_0$.
For $v\in L^2(m)$, apply regular convolution to the
$L^2(m)$-valued function
$F_v(g)=\chi(g)\Pi_{z'}(g)v$.
For $g\in\Omega$, the representation law gives
\begin{align}
\int F_v(g\ell)\,\rd\sigma(\ell)
=\Pi_{z'}(g)\Pi_{z'}(\sigma)v.
\end{align}
Both $\Pi_{z'}(g)$ and its inverse are uniformly bounded
on fixed compact sets when $|\Re z'|\leq1$, because
$p_g$ is bounded on those sets.
The input norm is consequently at most
$C_{p,K_0}\|v\|_{L^2(m)}$, whereas the output norm
restricted to $\Omega$ is at least
$C_{p,K_0}^{-1}\|\Pi_{z'}(\sigma)v\|_{L^2(m)}$.
Regular convolution has the same norm on this
Hilbert-space-valued $L^2$ space as on the scalar space,
as follows by expanding in an orthonormal basis.
This proves \eqref{eq:subgroup-regular-comparison}.
The auxiliary sets and cutoff are fixed once $K_0$ is fixed.

Apply the comparison to
$\sigma_r=(\delta_{u_r}-\delta_e)*\nu$.
For a measure $\sigma$, let $\check\sigma$ denote its
image under inversion with complex conjugation.
Since $\widetilde L$ is unimodular,
$R^{\rm reg}(\sigma)^*=R^{\rm reg}(\check\sigma)$.
Writing $\kappa=\nu*\check\nu$, we obtain
\begin{align}
\|R^{\rm reg}(\sigma_r)\|^2
\leq\|\sigma_r*\check\sigma_r\|_{\rm TV}
&=\|(\delta_{u_r}-\delta_e)*\kappa*
(\delta_{u_{-r}}-\delta_e)\|_{\rm TV}\nonumber\\
&\leq2\|(\delta_{u_r}-\delta_e)*\kappa\|_{\rm TV}.
\label{eq:subgroup-tv-reduction}
\end{align}
Here $\|\cdot\|_{\rm TV}$ is the total mass of the
absolute value of a finite measure.
The operator norm in the first line is on
$L^2(\widetilde L,\rd\ell)$.

If $\mu_s,\mu_u$ denote the two line probability measures,
then $\nu=\mu_s*\mu_u$ and, by their symmetry,
$\kappa=\mu_s*\mu_u*\mu_u*\mu_s$.
Consequently, $\kappa$ is the image of the smooth density
\begin{align}
k_s(v)(k_u*k_u)(t)k_s(w)\,\rd v\,\rd t\,\rd w
\end{align}
under the map $(v,t,w)\mapsto s_vu_ts_w$.
Use the coordinates in \eqref{eq:subgroup-word-map}.
Away from $t=0$, the inverse formulas show that the
inverse map and its derivatives have polynomial bounds
in $1/|t|$ on the fixed compact parameter box.
The same is true of the reciprocal Jacobian relative
to Haar measure and of its derivatives.

Choose a smooth cutoff in $t$ which vanishes for
$|t|\leq\delta$ and equals one for $|t|\geq2\delta$.
The removed measure has total variation at most
$C_{S,U,k_s,k_u}\delta$.
The retained measure has a smooth compactly supported
Haar density. By the inverse formulas and the chain rule,
its derivative under left translation by $u_r$ has
$L^1(\widetilde L,\rd\ell)$ norm at most
$C_{S,U,k_s,k_u}\delta^{-N}$, for a fixed integer $N\geq1$.
The constants are independent of $\delta$.
Integrating this derivative along the translation and
adding the removed measure gives
\begin{align}
\|(\delta_{u_r}-\delta_e)*\kappa\|_{\rm TV}
\leq C_{S,U,k_s,k_u}(\delta+|r|\delta^{-N}),\quad 
\|R^{\rm reg}(\sigma_r)\|^2
\leq C_{S,U,k_s,k_u}(\delta+|r|\delta^{-N}),
\end{align}
where the second inequality uses
\eqref{eq:subgroup-tv-reduction}.
The small-support choice ensures that the calculation
takes place in one chart of $\widetilde L$.

Taking $\delta=|r|^{1/(N+1)}$ yields an exponent
$\epsilon=1/(2N+2)>0$ with
\begin{align}\label{eq:subgroup-line-smoothing}
\|(\Pi_{z'}(u_r)-I)T_z^*\|_{L^2(m)\to L^2(m)}
\leq C_{S,U,p,k_s,k_u}|r|^\epsilon
\end{align}
for small $|r|$, uniformly in $b$.

The assumed line derivative gives
$\|p_{u_r}\|_{L^\infty(m)}\leq C_{U,p}|r|$.
Since $|z'-ib|=|z-ib|\leq1$, it follows that
\begin{align}
\|\pi_b(u_r)-\Pi_{z'}(u_r)\|_{L^2(m)\to L^2(m)}
\leq C_{U,p}|r|.
\end{align}
Combining this with \eqref{eq:subgroup-line-smoothing}
and the uniform $L^2(m)$ bound for $T_z^*$ gives the
same estimate with $\pi_b(u_r)-I$ in place of
$\Pi_{z'}(u_r)-I$.
By enlarging the constant and using the uniform
$L^2(m)$ bound for the remaining values of $r$, this
estimate holds for all $|r|\leq1$.
Let $\nu_v^b$ be the scalar spectral measure of the
self-adjoint operator $-iD_b$ associated with
$v\in L^2(m)$. The spectral theorem gives
\begin{align}
\|\pi_b(u_r)v-v\|_{L^2(m)}^2
=\int_{\mathbb R}|e^{ir\xi}-1|^2\,\rd\nu_v^b(\xi),\quad 
\|v\|_{S_b}^2=\int_{\mathbb R}(1+\xi^2)^q\,\rd\nu_v^b(\xi),
\end{align}
where finiteness of the second integral characterizes
membership in $S_b$.
For $0<q<1$, the change of variable $s=r|\xi|$ gives
\begin{align}
\int_{|r|\leq1}|e^{ir\xi}-1|^2|r|^{-1-2q}\,\rd r
\asymp_q |\xi|^{2q},\quad |\xi|\geq1.
\end{align}

For $0<q<\min\{1,\epsilon\}$, integration of the squared
displacement estimate against $|r|^{-1-2q}\,\rd r$
is finite. The bounded part of the spectral measure is
controlled by the $L^2(m)$ norm. Hence
\begin{align}\label{eq:subgroup-adjoint-smoothing}
\|T_z^*v\|_{S_b}
\leq C_{q,S,U,p,k_s,k_u}\|v\|_{L^2(m)}.
\end{align}
Duality gives the first estimate in \eqref{eq:fc-mag}.
We fix such a $q$ from now on.

For the second estimate, again set $z'=-\bar z$.
Define the bounded real function
\begin{align}
\dot p_U(x)=\left.\frac{\rd}{\rd r}\right|_{r=0}p_{u_r}(x).
\end{align}
The derivative assumption in the statement and compactness
of $M$ imply
\begin{align}
\frac{p_{u_r}}r\to\dot p_U
\quad\text{in }L^\infty(m)\quad\text{as }r\to0.
\end{align}
Taking difference quotients in
$\Pi_{z'}(u_r)v=e^{-z'p_{u_r}}R_{u_r}v$ shows that
its generator $D_{z'}$ has the same domain as the
generator $U$ of unweighted translation, and
\begin{align}\label{eq:subgroup-generator-comparison}
D_{z'}=U-z'\dot p_U=D_b-(z'-ib)\dot p_U.
\end{align}
The difference is a bounded multiplication operator,
of norm at most $C_{U,p}d_0$.
Thus $D_{z'}$ and $D_b$ have the same domain and
uniformly equivalent graph norms for $d_0\leq1$.

Integration along the root line gives
\begin{align}
(I-H_{u,z'})v
=-\int k_u(r)\int_0^r\Pi_{z'}(u_s)D_{z'}v
\,\rd s\,\rd r.
\end{align}
Also $D_{z'}$ commutes with its line average on its
domain. These two observations imply
\begin{align}\label{eq:subgroup-average-graph}
\|(I-H_{u,z'})v\|_{\Dom(D_{z'})}
\leq C_{U,p,k_u}\|D_{z'}v\|_{L^2(m)},
\end{align}
where the domain carries its graph norm.
Equation \eqref{eq:subgroup-evolution-factorization},
the representation law for $\Pi_{z'}$, and the
$K_J$-invariance of $p$ imply
\begin{align}\label{eq:subgroup-covariance}
\Pi_{z'}(u_r)E_{z'}(-D)
=E_{z'}(-D)\Pi_{z'}(a_Du_ra_{-D})\quad 
=E_{z'}(-D)\Pi_{z'}(u_{e^{-\rho D}r}).
\end{align}
Here $a_Du_ra_{-D}=u_{e^{-\rho D}r}$ follows from
$[A,U]=-\rho U$.
Difference quotients at $r=0$ show that $E_{z'}(-D)$
preserves $\Dom(D_{z'})$ and give the second identity below.
The first follows by taking adjoints, using
$E_z(D)^*=E_{z'}(-D)$ and symmetry of $k_u$:
\begin{align}\label{eq:subgroup-generator-covariance}
J_z(D)^*=(I-H_{u,z'})E_{z'}(-D),\quad 
D_{z'}E_{z'}(-D)=e^{-\rho D}E_{z'}(-D)D_{z'}.
\end{align}

Using \eqref{eq:subgroup-average-graph} and
$\|E_{z'}(-D)\|_{L^2(m)\to L^2(m)}
\leq e^{d_0\tau_{\max}D}$, we get
\begin{align}
\|J_z(D)^*v\|_{\mathcal D_b}
\leq C_{U,p,k_u}e^{(d_0\tau_{\max}-\rho)D}
\|v\|_{\mathcal D_b}.
\end{align}
Its $L^2(m)$ operator norm is at most
$C_{p,k_u}e^{d_0\tau_{\max}D}$.
Complex interpolation yields the bound
$C_{q,U,p,k_u}e^{(d_0\tau_{\max}-q\rho)D}$ on $S_b$;
duality proves the second estimate in \eqref{eq:fc-mag}.

To compare with ordinary Sobolev spaces, let $B=2+|b|$.
Equation \eqref{eq:subgroup-generator-comparison} gives
\begin{align}
\|v\|_{\mathcal D_b}
\leq C_{U,p}B\|v\|_{H^1(M)}.
\end{align}
Interpolating with the identity on $L^2(m)$ and taking
duals yields
\begin{align}\label{eq:subgroup-sobolev-comparison}
\|v\|_{S_b}\leq C_{q,U,p}B^q\|v\|_{H^q(M)},\quad
\|u\|_{H^{-q}(M)}\leq C_{q,U,p}B^q\|u\|_{V_b}.
\end{align}
For fixed center $b$, the spaces $S_b,V_b$ remain fixed
while $z$ varies. On $L^2(m)$ the defining finite
integrals are holomorphic in $z$ in operator norm.
The locally uniform bounds in \eqref{eq:fc-mag} and
density of $L^2(m)$ in $V_b$ extend this holomorphy to
$T_z:V_b\to L^2(m)$ and $J_z(D):V_b\to V_b$.
Explicitly, approximate an input in $V_b$ by $L^2(m)$
inputs; the bounds give locally uniform convergence of
the resulting vector-valued holomorphic functions.
The Cauchy integral formula and local operator bounds
then give holomorphy in operator norm.
We now reconstruct the resolvent from a norm gap for
\eqref{eq:subgroup-three-averages}.
Initially let $\Re z>0$, set $R(z)=(z-X/\tau)^{-1}$,
and take $h\in H^1(M)$.
Put $u=R(z)h$ and $w=H_{u,z}u$.
For every $D>0$, define
\begin{align}\label{eq:subgroup-finite-source}
F_D(z)h=\int_0^D E_z(t)(\tau h)\,\rd t,
\quad e_s(z)h=(I-H_{s,z})R(z)h.
\end{align}
The finite-time identity \eqref{eq:finite-time-resolvent}
gives $u=F_D(z)h+E_z(D)u$.
Substituting $u=(I-H_{u,z})u+w$ in the last term and
using the definition of $J_z(D)$ gives
$(I-J_z(D))u=F_D(z)h+E_z(D)w$.
On the other hand,
$w=H_{u,z}H_{s,z}u+H_{u,z}(I-H_{s,z})u$.
Consequently, whenever $\|J_z(D)\|_{V_b\to V_b}<1$,
\begin{align}\label{eq:fc-reconstruction}
u&=(I-J_z(D))^{-1}(F_D(z)h+E_z(D)w)
\quad\text{in }V_b,\nonumber\\
w&=T_zu+H_{u,z}e_s(z)h
\quad\text{in }L^2(m).
\end{align}
The unknown $w$ is independent of the chosen time $D$.
Substitution of the first identity into the second yields
\begin{align}\label{eq:subgroup-equation-for-w}
(I-L_z(D))w&=A_z(D)h,\nonumber\\
L_z(D)&=T_z(I-J_z(D))^{-1}E_z(D),\nonumber\\
A_z(D)&=T_z(I-J_z(D))^{-1}F_D(z)+H_{u,z}e_s(z).
\end{align}
These are the identities \eqref{rec1}--\eqref{rec2}
for the present root-line averages.

We also need the continuation of $e_s(z)$.
Using \eqref{loc:eq:ana-physical-resolvent} and moving
the stable average through $E_z(t)$ gives, initially
for $\Re z>0$,
\begin{align}\label{eq:subgroup-stable-defect}
e_s(z)h
=\int_0^\infty E_z(t)
\bigl(I-E_z(-t)H_{s,z}E_z(t)\bigr)(\tau h)\,\rd t.
\end{align}
The stable version of \eqref{eq:subgroup-covariance}
gives the explicit formula
\begin{align}
E_z(-t)H_{s,z}E_z(t)
=\int_{\mathbb R}k_s(r)\Pi_z(s_{e^{-\rho t}r})\,\rd r.
\end{align}
Thus its root parameters are bounded by a fixed
constant times $e^{-\rho t}$ for $t\geq0$.

For $|r|$ small, the translation estimate and
$\|p_{s_r}\|_{L^\infty(m)}\leq C_{S,p}|r|$ give
\begin{align}
\|(I-\Pi_z(s_r))v\|_{L^2(m)}
\leq C_{S,p}(1+|z|)|r|\|v\|_{H^1(M)},
\quad |\Re z|\leq1.
\end{align}
Thus the integrand in \eqref{eq:subgroup-stable-defect}
has norm at most
$C_{S,p,k_s}(1+|z|)e^{-(\rho-\tau_{\max}|\Re z|)t}
\|h\|_{H^1(M)}$.
For every fixed
$0<d_s<\min\{1,\rho/\tau_{\max}\}$, this is an
integrable bound, locally uniform in $z$, on
$|\Re z|\leq d_s$. Hence $e_s(z):H^1(M)\to L^2(m)$
is holomorphic on the open strip and satisfies
\begin{align}
\|e_s(z)\|_{H^1(M)\to L^2(m)}
\leq C_{S,p,k_s,d_s}(1+|\Im z|),
\quad |\Re z|\leq d_s.
\end{align}
The finite-time operators $F_D(z)$ are also holomorphic
in operator norm, and
\begin{align}
\|F_D(z)\|_{L^2(m)\to L^2(m)}
\leq\tau_{\max}\int_0^D e^{\tau_{\max}|\Re z|t}\,\rd t
\leq\tau_{\max}D e^{\tau_{\max}|\Re z|D}.
\end{align}
Suppose now that, for some $\delta_1>0$ and all
sufficiently large $|b|$,
\begin{align}\label{eq:subgroup-combined-gap}
\|\mathcal B_b\|_{L^2(m)\to L^2(m)}\leq1-\delta_1.
\end{align}
Set $d_0=\min\{1/2,q\rho/(4\tau_{\max})\}$.
Then $2\tau_{\max}d_0<q\rho$ and $d_0<1$.
Let $T_\psi$ bound $|t|$ on $\operatorname{supp}\psi$.
Choose $D>T_\psi+1$ large, but independent of $b$.
For $D'\in D+\operatorname{supp}\psi$, \eqref{eq:fc-mag}
first makes $\|J_z(D')\|_{V_b\to V_b}<1/2$ and then gives
\begin{align}
&\|L_z(D')-T_zE_z(D')\|_{L^2(m)\to L^2(m)}\nonumber\\
\leq &\|T_z\|_{V_b\to L^2(m)}
\|(I-J_z(D'))^{-1}\|_{V_b\to V_b}
\|J_z(D')\|_{V_b\to V_b}\|E_z(D')\|_{L^2(m)\to V_b}\nonumber\\
\leq & C_{q,S,U,p,k_s,k_u}
e^{(2\tau_{\max}d_0-q\rho)D'}
<\delta_1/4.\label{eq:subgroup-replacement-error}
\end{align}
We used $L^2(m)\hookrightarrow V_b$ with norm at most
one and the bound $e^{d_0\tau_{\max}D'}$ for $E_z(D')$.
The strict negative exponent permits the required
choice of $D$ uniformly in $b$.

At $z=ib$, the group law and unitarity give
\begin{align}\label{eq:subgroup-shifted-time-gap}
\int\psi(D'-D)T_{ib}E_{ib}(D')\,\rd D'
=\mathcal B_bE_{ib}(D).
\end{align}
Its norm is therefore at most $1-\delta_1$.
On the fixed compact time interval and fixed root
supports, differentiating the exponential weights in
$z$ introduces only bounded real cocycles and bounded
orbit integrals. Hence
\begin{align}
\sup_{D'\in D+\operatorname{supp}\psi}
\|T_zE_z(D')-T_{ib}E_{ib}(D')\|_{L^2(m)\to L^2(m)}
\leq C_{D,S,U,p,k_s,k_u,\psi}|z-ib|.
\end{align}
Choose $0<d\leq d_0$ so that this is less than
$\delta_1/4$ whenever $|z-ib|<d$.
This choice is also independent of $b$. 
Average \eqref{eq:subgroup-equation-for-w} against
$\psi(D'-D)\,\rd D'$ and define
\begin{align}\label{eq:subgroup-averaged-reconstruction}
\mathcal L_b(z):=\int\psi(D'-D)L_z(D')\,\rd D',\quad
\mathcal F_b(z):=\int\psi(D'-D)A_z(D')\,\rd D'.
\end{align}
By \eqref{eq:subgroup-replacement-error} and
\eqref{eq:subgroup-shifted-time-gap},
$\|\mathcal L_b(z)\|_{L^2(m)\to L^2(m)}\leq1-\delta_1/2$.
Thus, we obtain 
\begin{align}
w=(I-\mathcal L_b(z))^{-1}\mathcal F_b(z)h,\quad
\|(I-\mathcal L_b(z))^{-1}\|_{L^2(m)\to L^2(m)}
\leq2/\delta_1.
\end{align}
For each fixed input, the integrals in
\eqref{eq:subgroup-averaged-reconstruction} are taken
in $L^2(m)$. Strong continuity in $D'$ and the uniform
operator bounds on the compact integration interval
justify these integrals. The same bounds and the
Cauchy integral formula show that they are holomorphic
in $z$ in operator norm.
The Neumann series makes $(I-\mathcal L_b(z))^{-1}$
holomorphic as well.
For $h\in H^1(M)$, define
\begin{align}\label{eq:subgroup-continued-resolvent}
w_b(z,h)=(I-\mathcal L_b(z))^{-1}\mathcal F_b(z)h,\quad 
\mathcal R_b(z)h=(I-J_z(D))^{-1}
\bigl(F_D(z)h+E_z(D)w_b(z,h)\bigr).
\end{align}
The stable-defect estimate and the finite-time bounds
give, with $B=2+|b|$,
\begin{align}
\|w_b(z,h)\|_{L^2(m)}
&\leq C_{q,S,U,p,k_s,k_u,\psi,D,d,\delta_1}
B\|h\|_{H^1(M)},\nonumber\\
\|\mathcal R_b(z)h\|_{V_b}
&\leq C_{q,S,U,p,k_s,k_u,\psi,D,d,\delta_1}
B\|h\|_{H^1(M)}.
\end{align}
Combining this with \eqref{eq:subgroup-sobolev-comparison}, we obtain
\begin{align}\label{eq:subgroup-disk-resolvent-bound}
\|\mathcal R_b(z)\|_{H^1(M)\to H^{-q}(M)}
\leq C_{q,S,U,p,k_s,k_u,\psi,D,d,\delta_1}B^{1+q},
\quad |z-ib|<d.
\end{align}
This family is holomorphic in the indicated operator norm.

On the part of the disk with $\Re z>0$, the identities
were derived from $u=R(z)h$, and the inverse for $w$ is
unique. The constructed family therefore agrees with
$R(z)$ on that open set.
Two intersecting disks centered on the imaginary axis
have a connected intersection containing points with
$\Re z>0$. The corresponding families $\mathcal R_b$
agree with $R(z)$ on that open part of the intersection,
so the identity theorem makes them agree throughout
the intersection as operators $H^1(M)\to H^{-q}(M)$.
They therefore define one holomorphic continuation on
the union of the disks with sufficiently large $|b|$.
For some $b_0>0$, this union contains
\begin{align}
\{z\in\mathbb C:|\Re z|<d,\ |\Im z|>b_0\}.
\end{align}
At any point of this region, choose the disk centered
at $ib$ with $b=\Im z$.
Then \eqref{eq:subgroup-disk-resolvent-bound} gives
\begin{align}
\|R(z)\|_{H^1(M)\to H^{-q}(M)}
\leq C_{S,U,p}(2+|\Im z|)^{1+q}.
\end{align}
Here $q,k_s,k_u,\psi,D,d,\delta_1$ have all been fixed
for the given system and the data $S,U,p$.
Thus their dependence is included in $C_{S,U,p}$.
This is the estimate in the statement, with Sobolev
order $r=1$ and polynomial exponent $k=1+q$.

We have proved that a uniform norm gap implies the
required resolvent bound. If that resolvent bound fails,
the gap cannot hold, and the first part of the proof
produces the sequence \eqref{eq:fc-seq}.
This completes the proof.
\end{proof}

\subsection{A split root subgroup with a noncompact commuting direction}
\label{sec:split-product}
\begin{theorem}[A commuting noncompact direction]\label{thm:split-product}
Let $G$ be a connected semisimple group without compact factors and let $M=\Gamma\backslash G$ be
compact with $\Gamma$ irreducible. Work in the finite-center model. Let $L<G$ be a closed connected
long-root subgroup locally isomorphic to $\mathrm{PSL}_2(\mathbb R)$, and let $X$ be a nonzero split
generator of $L$. Assume there exists a split element $Q$ centralizing $L$ such that $\exp(rQ)$
escapes compact sets as $|r|\to\infty$ and, for a fixed left-invariant Riemannian group distance,
$$
d_G(e,\exp(rQ)\exp(tX))\geq c_Q|t|-C_Q
$$ for all real $r,t$,
with $c_Q,C_Q>0$.
For every strictly positive smooth real $\tau$ on $M$, with $m$ Haar probability, there exist an integer $r\ge1$
and constants $C_Q,\gamma_Q>0$ such that the correlations of $X/\tau$ with respect to $\tau
m/m(\tau)$ satisfy
\eqref{mix} for every $f,g\in H^r(M)$ and $t\in\mathbb R$. These constants may depend on $G,\Gamma,X,Q,\tau$ and the chosen norms.
\end{theorem}

The proof distinguishes two cases according to whether
a distributional derivative vanishes.
In the nonvanishing case,
Proposition \ref{prop:twowindow-small} gives a sublevel
estimate, and Lemma \ref{lem:heis-kernel} converts it
into decay of the weighted averages.
In the vanishing case, we construct a real cocycle
on the simply connected cover of $L$ and apply
Lemma \ref{lem:fc-fixed}.
The distributional limits needed in this construction
are justified by matrix-coefficient estimates and
the dominated convergence theorem.

\begin{proof}
The assumptions include a pure split generator in one
real-rank-one simple factor when there is another simple factor. 
One can take the long-root subgroup in the first
factor and a nonzero split $Q$ in the other factor.
The projection to the first factor gives the required
distance bound independently of $r$.
After conjugation in $L$ and a positive rescaling of time,
we may work in standard coordinates with
$X=A=\operatorname{diag}(1/2,-1/2)$,
$S=E_{12}$ and $U=E_{21}$.
Thus $[A,S]=S$, $[A,U]=-U$ and $[S,U]=2A$. 
It suffices to prove the estimate for this normalized
generator, since replacing time by a fixed positive
multiple preserves exponential decay.
Write $a_t=\exp(tA)$, $s_y=\exp(yS)$ and $u_p=\exp(pU)$.
All local multiplication identities lift to the simply
connected cover of $L$ by continuity from the identity.

Put $c=m(\tau)$, $f=\tau-c$, and use
\eqref{eq:correlation-distribution} to define
$D_f=\int_\R R_{a_t}f\,\rd t$.
The estimates \eqref{coeff} and
\eqref{eq:homogeneous-escape} give absolute convergence
after pairing with smooth tests.
Translation of the integral gives $R_{a_t}D_f=D_f$
and hence $AD_f=0$.
Since $Q$ commutes with $A$, moving $Q$ to the smooth
test function gives
\begin{align}\label{eq:subgroup-commuting-distribution}
D_{Qf}=QD_f.
\end{align}
This is an identity of distributions; no pointwise
convergence of the two-sided integral is asserted.

Set $k=py$ and $v=1+k$, restricting all parameters so that $v>1/2$. Then, 
\begin{align}\label{eq:split-product-Gauss}
u_{-p/v}s_yu_ps_{-y/v}
=\operatorname{diag}(v,v^{-1})=a_{2\log v}.
\end{align}
For the general word $u_rs_yu_ps_q$, set
$\alpha=r+p/v$ and $\beta=q+y/v$.
Then
\begin{align}\label{eq:subgroup-fixed-endpoint}
u_rs_yu_ps_q=u_\alpha a_{2\log v}s_\beta.
\end{align}
For fixed $p,y$, the change $(r,q)\mapsto(\alpha,\beta)$
has Jacobian one.
On each sign component of $y$, the further change
$(p,y)\mapsto(k,\theta)$, $\theta=\log|y|$, also has
Jacobian of absolute value one.
At fixed $\alpha,\beta,k$, both the starting point
$xu_\alpha$ of the middle word and its endpoint
$xu_\alpha a_{2\log v}$ are independent of $\theta$.
Denote its signed phase by $\beta_k(x,\theta)$.
Because $Q$ commutes with $A,S,U$, differentiating along
$Q$ replaces $\tau$ by $Q\tau$ in every defining leg
integral. The second derivative replaces it by $Q^2\tau$.
Exponential contraction of each leg on its half-line
gives uniform integrable bounds, so these derivatives
are continuous and $Q^2\beta_k$ is uniformly bounded
on the fixed parameter box.

If $U^2SD_{Qf}\ne0$, Proposition \ref{prop:twowindow-small}
applies to the middle word in \eqref{eq:split-product-Gauss}.
It gives the arbitrary-target estimate for $Q\beta_k$
on a clipped parameter range.
To apply Lemma \ref{lem:heis-kernel}, discard the two
regions where $|p|$ or $|y|$ is below the clipping scale.
Their operator norm cost is bounded by their parameter
volume because the original line densities are bounded
and all weights have modulus one.
In $(\alpha,\beta,k,\theta)$ coordinates, the remaining
amplitude is still bounded and independent of $x$.
The reference weights and the endpoint
\eqref{eq:subgroup-fixed-endpoint} are independent of
$\theta$. In the squared integral the target is
$h(x)=Q\beta_k(x,\theta')$.
These are precisely the hypotheses of
Lemma \ref{lem:heis-kernel}; centrality of the fixed
endpoint is not required by that lemma.
For instance, use the sublevel estimate with exponent
$\nu_0=1/4$ and the kernel lemma with $\nu=3/8$, as in
the proof of Theorem \ref{thm:split-heis}.
It follows that the product of the two line averages
has $L^\infty(m)\to L^2(m)$ norm at most a negative
power of $B=2+|b|$.
The factorization \eqref{full} inserts these neighboring
line factors into full horospherical averages, with
contractions on either side.
Thus the physical operator $T_{ib}$ satisfies the
hypothesis of Proposition \ref{prop:physical-criterion},
which proves \eqref{mix} in this case.

Suppose now that $U^2SD_{Qf}=0$.
By \eqref{eq:subgroup-commuting-distribution}, this is
$U(USQD_f)=0$, so $USQD_f$ is invariant under $R_{u_r}$.
Indeed, the derivative of $r\mapsto R_{u_r}USQD_f$
vanishes after pairing with every smooth test.
Define the differential operator
\begin{align}\label{eq:subgroup-casimir}
\Omega=A^2+A+US.
\end{align}
The three bracket relations show directly that
$[\Omega,A]=[\Omega,S]=[\Omega,U]=0$.
Thus $\Omega$ commutes with every $L$-translation.
Since $AD_f=AQD_f=0$, we have
$USQD_f=\Omega QD_f$, and therefore
\begin{align}\label{eq:subgroup-unipotent-limit}
R_{u_r}USQD_f=\Omega Q R_{u_r}D_f\to0
\quad\text{in distributions as }|r|\to\infty.
\end{align}
Here is the justification of the limit.
For a smooth test, move $\Omega Q$ to that test and
write the resulting pairing as the integral of a
matrix coefficient of $R_{u_ra_t}f$.
For each fixed $t$, $u_ra_t$ escapes compact subsets
of $L$ as $|r|\to\infty$.
Its triangular matrix has diagonal entries
$e^{t/2},e^{-t/2}$, so
$d_L(e,u_ra_t)\geq c|t|-C$ uniformly in $r$.
The subgroup estimate \cite[\S 1.1, (1.4)]{BEG20}
therefore bounds the absolute value of the integrand
by $C_{Q,f,\varphi}e^{-c|t|}$ for the fixed test
$\varphi$, and also gives pointwise convergence to zero.
The Sobolev norms in that estimate are bounded by a
fixed ordinary Sobolev norm on $M$. 
By the dominated convergence theorem, the pairing
with every smooth test function tends to zero as
$|r|\to\infty$, which proves the distributional
convergence in \eqref{eq:subgroup-unipotent-limit}.
Invariance under $u_r$ now implies $USQD_f=0$.

Since $Q$ commutes with $S,U$, the last equality says
$Q(USD_f)=0$. Hence $USD_f$ is invariant under
$R_{\exp(rQ)}$.
Moving $US$ to a fixed smooth test gives
\begin{align}\label{eq:subgroup-Q-limit}
R_{\exp(rQ)}USD_f=US R_{\exp(rQ)}D_f\to0
\quad\text{in distributions as }|r|\to\infty.
\end{align}
For this limit, use the full-group estimate \eqref{coeff}.
The distance assumption in the theorem supplies an
integrable bound $C_{Q,f,\varphi}e^{-c|t|}$ uniform in
$r$, while $\exp(rQ)a_t$ escapes for each fixed $t$.
Thus $USD_f=0$.
The relation $[S,U]=2A$ and $AD_f=0$ also give
\begin{align}\label{eq:subgroup-flat-derivatives}
USD_f=0,\quad SUD_f=USD_f+2AD_f=0.
\end{align}

We now construct the cocycle required in
Lemma \ref{lem:fc-fixed}.
Define the half-line distributions
\begin{align}
F_+=\int_0^\infty R_{a_t}f\,\rd t,\quad
F_-=\int_{-\infty}^0 R_{a_t}f\,\rd t.
\end{align}
Their sum is $D_f$.
On the tangent spaces to the $L$-orbits, define a
one-form by its components in the frame $A,S,U$:
\begin{align}\label{eq:subgroup-leafwise-form}
\zeta(A)=f,\quad \zeta(S)=-SF_+,\quad \zeta(U)=UF_-.
\end{align}
The last two components are continuous because
$SR_{a_t}f=e^{-t}R_{a_t}Sf$ for $t\geq0$ and
$UR_{a_t}f=e^tR_{a_t}Uf$ for $t\leq0$.
We also have 
\begin{align}\label{eq:subgroup-half-line-boundaries}
AF_+=-f,\quad AF_-=f
\end{align}
in distributions: differentiate truncated integrals,
then let the endpoint terms tend weakly to zero using
\eqref{eq:homogeneous-correlation}.

Write $d_L\zeta$ for the exterior derivative along
the $L$-orbits. For tangent fields $V,W$, its formula is
$d_L\zeta(V,W)=V\zeta(W)-W\zeta(V)-\zeta([V,W])$.
Using \eqref{eq:subgroup-half-line-boundaries}, we find
\begin{align}\label{eq:subgroup-form-closed}
d_L\zeta(A,S)
&=-AS F_+-Sf+SF_+
=-S(AF_+)-Sf=0,\nonumber\\
d_L\zeta(A,U)
&=AU F_--Uf+UF_-
=U(AF_-)-Uf=0,\nonumber\\
d_L\zeta(S,U)
&=SU F_-+US F_+-2f
=SU(F_-+F_+)-2AF_+-2f
=SUD_f=0.
\end{align}
These are initially distributional equalities on $M$.
In a local product chart, pair them with a product of
a transverse test and a smooth test in the leaf
coordinates. After integration by parts in the leaf
coordinates, the pairing is continuous in the transverse
coordinate, since all components of $\zeta$ are
continuous. Its almost-everywhere vanishing therefore
implies its vanishing on every local leaf.

A continuous closed one-form in this weak sense has
local $C^1$ primitives. One way to verify this is to
mollify in a coordinate ball, apply the usual Poincar\'e
lemma to the smooth closed forms, and normalize their
primitives at one point. Uniform convergence of the
coefficients gives convergence of the primitives and
their first derivatives on smaller balls.
For each $x$, pull $\zeta$ back by $\ell\mapsto x\ell$
to $\widetilde L$.
Simple connectedness makes its integral independent of
the path from the identity to $\ell$.
Define $p_\ell(x)$ to be this integral.
It is continuous in $(x,\ell)$, is $C^1$ in $\ell$,
and has first derivatives bounded on compact group
sets uniformly in $x$.
Concatenating a path to $\ell$ with its translate of a
path to $h$ gives
\begin{align}\label{eq:subgroup-integrated-cocycle}
p_{\ell h}(x)=p_\ell(x)+p_h(x\ell).
\end{align}
Integrating the three components in
\eqref{eq:subgroup-leafwise-form} gives
\begin{align}\label{eq:subgroup-cocycle-restrictions}
p_{s_y}=-(R_{s_y}-I)F_+=-b^s_{s_y},\quad
p_{u_p}=(R_{u_p}-I)F_-=-b^u_{u_p},\quad
p_{a_t}=\int_0^tR_{a_s}f\,\rd s.
\end{align}
The first two identities follow by the fundamental
theorem of calculus inside the convergent contracted
leg integrals. These are the canonical signs of
Section \ref{subsec:canonical-cocycles}.
In particular,
\begin{align}\label{eq:split-product-flat}
\pi_z(\ell)=e^{-zp_\ell}R_\ell,\quad
E_z(t)=e^{-zct}\pi_z(a_t).
\end{align}

Choose the root and time averages as in the proof of
Lemma \ref{lem:fc-fixed}.
We claim that there exsits $\epsilon>0$ and $b_0<\infty$ satisfying 
\begin{align}\label{eq:split-product-gap}
\left\|T_{ib}\int\psi(s)E_{ib}(s)\,\rd s\right\|_{L^2(m)\to L^2(m)}
\leq1-\epsilon,\quad |b|\geq b_0.
\end{align}
Otherwise the argument from
\eqref{eq:subgroup-positive-defect} through
\eqref{eq:subgroup-word-defect} produces unit vectors
$v_j$ and $|b_j|\to\infty$ such that all three averages
fix $v_j$ up to $o(1)$ and $\pi_{ib_j}(\ell)v_j-v_j\to0$
uniformly on compact sets.
By \eqref{eq:split-product-flat}, the time average on
$v_j$ then differs from $\widehat\psi(b_jc)v_j$ by a
term tending to zero in $L^2(m)$.
It also tends to $v_j$, so $\widehat\psi(b_jc)\to1$.
This contradicts $c>0$ and
$\widehat\psi(b_jc)\to0$ as $|b_j|\to\infty$.
The time parameter in this average is homogeneous time;
the physical resolvent is recovered by
\eqref{loc:eq:ana-physical-resolvent}.

All assumptions of Lemma \ref{lem:fc-fixed} now hold
with $J=0$. Its proof applies directly to the gap
\eqref{eq:split-product-gap} and reconstructs the
resolvent from $H^1(M)$ to $H^{-q}(M)$ with polynomial
bounds on a fixed strip at large frequencies.
In particular, the smoothing and graph norms only use
the two root lines, while the resulting operators act
on functions on the entire quotient $M$.
Proposition \ref{prop:localstrip} gives the centered
continuation at bounded frequencies.
The continuations agree on overlaps by the identity
theorem, after passing to common ordinary Sobolev
orders as in the argument following Proposition \ref{prop:physical-criterion}. 
Proposition \ref{prop:strip-inversion} gives
\eqref{mix} for the normalized generator.
Substituting the corresponding positive constant
multiple of the original time into this estimate
gives exponential decay for the original flow.
This completes the proof.
\end{proof}

\subsection{One active rank-one factor and complementary simple factors}
\label{sec:all-proper-rankone}

\begin{theorem}[One active rank-one factor]\label{thm:all-proper-rankone}
Let $M=\Gamma\backslash G$ be a compact irreducible lattice quotient of a connected semisimple group
without compact factors, in its finite-center realization. Assume exactly one simple ideal of
$\operatorname{Lie}(G)$ has a nonzero projection of the hyperbolic Jordan component of $X$, and that
this ideal has real rank one. Assume also that there is at least one other simple ideal. With $m$
Haar probability and any $\tau\in C^\infty(M,(0,\infty))$,
the correlations of the flow generated by $X/\tau$ with respect to
$\tau m/m(\tau)$ satisfy \eqref{mix} for some $C,\gamma>0$ and finite
Sobolev order depending on $G,\Gamma,X,\tau$. 
The projection of $X$ to the sum of the other simple ideals
may have arbitrary elliptic and nilpotent components.
\end{theorem}

\begin{proof}
We retain the separation of alternatives in the proof of
Theorem \ref{thm:split-product}, but two points require additional
work. The elliptic component can rotate the chosen real root lines, so
we use Corollary \ref{cor:twowindow-rotate}. After averaging the speed
over the elliptic torus, the root averages still need not preserve its
characters, so the final resolvent must be reconstructed before taking
that character decomposition.

Write $X=A+E+N$ for the commuting real Jordan components.
Let $\g_1$ be the unique simple ideal on which $A$ is
nonzero, and let $P$ be the connected semisimple subgroup
whose Lie algebra is the sum of the other simple ideals.
These ideals commute with $\g_1$.
The centralizer of a nonzero split element in the
real-rank-one algebra $\g_1$ is
$\mathfrak a\oplus\mathfrak m$, with
$\dim\mathfrak a=1$ and $\mathfrak m$ compact
\cite[Proposition 6.40(d)]{Knapp}.
It has no nonzero adjoint-nilpotent element.
Indeed, its split and compact parts commute and are
simultaneously diagonalizable over $\mathbb C$, with
real and purely imaginary spectra, respectively.
If their sum is nilpotent, all its eigenvalues vanish,
so both parts have zero adjoint action. Faithfulness
of the adjoint representation makes both parts zero.
Since $[A,N]=0$, the projection of $N$ to $\g_1$
is therefore zero, and $N\in\Lie(P)$.

Choose a long restricted-root triple in $\g_1$.
Its split diagonal direction is a multiple of $A$.
After a positive constant rescaling of time and a
normalization of the root vectors, we have
\begin{align}\label{eq:subgroup-rankone-triple}
[A,S]=S,\quad [A,U]=-U,\quad [S,U]=2A.
\end{align}
Put $J=E+N$.
If $N\ne0$, take $Q=N$; if $N=0$, choose a nonzero
split $Q\in\Lie(P)$.
In both cases $Q$ commutes with $A,N,S,U$, and
$\exp(rQ)$ escapes compact sets as $|r|\to\infty$.
For $Q=N$ this follows from polynomial growth of the
nonconstant unipotent adjoint action; for split $Q$
it follows from its nonzero real adjoint weights.
No commutation between $E$ and $Q$ is required.
Write
\begin{align}
d_t=\exp(tA),\quad g_t=\exp(tX),\quad
c=m(\tau),\quad f=\tau-c,
\end{align}
and define $D_f^X$ by \eqref{eq:correlation-distribution}.
The notation distinguishes the full homogeneous flow
$g_t$ from its split part $d_t$.

Use the four-leg identity \eqref{eq:split-product-Gauss}
in the chosen root subgroup, but compute its cocycles
along the full flow $g_t$.
If one of the distributions in \eqref{eq:tworotdetect}
is nonzero at some simultaneous rotation, Corollary
\ref{cor:twowindow-rotate} gives the arbitrary-target
estimate for the $Q$ derivative of the phase.
The second $Q$ derivative is uniformly bounded on the
short parameter supports: under conjugation by $g_{-t}$,
$Q$ varies in the compact set
$\{\Ad(\exp(-tE))Q:t\in\R\}$, while the root vectors
have the additional exponential split factors.
The nilpotent component contributes nothing to these
three transported fields because it commutes with them.
Since $Q$ commutes with the original legs, the
differentiated integrands are bounded by a contracted
leg length times a fixed smooth norm of $f$.
The fixed endpoint and parameter changes are those in
\eqref{eq:subgroup-fixed-endpoint}.
Lemma \ref{lem:heis-kernel} and the factorization
\eqref{full} therefore give a negative power bound for
the physical $T_{ib}$.
Proposition \ref{prop:physical-criterion} proves
\eqref{mix} in this case.

Suppose all these distributions vanish at every
rotation. In particular,
$U^2SQD_f^X=S^2UQD_f^X=0$.
The first equality makes $USQD_f^X$ invariant under
$R_{u_r}$.
For each fixed $r$, transporting the three derivatives
through $R_{g_t}$ gives
\begin{align}\label{eq:allprod-weak}
R_{u_r}USQD_f^X
&=\int_{\R}R_{u_rg_t}
\bigl(U_{O_t}S_{O_t}Q_{O_t}f\bigr)\,\rd t,
\quad O_t=\Ad(\exp(-tE)).
\end{align}
The split factors cancel because the weights of $U,S$
are $-1,1$ and the weight of $Q$ is zero.
The integrand is understood after pairing with a
smooth test. The functions in parentheses have Haar
mean zero and uniformly bounded Sobolev norms of every
fixed order.

We have
\begin{align}\label{eq:subgroup-rankone-escape}
d_G(e,u_rg_t)\geq c|t|-C,
\quad r,t\in\R.
\end{align}
To verify this, project to $\g_1$.
The element $u_rd_t$ has a triangular matrix with
diagonal entries $e^{t/2},e^{-t/2}$ in the root subgroup;
its adjoint norm on the root subalgebra grows at least
as $e^{|t|}$.
The active elliptic factor ranges over a fixed compact
group, so multiplication by it changes this lower
bound by at most a fixed factor.
The other simple ideals do not affect the action on
$\g_1$. Equation \eqref{eq:adjoint-distance} now gives
\eqref{eq:subgroup-rankone-escape}.
For fixed $t$, the element $u_rg_t$ also escapes as
$|r|\to\infty$.
By \eqref{coeff}, the pairing of the integrand in
\eqref{eq:allprod-weak} with a fixed smooth test is
bounded by $C_{S,U,Q,f,\varphi}e^{-c|t|}$ and tends
to zero for each $t$.
Dominated convergence shows that $R_{u_r}USQD_f^X\to0$
in distributions. Its invariance forces $USQD_f^X=0$.
Using $S^2UQD_f^X=0$ and translating along $s_r$ gives
$SUQD_f^X=0$ in exactly the same way, with upper
triangular matrices in place of lower triangular ones.

Because $Q$ commutes with $S,U$, these equalities make
$USD_f^X$ and $SUD_f^X$ invariant under $R_{\exp(rQ)}$.
Move $US$ or $SU$ to a fixed smooth test and apply
\eqref{coeff} to $R_{\exp(rQ)g_t}f$.
The projection to $\g_1$ again supplies an integrable
bound $C_{S,U,Q,f,\varphi}e^{-c|t|}$ independent of $r$,
whereas the projection to $P$ escapes for each fixed $t$.
Their translates therefore tend weakly to zero, and
\begin{align}\label{eq:allprod-flat}
USD_f^X=SUD_f^X=0,\quad AD_f^X=0,\quad JD_f^X=0.
\end{align}
The third equality follows by subtraction and
$[S,U]=2A$; the fourth follows from $X=A+J$ and
$XD_f^X=0$.

If $N\ne0$, the element $\exp(rJ)$ escapes through
its nontrivial unipotent component in $P$.
Multiplication by the commuting compact elliptic
component cannot prevent this escape.
For each fixed $t$, the same is true of $\exp(rJ)g_t$.
Its active projection is $d_t$ times an element of
a fixed compact group, giving the same integrable
majorant in $t$, uniformly in $r$.
Thus \eqref{coeff} and dominated convergence imply
$R_{\exp(rJ)}D_f^X\to0$ in distributions.
The equality $JD_f^X=0$ in \eqref{eq:allprod-flat}
makes these translates constant, so $D_f^X=0$.
Equation \eqref{eq:variance-distribution} and Lemma
\ref{zero} then give \eqref{mix}.

It remains to consider $N=0$.
Now $K=\overline{\exp(\R J)}$ is a compact torus;
write $\rd k$ for its Haar probability.
By \eqref{eq:allprod-flat}, $D_f^X$ is invariant under
$\exp(\R J)$ and hence under its closure $K$.
Every $k\in K$ commutes with $X$.
Define $f_0=\int_KR_kf\,\rd k$.
Commutation with the flow and uniform smooth bounds
on this compact group justify interchange with the
distributional time integral, giving
\begin{align}\label{eq:subgroup-averaged-distribution}
D_{f_0}^X=\int_KR_kD_f^X\,\rd k=D_f^X,
\quad D_{f-f_0}^X=0.
\end{align}
By \eqref{eq:variance-distribution} and Lemma \ref{zero},
$f-f_0=Xv$ for a smooth real $v$.
The speed $\tau_0=c+f_0=\int_KR_k\tau\,\rd k$ remains
strictly positive. Lemma \ref{lem:speedconj} transfers
mixing between $\tau$ and $\tau_0$.
We henceforth work with the $K$-invariant speed $\tau_0$.
Since $R_{g_t}f_0=R_{d_t}f_0$, the distribution for the
split flow satisfies
\begin{align}\label{eq:subgroup-averaged-flatness}
D_{f_0}^A=D_{f_0}^X=D_f^X,
\quad SUD_{f_0}^A=USD_{f_0}^A=0.
\end{align}

Apply the construction
\eqref{eq:subgroup-leafwise-form}--\eqref{eq:subgroup-cocycle-restrictions}
with $A,f_0$ in place of $A,f$.
It gives a continuous real cocycle $p$ on the simply
connected long-root group, with
$p_{d_t}=\int_0^tR_{d_s}f_0\,\rd s$ and the canonical
root-line restrictions for the split flow and $\tau_0$.
For every $Z\in\Lie(P)$, the functions $Zp_\ell$ and
$Z^2p_\ell$ are continuous and bounded uniformly for
$\ell$ in compact sets.
On each root line this follows by replacing $f_0$
by $Zf_0$ or $Z^2f_0$ in the contracted leg integral,
since $Z$ commutes with $A,S,U$.
The cocycle law and the local sections of the word
map \eqref{eq:subgroup-word-map} extend these bounds
to any compact subset of the covering group.
The torus $K$ may rotate the chosen real root lines,
so their individual averages need not preserve the
character spaces of $K$.

If $\Var_A(f_0)=0$, apply Lemma \ref{zero} to the
split flow to obtain a smooth real $h$ with $Ah=f_0$.
Average $h$ over $K$. Since $K$ commutes with $A$
and fixes $f_0$, the averaged function still satisfies
$Ah=f_0$ and now also $Jh=0$.
Thus $Xh=f_0$, and Lemma \ref{lem:speedconj} reduces
the flow with speed $\tau_0$ to a constant rescaling
of the homogeneous flow. This proves \eqref{mix}.

Assume $\Var_A(f_0)>0$, and write
$\pi_b(\ell)=e^{-ibp_\ell}R_\ell$.
We claim that there exist no $|b_j|\to\infty$ and unit
vectors $u_j\in L^2(m)$ such that
\begin{align}\label{eq:subgroup-excluded-sequence}
\sup_{\ell\in C}\|\pi_{b_j}(\ell)u_j-u_j\|_{L^2(m)}\to0
\quad(C\subset\widetilde L\text{ compact}).
\end{align}
Suppose otherwise; conjugating if necessary, take $b_j>0$.
The unweighted action of the closed long-root subgroup
has spectral gap on $L^2_0(m)$ by the discussion
following Theorem 1.1 in \cite{BEG20}.
In particular, there exist a compact set $C_0$ in its
cover and $C_{C_0}>0$ such that
\begin{align}\label{eq:subgroup-modulus-gap}
\|v-m(v)\one\|_{L^2(m)}
\leq C_{C_0}\sup_{\ell\in C_0}
\|R_\ell v-v\|_{L^2(m)}.
\end{align}
The compact set may be lifted using finitely many
local sections of the covering map; the unweighted
action factors through the quotient subgroup.
The pointwise inequality
\begin{align}
|R_\ell|u_j|-|u_j||
\leq|e^{-ib_jp_\ell}R_\ell u_j-u_j|
\end{align}
and \eqref{eq:subgroup-modulus-gap} show that
$\||u_j|-m(|u_j|)\one\|_{L^2(m)}\to0$.
Since $\||u_j|\|_{L^2(m)}=1$ and $m(|u_j|)\geq0$,
we get $m(|u_j|)\to1$ and $|u_j|\to1$ in $L^2(m)$.
Replace $u_j$ by $u_j/|u_j|$ where it is nonzero and
by $1$ on its zero set.
The $L^2(m)$ change is exactly
$\||u_j|-1\|_{L^2(m)}\to0$, so
\eqref{eq:subgroup-excluded-sequence} is preserved.
We may henceforth assume $|u_j|=1$ almost everywhere.

Fix a nonzero split $Z\in\Lie(P)$ and a real number $s$.
Set $r_j=s/b_j$ and
\begin{align}\label{eq:subgroup-phase-quotient}
w_{j,s}=(R_{\exp(r_jZ)}u_j)\overline{u_j}.
\end{align}
These functions have modulus one and hence unit
$L^2(m)$ norm.
The uniform second derivative of $p_\ell$ along $Z$
gives, for every compact $C\subset\widetilde L$,
\begin{align}\label{eq:subgroup-cocycle-taylor}
\sup_{\ell\in C}
\left\|b_j(R_{\exp(r_jZ)}p_\ell-p_\ell)-sZp_\ell
\right\|_{L^\infty(m)}
\leq C_{C,Z,p}s^2/b_j\to0.
\end{align}
No derivative of $u_j$ is used.
Indeed, evaluate the almost-invariance identity at
$x$ and $x\exp(r_jZ)$, and use that $Z$ commutes
with $L$. Multiplying the second identity by the
conjugate of the first gives
\begin{align}\label{eq:subgroup-derived-almost-invariance}
R_\ell w_{j,s}
-e^{ib_j(R_{\exp(r_jZ)}p_\ell-p_\ell)}w_{j,s}\to0
\quad\text{in }L^2(m),
\end{align}
uniformly for $\ell$ in compact sets.
The error is bounded by the sum of the two original
$L^2(m)$ errors, because all other factors have
modulus one.
Together with \eqref{eq:subgroup-cocycle-taylor}, this
shows that $w_{j,s}$ is almost invariant for the
fixed unitary representation
$\ell\mapsto e^{-isZp_\ell}R_\ell$.
This is a representation because differentiating
the cocycle law along the commuting field $Z$ gives
$Zp_{\ell h}=Zp_\ell+R_\ell Zp_h$.
Throughout this argument $s$ is fixed while $j\to\infty$. 
We use these almost-invariant vectors to obtain an
additive transfer identity.
Choose a smooth nonnegative symmetric probability
density $\varrho$ on $\widetilde L$, compactly supported
and positive on a neighborhood of the identity.
Its support generates the connected group.
For complex $s$ near zero, define
\begin{align}\label{eq:subgroup-analytic-average}
P(s)=\int_{\widetilde L}\varrho(\ell)
e^{-isZp_\ell}R_\ell\,\rd\ell.
\end{align}
The boundedness of $Zp_\ell$ on the fixed support
justifies the exponential power series in operator
norm, so $P(s)$ is holomorphic near zero.
The eigenvalue $1$ of $P(0)$ is simple.
Indeed, a vector fixed by $P(0)$ has zero averaged
squared displacement, and hence is invariant under
the generating support of $\varrho$.
Equation \eqref{eq:subgroup-modulus-gap} implies that
such a function is constant.
It is also isolated. Otherwise self-adjointness of
$P(0)$ would give centered unit vectors $v_j$ with
$\langle v_j,P(0)v_j\rangle_m\to1$ and hence
\begin{align}
\int\varrho(\ell)\|R_\ell v_j-v_j\|_{L^2(m)}^2
\,\rd\ell\to0.
\end{align}
On a smaller identity neighborhood, the density is
bounded below. The triangle inequality, averaged over
the intersection of this neighborhood and a small
translate of it, gives uniform almost invariance on
an identity neighborhood, just as in
\eqref{eq:subgroup-line-uniform}.
That intersection has a positive lower bound on its
Haar measure when the translation is sufficiently small.
Finitely many products then give uniform almost
invariance on the compact set $C_0$, contradicting
\eqref{eq:subgroup-modulus-gap}.

For every fixed real $s$, equations
\eqref{eq:subgroup-cocycle-taylor} and
\eqref{eq:subgroup-derived-almost-invariance} imply
$\|(P(s)-I)w_{j,s}\|_{L^2(m)}\to0$.
Thus $1$ belongs to the spectrum of $P(s)$.
Choose a positively oriented small circle $\mathcal C$
around $1$ containing no other point of the spectrum
of $P(0)$, and define
\begin{align}\label{eq:passive-riesz}
\mathcal P(s)=\frac1{2\pi i}\int_{\mathcal C}
(\lambda I-P(s))^{-1}\,\rd\lambda.
\end{align}
The resolvent identity and norm continuity of $P(s)$
ensure that this circle remains in the resolvent set
for small complex $s$.
The integral is a holomorphic projection.
At $s=0$ it projects onto the one-dimensional space
of constants, and its rank remains one for small $s$,
because it is then within operator norm less than one
of $\mathcal P(0)$.
This is the isolated-eigenvalue construction in
\cite[Chapter VII, \S1]{Kato}.

Since $\mathcal P(0)\one=\one$, the denominator below
is nonzero near zero, and we may set
\begin{align}\label{eq:subgroup-normalized-eigenvector}
w_s=\frac{\mathcal P(s)\one}{m(\mathcal P(s)\one)}.
\end{align}
This is an $L^2(m)$-valued holomorphic function with
$m(w_s)=1$ and $w_0=\one$.
For real $s$ near zero, $1$ is in the spectrum of
$P(s)$ and lies inside $\mathcal C$.
The range of $\mathcal P(s)$ is one-dimensional,
so the unique eigenvalue inside the circle is exactly
$1$ and $P(s)w_s=w_s$.
For these real $s$, expansion of the squared displacement
gives
\begin{align}\label{eq:subgroup-exact-invariance}
\int\varrho(\ell)
\|e^{-isZp_\ell}R_\ell w_s-w_s\|_{L^2(m)}^2\,\rd\ell
&=2\|w_s\|_{L^2(m)}^2
-2\Re\langle w_s,P(s)w_s\rangle_m=0.
\end{align}
The nonnegative integrand is continuous in $\ell$,
so it vanishes on the support of $\varrho$.
The representation law extends this invariance to
the group generated by that support. Hence
\begin{align}
R_\ell w_s=e^{isZp_\ell}w_s,
\quad\ell\in\widetilde L.
\end{align}

Differentiate this identity at $s=0$ in $L^2(m)$: $R_\ell w'_0-w'_0=iZp_\ell$.
The right-hand side is purely imaginary because $p$
is real. Taking imaginary parts and setting
$h_Z=\Im w'_0\in L^2(m)$ gives the real transfer
identity
\begin{align}\label{eq:subgroup-real-transfer}
R_\ell h_Z-h_Z=Zp_\ell.
\end{align}
For $\ell=d_t$, differentiation under the finite
integral for $p_{d_t}$ gives
$Zp_{d_t}=\int_0^tR_{d_s}Zf_0\,\rd s$.
Therefore
\begin{align}\label{eq:subgroup-bounded-integrals}
\left\|\int_0^tR_{d_s}Zf_0\,\rd s\right\|_{L^2(m)}
=\|R_{d_t}h_Z-h_Z\|_{L^2(m)}
\leq2\|h_Z\|_{L^2(m)},\quad t\in\R.
\end{align}
Divide the squared bound by $t>0$ and use
\eqref{eq:variance-limit} for the split flow $d_t$.
It follows that $\Var_A(Zf_0)=0$.
The function $Zf_0$ is smooth, real and centered.
Equation \eqref{eq:variance-distribution}, applied to
this split flow, gives $D_{Zf_0}^A=0$.
Since $[Z,A]=0$, this is $ZD_{f_0}^A=0$.
Thus $D_{f_0}^A$ is invariant under $R_{\exp(rZ)}$.
Its translates also tend weakly to zero: in the
integral of $R_{\exp(rZ)d_t}f_0$, the active projection
controls $|t|$ uniformly in $r$, and the complementary
split projection escapes for fixed $t$.
The estimate \eqref{coeff} and dominated convergence
apply exactly as in \eqref{eq:subgroup-Q-limit}.
Consequently $D_{f_0}^A=0$, contradicting
$\Var_A(f_0)>0$.
This proves the claim excluding
\eqref{eq:subgroup-excluded-sequence}.
Take the positive root-line averages of $\pi_b$ used in
Lemma \ref{lem:fc-fixed}, with product $T_{ib}$.
The claim implies that there exist $b_0<\infty$ and
$\epsilon>0$ such that
\begin{align}\label{eq:allprod-uniform}
\|T_{ib}\|_{L^2(m)\to L^2(m)}
\leq1-\epsilon,\quad |b|\geq b_0.
\end{align}
Indeed, failure would give unit inputs whose product
norm tends to one. The positive-contraction estimate
\eqref{eq:subgroup-positive-defect} makes both root
averages fix the same inputs up to $o(1)$.
Equations \eqref{eq:fc-displacement}--\eqref{eq:subgroup-word-defect}
then give the excluded sequence
\eqref{eq:subgroup-excluded-sequence}.

The root averages need not commute with $K$, so we
first carry out the reconstruction on the entire
space. For each $\eta\in\R$, define
\begin{align}\label{eq:subgroup-auxiliary-evolution}
E_{z,\eta}(t)
=e^{i\eta t-z\int_0^tR_{d_s}\tau_0\,\rd s}R_{d_t}.
\end{align}
For $\Re z>0$, set
\begin{align}\label{eq:subgroup-auxiliary-resolvent}
R_\eta(z)h
=\int_0^\infty E_{z,\eta}(t)(\tau_0h)\,\rd t.
\end{align}
This integral converges in $L^2(m)$, uniformly in
$\eta$ on compact subsets of $\Re z>0$, because its
integrand has norm at most
$\tau_{0,\max}e^{-(\Re z)\tau_{0,\min}t}
\|h\|_{L^2(m)}$.

All reconstruction estimates in the proof of
Lemma \ref{lem:fc-fixed} apply to this evolution
uniformly in $\eta$.
To verify the uniformity, the additional factor
$e^{i\eta t}$ has modulus one and cancels in every
conjugation. Thus the stable-defect formula
\eqref{eq:subgroup-stable-defect} and the graph bound
\eqref{eq:fc-mag} are unchanged, with the split
generator $A$ in place of $X$ and speed $\tau_0$.
The finite-time right-hand side is
$\int_0^DE_{z,\eta}(t)(\tau_0h)\,\rd t$,
and the two identities \eqref{eq:fc-reconstruction}
hold with $u=R_\eta(z)h$ and $w=H_{u,z}u$.
Their holomorphy and bounds concern $z$ on a disk
centered at $ib$, with this center fixed.

By \eqref{eq:allprod-uniform} and unitarity,
\begin{align}
\|T_{ib}E_{ib,\eta}(D)\|_{L^2(m)\to L^2(m)}
\leq1-\epsilon
\end{align}
for every real $\eta$ and every fixed $D$.
Choose $D$ large so that the replacement error
\eqref{eq:subgroup-replacement-error} is less than
$\epsilon/4$; then choose $d>0$ so that the variation
from $ib$ to $z$, $|z-ib|<d$, is less than
$\epsilon/4$.
Both choices are independent of $\eta$.
Unlike \eqref{eq:subgroup-combined-gap}, the present
gap already holds without a time average.
One therefore inverts \eqref{eq:subgroup-equation-for-w}
at this single time $D$, and then recovers $u$ from
\eqref{eq:fc-reconstruction}.
This yields holomorphic families
$R_\eta(z):H^1(M)\to H^{-q}(M)$ satisfying
\begin{align}\label{eq:subgroup-uniform-auxiliary-bound}
\sup_{\eta\in\R}
\|R_\eta(z)\|_{H^1(M)\to H^{-q}(M)}
\leq C_{q,S,U,p,k_s,k_u,D,d,\epsilon}(2+|b|)^{1+q},
\quad |z-ib|<d.
\end{align}
The construction agrees with
\eqref{eq:subgroup-auxiliary-resolvent} on the positive
half-plane portion of each disk.

We can now use the character decomposition of $K$.
Choose ordinary Sobolev norms defined by a positive
$K$-invariant elliptic operator; such an operator is
obtained from a $K$-invariant metric and the invariant
density $m$. These norms are equivalent to the fixed
ordinary Sobolev norms.
The character spaces of $K$ are orthogonal for both
the $H^1(M)$ and $H^{-q}(M)$ norms so chosen.
Since $\tau_0$ is $K$-invariant and $K$ commutes with
$d_t$, the integral
\eqref{eq:subgroup-auxiliary-resolvent} commutes with
every $R_k$, $k\in K$.
By the identity theorem, its continuation $R_\eta(z)$
also commutes with these operators.
This assertion concerns the completed operator
$R_\eta(z)$; it does not require the individual root
averages in its construction to commute with $K$.

For a character $\chi$ of $K$, define $\eta_\chi\in\R$
by $\chi(\exp(tJ))=e^{i\eta_\chi t}$.
On its character space, $R_{g_t}=e^{i\eta_\chi t}R_{d_t}$,
and the time integrals of $\tau_0$ along $g_t$ and
$d_t$ agree. Thus the physical weighted evolution
on that space equals $E_{z,\eta_\chi}(t)$.
Equation \eqref{loc:eq:ana-physical-resolvent} shows
that the physical resolvent on this space equals
$R_{\eta_\chi}(z)$ for $\Re z>0$.

Let $h=\sum_\chi h_\chi$ be a finite character sum.
Orthogonality and \eqref{eq:subgroup-uniform-auxiliary-bound}
give
\begin{align}\label{eq:subgroup-character-sum-bound}
\left\|\sum_\chi R_{\eta_\chi}(z)h_\chi\right\|_{H^{-q}(M)}^2
&=\sum_\chi\|R_{\eta_\chi}(z)h_\chi\|_{H^{-q}(M)}^2\nonumber\\
&\leq C_{q,S,U,p,k_s,k_u,D,d,\epsilon}
(2+|b|)^{2+2q}\sum_\chi\|h_\chi\|_{H^1(M)}^2.
\end{align}
Finite character sums are dense, so this direct sum
extends to a bounded operator on the full Sobolev
space with the same polynomial bound.
It is holomorphic: the uniform bound gives locally
uniform convergence on each input after finite
character truncation, and the Cauchy integral formula
then gives holomorphy in operator norm on smaller disks.
The constructed operator agrees with the physical
resolvent on $\Re z>0$ and hence is its continuation.

Proposition \ref{prop:localstrip} supplies the centered
continuation at bounded frequencies.
Passing to common ordinary Sobolev orders and gluing
as in Section \ref{reconstruct} gives a fixed strip
with polynomial bounds.
Proposition \ref{prop:strip-inversion} proves
\eqref{mix} for $\tau_0$.
Lemma \ref{lem:speedconj} transfers the estimate back
to $\tau$, and undoing the initial constant rescaling
returns to the original generator.
This completes the proof.
\end{proof}

\subsection{Completion of the higher-rank argument}
\label{sec:exhaust}
\begin{lemma}[A single active higher-rank factor]\label{lem:walltriple}
Let $\mathfrak g_1$ be a real simple Lie algebra of restricted rank at least two. Let
$A,N\in\mathfrak g_1$, where $A$ is nonzero and hyperbolic, $\ad N$ is nilpotent, and
$[N,A]=0$. there exist nonzero vectors $S,U\in\ker\ad N$ and real numbers
$\lambda_s>0>\lambda_u$ such that
$[A,S]=\lambda_s S$ and $[A,U]=\lambda_u U$, with either $[S,U]=0$, or $\lambda_u=-\lambda_s$ and
\begin{align}
Z=[S,U]\ne0,\quad [S,Z]=[U,Z]=0,\quad \ad Z\ \text{nilpotent}.
\end{align}
\end{lemma}

\begin{proof}
We first construct the required pair without imposing
commutation with $N$, using the restricted-root
decomposition and the root-string rule; see
\cite[Proposition 6.40, Corollary 6.53, and
Proposition 2.48(g)]{Knapp}.
We then take the highest-degree coefficients under
$\Ad(\exp(tN))$ to obtain vectors in $\ker\ad N$.

Choose a maximal split abelian subalgebra $\mathfrak a$
containing $A$, and a positive chamber whose closure
contains $A$. Every simple restricted root is then
nonnegative on $A$, and at least one is positive
because $A\ne0$.
If two distinct simple roots $\alpha,\beta$ are
positive on $A$, choose nonzero
$S_0\in\g_\alpha$ and $U_0\in\g_{-\beta}$.
Here $\alpha,\beta$ are linear functionals on
$\mathfrak a$, and the subscripts denote restricted-root
spaces, rather than scalar weight spaces of $\ad A$.
The root $\alpha-\beta$ has mixed simple coefficients
and is not a restricted root.
The bracket inclusion therefore gives
$[S_0,U_0]=0$, with scalar weights
$\alpha(A)>0$ and $-\beta(A)<0$.
This is the observation used in Corollary \ref{root}.

Suppose instead that exactly one simple root,
denoted by $\alpha$, is positive on $A$.
The restricted-root system is irreducible and has
rank at least two, so $\alpha$ has an adjacent simple
root $\beta$. Then $\beta(A)=0$ and
$\langle\alpha,\beta^\vee\rangle<0$, 
where $\beta^\vee$ denotes the coroot associated with $\beta$.
The root-string rule gives at least one root
$\alpha+\beta$. Let $q\geq1$ be the largest integer
such that $\gamma=\alpha+q\beta$ is a restricted root.
Choose nonzero $S_0\in\g_\gamma$ and
$U_0\in\g_{-\alpha}$. Their scalar weights are
$\lambda_s=\alpha(A)>0$ and
$\lambda_u=-\alpha(A)$.
Write $Z_0=[S_0,U_0]$.
By the bracket inclusion,
\begin{align}\label{eq:subgroup-initial-root-pair}
Z_0\in\g_{q\beta},\quad
[S_0,Z_0]\in\g_{\alpha+2q\beta}=\{0\},\quad
[U_0,Z_0]\in\g_{q\beta-\alpha}=\{0\}.
\end{align}
The first zero space follows from maximality of $q$;
the second follows from its mixed simple coefficients.
If $q\beta$ is not a root, then $Z_0=0$.
Otherwise $q\beta$ is a nonzero restricted root, and
$\ad Z_0$ is nilpotent by repeated shifting of the
restricted-root spaces by $q\beta$.
there exist only finitely many such spaces, so every
sufficiently long shift leaves the root system.
This argument uses the nonzero functional $q\beta$,
even though $q\beta(A)=0$.
It also applies to nonreduced restricted-root systems.

For $V=S_0,U_0$, let $d_V$ be the largest integer
such that $(\ad N)^{d_V}V\ne0$.
Nilpotence of $\ad N$ gives the finite expansion
\begin{align}
\Ad(\exp(tN))V
=\sum_{j=0}^{d_V}\frac{t^j}{j!}(\ad N)^jV.
\end{align}
Define
\begin{align}\label{eq:subgroup-leading-root-pair}
S=\frac{(\ad N)^{d_{S_0}}S_0}{d_{S_0}!},\quad
U=\frac{(\ad N)^{d_{U_0}}U_0}{d_{U_0}!}.
\end{align}
These vectors are nonzero and annihilated by $\ad N$.
Since $[A,N]=0$, the operators $\ad A$ and $\ad N$
commute, so $S,U$ retain the scalar weights of
$S_0,U_0$.

For $t>0$, put
$S_t=t^{-d_{S_0}}\Ad(\exp(tN))S_0$ and
$U_t=t^{-d_{U_0}}\Ad(\exp(tN))U_0$.
Then $S_t\to S$ and $U_t\to U$ as $t\to\infty$.
If $[S_0,U_0]=0$, then $[S_t,U_t]=0$ for every $t$,
and therefore $[S,U]=0$.
In the second construction,
\eqref{eq:subgroup-initial-root-pair} and invariance
of brackets under adjoint automorphisms give
$[S_t,[S_t,U_t]]=[U_t,[S_t,U_t]]=0$.
Passing to the limit yields
\begin{align}
[S,[S,U]]=[U,[S,U]]=0.
\end{align}
Since $\Ad(\exp(tN))$ preserves Lie brackets and
$Z_0=[S_0,U_0]$, the definitions of $S_t$ and $U_t$ give
\begin{align}
[S_t,U_t]=t^{-d_{S_0}-d_{U_0}}\Ad(\exp(tN))Z_0.
\end{align}
Each of these vectors is adjoint-nilpotent.
If $d=\dim\g_1$, its adjoint operator has $d$th
power zero. Continuity of the bracket and matrix
multiplication therefore gives
$(\ad[S,U])^d=0$.
If $[S,U]=0$ we obtain the commuting alternative;
otherwise $Z=[S,U]$ has all the properties in the
second alternative. This proves the lemma.
\end{proof}

\begin{theorem}[Ambient real rank at least two]\label{thm:higher-rank}
Let $G$ be a connected semisimple real Lie group without compact
factors and of real rank at least two, and let $M=\Gamma\backslash G$,
where $\Gamma$ is an irreducible cocompact lattice. Let $m$ be Haar probability, let $X\in\mathfrak g$
have nonzero hyperbolic Jordan component, and take
$\tau\in C^\infty(M,(0,\infty))$. There exist an integer $r\ge1$ and constants $C,\gamma>0$,
depending on the fixed geometric data, $X$, $\tau$ and the norms, such that the right time
change generated by $X/\tau$ satisfies \eqref{mix} for every $f,g\in H^r(M)$ and $t\in\mathbb
R$, with invariant probability $\tau m/m(\tau)$.
\end{theorem}

\begin{proof}
Pass to the finite-center realization supplied by Lemma \ref{lem:active-factors}.
Recall that a simple ideal is active when the projection of $X_h$ to it is nonzero.
At least one ideal is active by the hypothesis on $X_h$.

If at least two simple ideals are active, choose a
positive scalar weight of $\ad X_h$ in one and a
negative scalar weight in another.
Both signs occur in each active ideal because the
nonzero split weights occur in opposite pairs.
The corresponding weight spaces are invariant under
$\ad X_n$, since $[X_h,X_n]=0$.
Its restriction to each space is nilpotent and hence
has a nonzero kernel.
Choose nonzero vectors $S,U$ in these two kernels.
They commute because they lie in different simple
ideals, and they satisfy \eqref{pair} for the full
Jordan components. Theorem \ref{thm:commuting}
therefore gives \eqref{mix}.

Suppose exactly one simple ideal is active.
If it has real rank at least two, apply
Lemma \ref{lem:walltriple} to the projections of
$X_h,X_n$ onto that ideal.
The resulting $S,U$ commute with the components of
$X_n$ in every other ideal as well.
In the commuting alternative, Theorem
\ref{thm:commuting} applies.
In the other alternative, the opposite weights have
the same absolute value and the commutator satisfies
the hypotheses of Theorem \ref{thm:split-heis}.
That theorem gives \eqref{mix}, including the constant
rescaling of time used to normalize the weight.
Its rotating argument, based on Corollary
\ref{cor:twowindow-rotate}, accommodates the full
elliptic component $X_e$ even when it does not fix
the chosen real root lines.

If the unique active ideal has real rank one, there
must be at least one other simple ideal.
Indeed, real ranks add over simple ideals, and the
ambient real rank is at least two.
Theorem \ref{thm:all-proper-rankone} applies to the
actual generator, including all its elliptic and
nilpotent components in the complementary ideals.
It again gives \eqref{mix}.

These cases exhaust the possibilities: there exist
either at least two active ideals or exactly one,
and in the latter case its rank is one or at least
two. Every theorem used above estimates full
observables on $M$ with invariant probability
$\tau\,\rd m/m(\tau)$, as in \eqref{eq:measure}.
For a fixed system, 
we choose the Sobolev order and constants corresponding 
to the relevant case, which concludes the proof. 
\end{proof}

We illustrate the preceding results with explicit examples,
including generators with nonzero nilpotent or elliptic Jordan components.
In $\mathfrak{sl}_3(\mathbb R)$, take
$A=\operatorname{diag}(1,1,-2)$, $S=E_{13}$ and $U=E_{32}$. Then
\begin{align}
[A,S]=3S,\quad [A,U]=-3U,\quad
[S,U]=E_{12}=:Z,\quad [S,Z]=[U,Z]=0.
\end{align}
The operator $\ad Z$ is nilpotent.
Theorem \ref{thm:split-heis} therefore treats $X=A$,
$X=A+E_{12}$, and
$X=A+\vartheta(E_{12}-E_{21})$ for every real $\vartheta$.
For the second generator, the nilpotent component
$E_{12}$ commutes with both $S,U$.
For the third, the elliptic component commutes with
$A$ but rotates the chosen root directions, so the
rotating argument is needed.
For other commuting Jordan components, the extraction
in Lemma \ref{lem:walltriple} supplies an admissible pair.
On a compact irreducible quotient of
$\mathrm{PSL}_2(\mathbb R)^2$ with $X=(A,0)$,
Theorem \ref{thm:split-product} instead uses a split
direction in the second factor.
Theorem \ref{thm:all-proper-rankone} also permits a
nonzero nilpotent component of the generator in that factor.

\section{Rank-one quotients and reduction by compact rotations}\label{sec:rankone-angular}

We now treat the simple real-rank-one case.
Exponential mixing on three-dimensional quotients follows from
Dong \cite{Dong}, Bowen--Ruelle \cite{BR75}, and
Tsujii--Zhang \cite{TZ23}.
In higher dimensions, the compact centralizer of the split
generator acts on the root directions.
We first factor fixed full averages through line averages and then
use angular derivatives of the phase associated with \eqref{eq:twoword}
to obtain cancellation.
When the required derivatives vanish, Lemmas \ref{zero} and
\ref{lem:speedconj} replace the speed by its compact average through
a smooth conjugacy. This reduces the remaining problem to invariant
speeds on complex, quaternionic, exceptional, and real hyperbolic
frame quotients.

For the restricted-root multiplicities we use
\cite[Appendix A, Table 1]{AH23}. In that reference $K$ denotes a
maximal compact subgroup and $M$ its split compact centralizer.
We denote the maximal compact subgroup by $K_{\max}$ and use
$K=Z_{K_{\max}}(A)^0$ for the identity component of that
centralizer. Only the Lie-algebra data from that table are used here.

\subsection{The three-dimensional quotient}\label{sec:three}
\begin{proposition}[The locally $\mathrm{SL}_2(\R)$ case]\label{prop:dimensionthree}
Let $G$ be connected with Lie algebra $\mathfrak{sl}_2(\R)$, let $\Gamma<G$ be a cocompact lattice,
and suppose $X\in\Lie(G)$ has nonzero stable and unstable algebras. For every strictly positive
smooth $\tau$ on $M=\Gamma\backslash G$ the flow of $X/\tau$ satisfies \eqref{mix} for
$d\mu=\tau\,dm/m(\tau)$, where $m$ is Haar probability.
\end{proposition}
\begin{proof}
We apply the theorem of Tsujii and Zhang \cite{TZ23} on the compact
three-manifold $M$. Left multiplication by $\Gamma$ is free even if
$\Gamma$ contains torsion, since $\gamma g=g$ implies $\gamma=e$.

An element of $\mathfrak{sl}_2(\R)$ with nonzero real adjoint
weights is hyperbolic semisimple. Its two root lines have
opposite nonzero weights, and together with $\mathbb RX$ they
span the Lie algebra. The corresponding homogeneous fields
therefore give an Anosov splitting of $TM$.
Write $\phi_t$ for the flow generated by $X/\tau$.
Under this time change, the strong stable and unstable bundles
become graphs over the original strong bundles in the flow
direction; see \cite[Theorem 1.2 and Section 3]{Dong}.
Moreover, \eqref{eq:time-change} gives
\begin{align}
\frac{t}{\tau_{\max}}\leq\vartheta(x,t)
\leq\frac{t}{\tau_{\min}},\quad t\geq0.
\end{align}
Thus exponential contraction in homogeneous time remains
exponential in the new time parameter. The center bundle is
still the one-dimensional flow direction, so $\phi_t$ is Anosov.
To see that it is topologically mixing, observe first that opposite
root vectors and their bracket span
$\mathfrak{sl}_2(\R)$. Lemma \ref{lem:active-factors} therefore gives
accessibility of the homogeneous flow. If a finite-center model is
needed, use the exact identification of homogeneous spaces in
Lemma \ref{lem:active-factors}, obtained by quotienting both $G$
and $\Gamma$ by $\Gamma\cap Z(G)$. It retains the given speed,
all observables and their correlations. Dong's theorem
\cite[Theorem 1.1]{Dong} therefore applies to every positive smooth speed and
gives mixing of the smooth invariant probability
\eqref{eq:measure}. Under inversion
$\Gamma g\mapsto g^{-1}\Gamma$, right translation by
$\exp(tX)$ becomes left translation by $\exp(-tX)$, and the
speed is pulled back by the same diffeomorphism. It remains positive
and smooth, so the translation convention in that reference causes
no restriction. This measure has
full support. Consequently, for nonempty open sets $U,V$,
\begin{align}
 \mu(U\cap\phi_{-t}V)\to\mu(U)\mu(V)>0.
\end{align}
The intersection is nonempty for every sufficiently large $t$,
which is precisely topological mixing.

Let $E^u_\phi$ be the unstable bundle of the changed flow
and define its unstable geometric potential by
\begin{align}
F^u(x)=-\left.\frac{d}{dt}\right|_{t=0}
       \log\left|\det(D\phi_t|_{E^u_\phi(x)})\right|.
\end{align}
Bowen--Ruelle's Lemma \cite[Lemma 4.1]{BR75} gives the H\"older regularity of this potential. 
The whole manifold is a transitive hyperbolic invariant set,
and hence a basic set in the terminology of \cite{BR75}.
Let $\mu_{F^u}$ be the equilibrium state for $F^u$.
By \cite[Theorem 5.1 and Remark 5.2]{BR75}, time averages
of continuous functions converge to their $\mu_{F^u}$ integrals
for almost every point with respect to smooth volume.
The measure $\mu$ in \eqref{eq:measure} is equivalent to smooth
volume and is ergodic by the mixing already proved.
Birkhoff's theorem identifies the same time averages with
the corresponding $\mu$ integrals. Hence $\mu=\mu_{F^u}$.

We have verified the hypotheses of \cite[Theorem 1.1]{TZ23}. Fix
$0<\alpha<1$ and a decay rate $\kappa>0$ supplied by that theorem
for $C^\alpha$ observables. To make the norm dependence explicit,
first take real-valued tests in the Banach space
$\mathcal B=C^\alpha(M,\R)$ and put
\begin{align}
B_t(f,g)=e^{\kappa t}\Corr_\mu(f,g;t),\quad t\ge0.
\end{align}
The theorem gives $\sup_{t\geq0}|B_t(f,g)|<\infty$ for every
fixed $f,g\in\mathcal B$.
For fixed $f$, the uniform boundedness principle applied to
the continuous linear functionals $g\mapsto B_t(f,g)$ gives
\begin{align}
\sup_{t\geq0}\sup_{\|g\|_{\mathcal B}\leq1}|B_t(f,g)|<\infty.
\end{align}
Define $\mathcal T_t:\mathcal B\to\mathcal B^*$ by
$(\mathcal T_tf)(g)=B_t(f,g)$.
Each $\mathcal T_t$ is bounded, since
$|\Corr_\mu(f,g;t)|\leq2\|f\|_{C^0(M)}\|g\|_{C^0(M)}$.
The preceding estimate states that
$\sup_t\|\mathcal T_tf\|_{\mathcal B^*}<\infty$ for each $f$.
A second application of the uniform boundedness principle
therefore gives $\sup_t\|\mathcal T_t\|_{\mathcal B\to\mathcal B^*}<\infty$.
It follows that
\begin{align}
 |\Corr_\mu(f,g;t)|\leq C_{\alpha,\kappa} e^{-\kappa t}
       \|f\|_{C^\alpha}\|g\|_{C^\alpha},\quad t\ge0,
\end{align}
with $C_{\alpha,\kappa}$ independent of the tests. Decomposition into real and
imaginary parts gives the same estimate for complex tests, after
changing $C_{\alpha,\kappa}$. Choose an integer $r>\dim M/2+\alpha$.
The continuous embedding $H^r(M)\hookrightarrow C^\alpha(M)$
then gives \eqref{mix} for $t\ge0$. Finally, invariance of $\mu$
gives
$\Corr_\mu(f,g;-t)=\overline{\Corr_\mu(g,f;t)}$,
which also proves the estimate for negative times.
\end{proof}

\subsection{Angular derivatives and compact averaging}
\label{sec:angular-real}

In this subsection, the ambient group is connected and simple
of real rank one and has no compact factor. The compact lattice
quotient is taken in its finite-center model.
We write $X=A+E$, where $A$ is nonzero hyperbolic and $E$
is elliptic with $[A,E]=0$.
This exhausts the Jordan possibilities in this setting:
the centralizer of $A$ has Lie algebra $\mathbb RA\oplus\mathfrak k$,
with $\mathfrak k$ compact. Every element of this algebra is
semisimple, so the nilpotent Jordan component commuting with $A$
must be zero.
Choose a compatible Cartan involution $\vartheta$, so that
$\vartheta A=-A$, and a maximal compact subgroup $K_{\max}$
with $E\in\mathfrak k=\Lie(Z_{K_{\max}}(A)^0)$.
After a positive constant rescaling of time, the maximal
positive restricted weight of $A$ is $1$.

Choose a nonzero vector $S$ of weight $1$.
Then $\vartheta S$ has weight $-1$, and
$[S,\vartheta S]$ commutes with $A$.
It also belongs to the negative eigenspace of $\vartheta$,
because $\vartheta[S,\vartheta S]=-[S,\vartheta S]$.
The intersection of that eigenspace with the centralizer of
$A$ is the line $\mathbb RA$, so write
$[S,\vartheta S]=c_S A$.
If $B_{\mathfrak g}$ denotes the Killing form, its invariance gives
\begin{align}
c_SB_{\mathfrak g}(A,A)
=B_{\mathfrak g}([S,\vartheta S],A)
=B_{\mathfrak g}(S,[\vartheta S,A])
=B_{\mathfrak g}(S,\vartheta S)<0.
\end{align}
Since $B_{\mathfrak g}(A,A)>0$, we have $c_S<0$.
Taking $U=2\vartheta S/c_S$ yields
\begin{align}\label{eq:angular-normalized-pair}
[A,S]=S,\quad [A,U]=-U,\quad [S,U]=2A.
\end{align}
Thus $S,U,2A$ generate a real $\mathfrak{sl}_2$.
The maximal positive and negative root spaces are central
in their respective horospherical Lie algebras: a bracket
with another weight of the same sign would have absolute
weight greater than the maximal weight. 
These normalizations fix the constants in
the four-factor identity \eqref{eq:twoword}. 
They impose no invariance of $\tau$ 
under the subgroup generated by $S$ and $U$.

\subsubsection{Factoring a fixed full average}
The root pair may vary with the frequency. We therefore first
factor one fixed full horospherical average along every possible
root line, with uniform bounds on the exterior factors.

\begin{lemma}[A fixed full average and its line factors]\label{lem:angular-factors}
On a connected simply connected nilpotent horospherical group $N$, every smooth compactly supported
probability density $\rho$ factors, in each unit direction $v$, as $\rho=k_v*d^{\mathrm
l}_v=d^{\mathrm r}_v*k_v$ for the same compactly supported one-dimensional convolution-square
probability $k$ pushed to that direction, and finite signed densities $d^{\mathrm l}_v,d^{\mathrm
r}_v$ of uniformly bounded $L^1$ norms. The signed densities need
not have compact support. A fixed norm on $\Lie(N)$ defines the unit
directions, and uniformity refers to their unit sphere for the fixed $\rho$.
The support of $k$ can be made arbitrarily small. This
factorization holds in any unitary weighted translation representation on $L^2$ that acts
isometrically on $L^\infty$.
\end{lemma}

\begin{proof}
We construct an inverse to a one-dimensional convolution
operator and apply it on either side of $\rho$.
Fix $l>0$, put $r=e^{-l}$, and define
\begin{align}
j(t)=\frac{e^{-t}{\bf1}_{[0,l]}(t)}{1-r},\quad
\check j(t)=j(-t),\quad k=j*\check j.
\end{align}
Both $j$ and $k$ are nonnegative probability densities on
$\R$, and $k$ is even, bounded, and supported on $[-l,l]$.
With the convention $\widehat j(\xi)=\int_\R e^{-it\xi}j(t)\,\rd t$,
direct integration gives
\begin{align}\label{eq:angular-line-fourier}
\widehat j(\xi)
=\frac{1-re^{-il\xi}}{(1-r)(1+i\xi)},\quad 
\widehat k(\xi)
=\frac{(1-re^{-il\xi})(1-re^{il\xi})}
{(1-r)^2(1+\xi^2)}.
\end{align}
Consider the distribution on $\R$
\begin{align}
\ell=(1-r)^2\sum_{i,j\geq0}r^{i+j}
(1-\partial_t^2)\delta_{(i-j)l}.
\end{align}
The geometric weights make this series a well-defined
distribution. Summing its Fourier transform gives
\begin{align}
\widehat\ell(\xi)
=(1-r)^2(1+\xi^2)\sum_{i,j\geq0}r^{i+j}e^{-i(i-j)l\xi}\quad 
=\frac{(1-r)^2(1+\xi^2)}{(1-re^{-il\xi})(1-re^{il\xi})}.
\end{align}
Thus \eqref{eq:angular-line-fourier} implies
$k*\ell=\ell*k=\delta_0$ as distributions on $\R$.

For a unit vector $v\in\Lie(N)$, push $k$ and $\ell$ forward
by $t\mapsto\exp(tv)$, obtaining $k_v$ and $\ell_v$.
The exponential map is a diffeomorphism on $N$, so this
one-parameter subgroup is a copy of the additive group $\R$.
Consequently,
\begin{align}\label{eq:angular-line-inverse}
k_v*\ell_v=\ell_v*k_v=\delta_e.
\end{align}
Set $d_v^{\mathrm l}=\ell_v*\rho$ and
$d_v^{\mathrm r}=\rho*\ell_v$.
To show that these distributions are integrable densities,
define the differentiations on densities by
\begin{align}
L_v\rho(x)=\left.\frac{\rd}{\rd t}\right|_{t=0}\rho(\exp(tv)x),\quad 
R_v\rho(x)=\left.\frac{\rd}{\rd t}\right|_{t=0}\rho(x\exp(tv)).
\end{align}
Differentiating convolution with the point masses gives
\begin{align}
d_v^{\mathrm l}
&=(1-r)^2\sum_{i,j\geq0}r^{i+j}
\delta_{\exp((i-j)lv)}*(\rho-L_v^2\rho),\nonumber\\
d_v^{\mathrm r}
&=(1-r)^2\sum_{i,j\geq0}r^{i+j}
(\rho-R_v^2\rho)*\delta_{\exp((i-j)lv)}.
\end{align}
The shifts commute with differentiation in the $v$ direction
because they lie in the same one-parameter subgroup.
Write $\rd n$ for Haar measure on $N$.
Left and right translations preserve the $L^1(N,\rd n)$ norm,
since $N$ is unimodular. Since
$(1-r)^2\sum_{i,j\geq0}r^{i+j}=1$, both series converge
absolutely in $L^1(N,\rd n)$, and
\begin{align}\label{eq:angular-factor-norms}
\|d_v^{\mathrm l}\|_{L^1(N,\rd n)}
&\leq\|\rho\|_{L^1(N,\rd n)}
+\|L_v^2\rho\|_{L^1(N,\rd n)},\nonumber\\
\|d_v^{\mathrm r}\|_{L^1(N,\rd n)}
&\leq\|\rho\|_{L^1(N,\rd n)}
+\|R_v^2\rho\|_{L^1(N,\rd n)}.
\end{align}
These upper bounds are uniform on the unit sphere: the
coefficients of $L_v^2$ and $R_v^2$ depend continuously on
$v$, and $\rho$ has fixed compact support.

Convolution by the probability $k_v$ is continuous on
$L^1(N,\rd n)$. We may therefore use
\eqref{eq:angular-line-inverse} in the preceding convergent
series to obtain
\begin{align}
k_v*d_v^{\mathrm l}=(k_v*\ell_v)*\rho=\rho,\quad 
d_v^{\mathrm r}*k_v=\rho*(\ell_v*k_v)=\rho.
\end{align}
Only associativity is used; the order of the factors is retained.

For the representations in the statement, write
$\pi(a)=\int_N a(n)\pi(n)\,\rd n$ for an integrable density.
The isometry assumptions give
\begin{align}
\|\pi(a)\|_{L^2(m)\to L^2(m)}\leq\|a\|_{L^1(N,\rd n)},\quad 
\|\pi(a)\|_{L^\infty(m)\to L^\infty(m)}\leq\|a\|_{L^1(N,\rd n)}.
\end{align}
The representation law and Fubini's theorem imply
$\pi(a*b)=\pi(a)\pi(b)$. Thus the two factorizations also
hold as bounded-operator identities.
Moreover, $\pi(k_v)=\pi(j_v)\pi(j_v)^*$ is a positive
self-adjoint contraction on $L^2(m)$, and it is a contraction
on $L^\infty(m)$.
Here $j_v$ is the pushforward of $j(t)\,\rd t$.
The support of $k_v$ can be made arbitrarily small by
decreasing $l$, uniformly for unit $v$.

The factors $d_v^{\mathrm l},d_v^{\mathrm r}$ need not have
compact support. Their $L^1$ bounds suffice on the imaginary
axis, where the weighted translations are isometries.
For complex frequencies we retain the original average
with its smooth compactly supported density $\rho$.
The auxiliary line density $k$ is only bounded; no derivative
of $k$ will be used below. The later differentiations move
the basepoint and root direction while leaving the scalar
line parameters, and hence $k$, unchanged. 

Thus, we establish both factorizations of $\rho$,
with the same line density $k$ and uniformly bounded
$L^1(N,\rd n)$ norms of $d_v^{\mathrm l},d_v^{\mathrm r}$,
together with the corresponding bounded-operator identities.
Since the support of $k$ can be chosen arbitrarily small,
all assertions of the lemma are proved.
\end{proof}

\subsubsection{Cancellation from a compact derivative}
\begin{proposition}[Cancellation from compact derivatives]\label{prop:rotating-lorentz}
Let $G$ be connected with noncompact simple Lie algebra of real rank one and finite center,
$M=\Gamma\backslash G$ a compact lattice quotient with Haar probability $m$, and $A\in\mathfrak g$
nonzero hyperbolic. Choose a compatible maximal compact subgroup $K_{\max}$, put
$K=Z_{K_{\max}}(A)^0$, and let $E\in\mathfrak k=\operatorname{Lie}(K)$, $X=A+E$. Normalize the
positive maximal split weight to $1$ by a constant rescaling. Let $\tau\in C^\infty(M,(0,\infty))$,
$f=\tau-m(\tau)$ and $Q\in\mathfrak k$ with $[Q,E]=0$. In this proposition $a_t=\exp(tX)$ and
$D_h^X=\int_{\R}R_{a_t}h\,\rd t$ distributionally for smooth centered $h$. A normalized pair $S,U$ lies
in the maximal positive and negative root spaces with $[A,S]=S$, $[A,U]=-U$, $[S,U]=2A$. Each of the
following conditions implies that some fixed sufficiently small smooth symmetric probability
densities on the full unstable and stable groups have $\|T_{ib}\|_{L^\infty(m)\to
L^2(m)}=O((2+|b|)^{-\rho})$ for some $\rho>0$, with $T_z=H_{u,z}H_{s,z}$. Consequently \eqref{mix}
holds for $X/\tau$ and $\tau m/m(\tau)$.
\begin{enumerate}[label=\textup{(\roman*)},leftmargin=2em]
\item For some normalized pair $S,U$, either $U^2S D_{Qf}^X$ or
$S^2U D_{Qf}^X$ is nonzero. When $E=0$, one may also take a short-root
pair in a split $\mathfrak{sl}_2$ containing $A$. In this case
normalize the chosen positive weight to $1$ in place of the maximal
weight and require $[A,S]=S$, $[A,U]=-U$, $[S,U]=2A$ in that
normalization.
\item $Q=E$ and $E D_f^X\ne0$.
\item The group is locally $\mathrm{SO}_0(n,1)$, $n\ge3$, $E=0$, and $Q D_f^A\ne0$ for a
generator $Q$ of rotation in a two-plane of the transverse $\mathbb R^{n-1}$.
\end{enumerate}
If $E D_f^X=0$ the speed is smoothly $X$-cohomologous to its positive average over the compact
closure of $\exp(\mathbb R E)$. The corresponding time changes are smoothly conjugate.
\end{proposition}
\begin{proof}
We first turn the distributional conditions into continuous
functions. The variation of one such function controls a derivative
of the Gauss phase. The last part of the argument passes from two
root lines to fixed densities on the full horospherical groups,
as required by Proposition \ref{prop:physical-criterion}.

 Abbreviate $D=D^X$, put $g=Q\tau$, and write
$m_s=\exp(sQ)$. For a normalized pair $w=(S_w,U_w)$, set
$w(t)=\Ad(\exp(-tE))w$, with the adjoint action applied to
both vectors. Since $Q\in\mathfrak k$ and $[Q,E]=0$, we have
$[Q,A]=[Q,X]=0$. Consequently $Q$ commutes with every
$R_{a_t}$. Haar invariance also gives $m(Q\tau)=0$.
Using the distributional integral
\eqref{eq:correlation-distribution}, we obtain
\begin{align}\label{eq:angular-commuting-distribution}
D_g=D_{Qf}=QD_f,\quad XD_g=0.
\end{align}
For example, after pairing with a smooth test $\varphi$,
the first identity follows by moving $Q$ to $-Q\varphi$
and using $QR_{a_t}=R_{a_t}Q$.
The estimate \eqref{coeff} makes these scalar integrals
absolutely convergent.

For a real homogeneous field $V$, write
\begin{align}
\Delta_V(r)=R_{\exp(rV)}+R_{\exp(-rV)}-2I.
\end{align}
Define the two profiles by
\begin{align}\label{eq:angular-profiles}
P_w^+=\Delta_{U_w}(1)S_wD_g,\quad
P_w^-=\Delta_{S_w}(1)U_wD_g.
\end{align}
We show that these distributions are continuous functions.
The covariance of right translations gives
\begin{align}\label{eq:angular-profile-integrand}
\Delta_{U_w}(1)S_wR_{a_t}g
=e^{-t}R_{a_t}\Delta_{U_{w(t)}}(e^t)S_{w(t)}g.
\end{align}
For any smooth function $h$, the fundamental theorem of
calculus applied twice gives
\begin{align}
\Delta_V(r)h
&=\int_{-|r|}^{|r|}(|r|-|s|)R_{\exp(sV)}V^2h\,\rd s,\nonumber\\
\|\Delta_V(r)h\|_{L^\infty(m)}
&\leq\min\{4\|h\|_{L^\infty(m)},
r^2\|V^2h\|_{L^\infty(m)}\}.
\end{align}
Let $\mathcal W$ be any fixed compact family of normalized
pairs invariant under the compact closure of
$\Ad(\exp(\R E))$.
Apply the first bound when $t\geq0$ and the second when
$t\leq0$ in \eqref{eq:angular-profile-integrand}. This gives
\begin{align}\label{eq:angular-profile-tail}
\|\Delta_{U_w}(1)S_wR_{a_t}g\|_{L^\infty(m)}
\leq C_{Q,\mathcal W}e^{-|t|},
\quad w\in\mathcal W,\quad t\in\R.
\end{align}
Thus the integral defining $P_w^+$ converges uniformly on
$M$, uniformly for $w\in\mathcal W$.
Its integrand is continuous in $(x,w)$, so $P_w^+$ is
continuous in $x$ and depends continuously on $w$ in
$L^\infty(m)$. Each integrand has Haar mean zero, and hence
$m(P_w^+)=0$.
For $P_w^-$ the transported integrand is
$e^tR_{a_t}\Delta_{S_{w(t)}}(e^{-t})U_{w(t)}g$.
Using the two bounds on the opposite time half-lines proves
the same conclusions for $P_w^-$.
To prove condition (ii), suppose that both profiles vanish
for every pair in the compact orbit of an initial pair under
the closure of $\Ad(\exp(\R E))$.
Since $R_{a_t}D_g=D_g$, conjugating \eqref{eq:angular-profiles}
by $R_{a_t}$ gives
\begin{align}\label{eq:angular-profile-scaling}
R_{a_t}P_w^+
=e^t\Delta_{U_{w(-t)}}(e^{-t})S_{w(-t)}D_g,\quad 
R_{a_t}P_w^-=e^{-t}\Delta_{S_{w(-t)}}(e^t)U_{w(-t)}D_g.
\end{align}
Both left-hand sides vanish. As $t$ varies, $e^t$ and
$e^{-t}$ cover all positive displacements, and the maps
$w\mapsto w(-t)$ preserve this compact orbit.
Thus both centered differences on the right vanish for
every positive displacement and every pair in the orbit.
For a distribution $T$ and a smooth test $\varphi$,
\begin{align}
\left\langle r^{-2}\Delta_V(r)T,\varphi\right\rangle
=\left\langle T,r^{-2}\Delta_V(r)\varphi\right\rangle
\to\langle T,V^2\varphi\rangle
=\langle V^2T,\varphi\rangle.
\end{align}
Here $r^{-2}\Delta_V(r)\varphi\to V^2\varphi$ in every
smooth norm. Dividing the vanishing differences by $r^2$
and letting $r\to0$ therefore gives
\begin{align}\label{eq:angular-zero-detectors}
U_w^2S_wD_g=S_w^2U_wD_g=0.
\end{align}
The first identity says $U_w(U_wS_wD_g)=0$.
For every smooth test $\varphi$, the derivative of
$r\mapsto\langle R_{\exp(rU_w)}U_wS_wD_g,\varphi\rangle$
is therefore zero. Hence $U_wS_wD_g$ is invariant under
$R_{\exp(rU_w)}$ for every $r\in\mathbb R$.
We now show that this invariant distribution is zero.
The two transport factors cancel, giving
\begin{align}\label{eq:angular-balanced-integral}
U_wS_wD_g
=\int_\R R_{a_t}U_{w(t)}S_{w(t)}g\,\rd t
\end{align}
in distributions. The functions $U_{w(t)}S_{w(t)}g$ have
zero Haar mean and uniformly bounded smooth norms.

In a basis ordered by restricted weights, $\Ad(\exp(sU_w))$
is block triangular with identity diagonal blocks.
The diagonal blocks of $\Ad(a_t)$ are
$e^{\lambda t}\Ad(\exp(tE))|_{\mathfrak g_\lambda}$.
The compact factor has eigenvalues of modulus one.
Since the weights include $1$ and $-1$, the spectral radius
of $\Ad(\exp(sU_w)a_t)$ is at least $e^{|t|}$.
Equation \eqref{eq:adjoint-distance} therefore gives
\begin{align}\label{eq:angular-unipotent-distance}
d(e,\exp(sU_w)a_t)\geq c|t|,
\quad s,t\in\R.
\end{align}
For each fixed $t$, this distance also tends to infinity
as $|s|\to\infty$: by Section \ref{subsec:jordan},
$\ad U_w$ is nilpotent and nonzero, so
$e^{s\ad U_w}$ is a nonconstant matrix polynomial whose
norm tends to infinity as $|s|\to\infty$.

Consequently, for every smooth test $\varphi$,
\eqref{coeff} and \eqref{eq:angular-unipotent-distance} give
\begin{align}
\left|
\left\langle R_{\exp(sU_w)a_t}
U_{w(t)}S_{w(t)}g,\varphi\right\rangle
\right|
\leq C_{Q,\mathcal W,\varphi}e^{-c'|t|},
\end{align}
and the pairing tends to zero as $|s|\to\infty$ for each
fixed $t$. If $\varphi$ is not centered, subtract its mean;
the integrand has zero mean.
Dominated convergence in \eqref{eq:angular-balanced-integral}
now yields
\begin{align}\label{eq:angular-weak-unipotent-limit}
\left\langle R_{\exp(sU_w)}U_wS_wD_g,\varphi\right\rangle
\to0\quad\text{as }|s|\to\infty.
\end{align}
But this pairing is independent of $s$ by
\eqref{eq:angular-zero-detectors}. Hence $U_wS_wD_g=0$.
Applying the same argument to $S_wU_wD_g$ and translations
by $\exp(sS_w)$ proves
\begin{align}\label{eq:angular-balanced-zero}
U_wS_wD_g=S_wU_wD_g=0.
\end{align}
Subtracting the identities in \eqref{eq:angular-balanced-zero}
and using $[S_w,U_w]=2A$ gives $AD_g=0$.
In condition (ii), $Q=E$, so \eqref{eq:angular-commuting-distribution}
and $X=A+E$ imply
\begin{align}
Q^2D_f=QD_g=(X-A)D_g=0.
\end{align}
For any smooth test $\varphi$, define
$F_\varphi(s)=\langle R_{m_s}D_f,\varphi\rangle$.
Then $F_\varphi''(s)=\langle R_{m_s}Q^2D_f,\varphi\rangle=0$,
so $F_\varphi$ is affine.
It is bounded on $\R$, because $m_s$ lies in a compact group
and the corresponding translates of $\varphi$ are bounded
in every smooth norm. Thus $F_\varphi$ is constant and
$\langle QD_f,\varphi\rangle=F_\varphi'(0)=0$.
This contradicts condition (ii).
For condition (i), vanishing of both profiles on the
elliptic orbit of the pair in that condition would give
\eqref{eq:angular-zero-detectors} for that pair, directly
contradicting its hypothesis.
Hence in either case at least one profile is nonzero
for a suitable initial pair.
For the third criterion, work in the real Lorentz subgroup on the chosen transverse two-plane
together with the split axis and the time coordinate, which is locally
$\mathrm{SO}_0(3,1)\simeq\mathrm{PSL}_2(\mathbb C)$. Its transverse circle is generated by $Q$.
Assume that the profiles vanish for every pair on the circle through a real split slice of this
subgroup. The preceding weak-escape argument gives $U_wS_wD_g=S_wU_wD_g=0$ on the entire circle,
also when the full quotient has dimension greater than that of the subgroup. In the complexified
real Lie algebra $\mathfrak{sl}_2(\mathbb C)_{\mathbb R}\otimes_{\mathbb R}\mathbb C\cong
\mathfrak{sl}_2(\mathbb C)\oplus\mathfrak{sl}_2(\mathbb C)$ write $e_j,f_j,h_j=[e_j,f_j]$ for the
two triples. In the natural isomorphism a real Lie algebra matrix $Z$ maps to $(Z,\overline Z)$, so
for an angular parameter $\omega$ the root directions are
\begin{align}
S_w=e^{i\omega}e_1+e^{-i\omega}e_2,\quad U_w=e^{-i\omega}f_1+e^{i\omega}f_2.
\end{align}
Expanding the first identity in \eqref{eq:angular-balanced-zero}
as a function of $\omega$ gives
\begin{align}
0=U_wS_wD_g
=\bigl(f_1e_1+f_2e_2
+e^{2i\omega}f_2e_1+e^{-2i\omega}f_1e_2\bigr)D_g.
\end{align}
After pairing with any smooth test and integrating against
$e^{\pm2i\omega}$, the nonconstant Fourier coefficients give
\begin{align}\label{eq:angular-lorentz-cross-terms}
f_2e_1D_g=f_1e_2D_g=0.
\end{align}
Set $T=f_1e_1D_g$. Since the two $\mathfrak{sl}_2$ factors
commute, \eqref{eq:angular-lorentz-cross-terms} implies
$f_2T=f_1f_2e_1D_g=0$.
Also $f_1e_1$ has split weight zero. Since $E=0$ in
condition (iii), it commutes with $R_{\exp(tA)}$, and
\begin{align}
T=\int_\R R_{\exp(tA)}(f_1e_1g)\,\rd t.
\end{align}
This is a distributional integral with smooth centered input.

Let $u_z$ be the lower unipotent in this
$\mathrm{SL}_2(\mathbb C)$ subgroup, parameterized by
$z=x+iy\in\mathbb C$. For a smooth test $\varphi$, put
$F_\varphi(z)=\langle R_{u_z}T,\varphi\rangle$.
This scalar function is smooth, since translations act
smoothly on the test function.
The real generators of its $x$ and $y$ derivatives are
$f_1+f_2$ and $i(f_1-f_2)$, respectively. With the bilinear
distributional pairing this gives
\begin{align}
(\partial_x+i\partial_y)F_\varphi(z)
=2\langle R_{u_z}f_2T,\varphi\rangle=0.
\end{align}
Thus $F_\varphi$ is an entire holomorphic function.
The triangular-matrix argument used for
\eqref{eq:angular-unipotent-distance} gives
$d(e,u_z\exp(tA))\geq c|t|$ uniformly in $z$.
For fixed $t$ the distance tends to infinity as $|z|\to\infty$.
Applying \eqref{coeff} to the preceding integral for $T$
therefore shows that $F_\varphi$ is bounded and that
$F_\varphi(z)\to0$ as $|z|\to\infty$.
Liouville's theorem implies $F_\varphi=0$, so $T=0$.
The constant Fourier coefficient then gives $f_2e_2D_g=0$.
Expanding $S_wU_wD_g=0$ and using the upper unipotent
subgroup proves $e_1f_1D_g=e_2f_2D_g=0$ in the same way.
Consequently $h_1D_g=h_2D_g=0$.

The real angular generator $Q$ is a nonzero real multiple
of $i(h_1-h_2)$, so $QD_g=Q^2D_f=0$.
For each smooth test, the function
$s\mapsto\langle R_{m_s}D_f,\varphi\rangle$ is therefore
affine and bounded. It is constant, giving $QD_f=0$,
contrary to condition (iii).
Thus at least one profile is nonzero for an initial pair
on the indicated circle.

 Use the four-factor product \eqref{eq:twoword} for the
selected real $\mathfrak{sl}_2$ pair $w$, and put
\begin{align}
k=py,\quad v=1+k,\quad
h_k=\operatorname{diag}(v,v^{-1}),\quad\theta=\log|y|.
\end{align}
The diagonal matrix is understood in this $\mathrm{SL}_2$
subgroup; it is determined by $A$ and $k$.
Let $\gamma_k^w(x,\theta)$ denote the signed phase of the
four legs, with the sign convention of \eqref{eq:twoword}.
For a smooth real input $h$, write $\gamma_k^w[h]$ for
the same sum of half-line integrals with $h$ in place of
$\tau$. In particular, $\gamma_k^w=\gamma_k^w[\tau]$.

Fix a pair with a nonzero profile, let
$C_Q=\overline{\exp(\R Q)}$, and let $W$ be its orbit under
$\Ad(C_Q)$. Equip $W$ with the invariant probability $\rd w$
induced by Haar probability on $C_Q$.
The orbit may consist of one point.
On $M\times W$ define
\begin{align}\label{eq:angular-joint-flow}
\Psi_s(x,w)=(xm_s,\Ad(m_{-s})w),\quad
\mathcal EF(x,w)
=\left.\frac{\rd}{\rd s}\right|_{s=0}F(\Psi_s(x,w)).
\end{align}
Both factors preserve their respective measures, so
$\Psi_s$ preserves $\rd m\,\rd w$.

For any leg $n(w)$, put $w_s=\Ad(m_{-s})w$.
Conjugation commutes with exponentiation, hence
$n(w_s)=m_{-s}n(w)m_s$.
Using $[Q,X]=0$, we obtain
\begin{align}\label{eq:angular-joint-evaluation}
(xm_s)n(w_s)a_t=xn(w)a_tm_s,\quad 
(xm_s)a_t=xa_tm_s.
\end{align}
The same identities hold with a product of preceding legs.
Thus differentiating a phase integrand along $\Psi_s$
replaces $\tau$ by $Q\tau$ at each evaluation point.
The difference of its two terms decays exponentially on
the relevant time half-line. The same statement holds
with $Q\tau$ and $Q^2\tau$ in place of $\tau$.
The constants are uniform on the fixed compact sets of
directions and scalar leg parameters.
We may therefore differentiate the half-line integrals in
\eqref{core:eq:stable unstable-cocycle} twice, obtaining
\begin{align}\label{eq:angular-joint-phase}
\mathcal E\gamma_k^w
=\gamma_k^w[Q\tau]=:G_k^w,\quad
\mathcal E^2\gamma_k^w=\gamma_k^w[Q^2\tau].
\end{align}
In particular, we have 
\begin{align}\label{eq:angular-second-joint-bound}
\sup_{w,x,p,y}|\mathcal E^2\gamma_k^w(x,\theta)|
\leq C_{Q,W},
\end{align}
where $p,y$ range over the fixed small supports.
This bound concerns the joint derivative $\mathcal E$;
no derivative of a line density is involved.
Choose a nonnegative smooth function $\chi$ on $W$ with
$\int_W\chi\,\rd w=1$, supported near the selected pair.
We need the estimate \eqref{eq:twosmall} for $G_k^w$,
with constants independent of $w\in\operatorname{supp}\chi$.
Here the input in Corollary \ref{cor:twowindow-rotate} is
$g=Q\tau$, and its auxiliary differential operator is the
identity. The profiles are exactly \eqref{eq:angular-profiles}.

To check this uniformity, let
$C_E=\overline{\Ad(\exp(\R E))}$.
The nonzero profile has positive oscillation, since it is
continuous and has mean zero. Its continuous dependence on
the pair gives neighborhoods $V$ of the identity in $C_E$
and $W_0$ of the selected pair in $W$ on which this oscillation
has a common positive lower bound for all pairs in $VW_0$.
Choose $\operatorname{supp}\chi\subset W_0$.
The opposite profiles have orientations in the compact set
$C_E\overline{W_0}$. As in the proof of
Corollary \ref{cor:twowindow-rotate}, compactness gives a
finite choice of smaller and larger test balls with uniform
separation and derivative bounds.
Moreover, the times at which $\Ad(\exp(tE))$ enters $V$
have bounded gaps. Indeed its image is dense in $C_E$,
and finitely many translates of $V$ cover this compact group.
Thus the bounded changes in the two window times used in
that corollary can be chosen uniformly in $w\in W_0$.
If $C_E$ is trivial, Proposition \ref{prop:twowindow-small}
applies directly with the same test balls after shrinking $W_0$.

Consequently, for fixed $0<\nu<1/2$, there exist
$\epsilon,\eta,r_0>0$ such that, with $B=2+|b|$ and
\begin{align}
I_k=\{\theta:B^{-\epsilon}\leq |p|,|y|\leq r_0,\ py=k\},
\end{align}
on either sign branch, we have
\begin{align}\label{eq:angular-uniform-sublevel}
\int_{I_k}m\{x:|G_k^w(x,\theta)-h(x)|\leq2B^{-\nu}\}
\,\rd\theta
\leq C_{Q,W,\nu}B^{-\eta}
\end{align}
for every $w\in\operatorname{supp}\chi$, every $k\ne0$,
and every measurable real target $h$.
The target may be chosen separately for each fixed $w$.
The width $2B^{-\nu}$ follows from \eqref{eq:twosmall}
by using the two targets $h-B^{-\nu}$ and $h+B^{-\nu}$
and adding their estimates.
Fix smooth symmetric probability densities $k_u,k_s$
on the full horospherical groups, supported as in Lemma \ref{basic}.
For each $w\in W$, apply Lemma \ref{lem:angular-factors}
using the right factorization on $N^u$ and the left
factorization on $N^s$. Denote the line averages by
$A_w$ and $B_w$, respectively. Thus
\begin{align}\label{eq:angular-full-factorization}
H_{u,ib}=D^u_{b,w}A_w,\quad
H_{s,ib}=B_wD^s_{b,w},\quad
T_{ib}=D^u_{b,w}A_wB_wD^s_{b,w}.
\end{align}
The line averages are positive self-adjoint contractions
on $L^2(m)$ and contractions on $L^\infty(m)$.
We may choose their scalar densities, denoted by
$\kappa_u,\kappa_s$, independently of $w$.
To see this, use $K$-invariant norms on the two root spaces.
The lengths of $S_w,U_w$ are then constant on $W$;
passing from unit directions to these vectors only requires
fixed scalar changes of the line parameters.
The factorization lemma is valid for these fixed norms.
Its estimate \eqref{eq:angular-factor-norms} gives
\begin{align}\label{eq:angular-exterior-bounds}
\|D^u_{b,w}\|_{L^2(m)\to L^2(m)}
+\|D^s_{b,w}\|_{L^\infty(m)\to L^\infty(m)}
\leq C_{W,k_s,k_u},
\end{align}
uniformly in $b$ and $w$. The order in
\eqref{eq:angular-full-factorization} puts the two line
averages next to each other without commuting any factors.

We estimate the fourfold product $A_wB_wA_wB_w$ first.
Write $u_r=\exp(rU_w)$ and $s_y=\exp(yS_w)$.
The four-factor identity \eqref{eq:twoword} gives
\begin{align}\label{eq:angular-fixed-endpoint}
u_rs_yu_ps_q=u_ch_ks_a,\quad
c=r+\frac p{1+k},\quad a=q+\frac y{1+k},\quad k=py.
\end{align}
At fixed $a,c,k$, this endpoint is independent of $\theta$.
The cocycle identity separates the signed phase into
the phase $\gamma_k^w(xu_c,\theta)$ and two reference
terms independent of $\theta$.
For fixed $p,y$, the substitutions $r\mapsto c$ and
$q\mapsto a$ are translations. On each branch of fixed
sign of $y$, $y=\operatorname{sgn}(y)e^\theta$ and $p=k/y$,
so $|\rd p\,\rd y|=|\rd k\,\rd\theta|$.
The total parameter measure is therefore
$\rd c\,\rd a\,\rd k\,\rd\theta$.

Discard the parameters with $|p|<B^{-\epsilon}$ or
$|y|<B^{-\epsilon}$.
Since the scalar densities are bounded and compactly
supported, the corresponding operator has
$L^\infty(m)\to L^1(m)$ norm at most
$C_{W,k_s,k_u}B^{-\epsilon}$.
For the remaining parameters write $e=(c,a,k)$ and
\begin{align}\label{eq:angular-internal-kernel}
K_{b,w}(x,e)
=\int_{I_k}e^{ib\gamma_k^w(xu_c(w),\theta)}
\mathfrak a(e,\theta)\,\rd\theta.
\end{align}
Here, extending by zero outside the original supports,
\begin{align}
\mathfrak a(e,\theta)
=\kappa_u\left(c-\frac p{1+k}\right)
\kappa_s(y)\kappa_u(p)
\kappa_s\left(a-\frac y{1+k}\right).
\end{align}
This amplitude is bounded independently of $b,x,w$.
The outer parameter $e$ lies in a fixed compact set
$\mathcal P\subset\R^3$, and $|I_k|\leq C_{\nu,W}\log B$.
The two sign branches can be estimated separately and added.
As in Lemma \ref{lem:heis-kernel}, taking absolute values
removes the input function and the two reference phases.
Thus
\begin{align}\label{eq:angular-fourfold-kernel}
\|A_wB_wA_wB_w\|_{L^\infty(m)\to L^1(m)}
\leq C_{W,k_s,k_u}B^{-\epsilon}
+\int_{\mathcal P}\int_M|K_{b,w}(x,e)|\,\rd m(x)\,\rd e.
\end{align}

Average the last integral against $\chi(w)\,\rd w$ and call
the result $\mathcal I_b$.
Cauchy--Schwarz on the finite measure space
$\mathcal P\times M\times W$ gives
\begin{align}\label{eq:angular-averaged-kernel-square}
\mathcal I_b^2
\leq C_{W,k_s,k_u}
\int_{\mathcal P}\int_W\int_M
\chi(w)|K_{b,w}(x,e)|^2\,\rd m(x)\,\rd w\,\rd e.
\end{align}
Expand the square and, for fixed $w,e$, make the
measure-preserving change of variables $xu_c(w)\mapsto x$.
The phase difference becomes
\begin{align}
\Delta\gamma(x,w)
=\gamma_k^w(x,\theta)-\gamma_k^w(x,\theta').
\end{align}
The change of variables preserves the joint flow
\eqref{eq:angular-joint-flow}, because
$u_c(\Ad(m_{-s})w)=m_{-s}u_c(w)m_s$.
Hence \eqref{eq:angular-joint-phase} gives
\begin{align}
d(x,w):=\mathcal E\Delta\gamma(x,w)
=G_k^w(x,\theta)-G_k^w(x,\theta').
\end{align}
All remaining amplitude dependence on $(x,w)$ is through
the smooth factor $\chi(w)$.

Put $r=B^{-\nu}$ and choose a smooth function
$0\leq\zeta\leq1$, equal to one on $[-1,1]$ and zero
outside $[-2,2]$.
On the part with cutoff $\zeta(d/r)$, use
\eqref{eq:angular-uniform-sublevel} with
$h(x)=G_k^w(x,\theta')$ for each fixed $w,k,\theta'$.
After integration in $\theta'$, this contribution to
\eqref{eq:angular-averaged-kernel-square} is at most
$C_{Q,W,\chi,k_s,k_u,\nu}B^{-\eta}\log B$.

For the complementary part define
$\psi=(1-\zeta(d/r))/d$, setting it to zero where $d=0$.
It is differentiable along the joint flow, and
\eqref{eq:angular-second-joint-bound} gives
\begin{align}
|\psi|\leq C r^{-1},\quad
|\mathcal E\psi|
\leq C_{Q,W}r^{-2}.
\end{align}
Invariance of $\rd m\,\rd w$ under that flow and
$\mathcal Ee^{ib\Delta\gamma}=ibd\,e^{ib\Delta\gamma}$
therefore imply
\begin{align}\label{eq:angular-joint-integration-by-parts}
&\int_{M\times W}\chi(w)(1-\zeta(d/r))e^{ib\Delta\gamma}
\,\rd m\,\rd w\nonumber\\
= {}&-\frac1{ib}\int_{M\times W}
\bigl((\mathcal E\chi)\psi+\chi\mathcal E\psi\bigr)
e^{ib\Delta\gamma}\,\rd m\,\rd w.
\end{align}
The scalar amplitudes are independent of $(x,w)$, so they
produce no further derivatives. For $|b|\geq1$, the absolute
value is bounded by
$C_{Q,W,\chi}|b|^{-1}(r^{-1}+r^{-2})$.
The two internal integrations contribute at most
$C_{\nu,W}(\log B)^2$.
Combining these estimates with
\eqref{eq:angular-averaged-kernel-square} yields
\begin{align}\label{eq:angular-averaged-kernel-bound}
\mathcal I_b
\leq C_{Q,W,\chi,k_s,k_u,\nu}
\left(B^{-\eta}\log B
+B^{-1+2\nu}(\log B)^2\right)^{1/2}.
\end{align}

Since $\chi(w)\,\rd w$ is a probability measure, some
$w\in\operatorname{supp}\chi$ has the last integral in
\eqref{eq:angular-fourfold-kernel} at most $2\mathcal I_b$
(and zero if $\mathcal I_b=0$).
For this $w$, positivity and contractivity of $A_w,B_w$
give, as in Lemma \ref{lem:heis-kernel},
\begin{align}\label{eq:angular-positive-twofold}
\|A_wB_w\|_{L^\infty(m)\to L^2(m)}^4
\leq\|A_wB_wA_wB_w\|_{L^\infty(m)\to L^1(m)}.
\end{align}
For completeness, if $\|v\|_{L^\infty(m)}\leq1$, then
$A_w^2\leq A_w$ and $B_w^2\leq B_w$ as quadratic forms give
\begin{align}
\|A_wB_wv\|_{L^2(m)}^2
&\leq\langle v,B_wA_wB_wv\rangle_m
\leq\|B_wA_wB_wv\|_{L^2(m)},\nonumber\\
\|B_wA_wB_wv\|_{L^2(m)}^2
&\leq\langle B_wv,A_wB_wA_wB_wv\rangle_m
\leq\|A_wB_wA_wB_wv\|_{L^1(m)}.
\end{align}
Here $\|v\|_{L^2(m)}\leq1$ and
$\|B_wv\|_{L^\infty(m)}\leq1$ were used.
These two inequalities prove \eqref{eq:angular-positive-twofold}.

Choose once and for all
\begin{align}
0<\rho'<\min\{\epsilon/4,\eta/8,(1-2\nu)/8\}.
\end{align}
Equations \eqref{eq:angular-fourfold-kernel},
\eqref{eq:angular-averaged-kernel-bound}, and
\eqref{eq:angular-positive-twofold} give a bound by
$C_{Q,W,\chi,k_s,k_u,\nu}B^{-\rho'}$ for the twofold norm,
after absorbing the logarithms.
Applying \eqref{eq:angular-exterior-bounds}, we conclude that
\begin{align}\label{eq:angular-full-power}
\|T_{ib}\|_{L^\infty(m)\to L^2(m)}
&\leq C_{W,k_s,k_u}
\|A_wB_w\|_{L^\infty(m)\to L^2(m)}\nonumber\\
&\leq C_{Q,W,\chi,k_s,k_u,\nu}(2+|b|)^{-\rho'}.
\end{align}
For $|b|<1$, contractivity of the original full averages
gives the same estimate after increasing the constant.
The selected orientation may depend on $b$, but the
densities $k_s,k_u$, and hence $T_{ib}$, were fixed before
that selection. Proposition \ref{prop:physical-criterion}
now proves the asserted exponential mixing conclusion.
When $E=0$, the formulas for transport of the profiles and for the
four-factor product use only the three displayed bracket relations after
normalizing the chosen weight. Rescaling $A$ by a positive constant
rescales $D_{Qf}^A$ by its reciprocal and hence preserves nonvanishing.
Proposition \ref{prop:twowindow-small} supplies the sublevel bound on
the ambient quotient with input $Q\tau$. Joint differentiation uses
$[Q,A]=0$ and rotates the pair together. Lemma \ref{lem:angular-factors}
places the two lines next to one another in the full average even
when they are noncentral in the horospherical groups. This proves (i) for
the short-root pair on the ambient quotient.

 Finally, we take $Q=E$ and suppose $ED_f=0$.
Let $C_E^G=\overline{\exp(\R E)}\subset K$ and define
\begin{align}\label{eq:angular-elliptic-average}
P_Eh(x)=\int_{C_E^G}h(xk)\,\rd k,
\end{align}
where $\rd k$ is Haar probability on this compact group.
The identity $ED_f=0$ implies $R_{\exp(tE)}D_f=D_f$
for every $t$. By continuity of translations on distributions,
$D_f$ is invariant under $C_E^G$, so $P_ED_f=D_f$.
Since this group commutes with $a_t$,
\begin{align}\label{eq:angular-elliptic-zero-distribution}
D_{\tau-P_E\tau}^X
=D_{(I-P_E)f}^X=(I-P_E)D_f^X=0.
\end{align}
The compact averaging may be interchanged with the scalar
distributional integral by \eqref{coeff}, uniformly on
the compact group.
Equation \eqref{eq:variance-distribution} gives zero variance,
and Lemma \ref{zero} supplies $h_0\in C^\infty(M,\R)$ with
\begin{align}\label{eq:angular-first-transfer}
\tau-P_E\tau=Xh_0.
\end{align}
The averaged speed is smooth and satisfies
$P_E\tau\geq\tau_{\min}>0$.
Lemma \ref{lem:speedconj} therefore gives the required smooth
conjugacy and identifies the invariant probabilities.
This proves the last assertion of the proposition.
\end{proof}

\subsubsection{Averaging over the available compact directions}
If the compact derivatives in the preceding proposition vanish,
Lemma \ref{zero} supplies a smooth transfer to an averaged speed.
We identify the available directions in each rank-one family.

\begin{corollary}[Averaging over real frame rotations]\label{cor:lorentz-basic}
Let $G$ be connected and locally isomorphic to $\mathrm{SO}_0(n,1)$, $n\ge3$, and let
$M=\Gamma\backslash G$ be a compact lattice quotient in its finite-center realization. Write $X=A+E$
with $A$ nonzero hyperbolic and $E$ in the Lie algebra of $K=Z_{K_{\max}}(A)^0$ for a compatible
maximal compact $K_{\max}$. For any smooth strictly positive $\tau$ on $M$, either the power bound
of Proposition \ref{prop:rotating-lorentz} holds for a smoothly conjugate time change, giving
\eqref{mix}, or $\tau$ differs from its right $K$-average by $Xh$ for a smooth real $h$. In the
second case the conjugate speed descends to $M/K$.
\end{corollary}

\begin{proof}
Apply Proposition \ref{prop:rotating-lorentz} with $Q=E$.
If $ED_{\tau-m(\tau)}^X\ne0$, condition (ii) proves the result. 
Otherwise, $ED_{\tau-m(\tau)}^X=0$.
Define $\tau_1=P_E\tau$, where $P_E$ is the averaging
operator over $\overline{\exp(\mathbb RE)}$ defined in
\eqref{eq:angular-elliptic-average}.
By \eqref{eq:angular-first-transfer}, there exists
$h_0\in C^\infty(M,\R)$ such that
\begin{align}
\tau-\tau_1=\tau-P_E\tau=Xh_0.
\end{align} 
The speed $\tau_1$ is positive and invariant under
$\exp(\R E)$. For $E=0$, take $P_E=I$ and $h_0=0$.
Put $f_1=\tau_1-m(\tau_1)$.
Since $[A,E]=0$, for every $x,t$ we have
\begin{align}\label{eq:angular-split-physical-input}
(R_{\exp(tX)}\tau_1)(x)
=\tau_1(x\exp(tA)\exp(tE))
=\tau_1(x\exp(tA)).
\end{align}
The stable and unstable groups for $A$ and $X$ coincide,
because the elliptic factor has bounded adjoint action.
Applying \eqref{eq:angular-split-physical-input} at both
$x$ and $xn$ in the canonical half-line integrals gives
\begin{align}\label{eq:angular-split-physical-cocycles}
b_n^{\sigma,X}[\tau_1]=b_n^{\sigma,A}[\tau_1],
\quad n\in N^\sigma,\quad \sigma\in\{s,u\}.
\end{align}
The superscript here indicates which homogeneous generator
is used to define the cocycle.
Consequently the weighted averages, including $T_z$, agree
for these two generators and this speed.

The compact centralizer has Lie algebra
$\mathfrak k\simeq\mathfrak{so}(n-1)$.
Its elementary two-plane rotations $Q_{ij}$ span
$\mathfrak k$. If $Q_{ij}D_{f_1}^A\ne0$ for some pair,
condition (iii) of Proposition \ref{prop:rotating-lorentz},
applied with split generator $A$, gives the power estimate
for $T_{ib}$. By \eqref{eq:angular-split-physical-cocycles}
it is also the required estimate for $X$ and $\tau_1$.
Proposition \ref{prop:physical-criterion} and
Lemma \ref{lem:speedconj} then give \eqref{mix} for the
original speed $\tau$.

Otherwise $Q_{ij}D_{f_1}^A=0$ for every pair.
Differentiating against smooth tests shows that each
$\exp(tQ_{ij})$ fixes $D_{f_1}^A$.
Since these fields span $\mathfrak k$ and $K$ is connected,
the distribution is invariant under $K$.
For any connected compact subgroup $L\subseteq K$, write
\begin{align}\label{eq:angular-compact-average}
P_Lh(x)=\int_Lh(xk)\,\rd k,
\end{align}
where $\rd k$ is Haar probability.
Since $K$ commutes with $A$, its invariance just proved yields
\begin{align}\label{eq:angular-full-zero-distribution}
D_{\tau_1-P_K\tau_1}^A
=(I-P_K)D_{f_1}^A=0.
\end{align}
Lemma \ref{zero}, applied with generator $A$, gives a smooth
real $h_1$ satisfying $Ah_1=\tau_1-P_K\tau_1$.
The right-hand side is invariant under $\exp(\R E)$.
Set $\bar h_1=P_Eh_1$. Because $[A,E]=0$,
\begin{align}\label{eq:angular-second-transfer}
E\bar h_1=0,\quad
A\bar h_1=P_E(Ah_1)=\tau_1-P_K\tau_1,\quad
X\bar h_1=\tau_1-P_K\tau_1.
\end{align}
Moreover, $P_KP_E=P_K$, since $C_E^G\subseteq K$ and
Haar probability on $K$ is right invariant.
Thus the two transfers add to give
\begin{align}\label{eq:angular-combined-transfer}
\tau-P_K\tau=X(h_0+\bar h_1).
\end{align}
The speed $P_K\tau$ is smooth, positive, and right
$K$-invariant, so it defines a function on $M/K$.
Lemma \ref{lem:speedconj} gives the asserted conjugacy.
This completes the proof of the corollary. 
\end{proof}

\begin{corollary}[Compact rotations in nonreduced rank one]\label{cor:bc-angular-basic}
Let $M=\Gamma\backslash G$ be a compact lattice quotient of a connected finite-center group locally
isomorphic to $F_{4(-20)}$ or $\mathrm{Sp}(n,1)$, $n\ge2$. Let $X=A+E$, where $A$ is nonzero
hyperbolic and $E\in\operatorname{Lie}(K)$ for $K=Z_{K_{\max}}(A)^0$ and a compatible maximal
compact $K_{\max}$. Define $K_0=K$ for $F_{4(-20)}$ and for $\mathrm{Sp}(n,1)$ with $n\ge3$. For
$\mathrm{Sp}(2,1)$, let $K_0$ be the compact $\mathrm{Sp}(1)$ factor acting by the same quaternionic
unit on the positive and negative coordinates of the quaternionic line carrying the split Cartan.
For every positive smooth speed $\tau$ on $M$, either the power estimate of
Proposition \ref{prop:rotating-lorentz} holds after a smooth orbit conjugacy, giving \eqref{mix}, or
$\tau$ differs from a positive right $K_0$-invariant speed by $Xh$ for a smooth real $h$.
\end{corollary}

\begin{proof}
We first explain which part of the preceding argument survives
inside a smaller subgroup, and then identify the compact directions
that those subgroups generate. The root multiplicities in the
second part are taken from \cite[Appendix A, Table 1]{AH23}. The
mixing estimates continue to be those on the ambient quotient.

Apply the elliptic averaging alternative of
Proposition \ref{prop:rotating-lorentz}. 
If $ED_{\tau-m(\tau)}^X\ne0$, part (ii) of
Proposition \ref{prop:rotating-lorentz} gives \eqref{mix}.
It remains to consider the case
$ED_{\tau-m(\tau)}^X=0$.
Set
\begin{align}
\tau_1=P_E\tau,\quad f_1=\tau_1-m(\tau_1).
\end{align}
Equation \eqref{eq:angular-first-transfer} then supplies
$h_0\in C^\infty(M,\R)$ such that
\begin{align}
\tau-\tau_1=Xh_0.
\end{align}
For the speed $\tau_1$, identities
\eqref{eq:angular-split-physical-input} and
\eqref{eq:angular-split-physical-cocycles} show that
the time integrals and the stable and unstable cocycles
agree for the generators $X$ and $A$.
Consequently, the phases formed from these cocycles also agree.
We may therefore establish the phase estimates below
using $A$ and then apply them to $X$ with the same speed $\tau_1$.

Consider a connected Lie subgroup of $G$ containing
$\exp(\mathbb RA)$ and locally isomorphic to
$\mathrm{SO}_0(d,1)$ for some $d\geq3$.
Its positive and negative root spaces with respect to
$\ad A$ lie in the ambient horospherical Lie algebras
$\mathfrak n^s$ and $\mathfrak n^u$, respectively.
For an elementary two-plane rotation $Q$ in that subgroup,
the proof of condition (iii) in
Proposition \ref{prop:rotating-lorentz} applies to
$D_{Qf_1}^A$ on the ambient quotient $M$.
The Lie brackets and the complex unipotent calculation
take place in the subgroup, while all distributional
pairings and the estimate \eqref{coeff} remain on $M$.
In particular, the subgroup is not required to have a
compact lattice quotient of its own.

If the subgroup root weight is $\lambda>0$, replace $A$
in that calculation by $A/\lambda$.
Then $D_h^{A/\lambda}=\lambda D_h^A$ and the canonical
cocycles are multiplied by $\lambda$.
Nonvanishing of the derivatives is unchanged, and a power
estimate in the rescaled frequency is a power estimate
in $b$, since $\lambda$ is fixed and positive.
For short ambient roots the chosen lines need not be
central in the full horospherical groups.
The ordered factorization \eqref{eq:angular-full-factorization}
still applies, using the right line factor on $N^u$ and
the left line factor on $N^s$.
It follows that each such $Q$ satisfies $QD_{f_1}^A=0$,
unless \eqref{eq:angular-full-power} holds for the fixed
full averages. In the latter case the equality of cocycles
and Proposition \ref{prop:physical-criterion} give the
required mixing conclusion.
We next identify the compact directions furnished by the
long roots. Put $d_{\rm long}=\dim\mathfrak g_{2\alpha}$,
where $2\alpha$ is the positive long restricted root.
The Lie algebra generated by its two opposite root spaces is
\begin{align}\label{eq:angular-long-root-algebra}
\mathfrak l
=\mathfrak g_{2\alpha}
\oplus[\mathfrak g_{2\alpha},\mathfrak g_{-2\alpha}]
\oplus\mathfrak g_{-2\alpha}.
\end{align}
Indeed the same-sign root spaces commute because $4\alpha$
is absent. The Jacobi identity shows that brackets of the
middle space with either outer space remain in that outer
space, and brackets within the middle space remain in it.
Thus the displayed sum is already a Lie algebra.
It contains $A$ by \eqref{eq:angular-normalized-pair}.

The algebra $\mathfrak l$ is stable under the Cartan
involution $\vartheta$. Write its two Cartan eigenspaces
as $\mathfrak l_{\rm c}$ and $\mathfrak l_{\rm p}$.
The algebra $\mathfrak l_{\rm c}\oplus i\mathfrak l_{\rm p}$
is a compact real form of its complexification, so
$\mathfrak l$ is reductive.
Its center is zero. In fact, a central vector $Z$ commutes
with $A$, so it belongs to the middle space in
\eqref{eq:angular-long-root-algebra}. For root vectors
$V\in\mathfrak g_{2\alpha}$ and $W\in\mathfrak g_{-2\alpha}$,
invariance of the Killing form gives
\begin{align}
B_{\mathfrak g}(Z,[V,W])
=B_{\mathfrak g}([Z,V],W)=0.
\end{align}
This middle space is Cartan-invariant, and the restriction
of $B_{\mathfrak g}$ to it is nondegenerate: if a vector
is orthogonal to the space, pair it with its own Cartan
image and use the positive definiteness of
$-B_{\mathfrak g}(V,\vartheta W)$.
Therefore $Z=0$, proving semisimplicity of $\mathfrak l$.

There is no compact simple ideal in $\mathfrak l$.
Such an ideal would have no nonzero real weight for $\ad A$,
so both generating root spaces would lie in its commuting
complement and could not generate that ideal.
The real rank of $\mathfrak l$ is one: it contains $A$ and
cannot have larger real rank than the ambient algebra.
Since each noncompact simple ideal has positive real rank,
$\mathfrak l$ must be simple.
Its restricted root system is reduced and has multiplicity
$d_{\rm long}$. The rank-one classification in
\cite[(6.107)--(6.110)]{Knapp} therefore gives
\begin{align}\label{eq:angular-long-root-identification}
\mathfrak l\simeq\mathfrak{so}(d_{\rm long}+1,1),\quad
\Lie(Z_{K_{\max}\cap L}(A)^0)
\simeq\mathfrak{so}(d_{\rm long}),
\end{align}
where $L$ denotes the connected subgroup with Lie algebra
$\mathfrak l$. The numerical root multiplicities used next
are those in \cite[Appendix A, Table 1]{AH23}.
For $F_{4(-20)}$ the short and long multiplicities are $8,7$. Thus, the whole compact centralizer Lie
algebra has dimension $52-2(8+7)-1=21$. The long-root Lorentz
algebra is stable under the same Cartan involution and contains the
same split axis. Its compact centralizer $\mathfrak{so}(7)$ is
therefore a subalgebra of the ambient compact centralizer
$\mathfrak k$. Since both have dimension $21$, this inclusion is
an equality. The elementary rotations in the long-root subgroup
consequently span $\mathfrak k$. For $\mathrm{Sp}(n,1)$ the long
multiplicity is $3$. In quaternionic coordinates adapted to $\mathbb H^{1,1}\oplus\mathbb H^{n-1}$
the long-root subgroup acts on the first block and is locally
$\mathrm{Sp}(1,1)\simeq\mathrm{Spin}(4,1)$. Indeed the opposite long-root spaces are the two copies
of $\operatorname{Im}\mathbb H$ in that block. Its compact split centralizer is the factor
$\mathfrak{sp}(1)$ acting by the same unit on the two Cartan coordinates. The other compact ideal
$\mathfrak{sp}(n-1)$ acts on the complementary coordinates and commutes with this subgroup.

For $\mathrm{Sp}(n,1)$ with $n\ge3$, take real matrices on the Cartan coordinates and two distinct
complementary quaternionic coordinates. They give a real $\mathfrak{so}(3,1)$ subalgebra inside
$\mathfrak{sp}(n,1)$ containing the same split axis. Its transverse rotation on the two
complementary coordinates is a nonzero member of $\mathfrak{sp}(n-1)$. Conjugating by
$\mathrm{Sp}(n-1)$ yields further embedded subalgebras of the same kind. 
Let $\mathfrak v$ be the real span of these conjugates.
It is nonzero and invariant under $\Ad(\mathrm{Sp}(n-1))$.
Differentiating this invariance gives
$[\mathfrak{sp}(n-1),\mathfrak v]\subseteq\mathfrak v$,
so $\mathfrak v$ is an ideal.
The simplicity of $\mathfrak{sp}(n-1)$ implies
$\mathfrak v=\mathfrak{sp}(n-1)$.
Together with the long-root subgroup, these rotations
therefore span both ideals
$\mathfrak k=\mathfrak{sp}(1)\oplus\mathfrak{sp}(n-1)$.

If none of these directions gives a power estimate,
the corresponding derivatives of $D_{f_1}^A$ all vanish.
They span $\Lie(K_0)$, so the connected group $K_0$
preserves $D_{f_1}^A$.
Using the compact average \eqref{eq:angular-compact-average},
we obtain
\begin{align}\label{eq:angular-subgroup-zero-distribution}
D_{\tau_1-P_{K_0}\tau_1}^A
=(I-P_{K_0})D_{f_1}^A=0.
\end{align}
The group $K_0$ is normal in $K$: it is either all of $K$
or the connected compact factor specified in the statement.
Consequently $P_{K_0}$ commutes with right translations
by $\exp(tE)$, as follows by the change of variables
$k\mapsto\exp(tE)k\exp(-tE)$ in its Haar integral.
Thus, $\tau_1-P_{K_0}\tau_1$ is elliptic-invariant.

Lemma \ref{zero}, with generator $A$, gives a smooth real
$h_1$ such that $Ah_1=\tau_1-P_{K_0}\tau_1$.
As in \eqref{eq:angular-second-transfer},
$\bar h_1=P_Eh_1$ satisfies
\begin{align}
X\bar h_1=A\bar h_1=\tau_1-P_{K_0}\tau_1.
\end{align}
Adding the first transfer gives
\begin{align}
\tau-P_{K_0}\tau_1=X(h_0+\bar h_1).
\end{align}
The speed $P_{K_0}\tau_1$ is smooth, right $K_0$-invariant,
and at least $\tau_{\min}$.
Lemma \ref{lem:speedconj} proves the claimed conjugacy.
If a power estimate occurred at any earlier step, the same
lemma transfers the resulting mixing estimate to the
original speed. This proves the corollary.
\end{proof}

\begin{corollary}[The derived compact group in complex hyperbolic type]\label{cor:complex-angular-basic}
Let $M=\Gamma\backslash G$ be a compact lattice quotient of a connected finite-center group locally
isomorphic to $\mathrm{SU}(n,1)$, $n\ge3$. Let $A$ be nonzero hyperbolic, $K=Z_{K_{\max}}(A)^0$ in a
compatible maximal compact subgroup $K_{\max}$, and $X=A+E$ with $E\in\mathfrak
k=\operatorname{Lie}(K)$. Write $K'$ for the connected derived subgroup of $K$, with Lie algebra
$\mathfrak k'$. Every positive smooth speed either gives \eqref{mix} or is smoothly $X$-cohomologous
to a positive speed invariant under both $K'$ and $\exp(\mathbb R E)$. If the projection of $E$ to
$\mathfrak k/\mathfrak k'$ is nonzero, this representative is invariant under all of $K$.
\end{corollary}
\begin{proof}
The compact algebra calculation below identifies the directions to
which the short-root version of the angular argument applies. The
analytic input is exactly the subgroup argument proved in
Corollary \ref{cor:bc-angular-basic}. No correlation estimate for
an invariant measure on the subgroup is used.

After elliptic averaging, retain the notation
$\tau_1=P_E\tau$, $\tau-\tau_1=Xh_0$, and
$f_1=\tau_1-m(\tau_1)$.
By \eqref{eq:angular-split-physical-cocycles}, it suffices
to estimate the split phases for $\tau_1$.
Use coordinates $\mathbb C^{1,1}\oplus\mathbb C^{n-1}$.
The real matrices acting on the two Cartan coordinates
and two distinct complementary coordinates give an
embedded $\mathfrak{so}(3,1)$ containing $A$.
Its transverse rotation is
$Q=E_{ij}-E_{ji}$ on the two complementary coordinates;
here $E_{ij}$ denotes the matrix unit.
It is nonzero and belongs to $\mathfrak{su}(n-1)$.

The subgroup argument in the proof of
Corollary \ref{cor:bc-angular-basic} applies to this
subalgebra and to its conjugates by $\mathrm{SU}(n-1)$.
If a power estimate occurs, it transfers to $X$ by
\eqref{eq:angular-split-physical-cocycles} and proves
\eqref{mix} for the original speed.
Otherwise every conjugate of $Q$ annihilates $D_{f_1}^A$.
Their real span is a nonzero adjoint-invariant subspace,
and hence an ideal, of $\mathfrak{su}(n-1)$.
Since $n-1\geq2$, this algebra is simple, so the span
is all of $\mathfrak{su}(n-1)$.

In these coordinates an element of $\mathfrak k$ has the
same scalar $i\theta$ on the two Cartan coordinates and
a block $B\in\mathfrak u(n-1)$ on the complement, with
$2i\theta+\operatorname{tr}B=0$.
Thus $\mathfrak k\simeq\mathfrak u(n-1)$ and
$\mathfrak k'\simeq\mathfrak{su}(n-1)$.
It follows that $D_{f_1}^A$ is invariant under the connected
derived subgroup $K'$.
Commutation of compact averaging with the split flow gives
\begin{align}
D_{\tau_1-P_{K'}\tau_1}^A=(I-P_{K'})D_{f_1}^A=0.
\end{align}
Lemma \ref{zero} yields a smooth real $h_1$ with
$Ah_1=\tau_1-P_{K'}\tau_1$.
Since $K'$ is normal in $K$, the right-hand side is
elliptic-invariant. Therefore $\bar h_1=P_Eh_1$ satisfies
\begin{align}
X\bar h_1=\tau_1-P_{K'}\tau_1,\quad
\tau-P_{K'}\tau_1=X(h_0+\bar h_1).
\end{align}
The speed $P_{K'}\tau_1$ is positive and invariant under
both $K'$ and $\exp(\R E)$.
Lemma \ref{lem:speedconj} gives the required conjugacy.

Finally, the connected compact quotient $K/K'$ has
one-dimensional Lie algebra, so it is a circle.
If the image of $E$ in its Lie algebra is nonzero, the
image of $\exp(\R E)$ is the whole circle.
Every element of $K$ can then be written as a product
of an element of $K'$ and an element of $\exp(\R E)$.
Invariance under both groups implies invariance under $K$,
proving the last assertion. 
\end{proof}

\subsubsection{The remaining compact directions}

A complex hyperbolic plane supplies the central circle left over
in the complex case. Its quaternionic embeddings also supply the
second compact factor in $\mathrm{Sp}(2,1)$.
To describe these compact directions explicitly, we use
a matrix realization of $\mathfrak{su}(2,1)$. 

We first specify the basis and coordinates used in this realization. 
For general background on hyperbolic Hermitian forms
and Witt's theorem, see \cite[Chapter 7, \S 7 and \S 9]{Scharlau85}.
In this paper, Witt coordinates mean the coordinates
relative to the normalized Witt basis specified
in the following definition. 

\begin{definition}
Let $V$ be a three-dimensional complex vector space
equipped with a Hermitian form $\mathcal H$ of signature $(2,1)$.
An ordered basis $(v_1,v_2,v_3)$ is called a normalized {\bf Witt basis} if
\begin{align}\label{eq:angular-witt-form}
\bigl(\mathcal H(v_i,v_j)\bigr)_{i,j=1}^3
=J:=\begin{pmatrix}
0&0&1\\
0&1&0\\
1&0&0
\end{pmatrix}.
\end{align}
Thus $v_1$ and $v_3$ are isotropic:
$\mathcal H(v_1,v_1)=\mathcal H(v_3,v_3)=0$,
while $\mathcal H(v_1,v_3)=1$.
The vector $v_2$ satisfies $\mathcal H(v_2,v_2)=1$
and is orthogonal to both $v_1$ and $v_3$.
For each $v\in V$, we write uniquely
\begin{align}
v=z_1v_1+z_2v_2+z_3v_3,\quad z_1,z_2,z_3\in\mathbb C.
\end{align}
The coefficients $(z_1,z_2,z_3)$ are the
{\bf Witt coordinates} of $v$ relative to this basis.
\end{definition}

In these coordinates, we use the matrix realization
\begin{align}\label{eq:angular-su21-realization}
\mathfrak{su}(2,1)
=\{Z\in\mathfrak{sl}_3(\mathbb C):Z^*J+JZ=0\}.
\end{align}
For the nonzero real split element $A$ in the next lemma,
we choose the basis so that $A=a\operatorname{diag}(1,0,-1)$ for some $a>0$. 

\begin{lemma}[The angular direction in a complex hyperbolic plane]\label{lem:su21-rotation}
Let $G$ be connected with simple real-rank-one Lie algebra and finite
center, $M=\Gamma\backslash G$ a compact lattice quotient,
$A\in\operatorname{Lie}(G)$ nonzero and real split, and $\tau$ any
positive smooth speed. Assume an embedded matrix copy of
$\mathfrak{su}(2,1)$ contains the split axis and its two short restricted
root spaces belong to the positive and negative ambient horospheres. 
In the Witt coordinates specified above, put
$Q=i\operatorname{diag}(1,-2,1)$ on this three-dimensional
complex subspace and $Q=0$ on its complement.
If $QD_f^A\ne0$ for $f=\tau-m(\tau)$,
the $L^\infty(m)\to L^2(m)$ power bound of Proposition \ref{prop:physical-criterion}
holds for the split flow. It also holds for $X=A+E$ if $E$ is elliptic, $[E,A]=0$, and $\tau$ is
right $\exp(\R E)$-invariant, so that the physical and split horospherical phases coincide.
\end{lemma}

\begin{proof}
We reduce the assertion to condition (i) of
Proposition \ref{prop:rotating-lorentz}. The reduction uses an
explicit calculation in $\mathfrak{sl}_3(\mathbb C)$ and the weak
unipotent escape argument derived there from \eqref{coeff}.
All distributions in the proof are on the ambient quotient $M$.
Scale $A$ so that the two short roots have weights $1,-1$.
As in the proof of Corollary \ref{cor:bc-angular-basic},
this fixed rescaling preserves both nonvanishing of the
derivatives and the existence of a power estimate.

Let $\mathfrak l\subset\g$ denote the embedded copy of
$\mathfrak{su}(2,1)$. We use the matrix realization
\eqref{eq:angular-su21-realization}, whose complexification
is $\mathfrak{sl}_3(\mathbb C)$.
Write
\begin{align}
A=\operatorname{diag}(1,0,-1),\quad
e_1=E_{12},\quad e_2=E_{23},\quad
f_1=E_{21},\quad f_2=E_{32},\quad
h_j=[e_j,f_j],\quad j=1,2.
\end{align}
Elements of $\mathfrak l_{\mathbb C}$ act on functions
and distributions by complex-linear extension of the
homogeneous differential operators associated with
$\mathfrak l$.
We also extend $g\mapsto D_g^A$ complex-linearly to
smooth complex-valued functions of zero Haar mean.
For $|z|=1$, put
\begin{align}\label{eq:angular-su21-root-circle}
S_z=ze_1-\overline z e_2,\quad
U_z=\overline z f_1-zf_2.
\end{align}
Direct multiplication verifies $S_z^*J+JS_z=0$ and
$U_z^*J+JU_z=0$, so these are real vector fields on $M$.
Their brackets are
\begin{align}
[A,S_z]=S_z,\quad [A,U_z]=-U_z,\quad
[S_z,U_z]=h_1+h_2=A.
\end{align}
Thus $\sqrt2S_z,\sqrt2U_z,A$ satisfy
\eqref{eq:angular-normalized-pair}.
Since $Q=i\operatorname{diag}(1,-2,1)$,
\begin{align}
[Q,e_1]=3ie_1,\quad [Q,e_2]=-3ie_2,
\end{align}
and the corresponding relations for $f_1,f_2$ have the
opposite signs. Therefore
\begin{align}
\Ad(\exp(rQ))S_z=S_{e^{3ir}z},\quad
\Ad(\exp(rQ))U_z=U_{e^{3ir}z}.
\end{align}
In particular, \eqref{eq:angular-su21-root-circle} describes
the full compact orbit needed for joint differentiation.
Multiplication of $S_z,U_z$ by $\sqrt2$ only multiplies
the ordered differential expressions below by nonzero
constants, so we use the unscaled vectors in the calculation.

Since $[Q,A]=0$, the field $Q$ commutes with
$R_{\exp(tA)}$.
Moreover, Haar invariance gives $m(Qf)=0$.
Applying \eqref{eq:angular-commuting-distribution}
with $E=0$, we therefore set
\begin{align}
T:=D_{Qf}^A=QD_f^A.
\end{align}
If either $U_z^2S_zT$ or $S_z^2U_zT$ is nonzero
for some $|z|=1$, condition (i) of
Proposition \ref{prop:rotating-lorentz}, applied to
the normalized pair $\sqrt2S_z,\sqrt2U_z$, gives
the claimed power estimate.
The right and left factorizations of
Lemma \ref{lem:angular-factors} apply to these short lines
even if the ambient horospheres are nonabelian, as in
Corollary \ref{cor:bc-angular-basic}.

Suppose then that $U_z^2S_zT=S_z^2U_zT=0$ for every $|z|=1$.
The first identity makes $U_zS_zT$ invariant under
$\exp(rU_z)$.
Likewise, the second identity makes $S_zU_zT$ invariant
under $\exp(rS_z)$.
Both products $U_zS_z$ and $S_zU_z$ have split weight zero,
so their distributional integral representations have
smooth centered inputs and no exponential transport factor.
The argument in
\eqref{eq:angular-balanced-integral}--\eqref{eq:angular-weak-unipotent-limit},
now with $E=0$, shows that their translates along the
corresponding real unipotent subgroups tend weakly to zero.
Thus
\begin{align}\label{eq:angular-su21-balanced-zero}
U_zS_zT=S_zU_zT=0,\quad |z|=1.
\end{align}
Expanding the first identity gives
\begin{align}
0=(f_1e_1+f_2e_2-z^2f_2e_1-\overline z^2f_1e_2)T.
\end{align}
Pairing with smooth tests and taking its three Fourier
coefficients on the circle yields
\begin{align}\label{eq:angular-su21-fourier}
f_2e_1T=f_1e_2T=0,\quad f_1e_1T=-f_2e_2T.
\end{align}

Set $a=f_1$, $b=f_2$, $c=[a,b]=-E_{31}$, and
\begin{align}
V=f_1e_1T,\quad Y=e_1T,\quad Y'=-e_2T.
\end{align}
The matrix brackets show that $c$ commutes with $a$ and $b$,
while \eqref{eq:angular-su21-fourier} gives
\begin{align}
V=aY=bY',\quad bY=0,\quad aY'=0.
\end{align}
Consequently, we obtain 
\begin{align}
abV&=abaY=a(ab-c)Y=-acY=-cV,\nonumber\\
baV&=babY'=b(ba+c)Y'=bcY'=cV.
\end{align}
Subtracting these equations and using $ab-ba=c$ gives
\begin{align}\label{eq:angular-su21-central-zero}
cV=(ab-ba)V=-2cV,\quad cV=0.
\end{align}
These are identities of differential operators acting on
distributions, so no differentiability of $T$ is assumed.

The matrix $Z_-=iE_{31}$ belongs to the real long-root
space. Since $Z_-=-ic$, \eqref{eq:angular-su21-central-zero}
implies $Z_-V=0$. Thus $V$ is invariant under
$R_{\exp(rZ_-)}$.
On the other hand, $f_1e_1$ has split weight zero and
\begin{align}\label{eq:angular-su21-central-integral}
V=D_{f_1e_1Qf}^A
=\int_{\mathbb R}
R_{\exp(tA)}(f_1e_1Qf)\,\rd t.
\end{align}
The input is smooth and centered; its zero mean follows
by integration by parts in the complexified homogeneous
fields $f_1,e_1$.
For fixed $t$, the elements $\exp(rZ_-)\exp(tA)$ escape
every compact set as $|r|\to\infty$.
Their triangular adjoint matrices also give
\begin{align}\label{eq:angular-su21-unipotent-distance}
d(e,\exp(rZ_-)\exp(tA))\geq c_0|t|,
\quad r,t\in\mathbb R,
\end{align}
for some $c_0>0$, by the argument proving
\eqref{eq:angular-unipotent-distance}.

Put $\psi=f_1e_1Qf$.
For $\varphi\in C^\infty(M,\mathbb C)$, set
$\varphi_0=\varphi-m(\varphi)\one$.
Since $m(\psi)=0$ and right translations preserve $m$,
pairing any translate of $\psi$ with $\varphi$
gives the same result as pairing it with $\varphi_0$.
Thus \eqref{coeff} and
\eqref{eq:angular-su21-unipotent-distance} give
\begin{align}
\left|
\left\langle
\varphi_0,
R_{\exp(rZ_-)\exp(tA)}\psi
\right\rangle_m
\right|
&\leq
Ce^{-c_1|t|}
\|\varphi_0\|_{H^{r_0}(M)}
\|\psi\|_{H^{r_0}(M)},
\quad r,t\in\mathbb R,
\end{align}
for some $c_1>0$, where $r_0$ is the Sobolev order
in \eqref{coeff}.
For each fixed $t$, the same estimate \eqref{coeff}
and escape from compact sets show that this pairing
tends to zero as $|r|\to\infty$.
The displayed upper bound is integrable in $t$
and independent of $r$.
Applying dominated convergence to
\eqref{eq:angular-su21-central-integral}, we obtain
\begin{align}
\left\langle
\varphi,R_{\exp(rZ_-)}V
\right\rangle_m
&=
\int_{\mathbb R}
\left\langle
\varphi_0,R_{\exp(rZ_-)\exp(tA)}\psi
\right\rangle_m\,\rd t
\to0
\quad\text{as }|r|\to\infty.
\end{align}
Since $R_{\exp(rZ_-)}V=V$, this proves
$\langle\varphi,V\rangle_m=0$ for every smooth
$\varphi$, and hence $V=0$.
By \eqref{eq:angular-su21-fourier}, $f_1e_1T=f_2e_2T=0$.

For clarity, the other order in
\eqref{eq:angular-su21-balanced-zero} gives
$e_2f_1T=e_1f_2T=0$ and $e_1f_1T=-e_2f_2T$.
Repeat the same algebra with $a=e_1$, $b=e_2$,
$c=[e_1,e_2]=E_{13}$, $Y=f_1T$, and $Y'=-f_2T$.
It gives $E_{13}(e_1f_1T)=0$.
The real unipotent field $Z_+=iE_{13}$ and the preceding
integral argument then give $e_1f_1T=e_2f_2T=0$.
Hence, 
\begin{align}
h_jT=(e_jf_j-f_je_j)T=0,\quad j=1,2.
\end{align}
Since $Q=i(h_1-h_2)$ and $T=QD_f^A$, this implies
$Q^2D_f^A=0$.

For $\varphi\in C^\infty(M,\mathbb C)$, we define
\begin{align}
F_\varphi(r)
&:=\left\langle
\varphi,R_{\exp(rQ)}D_f^A
\right\rangle_m
=\left\langle
R_{\exp(-rQ)}\varphi,D_f^A
\right\rangle_m,
\quad r\in\mathbb R.
\end{align}
Differentiating by duality and using $Q^2D_f^A=0$ gives
\begin{align}
F_\varphi''(r)
=\left\langle
\varphi,R_{\exp(rQ)}Q^2D_f^A
\right\rangle_m=0.
\end{align}
Hence $F_\varphi(r)=F_\varphi(0)+rF_\varphi'(0)$.
The compact closure of $\exp(\mathbb RQ)$ makes
the family $R_{\exp(-rQ)}\varphi$ bounded in every
smooth norm. Since $D_f^A$ is a distribution,
$F_\varphi$ is therefore bounded on $\mathbb R$.
It follows that
\begin{align}
F_\varphi'(0)=\langle\varphi,QD_f^A\rangle_m=0.
\end{align}
Since this holds for every smooth $\varphi$,
we conclude that $QD_f^A=0$, contrary to the hypothesis. 
Consequently, there exists $z_0\in\mathbb C$ with
$|z_0|=1$ such that
\begin{align}
U_{z_0}^2S_{z_0}D_{Qf}^A\ne0
\quad\text{or}\quad
S_{z_0}^2U_{z_0}D_{Qf}^A\ne0.
\end{align}
The normalized pair $\sqrt2S_{z_0},\sqrt2U_{z_0}$
therefore satisfies the short-root case of condition (i)
in Proposition \ref{prop:rotating-lorentz}.
Together with \eqref{eq:angular-full-factorization},
this gives fixed smooth symmetric probability densities
on the full stable and unstable groups, with sufficiently
small supports and independent of $b$, for which the
claimed $L^\infty(m)\to L^2(m)$ power estimate holds
for the generator $A$.
This proves the first assertion.

For the second assertion, suppose that $X=A+E$ satisfies
the stated assumptions and that $\tau$ is invariant under
$\exp(\mathbb R E)$.
By \eqref{eq:angular-split-physical-cocycles},
the stable and unstable cocycles for $X$ coincide with
those for $A$.
Using the same densities, the corresponding weighted
averages, and hence their products $T_{ib}$, are identical
for the two generators.
The power estimate already proved for $A$ therefore
also holds for $X$.
This proves both assertions of the lemma.
\end{proof}

\begin{corollary}[Reduction to a compact-invariant speed]\label{cor:rankone-full-basic}
Let $G$ be connected with noncompact simple real-rank-one Lie algebra and finite center, $\Gamma<G$
a cocompact lattice, and $M=\Gamma\backslash G$. Let $A\in\mathfrak g$ be nonzero hyperbolic,
$K=Z_{K_{\max}}(A)^0$ for a compatible maximal compact subgroup, and $X=A+E$ with
$E\in\operatorname{Lie}(K)$. For every $\tau\in C^\infty(M,(0,\infty))$, either $X/\tau$ satisfies
\eqref{mix} for $\tau m/m(\tau)$ or $\tau$ is smoothly $X$-cohomologous to a positive right
$K$-invariant speed.
\end{corollary}

\begin{proof}
The local classification in \cite[(6.109)--(6.110)]{Knapp}
leaves the real, complex, quaternionic, and exceptional
rank-one families, with the root multiplicities in
\cite[Appendix A, Table 1]{AH23}.
If $\mathfrak g\simeq\mathfrak{sl}_2(\R)$, then $K$ is
trivial, so the asserted invariance is automatic; the mixing
conclusion also follows from Proposition \ref{prop:dimensionthree}.
The real hyperbolic families with $n\geq3$, the exceptional
family, and the quaternionic families with $n\geq3$ are
covered by Corollaries \ref{cor:lorentz-basic} and
\ref{cor:bc-angular-basic}.
The low-dimensional identification
$\mathfrak{sp}(1,1)\simeq\mathfrak{so}(4,1)$ is included
in the real hyperbolic case.

It remains to consider $\mathrm{SU}(n,1)$ with $n\geq2$
and $\mathrm{Sp}(2,1)$.
Apply the elliptic averaging alternative first.
Unless mixing already follows, we have
\begin{align}
\tau_1=P_E\tau,\quad \tau-\tau_1=Xh_0,\quad
f_1=\tau_1-m(\tau_1).
\end{align}
The split and physical cocycles for $\tau_1$ agree by
\eqref{eq:angular-split-physical-cocycles}.

For $\mathrm{SU}(n,1)$, choose the two isotropic Cartan
coordinates and one positive complementary coordinate.
They form the Witt block in Lemma \ref{lem:su21-rotation}.
If its power estimate does not hold, that lemma gives
$QD_{f_1}^A=0$ for $Q=i\operatorname{diag}(1,-2,1)$
on this block and zero on the other coordinates.
Its complementary block has nonzero trace, so its image
in $\mathfrak k/[\mathfrak k,\mathfrak k]$ is nonzero.
For $n\geq3$, the proof of
Corollary \ref{cor:complex-angular-basic} gives
$\mathfrak k'D_{f_1}^A=0$ unless a power estimate has
already occurred. The quotient $\mathfrak k/\mathfrak k'$
is one-dimensional, so $Q$ together with $\mathfrak k'$
spans $\mathfrak k$.
For $n=2$, $\mathfrak k$ itself is the line generated by $Q$.
In either case all elements of $\mathfrak k$ annihilate
$D_{f_1}^A$, which is therefore invariant under connected $K$.

For $\mathrm{Sp}(2,1)$, use a quaternionic Witt basis with
the two isotropic coordinates first and third.
Then
\begin{align}
\mathfrak k
=\{\operatorname{diag}(u,v,u):u,v\in\operatorname{Im}\mathbb H\}.
\end{align}
For any unit imaginary quaternion $I$, the entries in
$\mathbb R+I\mathbb R$ define a complex hyperbolic plane
with the same split axis.
If its power estimate does not hold, Lemma \ref{lem:su21-rotation}
gives $Q_ID_{f_1}^A=0$ for
$Q_I=\operatorname{diag}(I,-2I,I)$.
The proof of Corollary \ref{cor:bc-angular-basic} also gives
$T_ID_{f_1}^A=0$ for $T_I=\operatorname{diag}(I,0,I)$,
unless a power estimate has already occurred.
Subtracting gives
\begin{align}
\operatorname{diag}(0,I,0)D_{f_1}^A
=-\tfrac12(Q_I-T_I)D_{f_1}^A=0.
\end{align}
Taking three linearly independent imaginary quaternionic
units shows that both compact ideals annihilate $D_{f_1}^A$.
Thus it is invariant under the full connected group $K$.

In all remaining cases, we prove that 
\begin{align}
D_{\tau_1-P_K\tau_1}^A=(I-P_K)D_{f_1}^A=0.
\end{align}
Lemma \ref{zero} gives a smooth real split transfer $h_1$.
Averaging it over $C_E^G$ as in
\eqref{eq:angular-second-transfer} gives $\bar h_1$ with
$X\bar h_1=\tau_1-P_K\tau_1$.
Since $P_K\tau_1=P_KP_E\tau=P_K\tau$, adding the two
transfers yields
\begin{align}
\tau-P_K\tau=X(h_0+\bar h_1).
\end{align}
The averaged speed is smooth, right $K$-invariant, and
satisfies $P_K\tau\geq\tau_{\min}>0$.
Lemma \ref{lem:speedconj} proves the required smooth conjugacy.
Whenever a power estimate occurred instead,
Proposition \ref{prop:physical-criterion} gave exponential
mixing for the corresponding speed, and
Lemma \ref{lem:speedconj} transfers it to the original speed.
This completes the proof.
\end{proof}

\section{Complex, quaternionic and exceptional rank-one quotients}\label{sec:nonreduced}

This section treats the complex, quaternionic, and exceptional
rank-one cases after compact averaging.
For a pair of opposite long-root directions, we distinguish whether
the ordered derivatives of the holonomy vanish.

In the vanishing case, the leg integrals define a subgroup cocycle.
To apply Lemma \ref{lem:fc-fixed}, we exclude almost-invariant vectors
for its twists. The unweighted spectral gap
\cite[Section 1.1]{BEG20} controls their moduli, while semiclassical
measures \cite[Appendix E]{DZ} retain the transverse frequencies.
We first carry out the resulting compact-character argument on a
complex hyperbolic quotient and then treat the quaternionic and
exceptional cases.

When the ordered derivatives do not all vanish, differentiation
in a short-root direction gives the power estimate in Theorem \ref{thm:short-gauss}.
Corollary \ref{cor:bc-complete} combines the two cases.

\subsection{Flat long-root holonomy on a complex hyperbolic quotient}
\label{sec:fc}

Keep the right-translation convention $R_gv(x)=v(xg)$, and write
$r_g(x)=xg$ when pulling back differential forms. For a partially
hyperbolic homogeneous generator $X$, use the correlation
distribution $D_f^X$ defined by \eqref{eq:correlation-distribution}.
It satisfies $XD_f^X=0$. When comparing $X=A+E$ with $A$,
we indicate the generator in the existing notation for the
correlation form by writing $D_X(f,g)=\langle D_f^X,g\rangle$.
Thus \eqref{eq:variance-limit}, for centered smooth real $f,g$, reads
\begin{align}\label{eq:fc-variance-polarization}
D_X(f,g)=\lim_{T\to\infty}\frac1T
 \int_M\left(\int_0^T R_{\exp(tX)}f\,\rd t\right)
        \left(\int_0^T R_{\exp(tX)}g\,\rd t\right)dm.
\end{align}
The integrable correlation bound \eqref{coeff} justifies the limit
and its equality with $\langle D_f^X,g\rangle$ by Fubini and 
the dominated convergence theorem. 
Positivity follows before taking the limit by setting $g=f$.
More precisely, on centered smooth real functions put
\begin{align}
\|f\|_{D_X}=D_X(f,f)^{1/2},\quad
\mathcal N_X=\{f:D_X(f,f)=0\}.
\end{align}
By \eqref{eq:variance-cs}, $D_X$ induces an inner product on the
quotient by $\mathcal N_X$. 
We take the Hilbert completion of this quotient space.
For each $f\in C^\infty(M,\mathbb R)$ with $m(f)=0$,
we write
\begin{align}
[f]:=f+\mathcal N_X
=\{f+h:h\in\mathcal N_X\}
\end{align}
for the element of the quotient represented by $f$,
and identify it with its image in the Hilbert completion.
Thus, for centered smooth real functions $f$ and $g$,
\begin{align}
[f]=[g]
\quad\Longleftrightarrow\quad
f-g\in\mathcal N_X
\quad\Longleftrightarrow\quad
D_X(f-g,f-g)=0.
\end{align}
If $g\in G$ commutes with $\exp(\mathbb RX)$, Haar invariance
in \eqref{eq:fc-variance-polarization} gives
\begin{align}
D_X(R_gf,R_gh)=D_X(f,h).
\end{align}
Thus $R_g[f]=[R_gf]$ is an isometry, with inverse $R_{g^{-1}}$.
Moreover, \eqref{coeff} and the linear escape of $\exp(tX)$
give a fixed integer $r\geq1$ such that
\begin{align}\label{eq:fc-variance-sobolev}
\|f\|_{D_X}\leq C\|f\|_{H^r(M)}.
\end{align}
Consequently, for a homogeneous field $Q$ commuting with $X$,
differentiating the orbit of a smooth function in $H^r(M)$ and
then using \eqref{eq:fc-variance-sobolev} gives
\begin{align}
\frac{\rd}{\rd t}[R_{\exp(tQ)}f]=[R_{\exp(tQ)}Qf].
\end{align}

\begin{theorem}[Vanishing long-root curvature in complex hyperbolic type]\label{thm:fc-SU}
Let $G$ be connected, locally isomorphic to $\mathrm{SU}(n,1)$ with $n\ge2$, without compact
factors, and let $M=\Gamma\backslash G$ be a compact lattice quotient. Use the finite-center
realization. Let $X=A+E$ be a partially hyperbolic generator, where $A$ is nonzero hyperbolic, $E$
is elliptic and $[E,A]=0$. Let $L$ be the connected long-root subgroup, locally
$\mathrm{SL}_2(\mathbb R)$, and take nonzero $S,U$ in its positive and negative long-root lines. For
$\tau\in C^\infty(M,(0,\infty))$ set $c=m(\tau)$ and $f=\tau-c$, where $m$ is Haar probability.
Assume the two distributional identities
\begin{align}\label{eq:fc-flat}
SU D_f^X=0,\quad US D_f^X=0.
\end{align}
Then the time change generated by $X/\tau$ satisfies \eqref{mix} for the invariant probability $\tau
m/c$. We call \eqref{eq:fc-flat} the flatness condition for the chosen long-root lines.
\end{theorem}

Lemma \ref{lem:fc-flat} integrates the flat leafwise form to a
$C^1$ cocycle on the long-root subgroup. If the fixed-strip estimate
failed, Lemma \ref{lem:fc-fixed} would supply a sequence of
almost-invariant vectors. Lemma \ref{lem:affine-invariant-graph}
turns this sequence into a continuous one-form on $M$.
Its curvature and cohomology will give the contradiction in the
proof of Theorem \ref{thm:fc-SU}.

\subsubsection{The root decomposition and the leafwise cocycle}
Write $K$ for the identity component of the compact centralizer of $A$ in a maximal compact subgroup
chosen compatibly with $A,E$. The block model $\mathbb C^{1,1}\oplus\mathbb C^{n-1}$ gives
$[\mathfrak k,\mathfrak l]=0$ and
\begin{align}\label{eq:fc-modules}
 \mathfrak g=\mathfrak l\oplus\mathfrak k\oplus W_+\oplus W_-,\quad
 [A,S]=2\lambda S,\quad[A,U]=-2\lambda U,\quad[A,W_\pm]=\pm\lambda W_\pm
\end{align}
for $\lambda>0$. Indeed $L$ acts on the first block, $K$ acts there by scalars and on the second
block unitarily, with the determinant-one constraint. The off-diagonal block is
$\operatorname{Hom}_{\mathbb C}(\mathbb C^{n-1},\mathbb C^{1,1})$ as a real space. Restriction to
$L$ is a sum of standard real two-dimensional $\mathfrak{sl}_2$ modules. Also $\mathfrak
k/[\mathfrak k,\mathfrak k]$ is one-dimensional and $[S,U]=d_0 A$ for $d_0\ne0$. 
These descriptions persist under finite isogeny.
For the restricted-root decomposition of $\mathfrak{su}(n,1)$,
see \cite[\S VI.4, Example 2 following Proposition 6.40]{Knapp}.
The specific module decomposition in \eqref{eq:fc-modules}
follows from the block model above.

\begin{lemma}[Integration of the leafwise closed form]\label{lem:fc-flat}
Let $G$ be a connected finite-center group locally isomorphic to $\mathrm{SU}(n,1)$, $n\ge2$, let
$M=\Gamma\backslash G$ be a compact lattice quotient with Haar probability $m$, and let $X=A+E$ with
$A$ nonzero hyperbolic, $E$ elliptic and $[A,E]=0$. Let $L$ be the long-root subgroup, with $S,U$ in
its opposite nonzero root lines. Let $\tau$ be smooth and strictly positive, put $f=\tau-m(\tau)$,
and suppose $SU D_f^X=US D_f^X=0$. Let $\bar\tau$ be the average of $\tau$ over the compact closure
of $\exp(\mathbb RE)$, and put $\bar f=\bar\tau-m(\tau)$. The flows of $X/\tau$ and $X/\bar\tau$ are
smoothly conjugate by orbit displacement, and $D_{\bar f}^A=D_{\bar f}^X$. On the simply connected
cover $\widetilde L$ there exists a continuous real cocycle $p$ with
$p_{\ell_1\ell_2}=p_{\ell_1}+R_{\ell_1}p_{\ell_2}$, such that
\begin{align}
p_n=-b^\sigma_n\quad(n\text{ in the lifted root line of sign }\sigma),\quad
p_{\exp(tA)}=\int_0^t R_{\exp(sA)}\bar f\rd s .
\end{align}
Here $b^\sigma_n$ is formed with the averaged speed and the split flow, with the orientation of
Section \ref{sec:commute}. The exponential on the left denotes its lift starting at the identity.
Each $p_\ell=p(\cdot,\ell)$ is $C^1$ on $M$, locally uniformly in $\ell$.
\end{lemma}
\begin{proof}
Subtract the two identities in \eqref{eq:fc-flat}. Their difference is $[S,U]D_f^X=d_0AD_f^X=0$,
so $AD_f^X=0$ because $d_0\ne0$. Since $XD_f^X=0$ and
$X=A+E$, also $ED_f^X=0$. As
$[E,X]=0$, $D_{Ef}^X=ED_f^X=0$ and $[Ef]=0$ in the variance space. Here brackets denote classes in the Hilbert space defined by
\eqref{eq:fc-variance-polarization}. The derivative of the orbit
$t\mapsto[R_{\exp(tE)}f]$ is $[R_{\exp(tE)}Ef]=0$. Hence this
orbit is constant. Continuity extends the invariance from
$\exp(\mathbb RE)$ to its compact closure. Thus, $[f]$ is invariant under the
elliptic torus. The difference $f-\bar f$ from its torus average has zero $X$-variance. By
Lemma \ref{zero}, $f-\bar f=Xv$ with $v\in C^\infty(M,\mathbb R)$.
Since torus averaging preserves the Haar mean and positivity,
$\bar\tau=c+\bar f>0$ and $\tau-\bar\tau=Xv$.
Lemma \ref{lem:speedconj}, applied with $\tau_0=\bar\tau$,
therefore gives the asserted smooth conjugacy.
It is the map $x\mapsto x\exp(s(x)X)$ determined by
\begin{align}
\int_0^{s(x)}\bar\tau(x\exp(tX))\,\rd t=v(x).
\end{align}
To check that the flatness identities are preserved, integrate
$Xv$ along the homogeneous flow. For every smooth test function,
\begin{align}
\int_{-T}^T R_{\exp(tX)}Xv\,\rd t
=R_{\exp(TX)}v-R_{\exp(-TX)}v\to0
\quad\text{in distributions}.
\end{align}
Indeed, \eqref{coeff} makes the two centered pairings tend to
zero, and their constant parts cancel. Hence
\begin{align}\label{eq:fc-averaged-distribution}
D_{Xv}^X=0,\quad D_{\bar f}^X=D_f^X.
\end{align}
For the rest of this proof denote $\bar f$ by $f$ and put
$a_t=\exp(tA)$. Since $[A,E]=0$ and $R_{\exp(tE)}f=f$,
\begin{align}
R_{\exp(tX)}f=R_{a_t}R_{\exp(tE)}f=R_{a_t}f.
\end{align}
Thus $D_f^X=D_f^A$, and both identities in
\eqref{eq:fc-flat} hold for $D_f^A$.
Set
\begin{align}
F_+=\int_0^\infty R_{a_t}f\,\rd t,\quad
F_-=\int_{-\infty}^0R_{a_t}f\,\rd t
\end{align}
in distributions; the pairings converge by \eqref{coeff}.
Integration in $t$, using $m(f)=0$, gives
\begin{align}\label{eq:fc-halfline-identities}
AF_+=-f,\quad AF_-=f,\quad F_++F_-=D_f^A.
\end{align}
Define a one-form along the $L$-orbits by
\begin{align}\label{eq:fc-leaf-form}
\zeta(A)=f,\quad \zeta(S)=-SF_+,\quad \zeta(U)=UF_-.
\end{align}
The last two components are continuous: the identities
$SR_{a_t}=e^{-2\lambda t}R_{a_t}S$ and
$UR_{a_t}=e^{2\lambda t}R_{a_t}U$ give
\begin{align}
\zeta(S)=-\int_0^\infty e^{-2\lambda t}R_{a_t}Sf\,\rd t,\quad 
\zeta(U)=\int_{-\infty}^0 e^{2\lambda t}R_{a_t}Uf\,\rd t.
\end{align}
Both integrals converge uniformly on the compact manifold.
For homogeneous $V,W\in\mathfrak l$, the leafwise exterior
derivative is
$d_L\zeta(V,W)=V\zeta(W)-W\zeta(V)-\zeta([V,W])$.
Using \eqref{eq:fc-halfline-identities} and the three brackets
in $\mathfrak l$, we obtain, in distributions,
\begin{align}\label{eq:fc-leaf-closedness}
d_L\zeta(A,S)
&=-AS F_+-Sf+2\lambda SF_+
=-S(AF_+)-Sf=0,\nonumber\\
d_L\zeta(A,U)
&=AUF_--Uf+2\lambda UF_-
=U(AF_-)-Uf=0,\nonumber\\
d_L\zeta(S,U)
&=SUF_-+USF_+-d_0f
=SU(F_-+F_+)-d_0AF_+-d_0f
=SU D_f^A=0.
\end{align}
These pairs form a basis of $\Lambda^2\mathfrak l$, so
$d_L\zeta=0$. In a product chart for the $L$-orbits, test
first against a smooth function in the orbit variables.
The resulting expression depends continuously on the transverse
variable. Its vanishing as a distribution therefore implies its
vanishing for every transverse parameter.
Thus the restriction of $\zeta$ to every local orbit is closed.

For each $x\in M$, pull this form back by
$\widetilde L\to M$, $\ell\mapsto x\ell$.
A continuous closed form has $C^1$ local primitives: this follows
by smoothing in a coordinate ball and passing to the limit in
the Poincar\'e integral formula. Since $\widetilde L$ is simply
connected, its integral between two points is independent of the
path. Let $p_\ell(x)$ be its integral from the identity to $\ell$.
Concatenating a path to $\ell_1$ with its translate of a path
to $\ell_2$ gives
\begin{align}\label{eq:fc-cocycle-law}
p_{\ell_1\ell_2}=p_{\ell_1}+R_{\ell_1}p_{\ell_2},\quad
p_{a_t}=\int_0^tR_{a_s}f\,\rd s.
\end{align}
For $s_y=\exp(yS)$ the value is $-\int_0^\infty(R_{s_y}-I)R_{a_t}f\,\rd t$. For $u_y=\exp(yU)$ it is
$\int_{-\infty}^0(R_{u_y}-I)R_{a_t}f\,\rd t$. With the convention
$b_n^\sigma=\int_0^{t_\sigma}(R_n-I)R_{a_t}\bar\tau\,\rd t$, these restrictions equal $-b_n^\sigma$.
Thus, the weighted translations $e^{-ibp_n}R_n$ agree on the lines with the horospherical
representations of Section \ref{sec:commute}. This equality of signs
is needed when applying Lemma \ref{lem:fc-fixed}. An arbitrary
choice of primitives would not identify its prescribed cocycle.

We now verify the asserted $C^1$ regularity on $M$.
For $V\in\mathfrak l$, apply \eqref{eq:fc-cocycle-law} to
$\exp(rV)\ell=\ell\exp(r\Ad(\ell^{-1})V)$ and differentiate
at $r=0$. This gives
\begin{align}\label{eq:fc-cocycle-leaf-derivative}
Vp_\ell=R_\ell\zeta(\Ad(\ell^{-1})V)-\zeta(V).
\end{align}
The right side is continuous, locally uniformly in $\ell$.
For the remaining directions, it suffices first to consider
bounded root legs. For $V\in W_+\cup W_-$ and $t\geq0$,
\begin{align}
V(R_{s_y}-I)R_{a_t}f
=R_{a_t}\bigl(\Ad(a_{-t})V\bigr)
  (R_{s_{ye^{-2\lambda t}}}-I)f.
\end{align}
For $|y|\leq R$, the $C^1$ norm of the last difference is at
most $C_R e^{-2\lambda t}$, whereas
$\|\Ad(a_{-t})V\|\leq C\|V\|e^{\lambda t}$.
The differentiated integrand is therefore bounded by
$C_{R,V}e^{-\lambda t}$ in $L^\infty(m)$.
For $Q\in\mathfrak k$, commutation with $A,S$ instead gives
$C_{R,Q}e^{-2\lambda t}$. For the unstable integral, writing
$t=-s$ gives the bounds $C_{R,V}e^{-\lambda s}$ and
$C_{R,Q}e^{-2\lambda s}$ for $s\geq0$.
These integrable bounds justify differentiation under each
leg integral and give continuous derivatives, uniformly on
bounded sets of leg parameters.

Finally, products of the two root lines have smooth local
parameterizations covering $\widetilde L$.
Indeed, $S,U$ and a conjugate $\Ad(\exp(rS))U$, with $r\ne0$,
span $\mathfrak l$. A product of the corresponding
one-parameter subgroups is therefore a submersion at the
identity, and the inverse function theorem supplies a local
section. Translates of these sections cover the group, and a
compact subset requires only finitely many of them.
Use \eqref{eq:fc-cocycle-law} on these finite products.
The leg estimates and \eqref{eq:fc-cocycle-leaf-derivative}
then give continuous derivatives along a basis of $\mathfrak g$,
locally uniformly in $\ell$. This proves the lemma.
\end{proof}

\subsubsection{A one-form from almost-invariant vectors}
The next lemma first constructs a measure invariant under an
affine cotangent action. It then proves that this measure is
supported on the graph of a continuous one-form.
\begin{lemma}[An invariant graph from twisted almost invariance]
\label{lem:affine-invariant-graph}
Let $G$ be a connected finite-center group locally isomorphic to
$\mathrm{SU}(n,1)$, $n\ge2$, and let $M=\Gamma\backslash G$ be a
compact lattice quotient with Haar probability $m$. Choose a long-root
subgroup $L$, a nonzero split generator $A\in\mathfrak l$, and the
connected compact centralizer $K$ as in \eqref{eq:fc-modules}.
Choose the signs so that $\lambda>0$. Thus
$\mathfrak g=\mathfrak l\oplus\mathfrak k\oplus W_+\oplus W_-$,
$[A,W_\pm]=\pm\lambda W_\pm$, and $W_+\oplus W_-$ is a sum of
standard real $L$-modules. Let $p_\ell$ be a real cocycle on
$\widetilde L$ whose values are $C^1$ on $M$, locally uniformly in
$\ell$, and suppose $p_\ell$ is right $K$-invariant. Assume its
infinitesimal form $\zeta$ on $\mathfrak l$ is continuous and
\begin{align}
p_{a_t}=\int_0^tR_{a_s}f\rd s,
 \quad a_t=\exp(tA),\quad f\in C^\infty(M,\mathbb R).
\end{align}
Suppose there exist $b_j\to+\infty$ and unit vectors $v_j\in L^2(m)$
such that $\||v_j|-1\|_{L^2(m)}\to0$ and
\begin{align}
 \sup_{\ell\in C}\|e^{-ib_jp_\ell}R_\ell v_j-v_j\|_{L^2(m)}\to0
 \quad\text{for every compact }C\subset\widetilde L.
\end{align}
Suppose also that $R_kv_j=\chi_j(k)v_j$ for characters $\chi_j$ of
$K$, with differentials $i\lambda_j$, and that
$\lambda_j/b_j\to\kappa\in\mathfrak k^*$.
Then there is a continuous real one-form $\alpha$ on $M$ such that
\begin{align}
r_\ell^*\alpha=\alpha+dp_\ell,\quad r_k^*\alpha=\alpha,
 \quad \alpha|_{\mathfrak l}=\zeta,\quad
 \alpha|_{\mathfrak k}=\kappa.
\end{align}
Its components on $W_\pm$ are the uniformly convergent integrals
in \eqref{eq:fc-green} below.
\end{lemma}
\begin{proof}
The proof first constructs a measure on the compactified cotangent
bundle, then shows that it is supported on a single finite covector
above almost every point. The last step upgrades that measurable
section to a continuous form. In particular, continuity of the invariant section will follow from the dynamics.

Write $\pi_b(\ell)=e^{-ibp_\ell}R_\ell$.
Choose a nonnegative $\varphi\in C_c^\infty(\widetilde L)$
with integral one and put
\begin{align}
w_j=\int_{\widetilde L}\varphi(\ell)\pi_{b_j}(\ell)v_j\,\rd\ell.
\end{align}
This is an $L^2(m)$-valued integral, and
\begin{align}
\|w_j-v_j\|_{L^2(m)}
\leq\sup_{\ell\in\operatorname{supp}\varphi}
\|\pi_{b_j}(\ell)v_j-v_j\|_{L^2(m)}\to0.
\end{align}
In particular $\|w_j\|_{L^2(m)}\to1$ and
$\||w_j|-1\|_{L^2(m)}\to0$.
The vectors $w_j$ retain uniform almost invariance on compact
sets, by the triangle inequality and unitarity of $\pi_{b_j}$.
Since $p$ is $K$-invariant and $K$ centralizes $L$, the
integral commutes with $R_k$, so $R_kw_j=\chi_j(k)w_j$.
Differentiation of this convolution moves the derivative onto
$\varphi$; for each $V\in\mathfrak l$ it yields
\begin{align}
\|(V-ib_j\zeta(V))w_j\|_{L^2(m)}\leq C_{V,\varphi}.
\end{align}
The multiplication operator $\zeta(V)$ is bounded, so $w_j$
also belongs to the $L^2(m)$ domain of $V$.
Put $h=1/b_j$ and write $w_h=w_j$. Differentiating the exact
character relation gives $Qw_h=i\lambda_j(Q)w_h$ for
$Q\in\mathfrak k$. Hence
\begin{align}\label{eq:fc-mom}
\|(hV/i-\zeta(V))w_h\|_{L^2(m)}&\to0,
\quad V\in\mathfrak l,\nonumber\\
\|(hQ/i-\kappa(Q))w_h\|_{L^2(m)}&\to0,
\quad Q\in\mathfrak k.
\end{align}
To record the possible limiting frequencies of $w_h$, use the
operators $\operatorname{Op}_h(a)$ of the semiclassical calculus.
Here $a$ is a smooth function on $\overline{T^*M}$, obtained
by adjoining to each cotangent fiber its sphere of directions
at infinity. Such an $a$ is a symbol of order zero, and
$\operatorname{Op}_h(a)$ is bounded on $L^2(m)$.
For a symbol depending only on $x$, we choose
$\operatorname{Op}_h(a)$ to be multiplication by $a(x)$. 
We use the compactification of \cite[Section E.1.3]{DZ} and the positivity and
subsequence argument for semiclassical measures in
\cite[Theorem E.42]{DZ}. The latter theorem by itself only constructs
a measure on the finite cotangent bundle and does not assert that
its mass is one. Here we include the boundary symbols as follows.
For each fixed smooth symbol $a$ on $\overline{T^*M}$, the
order-zero symbolic calculus and sharp G{\aa}rding give
\begin{align}
\limsup_{h\to0}|\langle w_h,\operatorname{Op}_h(a)w_h\rangle_m|
&\leq\|a\|_\infty,\nonumber\\
\liminf_{h\to0}\Re\langle w_h,\operatorname{Op}_h(a)w_h\rangle_m
&\geq0\quad\text{if }a\geq0.
\end{align}
Here $\|a\|_\infty$ is the supremum norm on
$\overline{T^*M}$.
Here the first inequality includes complex symbols. Indeed, for each
fixed smooth $a$, the product formula gives
$\operatorname{Op}_h(a)^*\operatorname{Op}_h(a)
=\operatorname{Op}_h(|a|^2)+O_{L^2\to L^2}(h)$.
Apply sharp G{\aa}rding to the nonnegative symbol
$\|a\|_\infty^2-|a|^2$ and use $\|w_h\|_{L^2(m)}\to1$. Cauchy--Schwarz
then gives the displayed bound. The constants may depend on the
fixed symbol, which is sufficient for extraction on a countable
dense set. Positivity for real nonnegative symbols follows directly
from sharp G{\aa}rding. We choose the quantization so that
$\operatorname{Op}_h(1)=I+O_{L^2\to L^2}(h)$.
Choose a countable uniformly dense set of smooth symbols,
including $1$, and extract one subsequence on which all their
matrix elements converge. The displayed bound extends the limit
uniquely to a positive bounded linear functional on
$C(\overline{T^*M})$. The Riesz representation theorem gives a
finite positive measure $\nu$. Testing $1$ shows that its total
mass is one. Moreover,
\begin{align}
 \big\||w_h|^2-1\big\|_{L^1(m)}
 \leq\big\||w_h|-1\big\|_{L^2(m)}(\|w_h\|_{L^2(m)}+1)\to 0.
\end{align}
Testing a symbol depending only on the base point therefore
shows that the projection of $\nu$ onto $M$ is $m$. This argument
allows boundary mass initially. Its exclusion is a separate step below. 
To identify the support, let $V\in\mathfrak l$ and put
$q_V(x,\xi)=\xi(V_x)-\zeta_x(V)$ at finite covectors.
Apply to the first equation of \eqref{eq:fc-mom} an operator
of order minus one with symbol $\langle\xi\rangle^{-1}$,
where $\langle\xi\rangle=(1+\|\xi\|^2)^{1/2}$ for the
fixed cotangent metric. Taking squared $L^2(m)$ norms and
using the product formula gives
\begin{align}\label{eq:fc-measure-support}
\int_{\overline{T^*M}}
\left|\frac{q_V(x,\xi)}{\langle\xi\rangle}\right|^2
\,\rd\nu(x,\xi)=0.
\end{align}
The same statement holds for $Q\in\mathfrak k$ with
$q_Q(x,\xi)=\xi(Q_x)-\kappa(Q)$.
For the continuous coefficient $\zeta(V)$, approximate uniformly
by smooth functions first. Multiplication by their difference
has $L^2(m)$ operator norm at most its supremum, so the
approximation error is uniform in $h$.
Since the integrands in \eqref{eq:fc-measure-support} are
nonnegative, at finite covectors in the support we have
\begin{align}
\xi(V_x)=\zeta_x(V),\quad \xi(Q_x)=\kappa(Q).
\end{align}
At infinity the bounded terms $\zeta_x(V),\kappa(Q)$ disappear
after division by $\langle\xi\rangle$. Thus the boundary
directions in the support annihilate $\mathfrak l\oplus\mathfrak k$.
For each fixed $\ell$, almost invariance implies that the
expectations of $\operatorname{Op}_h(a)$ in $w_h$ and
$\pi_{b_j}(\ell)w_h$ have the same limit.
Conjugating the operator by the translation and the phase
therefore makes $\nu$ invariant under
\begin{align}\label{eq:fc-affine}
\Phi_\ell(x,\xi)
=\left(x\ell,(dr_\ell(x)^*)^{-1}(\xi+dp_\ell(x))\right).
\end{align}
Here $dr_\ell(x)^*:T_{x\ell}^*M\to T_x^*M$ is the
pullback of covectors. The plus sign comes from
$\pi_{b_j}(\ell)=e^{-ip_\ell/h}R_\ell$:
the equality of the original and transformed frequencies
is $\xi=dr_\ell(x)^*\xi'-dp_\ell(x)$.
Equivalently, for every continuous function $a$ on the
compactified bundle,
\begin{align}
\int a\circ\Phi_\ell\,\rd\nu=\int a\,\rd\nu.
\end{align}
For completeness, the smooth phase conjugation formula extends to the $C^1$ phases here. For an
order-zero symbol $a$, decompose it in a coordinate chart into its low-frequency part and dyadic
pieces $a_k$ supported at $|\xi|\asymp2^k$, $k\ge0$. The first absolute moment of its localized
quantization kernel in either Schur integral is $O(h2^{-k})$ by integration by parts in the rescaled
fiber coordinate. Consequently $h^{-1}\|[\operatorname{Op}_h(a_k),r]\|\leq C_a2^{-k}\|r\|_{C^1}$, with
$O(1)$ in place of $O(2^{-k})$ at low frequencies. The sum and the bounded multiplication
conjugation formula allow approximation of $p_\ell$ by smooth phases in $C^1$ uniformly in $h$
because the difference of conjugated observables is $O(\|p_\ell-p_\ell^{(\epsilon)}\|_{C^1})$
by integrating
this commutator. The usual smooth formula and passage to the limit give \eqref{eq:fc-affine}. 
For $k\in K$, the exact relation $R_kw_h=\chi_j(k)w_h$
leaves every quadratic expectation unchanged because
$|\chi_j(k)|=1$. Conjugating by $R_k$ therefore gives
invariance under
$\Phi_k(x,\xi)=(xk,(dr_k(x)^*)^{-1}\xi)$.

For each $x$, identify $T_x^*M$ with $\mathfrak g^*$ by
evaluating a covector on the homogeneous fields.
In this identification the linear part of \eqref{eq:fc-affine}
is the same adjoint-dual map in every fiber.
The boundary is invariant under every $\Phi_\ell$.
If it had positive $\nu$-mass, restrict to it, normalize the
mass to one, and project each direction to its real line.
By \eqref{eq:fc-measure-support}, this would give an
$L$-invariant probability on
$\mathbb P((W_+\oplus W_-)^*)$, the space of nonzero real
lines in $(W_+\oplus W_-)^*$.
The term $dp_\ell(x)$ makes no contribution at infinity.
 Recurrence under $a_1$ confines such a probability to the
union of the two pure weight spaces. Indeed the split action multiplies the two components by opposite
real exponentials, so a projective direction with both components
nonzero is not recurrent under the time-one map. For a pure
component, a nonidentity element of the opposite long unipotent
creates a nonzero component of the other sign. This is the usual
upper- or lower-triangular action in each standard two-dimensional
module from \eqref{eq:fc-modules}, with the same parameter in all
summands. It maps every nonzero vector in that pure space to a
mixed vector. Invariance
forces both pure spaces to have measure zero. Thus, all mass is finite.

Disintegrate the finite measure $\nu$ over its marginal $m$, writing
$\nu=\int\nu_x\,dm(x)$. For each fixed $\ell$, uniqueness of
disintegration and invariance of $m$ imply that the affine map in
\eqref{eq:fc-affine} carries $\nu_x$ to $\nu_{x\ell}$ for almost
every $x$. It therefore carries $\nu_x\otimes\nu_x$ to
$\nu_{x\ell}\otimes\nu_{x\ell}$. Taking two covectors over the
same base point ensures that their affine displacements agree.

Push $\int(\nu_x\otimes\nu_x)\,dm(x)$ forward by subtraction
of the two covectors in this identification with $\g^*$. Their prescribed components on $\mathfrak l\oplus\mathfrak k$ cancel. The resulting
probability on $(W_+\oplus W_-)^*$ is invariant under the linear action of $a_1$, since the common
affine displacement in \eqref{eq:fc-affine} cancels. In this identification, the derivative of right translation is given by the same adjoint matrix in every fiber. No nonzero vector is recurrent under this matrix. 
A vector with an expanding component escapes to
infinity, and one with only contracting components tends to zero.
Therefore, Poincar\'e recurrence theorem implies that the pushforward
is the point mass at zero. In particular
\begin{align}
 \int_M(\nu_x\otimes\nu_x)
 \{(\xi,\xi'):\xi\ne\xi'\}\,\rd m(x)=0.
\end{align}
The integrand is nonnegative, so $\nu_x\otimes\nu_x$ is
supported on the diagonal for almost every $x$.
A probability with this property is a point mass: otherwise
some Borel set $B$ would have $0<\nu_x(B)<1$, and
$(\nu_x\otimes\nu_x)(B\times B^c)>0$.
We obtain a measurable finite one-form $\alpha$ with, for each
$\ell$ and each $k\in K$,
\begin{align}\label{eq:fc-graph}
r_\ell^*\alpha=\alpha+dp_\ell,\quad r_k^*\alpha=\alpha,\quad
 \alpha|_{\mathfrak l}=\zeta,\quad\alpha|_{\mathfrak k}=\kappa
\end{align}
almost everywhere. This statement for each map separately suffices below.

For $V\in W_+$, evaluate $r_{a_t}^*\alpha=\alpha+dp_{a_t}$
on $V$. Since $dr_{a_t}(x)V_x=e^{-\lambda t}V_{xa_t}$,
\begin{align}\label{eq:fc-green-finite-time}
e^{-\lambda t}R_{a_t}\alpha(V)
=\alpha(V)+Vp_{a_t}\quad 
=\alpha(V)+\int_0^t e^{-\lambda r}R_{a_r}(Vf)\,\rd r.
\end{align}
For $W\in W_-$ the corresponding identity has $e^{\lambda t}$
and $e^{\lambda r}$ in place of $e^{-\lambda t}$ and
$e^{-\lambda r}$. We claim that these identities imply
\begin{align}\label{eq:fc-green}
\alpha(V)=-\int_0^\infty e^{-\lambda t}R_{a_t}(Vf)\,\rd t,\quad 
\alpha(W)=\int_{-\infty}^0 e^{\lambda t}R_{a_t}(Wf)\,\rd t.
\end{align}
We justify the limit without assuming integrability of the
measurable components of $\alpha$.
For every $\varepsilon>0$, invariance of $m$ gives
\begin{align}
m\{x:|e^{-\lambda n}R_{a_n}\alpha(V)(x)|>\varepsilon\}
 =m\{x:|\alpha(V)(x)|>\varepsilon e^{\lambda n}\}
 \to 0.
\end{align}
Thus the left side tends to zero in measure along positive
integer times, using only finiteness of $\alpha(V)$ almost
everywhere; no integrability of this component is needed. The integral on the right converges uniformly because
$f$ is smooth, $M$ is compact, and $e^{-\lambda t}$ is
integrable. Uniqueness of limits in measure identifies its limit
with $-\alpha(V)$ almost everywhere, proving the first formula
in \eqref{eq:fc-green}. Negative integer times give the second
formula in the same way. Both formulas define continuous
functions by uniform convergence of continuous integrands. 
Together with the prescribed continuous components on
$\mathfrak l\oplus\mathfrak k$, they give a continuous
representative of $\alpha$.
For each fixed group element, the difference between
the two sides of each equivariance identity is continuous
and vanishes almost everywhere.
If this difference were nonzero at some point, it would
remain nonzero on a nonempty open neighborhood.
Such a neighborhood has positive Haar measure,
contradicting the almost-everywhere equality.
Thus the continuous representative of $\alpha$ satisfies
all the required equivariance identities at every point.
This completes the proof.
\end{proof}

\subsubsection{Curvature and the compact-character contradiction}

\begin{proof}[Proof of Theorem \ref{thm:fc-SU}]
Suppose the high-frequency conclusion of Lemma \ref{lem:fc-fixed}
fails. We remove the elliptic dependence and average over the compact
centralizer, then construct a limiting one-form. Comparing the
surviving compact characters will give a contradiction. 
The spectral gap used below is always the gap for the unweighted
translations $R_\ell$. We apply it to absolute values and to
products in which the exponential factors cancel.

We first use Lemma \ref{lem:fc-flat} to arrange that $f$ is invariant under $\exp(\mathbb RE)$. In this
proof $a_t=\exp(tA)$ always denotes the split flow. Suppose high-frequency holomorphic continuation
with a polynomial Sobolev bound in a strip of fixed positive width fails for the physical resolvent
of $X/\tau$. By Lemma \ref{lem:fc-fixed} there is a sequence \eqref{eq:fc-seq} for $J=E$. The
ordinary $L$-action has spectral gap on $L^2_0(m)$ by the subgroup gap for closed connected
semisimple subgroups on irreducible finite-center semisimple lattice quotients \cite[discussion
following Theorem 1.1]{BEG20}. 
In particular, there exist a compact set $C_0\subset\widetilde L$
and a constant $C_{C_0}>0$ such that
\begin{align}\label{eq:fc-gap}
\|h-m(h)\|_{L^2(m)}
\leq C_{C_0}\sup_{\ell\in C_0}\|R_\ell h-h\|_{L^2(m)},
\quad h\in L^2(m).
\end{align}
Here $m(h)$ denotes the corresponding constant function.
The assertion for all $h$ follows from the spectral gap on
$L^2_0(m)$ by applying it to $h-m(h)$. 
Pointwise, we have 
$|\,|R_\ell v_j|-|v_j|\,|\le|\pi_{b_j}(\ell)v_j-v_j|$.
Thus, \eqref{eq:fc-seq} and \eqref{eq:fc-gap}, applied to $|v_j|$,
give $\||v_j|-m(|v_j|)\|_{L^2(m)}\to0$. Since $\|v_j\|_{L^2(m)}=1$ and
$m(|v_j|)\ge0$, the identity
$\||v_j|-m(|v_j|)\|_{L^2(m)}^2=1-m(|v_j|)^2$ gives
$m(|v_j|)\to1$. Consequently $\||v_j|-1\|_{L^2(m)}\to0$.
Replacing $v_j$ by $v_j/|v_j|$ off its zero set and zero on its zero set changes it by $o_{L^2}(1)$,
preserves any scalar character and any single one-parameter frequency, and gives a sequence bounded
by one with norm tending to one. We will use this normalization whenever taking ratios of vectors.

Fix $Q\in\mathfrak k$ and $s\in\mathbb R$, and use the
normalization $|v_j|\leq1$ just described. Set
\begin{align}
k_j=\exp(sQ/b_j),\quad h_j=(R_{k_j}v_j)\overline{v_j}.
\end{align}
The continuity of $Qp_\ell$, locally uniformly in $\ell$, gives
\begin{align}\label{eq:fc-small-compact-translation}
b_j(R_{k_j}p_\ell-p_\ell)
=\int_0^s R_{\exp(rQ/b_j)}Qp_\ell\,\rd r
\to sQp_\ell
\end{align}
uniformly on $M$ and on compact sets of $\ell$.
Since $R_{k_j}$ commutes with $R_\ell$, the almost invariance
of $v_j$ gives
\begin{align}\label{eq:fc-ratio-almost-invariance}
\sup_{\ell\in C}
\|e^{-isQp_\ell}R_\ell h_j-h_j\|_{L^2(m)}\to0
\end{align}
for every compact $C\subset\widetilde L$.
Indeed, before using \eqref{eq:fc-small-compact-translation},
the exponential factor is
$e^{-ib_j(R_{k_j}p_\ell-p_\ell)}$; it cancels the two factors
obtained by translating $R_{k_j}v_j$ and $\overline{v_j}$.
The product errors tend to zero in $L^2(m)$ because
both factors are bounded by one.

The functions $h_j\overline{h_i}$ are therefore almost
invariant for $R_\ell$ as $i,j\to\infty$: their common
factor $e^{isQp_\ell}$ cancels.
Moreover, $|h_j|\to1$ in $L^2(m)$, so
$\|h_j\overline{h_i}\|_{L^2(m)}\to1$.
Applying \eqref{eq:fc-gap} to these products yields
\begin{align}
|\langle h_i,h_j\rangle_m|
=|m(h_j\overline{h_i})|\to1.
\end{align}
For vectors with norms tending to one, this is equivalent to
\begin{align}
\inf_{|c|=1}\|h_j-ch_i\|_{L^2(m)}\to0.
\end{align}
Choose a subsequence for which these distances between
successive terms are summable, and multiply each term by
a constant of modulus one to align the successive terms.
It then converges in $L^2(m)$ to a function $h_s$.
Passing to the limit in \eqref{eq:fc-ratio-almost-invariance}
gives
\begin{align}\label{eq:fc-ratio-limit}
|h_s|=1\quad m\text{-almost everywhere},\quad
R_\ell h_s=e^{isQp_\ell}h_s.
\end{align}
For $s$ sufficiently small, \eqref{eq:fc-gap} and
\eqref{eq:fc-ratio-limit} give
\begin{align}
\|h_s-m(h_s)\|_{L^2(m)}
\leq C_{C_0}\sup_{\ell\in C_0} \|(e^{isQp_\ell}-1)h_s\|_{L^2(m)}\quad 
\leq C_{C_0}|s|\sup_{\ell\in C_0} \|Qp_\ell\|_{L^\infty(m)}.
\end{align}
Since $\|h_s\|_{L^2(m)}=1$, this also implies
$|m(h_s)|^2=1-O_{Q,p,C_0}(s^2)$.
Multiplying $h_s$ by a constant of modulus one, we may
therefore arrange $m(h_s)>0$ and obtain
\begin{align}
\|h_s-1\|_{L^2(m)}^2
=2(1-m(h_s))\leq C_{Q,p,C_0}s^2.
\end{align}
The quotients $(h_s-1)/(is)$ are bounded in $L^2(m)$.
Choose a sequence $s\to0$ along which they converge weakly to
$v\in L^2(m)$. For every fixed $\ell$, the identity for $h_s$
gives
\begin{align}
R_\ell\frac{h_s-1}{is}-\frac{h_s-1}{is}
 =\frac{e^{isQp_\ell}-1}{is}h_s
 \to  Qp_\ell
 \quad\text{in }L^2(m).
\end{align}
Here $Qp_\ell$ is bounded and $h_s\to1$ in $L^2(m)$.
The left side converges weakly to $R_\ell v-v$, so
$R_\ell v-v=Qp_\ell$. On the diagonal subgroup this yields
\begin{align}
 \left\|\int_0^tR_{a_r}Qf\,\rd r\right\|_{L^2(m)}
 =\|R_{a_t}v-v\|_{L^2(m)}\leq2\|v\|_{L^2(m)}.
\end{align}
Since $m(Qf)=0$, \eqref{eq:fc-variance-polarization} for the
split flow and the last bound give
\begin{align}\label{eq:fc-compact-zero-variance}
D_A(Qf,Qf)
=\lim_{t\to\infty}\frac1t
\left\|\int_0^tR_{a_r}Qf\,\rd r\right\|_{L^2(m)}^2=0.
\end{align}

This conclusion holds for every $Q\in\mathfrak k$.
By \eqref{eq:variance-distribution}, $D_{Qf}^A=0$.
Since $Q$ commutes with $A$, differentiation under the
distributional correlation integral gives $QD_f^A=D_{Qf}^A=0$.
Consequently $R_{\exp(tQ)}D_f^A=D_f^A$ for every $t$.
The connected group $K$ is generated by these one-parameter
subgroups, so $D_f^A$ is $K$-invariant. Haar averaging and
commutation with the split flow now give
\begin{align}
D_{f-P_Kf}^A=D_f^A-P_KD_f^A=0.
\end{align}
A second application of \eqref{eq:variance-distribution} and
Lemma \ref{zero} gives a smooth real $v_0$ satisfying
$f-P_Kf=Av_0$. Denote by $P_E$ averaging over the compact
closure of $\exp(\mathbb RE)$.
The function $f-P_Kf$ is $E$-invariant. Since $P_E$ commutes
with $A$, the function $\bar v_0=P_Ev_0$ satisfies
\begin{align}\label{eq:fc-compact-average-transfer}
X\bar v_0=A\bar v_0=P_E(f-P_Kf)=f-P_Kf
=\tau-P_K\tau.
\end{align}
The speed $P_K\tau$ is smooth, positive, and $K$-invariant.
Lemma \ref{lem:speedconj} gives a smooth conjugacy to this
speed and transfers the fixed-strip Sobolev resolvent bounds
in both directions. Thus failure of the required bound is
preserved. Equation \eqref{eq:fc-averaged-distribution} also
preserves the two flatness identities.
In what follows, $f$ and $p$ refer to this averaged speed.
The defining root-leg integrals of $p$ are $K$-invariant,
because $K$ centralizes $L$ and fixes $f$; the cocycle law
then gives $R_kp_\ell=p_\ell$ for all $k\in K$ and
$\ell\in\widetilde L$.
Apply the isotypic refinement of Lemma \ref{lem:fc-fixed} to the
averaged speed. Suppose along a subsequence that the unit vector
$v_j$ belongs to a $K$-type of dimension $d_j\ge2$. 
Write that isotypic space as $V_j\otimes\mathcal M_j$,
where $K$ acts irreducibly on the $d_j$-dimensional space
$V_j$ and trivially on the multiplicity space $\mathcal M_j$.
Choose an orthonormal basis $(e_a)$ of $\mathcal M_j$ and
write $v_j=\sum_a v_{j,a}\otimes e_a$.
Define the positive operator on $V_j$ by
\begin{align}
D_j w=\sum_a v_{j,a}\langle v_{j,a},w\rangle_{V_j}.
\end{align}
The sum converges in trace norm, and
$\operatorname{tr}D_j=\sum_a\|v_{j,a}\|^2=1$.
Thus $D_j$ records the coefficient of the $K$-action on
$v_j$, including its possible multiplicities.
Since $\operatorname{tr}(D_j^2)\leq(\operatorname{tr}D_j)^2=1$,
Schur orthogonality \cite[Corollary 4.10]{Knapp} for probability Haar measure gives
\begin{align}\label{eq:fc-character-coefficient}
\int_K|\langle R_kv_j,v_j\rangle_m|^2\,\rd k
=\frac{\operatorname{tr}(D_j^2)}{d_j}\leq\frac1{d_j}.
\end{align}
Choose $k_j$ with $|\langle R_{k_j}v_j,v_j\rangle_m|\leq d_j^{-1/2}$
before normalizing the modulus of $v_j$.
This normalization changes the coefficient by $o(1)$, uniformly
in $k_j$. Denote the normalized vectors again by $v_j$ and set
$h_j=(R_{k_j}v_j)\bar v_j$. Since $p$ is $K$-invariant, the two
twists cancel in $h_j$, so it is almost invariant under the
ordinary $L$-action. Moreover,
\begin{align}
 \|h_j\|_{L^2(m)}\to1,\quad
 |m(h_j)|=|\langle R_{k_j}v_j,v_j\rangle_m|
 \leq d_j^{-1/2}+o(1)\leq 2^{-1/2}+o(1).
\end{align}
But \eqref{eq:fc-gap} gives $\|h_j-m(h_j)\|_{L^2(m)}\to0$. Orthogonality
to the constants yields
\begin{align}
 |m(h_j)|^2=\|h_j\|_{L^2(m)}^2-\|h_j-m(h_j)\|_{L^2(m)}^2\to1,
\end{align}
a contradiction.

Consequently, for all sufficiently large $j$, the original unit vector belongs to an isotypic space
of a one-dimensional representation of $K$. Its multiplicity may exceed one, but every vector in
that space transforms by the same character. Denote the character differentials by $i\lambda_j$,
$\lambda_j\in\mathfrak k^*$. They satisfy $\lambda_j(E)-b_jc\to0$. If every character vanishes on $E$, the detuning
$\lambda_j(E)-b_jc\to0$ contradicts $c>0$.
Otherwise, choose $\kappa_0\in\mathfrak k^*$ annihilating
$[\mathfrak k,\mathfrak k]$ and satisfying $\kappa_0(E)=1$.
This is possible because the abelianization is one-dimensional
and the image of $E$ in it is nonzero. Since each character
differential annihilates $[\mathfrak k,\mathfrak k]$,
$\lambda_j=\lambda_j(E)\kappa_0$. Dividing the detuning
identity by $b_j$ therefore gives
\begin{align}\label{eq:fc-kappa}
 \lambda_j/b_j\to\kappa\in\mathfrak k^*,\quad\kappa(E)=c>0.
\end{align}
Since $b_j\to+\infty$ and $c>0$, the detuning identity forces $\lambda_j(E)\to+\infty$.
Passing to a subsequence, we can and do assume that the characters are pairwise distinct.

Apply Lemma \ref{lem:affine-invariant-graph} to the new, $K$-invariant
speed and the sequence just obtained. Lemma \ref{lem:fc-flat}
provides the $C^1$ cocycle, and \eqref{eq:fc-kappa} supplies its
limiting compact momentum. We obtain the continuous one-form
$\alpha$ satisfying \eqref{eq:fc-graph} and \eqref{eq:fc-green}.
The remaining issue is its transverse curvature.

Set $F=d\alpha$ in distributions. Exterior differentiation of
\eqref{eq:fc-graph} makes $F$ invariant under $L$. To identify its
contraction with $V_0\in\mathfrak l$, put $\ell_t=\exp(tV_0)$.
The cocycle identity and its continuous infinitesimal form give
\begin{align}
p_{\ell_t}(x)=\int_0^t\zeta(V_0)(x\ell_s)\rd s.
\end{align}
Consequently $p_{\ell_t}/t\to\zeta(V_0)$ uniformly on $M$.
By \eqref{eq:fc-graph},
$(r_{\ell_t}^*\alpha-\alpha)/t=d(p_{\ell_t}/t)$.
Pairing with a smooth test form and passing to the limit gives
$\mathcal L_{V_0}\alpha=d(\zeta(V_0))$ in distributions.
Cartan's identity and $\alpha(V_0)=\zeta(V_0)$ now yield
$\iota_{V_0}F=0$. For $Q\in\mathfrak k$, compact invariance gives
$\mathcal L_Q\alpha=0$, and $\alpha(Q)=\kappa(Q)$ is constant, so
the same identity gives $\iota_QF=0$.

For $V_1,V_2\in W_+$, differentiating the first integral in
\eqref{eq:fc-green} gives
\begin{align}
V_1\alpha(V_2)
=-\int_0^\infty e^{-2\lambda t}R_{a_t}(V_1V_2f)\,\rd t.
\end{align}
This integral converges uniformly. The corresponding integral
for two fields in $W_-$ converges uniformly on negative time.
Their brackets belong to $\mathfrak l$, on which $\alpha$
is continuous. Hence $F(V_1,V_2)$ is continuous for each
same-sign pair. Invariance of $F$ under $a_t$ gives
\begin{align}
F(V_1,V_2)=e^{-2\lambda t}R_{a_t}F(V_1,V_2)
\quad(V_1,V_2\in W_+).
\end{align}
Taking supremum norms and letting $t\to+\infty$ proves
$F(V_1,V_2)=0$. For $W_-$, let $t\to-\infty$ instead.

Consider now the linear map from the finite-dimensional space
$\Lambda^2(W_+\oplus W_-)$ to scalar distributions given by
$V\wedge W\mapsto F(V,W)$.
The $L$-invariance of $F$ makes its kernel invariant under
the induced $L$-action. The same-sign subspaces have
$A$-weights $2\lambda$ and $-2\lambda$, and they lie in
this kernel. The quotient consequently has only weight zero,
so $A$ acts by zero on it.
On the quotient, the identities $[A,S]=2\lambda S$ and
$[A,U]=-2\lambda U$ then imply that $S$ and $U$ also act
by zero. Since $A,S,U$ generate $\mathfrak l$ and $L$ is
connected, every distribution in the image is $L$-invariant.
In particular, each mixed coefficient $F(V,W)$ is invariant
under every $R_\ell$, $\ell\in L$.
For $V\in W_+$ and $W\in W_-$, the zero-weight space in
\eqref{eq:fc-modules} gives
$[V,W]=d_{VW}A+Q_{VW}$, with $Q_{VW}\in\mathfrak k$.
Differentiate the finite truncations of \eqref{eq:fc-green}
and then pass to the limit in distributions. The factors
$e^{\lambda t}$ and $e^{-\lambda t}$ cancel the factors
from the additional derivative, so
\begin{align}
V\alpha(W)&=\int_{-\infty}^0R_{a_t}(VWf)\,\rd t,\nonumber\\
W\alpha(V)&=-\int_0^\infty R_{a_t}(WVf)\,\rd t.
\end{align}
Both pairings are absolutely convergent against smooth tests:
$VWf,WVf$ are smooth and centered, and \eqref{coeff} applies.
Moreover, $Q_{VW}f=0$ by $K$-invariance, and
$\int_{-\infty}^0R_{a_t}Af\,\rd t=f$ in distributions.
The exterior derivative formula therefore gives
\begin{align}\label{eq:fc-curv}
F(V,W)
&=\int_{-\infty}^0R_{a_t}(VWf)\,\rd t
+\int_0^\infty R_{a_t}(WVf)\,\rd t
-d_{VW}f-\kappa(Q_{VW})\nonumber\\
&=\int_{\mathbb R}R_{a_t}(WVf)\,\rd t-\kappa(Q_{VW}).
\end{align}
In the second equality we used
$VWf=WVf+d_{VW}Af$.
The full-line integral in \eqref{eq:fc-curv} is consequently $L$-invariant. To prove that it
vanishes, translate by the long unipotent $u_s$ and pair with a smooth test. At each fixed
$t$, $u_sa_t$ leaves compact
sets as $s\to\infty$ and the integrand tends to zero. In the standard two-dimensional model the
triangular matrix $u_sa_t$ has diagonal entries $e^{\lambda t}$ and $e^{-\lambda t}$ up to fixed
normalization, so $d_L(e,u_sa_t)\geq c'|t|-C'$ uniformly in $s$. The same estimate follows from the ambient adjoint representation and therefore holds in finite central covers as well. The smooth matrix-coefficient bound
\cite[(1.2)--(1.4)]{BEG20} supplies the majorant $C_{V,W,\mathrm{test}} e^{-c''|t|}$ because $WVf$ is centered. Dominated
convergence and invariance force the full-line distribution to vanish. This argument establishes
that every coefficient of $F$ evaluated on right-translation vector fields is constant, including those for which a
second classical transverse derivative was unavailable.

Define a smooth one-form $\beta$ with constant coefficients
in the homogeneous frame by
\begin{align}
\beta(Z)=\int_M\alpha(Z)\,\rd m,\quad Z\in\mathfrak g.
\end{align}
For homogeneous $V,W$, integration of the distributional
identity
$F(V,W)=V\alpha(W)-W\alpha(V)-\alpha([V,W])$
against the constant function $1$ gives
\begin{align}
F(V,W)
=-\int_M\alpha([V,W])\,\rd m
=-\beta([V,W])=d\beta(V,W).
\end{align}
Here $F(V,W)$ is constant, as just proved, and both derivative
terms have integral zero: the flows of $V,W$ preserve $m$, so
integration by parts moves the derivatives onto $1$.
Thus $d\beta=F$.

Taking Haar means in \eqref{eq:fc-cocycle-law} shows that
$\ell\mapsto m(p_\ell)$ is a continuous homomorphism from
$\widetilde L$ to $(\mathbb R,+)$.
Its differential vanishes on brackets, and
$[\mathfrak l,\mathfrak l]=\mathfrak l$, so it vanishes
identically by connectedness. Differentiating at the identity
gives $\beta|_{\mathfrak l}=m(\zeta)=0$.
Also $\beta|_{\mathfrak k}=\kappa$, since
$\alpha|_{\mathfrak k}=\kappa$ is constant.
Consequently
\begin{align}\label{eq:fc-closed-form}
\omega=\alpha-\beta,\quad d\omega=0,\quad
\omega|_{\mathfrak l}=\zeta,\quad
\omega|_{\mathfrak k}=0.
\end{align}
The form $\omega$ is continuous and closed in distributions.
The local primitive argument used in Lemma \ref{lem:fc-flat}
therefore supplies $C^1$ local primitives.
Its integral along a lifted $L$-path from $x$ to $x\ell$
is $p_\ell(x)$, because its restriction to that orbit is
$\zeta$.
Choose smooth closed real forms $\vartheta_1,\ldots,\vartheta_d$
whose classes form a basis of the lattice
$2\pi H^1(M;\mathbb Z)$ in $H^1(M;\mathbb R)$.
Here the lattice denotes the image in real cohomology; torsion
classes have zero image. Equivalently, integer combinations
of these classes have periods in $2\pi\mathbb Z$.
Average each form over $K$.
This preserves its cohomology class because every right
translation by an element of the connected group $K$ is
isotopic to the identity.

Each averaged form $\vartheta_a$ annihilates $\mathfrak k$.
Indeed, for $Q\in\mathfrak k$, invariance and closedness give
$d(\vartheta_a(Q))=\mathcal L_Q\vartheta_a-\iota_Qd\vartheta_a=0$,
so $\vartheta_a(Q)$ is constant on $M$.
For arbitrary homogeneous $V,W$, integrate $d\vartheta_a(V,W)=0$
against $m$; the derivative terms have zero integral, giving
$\int_M\vartheta_a([V,W])\,\rd m=0$.
Since $[\mathfrak g,\mathfrak g]=\mathfrak g$, the mean of
$\vartheta_a(Q)$ is zero. Its constant value is therefore zero.

Write $[\omega]=\sum_{a=1}^d t_a[\vartheta_a]$.
For each $j$, choose integers $n_{j,a}$ such that
$s_{j,a}=b_jt_a-n_{j,a}\in[0,1]$, and put
\begin{align}\label{eq:fc-period-reduction}
\theta_j=\sum_{a=1}^d s_{j,a}\vartheta_a.
\end{align}
If $d=0$, take $\theta_j=0$.
The forms $\theta_j$ lie in a compact subset of a
finite-dimensional space, and $b_j\omega-\theta_j$ has
periods in $2\pi\mathbb Z$.
Pass to a subsequence such that $\theta_j\to\theta$ smoothly,
retaining the pairwise distinct characters obtained after
\eqref{eq:fc-kappa}.
Fixing a basepoint, integration modulo $2\pi$ defines
\begin{align}\label{eq:fc-circle-transfer}
g_j(x)=\exp\left(i\int_{x_0}^x(b_j\omega-\theta_j)\right),
\quad g_j^{-1}\rd g_j=i(b_j\omega-\theta_j).
\end{align}
The integral is independent of the chosen path modulo
$2\pi$. The local $C^1$ primitives show that $g_j$ is $C^1$.
Both forms annihilate $\mathfrak k$, so $g_j$ is constant
on each connected $K$-orbit and hence is $K$-invariant.

Let $q_{j,\ell}(x)$ be the integral of $\theta_j$ along
a lifted $L$-path from $x$ to $x\ell$.
Closedness makes it independent of the lifted path.
Equations \eqref{eq:fc-closed-form} and
\eqref{eq:fc-circle-transfer} give
\begin{align}\label{eq:fc-adjusted-twist}
R_\ell g_j=e^{i(b_jp_\ell-q_{j,\ell})}g_j,\quad
e^{-iq_{j,\ell}}R_\ell(g_j^{-1}v_j)
=g_j^{-1}e^{-ib_jp_\ell}R_\ell v_j.
\end{align}
On a compact set of $\ell$, the local word sections from
Lemma \ref{lem:fc-flat} give paths of uniformly bounded
length. Thus smooth convergence of $\theta_j$ implies
uniform convergence of $q_{j,\ell}$ to the corresponding
integral $q_\ell$ of $\theta$.
The vectors $g_j^{-1}v_j$ are consequently almost invariant
for the same limiting representation $e^{-iq_\ell}R_\ell$,
and retain the original $K$-characters.
Writing $w_j=g_j^{-1}v_j$, put $v'_j=w_j/|w_j|$ where $w_j$ is nonzero, and zero on its zero set.
Since $|v_j|$ converges to $1$ in $L^2$, this replacement costs $o(1)$ in $L^2$ and preserves both
the character and almost invariance. Then $v'_{j+1}\overline{v'_j}$ is almost invariant under the
ordinary $L$-action and has $L^2$ norm tending to one. Its Haar mean is zero, since the consecutive
characters are distinct. This violates \eqref{eq:fc-gap}. 
The contradiction proves the fixed-strip resolvent bound
at large imaginary frequencies.
For the remaining frequencies, apply
Proposition \ref{prop:localstrip} to a bounded segment
of the imaginary axis overlapping both high-frequency
regions.
The gluing argument following
Proposition \ref{prop:physical-criterion} then gives
a holomorphic continuation of the centered resolvent
to a neighborhood of a closed strip, with a polynomial
bound between fixed Sobolev spaces.
Proposition \ref{prop:strip-inversion} therefore gives
\eqref{mix} for the averaged speed.
The original speed is related to this averaged speed
by the smooth orbit conjugacies constructed above.
Lemma \ref{lem:speedconj} transfers the correlation estimate
through these conjugacies, so the time-changed flow
with the original speed also satisfies \eqref{mix}.
This completes the proof.
\end{proof}

\begin{corollary}[Flat rank-one pairs with no resonant compact character]\label{cor:fc-rankone}
Let $G$ be a connected noncompact simple real Lie group of real rank one, with its finite-center
realization on a compact lattice quotient $M=\Gamma\backslash G$. Let $A\in\mathfrak g$ be a nonzero
real split generator. Choose a closed connected subgroup $L<G$ locally isomorphic to
$\mathrm{SL}_2(\mathbb R)$, with Lie algebra spanned by $S,A,U$ satisfying
\begin{align}
 [A,S]=\rho S,\quad [A,U]=-\rho U,\quad [S,U]=d_0A,\quad \rho>0,\quad d_0\ne0.
\end{align}
For a maximal compact subgroup $K_0<G$, put $C=Z_{K_0}(L)^0$. Let $J\in\operatorname{Lie}(C)$,
$X=A+J$, and suppose every continuous character $\chi:C\to S^1$ has $d\chi(J)=0$. For any smooth
positive $\tau$ set $f=\tau-m(\tau)$. If $SU D_f^X=US D_f^X=0$, then the time change $X/\tau$
satisfies \eqref{mix}. In particular, for a pure split generator $X=A$ a single pair satisfying both
ordered flatness identities suffices. The compact-character hypothesis also holds whenever
$\operatorname{Lie}(C)$ is semisimple.
\end{corollary}
\begin{proof}
The purpose of the compact-character hypothesis is to make the last
part of Theorem \ref{thm:fc-SU} unnecessary. We still need its
compact-averaging argument, but the detuning in \eqref{eq:fc-seq}
will already contradict the character hypothesis.

By $[S,U]=d_0 A$ and $XD_f^X=0$ the two identities imply $JD_f^X=0$. Applying the first variance
argument of Lemma \ref{lem:fc-flat} to the torus closure of $\exp(\mathbb RJ)$ reduces the speed by
smooth orbit displacement to a $J$-invariant positive speed. This preserves $D_f^X$, which now
equals $D_f^A$. The computation of $d_L\zeta$ in that lemma uses only the displayed three bracket
identities and contraction of the two lines. Thus, their canonical real holonomies extend to a
cocycle $p$ on $\widetilde L$. For the present proof only its derivatives along $C$ and the
long-root group are needed. In fact for $Q\in\operatorname{Lie}(C)$, $Q$ commutes with $A,S,U$, so
$Qp_{s_y}$ and $Qp_{u_y}$ are the respective absolutely convergent stable and unstable leg formulas
applied to $Qf$. Their integrands are bounded by $C_{R,S,U,Q} e^{-\rho |t|}$ for $|y|\leq R$, giving
continuity, uniformly on compact sets of legs. The cocycle law and the local word sections extend
this to all $\ell$. All hypotheses of Lemma \ref{lem:fc-fixed} are satisfied.

If the resolvent $R(z)=(z-X/\tau)^{-1}$ failed to admit
the holomorphic continuation and polynomial operator-norm
bound at large imaginary frequencies specified in
Lemma \ref{lem:fc-fixed}, 
Lemma \ref{lem:fc-fixed} would give unit vectors $v_j$ and
$b_j\to+\infty$ satisfying \eqref{eq:fc-seq}.
For each $Q\in\operatorname{Lie}(C)$, the derivatives
$Qp_\ell$ just established allow the calculation
\eqref{eq:fc-small-compact-translation}--\eqref{eq:fc-compact-zero-variance}
with $C$ in place of $K$. In particular $D_A(Qf,Qf)=0$.
It follows that $QD_f^A=0$ for all such $Q$.
Connectedness of $C$ then makes $D_f^A$ invariant under $C$, and
\begin{align}
D_{f-P_Cf}^A=(I-P_C)D_f^A=0.
\end{align}
Lemma \ref{zero} gives $f-P_Cf=Av$ with $v$ smooth.
Averaging $v$ over the closure of $\exp(\mathbb RJ)$ gives
$\bar v$ with $X\bar v=A\bar v=f-P_Cf$, exactly as in
\eqref{eq:fc-compact-average-transfer}.
We may therefore replace $\tau$ by the positive
$C$-invariant speed $P_C\tau$, using Lemma \ref{lem:speedconj}.

Apply the isotypic conclusion of Lemma \ref{lem:fc-fixed}
to this speed. If a chosen irreducible $C$-representation
has dimension at least two, \eqref{eq:fc-character-coefficient}
gives $k_j\in C$ with
$|\langle R_{k_j}v_j,v_j\rangle_m|\leq2^{-1/2}$.
After normalizing the moduli, the products
$(R_{k_j}v_j)\overline{v_j}$ have norms tending to one
and are almost invariant for the unweighted $L$-action.
Their means have absolute value at most $2^{-1/2}+o(1)$,
contradicting \eqref{eq:fc-gap}.
Thus only one-dimensional representations remain.
Writing their differentials as $i\lambda_j$, the hypothesis
gives $\lambda_j(J)=0$. The frequency identity in
\eqref{eq:fc-seq} would then read
\begin{align}
\lambda_j(J)-b_jm(\tau)=-b_jm(\tau)\to0,
\end{align}
which is impossible because $m(\tau)>0$ and $b_j\to+\infty$.

The preceding contradiction proves the holomorphic
continuation and polynomial resolvent bound at large
imaginary frequencies required in Lemma \ref{lem:fc-fixed}.
For the remaining frequencies, apply
Proposition \ref{prop:localstrip} to a bounded segment
of the imaginary axis overlapping both high-frequency
regions.
The gluing argument following
Proposition \ref{prop:physical-criterion} then gives
a holomorphic continuation of the centered resolvent
to a neighborhood of a closed strip, with a polynomial
bound between fixed Sobolev spaces.
Proposition \ref{prop:strip-inversion} gives \eqref{mix}
for the averaged speed, and Lemma \ref{lem:speedconj}
transfers this estimate through the smooth orbit
conjugacies to the original speed.
This proves the main assertion of the corollary.

When $J=0$, every nonzero $J$-mode has frequency zero.
Thus the first application of Lemma \ref{lem:fc-fixed}
would already give
\begin{align}
\eta_j-b_jm(\tau)=-b_jm(\tau)\to0,
\end{align}
which is impossible because $m(\tau)>0$ and
$b_j\to+\infty$.
Hence, for $X=A$, the two ordered flatness identities
alone suffice for the preceding argument.

Finally, suppose that $\operatorname{Lie}(C)$ is semisimple.
For any continuous character $\chi:C\to S^1$,
its differential
$d\chi:\operatorname{Lie}(C)\to i\mathbb R$
annihilates every bracket, since $i\mathbb R$ is abelian.
The identity
\begin{align}
[\operatorname{Lie}(C),\operatorname{Lie}(C)]
=\operatorname{Lie}(C)
\end{align}
therefore implies $d\chi=0$, and in particular
$d\chi(J)=0$.
Thus the compact-character hypothesis is automatically
satisfied in this case.
Both additional assertions follow, completing the proof
of the corollary.
\end{proof}

\subsection{Long-root slices after compact averaging}
\label{sec:normalizerflat}
Here $G$ is connected with simple real-rank-one Lie algebra, $M=\Gamma\backslash G$ is a compact
lattice quotient in the finite-center realization, and $X=A+E$, where $A$ is split and $E$ belongs
to the Lie algebra of its connected compact centralizer $K$. We use the stable-line convention of
Section \ref{sec:fc}. For a smooth positive speed $\tau$, let $c=m(\tau)$, $f=\tau-c$ and $D=D_f^A$.
A long-root slice is specified by a unit vector $v$ in the real space of positive long roots. Write
$S_v$ for its root field and $U_v$ for the opposite field obtained by a fixed Cartan involution and
constant normalization. These assignments are real linear and $K$-equivariant. Say the slice is flat
if $S_v U_vD=U_v S_vD=0$. In the split realization the two expressions agree, since $[S_v,U_v]$ is a
multiple of $A$ and $AD=0$.

\begin{corollary}[A compact normalizer of a flat slice]\label{cor:quat-normalizer}
Let $G$ be connected with finite center and locally isomorphic to $\mathrm{Sp}(n,1)$, $n\ge2$, or
$F_{4(-20)}$. Let $M=\Gamma\backslash G$ be a compact lattice quotient, $A$ nonzero hyperbolic,
$K=Z_{K_{\max}}(A)^0$ for a compatible maximal compact $K_{\max}$, and $X=A+E$ with
$E\in\operatorname{Lie}(K)$. Let $\tau>0$ be smooth and $D=D_{\tau-m(\tau)}^A$. In the quaternionic
case let $B$ be the connected compact factor acting by the same quaternionic scalar on the two
coordinates of the Cartan block $\mathbb H^{1,1}$. Suppose $\tau$ is invariant under both $B$ and
$\exp(\mathbb RE)$. In the exceptional case suppose $\tau$ is $K$-invariant. If some normalized
long-root pair $S_v,U_v$ has $S_v U_vD=U_v S_vD=0$, then the time change $X/\tau$ satisfies
\eqref{mix}. This also holds for any positive speed smoothly $X$-cohomologous to such a
representative.
\end{corollary}
\begin{proof}
The quaternionic case uses an element of the compact normalizer
that reverses a circle character. The exceptional case uses a
semisimple compact centralizer and
Corollary \ref{cor:fc-rankone}. 
We use the root and compact-group descriptions established in
the proof of Corollary \ref{cor:bc-angular-basic}.

In both cases $R_{\exp(tX)}f=R_{a_t}f$ with $a_t=\exp(tA)$, so $D_f^X=D$. First suppose $G$ is
quaternionic. As in the proof of Corollary \ref{cor:bc-angular-basic}, $\mathfrak k=\mathfrak
b\oplus\mathfrak d$ with $\mathfrak b=\mathfrak{sp}(1)$ on the Cartan block and $\mathfrak
d=\mathfrak{sp}(n-1)$ on its complement. Write $D_0$ for the connected compact subgroup with Lie
algebra $\mathfrak d$. This group commutes with $B$ and with every long-root slice. The positive
long-root space on the first block is $\operatorname{Im}\mathbb H$. The adjoint action of $B$ on
this space is $v\mapsto qvq^{-1}$, so it is transitive on the unit sphere. Since $D$ is
$B$-invariant, flatness transfers to every unit imaginary quaternion $v$.

Write $E=E_B+E_D$ in the two compact ideals. If $E_B\ne0$ choose a unit
$i\in\operatorname{Im}\mathbb H$ in its direction. If $E_B=0$ choose any $i$. Then $L_i$, the triple
subgroup for $(S_i,A,U_i)$, is centralized by $E$. Its connected centralizer in $K$ is $C=D_0 T_i$,
where $T_i\subset B$ is the circle fixing $i$. Indeed the Cartan block acts on either line by
conjugation on $i$ and the spectator block commutes with the whole triple. 
The equality $C=D_0T_i$ is an equality of connected subgroups;
the two factors may have a finite intersection, which does not
affect their Lie algebras or the character differentials below.
The proof of Lemma \ref{lem:fc-flat} through
leafwise closedness constructs the canonical real cocycle $p$ on $\widetilde L_i$ by the two ordered
flatness identities. Its derivatives along $C$ are continuous locally uniformly in
$\ell\in\widetilde L_i$, since for $Q\in\operatorname{Lie}(C)$ the derivative along $Q$ is the same
convergent leg integral with input $Qf$. This uses only $[Q,A]=[Q,S_i]=[Q,U_i]=0$.

Suppose the required high-frequency fixed-strip bound failed. By Lemma \ref{lem:fc-fixed} and the
full compact-averaging argument in the proof of Theorem \ref{thm:fc-SU}, with $C$ in place of its
compact centralizer, $\tau$ is smoothly $X$-cohomologous to $P_C\tau$. 
Specifically, apply \eqref{eq:fc-small-compact-translation}--\eqref{eq:fc-compact-zero-variance}
to $Q\in\operatorname{Lie}(C)$. These equations use only
the continuous derivatives $Qp_\ell$, commutation of $C$ with
$L_i$, and the unweighted gap \eqref{eq:fc-gap}.
They give $D_A(Qf,Qf)=0$ for every such $Q$.
The transfer $f-P_Cf=Av$ supplied by Lemma \ref{zero}
can be averaged over the closure of $\exp(\mathbb RE)$.
The right side is $E$-invariant, so the averaged function
$\bar v$ satisfies $X\bar v=A\bar v=f-P_Cf$, as in
\eqref{eq:fc-compact-average-transfer}.
Averaging over $C$ here amounts to averaging over $D_0$ alone since $\tau$ was $B$-invariant. 
Thus, the result is still $B$-invariant. 
It is flat in the $i$-slice since $C$ commutes with its fields, 
or by invariance of $D_f^X$ under addition of a smooth $X$-coboundary. 
Replace the speed by this positive representative via Lemma \ref{lem:speedconj}. 
If the fixed-strip bound now held, the same conjugacy would already finish the proof.

Apply the isotypic conclusion of Lemma \ref{lem:fc-fixed} and the Schur orthogonality argument of
Theorem \ref{thm:fc-SU} to $C$ and $L_i$. This produces unit almost-invariant vectors in
$C$-characters $\chi_j$, with real differentials $\lambda_j=d\chi_j/i$ and $\lambda_j(E)-b_jc\to0$.
The group $D_0$ is connected semisimple, so $\lambda_j(E_D)=0$. This is already a contradiction if
$E_B=0$. Otherwise $\chi_j$ restricts nontrivially to $T_i$ at all large $j$. Take $k\in B$ with
$\mathrm{Ad}_k i=-i$. Then $k$ normalizes $L_i$, acts by inversion on $T_i$, and preserves $f$. The
canonical cocycle obeys
\begin{align}
R_k p_{k^{-1}\ell k}=p_\ell,\quad R_k\pi_b(k^{-1}\ell k)=\pi_b(\ell)R_k\quad(\ell\in\widetilde L_i),
\end{align}
where the conjugation is lifted to the simply connected group. On the root lines this follows
directly by substituting in their integrals, using $[k,A]=0$ and $R_k f=f$. The cocycle law extends
it to all $\ell$. Thus, both $v_j$ and $R_kv_j$ are almost invariant for the same twist. Replace
$v_j$ by $v_j/|v_j|$ where $v_j\ne0$ and by zero elsewhere. As in the proof of
Theorem \ref{thm:fc-SU}, the subgroup gap gives $|v_j|\to1$ in $L^2$, so this replacement changes
$v_j$ by $o(1)$ in $L^2$ and preserves its character. 
Set $h_j=(R_kv_j)\overline{v_j}$ after this normalization.
The common factors $e^{ib_jp_\ell}$ cancel, so
$\sup_{\ell\in C_1}\|R_\ell h_j-h_j\|_{L^2(m)}\to0$
on every compact $C_1\subset\widetilde L_i$, and
$\|h_j\|_{L^2(m)}\to1$.
For $t\in T_i$, the identity $k^{-1}tk=t^{-1}$ gives
\begin{align}
R_t(R_kv_j)=R_kR_{t^{-1}}v_j
=\chi_j(t)^{-1}R_kv_j,\quad
R_th_j=\chi_j(t)^{-2}h_j.
\end{align}
Since $\chi_j|_{T_i}$ has nonzero differential for large $j$,
its square is a nontrivial character of the connected circle.
Choose $t\in T_i$ with $\chi_j(t)^{-2}\ne1$.
Haar invariance then gives
$m(h_j)=m(R_th_j)=\chi_j(t)^{-2}m(h_j)$, hence $m(h_j)=0$.
Equation \eqref{eq:fc-gap} would now imply
$\|h_j\|_{L^2(m)}\to0$, a contradiction.
This proves the high-frequency alternative of
Lemma \ref{lem:fc-fixed}. Combine it with
Proposition \ref{prop:localstrip} and then apply
Proposition \ref{prop:strip-inversion} to obtain \eqref{mix}.

For $F_{4(-20)}$ the long-root Lorentz subgroup is locally $\mathrm{SO}_0(8,1)$, and its compact
Cartan centralizer accounts for the entire $\mathfrak k=\mathfrak{so}(7)$, as proved in
Corollary \ref{cor:bc-angular-basic}. The action on the seven-dimensional long-root space is the
standard infinitesimal action of $\mathfrak{so}(7)$. 
On this real seven-dimensional space, the infinitesimal action
of $E$ is a skew-symmetric matrix $B_E$.
Its determinant satisfies
$\det B_E=\det(-B_E)=(-1)^7\det B_E$, so $\det B_E=0$.
Choose a unit vector $v$ in its kernel.
Then $[E,S_v]=0$, and equivariance of the opposite-root
assignment also gives $[E,U_v]=0$.
Transitivity of $K$ on the sphere and invariance of $D$ make this slice flat too. 
The connected compact centralizer of $L_v$ has Lie
algebra equal to the stabilizer $\mathfrak{so}(6)$ of $v$, since $K$ fixes $A$ and carries $U_v$
along with $S_v$. It is semisimple and contains $E$. Corollary \ref{cor:fc-rankone} now gives
\eqref{mix}. Finally Lemma \ref{lem:speedconj} transfers either conclusion under the specified
smooth cohomology.
\end{proof}

\begin{corollary}[Flat slices in real hyperbolic type]\label{cor:lorentz-flat-all}
Let $G$ be connected and locally isomorphic to $\mathrm{SO}_0(n,1)$, $n\ge3$, and let
$M=\Gamma\backslash G$ be a compact lattice quotient. Work in the finite-center realization. For
nonzero split $A$ let $K=Z_{K_{\max}}(A)^0$ in a compatible maximal compact subgroup $K_{\max}$ and
take $X=A+E$, $E\in\operatorname{Lie}(K)$. Let $\tau>0$ be smooth and right $K$-invariant, and put
$D=D^A_{\tau-m(\tau)}$. If some normalized opposite-root pair $S_v,U_v$ has $S_vU_vD=U_vS_vD=0$,
then $\tau=c+\theta(X)$ for a smooth closed real one-form $\theta$ on $M$ and $c=m(\tau)$. In
particular \eqref{mix} holds, including when $E$ has no fixed line in the root space. The same
exponential conclusion holds for every positive smooth speed smoothly $X$-cohomologous to such a
representative.
\end{corollary}
\begin{proof}
There exist three steps. First, compact invariance turns one flat
slice into a tensor identity for all opposite root directions.
Second, a unipotent translation eliminates the remaining
antisymmetric tensor. Third, the resulting closed form is smoothed
without changing its evaluation on $X$.

Put $m_0=n-1$. Under $\mathfrak k=\mathfrak{so}(m_0)$ the two opposite root spaces are standard real
modules. Identify both with $\mathbb R^{m_0}$ by $v\mapsto S_v,U_v$. Each root space is abelian, and
$[S_v,U_w]\in\mathbb RA\oplus\mathfrak k$. Let $D=D_f^A$, which is invariant under $K$ and $a_t$.
Transitivity of $K$ carries the flat identity to every unit $v$. By scaling it holds for all $v$. In
an orthonormal basis put $T_{ij}=S_iU_jD$. Polarization of $S_vU_vD=0$ gives $T_{ij}=-T_{ji}$. Write
$P_{kij}=S_kT_{ij}$. Commutation of the stable fields makes $P$ symmetric in its first two
indices. Antisymmetry of $T$ makes it skew in its last two. The two symmetries force $P=0$. To
see this without suppressing
an index calculation,
\begin{align}
P_{kij}=P_{ikj}=-P_{ijk}=-P_{jik}=P_{jki}=P_{kji}=-P_{kij}.
\end{align}
The first, third and fifth equalities use symmetry in the first
two indices. The second, fourth and sixth use antisymmetry in the
last two. Thus
$S_kT_{ij}=0$ for all $i,j,k$.

The equal and opposite weights give $T_{ij}=D^A_{S_iU_j f}$ since $S_iU_j$ commutes with $R_{a_t}$.
Take any nonzero homogeneous $S_k$ in the stable space. Translating $T_{ij}$ by $\exp(sS_k)$ and
pairing with a fixed smooth test gives an integral whose integrand tends to zero at each fixed $t$
as $s\to\infty$. Its absolute value is bounded by $C_{\mathrm{test}} e^{-c'|t|}$ uniformly in $s$. Indeed $S_iU_jf$
is centered and the triangular long-root $\mathrm{SL}_2$ matrix $\exp(sS_k)a_t$ has diagonal entries
of size $e^{\pm c''t}$, giving the same group-distance bound used in \eqref{eq:fc-curv}. Apply
\cite[(1.2)--(1.4)]{BEG20}. Thus, the translates tend weakly to zero. As $S_kT_{ij}=0$, each of these
translates equals $T_{ij}$, so $T_{ij}=0$ for all $i,j$.

Set $F_+=\int_0^\infty R_{a_t}f\,\rd t$ and $F_-=\int_{-\infty}^0R_{a_t}f\,\rd t$ distributionally.
Define a real one-form $\omega$ by prescribing its values on all the right-translation vector fields as follows:
\begin{align}
 \omega(A)=f,\quad \omega|_{\mathfrak k}=0,\quad
 \omega(S_i)=-S_iF_+,\quad\omega(U_i)=U_iF_- .
\end{align}
It is continuous by the uniform one-sided contraction in the last two formulas. It is $K$-invariant
because $F_+,F_-$ are $K$-invariant and the root-field assignments are equivariant. 
For $Q\in\mathfrak k$, $K$-invariance and $\omega(Q)=0$
give $\iota_Qd\omega=\mathcal L_Q\omega-d(\omega(Q))=0$.
Write $[A,S_i]=\rho S_i$ and $[A,U_i]=-\rho U_i$,
where $\rho>0$ is the root weight. Then
\begin{align}
d\omega(A,S_i)
&=-AS_iF_+-S_if+\rho S_iF_+
=-S_i(AF_+)-S_if=0,\nonumber\\
d\omega(A,U_i)
&=AU_iF_--U_if+\rho U_iF_-
=U_i(AF_-)-U_if=0.
\end{align}
For two stable fields the derivative terms cancel because
$[S_i,S_j]=0$, and their bracket term is zero; the same
reason applies to two unstable fields.
For a mixed pair write $[S_i,U_j]=d_{ij}A+Q_{ij}$ with
$Q_{ij}\in\mathfrak k$. Since $Q_{ij}F_+=0$, we obtain
\begin{align}
d\omega(S_i,U_j)
&=S_iU_jF_-+U_jS_iF_+-d_{ij}f\nonumber\\
&=S_iU_j(F_-+F_+)-[S_i,U_j]F_+-d_{ij}f
=T_{ij}-d_{ij}AF_+-d_{ij}f=T_{ij}=0.
\end{align}
These pairs exhaust the tangent space in real
hyperbolic type. Therefore $d\omega=0$ and $\omega(X)=f$, where the latter identity uses $X=A+E$, $E\in\mathfrak k$, and
$\omega|_{\mathfrak k}=0$. Choose a smooth closed real representative
$\theta_0$ of the de Rham class of $\omega$. Then $\omega=\theta_0+dh$ with $h\in C^1$, by local
primitives and equality of periods. 
In particular, $g=f-\theta_0(X)=Xh$ is smooth and centered.
Since $h\in C^1(M)$, integration along $\exp(tX)$ gives
\begin{align}
\int_0^T R_{\exp(tX)}g\,\rd t
=R_{\exp(TX)}h-h,\quad
\left\|\int_0^T R_{\exp(tX)}g\,\rd t\right\|_{L^2(m)}
\leq2\|h\|_{L^2(m)}.
\end{align}
Dividing the squared norm by $T$ and using
\eqref{eq:fc-variance-polarization} gives $D_X(g,g)=0$.
The argument of Lemma \ref{zero} yields a smooth $h_0$ with $Xh_0=f-\theta_0(X)$. 
Thus, $\theta=\theta_0+dh_0$ is smooth closed and $\tau=c+\theta(X)>0$ identically. 
Since $\tau=c+\theta(X)>0$ with $\theta$ smooth and closed,
Theorem \ref{thm:closedcase} gives \eqref{mix} for the flow
generated by $X/\tau$.
If $\widetilde\tau$ is another positive smooth speed
satisfying $\widetilde\tau-\tau=Xh$ for some
$h\in C^\infty(M,\mathbb R)$, Lemma \ref{lem:speedconj}
gives a smooth conjugacy between the flows generated by
$X/\widetilde\tau$ and $X/\tau$ and transfers \eqref{mix} to the former.
Thus the representation of $\tau$ by a smooth closed
one-form and both exponential mixing assertions have been established.
This completes the proof of the corollary.
\end{proof}

\subsection{Differentiation along a short root for a nonflat long-root word}
\label{sec:short-gauss}

\begin{theorem}[Differentiation in a short-root direction]\label{thm:short-gauss}
Let $M=\Gamma\backslash G$ be a compact quotient of a connected semisimple
real Lie group with finite center and no compact factors by an irreducible
lattice. Let $a_t=\exp(tA)$ be split. Assume $S,U,A$ generate a real
$\mathfrak {sl}_2$ with $[A,S]=S$, $[A,U]=-U$, $[S,U]=2A$.
Assume the adjoint representation of this subalgebra contains a nontrivial
standard real two-dimensional submodule. Let $\tau>0$ be smooth and
$f=\tau-m(\tau)$, with $m$ Haar probability. If
\begin{align}\label{eq:short-gauss-detect}
U^2 S D_f\ne0\quad\text{or}\quad S^2 U D_f\ne0,
 \quad D_f=\int_{\mathbb R}R_{a_t}f\,\rd t\quad\text{in distributions},
\end{align}
then the time change of the $a_t$ flow generated by $A/\tau$ is exponentially
mixing for $\mu=\tau m/m(\tau)$. The same conclusion holds for
$(A+E)/\tau$ when $E$ commutes with $A$, has relatively compact
one-parameter group in $G$, and $R_{\exp(tE)}\tau=\tau$ for all $t$.
The correlation bound for smooth observables is \eqref{mix}.
\end{theorem}

\begin{proof}
We compare two paths on the same Gauss endpoint fiber and
differentiate their phase difference in a short-root direction.
A sublevel estimate for this derivative gives cancellation as in
\cite{Dolgopyat98}. To apply Lemma \ref{lem:heis-kernel}, we
replace its second-derivative hypothesis by a smoothing argument.

In \eqref{eq:short-gauss-detect} it suffices to handle $U^2S D_f\ne0$. In the other case reverse time,
interchange $S,U$, and apply the result for positive times to the
reversed flow. Use the split four-factor product \eqref{eq:twoword} with
$k=py$, $v=1+k$, $h_k=\operatorname{diag}(v,v^{-1})$,
$b_+=u_{-p/v}$, $b_-=h_ks_{y/v}$ and $\theta=\log|y|$.
The notation refers to elements in the long-root subgroup, so it also
makes sense through its homomorphism from the covering group of
$\mathrm{SL}_2(\mathbb R)$, locally near the identity. Choose
$Q$ a nonzero lower weight vector in the standard submodule and put
$Q'=[S,Q]$. Thus, $[A,Q]=-Q/2$, $[U,Q]=0$, $[A,Q']=Q'/2$,
and $[S,Q']=0$. In a restricted root system of type $BC_1$ these
conditions hold for a long-root $\mathfrak {sl}_2$ and every nonzero
negative short-root vector. Indeed its negative weight is $-1/2$. Weights $\pm3/2$ do not occur, and finite-dimensional
$\mathfrak {sl}_2$ representation theory gives a standard module
through that vector.

Write $F_+=(R_{u_1}+R_{u_{-1}}-2I)S D_f$. This is a nonzero centered
continuous function. This follows from the tail and scaling calculation in
the proof of Proposition \ref{prop:twowindow-small} applied with $g=f$.
The function $F_+$ also has a continuous derivative along $Q$.
Indeed, $[Q,U]=0$ and $QR_{a_t}=e^{t/2}R_{a_t}Q$,
so differentiating its integral gives
\begin{align}\label{eq:short-profile-derivative}
QF_+
=\int_{\mathbb R}e^{-t/2}R_{a_t}
(R_{u_{e^t}}+R_{u_{-e^t}}-2I)QSf\,\rd t.
\end{align}
For $t\leq0$, the centered second difference along $U$ is
bounded by $e^{2t}\|U^2QSf\|_{L^\infty(m)}$.
For $t\geq0$, it is bounded by $4\|QSf\|_{L^\infty(m)}$.
Thus the integrand in \eqref{eq:short-profile-derivative}
is bounded by $C_{S,U,Q}e^{3t/2}$ on negative time and
$C_{S,U,Q}e^{-t/2}$ on positive time. Both tails are integrable,
which proves the assertion.

If $QF_+=0$, integration along the $Q$-flow makes $F_+$
invariant under every $R_{\exp(rQ)}$.
As explained in Section \ref{subsec:jordan}, the nonzero
weight of $Q$ makes $\ad Q$ nilpotent, and semisimplicity
makes $\ad Q\ne0$. Hence $e^{r\ad Q}$ is a nonconstant
matrix polynomial and is unbounded as $|r|\to\infty$.
Equation \eqref{eq:adjoint-distance} implies that
$\exp(rQ)$ escapes every compact subset of $G$.
By \eqref{coeff}, density of smooth centered functions, and
unitarity, its matrix coefficients tend to zero on $L^2_0(m)$.
Since $m(F_+)=0$, invariance would give
\begin{align}
\|F_+\|_{L^2(m)}^2
=\langle F_+,R_{\exp(rQ)}F_+\rangle_m\to0,
\end{align}
contrary to $F_+\ne0$. Thus $QF_+$ is not identically zero.
Fix an open ball $B_0$ and $d_0>0$ such that
$|QF_+|>4d_0$ on $B_0$.

Let $G(x,\theta)=Q\gamma_k(x,\theta)$, where $\gamma_k$ is the signed
four-leg phase in Section \ref{sec:twowindow}. Write $P=|p|$, $Y=|y|$,
and take $0<P,Y\leq r_0$ with $r_0$ small and $1/2<v<2$. The constants
below can be taken uniform for all smaller $r_0$. Put $D=Y\sqrt P$.
Recall the positive- and negative-time phase integrands
in \eqref{eq:twophases}, now formed with $f$.
Define
\begin{align}\label{eq:short-phase-integrands}
L_+^Q(t)
&=Q\{R_{b_+}(R_{s_y}-I)+R_{h_k}(I-R_{s_{y/v}})\}R_{a_t}f,
\nonumber\\
L_-^Q(-s)
&=Q\{I-R_{u_{-p/v}}+R_{b_-}(R_{u_{-p}}-I)\}R_{a_{-s}}f,
\quad t,s\geq0.
\end{align}
Thus
\begin{align}
G(x,\theta)=\int_0^\infty L_+^Q(t)(x)\,\rd t
+\int_0^\infty L_-^Q(-s)(x)\,\rd s.
\end{align}
For $j=0,1,2$, we claim the uniform estimates
\begin{align}
\|\partial_\theta^j L_+^Q(t)\|_{L^\infty(m)}
&\leq C_{S,U,Q}Ye^{-t/2}(1+Pe^t)^j,
\quad t\geq0,\label{eq:shortpos}\\
\|\partial_\theta^j L_-^Q(-s)\|_{L^\infty(m)}
&\leq C_{S,U,Q}P(e^{-3s/2}+Ye^{-s/2})(1+Ye^s)^j,
\quad s\geq0.\label{eq:shortneg}
\end{align}
Here and below parameter derivatives are at fixed $k$. To see the
positive-time bound write the nonreference leg as
$R_{b_+a_t}(R_{s_{ye^{-t}}}-I)f$. Applying $Q$ moves
$\operatorname{Ad}_{a_{-t}b_+^{-1}}Q=e^{t/2}Q$ onto the small difference. 
For each fixed nonnegative integer $r$, the fundamental
theorem of calculus along the $S$-flow gives
\begin{align}
\|(R_{s_{ye^{-t}}}-I)f\|_{C^r(M)}
\leq C_{r,S}Ye^{-t}.
\end{align}
Use this with the finitely many derivative orders required for $j\leq2$.
Derivatives in $\theta$ of the expanding prefix cost $O(Pe^t)$ each,
and differentiating the short displacement preserves its size.
The reference term with prefix $h_k$ has no expanding parameter.
At negative times the rough prefix is $b_-$. In its frame
$\operatorname{Ad}_{b_-^{-1}}Q=c_0(k)Q+c_1(k)yQ'$ with uniformly
bounded coefficients because $\operatorname{ad}_S^2Q=0$. After time
$-s$ the respective coefficients have sizes $O(e^{-s/2})$ and
$O(Y e^{s/2})$. The contracted lower leg has size $O(Pe^{-s})$.
Parameter derivatives of the expanding prefix cost $O(Ye^s)$ each. Derivatives of the two coefficients satisfy the same respective
bounds. The other negative-time leg starts at the identity. These
facts prove \eqref{eq:shortneg}. In particular the defining integral
for $G$ is uniformly convergent. All estimates hold on a fixed small
enlargement of the original parameter supports.

We write $\Delta_\delta^2 H(\theta)=H(\theta+\delta)+H(\theta-\delta)-2H(\theta)$.
All three arguments are taken on the fixed small enlargement of the
parameter support specified above. Integration of the centered second difference of \eqref{eq:shortneg}
gives, for $0<\delta<1/10$,
\begin{align}\label{eq:shortnegativeerror}
 \left|\int_0^\infty \Delta_\delta^2L_-^Q(-s)\rd s\right|
 \leq C_{S,U,Q}P\{\delta^2+(\delta Y)^{3/2}+Y(\delta Y)^{1/2}\}.
\end{align}
To verify this, the cases $j=0,2$ of \eqref{eq:shortneg}
and the integral formula for a centered second difference give
\begin{align}
\|\Delta_\delta^2L_-^Q(-s)\|_{L^\infty(m)}
\leq C_{S,U,Q}P(e^{-3s/2}+Ye^{-s/2})
\min\{1,\delta^2(1+Ye^s)^2\}.
\end{align}
Put $s_0=\log(1/(\delta Y))>0$.
On $[0,s_0]$, use the second term in the minimum and
$(1+Ye^s)^2\leq2(1+Y^2e^{2s})$; beyond $s_0$, use $1$.
For the two exponential terms this yields
\begin{align}
\int_0^\infty e^{-3s/2}
\min\{1,\delta^2(1+Ye^s)^2\}\,\rd s
&\leq C\{\delta^2+(\delta Y)^{3/2}\},\nonumber\\
\int_0^\infty Ye^{-s/2}
\min\{1,\delta^2(1+Ye^s)^2\}\,\rd s
&\leq C\{\delta^2+Y(\delta Y)^{1/2}\}.
\end{align}
Multiplication by $C_{S,U,Q}P$ proves
\eqref{eq:shortnegativeerror}.
For the positive time set
$T=\log(v/(\delta P))$ and $D_*=D/\sqrt v$. On $T>R>1$ one has
\begin{align}\label{eq:shortmainwindow}
 \frac{1}{D_*\sqrt\delta}\int_0^\infty\Delta_\delta^2L_+^Q(t)\,\rd t
 =\operatorname{sgn}(y)QF_+(xb_+a_T)
 +O\big(e^{-R/2}+C_{R,S,U,Q}\delta+\delta^{3/2}/\sqrt P\big).
\end{align}
Here is the decomposition of the integral in
\eqref{eq:shortmainwindow}.
For $t>T+R$, the case $j=0$ of \eqref{eq:shortpos} gives
\begin{align}
\frac1{D_*\sqrt\delta}
\int_{T+R}^\infty
\|\Delta_\delta^2L_+^Q(t)\|_{L^\infty(m)}\,\rd t
\leq C_{S,U,Q}e^{-R/2},
\end{align}
because $Ye^{-T/2}=D_*\sqrt\delta$.
For $0<t<T-R$, use the case $j=2$ and the bound
$\|\Delta_\delta^2H\|\leq\delta^2
\sup_{|s|\leq\delta}\|\partial_\theta^2H(\theta+s)\|$.
Integrating the three terms in
$Ye^{-t/2}\delta^2(1+Pe^t)^2$ gives
\begin{align}
\frac1{D_*\sqrt\delta}
\int_0^{T-R}
\|\Delta_\delta^2L_+^Q(t)\|_{L^\infty(m)}\,\rd t
\leq C_{S,U,Q}
\left(e^{-3R/2}+\delta+\frac{\delta^{3/2}}{\sqrt P}\right).
\end{align}
It remains to identify the central interval.
On $t=T+r$, $|r|\leq R$, Taylor expansion of the stable difference
to first order, after applying $Q$, has error bounded by
$C_{R,S,U,Q} e^{t/2}(Ye^{-t})^2$, also at the displaced parameters. Its
normalized leading coefficient is $\operatorname{sgn}(y)e^{-r/2}$.
At time $T$ the prefix displacement is
$u_{(p/v)e^T(1-e^{\mp\delta})}=u_{\pm\operatorname{sgn}(p)+O(\delta)}$.
Thus, the leading integral on $|r|\leq R$ is the truncated expression
for $\operatorname{sgn}(y)QF_+$ at $xb_+a_T$, 
up to $O_{R,S,U,Q}(\delta)$.
This uses bounded first derivatives of the translated integrands on
the fixed $r$-interval. For the reference term with prefix $h_k$ the
centered difference costs $C_{R,S,U,Q}\delta^2Ye^{-t/2}$ by the same Taylor
bound or parameter differentiation without an expanding prefix.
The tails in $QF_+$ are $O(e^{-R/2})$, proving \eqref{eq:shortmainwindow}.

Dividing \eqref{eq:shortnegativeerror} by $D_*\sqrt\delta$
gives a bound by
\begin{align}
C_{S,U,Q}\left(\sqrt{PY}
+\frac{\sqrt P\,\delta^{3/2}}Y\right).
\end{align}
Choose $r_0$ so small that the first term is less than a fixed
small fraction of $d_0$, and then choose $R$ large enough
to make the tails in \eqref{eq:shortmainwindow} smaller
than the same fraction. These choices precede the frequency.
Fix $0<\nu<1/8$ and $0<\epsilon<\nu/8$, set $B=2+|b|$,
and retain only parameters
\begin{align}\label{eq:short-retained-scales}
B^{-\epsilon}\leq P,Y\leq r_0,\quad
B^{-\nu}\leq\ell\leq B^{-4\epsilon},\quad
\delta=c_*\ell,
\end{align}
where $c_*>0$ will be fixed sufficiently small below.
The remaining normalized errors satisfy, uniformly in $k$,
\begin{align}
\delta&\leq c_*B^{-4\epsilon},\quad 
\frac{\delta^{3/2}}{\sqrt P}
\leq c_*^{3/2}B^{-11\epsilon/2},\quad 
\frac{\sqrt P\,\delta^{3/2}}Y
\leq r_0^{1/2}c_*^{3/2}B^{-5\epsilon}.
\end{align}
Also $T=\log(v/(\delta P))\to+\infty$ uniformly, so
$T>R$ once $B$ is sufficiently large.
Equations \eqref{eq:shortnegativeerror} and
\eqref{eq:shortmainwindow}, together with
$|QF_+|>4d_0$ on $B_0$, now imply
\begin{align}\label{eq:short-hole-diff}
|\Delta_\delta^2G(x,\theta)|
\geq d_1D\sqrt{c_*\ell}
\quad\text{if }xb_+a_T\in B_0,
\end{align}
for a fixed $d_1>0$ independent of $B,k,\theta,\ell$.
Moreover, we have 
\begin{align}\label{eq:short-upper}
 |G(x,\theta')-G(x,\theta)|\leq C_{S,U,Q} D\sqrt d,
 \quad d=|\theta'-\theta|\le2\ell,
\end{align}
whenever an interval of length $2\ell$ containing these parameters
meets the clipped support. Indeed use $j=0,1$ in \eqref{eq:shortpos}
and \eqref{eq:shortneg}. The positive bound is $C_{S,U,Q}Y(d+\sqrt{dP})$.
The negative bound is $C_{S,U,Q}P(d+Y\sqrt{dY})$, since the $e^{-3s/2}$
term is integrable after one expanding derivative. These are at most $C_{S,U,Q}D\sqrt d$ provided $d\leq CP$ and
$dP\leq CY^2$. To verify both conditions, note that the bounds $d\le2B^{-4\epsilon}$, $P,Y\geq B^{-\epsilon}$ and
$P\leq r_0$ give
\begin{align}
 \frac dP\le2B^{-3\epsilon},\quad
 \frac{dP}{Y^2}\le2r_0B^{-2\epsilon}.
\end{align}
On an interval of that length the sizes $P,Y$ vary by fixed factors.
Thus, the same inequalities, with fixed enlarged constants, hold
on the small enlargement of a clipped interval.

We next count the scales at which \eqref{eq:short-hole-diff}
is available. Choose an integer $N_0\geq2$ and use
$\ell_j=N_0^{-j}$ in the range \eqref{eq:short-retained-scales}.
At these scales
\begin{align}
T_j=\log\frac{v}{c_*P}+j\log N_0.
\end{align}
For fixed $k,\theta$, the map
$x\mapsto xb_+a_{\log(v/(c_*P))}$ preserves $m$.
Use \eqref{eq:twold} in Lemma \ref{lem:two-window-visits}
with a first target ball whose closure lies in $B_0$ and
any fixed nonempty second target ball.
If the first coordinate has fewer than $q_0N$ visits to
$B_0$, the product orbit has fewer than $q_0N$ visits to
the product target, regardless of its second coordinate.
Integrating that inclusion over the second coordinate gives
\begin{align}\label{eq:short-return-count}
m\left\{x:\#\{j:xb_+a_{T_j}\in B_0\}<q_0N\right\}
\leq C_{B_0}e^{-c_{B_0}N},
\end{align}
provided $\log N_0$ is sufficiently large.
Here $N$ is the number of retained scales, and
\begin{align}
N=\frac{\nu-4\epsilon}{\log N_0}\log B+O(1).
\end{align}
This bound is uniform in $k,\theta$.

In each unit interval of the $\theta$-axis, subdivide each
interval into $N_0$ equal children at each step.
First choose $c_*$ small relative to $q_0$, and then enlarge
the fixed integer $N_0$ as necessary.
The points within $2c_*\ell_j$ of a parent boundary are
contained in the first or last $\lceil2c_*N_0\rceil$
children. Their probability at each level is at most
$2\lceil2c_*N_0\rceil/N_0$, which can be made smaller
than $q_0/4$.
Under Lebesgue measure on a unit interval, the successive
child indices are independent and uniform.
Let $I_j(\theta)$ be the indicator of these first and last
children at level $j$. The exponential bound for their sum gives
\begin{align}\label{eq:short-boundary-count}
\operatorname{Leb}\left\{\theta:\sum_j I_j(\theta)\geq q_0N/2\right\}
\leq C_{q_0,c_*,N_0}e^{-c_{q_0,c_*,N_0}N}.
\end{align}
For clarity, this bound follows by applying Markov's inequality
to $\exp(t\sum_j I_j)$: independence gives expectation
at most $(1-p+pe^t)^N$, with $p<q_0/4$, and a sufficiently
small fixed $t>0$ makes
$e^{-tq_0/2}(1-p+pe^t)<1$.
Only $O_{\epsilon}(\log B)$ unit intervals meet the parameter
range. Fubini's theorem allows us to combine
\eqref{eq:short-return-count} and
\eqref{eq:short-boundary-count} on $M\times I_k$.
Outside the resulting exceptional set, at least $q_0N/2$
levels have both a visit to $B_0$ and the stated distance from a parent boundary.
Fix any measurable function $h=h(x)$ and put
\begin{align}
E_x=\{\theta\in I_k:|G(x,\theta)-h(x)|\leq B^{-\nu}\}.
\end{align}
For $\theta\in E_x$, the retained scales satisfy
\begin{align}
D\sqrt\ell\geq B^{-3\epsilon/2-\nu/2},\quad
\frac{D\sqrt\ell}{B^{-\nu}}
\geq B^{\nu/2-3\epsilon/2}\to+\infty.
\end{align}
At a level with the two properties just proved,
\eqref{eq:short-hole-diff} implies that at least one of
$\theta+\delta,\theta-\delta$ satisfies
\begin{align}
|G(x,\theta\pm\delta)-h(x)|
\geq d_2D\sqrt{c_*\ell}
\end{align}
for a fixed $d_2>0$ and all sufficiently large $B$.
Indeed, otherwise the sum of the two displaced values minus
twice the value at $\theta$ would contradict
\eqref{eq:short-hole-diff}.
By \eqref{eq:short-upper}, this lower bound persists, with
a smaller constant, on an interval of length $c_2\ell$
about the displaced point, for a fixed $c_2>0$.
Choose $c_2<c_*$; the boundary condition ensures this
interval lies inside the same parent.
It is disjoint from $E_x$; portions outside $I_k$ are
automatically disjoint from $E_x$ as well.
Enlarge the fixed $N_0$ so that this interval contains a
whole child. The parent thus has at most $N_0-1$ children
that meet $E_x$.

To turn this into a measure bound, assign each initial unit
interval mass one and distribute the mass of each parent
equally among its children that meet $E_x$.
At an unrestricted level the mass-to-length ratio does not
decrease. Whenever a child is missing, it increases by at
least $N_0/(N_0-1)$.
Every terminal interval containing a nonexceptional point
of $E_x$ has at least $q_0N/2$ such increases along its
ancestors. Its assigned mass is therefore at least its
length times $(1-1/N_0)^{-q_0N/2}$.
The total assigned mass is bounded by the number of initial
unit intervals. Summing terminal lengths, and adding the
exceptional measure from the two counting estimates, gives
\begin{align}\label{eq:short-sublevel}
\int_{I_k}m\{x:|Q\gamma_k(x,\theta)-h(x)|\leq B^{-\nu}\}
\,\rd\theta
\leq C_{S,U,Q,\nu,\epsilon}B^{-\eta}
\end{align}
for some $\eta>0$, uniformly in $k$, in the signs of $p,y$,
and in $h$. The fixed choices of $B_0,c_*,N_0$ depend only
on the displayed data; the factors $\log B$ are absorbed
by decreasing $\eta$ if necessary.
We first work with positive convolution-square averages $A_b,B_b$
on the selected $U$ and $S$ lines. To relate them to the full
horospherical averages, fix smooth compactly supported probability
densities as in Lemma \ref{basic}. Apply
Lemma \ref{lem:angular-factors}, using its right factorization on
the unstable group and its left factorization on the stable group.
With line factors supported sufficiently close to the identity,
this gives
\begin{align}
H_{u,ib}&=D^u_b A_b,\quad H_{s,ib}=B_bD^s_b,\quad
T_{ib}=D^u_b A_bB_bD^s_b,\notag\\
 \|D^u_b\|_{L^2(m)\to L^2(m)}
 &+\|D^s_b\|_{L^\infty(m)\to L^\infty(m)}\leq C_{k_s,k_u}.
\end{align}
The constant is independent of $b$. The factors are used only on the
imaginary axis, where all the weighted translations are isometries. No off-axis estimate for the signed factors is needed.

We now justify the integration by parts needed for cancellation.
The bounded second derivative assumed in Lemma
\ref{lem:heis-kernel} is replaced here by a quantitative
continuity estimate for the first derivative.
For any of the four leg integrands, write its contracted
difference as $R_{ba_t}(R_{n_t}-I)f$.
The element $n_t$ has size $O(e^{-|t|})$, and the prefixes
$b$ belong to a fixed compact subset of the long-root subgroup.
That subgroup preserves the standard module containing $Q$,
so
\begin{align}
\|\Ad(a_{-t}b^{-1})Q\|\leq C_Q e^{|t|/2}.
\end{align}
The $C^r$ norm of $(R_{n_t}-I)f$ is $O_r(e^{-|t|})$
for each fixed $r$. Moving one or two $Q$ derivatives onto
this difference therefore bounds the differentiated integrands
by $C_{S,U,Q}e^{-|t|/2}$ and $C_{S,U,Q}$, respectively.

For $0<d<1/2$, put $T_d=2\log(1/d)$.
Use the first bound on $|t|>T_d$, and apply the fundamental
theorem of calculus with the second bound on $|t|\leq T_d$.
Uniformly in the retained parameters, this gives
\begin{align}\label{eq:short-phase-continuity}
\|R_{\exp(rQ)}Q\gamma_k-Q\gamma_k\|_{L^\infty(m)}
&\leq C_{S,U,Q}\left(
\int_{|t|>T_d}e^{-|t|/2}\,\rd t+dT_d\right)\nonumber\\
&\leq C_{S,U,Q}d(1+|\log d|)
\leq C_{S,U,Q}d^{1/2},\quad |r|\leq d.
\end{align}
In particular $Q\gamma_k$ is uniformly H\"older continuous
of exponent $1/2$ along the $Q$-flow.
Here is how \eqref{eq:short-phase-continuity} is used in
the proof of Lemma \ref{lem:heis-kernel}.
For fixed $k,\theta,\theta'$, put
\begin{align}
\Phi(x)=\gamma_k(x,\theta)-\gamma_k(x,\theta'),\quad H=Q\Phi.
\end{align}
Choose a fixed nonnegative $\psi\in C_c^\infty((-1,1))$
with integral one, and smooth $H$ only along $Q$:
\begin{align}\label{eq:short-smoothed-derivative}
D_{h_0}(x)
=\int_{\mathbb R}\psi(t)H(x\exp(h_0tQ))\,\rd t,
\quad h_0=B^{-1/2}.
\end{align}
Equation \eqref{eq:short-phase-continuity} gives
\begin{align}\label{eq:short-smoothing-bounds}
\|D_{h_0}-H\|_{L^\infty(m)}
&\leq C_{S,U,Q}h_0^{1/2}=C_{S,U,Q}B^{-1/4},\nonumber\\
\|QD_{h_0}\|_{L^\infty(m)}
&\leq C_{S,U,Q}h_0^{-1/2}=C_{S,U,Q}B^{1/4}.
\end{align}
For the second estimate, move the derivative onto $\psi$:
\begin{align}
QD_{h_0}(x)
=-h_0^{-1}\int\psi'(t)
\{H(x\exp(h_0tQ))-H(x)\}\,\rd t.
\end{align}
This identity uses $\int\psi'=0$, so the same continuity
estimate supplies the factor $h_0^{1/2}$.

Choose a fixed smooth function $\chi$ that equals one on
$[-1,1]$ and vanishes outside $[-2,2]$, and put
$r=B^{-\nu}/4$.
For large $B$, the first bound in
\eqref{eq:short-smoothing-bounds} is at most $r$.
Thus the support of $\chi(D_{h_0}/r)$ is contained in
$\{|H|\leq3r\}\subset\{|H|\leq B^{-\nu}\}$.
For each fixed $\theta'$, apply \eqref{eq:short-sublevel}
with target $h(x)=Q\gamma_k(x,\theta')$.
After integration in $\theta'$, the contribution of this
part is at most $C_{S,U,Q,\nu,\epsilon}B^{-\eta}\log B$.

For the complementary part, define the smooth function along
$Q$ by
\begin{align}
a_{h_0,r}=
\frac{1-\chi(D_{h_0}/r)}{D_{h_0}},
\end{align}
with value zero near $D_{h_0}=0$.
Replacing $1-\chi(D_{h_0}/r)$ by $Ha_{h_0,r}$ has error
at most $C_{S,U,Q}B^{-1/4}r^{-1}$ in supremum norm.
Since $Q(e^{ib\Phi})=ibHe^{ib\Phi}$ and the $Q$-flow
preserves $m$, integration by parts gives
\begin{align}\label{eq:short-smoothed-ibp}
\left|\int_M e^{ib\Phi}Ha_{h_0,r}\,\rd m\right|
=\frac1{|b|} \left|\int_M e^{ib\Phi}Qa_{h_0,r}\,\rd m\right|
\leq C_{S,U,Q}|b|^{-1}r^{-2}B^{1/4}.
\end{align}
The two errors are therefore bounded by
$C_{S,U,Q}B^{-1/4+\nu}$ and
$C_{S,U,Q}B^{-3/4+2\nu}$.
Both decay by positive powers because $\nu<1/8$.

To see why no derivative falls on a bounded observable, recall
the endpoint identity
\begin{align}\label{eq:short-fixed-endpoint}
u_{c-p/v}s_yu_ps_{a-y/v}=u_ch_ks_a,\quad k=py.
\end{align}
The change from the original four leg parameters to
$(c,y,p,a)$ has Jacobian of absolute value one, and on each
sign component $\rd y\,\rd p=\rd k\,\rd\theta$.
For fixed $e=(c,a,k)$, the final endpoint in
\eqref{eq:short-fixed-endpoint} does not depend on $\theta$.
The exterior factors from $u_c,s_a$ have modulus one on the
imaginary axis. Bounding the two endpoint observables first
leaves the internal kernel
\begin{align}\label{eq:short-internal-kernel}
K_b(x,e)=\int_{I_k}
e^{ib\gamma_k(xu_c,\theta)}q(e,\theta)\,\rd\theta,
\end{align}
where $q$ is a bounded amplitude independent of $x$.
It is the product of the four fixed line densities evaluated
at $(c-p/v,y,p,a-y/v)$.
When squaring this kernel, the change of variable $x\mapsto xu_c$
preserves $m$. Thus \eqref{eq:short-smoothed-ibp} applies
only to the phase and its smooth cutoff.

The omitted parameters $P<B^{-\epsilon}$ or $Y<B^{-\epsilon}$
have contribution at most $C B^{-\epsilon}$ to the
$L^\infty(m)\to L^1(m)$ norm of the fourfold product.
For the retained part, the two parameter intervals have
length $O_{\epsilon}(\log B)$.
The same Cauchy--Schwarz step as in Lemma
\ref{lem:heis-kernel}, now with \eqref{eq:short-smoothed-ibp},
therefore gives
\begin{align}\label{eq:short-fourfold-bound}
&\|A_bB_bA_bB_b\|_{L^\infty(m)\to L^1(m)}\nonumber\\
\leq{}& C_{S,U,Q,\nu,\epsilon,\{A_b\},\{B_b\}}
\bigl(B^{-\epsilon}
+\{B^{-\eta}\log B
+(B^{-1/4+\nu}+B^{-3/4+2\nu})(\log B)^2\}^{1/2}\bigr).
\end{align}
Finally, $A_b,B_b$ are positive self-adjoint contractions on
$L^2(m)$ and contractions on $L^\infty(m)$.
The positive-contraction argument of Lemma
\ref{lem:heis-kernel} gives
\begin{align}
\|A_bB_b\|_{L^\infty(m)\to L^2(m)}^4
\leq\|A_bB_bA_bB_b\|_{L^\infty(m)\to L^1(m)}.
\end{align}
Consequently, for any fixed
\begin{align}
0<\rho<\min\left\{\frac\epsilon4,\frac\eta8,
\frac{1/4-\nu}{8},\frac{3/4-2\nu}{8}\right\},
\end{align}
the logarithmic factors can be absorbed and
\begin{align}\label{eq:short-twofold-bound}
\|A_bB_b\|_{L^\infty(m)\to L^2(m)}
\leq C_{S,U,Q,\nu,\epsilon,\rho,\{A_b\},\{B_b\}}B^{-\rho}.
\end{align}
Fix one such $\rho$ from now on.
The factorization at the start of this step then yields
\begin{align}
\|T_{ib}\|_{L^\infty(m)\to L^2(m)}
&\leq\|D^u_b\|_{L^2(m)\to L^2(m)}
\|A_bB_b\|_{L^\infty(m)\to L^2(m)}
\|D^s_b\|_{L^\infty(m)\to L^\infty(m)}\nonumber\\
&\leq C_{S,U,Q,k_s,k_u,\nu,\epsilon,\rho}(2+|b|)^{-\rho}.
\end{align}
This is the estimate for the fixed full-dimensional average required
by Proposition \ref{prop:physical-criterion}, which supplies the
fixed-strip polynomial resolvent bound, and
Proposition \ref{prop:strip-inversion} gives exponential mixing. 
If the physical generator is $A+E$ as in the statement, 
its stable and unstable subgroups are those of $A$, by the
Jordan decomposition in Section \ref{subsec:jordan}.
Commutation of $A,E$ and invariance of $\tau$ give
\begin{align}
R_{\exp(t(A+E))}\tau
=R_{a_t}R_{\exp(tE)}\tau=R_{a_t}\tau.
\end{align}
For every $n\in N^\sigma$, the integrands defining
$b_n^\sigma$ are therefore identical for the two generators.
The weighted line averages and the fixed full averages
$T_{ib}$ coincide as well. 
Thus, the product of the physical horospherical averages
satisfies the same $L^\infty(m)\to L^2(m)$ power estimate.
Proposition \ref{prop:physical-criterion} therefore gives
the exponential correlation estimate \eqref{mix} for this generator.
This proves the remaining assertion and completes the proof. 
\end{proof}

\begin{corollary}[Nonreduced rank-one groups]\label{cor:bc-complete}
Let $G$ be connected and locally isomorphic to $\mathrm{SU}(n,1)$ with $n\ge2$, to
$\mathrm{Sp}(n,1)$ with $n\ge2$, or to $F_{4(-20)}$. Let $\Gamma<G$ be a cocompact lattice and let
the homogeneous generator $X$ have nonzero hyperbolic Jordan component. For every strictly positive
smooth $\tau$ on $M=\Gamma\backslash G$, the flow of $X/\tau$ satisfies \eqref{mix} for the
probability $\tau m/m(\tau)$, where $m$ is Haar probability.
\end{corollary}
\begin{proof}
Use the finite-center realization of Lemma \ref{lem:active-factors} and put $A=X_h$. In real rank
one the centralizer of $A\ne0$ has Lie algebra $\mathbb RA\oplus\mathfrak k$, where $\mathfrak k$ is
the Lie algebra of the compact split centralizer. Every element of this direct sum acts semisimply
on $\g_\mathbb C$, since its commuting split and compact summands act diagonalizably. The nilpotent
Jordan component therefore vanishes, and $X=A+E$ with $E\in\mathfrak k$. By
Corollary \ref{cor:rankone-full-basic} it suffices to take $\tau$ invariant under the connected
compact split centralizer $K$. This entails $D_f^X=D_f^A$ for $f=\tau-m(\tau)$. Choose a real
long-root triple $S,A,U$, normalizing its nonzero split weights to $\pm1$ by a fixed time rescaling.
Rescaling the root vectors by fixed nonzero constants, we
also arrange $[S,U]=2A$; this does not change whether the
ordered derivatives vanish.
On $D=D_f^A$, the identity $AD=0$ gives
\begin{align}
SUD-USD=[S,U]D=2AD=0.
\end{align}
Thus the two ordered derivatives either both vanish or are both nonzero.
If they vanish, apply Theorem \ref{thm:fc-SU} in the complex case 
and Corollary \ref{cor:quat-normalizer} in the other two cases.

It remains to treat $USD\ne0$.
Since the weights of $U,S$ are opposite, $US$ commutes with $R_{a_t}$ and hence
\begin{align}
USD=D_{USf}^A=\int_{\mathbb R}R_{a_t}(USf)\,\rd t.
\end{align}
The smooth function $USf$ is centered because $U$ preserves
Haar measure. Suppose $U^2SD=0$.
Then $USD$ is invariant under every $R_{u_r}$.
For a smooth test function $\varphi$, however,
\begin{align}
\langle\varphi,R_{u_r}USD\rangle_m
=\int_{\mathbb R}\langle\varphi,R_{u_ra_t}USf\rangle_m\,\rd t
\to0\quad\text{as }|r|\to\infty.
\end{align}
Indeed, for each fixed $t$, $u_ra_t$ escapes compact sets.
Its triangular adjoint blocks also give
$d(e,u_ra_t)\geq c|t|-C$, uniformly in $r$, as in
Lemma \ref{lem:heis-detector}.
Equation \eqref{coeff} therefore supplies the integrable
majorant $C_{S,U,\varphi}e^{-c|t|}$, and dominated
convergence proves the displayed limit.
Invariance would make the left side equal
$\langle\varphi,USD\rangle_m$ for every $r$, forcing
$USD=0$, a contradiction.
We have proved $U^2SD\ne0$, so
\eqref{eq:short-gauss-detect} holds.
The restricted root system in each of
the listed groups is $BC_1$. There is a real short-root submodule of the long-root triple with
weights $\pm1/2$, by the argument in Theorem \ref{thm:short-gauss}. The compact invariance of the reduced speed includes invariance
under $\exp(\mathbb RE)$, so the final clause of
Theorem \ref{thm:short-gauss} applies to the actual generator
$X=A+E$, not only to $A$. 

Corollary \ref{cor:rankone-full-basic} either gives
\eqref{mix} directly for the original speed or reduces
the problem to a positive smooth speed that is smoothly
$X$-cohomologous to it.
In the second case, the estimate just proved applies
to the new speed, and Lemma \ref{lem:speedconj}
transfers it to the original speed.
The corresponding invariant probability is the measure
$\mu$ specified in \eqref{eq:measure}.
Thus, in both cases, the original time-changed flow
satisfies \eqref{mix}, completing the proof.
\end{proof}

\section{Real hyperbolic frame correlations}\label{sec:realframes}

A speed invariant under the connected group $K$ of transverse frame
rotations descends to the unit tangent bundle. Observables on that
base fall within the smooth-measure problem of Khoule, Manso,
Ndiaye and War \cite[Theorem 1.1]{KMNW26}.
Here we also treat observables that distinguish frames over the
same unit tangent vector, so the estimates must be uniform in the
representation of $K$.

We first explain how to combine estimates on the compact types.
For the required estimates, we relate mixed derivatives of the
speed to temporal distance, return times, and frame rotations on
a Markov section. These quantities determine the local phase scale.
We then construct separated phases, prove contraction of the return
operator, and sum over returns to recover estimates for the flow.

The phase argument follows \cite[Sections 2--8]{KMNW26}, with the
temporal and angular contributions treated together when the fiber
is a circle. The forward and backward time integrals play different
roles: the first sets the scale, and the second supplies variation
when the angular term cancels part of the first.
Speeds of contact type are treated by Theorem \ref{thm:closedcase}.

For the remaining speeds fix a large temporal frequency $b_0$
and write $B_0=2+|b_0|$. The table gives the estimates used on
a disk about $ib_0$. Here $n$ is the dimension of the hyperbolic
manifold and $d_\pi=\dim\pi$. When $n\ge4$ the partition into
two ranges is held fixed throughout the disk.

\begin{center}
\small
\begin{tabular}{@{}lll@{}}
\toprule
Dimension & Range & Estimate\\
\midrule
$n\ge4$ & $\|d\pi\|\leq (B_0/2)^{1/2}$ &
Unitary variation, Proposition \ref{prop:small-compact-types}\\
 & $\|d\pi\|>(B_0/2)^{1/2}$ &
Large $d_\pi$, Proposition \ref{prop:high-dim}\\[3pt]
$n=3$ & All circle characters &
Joint phase, Proposition \ref{prop:circle-shift}\\
\bottomrule
\end{tabular}
\end{center}

For $n\ge4$ the Weyl dimension formula bounds $d_\pi$ from below
in terms of $\|d\pi\|$. When $n=3$, every irreducible representation
has dimension one. In that case the angular phase may cancel part of
the temporal phase, and we must estimate their sum. We also
give an independent estimate for large characters directly on the
horospherical averages in \S \ref{sec:circle-high}.

\begin{proposition}[Full correlations for a speed invariant under frame rotations]\label{prop:fiber-tests}
Let $G$ be a connected, noncompact, simple real group of real rank one
and finite center. Let $M=\Gamma\backslash G$ for a cocompact lattice,
and write $m$ for Haar probability. Choose a nonzero split element $A$
and a maximal compact subgroup $K_{\max}$ compatible with $A$
(the Cartan involution sends $A$ to $-A$). Set
$K=Z_{K_{\max}}(A)^0$, choose $E\in\operatorname{Lie}(K)$, and set
$X=A+E$. Suppose $\tau>0$ is smooth and right $K$-invariant. For each irreducible unitary
representation $\pi$ of $K$ let $P_\pi$ be its isotypic projection for right translations. The flow
of $X/\tau$ preserves every isotypic space, and correlations between distinct spaces vanish
identically. In real hyperbolic type, $n\ge3$, the full exponential estimate \eqref{mix} holds
whenever either centered observable has only the trivial $K$-type. In this real hyperbolic setting
the full estimate for general pairs is equivalent to a common exponential rate on the nontrivial
types, allowing a fixed Sobolev order and a polynomial loss in the vertical Casimir eigenvalue.
\end{proposition}

\begin{proof}
We use the Peter--Weyl decomposition for the right action of $K$;
see \cite[Theorem 9.4 and Corollary 9.6]{Knapp}.
Write $d_s=\exp(sA)$ and let $s=s(x,t)=\vartheta(x,t)$ be
the homogeneous time in \eqref{eq:time-change}; thus
$\Phi_t(x):=\phi_t(x)=x\exp(s(x,t)X)$.
Since $[A,E]=0$, $d_v$ centralizes $K$, and $\tau$ is
right $K$-invariant, for every $k\in K$ and $v\in\R$ we have
\begin{align}
\tau(xk\exp(vX))
&=\tau(xd_v k\exp(vE))=\tau(xd_v).
\end{align}
The equation determining $s(x,t)$ therefore gives
$s(xk,t)=s(x,t)$. Consequently,
\begin{align}\label{eq:frame-noncentral-equivariance}
\Phi_t(xk)&=xd_s k\exp(sE),\quad
(\Phi_t(x))k=xd_s\exp(sE)k.
\end{align}
These expressions need not agree when $E$ is noncentral in
$\mathfrak k=\Lie(K)$.

Nevertheless, the formula preserves each isotypic space.
To see this explicitly, write $\chi_\pi$ for the character
of $\pi$, $d_\pi=\dim\pi$, and normalize Haar measure $\rd k$
on $K$ to have mass one. The isotypic projection is
\begin{align}\label{eq:frame-isotypic-projection}
P_\pi f(x)=d_\pi\int_K\overline{\chi_\pi(k)}f(xk)\,\rd k.
\end{align}
For fixed $x,t$, put $e_s=\exp(s(x,t)E)$. Substituting
$k'=e_s^{-1}ke_s$ and using conjugation invariance of
$\chi_\pi$ and Haar measure gives
\begin{align}
P_\pi(f\circ\Phi_t)(x)
&=d_\pi\int_K\overline{\chi_\pi(k)}
           f(xd_ske_s)\,\rd k\nonumber\\
&=d_\pi\int_K\overline{\chi_\pi(k')}
           f(xd_se_sk')\,\rd k'
=(P_\pi f)(\Phi_t(x)).
\end{align}
This argument does not require the $K$-action to be free.
Because $\mu=\tau m/m(\tau)$ is $K$-invariant, these projections
are orthogonal on $L^2(\mu)$. Thus correlations between
distinct isotypic spaces vanish. Also $\mu(P_\pi f)=0$
for $\pi\ne\mathbf1$, since integration against $\mu$ is
unchanged by averaging over $K$.
The trivial type consists exactly of functions pulled back from
$M/K$. In particular, if $f=P_{\mathbf1}f$, then
\begin{align}
\Corr_\mu(f,g;t)=\Corr_\mu(f,P_{\mathbf1}g;t).
\end{align}
In the real hyperbolic case the split
projection there is the geodesic flow up to a constant
time normalization, and the invariant projected probability after the time change is the reweighted
Liouville probability. We first reduce to a manifold base. The adjoint lattice is
finitely generated by cocompactness and linear by the faithful adjoint representation.
Selberg's lemma \cite{Selberg} gives a torsion-free finite-index subgroup. Passing to
its inverse image in $\Gamma$ and lifting the observables preserves normalized correlations, which
therefore descend. For $n\ge3$ the inverse image of the transverse rotation group in any connected
cover of $\mathrm{SO}_0(n,1)$ is connected because the map
$\pi_1(\mathrm{SO}(n-1))\to\pi_1(\mathrm{SO}(n))$ is surjective by the fibration over $S^{n-1}$.
Thus, the finite center creates no additional fiber in the projected real hyperbolic assertion.

We deduce the estimate for this component from the argument
below. Of the assertions of the present proposition,
Proposition \ref{prop:small-compact-types} uses only invariance
and orthogonality. In the
noncontact case take $\pi=\mathbf 1$ there. The fiber operators are
identities and the two-sided expansion includes the subtraction of
the mean. The high-frequency disks for this block agree on overlaps
by uniqueness on $\Re z>0$. At bounded frequencies restrict
Proposition \ref{prop:localstrip} to the same block. These estimates
give a common strip after increasing the Sobolev orders and reducing
the width, as in Section \ref{reconstruct}. The proof of
Proposition \ref{prop:strip-inversion} applies on this invariant
subspace since the generator preserves its smooth vectors and the
projection is bounded in invariant Sobolev norms. For a speed of
contact type, \eqref{eq:frame-contact-lift} and
Theorem \ref{thm:closedcase} give the bound directly. This proves the
assertion for either observable in the trivial representation.

Choose an inner product on $\mathfrak k$ for which every
$\Ad(k)$, $k\in K$, is orthogonal, and let $Z_1,\ldots,Z_{\dim K}$
be an orthonormal basis. The nonnegative operator
\begin{align}
\Delta_K=-\sum_{i=1}^{\dim K}Z_i^2
\end{align}
acts on the $\pi$-isotypic space as multiplication by a number
$\lambda_\pi\geq0$. This is the compact Casimir used below.
The estimate on nontrivial types means that there exist fixed
$r,p\geq0$ and $C_{r,p},\gamma_{r,p}>0$, independent of $\pi$,
such that
\begin{align}\label{eq:frame-type-correlation}
|\langle P_\pi g,(P_\pi f)\circ\Phi_t\rangle_\mu|
&\leq C_{r,p}(1+\lambda_\pi)^p e^{-\gamma_{r,p}|t|}
\|P_\pi f\|_{H^r(M)}\|P_\pi g\|_{H^r(M)},
\quad \pi\ne\mathbf1.
\end{align}
Necessity follows by testing \eqref{mix} on single types, with $p=0$.
For sufficiency, choose a $K$-invariant metric for the
Sobolev norms and an integer $j\geq p$. Orthogonality and
Cauchy--Schwarz give
\begin{align}
 &\sum_{\pi\ne\mathbf1}(1+\lambda_\pi)^p
       \|P_\pi f\|_{{H^r(M)}}\|P_\pi g\|_{{H^r(M)}}\notag\\
 &\leq 
 \left(\sum_\pi(1+\lambda_\pi)^{2j}
             \|P_\pi f\|_{{H^r(M)}}^2\right)^{1/2}
 \left(\sum_\pi\|P_\pi g\|_{{H^r(M)}}^2\right)^{1/2}\notag\\
 &= \|(1+\Delta_K)^jf\|_{{H^r(M)}}\|g\|_{{H^r(M)}}
 \leq C_{r,j}\|f\|_{{H^{r+2j}(M)}}\|g\|_{{H^r(M)}}.
\end{align}
For smooth $f,g$, the isotypic sums converge in $H^r(M)$,
and hence in $L^2(\mu)$. Unitarity of composition with $\Phi_t$
therefore allows passage from finite sums to the full pairing.
Multiplying the preceding estimate by the common factor
$C_{r,p}e^{-\gamma_{r,p}|t|}$ bounds the sum of all
nontrivial-type correlations. 
Combining this bound with the estimate for the trivial
type gives the required exponential estimate for smooth
functions, with decay rate equal to the smaller of the two rates.
By density of smooth functions in the stated Sobolev
spaces, the estimate extends to all functions in those spaces.
This establishes the asserted equivalence and completes the proof. 
\end{proof}

Equation \eqref{eq:frame-noncentral-equivariance} explains why we work
on individual isotypic spaces. If $E$ is noncentral, the Koopman
operators preserve these spaces even though they need not commute
with the full right action of $K$. The principal equivariant
extension in \cite[Definition 4.1.1]{PZ25} has a stronger symmetry.
The conclusions of \cite[Theorems 1 and 3]{PZ25} give rapid mixing,
with a differentiability order that may depend on the desired
power of decay.

There is also a local issue. In \cite[Theorem A and
Definitions 2.3--2.4]{Siddiqi23} the structure group is a closed
connected normal subgroup of the fiber isometry group, transitive
on the fiber and with no proper transitive normal subgroup. Its
elements must be realized by stable--unstable loops over arbitrarily
small base neighborhoods. Global accessibility alone leaves this
condition open. Moreover, the regularity assumptions recalled in
Section \ref{subsec:history} concern transverse regularity of the
changed strong foliations. Below we work on the original geodesic
section, where the homogeneous coordinates give the required
estimates for the transport.

\subsection{Summing the compact types}
\label{sec:compact-gluing}
The estimates on compact types are local in temporal frequency.
The next lemma combines them into a bound for arbitrary observables.
To preserve holomorphy, we hold the cutoff between ranges of compact
types fixed as the complex parameter varies in a neighborhood.

\begin{lemma}[Uniform estimates on compact types]\label{lem:compact-gluing}
Let a compact Lie group $K$ act smoothly on a compact manifold $M$,
preserving a smooth positive probability $\mu$. Let $(\phi_t)$ be a
smooth $\mu$-preserving flow whose Koopman operators preserve every
$K$-isotypic subspace. Choose $K$-invariant Sobolev norms, and denote
the isotypic projections by $P_\pi$.

Suppose there exist $d,b_*,C>0$, $r\ge0$ and $p\ge0$ such that, for
each $|b_0|\geq b_*$ and each irreducible type $\pi$, the physical
correlation transform on that type continues holomorphically to
$D_{b_0}=\{z:|z-ib_0|<d\}$ and satisfies
\begin{align}\label{eq:compact-gluing-bound}
 |\mathcal R_{\pi,b_0}(z;f,g)|
 \leq C(2+|b_0|)^p\|f\|_{H^r(M)}\|g\|_{H^r(M)},
 \quad f=P_\pi f,\quad g=P_\pi g.
\end{align}
The constants and the Sobolev order are independent of $\pi,b_0$.
Then the full correlation transform has a holomorphic continuation
on the union of these disks with the same bound. In particular it
has a polynomial bound on a strip of fixed positive width at large
height. The hypothesis may be verified separately on finitely many
sets of types depending on $b_0$, provided these sets are frozen on
$D_{b_0}$ and their estimates have common constants after taking
the largest Sobolev order and exponent and the smallest radius.

If the centered transform also has a bounded-frequency
operator-valued holomorphic continuation across the imaginary axis
between fixed Sobolev spaces, then, after increasing the common
Sobolev order if necessary, the two continuations give a fixed-width
pole-free strip with a polynomial bound. Here the scalar centered
transform means
\begin{align}
 \mathcal R(z;f,g)=\int_0^\infty e^{-zt}
                         \Corr_\mu(f,g;t)\,\rd t\quad(\Re z>0).
\end{align}
Only the trivial $K$-type can have nonzero mean. If the high-frequency
estimates are stated for uncentered pairings, subtract
$\mu(f)\overline{\mu(g)}/z$ on that type. After enlarging $b_*$
so that $b_*>2d$, this term is holomorphic and uniformly
polynomially bounded on all $D_{b_0}$.
\end{lemma}
\begin{proof}
We prove the assertion by summing the estimates on the orthogonal
isotypic spaces. The point is that, on each disk $D_{b_0}$,
the set of types being summed is independent of $z$.

Choose a $K$-invariant metric and use $\mu$ as the reference
density. The corresponding nonnegative elliptic Laplacian
$\Delta$ commutes with the right action of $K$, and hence with
every $P_\pi$. Defining the Sobolev norm by
$\|f\|_{H^r(M)}=\|(I+\Delta)^{r/2}f\|_{L^2(\mu)}$
gives
\begin{align}\label{eq:frame-sobolev-orthogonality}
\|f\|_{H^r(M)}^2=\sum_\pi\|P_\pi f\|_{H^r(M)}^2.
\end{align}
These norms are equivalent to the fixed ordinary Sobolev norms.
The density defining $\mu$ is also $K$-invariant, so distinct types
are orthogonal in the physical pairing. Preservation of each type
by the flow therefore removes all cross terms on $\Re z>0$.
For finite sums, \eqref{eq:compact-gluing-bound} and Cauchy--Schwarz give
\begin{align}
 \left|\sum_\pi\mathcal R_{\pi,b_0}
                  (z;P_\pi f,P_\pi g)\right|
 \leq C(2+|b_0|)^p\|f\|_{{H^r(M)}}\|g\|_{{H^r(M)}}.
\end{align}
For a finite set of types $\mathcal A$, the complementary
tail is bounded, uniformly on $D_{b_0}$, by
\begin{align}
C(2+|b_0|)^p
 \left(\sum_{\pi\notin\mathcal A}\|P_\pi f\|_{{H^r(M)}}^2\right)^{1/2}
 \left(\sum_{\pi\notin\mathcal A}\|P_\pi g\|_{{H^r(M)}}^2\right)^{1/2}.
\end{align}
Both square sums tend to zero as the finite sets exhaust the
types. Thus, for each $f,g\in H^r(M)$, the series converges
locally uniformly to a holomorphic scalar function.
The estimate for finite sums passes to the limit and defines
a bounded sesquilinear form on $H^r(M)\times H^r(M)$.
If $\rd\mu=\rho_\mu\,\rd m_0$, where $m_0$ is the smooth
reference measure for Sobolev duality, the identity
\begin{align}
\langle g,u\rangle_\mu=\langle\rho_\mu g,u\rangle_{m_0}
\end{align}
identifies this form with an operator $H^r(M)\to H^{-r}(M)$.
Multiplication by $\rho_\mu$ and its inverse is bounded on
these spaces, so it changes the estimate only by a fixed constant.

For completeness, fix a closed disk strictly inside $D_{b_0}$.
The scalar Cauchy formula, applied to all $f,g$, defines
Taylor coefficients that are bounded operators; the locally
uniform form bound gives the usual Cauchy estimates for their
operator norms. Their power series consequently converges in
the $H^r(M)\to H^{-r}(M)$ operator norm on every smaller disk
and equals the preceding family on all pairings.
This proves holomorphy in operator norm.
Two overlapping disks centered on the imaginary axis have connected
intersection meeting $\Re z>0$. Their continuations agree there
with the physical transform, and hence agree on the intersection.
The union contains, for example, $|\Re z|<d/2$ at sufficiently large
height. For finitely many frequency regimes one first partitions
the types at the central height $b_0$. The argument just given then
applies without differentiating any frequency cutoff.

For the last assertion, suppose the continuation near the
remaining bounded interval acts from $H^a(M)$ to $H^{-q}(M)$.
Choose $R\geq\max\{r,a,q\}$. The continuous inclusions
\begin{align}
H^R(M)&\hookrightarrow H^r(M)\cap H^a(M),\quad
H^{-r}(M),H^{-q}(M)\hookrightarrow H^{-R}(M)
\end{align}
put both continuations in the same operator space. 
Choose sufficiently small open disks centered on the
imaginary axis and contained in the domains of the
corresponding continuations.
Whenever two such disks overlap, their intersection
is connected and meets $\Re z>0$.
For each smooth input and smooth test function, pairing
their difference gives a holomorphic scalar function
that vanishes on the part of the intersection where
$\Re z>0$.
The scalar identity theorem therefore makes this pairing
zero throughout the intersection.
Density then gives equality in the stated operator spaces,
so the local continuations define a single operator family.

By compactness, finitely many of these disks cover the
bounded interval.
Their union contains a closed rectangle of positive
width around that interval, on which continuity gives
a uniform operator-norm bound.
Combining this bound with \eqref{eq:compact-gluing-bound}
gives the required polynomial estimate on a smaller
closed strip.
The explicit term in the statement accounts for centering
on the trivial type; the other types are unchanged.
This establishes the asserted continuation and polynomial
bound and completes the proof.
\end{proof}

\subsection{Mixed derivatives and small compact frequencies}
\label{sec:lowframe}
For the geometric estimates that follow, $G$ is connected,
has finite center and is locally isomorphic to $\mathrm{SO}_0(n,1)$
with $n\ge3$. We use
$X=A+E$ and $K=Z_{K_{\max}}(A)^0$ as in
Proposition \ref{prop:fiber-tests}. On the compact quotient
$M=\Gamma\backslash G$ the smooth positive speed $\tau$ is
right $K$-invariant until the application of the reduction
to general speeds. Passing to a torsion-free
finite-index subgroup of the adjoint lattice and its preimage in
$\Gamma$ gives a closed hyperbolic manifold $N$. Estimates for lifted
observables descend to $M$. We work on this cover and retain the
actual compact fiber, which may be a finite cover of $\mathrm{SO}(n-1)$.
The action of $\Gamma\cap Z(G)$ is trivial. We first divide $G$ and
$\Gamma$ by this common central subgroup. This leaves the quotient
unchanged. Only representations trivial on this subgroup occur,
and we use the effective group for the local frame coordinates.
For an irreducible $\pi$ put
$\|d\pi\|=\sup_{{\|V\|}\le1}\|d\pi(V)\|_{\rm op}$, using an invariant
metric on $K$.

Write $p:SN\to N$ for the unit tangent bundle and $q:M\to SN$ for
the frame projection on the cover just chosen. Then $\tau=q^*\psi$.
Normalize homogeneous time so that $A$ projects to the geodesic
generator $Z$ with unstable expansion $e^{2t}$. If the original rate
is $2\lambda$, divide $A,E$ and $\tau$ by $\lambda$ simultaneously.
This leaves $X/\tau$ and its invariant probability unchanged.
We use the same letters for the normalized data. Following \cite[(1.2)]{KMNW26},
a smooth positive speed $\psi$ is {\it of contact type} if
\begin{align}
 \psi=c+(p^*\zeta)(Z)+Zw,
\end{align}
for a constant $c\in\R$, a smooth closed one-form $\zeta$ on $N$,
and a smooth real function $w$ on $SN$. Positivity implies $c=\int\psi\,dm_{SN}>0$,
where $m_{SN}$ is normalized Liouville measure. Indeed the derivative
integrates to zero, and reversal of the tangent vector changes the
sign of the one-form term. Put
\begin{align}\label{eq:frame-contact-lift}
 \omega_{SN}=p^*\zeta+dw,\quad \omega_M=q^*\omega_{SN},\quad
 \tau=c+\omega_M(A)=c+\omega_M(A+E).
\end{align}
Indeed $dq(A)=Z$, $dq(E)=0$, and $\tau=q^*\psi$, so the last
identity follows by evaluating the pullback. The form $\omega_M$
is smooth and closed, and Theorem \ref{thm:closedcase} applies.
The exact term $dw$ here lives on $SN$ and need not descend to $N$.
The condition is unchanged under passage between finite manifold
covers. In one direction pull back the decomposition. In the other,
average the form and the transfer over local inverse sheets. These
averages agree on overlaps and commute with exterior differentiation
and the geodesic derivative.

Write $d_t=\exp(tA)$ and $g_t x=xd_t$. Choose root vectors $X_i^+$
and $X_i^-$, $1\leq i\leq n-1$, so that
\begin{align}
 [A,X_i^\pm]=\mp2X_i^\pm,\quad
 [X_i^+,X_j^-]=-\delta_{ij}A+R_{ij},
 \quad R_{ij}\in\Lie(K).
\end{align}
Here $X_i^+$ is unstable. For example, in the Lorentz model use
the quadratic form $2x_0x_n+|x'|^2$ and
$A=\operatorname{diag}(-2,0,\ldots,0,2)$. Take $X^+(u)$ with
upper blocks $(-u^{\mathsf T},u)$ immediately above the block
diagonal and $X^-(w)$ with lower blocks $(-2w,2w^{\mathsf T})$
immediately below it. Multiplication gives the displayed brackets.
The two root groups are abelian. Write $n^\pm(u)=\exp X^\pm(u)$.
Conjugation by $k\in K$ rotates the two parameter spaces by the
same orthogonal map. Set
\begin{align}\label{eq:frame-bilinear-convention}
 \mathbf F_{ij}=X_j^-X_i^+\psi,\quad
 \mathcal B_D(u,w)=u^{\mathsf T}Dw
     =\langle D^{\mathsf T}u,w\rangle_{\rm Eucl}.
\end{align}
Here and below a function on $SN$ is also regarded as a function
on frames. The matrix $\mathbf F$ transforms by orthogonal
conjugation, and $\|\cdot\|$ on matrices denotes the operator norm.

Write $\alpha$ for the form equal to one on $A$ and zero on
the two root spaces and $\Lie(K)$. Define $\alpha_\psi$ by
\begin{align}\label{eq:f-hcoeff}
h_i^\pm(x)&=\int_0^\infty e^{-2t}(X_i^\pm\psi)(g_{\mp t}x)\,\rd t,\nonumber\\
\alpha_\psi(A)&=\psi,\quad
\alpha_\psi(X_i^+)=h_i^+,\quad
\alpha_\psi(X_i^-)=-h_i^-,\quad
\alpha_\psi|_{\Lie(K)}=0.
\end{align}
Both forms descend to $SN$: their values are equivariant under
frame rotations, and they vanish on the vertical fields
in $\Lie(K)$. Each $h^\pm$ is smooth along its own root group
and the flow. For example, if $V\in\mathfrak n^u$, then
\begin{align}
V(R_{d_{-t}}X_i^+\psi)
=R_{d_{-t}}(\Ad(d_t)V)(X_i^+\psi)
=e^{-2t}R_{d_{-t}}(VX_i^+\psi).
\end{align}
Together with the factor $e^{-2t}$ in \eqref{eq:f-hcoeff},
this justifies differentiation under the integral.
Repeated derivatives along the same root group give further
decaying factors. The argument for $h^-$ is identical with
time reversed.

For a displacement of length $a\leq1$ in the opposite root
direction, the translated displacement has length at most
$Cae^{2t}$. Smoothness and boundedness of $X_i^\pm\psi$
therefore bound the change in $h_i^\pm$ by
\begin{align}\label{eq:f-modulus}
C\int_0^\infty e^{-2t}\min\{1,ae^{2t}\}\,\rd t
&\leq C\left(a\int_0^{\frac12\log(1/a)}\rd t
       +\int_{\frac12\log(1/a)}^\infty e^{-2t}\,\rd t\right)
\nonumber\\
&\leq Ca\log(e/a).
\end{align}
Rotation derivatives are bounded by equivariance.
Decomposing a small displacement into root, flow and rotation
coordinates gives the same modulus in the fixed local charts.

\begin{lemma}[The long integral]\label{lem:f-long}
Under the assumptions of Section \ref{sec:lowframe}, the restriction
of $\alpha_\psi$ to each weak stable or weak unstable leaf is
closed. If the positive speed $\psi$ is not of contact type, then
\begin{align}\label{eq:f-unbounded}
 \sup_{x\in M,\ L>0}\left\|\int_0^L\mathbf F(g_t x)\,\rd t\right\|=\infty .
\end{align}
\end{lemma}
\begin{proof}
This is the implication of \cite[Theorem B]{KMNW26} needed here.
We give the argument using \eqref{eq:variance-limit}, \eqref{eq:variance-distribution}, and Lemma \ref{zero}.

The two root groups are abelian. Differentiating the convergent
integrals in their own root directions therefore gives
$X_i^+h_j^+=X_j^+h_i^+$ and $X_i^-h_j^-=X_j^-h_i^-$.
Hence the same-sign components of $\rd\alpha_\psi$ vanish.
Integration by parts in \eqref{eq:f-hcoeff} also gives
\begin{align}\label{eq:frame-h-flow-derivatives}
(A+2)h_i^+=X_i^+\psi,\quad
(2-A)h_i^-=X_i^-\psi.
\end{align}
For example,
\begin{align}
\rd\alpha_\psi(A,X_i^+)
=Ah_i^+-X_i^+\psi-\alpha_\psi([A,X_i^+])
=(A+2)h_i^+-X_i^+\psi=0.
\end{align}
The stable case follows from the second identity in
\eqref{eq:frame-h-flow-derivatives}.
Thus the restrictions to weak stable and weak unstable leaves
are closed. Components involving vertical fields vanish because
$\alpha_\psi$ is pulled back from $SN$.
Only the mixed root components remain.
Truncate the two integrals defining $h^\pm$ at $T$ and denote the
resulting form by $\alpha_{\psi,T}$. Because $R_{ij}\psi=0$,
$X_i^+X_j^-\psi=\mathbf F_{ij}-\delta_{ij}A\psi$. The expanding
factor in each cross derivative cancels $e^{-2t}$, giving
\begin{align}
d\alpha_{\psi,T}(X_i^+,X_j^-)
 =\delta_{ij}\psi-X_i^+h^-_{j,T}-X_j^-h^+_{i,T}
  =\delta_{ij}\psi\circ g_T-\int_{-T}^T\mathbf F_{ij}\circ g_t\,\rd t .
\end{align}
The forms $\alpha_{\psi,T}$ converge uniformly to $\alpha_\psi$,
so their exterior derivatives converge as distributions.
Each entry $\mathbf F_{ij}=X_j^-X_i^+\psi$ has Haar mean zero,
by invariance of $m$ under the flow of $X_j^-$.
The correlation estimate \eqref{coeff} gives, for every smooth
test function $v$,
\begin{align}
\langle v,R_{d_T}\psi\rangle_m
\to\overline{m(v)}m(\psi).
\end{align}
Recalling the definition of $D_{\mathbf F_{ij}}^A$, the
preceding identity consequently yields
\begin{align}\label{eq:frame-mixed-exterior-derivative}
\rd\alpha_\psi(X_i^+,X_j^-)
=\delta_{ij}m(\psi)-D_{\mathbf F_{ij}}^A
\quad\text{as distributions}.
\end{align}

Suppose now that the supremum in \eqref{eq:f-unbounded} is finite.
For some $C_0>0$ and every $L>0$,
\begin{align}
\frac1L\left\|\int_0^L R_{d_t}\mathbf F_{ij}\,\rd t\right\|_{L^2(m)}^2
\leq\frac{C_0^2}{L}\to0.
\end{align}
By \eqref{eq:variance-limit}, each $\mathbf F_{ij}$ has zero
variance for the split flow. Equation
\eqref{eq:variance-distribution} and Cauchy--Schwarz for the
variance form then give $D_{\mathbf F_{ij}}^A=0$.
Since $\rd\alpha(X_i^+,X_j^-)=\delta_{ij}$, equation
\eqref{eq:frame-mixed-exterior-derivative} and the other
components already computed show that
$\alpha_\psi-m(\psi)\alpha$ is closed in the sense of distributions.
This also holds for the descended form on $SN$: pull back a
test function in a bundle chart and integrate over the fiber
against a smooth density of mass one.
For clarity, on a coordinate ball a weakly closed continuous form
has a $C^1$ primitive. Mollify on smaller balls, normalize the
primitives at the center and use uniform convergence of their
gradients. On a good cover the differences of these primitives
are constants on overlaps. If $u_i$ are the primitives and
$\rho_i$ is a subordinate smooth partition of unity, then
$u_j-\sum_i\rho_i u_i=\sum_i\rho_i(u_j-u_i)$ is smooth on chart
$j$. Subtracting $d(\sum_i\rho_i u_i)$ therefore leaves a smooth
closed form. As the fiber $S^{n-1}$ is simply
connected, $p$ induces an isomorphism on fundamental groups, hence
on real first cohomology. We obtain
\begin{align}
 \alpha_\psi-m(\psi)\alpha=p^*\zeta+dw_0,\quad w_0\in C^1(SN),
\end{align}
with $\zeta$ smooth and closed. Evaluating on $Z$ gives the
smooth function
\begin{align}
f=\psi-m(\psi)-(p^*\zeta)(Z)=Zw_0.
\end{align}
After lifting to frames, its orbit integral equals
$R_{d_T}(q^*w_0)-q^*w_0$. Since $w_0$ is bounded,
\begin{align}
\frac1T\left\|\int_0^T R_{d_t}(q^*f)\,\rd t
          \right\|_{L^2(m)}^2
\leq\frac{4\|q^*w_0\|_{L^2(m)}^2}{T}\to0.
\end{align}
Invariance also gives $m(q^*f)=0$.
Lemma \ref{zero}, applied to the split generator $A$, supplies
a smooth real solution $v$ of $Av=q^*f$.
As $A$ commutes with $K$, the average
$\bar v=\int_K R_kv\,\rd k$ is smooth, $K$-invariant, and still
satisfies $A\bar v=q^*f$. It descends to a smooth real function
$w$ on $SN$ with $Zw=f$. Therefore
\begin{align}
\psi=m(\psi)+(p^*\zeta)(Z)+Zw,
\end{align}
which is the contact-type decomposition. 
The argument above shows that finiteness of the supremum
in \eqref{eq:f-unbounded} forces $\psi$ to be of contact type.
Therefore, when $\psi$ is not of contact type, this
supremum must be infinite, as asserted in
\eqref{eq:f-unbounded}.
This completes the proof. 
\end{proof}

We next state the estimate for compact representations whose
infinitesimal action is small relative to the temporal frequency.

\begin{proposition}[The range of small compact frequencies]\label{prop:small-compact-types}
Let $G$ be a connected, noncompact, simple real group of real rank one
and finite center. Let $M=\Gamma\backslash G$ for a cocompact lattice,
and write $m$ for Haar probability. Choose a nonzero split element $A$
and a maximal compact subgroup $K_{\max}$ compatible with $A$
(the Cartan involution sends $A$ to $-A$). Set
$K=Z_{K_{\max}}(A)^0$, choose $E\in\operatorname{Lie}(K)$, and set
$X=A+E$. Assume $G$ is locally isomorphic to $\mathrm{SO}_0(n,1)$, $n\ge3$. Let $\tau>0$ be smooth
and right $K$-invariant. On a torsion-free base cover as above, let
$\psi$ denote the induced speed on the unit tangent bundle in the
normalized time coordinate. Assume that $\psi$ is not of contact type
as defined in Section \ref{sec:lowframe}. There exist $d,c,b_0>0$, $C<\infty$, and
integers $p,h\ge0$ such that the following holds. Fix a height
$|b|\geq b_0$ and an irreducible unitary representation $\pi$ of $K$
with $1+\|d\pi\|\leq c|b|$. For smooth $F,H$ in its isotypic space,
\begin{align}
 \mathcal R_\pi(z;F,H)=\int_0^\infty e^{-zt}
              \Corr_\mu(F,H;t)\,\rd t\quad(\Re z>0)
\end{align}
continues holomorphically to $|z-ib|<d$, and there
\begin{align}
 |\mathcal R_\pi(z;F,H)|
       \leq C(2+|b|)^p\|F\|_{{H^h(M)}}\|H\|_{{H^h(M)}}.
\end{align}
We keep the set of allowed types fixed on each disk. The constants
are independent of $\pi$, and $\mu=\tau m/m(\tau)$.
For contact-type $\psi$, the
smooth closed form in \eqref{eq:frame-contact-lift} instead puts
$\tau$ in the class of Theorem \ref{thm:closedcase}.
\end{proposition}

We prove Proposition \ref{prop:small-compact-types} together with
Proposition \ref{prop:circle-shift}. The common proof begins with
the clock calculation below and ends in Section \ref{sec:f-suspension}.
For the former, the compact transport varies little on the scale
of cancellation. For the latter, we incorporate its phase in the
definition of that scale. We first need a formula for the variation
of the clock that works in both cases.

\subsection{Temporal distance and return sections}
\label{sec:f-temporal}
\label{sec:f-section}
In the universal cover of $SN$ write $(\xi,\eta)$ for the backward
and forward endpoints of a geodesic. The weak unstable leaves have
$\xi$ fixed and the weak stable leaves have $\eta$ fixed. Indeed
$n^+(u)$ fixes the backward endpoint, $n^-(w)$ fixes the forward
endpoint and the split subgroup translates along the geodesic.
For two points on one weak unstable leaf write $U(a,b)$ for the
integral of $\alpha_\psi$ from $a$ to $b$ in that leaf. Use $S(a,b)$
on a weak stable leaf. These are well defined by
Lemma \ref{lem:f-long}, since the lifted leaves have coordinates
in $\R^{n-1}\times\R$. On an orbit both integrals are the elapsed
physical time.

Choose points $z_0,z_1,z_2,z_3$ over $(\xi,\eta),(\xi,\eta'),
(\xi',\eta'),(\xi',\eta)$ respectively. Put
\begin{align}\label{eq:f-rectangle}
Q(\xi,\xi';\eta,\eta')=U(z_0,z_1)+S(z_1,z_2)-U(z_3,z_2)-S(z_0,z_3).
\end{align}
Moving one vertex along its geodesic adds its elapsed physical
time to one adjacent integral and subtracts it from the other
in \eqref{eq:f-rectangle}. The two changes cancel, so $Q$
depends only on the four endpoints. Inserting an intermediate
endpoint and cancelling the common side likewise gives
\begin{align}\label{eq:frame-rectangle-additivity}
Q(\xi,\xi'';\eta,\eta')
&=Q(\xi,\xi';\eta,\eta')+Q(\xi',\xi'';\eta,\eta'),\\
Q(\xi,\xi';\eta,\eta'')
&=Q(\xi,\xi';\eta,\eta')+Q(\xi,\xi';\eta',\eta'').
\end{align}
All endpoints are taken in the fixed local coordinate neighborhood.

Take a frame $x$ above $z_0$. Choose the frames above the
other three vertices, in order, to be
\begin{align}
xn^+(u),\quad xn^+(u)n^-(w(u)),\quad xn^-(w_0).
\end{align} Here $w_0$ selects the target weak unstable leaf and $w(u)$
places the third vertex in this leaf. Denote the resulting $Q$ by
$Q_x(u,w_0)$. For $0<s\le1$ put
\begin{align}\label{eq:f-cutoffs}
t_s=\tfrac12\log(1/s),\quad
Y_{(s)}(x)=\int_0^{t_s}\mathbf F(g_t x)\,\rd t,\quad
 \mathbf B_s(x)=\int_{-t_s}^0\mathbf F(g_t x)\,\rd t .
\end{align}

\begin{lemma}[The two cutoff times]\label{lem:f-temporal}
For the smooth speed of Section \ref{sec:lowframe}, uniformly in
$x$ and sufficiently small $d={\|u\|}>0$, $a={\|w_0\|}>0$,
\begin{align}\label{eq:f-temporal}
 -Q_x(u,w_0)=
 \mathcal B_{Y_{(d)}(x)+\mathbf B_a(x)}(u,w_0)
       +O\big(da+d^2\log(e/d)\big).
\end{align}
If either displacement is zero, $Q_x(u,w_0)=0$.
\end{lemma}
\begin{proof}
We give the fixed-leaf version of the computation in
\cite[Lemmas 3.2 and 3.5]{KMNW26}. First factor
\begin{align}\label{eq:f-gauss}
n^+(u)n^-(w(u))=n^-(w_0)d_s k n^+(\tilde u).
\end{align}
Write $N^-=N^s$ and $N^+=N^u$ for the two root groups.
At the identity the differential of the multiplication map
$N^-\times\exp(\R A)\times K\times N^+\to G$ identifies the
direct sum of the four Lie algebras with $\mathfrak g$.
The lower coordinate of $n^+(u)n^-(w)$ has derivative $I$ in $w$
at the origin. The implicit function theorem therefore gives a
unique local $w(u)$ for fixed $w_0$. The right side of
\eqref{eq:f-gauss} has the backward endpoint of $xn^-(w_0)$
after multiplication by $x$, as required.
The factors satisfy
\begin{align}\label{eq:frame-gauss-remainders}
\|w(u)-w_0\|\leq Cda^2,\quad
\|\tilde u-u\|\leq Cd^2a,\quad 
|s|+\operatorname{dist}(k,e)\leq Cda.
\end{align}
For the first two bounds, conjugate to make the two input lengths
equal to $\sqrt{da}$. At equal lengths the root corrections are
$O((da)^{3/2})$, since the corrections vanish on either axis and
the mixed bracket has no root component. The rescaled solution
lies in the uniqueness chart. Indeed smoothness and vanishing
on the axes first give errors $O(da)$ in both roots, whose
relative sizes are $O(d)$ and $O(a)$ respectively. Scaling the
cubic bounds back gives the asserted powers. The last bound
follows directly from smoothness and vanishing on the axes.

For the two unstable sides of \eqref{eq:f-rectangle}, the bounded
derivatives along the upper group in \eqref{eq:f-hcoeff} and
\eqref{eq:f-gauss} give
\begin{align}
U(z_0,z_1)-U(z_3,z_2)
 =\langle h^+(x)-h^+(xn^-(w_0)),u\rangle+O(da+d^2),
\end{align}
where the orbit contribution in the second side is $O(da)$,
and its change of frame costs $O(da)$ before pairing with $u$.
To compute the difference of $h^+$, use
$xn^-(w_0)d_{-t}=xd_{-t}n^-(e^{2t}w_0)$.
For $0\leq t\leq t_a$, Taylor expansion of $X_i^+\psi$ gives
\begin{align}
e^{-2t}\big[(X_i^+\psi)(g_{-t}x\,n^-(e^{2t}w_0))-(X_i^+\psi)(g_{-t}x)\big]
=\sum_j(w_0)_j\mathbf F_{ij}(g_{-t}x)+O(a^2e^{2t}).
\end{align}
The contribution for $t>t_a$ is at most $Ce^{-2t_a}$.
Consequently,
\begin{align}\label{eq:frame-backward-h-increment}
h^+(xn^-(w_0))-h^+(x)=\mathbf B_a(x)w_0+O(a),\quad 
a^2\int_0^{t_a}e^{2t}\,\rd t+e^{-2t_a}\leq Ca.
\end{align}
Pairing this identity with $u$ shows that the two unstable
sides contribute
$-\mathcal B_{\mathbf B_a(x)}(u,w_0)+O(da+d^2)$.
For the stable sides we may replace $w(u)$ by $w_0$ at a cost
$O(da^2)$ by additivity along the stable leaf. The difference is
then the negative of the pairing with $w_0$ of
\begin{align}
 \int_0^1\big[h^-(xn^+(u)n^-(v w_0))
                 -h^-(xn^-(v w_0))\big]\,dv .
\end{align}
Fix $v$. At forward time $t$, the points in this difference are
$g_t x\, n^+(e^{2t}u)n^-(v e^{-2t}w_0)$ and
$g_t x\,n^-(v e^{-2t}w_0)$. Up to $t_d$, Taylor expansion in the
upper variable is uniform on a compact parameter set. After
multiplication by $e^{-2t}$ the linear coefficient in component
$j$ is
\begin{align}
 \sum_i u_i(X_i^+X_j^-\psi)(g_t x)+O(da e^{-2t}).
\end{align}
Here replacing the lower coordinate by zero in the derivative
costs $O(ae^{-2t})$ by smoothness. The integrated quadratic error
is $O(d^2e^{2t_d})=O(d)$ and the tail is $O(e^{-2t_d})=O(d)$.
Finally $X_i^+X_j^-\psi=\mathbf F_{ij}-\delta_{ij}A\psi$ and
the integral of $A\psi$ is a bounded endpoint difference. Thus
the stable sides contribute
$-\mathcal B_{Y_{(d)}(x)}(u,w_0)+O(da)$.
Adding the two contributions gives
\begin{align}
Q_x(u,w_0)
=-\mathcal B_{Y_{(d)}(x)+\mathbf B_a(x)}(u,w_0)+O(da+d^2).
\end{align}
Since $\log(e/d)\geq1$ for $d\leq1$, this implies the
stated error bound in \eqref{eq:f-temporal}.
\end{proof}

We next apply these temporal estimates to a Markov section and
record the corresponding return times and frame rotations.

We use
the Markov section theorem of Bowen and Ratner
\cite{Bowen73,Ratner73} for the geodesic flow on the closed
hyperbolic manifold $N$. It applies since the geodesic flow is
Anosov and transitive, the latter also following from \eqref{coeff}.
We recall precisely the data we need. There is a finite family of
transverse rectangles with an irreducible transition graph. The
return map $P$ sends a stable slice into a stable slice and covers
the target unstable slice in the unstable direction. On the coded
rectangles the flight time is positive, bounded above and away
from zero, and continuous on each edge. Rectangles are closures
of their relative interiors. The coding is one-to-one off the
iterates of the boundaries, a null set for the smooth transverse
measure. We work there for integration and take branchwise limits
for estimates up to a boundary. A word specifies the branch at
any ambiguous endpoint.

Here are the coordinate and distortion details for these sections.
We give them also for finite covers, since the compact component
of a return will enter the phase. In a local lift about a fixed
frame $x_i$, use the discs obtained by projecting
\begin{align}\label{eq:f-discs}
 \sigma_i(u,w)=x_i n^+(u)n^-(w)
\end{align}
to $SN$. The stable slices have $u$ fixed and are strong stable.
The distinguished upper plaque is $w=0$. Write a rectangle as
$R_i=[U_i,S_i]$ in local product coordinates, where $[y,s]$ is
the intersection of the stable slice over $y\in U_i$ and the
weak unstable leaf through the stable coordinate $s\in S_i$ at
the center. Thus, its lower coordinate is $w=H_i(y,s)$.
The product map is smooth on an open chart and
$H_i(0,s)=s$. In small discs we can assume
$\|D_sH_i-I\|\le1/100$. Use $p_s[y,s]=y$, let $\iota y$ be the
distinguished point, and put $U=\bigsqcup_i U_i$, $T p_s=p_s P$.
Here $\iota y=[y,0]$, and $p_s[y,s]=y$ identifies all
points in the same stable slice.
The Markov property ensures that $P$ sends these points
into a single stable slice of the target rectangle.
Since $p_s$ is constant on that target slice, we have
\begin{align}
p_s\bigl(P([y,s_1])\bigr)
=p_s\bigl(P([y,s_2])\bigr)
\end{align}
for any two stable coordinates $s_1,s_2$ in the same
source rectangle.
Consequently, we may define
\begin{align}
T(y):=p_s\bigl(P([y,s])\bigr),
\end{align}
independently of the choice of $s$.
This defines the map $T:U\to U$ and gives
$T\circ p_s=p_s\circ P$.
At boundary points, these identities use the return
branch specified above.
Distances on each upper plaque are Euclidean in its $u$ coordinate.
We write $\sigma(z_0)$ for the chosen frame over a section point
and $\sigma(y)=\sigma(\iota y)$.
The same symbols will be used for their specified local lifts
to the covering group when a deck transformation occurs.

\begin{lemma}[Lifted return branches]\label{lem:f-section}
The section can be chosen in \eqref{eq:f-discs} with arbitrarily
small rectangles and a fixed positive lower bound for the flight
time. Each edge uses a single deck transformation. On a branch
the geodesic time $\ell$ and the compact return $C$ are functions
of the upper coordinate. For an inverse branch $v$ of $T^j$ from
$U_i$ to $U_l$, let $\ell_j$ denote the sum of flight times and
$C_j$ the ordered product of the compact returns. There is a fixed
lift $\gamma_v$ such that
\begin{align}\label{eq:frame-straight-homogeneous}
 \gamma_v\sigma_l(vx)
    =\sigma_i(x)n^-(w_v(x))\, C_j(vx)d_{-\ell_j(vx)} .
\end{align}
Here $w_v(x)$ is the lower coordinate of $P^j\iota(vx)$. There
are $C_0<\infty$ and $0<\kappa<1$ independent of $j,v$ such that
\begin{align}\label{eq:f-distort}
d(vx,vx')\leq C_0\kappa^j d(x,x'),\quad 
\big|\log|\det Dv(x)|-\log|\det Dv(x')|\big|\leq C_0d(x,x').
\end{align}
A cylinder $v(U_i)$ contains a ball of radius at least a fixed
multiple of its diameter. The ratio of the diameter of a child
to that of its parent is bounded away from zero.
\end{lemma}
\begin{proof}
Take a two-sided higher-block refinement of a fixed family, retaining
the old edge labels. The diameters tend uniformly to zero since
the past and future strips shrink in opposite coordinates. Slide
each refined rectangle along the orbits to the disc
\eqref{eq:f-discs} centered at an interior point. This operation
preserves the endpoint product and the order of visits. Indeed
the time shifts tend uniformly to zero, and consecutive visits
were separated by a fixed positive time. The new flight times
differ by a coboundary of the shifts. In particular their upper
and lower bounds can be chosen independently of all sufficiently
fine refinements.

Use a lift of each small disc. On a refined transition the
oscillation of the old time tends to zero by uniform continuity on the
compact space of coded edges, and so does that of the new time. The lifted images before
translation therefore have small diameter, by uniform smoothness
of the flow for bounded times. Distinct lifts of the small target
disc are separated by positive injectivity radius. Hence the
transition uses one deck transformation even if it has more than
one component. Lift it to the effective frame lattice, whose
projection to the adjoint lattice is injective. Products give
the lifts for words.

Two frames in one stable slice differ by $n^-(w)$. Their images
under a branch lie over a common stable slice. In the common lift
compare the two returns in $N^-\exp(\R A)K$. Projection to the
split and compact factors shows that the time and rotation agree.
The lower difference is rotated by the inverse compact factor
and multiplied by $e^{-2\ell}$. Iterating gives
\eqref{eq:frame-straight-homogeneous} and forward contraction on
stable slices. In particular the elliptic drift will use $\ell$
itself in these coordinates.

We record a direct inverse-branch estimate. Fix $x$ and write
$\sigma_i(x')=\sigma_i(x)n^+(u)$,
$\sigma_l(vx')=\sigma_l(vx)n^+(\tilde u)$. In the equation at
$x'$ the product $n^+(-u)n^-(w_v(x))$ is followed by
$C_jd_{-\ell_j} n^+(\tilde u)$. Factor the first product as
$n^-(w')d_s k n^+(p)$. The upper factor must cancel. Consequently
$\tilde u$ is $-p$ rotated by $C_j^{-1}$ and scaled by
$e^{-2\ell_j(vx)}$. The map $u\mapsto-p$ is smooth with derivative
uniformly close to $I$ on these small discs, since it is the
identity for $w_v(x)=0$. This formula extends the branch to an
open neighborhood, independently of the shape of the cylinder.
It gives uniform two-sided Lipschitz bounds after division by
$e^{-2\ell_j(vx)}$, and bounded second derivatives at that scale.
The diagonal and rotation factors give a useful additional check.
In the factorization above the new time is $\ell_j(vx)-s$ and
the new rotation is $kC_j(vx)$. 
In particular, both one-step quantities extend smoothly to
the branch charts. More explicitly, on the whole target plaque
the singular values of $Dv$ are comparable to
$e^{-2\ell_j(vx)}$, and $\|D^2v\|$ is bounded by the same
quantity times a fixed constant. Hence
\begin{align}
\|Dv\|&\leq C e^{-2j\inf\ell},\quad
\|D\log|\det Dv|\|\leq C.
\end{align}
Integrating these bounds between two output points proves
\eqref{eq:f-distort}, with $\kappa=e^{-2\inf\ell}$.
The local extensions just described allow this comparison
independently of the boundary shape of a cylinder.

It remains to prove the assertions about inscribed balls
and the diameters of nested cylinders.
Choose a closed ball in the interior of each plaque
and each admissible one-step subplaque.
Since there are only finitely many such sets, the radii
of these balls have a common positive lower bound.

Let $v$ be an inverse branch defined on $U_i$.
The two-sided Lipschitz bounds above imply that the image
of the boundary of the chosen ball stays at a distance
at least a fixed multiple of $\operatorname{diam}v(U_i)$
from the image of its center.
The map $v$ is a diffeomorphism on a neighborhood of
the ball, so the boundary of its image is the image
of its boundary.
Consequently, $v(U_i)$ contains a ball whose radius
is at least that fixed multiple of its diameter.

For each admissible one-step subplaque $V\subset U_i$,
applying the same two-sided bounds to $V$ and $U_i$ gives
\begin{align}
\operatorname{diam}v(V)
\geq c\,\operatorname{diam}v(U_i),
\end{align}
where $c>0$ is independent of the inverse branch and
its length.
Since $v(V)$ is a cylinder obtained from $v(U_i)$
by specifying one additional return, this gives the
required lower bound for the ratio of their diameters.
These are the two remaining assertions, so the proof
of the lemma is complete.
\end{proof}

For $z_0=[y,s]$ let $r_\psi(z_0)$ be the integral of $\psi$
over the flight of length $\ell(y)$. Put
\begin{align}\label{eq:f-roof}
 \chi(z_0)=S(\iota y,z_0),\quad
r(y)=r_\psi(z_0)+\chi(z_0)-\chi(Pz_0).
\end{align}
Indeed the right side is $S(\iota y,\iota Ty)$ when we lift
$\iota y$ by the specified edge to the target chart. To see this,
follow the stable slice from $\iota y$ to $z_0$, the orbit to
$Pz_0$ and the stable slice back to $\iota Ty$. The path lies in
one weak stable leaf. This proves independence of $s$, and for
the $j$-term sum $r_j$ it gives
\begin{align}\label{eq:f-roof-path}
r_j(vx)=S(\gamma_v\iota(vx),\iota x).
\end{align}
The bound $\|\chi\|_\infty\leq C\max_i\operatorname{diam}R_i$
and Lemma \ref{lem:f-section} allow us to fix the refinement so
that $2\|\chi\|_\infty<\inf r_\psi$. Thus, $r$ is positive.
The old roof is $r_\psi(z_0)$, whereas the new roof is
$r(p_s z_0)$. The change of height is
$(z_0,u)\mapsto(z_0,u+\chi(z_0))$. At a return,
\begin{align}
r_\psi(z_0)+\chi(z_0)
=r(p_s z_0)+\chi(Pz_0),
\end{align}
so this change respects the identification of the top of one
roof interval with the bottom of the next. If the changed
height is outside its roof interval, use this identification
to represent the same point in an adjacent interval.

For the frame flow the return in the fiber coordinate $k$ sends
\begin{align}\label{eq:f-fiber}
k\mapsto\mathscr C_y(k)=C(y)k\exp(\ell(y)E).
\end{align}
Indeed, for one step, \eqref{eq:frame-straight-homogeneous}
gives the homogeneous endpoint in the target stable slice.
Since $[A,E]=0$ and $d_t$ centralizes $K$, adding the elliptic
motion changes the fiber coordinate from $k$ to
$C(y)k\exp(\ell(y)E)$, proving \eqref{eq:f-fiber}.
The homogeneous time $\ell(y)$ is constant on the initial
stable slice. Its dependence on $y$ therefore persists after
the stable coordinate has been collapsed.
Changing the height by $\chi$ changes the roof but not this
return identification. In particular, for a word of length $j$,
\begin{align}\label{eq:frame-return-sums}
\ell_j(y)&=\sum_{a=0}^{j-1}\ell(T^a y),\quad
r_j(y)=\sum_{a=0}^{j-1}r(T^a y),\\
C_j(y)&=C(T^{j-1}y)\cdots C(y),\quad
\mathscr C_{j,y}(k)=C_j(y)k\exp(\ell_j(y)E).
\end{align}

\begin{lemma}[Increments on one branch and on a pair]\label{lem:f-increments}
Use the section of Lemma \ref{lem:f-section} and let $v,v_1,v_2$
be inverse branches of length $j$ on $U_i$. Set
$\sigma_i(x')=\sigma_i(x)n^+(u)$, $x_v=\sigma_i(x)n^-(w_v(x))$,
and write $\delta f=f(x')-f(x)$. Then
\begin{align}
 \delta(r_j\circ v)
 &=-Q_{\sigma_i(x)}(u,w_v(x))+U(\iota x,\iota x')
           -U(\iota(vx),\iota(vx')), \label{eq:f-one}\\
 \delta(r_j\circ v_1-r_j\circ v_2)
 &=-Q_{x_{v_2}}(u',w_{v_1}(x)-w_{v_2}(x))+O(\kappa^j {\|u\|}).                     \label{eq:f-pair}
\end{align}
The upper coordinate $u'$ is specified by requiring that
$x_{v_2}n^+(u')$ have the same forward endpoint as $\sigma_i(x')$.
The map $u\mapsto u'$ and its inverse have uniformly bounded
derivatives. For all branches and $0<d=d(x,x')$ small,
\begin{align}\label{eq:f-logroof}
 |\delta(r_j\circ v)|\leq C d\log(e/d).
\end{align}
\end{lemma}
\begin{proof}
In \eqref{eq:f-rectangle} use the output points as the first two
vertices and the lifted inputs at $x',x$ as the last two.
The inputs lie on one unstable leaf in the chosen lift and have
the backward endpoint of $x_v$. By \eqref{eq:f-roof-path} the
two stable integrals in \eqref{eq:f-rectangle} contribute
$-r_j(vx')+r_j(vx)$. This proves \eqref{eq:f-one}, including the
minus sign. Subtract the two formulas. Additivity in the backward
endpoint changes the base of the rectangle to $x_{v_2}$.
The lower displacement is the difference of the two lower
coordinates by commutativity. The output integrals cancel and
each input integral is $O(\kappa^j{\|u\|})$ by
\eqref{eq:f-distort}. The upper parameter is a smooth coordinate
on the forward endpoints with differential uniformly invertible
on these small charts. This proves \eqref{eq:f-pair}.
To obtain \eqref{eq:f-logroof}, note that boundedness of
$\mathbf F$ gives
\begin{align}
\|Y_{(d)}\|&\leq C\log(e/d),\quad
\|\mathbf B_a\|\leq C\log(e/a).
\end{align}
Since $0<a\leq1$ and $a\log(e/a)$ is uniformly bounded
on this interval, Lemma \ref{lem:f-temporal} bounds
the absolute value of the quadrilateral integral by
$Cd\log(e/d)$.
The boundedness of $h^+$ gives the bounds $Cd$ and
$C\kappa^j d$ for the absolute values of the two upper
integrals in \eqref{eq:f-one}, respectively.
Adding these estimates and using $\kappa^j\leq1$
and $\log(e/d)\geq1$ for $0<d\leq1$ gives
\eqref{eq:f-logroof}.
The resulting constant is independent of $j$ and
of the inverse branch, as required.
This completes the proof.
\end{proof}

\subsection{Angular phases and local scales}
\label{sec:circle-shift}
\label{sec:f-scale}
\begin{proposition}[Interacting circle and temporal frequencies]\label{prop:circle-shift}
Let $G$ be a connected, noncompact, simple real group of real rank one
and finite center. Let $M=\Gamma\backslash G$ for a cocompact lattice,
and write $m$ for Haar probability. Choose a nonzero split element $A$
and a maximal compact subgroup $K_{\max}$ compatible with $A$
(the Cartan involution sends $A$ to $-A$). Set
$K=Z_{K_{\max}}(A)^0$, choose $E\in\operatorname{Lie}(K)$, and set
$X=A+E$. Assume $G$ is locally isomorphic to $\mathrm{SO}_0(3,1)$ and $\tau$ is smooth, strictly
positive, and invariant under $K$. On a torsion-free base cover as in
Section \ref{sec:lowframe}, suppose the induced speed $\psi$ on the
unit tangent bundle is not of contact type as defined there. There exist $d,b_0,C>0$ and fixed integers
$p,h\ge0$ such that for $|b|\geq b_0$, every $\mathsf m\in\mathbb Z$
and all smooth $F,H$ in that circle type, the transform
$\mathcal R_{\mathsf m}(z;F,H)$ of
Proposition \ref{prop:small-compact-types} continues holomorphically
to $|z-ib|<d$ and satisfies
\begin{align}
 |\mathcal R_{\mathsf m}(z;F,H)|
 \leq C(2+|b|)^p\|F\|_{H^h(M)}\|H\|_{H^h(M)} .
\end{align}
The norms include the fiber derivatives. The charge $\mathsf m$
is measured in a fixed primitive coordinate. The constants are
independent of $\mathsf m$.
\end{proposition}

We now compute the extra term for this proposition. In local
$\mathrm{SL}_2(\C)$ coordinates put
$\mathfrak d(\zeta)=\operatorname{diag}(\zeta,\zeta^{-1})$ for
$\zeta\in\C^\times$, so that $d_t=\mathfrak d(e^{-t})$.
The upper group is unstable. Denote the complex upper and
lower entries corresponding to $u,w$ in our real root bases by
$u_c,w_c$. Their product is invariant under simultaneous frame
rotation, since the two entries transform by opposite characters.

The lift in \eqref{eq:frame-straight-homogeneous} now reads
\begin{align}\label{eq:circle-gauss}
 \gamma_v\sigma_l(vx)=\sigma_i(x)n^-(w_{v,c})\mathfrak d(z_v(x)),
 \quad \ell_j(vx)=\log|z_v(x)|.
\end{align}
With a fixed primitive coordinate on the circle, the angle of the
fiber translation \eqref{eq:f-fiber} on this word is
$\chi_E(\log z_v)$ modulo $2\pi$, where
$\chi_E(\zeta)=c_1\Im\zeta+c_2\Re\zeta$, $c_1\ne0$.
The first constant converts the diagonal angle to the primitive
coordinate. The second records the drift $\exp(\ell_j E)$.
In computing increments we use a continuous local logarithm.
The return operator always retains the value of the character
on the chosen lift.

In the frame at $x'$ the old matrix is multiplied on the left
by $n^+(-u_c)$ and on the right by an upper unipotent. The latter
preserves its first column, which is now
$((1-u_c w_{v,c})z_v,w_{v,c}z_v)^{\mathsf T}$. Hence
\begin{align}
 \frac{z_v(x')}{z_v(x)}&=1-u_c w_{v,c},\label{eq:circle-onebranch}\\
 \frac{1-u_c w_{1,c}}{1-u_c w_{2,c}}
 &=1-\frac{u_c}{1-u_c w_{2,c}}(w_{1,c}-w_{2,c}).
 \label{eq:circle-twobranch}
\end{align}
Here $w_i=w_{v_i}(x)$. The upper entry in the last expression is
precisely $u'_c$ in \eqref{eq:f-pair}. Indeed factoring
$n^-(-w_{2,c})n^+(u_c)$ as an upper unipotent times a lower
triangular matrix gives upper entry $u_c/(1-u_c w_{2,c})$.
Define the real matrix $H_E$ by
\begin{align}\label{eq:circle-H}
 \mathcal B_{H_E}(u,w)=-\chi_E(u_c w_c).
\end{align}
The product $u_cw_c$ is unchanged by a simultaneous frame
rotation, so the bilinear form defining $H_E$ is invariant
under that rotation; equivalently, $H_E$ commutes with it.
Writing $\theta_v=\chi_E(\log z_v)$ and using
$\log(1-\zeta)=-\zeta+O(|\zeta|^2)$ near $\zeta=0$ gives
\begin{align}\label{eq:frame-angular-increments}
\theta_v(x')-\theta_v(x)
&=\chi_E\bigl(\log(1-u_cw_{v,c})\bigr)
=\mathcal B_{H_E}(u,w_v)+O(\|u\|^2\|w_v\|^2),\\
\delta(\theta_{v_1}-\theta_{v_2})
&=\chi_E\bigl(\log(1-u'_c(w_{1,c}-w_{2,c}))\bigr)
=\mathcal B_{H_E}(u',w_1-w_2)+O(\|u'\|^2\|w_1-w_2\|^2).
\end{align}
The logarithms refer to the continuous increments on the
coordinate neighborhood, so these identities do not change
the value of any circle character on its chosen lift.
They also show explicitly that the angular increment has
the same sign and matrix for a single branch and a pair.
Unlike \eqref{eq:f-one}, it has no additional upper-arc terms.

The return times and frame rotations now determine the phase
and the spatial scale on which we compare its values.
We return to $d_t=\exp(tA)$ for real time. Write $z=\sigma_0+ib$,
$B=|b|\ge2$. On a word $v$ of length $j$ we put the oscillatory
factor in the form $e^{-i\Phi_v(x)}V_v(x)$ with $V_v(x)$ unitary.
We distinguish the following two cases.

\begin{itemize}[leftmargin=1.7em]
\item[(i)] In Proposition \ref{prop:small-compact-types} take
$\Phi_v=b r_j\circ v$, $D=0$ and let $V_v$ be inverse pullback by
the fiber map along the word. On the $\pi$-isotypic subspace
of $L^2(K)$ the one-step operator is
\begin{align}
 (V(y)h)(k)=h\big(C(y)^{-1}k\exp(-\ell(y)E)\big).
\end{align}
Left and right translations act on the two matrix indices. Their
differential norms on unit Lie algebra elements are bounded by
$\|d\pi\|$, also for the dual representation. Thus
\begin{align}\label{eq:lowframe-Lip}
 \|V_v(x)-V_v(x')\|_{\rm op}\leq C_j\|d\pi\|\,d(x,x').
\end{align}
Indeed, telescope the product of the one-step operators, use
unitarity on either side of the changed factor and apply the
smooth one-step bounds in Lemma \ref{lem:f-section}. We will
choose the length of the word before imposing the smallness of
$\|d\pi\|/B$.

\item[(ii)] In Proposition \ref{prop:circle-shift} include the entire
inverse pullback in the scalar factor. Thus
\begin{align}
 \Phi_v=b r_j\circ v+\mathsf m\chi_E(\log z_v),\quad
D=(\mathsf m/b)H_E,\quad V_v=I .
\end{align}
The quotient $\mathsf m/b$ retains its sign. In particular the
shift changes sign when $b$ alone is reflected.
\end{itemize}

In both cases $\Phi_v$ may be read modulo $2\pi$ except when we
take a local real increment. The factors compose along words.
Set on frames, and hence on a plaque via its chosen section,
\begin{align}\label{eq:circle-scale}
Y_b=Y_{(1/B)},\quad W=Y_b+D,\quad
 \Lambda=B(1+\|W\|),\quad \omega(\rho)=\rho\log(e/\rho)
 \quad(0<\rho\le1),
\end{align}
with $\omega(0)=0$. 
Under a change of frame, $Y_b$ is conjugated by an orthogonal
matrix. The shift $D$ is zero in the first case and commutes
with circle rotations in the second. Thus $W$ transforms by
the same conjugation, and its operator norm, hence $\Lambda$,
is independent of the frame choice.
Since $\|Y_b\|\leq C\log(eB)$, we have 
\begin{align}
B\leq\Lambda
&\leq C\bigl(B\log(eB)+|\mathsf m|\bigr)
\end{align}
in the circle case; the term $|\mathsf m|$ is absent in the
first case. In particular the scale is finite at fixed
frequencies, even though no upper bound on the character is imposed.

\begin{lemma}[Uniform variation]\label{lem:f-scale}
For both choices above the following estimates hold with constants
independent of the frequency, the type and the branch length $j$.
On a common stable slice in adapted frames the difference of the
two values of $W$ is bounded. On one upper plaque it is bounded
by $CBd(x,x')$. For an inverse branch $v$,
\begin{align}
 \Lambda(vx)&\leq (1+C(1+j))\Lambda(x),\label{eq:f-scale-pull}\\
 |\Phi_v(x')-\Phi_v(x)|&\leq C\omega(\rho),\quad
 \rho=\Lambda(x)d(x,x')\le1 .\label{eq:circle-K1}
\end{align}
\end{lemma}

\begin{proof}
On a stable slice, compare frames differing by $n^-(w)$.
Their distance after time $t\geq0$ is at most
$Ce^{-2t}\|w\|$. On an upper plaque the corresponding
bound is $Ce^{2t}d(x,x')$. The smoothness of $\mathbf F$
and the fact that the shift $D$ is the same in adapted frames give
\begin{align}
\|W(xn^-(w))-W(x)\|
&\leq C\|w\|\int_0^{\frac12\log B}e^{-2t}\,\rd t
\leq C\|w\|,\\
\|W(x')-W(x)\|
&\leq Cd(x,x')\int_0^{\frac12\log B}e^{2t}\,\rd t
\leq CBd(x,x').
\end{align}
For an inverse branch, \eqref{eq:frame-straight-homogeneous}
identifies the integral at its input with the integral at
$x_v$ after a rotation and a shift of time by
$\ell_j=O(j)$. The symmetric difference of the two intervals
has length at most $2\ell_j$. The rotation preserves norms
and leaves $D$ unchanged. Hence the stable comparison gives
\begin{align}
\|W(vx)\|&\leq\|W(x)\|+C(1+j),\\
\Lambda(vx)&\leq\Lambda(x)+CB(1+j)
\leq(1+C(1+j))\Lambda(x),
\end{align}
which proves \eqref{eq:f-scale-pull}.
Write $d={\|u\|}$ and $a={\|w\|}$ in the coordinates of the single branch
or of the pair. Temporarily omit the integrals along the upper
arcs in Lemma \ref{lem:f-increments}. Denote the remaining
increment by $\delta\Phi^{\,0}$ and its base frame by $x_*$.
Lemmas \ref{lem:f-temporal} and \ref{lem:f-increments}, together
with \eqref{eq:circle-onebranch}--\eqref{eq:circle-H}, give
\begin{align}\label{eq:circle-jointphase}
 \frac{\delta\Phi^{\,0}}{b}
 =\mathcal B_{Y_{(d)}(x_*)+D+\mathbf B_a(x_*)}(u,w)
      +O\big(da+d^2\log(e/d)+|q_0|d^2a^2\big),
\end{align}
where $q_0=0$ in the first case and $q_0=\mathsf m/b$ in the
second. If $a=0$, both the quadrilateral and the angular
increment vanish. For $a>0$ the backward cutoff remains $t_a$.

The last error in \eqref{eq:circle-jointphase} deserves attention
when $|\mathsf m|$ is large. In the circle case $H_E\ne0$, since
$c_1\ne0$ and the complex products $u_c w_c$ span $\C$. At the
output frame $x$ we have
\begin{align}
 |q_0|\|H_E\|\le\|W(x)\|+\|Y_b(x)\|
                  \le\|W(x)\|+C\log(eB).
\end{align}
For every fixed $C_0$ it follows that
\begin{align}\label{eq:f-high-charge}
d\leq C_0/\Lambda(x)\to 
 |q_0|d\leq C_{C_0}\frac{\|W(x)\|+\log(eB)}{B(1+\|W(x)\|)}
\leq C'_{C_0}\frac{\log(eB)}B .
\end{align}
For $a\leq1$, the angular error satisfies
\begin{align}
|q_0|d^2a^2=(|q_0|d)a\,(da)\leq C_{C_0}da
\end{align}
on these segments, once $B$ is sufficiently large.
Thus this error has the same bound as the first error term
in \eqref{eq:circle-jointphase}, uniformly in $\mathsf m$.
If $W$ stays bounded, then $|q_0|=O(\log(eB))$;
if $|q_0|$ is larger, the definition of $\Lambda$ shortens
the segment sufficiently to give the same estimate.

For a single branch, let $M_0=1+\|W(x)\|$, so $d=\rho/(BM_0)$. 
By \eqref{eq:f-cutoffs} and \eqref{eq:circle-scale},
$Y_{(d)}(x)$ and $Y_b(x)$ integrate the same function
$t\mapsto\mathbf F(g_t x)$ up to $t_d$ and $t_{1/B}$,
respectively.
Since $d=\rho/(BM_0)$, these upper limits satisfy
\begin{align}
t_d-t_{1/B}
=\frac12\log\frac1{Bd}
=\frac12\log\frac{M_0}{\rho}\geq0.
\end{align}
The boundedness of $\mathbf F$ therefore gives
\begin{align}
\|Y_{(d)}(x)-Y_b(x)\|
=\left\|\int_{t_{1/B}}^{t_d}\mathbf F(g_t x)\,\rd t\right\|
\leq C(t_d-t_{1/B})
\leq C\log(M_0/\rho).
\end{align}
Use $a\|\mathbf B_a\|\leq Ca\log(e/a)$, the endpoint bound $O(Bd)$
from \eqref{eq:f-one}, and $Bd=\rho/M_0$.
The terms containing $Y_b+D$, the cutoff difference, and
the backward integral are therefore bounded, respectively, by
\begin{align}
Bd\|W(x)\|a \leq C\rho,\quad 
Bd\,a\log(M_0/\rho)\leq C\rho\log(e/\rho),\quad 
Bd\,a\log(e/a)\leq C\rho.
\end{align}
These estimates use $a\leq1$, $Bd=\rho/M_0$, and
the uniform boundedness of $(1+\log M_0)/M_0$ for $M_0\geq1$.
The endpoint terms in \eqref{eq:f-one} and the errors
in \eqref{eq:circle-jointphase} are also bounded by
$C\rho\log(e/\rho)$.
Adding all these contributions gives
\eqref{eq:circle-K1}, with a constant independent of
the frequency, the type, the branch length, and the
inverse branch.
Applying this estimate to each of two branches and
using the triangle inequality gives the same modulus
for their difference, with at most twice the constant.
This proves the remaining assertions and completes
the proof of the lemma.
\end{proof}

\subsection{Phase separation and contraction of return operators}
\label{sec:f-past}
\label{sec:f-balls}
\label{sec:f-cone}
The following construction is the part of the specification
argument of \cite[Section 6]{KMNW26} which we need. It involves only
the geodesic return and $\mathbf F$. We give the proof since
one must compare the directions in a common frame as the number
of returns grows.

\begin{lemma}[Two families of gaps]\label{lem:f-gaps}
Assume the hypotheses on the speed in
Proposition \ref{prop:small-compact-types}. Fix the section of
Lemma \ref{lem:f-section}. For any prescribed $R>0$, for all
sufficiently large $J$ and on each $U_i$, there exist two finite
families of ordered pairs $(v_1,v_2)$ of distinct inverse branches
of length $J$. At an output $x$ associate to each pair the data
\begin{align}
x_*=x_{v_2},\quad w=w_{v_1}(x)-w_{v_2}(x),\quad
a={\|w\|},\quad D_v^-=\mathbf B_a(x_*).
\end{align}
For every $x$ and every unit vector $e\in\R^{n-1}$,
each family contains a pair whose gap direction satisfies $\|w/a-e\|\leq1/4$.
 All gaps satisfy $a_*\leq a\le1/2$ with $a_*>0$
independent of $x,J$ but allowed to depend on $R$. In the first
family $\|D_v^-\|\leq C_s$. In the second $\|D_v^-\|\geq R$ and
the matrices $D_v^-$ differ from one another by at most $C_f$
at a common output. The constants $C_s,C_f$ are independent of $R$.
\end{lemma}

\begin{proof}
In each $S_l$ take an interior ball. By compactness of the
unit sphere, choose finitely many unit vectors so that every
unit vector is within distance $1/32$ of one of them.
For each chosen vector, select two points in the ball a fixed
distance apart in that direction.
Prescribing $h$ past edges cuts out a strip which crosses every stable slice
of the rectangle, by the Markov property. Its diameter on that
slice is at most $C\kappa^h$ by the stable contraction in
Lemma \ref{lem:f-section}. In product coordinates the allowed
stable parameters depend only on the past. Choose regular points
close to our prescribed pairs and take their past strips of a
common large depth $h$. The lower difference $\rho_0$ of any
two points in the respective strips on a common slice satisfies
\begin{align}
 0<g\leq {\|\rho_0\|}\leq C,\quad
\left\|\frac{\rho_0}{\|\rho_0\|}-\hat e\right\|\leq1/8
\end{align}
for the prescribed direction $\hat e$. Indeed the strips can be
made arbitrarily narrow, and the estimate on $D_s H_l$ changes
a difference vector by at most $1/100$ of its length.
Fix these strips for the rest of the argument.

Choose a word from $R_l$ to $R_i$ and append it to each of the
chosen past pairs in $R_l$. Prepend any admissible past to each
word to reach length $J$. This is possible for every sufficiently
large $J$, since every vertex has a predecessor. Within a pair
the past strips are distinct. Only one pair will be used at any
given output, so different pairs may share a branch.

The common suffix and $x$ determine the upper coordinate at
its start by inverse iteration. Its time $L$ and rotation $k$
are consequently common to all pairs, by the fixed lift in
Lemma \ref{lem:f-section}. The initial differences become
$w=e^{-2L}k^{-1}\rho_0$, with $k^{-1}$ acting through its
orthogonal representation. 
The same orthogonal map rotates every selected direction.
It preserves distances on the unit sphere, so the approximation
of all unit directions is preserved.
Moreover, we have 
\begin{align}\label{eq:f-gap-time}
t_a=L-\tfrac12\log{\|\rho_0\|}=L+O(1).
\end{align}
In the frame at the start, the backward integral at the end,
conjugated by the common rotation, differs by $O(1)$ from the
forward integral over the suffix. Two initial points over the
same upper coordinate differ by a bounded lower displacement.
Their forward integrals differ by at most
$C\int_0^L e^{-2t}\,\rd t$. 
Changing the cutoff from $t_a$ to $L$ costs a bounded amount
by \eqref{eq:f-gap-time}. Hence, after expressing the matrices
in the common rotated frame, the backward integrals for any
two pairs in the family differ by at most a fixed constant.
Neither the length of the common word nor the prescribed
lower bound $R$ enters that constant.

We justify the norm comparison when the initial upper coordinates
also differ. Insert the product point with the upper coordinate
of the first realization and the stable coordinate of the second.
It follows the same word. The comparison with the first orbit is
along a strong stable slice, as above. For the second the initial
frames differ by an upper translation, a bounded time shift and a
rotation. Their total times differ by $O(1)$, since the one-step
time is Lipschitz on an edge and their upper distances $j$ steps
before the end are $O(\kappa^j)$ by \eqref{eq:f-distort}. In the
common lift the final points belong to the same small target disc.
Their relative group elements therefore range over a compact set,
including the two terminal rotations. Conjugating the initial
upper translation by the flight multiplies it by $e^{2L}$.
The bounded relative time and compactness at the end imply an
initial upper translation of size $O(e^{-2L})$. After one fixed
rotation and time shift the resulting error at time $t$ is
$O(e^{-2(L-t)})$. Integrating and allowing bounded end intervals
shows that the norms of the integrals for any two realizations
differ by $O(1)$, uniformly in the word.

For the first family, fix one word ending at each output
rectangle, long enough that every resulting gap is less than
$1/2$. Its finitely many flight times are bounded, which gives
a fixed bound $C_s$ for the backward matrices.

For the second family, Lemma \ref{lem:f-long} supplies a
forward integral of arbitrarily large norm. Choose its norm
larger than $R$ by the sum of the following fixed losses:
the two end intervals needed to start and end on the section,
the comparison between realizations of its word, the cutoff
change in \eqref{eq:f-gap-time}, and a connecting word to the
desired output rectangle. The connecting words have bounded
length because the transition graph is finite and irreducible.
At this fixed finite time, continuity permits perturbing the
orbit away from the section boundaries without losing the
required margin. Every realization of the resulting suffix
then has backward-integral norm at least $R$.
The preceding common-frame comparison gives the bound $C_f$
between matrices in this family independently of $R$.

there exist only finitely many suffixes after this choice.
If $L_{\max}$ is an upper bound for their flight times, then
\begin{align}
a=e^{-2L}\|\rho_0\|\geq e^{-2L_{\max}}g=:a_*>0.
\end{align}
Increasing the norm threshold first makes the second suffixes
long enough that their gaps are also less than $1/2$.
For any sufficiently large $J$, prepend admissible edges to
reach length $J$. Their endpoints remain in the fixed past
strips, so none of the gap bounds or matrix comparisons changes.
This proves all assertions of the lemma.
\end{proof}

We use these two families of inverse branches to construct, at
the chosen local scale, balls on which their phases are separated.
For each of the two choices in Section \ref{sec:f-scale} partition
the upper plaques into cylinders. Stop when a cylinder $Q$ first
satisfies
\begin{align}
 \operatorname{diam}Q\leq \varepsilon/\Lambda(y)\quad(y\in Q)
\end{align}
for a fixed small $\varepsilon>0$. For fixed frequencies the
scale is bounded and the diameters tend uniformly to zero, so the
stopping cells cover the plaques up to null boundaries. Their
number and maximum depth need not be uniform in the character. 
For $B$ large no whole plaque satisfies the stopping rule.
Let $Q^-$ be the parent of a stopping cylinder $Q$.
The lower child ratio and $\Lambda\geq B$ give
\begin{align}
\operatorname{diam}Q^-
\leq C\operatorname{diam}Q\leq C\varepsilon/B.
\end{align}
By Lemma \ref{lem:f-scale}, for $y,y'\in Q^-$,
\begin{align}
\|W(y)-W(y')\|\leq CB\operatorname{diam}Q^-
\leq C\varepsilon.
\end{align}
Thus the values of $\Lambda$ on $Q^-$ are comparable by a
fixed factor. Since $Q^-$ failed the rule, there is
$y_0\in Q^-$ with
$\operatorname{diam}Q^->\varepsilon/\Lambda(y_0)$.
Using the lower child ratio once more proves
\begin{align}\label{eq:f-cell}
c_0\varepsilon/\Lambda(y)\leq\operatorname{diam}Q
\leq\varepsilon/\Lambda(y),\quad y\in Q.
\end{align}
Choose an inscribed ball from Lemma \ref{lem:f-section}, with
center $x_Q$ and radius at least $c_1\varepsilon/\Lambda(x_Q)$.

\begin{lemma}[Separation of two phases]\label{lem:f-swing}
Suppose $\psi$ is not of contact type and the frequency and phase
are as in Section \ref{sec:f-scale}. For fixed sufficiently small
$\varepsilon>0$ there exist $\kappa_0,r_0>0$ and thresholds $J_0,B_*$
such that for every $J\geq J_0$, $B\geq B_*$ and every cell $Q$
there exist a branch pair of length $J$ and two balls
$\Omega_0,\Omega_1$ of radius $r_0/\Lambda(x_Q)$ in $Q$.
For $\zeta=\exp[-i(\Phi_{v_1}-\Phi_{v_2})]$ its center values
$\zeta_0,\zeta_1$ satisfy
\begin{align}
 |\zeta_0-\zeta_1|\ge\kappa_0,\quad
 |\zeta(y)-\zeta_l|\le\kappa_0^2/192\quad(y\in\Omega_l).
\end{align}
The balls are chosen independently of the vectors to be summed.
\end{lemma}

The proof below uses the two families from
Lemma \ref{lem:f-gaps} to obtain a uniform lower bound
for the phase increment.
For a related argument, see \cite[Lemma 4.1]{KMNW26}.

\begin{proof}
Fix $x=x_Q$ and abbreviate the matrix at this output by $W$.
Put $M_0=1+\|W\|$. In the relative upper
coordinate of \eqref{eq:f-pair} we can travel from zero a distance
$t=\varepsilon_1/(BM_0)$ in any unit direction $\hat u$ and stay
within the middle half of the inscribed ball. Here
$\varepsilon_1>0$ is a sufficiently small fixed multiple of
$\varepsilon$ by the inverse-coordinate bound. At the base
$x_*$ of a candidate pair,
\begin{align}
 \|Y_{(t)}(x_*)+D-W\|\leq C+C\log(M_0/\varepsilon_1).
\end{align}
This uses stable comparison and the difference of the two forward
cutoffs. For any family with fixed lower gap $a_*$, raise $B$ so
$t\log(e/t)\leq a_*$. Since $t=\varepsilon_1/\Lambda(x)$, the bound
\eqref{eq:f-high-charge} applies to the relative upper displacement
for every character. By \eqref{eq:circle-jointphase} we have
\begin{align}\label{eq:circle-swing}
 |\delta\Phi^{\,0}|\ge
Bt a\left(
   |\mathcal B_{W+D_v^-}(\hat u,\hat w)|
     -C\log(e M_0/\varepsilon_1)\right),
 \quad \hat w=w/a .
\end{align}
The constant $C$ here is independent of $a_*$. Only the lower
threshold on $B$ depends on $a_*$. We explain how to choose the
families before imposing this threshold.

For a nonzero matrix $M_*$, choose a unit vector $\hat u$
with $\|M_*^{\mathsf T}\hat u\|=\|M_*\|$, and a gap direction
$\hat w$ within $1/4$ of
$e=M_*^{\mathsf T}\hat u/\|M_*\|$.
The directional property of Lemma \ref{lem:f-gaps} supplies
such a pair. Since
\begin{align}
\mathcal B_{M_*}(\hat u,\hat w)
&=\|M_*\|\langle e,\hat w\rangle_{\rm Eucl}
\geq\|M_*\|(1-\|e-\hat w\|)
\geq\tfrac34\|M_*\|,
\end{align}
one of the two families gives a quantitative lower bound as follows.

If $\|W\|\geq R_0$, use $M_*=W$ and the first family. The
parenthesis in \eqref{eq:circle-swing} is bounded below by
\begin{align}
 \tfrac34\|W\|-C_s-C\log(eM_0/\varepsilon_1)\geq M_0/4
\end{align}
once $R_0$ is large enough. Fix that $R_0$. If $\|W\|<R_0$,
take a representative backward matrix $B_1$ of the second family
and put $M_*=W+B_1$. Changing to the selected direction in this
family costs at most $C_f$. Choose $R$ in Lemma \ref{lem:f-gaps}
so large that
\begin{align}
 \tfrac34(R-R_0)-C_f-C\log(e(1+R_0)/\varepsilon_1)
 \geq (1+R_0)/4 .
\end{align}
Again the parenthesis is at least $M_0/4$. This second case
includes near cancellation of $Y_b$ by the angular term. The
backward matrices were chosen for $\mathbf F$ alone.

Now fix $a_*$ and raise the height threshold as indicated above.
The quadrilateral increment has size at least $\varepsilon_1 a_*/4$.
By \eqref{eq:f-pair} the error for the actual pair of phases is
at most $CB\kappa^J t\leq C\kappa^J\varepsilon_1$. Choose $J_0$
so that this is at most $\varepsilon_1 a_*/8$ and both families
are available. Along the segment take a continuous real lift of
the actual phase difference. Stop the first time its absolute
increment reaches
$\theta=\min(1/2,\varepsilon_1 a_*/16)$. The starting and stopping
values on the circle have distance $\kappa_0=2\sin(\theta/2)$. 

Equation \eqref{eq:circle-K1}, applied to each branch,
and the comparability of $\Lambda$ on $Q$ bound the
variation of the real phase difference on a ball of
radius $r_0/\Lambda(x_Q)$ by $C\omega(Cr_0)$.
Choose $r_0>0$ sufficiently small that $Cr_0\leq1$ and
$C\omega(Cr_0)\leq\kappa_0^2/192$.
The inequality
$|e^{i\alpha}-e^{i\beta}|\leq|\alpha-\beta|$
then gives
\begin{align}
|\zeta(y)-\zeta_l|
\leq\kappa_0^2/192,
\quad y\in\Omega_l,\quad l\in\{0,1\}.
\end{align}
The two centers lie in the middle half of the inscribed
ball. Decreasing $r_0$ further, if necessary, ensures
that both $\Omega_0$ and $\Omega_1$ lie inside that ball
and hence inside $Q$.

Together with $|\zeta_0-\zeta_1|\geq\kappa_0$, this gives
both the required separation and the variation bounds.
The choices depend only on the underlying system,
the fixed section and coordinate charts, and $\varepsilon$.
They are independent of the frequency, the character,
and the vectors later evaluated on the balls.
This proves all assertions of the lemma.
\end{proof}

We now combine this phase separation with positive return weights
to prove a common contraction estimate.
Let $\nu_R$ be the probability on the two-sided base section obtained
by normalizing the flux of Liouville measure. It is also the transverse
probability of the changed flow, since contraction of the volume
$\psi\,dm_{SN}$ with $Z/\psi$ cancels the two factors. On the frame
section there is in addition probability Haar measure on $K$, by
\eqref{eq:f-fiber}. In the product coordinates $[y,s]$ let the base
density be $q_i(y,s)$. It is the restriction of a smooth positive
density. The projection $\nu=(p_s)_*\nu_R$ is $T$-invariant with
density $q_U(y)=\int_{S_i}q_i(y,s)\rd s$. It is bounded above and
below by positive constants and has bounded derivatives on each
plaque. In particular, any ball of radius a fixed fraction of the
cell diameter contained in that cell carries a fixed fraction of
its measure.

For an inverse branch of length $j$ put
\begin{align}
p_v(x)=\frac{q_U(vx)}{q_U(x)}|\det Dv(x)|,\quad
P_j f(x)=\sum_v p_v(x)f(vx).
\end{align}
The invariance of $\nu$ under $T^j$ gives
$\sum_vq_U(vx)|\det Dv(x)|=q_U(x)$ almost everywhere,
and hence $P_j\one=\one$. For an integrable $f$, change
variables $y=vx$ on each inverse branch to obtain
\begin{align}
 \int_U P_jf(x)\,\rd\nu(x)
 &=\sum_v\int_{\operatorname{Dom}v}
q_U(vx)|\det Dv(x)|f(vx)\,\rd x\notag\\
 &=\int_U q_U(y)f(y)\,\rd y
 =\int_U f\,\rd\nu.
\end{align}
The branch domains partition the source up to the null
boundaries of the Markov partition. 
The logarithm of a branch weight is
\begin{align}
\log p_v(x)=\log q_U(vx)-\log q_U(x)+\log|\det Dv(x)|.
\end{align}
The smooth positive density, inverse-branch contraction, and
\eqref{eq:f-distort} bound its Lipschitz constant independently
of the length. At a fixed length $j$ there exist only finitely
many branches; their weights extend positively to the compact
branch closures. Hence their common lower bound is positive,
although it may depend on $j$.
Write
\begin{align}\label{eq:frame-twisted-transfer}
 \mathcal L_z^j h(x)=\sum_v p_v(x)e^{-\sigma_0 r_j(vx)}
e^{-i\Phi_v(x)}V_v(x)h(vx).
\end{align}
Here $h$ takes values in the isotypic Hilbert space of $L^2(K)$,
or in $\C$ for a circle character. The norm of such a function
in $L^2(\nu)$ means
\begin{align}
\|h\|_{L^2(\nu)}^2=\int_U\|h(x)\|^2\,\rd\nu(x).
\end{align}
The right-hand side of \eqref{eq:frame-twisted-transfer} is
indeed the $j$th power of the one-step operator. For example,
if $v$ and $w$ are successive inverse branches, then the
Jacobian chain rule gives
\begin{align}
p_{v\circ w}(x)=p_w(x)p_v(wx).
\end{align}
The roof sums add and the inverse pullbacks by the fiber
maps compose in the same order. These three identities
give the power formula. We suppress the compact type in
the notation, but retain it fixed when $z$ varies.

We use the following dimension-independent form of the two-branch
argument for unitary extensions
\cite{DolgopyatExt,SW21,CS22}.
\begin{lemma}[Unitary variation and two-branch cancellation]
\label{lem:hilbert-cancellation}
Let $\mathcal H$ be a complex Hilbert space, 
with inner product linear in the second variable.

\textup{(i)} Let $V(y)$ be unitary and let $h(y)\in\mathcal H$.
For any two points $y,y'$,
\begin{align}\label{eq:unitary-cone-variation}
 \|V(y)h(y)-V(y')h(y')\|
 \leq \|h(y)-h(y')\|
       +\|V(y)-V(y')\|_{\rm op}\|h(y')\|.
\end{align}
Consequently, suppose $\Lambda\geq B>0$, $\rho=\Lambda d(y,y')\le1$
and $\|V(y)-V(y')\|_{\rm op}\leq L d(y,y')$. Then the second
term is at most $(L/B)\omega(\rho)\|h(y')\|$, where
$\omega(\rho)=\rho\log(e/\rho)$.

\textup{(ii)} Let $\Omega_0,\Omega_1$ be two sets and
let $\zeta_0,\zeta_1\in S^1$ satisfy $|\zeta_0-\zeta_1|\ge\kappa$
for some $0<\kappa\le2$. On their union let $v_1(y),v_2(y)$ be
unit vectors and let $\zeta(y)\in S^1$. Suppose there exist fixed unit
vectors $v_1^0,v_2^0$ and $0\le\varepsilon\le\kappa^2/96$ such that
\begin{align}
 \|v_i(y)-v_i^0\|\le\varepsilon\quad(i=1,2),\quad
 |\zeta(y)-\zeta_\ell|\le\varepsilon\quad(y\in\Omega_\ell).
\end{align}
For at least one $\ell\in\{0,1\}$, every $y\in\Omega_\ell$ and
every $a_1,a_2\ge0$ satisfy
\begin{align}\label{eq:hilbert-damping}
 \|a_1\zeta(y)v_1(y)+a_2v_2(y)\|
 \leq a_1+a_2-\frac{\kappa^2}{32}\min(a_1,a_2).
\end{align}
Neither conclusion depends on $\dim\mathcal H$.
\end{lemma}
\begin{proof}
For (i), the exact decomposition is
\begin{align}
V(y)h(y)-V(y')h(y')
 =V(y)(h(y)-h(y'))+(V(y)-V(y'))h(y').
\end{align}
Taking norms, applying the triangle inequality, and using
$\|V(y)v\|=\|v\|$ proves \eqref{eq:unitary-cone-variation}.
The last assertion follows from $d(y,y')=\rho/\Lambda$ and
$\rho\le\omega(\rho)$.

For (ii), Cauchy--Schwarz gives $|q|\le1$ for
$q=\langle v_2^0,v_1^0\rangle$. 
If $q\ne0$, at least one of $\zeta_0,\zeta_1$ has distance at least $\kappa/2$
from $\overline q/|q|$. Otherwise both distances would be less than $\kappa/2$, contradicting
$|\zeta_0-\zeta_1|\ge\kappa$ by the triangle inequality. Since
$\Re(\zeta\overline w)=1-|\zeta-w|^2/2$ for $\zeta,w\in S^1$,
for this index,
\begin{align}
 \Re(\zeta_\ell q)\leq |q|(1-\kappa^2/8)
                         \le1-\kappa^2/8.
\end{align}
If $q=0$, either index works. Varying the two unit vectors and the
phase one at a time changes the real inner product by at most
$3\varepsilon$, since all three factors have norm one. Thus
$\Re\langle\zeta(y)v_1(y),v_2(y)\rangle\le1-\kappa^2/16$
on the chosen set. For unit vectors $v,w$ with
$\Re\langle v,w\rangle\leq1-\delta$ and $a_1+a_2>0$,
\begin{align}
 (a_1+a_2)^2-\|a_1v+a_2w\|^2
 &=2a_1a_2(1-\Re\langle v,w\rangle)
 \geq2\delta a_1a_2,\notag\\
 (a_1+a_2)-\|a_1v+a_2w\|
 &\geq\frac{2\delta a_1a_2}
 {a_1+a_2+\|a_1v+a_2w\|}
 \geq\frac{\delta a_1a_2}{a_1+a_2}
 \geq\frac\delta2\min(a_1,a_2).
\end{align}
If $a_1=a_2=0$, the conclusion is immediate.
Taking $\delta=\kappa^2/16$ proves \eqref{eq:hilbert-damping}.
\end{proof}

Fix $E_0\geq1$. We use pairs consisting of a Hilbert-valued
function $h$ and a positive real function $H$ on $U$.
The function $H$ bounds the pointwise norm of $h$.
We say that $(h,H)$ belongs to the cone if $\|h\|\leq H$
and, on a common plaque, for $\rho=\Lambda(x)d(x,x')\le1$, we have 
\begin{align}\label{eq:f-cone}
 \|h(x)-h(x')\|\leq E_0 H(x)\omega(\rho),\quad
 |\log H(x)-\log H(x')|\leq E_0\omega(\rho).
\end{align}

\begin{proposition}[Decay on the section]\label{prop:f-decay}
Suppose $\psi$ is not of contact type. There exist
$E_0,B_*,c,d_0,\delta,C>0$ such that for $B=|b|\geq B_*$ and
$|\sigma_0|\leq d_0$ the following holds. Use either the first
choice in Section \ref{sec:f-scale} with $1+\|d\pi\|\leq cB$
or the second for any circle character $\mathsf m$. Then
\begin{align}\label{eq:frame-cone-decay}
 \|\mathcal L_z^j h\|_{L^2(\nu)}\leq C e^{-\delta j}
 \quad(j\ge0)
\end{align}
whenever $(h,1)$ belongs to the cone at the corresponding scale.
The constants are common to the two choices.
\end{proposition}
\begin{proof}
We keep the undamped weights positive and use the oscillation to
decrease one of them on a ball in each cell. The construction can
depend on the current pair $(h,H)$.

Put $a_v(x)=p_v(x)e^{-\sigma_0r_J(vx)}$ and
$H_0(x)=\sum_v a_v(x)H(vx)$ for a block length $J$.
Equations \eqref{eq:f-distort} and \eqref{eq:f-scale-pull} give
\begin{align}
 \Lambda(vx)d(vx,vx')\leq s_J\rho,\quad
s_J=C(1+J)\kappa^J .
\end{align}
For $0<s_J\leq1$ and $0<\rho\leq1$, we have 
\begin{align}
\omega(s_J\rho)
&=s_J\rho\bigl(1+\log(1/s_J)+\log(1/\rho)\bigr)\nonumber\\
&\leq s_J\rho\bigl(1+\log(1/s_J)\bigr)
                      \bigl(1+\log(1/\rho)\bigr)
=\omega(s_J)\omega(\rho).
\end{align}
The same bound holds at $\rho=0$ by continuity.
Also, writing $d(x,x')=\rho/\Lambda(x)$ and using
$\Lambda(x)\geq B\geq2$, we have
\begin{align}
d(x,x')\log\frac{e}{d(x,x')}
=\frac{\rho}{\Lambda(x)}\left(\log(e\Lambda(x))+\log\frac1\rho\right)
\leq\frac{\log(e\Lambda(x))}{\Lambda(x)}\omega(\rho).
\end{align}
Therefore, for $|\sigma_0|\le1$, by \eqref{eq:f-logroof}, we obtain 
\begin{align}
 |\log a_v(x)-\log a_v(x')|\leq C_a\omega(\rho)
\end{align}
with $C_a$ independent of $J$. 
Combining this with the contracted logarithmic bound for $H$
gives, with $a_0=C_a+E_0\omega(s_J)$, we have 
\begin{align}
e^{-a_0\omega(\rho)}a_v(x)H(vx)
\leq a_v(x')H(vx')
\leq e^{a_0\omega(\rho)}a_v(x)H(vx).
\end{align}
All terms are positive. Summing over $v$ and taking logarithms
therefore gives
\begin{align}
|\log H_0(x')-\log H_0(x)|\leq a_0\omega(\rho).
\end{align}

In the vector estimate first vary $h(vx)$, then the unitary
and scalar phase, and finally the weight. Equations
\eqref{eq:unitary-cone-variation}, \eqref{eq:lowframe-Lip} and
\eqref{eq:circle-K1} give, when $E_0\omega(s_J)\le1$,
\begin{align}\label{eq:f-vector-var}
 \|\mathcal L_z^J h(x)-\mathcal L_z^J h(x')\|
 \leq [E_0\omega(s_J)+C_2+C_J c]H_0(x)\omega(\rho).
\end{align}
Indeed $H(vx')\leq eH(vx)$ and
$|a_v(x')-a_v(x)|\leq C_a e^{C_a}a_v(x)\omega(\rho)$.
The term $C_Jc$ is absent for the circle phase. Choose $E_0$
large in terms of $C_a,C_2$, so that for large $J$ and then
small $c$ both coefficients are at most $E_0/3$.
Fix $\varepsilon$ in \eqref{eq:f-cell} and apply
Lemma \ref{lem:f-swing}. Its separation and radius constants
remain fixed as $J$ is increased.

For each $Q$, use the branch pair supplied by that lemma.
Suppose that for one branch $v$ and some $x_0\in Q$,
$\|h(vx_0)\|<H(vx_0)/2$.
Choose $\varepsilon$ sufficiently small that the scaled
distance between any two points of $Q$ is at most one.
Writing $a_J=E_0\omega(s_J)$, the contracted cone bounds give
\begin{align}
\|h(vx)\|&\leq(1/2+a_J)H(vx_0),\quad
H(vx)\geq e^{-a_J}H(vx_0).
\end{align}
Since $a_J\to0$ as $J\to\infty$, we can require
$(1/2+a_J)e^{a_J}\leq3/4$.
The triangle inequality then allows a loss of at least
$a_v(x)H(vx)/4$ on either comparison ball.

Otherwise both norms are at least half their majorants on $Q$.
For nonzero vectors $a,b$,
\begin{align}
 \left\|\frac a{\|a\|}-\frac b{\|b\|}\right\|
 \le\frac{2\|a-b\|}{\min(\|a\|,\|b\|)} .
\end{align}
Thus, the two normalized vectors after transport by $V_v$ vary
on $Q$ by at most $CE_0\omega(s_J)+C_Jc$. Choose $J$ so that
the first part is at most $\kappa_0^2/384$, retaining all previous
requirements. With that $J$ fixed, reduce $c$ so that the second
part satisfies the same bound. Lemma \ref{lem:hilbert-cancellation}
applies with reference vectors at $x_Q$. On one of the two balls
we lose at least $\kappa_0^2/64$ times the smaller weighted
majorant. The branch with smaller $a_vH\circ v$ at $x_Q$ has
weighted majorant at most a fixed multiple of this minimum
throughout the ball, by the logarithmic bounds above. Thus, in
either case one branch can be damped on one ball by a uniform
positive fraction.

On this branch over the selected ball take a cutoff which is one
on the concentric half ball, zero outside the ball and linear
in the radius in between. Write $\beta_v(x)$ for one minus $\eta$
times the cutoff, and set $\beta_v=1$ elsewhere. Use this rule
in every cell. For $0<\eta<1/2$ below the preceding loss,
\begin{align}
H_1(x)=\sum_v a_v(x)\beta_v(x)H(vx),\quad
 \|\mathcal L_z^J h(x)\|\leq H_1(x),\quad
H_1\ge(1-\eta)H_0 .
\end{align}
The slope of each cutoff is at most $2\Lambda(x_Q)/r_0$.
For $\rho\le1$ only the cutoffs containing one of the two points
can contribute. Use their zero extensions and compare their
center scales with $\Lambda(x)$ by Lemma \ref{lem:f-scale}
and \eqref{eq:f-cell}. This gives
$|\log\beta_v(x)-\log\beta_v(x')|\leq C_{r_0}\eta\omega(\rho)$, also across cells. 
For the logarithmic bound, apply the comparison of positive
summands again, now to $a_v\beta_vH\circ v$.
Its coefficient is at most
$C_a+E_0\omega(s_J)+C_{r_0}\eta$.
Choose $\eta$ sufficiently small that this is at most $E_0$.
For the vector bound, \eqref{eq:f-vector-var} and
$H_1\geq(1-\eta)H_0$ give
\begin{align}
\|\mathcal L_z^Jh(x)-\mathcal L_z^Jh(x')\|
&\leq\frac{E_0}{3(1-\eta)}H_1(x)\omega(\rho)
\leq E_0H_1(x)\omega(\rho),
\end{align}
where $\eta<1/2$ suffices for the last inequality.
Thus $(\mathcal L_z^Jh,H_1)$ belongs to the same cone.
This justifies iteration, with cutoffs chosen anew for each pair.

Let $S$ be the union of the inner half balls and
$p_*=\inf_{v,x}p_v(x)>0$ at the fixed length $J$. Put
$A_r=\|r\|_\infty$. Cauchy--Schwarz with weights $p_v$ gives
\begin{align}
H_1^2 \leq e^{2|\sigma_0|JA_r}\left(\sum_v p_v\beta_v^2\right)P_J(H^2)
 \leq e^{2|\sigma_0|JA_r}\big(1-p_*(2\eta-\eta^2)\one_S\big)P_J(H^2).
\end{align}
On each $Q$ the ratio of any two values of $P_J(H^2)$ is bounded
term by term by weight distortion and the contracted cone.
The smooth density and \eqref{eq:f-cell} give
$\nu(S\cap Q)\geq c_*\nu(Q)$. Let $C_{\mathrm{osc}}$ be a common bound for the ratio
of any two values of $P_J(H^2)$ on one cell. Then
\begin{align}
 \int_{S\cap Q}P_J(H^2)\,\rd\nu
 \geq\nu(S\cap Q)\inf_QP_J(H^2)\quad
 \geq\frac{c_*}{C_{\mathrm{osc}}}\nu(Q)\sup_QP_J(H^2)\quad 
\geq\frac{c_*}{C_{\mathrm{osc}}}\int_QP_J(H^2)\,\rd\nu.
\end{align}
Summing over the cells, whose boundaries are null, and using
$\int P_J(H^2)\,\rd\nu=\int H^2\,\rd\nu$ gives
$\int_S P_J(H^2)\,\rd\nu\geq c_{**}\int H^2\,\rd\nu$,
where $c_{**}=c_*/C_{\mathrm{osc}}>0$.
Choose $d_0>0$ last so that
\begin{align}\label{eq:frame-cone-contraction-factor}
\theta:=e^{2d_0JA_r}
\bigl(1-p_*(2\eta-\eta^2)c_{**}\bigr)<1.
\end{align}
Integration of the preceding pointwise estimate gives
\begin{align}
\|H_1\|_{L^2(\nu)}^2\leq\theta\|H\|_{L^2(\nu)}^2.
\end{align}
Starting with $(h,1)$, construct successive cone majorants
$H_k$ as above. Induction yields
\begin{align}
\|\mathcal L_z^{kJ}h\|_{L^2(\nu)}
\leq\|H_k\|_{L^2(\nu)}\leq\theta^{k/2}.
\end{align}
For $j=kJ+l$ with $0\leq l<J$, positivity of $P_l$ and
unitarity of the fiber factors give
\begin{align}
\|\mathcal L_z^l u(x)\|
\leq e^{d_0JA_r}P_l(\|u\|)(x),\quad 
\|P_l v\|_{L^2(\nu)}^2
\leq\int_U P_l(|v|^2)\,\rd\nu
=\|v\|_{L^2(\nu)}^2.
\end{align}
The second line follows from Jensen's inequality and invariance
of $\nu$. Consequently
\begin{align}
\|\mathcal L_z^j h\|_{L^2(\nu)}
\leq e^{d_0JA_r}\theta^{k/2}
\leq Ce^{-\delta j},\quad
\delta=-\frac{\log\theta}{2J}>0.
\end{align}
This proves \eqref{eq:frame-cone-decay} with the same
constants $C,\delta>0$ for all frequencies in the stated ranges.
These constants are independent of $\pi$ when
$1+\|d\pi\|\leq c|b|$, and independent of $\mathsf m$ in the circle case.
This completes the proof of the proposition.
\end{proof}

\subsection{From the return estimate to the physical flow}\label{sec:f-suspension}
\begin{proof}[Proof of Propositions \ref{prop:small-compact-types}
and \ref{prop:circle-shift}]
Fix a center $ib_0$ of large absolute height. On $|z-ib_0|<d$
write $z=\sigma_0+ib$ and $B=|b|$, with $d\le\min(1,d_0)$.
Keep the representation or character fixed. In the first proposition
use the constant $c/2$ at the center, where $c$ is supplied by
Proposition \ref{prop:f-decay}. Then $1+\|d\pi\|\leq cB$
throughout the disk. In the second proposition
\eqref{eq:f-high-charge} is uniform in the character at every
point of the disk. The cone can vary with the running frequency,
since we will continue the original return integrals.

In \eqref{eq:frame-twisted-transfer},
$\mathcal L_z^j h(y)$ is a sum of weighted values
$h(vy)$, where $T^j(vy)=y$.
To use this formula, we evaluate $F$ at the initial
point $x$ and $H$ at the point $\phi_t x$ reached
after time $t$.
We therefore first estimate the Laplace transform
$\mathcal K_\pi(z;F,H)$ of
$\int_M F(x)\overline{H(\phi_t x)}\,\rd\mu(x)$,
without subtracting $\mu(F)\overline{\mu(H)}$:
\begin{align}
 \mathcal K_\pi(z;F,H)
 =\int_0^\infty e^{-zt}\int_M F(x)\overline{H(\phi_t x)}
       \,d\mu(x)\,\rd t,\quad \Re z>0 .
\end{align}
Our correlation convention gives 
$\Corr_\mu(F,H;t)=\int_M F(\phi_t x)\overline{H(x)}\,\rd\mu(x)
-\mu(F)\overline{\mu(H)}$.
Conjugating the integral defining $\mathcal K_\pi$ and
interchanging $F,H$ therefore gives the exact relation 
\begin{align}\label{eq:frame-transform-slots}
 \mathcal R_\pi(z;F,H)=
  \overline{\mathcal K_\pi(\bar z;H,F)}-\mu(F)\overline{\mu(H)}/z .
\end{align}
Let $\bar r=\int r\circ p_s\,d\nu_R$. The straightened two-sided
suspension has measure $\bar r^{-1}d\nu_R(z_0)\,dk\,du$ for
$0\leq u<r(p_s z_0)$ and probability Haar measure $dk$. Indeed
the coordinate change \eqref{eq:f-roof} is a translation along
each orbit and its coboundary integrates to zero. More explicitly,
the integrals lost at the lower ends are recovered at the upper
ends by invariance of the return measure. Its realization on
frames is
\begin{align}
 \Psi(z_0,k,u)=\phi_{u-\chi(z_0)}(\sigma(z_0)k).
\end{align}
At the roof this agrees with evaluation at $(Pz_0,\mathscr C_y(k),0)$
by \eqref{eq:f-roof} and \eqref{eq:f-fiber}, where $y=p_s z_0$.
Define the two functions of $k$ by
\begin{align}
F_z(z_0)(k)=\int_0^{r(y)}e^{zu}F(\Psi(z_0,k,u))\,du,\quad 
H_z(z_0)(k)=\int_0^{r(y)}e^{-\bar z u}H(\Psi(z_0,k,u))\,du .
\end{align}
At each fixed $z_0,u$, the map in the fiber variable is a
composition of left and right translations on $K$, by
\eqref{eq:frame-noncentral-equivariance}.
It preserves the given isotypic space, so the integrals
$F_z(z_0)$ and $H_z(z_0)$ belong to that same space.
We use its $L^2(K)$ norm, with probability Haar measure.
The dependence of $F_z$ on $z$ is holomorphic, whereas that
of $H_z$ is conjugate-holomorphic. The latter will occur
in the conjugate-linear slot of the inner product.

In the stable coordinate $\chi$ is a smooth leaf integral.
At a fixed stable parameter $s$ its variation in $y$ is at most
$C d'\log(e/d')$ for a displacement $d'$, by integrating
\eqref{eq:f-modulus} along the lower segment to $H_i(y,s)$
and using the smooth dependence of the segment on $y$.
The same modulus holds for the endpoint $r$ on a common
transition. Indeed the one-step upper map is Lipschitz there
by the lower Lipschitz bound in Lemma \ref{lem:f-section},
and \eqref{eq:f-logroof} applies at its image. 
To compare $F_z$ at two upper coordinates, integrate first
over the common part of their roof intervals. On that part
the factor $e^{zu}$ is the same at both points, and the change
in $F\circ\Psi$ is bounded by the $C^1$ norm of $F$ times
the change in $\Psi$. The two remaining end intervals have
total length at most $Cd'\log(e/d')$.
It follows that $F_z$, at fixed $s$, has this modulus with
constant $C\|F\|_{C^1(M)}$, uniformly in $b$.
The physical times in $\Psi$ are bounded and the
weights have bounded absolute value. Along a stable slice
$H_z$ has identical roof endpoint and is Lipschitz with
constant $C\|H\|_{{C^1(M)}}$. To check uniformity, at fixed $k$ the two evaluation points
in $M$ are at distance at most $C d'\log(e/d')$ in the first
comparison. The mean value estimate uses the full derivative
of $F$ on $M$, and integration in probability Haar measure gives
the same bound in $L^2(K)$. In particular, derivatives of a local
frame acting on a character are already covered by this norm.
There is no further factor of $|\mathsf m|$.

For each fixed $y\in U_i$, integrate $F_z([y,s])$
over $s\in S_i$ with the normalized weight $q_i(y,s)/q_U(y)$.
Denote the resulting function of $y$ by $F_z^+$: 
\begin{align}\label{eq:frame-conditional-source}
F_z^+(y)=\int_{S_i}F_z([y,s])\frac{q_i(y,s)}{q_U(y)}\,\rd s,
\quad y\in U_i.
\end{align}
The density integrates to one by the definition of $q_U$.
The bounded first derivatives of these densities preserve the
upper modulus on each transition. After one transfer
$\mathcal L_z F_z^+$ is defined on entire output plaques.
For two outputs of distance $d'$ the paired inputs are within
$C_1d'$ by \eqref{eq:f-distort}. This costs a fixed multiple of
$d'\log(e/d')$ at small distances. Combine the weight distortion,
\eqref{eq:circle-K1} and the one-step form of \eqref{eq:lowframe-Lip}
when a unitary factor is present. For
$\Lambda d'\le1$ we have $d'\log(e/d')\le\omega(\Lambda d')$.
The supremum and the coefficient of $\omega(\Lambda d')$
for $\mathcal L_zF_z^+$ are therefore bounded by
$C\|F\|_{C^1(M)}$. Fix an integer $h>1+\dim M/2$.
The Sobolev embedding $H^h(M)\hookrightarrow C^1(M)$
bounds both quantities by $C_h\|F\|_{H^h(M)}$.
If $F\ne0$, division by a sufficiently large fixed multiple
of this norm makes
$(\mathcal L_zF_z^+/(C_h\|F\|_{H^h(M)}),1)$ a pair in
the cone of \eqref{eq:f-cone}.
For a circle character the entire
angular increment is accounted for in \eqref{eq:circle-K1}, so
\eqref{eq:lowframe-Lip} is used only for the first choice of
phase. The zero case is immediate. Hence, by Proposition \ref{prop:f-decay},
\begin{align}\label{eq:f-source}
 \|\mathcal L_z^l F_z^+\|_{L^2(\nu)}
 \leq C_h e^{-\delta(l-1)}\|F\|_{{H^h(M)}}\quad(l\ge1).
\end{align}

Let $\mathscr V_j(y)$ be inverse pullback by the full $j$-step
fiber map, including the character when $K$ is a circle. Thus
$e^{-zr_j(vx)}\mathscr V_j(vx)$ equals
$e^{-\sigma_0 r_j(vx)-i\Phi_v(x)}V_v(x)$ in either convention.
Decompose $\mathcal K_\pi$ by the number $j$ of returns. When
$j=0$ the two heights lie in a bounded triangle, giving an
entire term with a uniform bound on the strip. For $j\ge1$ the
elapsed time is $r_j(y)+u_{\rm final}-u_{\rm initial}$, and
both heights range over their full roof intervals. Thus 
\begin{align}\label{eq:f-exact-return}
I_j(z;F,H)=\frac1{\bar r}\int
e^{-zr_j(y)}
\big\langle H_z(P^jz_0),
\mathscr V_j(y)F_z(z_0)\big\rangle
\,d\nu_R(z_0).
\end{align}
Here the pairing is the $L^2(K)$ inner product.
To verify the formula, write the terminal fiber coordinate as
$k'=\mathscr C_{j,y}(k)$. Haar measure is unchanged by this
substitution. The initial observable becomes
$\mathscr V_j(y)F_z(z_0)$, and the time weight factors as
\begin{align}
e^{-z(r_j(y)+u_{\rm final}-u_{\rm initial})}
=e^{-zr_j(y)}e^{zu_{\rm initial}}e^{-zu_{\rm final}}.
\end{align}
These are precisely the three factors in
\eqref{eq:f-exact-return}; the conjugate-linear first slot
conjugates the weight $e^{-\bar z u}$ in $H_z$.
For fixed $j$ the time intervals are bounded, so differentiation
under the integrals shows that $I_j$ is entire.
For $\Re z>0$, absolute convergence of the decomposition
follows from boundedness of the smooth observables and
$\int_0^\infty e^{-t\Re z}\,\rd t<\infty$.

Put $k=\lfloor j/2\rfloor$. In the final observable replace
$P^jz_0$ by $P^k\iota(T^{j-k}y)$. At time $j-k$ the two points
lie on a single stable slice and have the same future. By
Lemma \ref{lem:f-section} their final distance is at most
$C\kappa^k$. The stable estimate above bounds the replacement
error by
\begin{align}
C_h e^{dj A_r}\kappa^k\|F\|_{{H^h(M)}}\|H\|_{{H^h(M)}},
 \quad A_r=\|r\|_\infty .
\end{align}
After this replacement, all factors except $F_z(z_0)$ depend
only on $y=p_s z_0$. Integration in the stable coordinate
therefore replaces $F_z$ by \eqref{eq:frame-conditional-source}.
Set $x=T^{j-k}y$. The roof and fiber identities give
\begin{align}
r_j(y)=r_{j-k}(y)+r_k(x),\quad 
\mathscr V_j(y)=\mathscr V_k(x)\mathscr V_{j-k}(y).
\end{align}
Changing variables along the inverse branches of $T^{j-k}$
introduces their probabilities $p_v(x)$. The sum of the
initial factors is then exactly
$\mathcal L_z^{j-k}F_z^+(x)$ by
\eqref{eq:frame-twisted-transfer}.
Thus the resulting term is
\begin{align}
\frac1{\bar r}\int_U e^{-zr_k(x)}
\left\langle
H_z(P^k\iota x),
\mathscr V_k(x)\mathcal L_z^{j-k}F_z^+(x)
\right\rangle\,d\nu(x).
\end{align}
with $\mathscr V_0=I$ and $r_0=0$ when $k=0$.
The fiber operator is unitary, $|r_k|\leq kA_r$, and
$\sup_{z_0}\|H_z(z_0)\|_{L^2(K)}\leq C_h\|H\|_{H^h(M)}$.
Cauchy--Schwarz in the probability measure $\nu$ and
\eqref{eq:f-source} therefore bound this term by
\begin{align}
C_h e^{dkA_r}\|H\|_{H^h(M)}
\|\mathcal L_z^{j-k}F_z^+\|_{L^2(\nu)}
\leq C_h e^{-\delta(j-k)+dkA_r}
\|F\|_{H^h(M)}\|H\|_{H^h(M)}.
\end{align}
The factor $e^\delta$ from the first step is absorbed into
the constant.

Take $dA_r<\min\{|\log\kappa|/4,\delta/2\}$.
Since $j/2-1\leq k\leq j/2$, the replacement error satisfies
\begin{align}
e^{djA_r}\kappa^k
&\leq\kappa^{-1}e^{-(|\log\kappa|/2-dA_r)j}
\leq\kappa^{-1}e^{-|\log\kappa|j/4},\\
e^{-\delta(j-k)+dkA_r}
&\leq e^{-(\delta-dA_r)j/2}
\leq e^{-\delta j/4}.
\end{align}
Combining the two bounds and putting
$\nu_0=\min\{|\log\kappa|,\delta\}/4>0$ gives
\begin{align}\label{eq:frame-return-decay}
 |I_j(z;F,H)|\leq C_h e^{-\nu_0 j}\|F\|_{{H^h(M)}}\|H\|_{{H^h(M)}}.
\end{align}
The representative $\iota$ was used only to estimate a single
term. At a roof crossing $P\iota y$ and $\iota Ty$ can differ
along a stable slice. No time derivative of the observable
evaluated on the chosen representatives enters the proof.

For each fixed $j$, \eqref{eq:f-exact-return} is an entire
function of $z$. The estimate \eqref{eq:frame-return-decay}
is uniform on the disk, so
\begin{align}
 \sum_{j\geq1}|I_j(z;F,H)|
 \leq C_h\|F\|_{{H^h(M)}}\|H\|_{{H^h(M)}}\sum_{j\geq1}e^{-\nu_0j}<\infty.
\end{align}
The series therefore converges locally uniformly to a
holomorphic function. On the part of the disk with
$\Re z>0$ it equals the original transform by the exact
decomposition according to the number of returns.
It is consequently its holomorphic continuation, with the
asserted polynomial bound. Apply this
construction to $(H,F)$ at the opposite height in
\eqref{eq:frame-transform-slots}. The mean term is harmless since
the disks avoid zero, and vanishes on every nontrivial type.
Both frequency ranges are invariant under the reflection. This
proves the two propositions.
\end{proof}

\subsection{Large compact representations and circle characters}
\label{sec:large-compact-type}
\label{sec:circle-high}

We next treat compact representations of large dimension and then
give a direct estimate for large circle characters.

\begin{proposition}[Compact representations of large dimension]\label{prop:high-dim}
Let $M=\Gamma\backslash G$ be a compact quotient of a connected real semisimple group with finite
center and no compact factors by an irreducible lattice. Let $d_t=\exp(tA)$ for a nonzero split $A$,
let $K$ be a compact subgroup centralizing $A$, and let the positive smooth speed $\tau$ be right
$K$-invariant. Given $E\in\operatorname{Lie}(K)$, put $X=A+E$. For every fixed $\epsilon>0$ there
are $d_\epsilon>0$, $b_*>0$, $C_\epsilon,k,r,q$ such that the following holds. At each $|b_0|\geq b_*$, put
$B_0=2+|b_0|$ and project onto the sum of the right $K$-isotypic spaces whose representation
dimensions satisfy $d_\pi\geq B_0^\epsilon$. On this sum the physical resolvent of $X/\tau$ extends
holomorphically to $|\Re z|<d_\epsilon$, $|\Im z-b_0|<1$, with $H^r\to H^{-q}$ norm at most $C_\epsilon
B_0^k$. The projection is fixed throughout the indicated rectangle. All Sobolev spaces in the
statement may be formed with the same $K$-invariant metric.
\end{proposition}
\begin{proof}
A failure of contraction on one isotypic space produces many
orthogonal vectors with the same obstruction. The finite-family
estimate \eqref{eq:rank-paths} of Lemma \ref{ess} bounds their
number. We exploit this observation before applying the
reconstruction identities \eqref{rec1}--\eqref{rec2}.

Choose $K$-conjugation-invariant smooth symmetric full-dimensional probability densities on each
horospherical group of $A$, supported in a sufficiently small identity neighborhood and positive
near the identity. A compact average of a small symmetric bump has these properties. Use the
corresponding signed averages for the split generator, with product $T_z=H_{u,z}H_{s,z}$. The short
cocycles are equivariant under conjugation by $K$ because $d_t$ commutes with $K$ and $\tau$ is
$K$-invariant. Thus, $T_z$ commutes with the right $K$ action. For $\eta\in\mathbb R$ set
$\Theta_t=\int_0^tR_{d_s}\tau\rd s$ and consider $E_{z,\eta}(t)=e^{i\eta t-z\Theta_t}R_{d_t}$ on the
whole Hilbert space. These auxiliary propagators are $K$-equivariant for every $\eta$. This is the
reason to separate the elliptic part before the dimension estimate.

The finite-family bound \eqref{eq:rank-paths} will be applied to vectors in one compact isotypic summand. 
Take $D=D_*+L\log B_0$ and set
\begin{align}
H_{z,\eta}=(T_zE_{z,\eta}(D))^2,\quad
P=(T_0R_{d_D})^2.
\end{align}
The unweighted averages and $R_{d_D}$ preserve nonnegative
functions, the constant function $1$, and integration against
$m$. Thus their composition $P$ is a Markov operator preserving
$m$. With $\Pi f=m(f)\one$, equation \eqref{unsigned} gives
\begin{align}
\|P-\Pi\|_{L^2(m)\to L^2(m)}
&=\|(T_0R_{d_D}T_0-\Pi)R_{d_D}\|_{L^2(m)\to L^2(m)}
\nonumber\\
&\leq C_{k_s,k_u}e^{-\gamma D},
\end{align}
where we used $\Pi R_{d_D}=\Pi$ and unitarity.
The integrals defining $H_{z,\eta}$ have the same endpoints
as those defining $P$. Their weights consist of four bounded
horospherical cocycles, two integrals over a time interval of
length $D$, and the scalar phase $e^{2i\eta D}$.
Their absolute values are therefore at most
\begin{align}
W_D=\exp\bigl(C_{k_s,k_u}|\Re z|(D+1)\bigr),
\end{align}
independently of $\eta$. Pushing the weighted path measure to
its two endpoints and applying the Radon--Nikodym theorem,
as in the application of Lemma \ref{ess} above, puts
$W_D^{-1}H_{z,\eta}$ under the hypotheses of that lemma
with underlying operator $P$.

Fix a type $\pi$ and let $\mathcal H_\pi=P_\pi L^2(m)$.
Since $H_{z,\eta}$ commutes with $K$, so do its adjoint,
its absolute value $|H_{z,\eta}|=(H_{z,\eta}^*H_{z,\eta})^{1/2}$,
and its spectral projections. If
$0<\lambda<\|H_{z,\eta}|_{\mathcal H_\pi}\|$, then
\begin{align}
\mathcal E_\lambda
=\mathbf1_{(\lambda,\infty)}(|H_{z,\eta}|)\mathcal H_\pi
\end{align}
is a nonzero closed $K$-invariant subspace.
Peter--Weyl decomposition makes it a Hilbert sum of copies
of $\pi$, so it contains $d_\pi$ orthonormal vectors
$f_1,\ldots,f_{d_\pi}$.
Write $H_{z,\eta}=U|H_{z,\eta}|$ for its polar decomposition.
The vectors $Uf_j$ are orthonormal because
$\mathcal E_\lambda$ is orthogonal to the kernel of
$|H_{z,\eta}|$. Moreover,
\begin{align}
\langle Uf_j,W_D^{-1}H_{z,\eta}f_j\rangle_m
&=W_D^{-1}\langle f_j,|H_{z,\eta}|f_j\rangle_m
>\lambda/W_D.
\end{align}
Applying \eqref{eq:rank-paths} to these two families gives
\begin{align}
\lambda/W_D
\leq d_\pi^{-1/2}+C_{k_s,k_u}e^{-\gamma D/4}.
\end{align}
Letting $\lambda$ increase to the block norm proves
\begin{align}\label{eq:frame-dimension-saving}
\|H_{z,\eta}|_{\mathcal H_\pi}\|_{L^2(m)\to L^2(m)}
\leq C_{k_s,k_u}e^{C_{k_s,k_u}|\Re z|(D+1)}
       (d_\pi^{-1/2}+e^{-\gamma D/4}).
\end{align}
The same estimate is immediate when that norm is zero.
Use $K$-invariant graph and ordinary Sobolev norms. To verify that
no estimate deteriorates with $\eta$, write $J_z^A$ for the
operator in \eqref{J} with split generator $A$. The corresponding
operator for $E_{z,\eta}$ is $J_{z,\eta}=e^{i\eta D}J_z^A$.
Thus, its norm on $V$ is unchanged. The phases cancel in
$E_{z,\eta}(-t)H_{s,z}E_{z,\eta}(t)$, and the integrand in
\eqref{eq:stable-defect-integral} acquires just $e^{i\eta t}$.
The same is true of the integrand defining $F_D(z)$. 
In particular, $F_D(z):L^2(m)\to V$ and the stable defect
$e_s(z):H^1(M)\to L^2(m)$ retain the bounds used in
\eqref{rec1}--\eqref{rec2}, uniformly in $\eta$.
All these families are holomorphic in $z$ for fixed $\eta$.
With $L_{z,\eta}=T_z(I-J_{z,\eta})^{-1}E_{z,\eta}(D)$ we have
\begin{align}
L_{z,\eta}-T_zE_{z,\eta}(D)
  = T_z(I-J_{z,\eta})^{-1}J_{z,\eta}E_{z,\eta}(D).
\end{align}
Put $A_{z,\eta}=T_zE_{z,\eta}(D)$.
The preceding identity and the estimates used for \eqref{approx}
bound $L_{z,\eta}-A_{z,\eta}$ uniformly in $\eta$.
No commutation is needed to compare their squares, since
\begin{align}
L_{z,\eta}^2-A_{z,\eta}^2
=L_{z,\eta}(L_{z,\eta}-A_{z,\eta})
 +(L_{z,\eta}-A_{z,\eta})A_{z,\eta}.
\end{align}
Thus, for fixed $k',c'>0$,
\begin{align}\label{eq:frame-auxiliary-square-error}
\|L_{z,\eta}^2-H_{z,\eta}\|_{L^2(m)\to L^2(m)}
\leq C_{q,k_s,k_u}B_0^{k'}e^{-c'D}.
\end{align}
Choose $L$ sufficiently large that $c'L>k'$, and choose
$D_*$ as in \eqref{approx}, increasing either if necessary.
These choices are independent of $b_0,\pi,\eta$.
Write $C_w=C_{k_s,k_u}$ for the coefficient in the exponent
of \eqref{eq:frame-dimension-saving}.
Choose $d_\epsilon>0$ smaller than the available strip width,
with $C_wd_\epsilon L<\epsilon/4$ and
$C_wd_\epsilon<\gamma/8$.
For $d_\pi\geq B_0^\epsilon$ and $|\Re z|<d_\epsilon$,
\begin{align}
e^{C_w|\Re z|(D+1)}d_\pi^{-1/2}
&\leq C_{k_s,k_u,D_*,d_\epsilon}
B_0^{-\epsilon/2+C_wd_\epsilon L}
\leq C_{k_s,k_u,D_*,d_\epsilon}B_0^{-\epsilon/4},\\
e^{C_w|\Re z|(D+1)-\gamma D/4}
&\leq C_{k_s,k_u,d_\epsilon}e^{-\gamma D/8},\\
B_0^{k'}e^{-c'D}&=e^{-c'D_*}B_0^{k'-c'L}\to0.
\end{align}
Equations \eqref{eq:frame-dimension-saving} and
\eqref{eq:frame-auxiliary-square-error} consequently give
$\|L_{z,\eta}^2|_{\mathcal H_\pi}\|\leq1/2$
at all sufficiently large heights, uniformly in $\eta$.
The same estimate holds on the orthogonal sum of the selected
types, since the operators commute with $K$.

On that fixed sum the series
\begin{align}
(I-L_{z,\eta}^2)^{-1}
=\sum_{a=0}^\infty L_{z,\eta}^{2a}
\end{align}
converges in operator norm and is holomorphic, with norm at
most two. Hence
\begin{align}
(I-L_{z,\eta})^{-1}
=(I+L_{z,\eta})(I-L_{z,\eta}^2)^{-1}
\end{align}
is holomorphic and has a polynomial bound in $B_0$.
Substitution in \eqref{rec1}, followed by \eqref{rec2},
gives the same type of bound from $H^1(M)$ to $V$ and then
to $H^{-q}(M)$. The construction agrees, for $\Re z>0$,
with the auxiliary integral
\begin{align}
f\mapsto\int_0^\infty E_{z,\eta}(t)(\tau f)\,\rd t,
\end{align}
by the same exact reconstruction identities.
Thus the constructed family is a continuation of this auxiliary integral.
Decompose each isotypic space further by the characters of the torus $\overline{\exp(\mathbb R E)}$.
These projections commute with the isotypic projections. On the torus mode with
$R_{\exp(tE)}=e^{i\eta t}$ the physical transform agrees for $\Re z>0$ with the auxiliary transform
of index $\eta$, since $\Theta_t$ is constant on $K$-orbits. The latter preserves that mode by
$K$-equivariance, throughout the strip by analytic continuation. Orthogonality for the fixed
$K$-invariant Sobolev norms and the uniform bound over $\eta,\pi$ 
therefore give the same estimate for the sum.
For each fixed input, finite sums of the orthogonal modes
converge in the input Sobolev norm.
The uniform operator bound implies that their images
converge locally uniformly in $z$ in the output Sobolev
norm, so the limit is holomorphic for each input.
The same bound and the vector-valued Cauchy formula
then imply holomorphy in operator norm.

For $\Re z>0$, the sum agrees with the resolvent
$R(z)=(z-X/\tau)^{-1}$.
It therefore defines the claimed continuation, and
the uniform operator bound passes to the limit.
The argument also applies when $E$ is noncentral in
$\Lie(K)$.
Thus the continuation and the asserted bound hold
in all the stated cases, completing the proof.
\end{proof}

\begin{corollary}[Real hyperbolic dimension at least four]\label{cor:real-large-dim-all}
Let $G$ be a connected group locally isomorphic to $\mathrm{SO}_0(n,1)$ with $n\ge4$, let
$M=\Gamma\backslash G$ for a cocompact lattice $\Gamma$, and let $X$ be any partially hyperbolic
homogeneous generator. Let $m$ be Haar probability. For every
$\tau\in C^\infty(M,(0,\infty))$, the full correlations of the flow
of $X/\tau$, with invariant probability $d\mu=\tau\,dm/m(\tau)$,
satisfy \eqref{mix} for some $C,\gamma>0$ and finite Sobolev order
$r$ depending on $G,\Gamma,X,\tau$.
\end{corollary}

\begin{proof}
By Corollary \ref{cor:lorentz-basic} it suffices to treat a speed invariant under the full connected
compact frame-rotation group $K$, with $X=A+E$ as above. After the finite-center reduction, pass to
a torsion-free finite-index lattice in the adjoint lattice and pull back to the finite covering
quotient if needed to use the manifold base of Proposition \ref{prop:small-compact-types}. The
correlation identity for lifted functions descends. The projection onto the unit tangent bundle has
connected rotation fiber, also on finite connected covers of the group, since the fibration
$\mathrm{SO}(n-1)\to\mathrm{SO}(n)\to S^{n-1}$ gives surjectivity on fundamental groups for $n\ge3$.
Thus, the speed is the lift of a smooth positive $\psi$ on the unit tangent bundle. If $\psi$ is of
contact type, \eqref{eq:frame-contact-lift} supplies a smooth
closed form $\omega_M$ on the full frame space with
$\tau=c+\omega_M(X)$ and $c>0$. Theorem \ref{thm:closedcase}
therefore gives \eqref{mix} for every pair of frame observables.

Now suppose $\psi$ is not of contact type. Write $B_0=2+|b_0|$ and
$a=1/2$. To use Proposition \ref{prop:high-dim} outside the range
$\|d\pi\|\leq (B_0/2)^a$, we need a lower bound on $d_\pi$.
We take $\|d\pi\|=\sup_{\|V\|=1}\|d\pi(V)\|$ for an invariant norm on
$\operatorname{Lie}(K)$. The compact connected group $K$ has semisimple algebra $\mathfrak{so}(n-1)$
since $n\ge4$. There is $c>0$, independent of the irreducible $\pi$, such that $d_\pi\ge
c(1+\|d\pi\|)$. To see this, lift to the simply connected compact cover and write the highest weight
$\lambda$ in coordinates $m_i=\langle\lambda,\alpha_i^\vee\rangle$ for its simple coroots. By the
Weyl dimension formula \cite[Theorem 5.84]{Knapp}, with $\varrho_K$ the half-sum
of positive compact roots,
\begin{align}
d_\pi=\prod_{\alpha>0}
       \frac{\langle\lambda+\varrho_K,\alpha^\vee\rangle}
            {\langle\varrho_K,\alpha^\vee\rangle}
       \geq 1+\max_i m_i.
\end{align}
Indeed every factor is at least one, and the factor for a simple
root $\alpha_i$ equals $1+m_i$. On the other hand $\|d\pi\|\le
C\|\lambda\|\leq C'\max_i m_i$ because each Lie algebra element is conjugate into a maximal torus and
every weight belongs to the convex hull of the Weyl orbit of $\lambda$. These bounds apply also to a
product of simple algebras, including $\mathfrak{so}(4)$.

On a disk of fixed small radius about $ib_0$, use the fixed
division $\|d\pi\|\leq(B_0/2)^a$ and its complement.
Since $a=1/2<1$, the first range satisfies
$1+\|d\pi\|\leq c|b_0|$ for all sufficiently large $|b_0|$,
so Proposition \ref{prop:small-compact-types} applies.
In the complementary range, the dimension estimate just proved gives
\begin{align}
d_\pi\geq c(1+\|d\pi\|)>c(B_0/2)^a
\geq B_0^{a/2}
\end{align}
once $B_0$ is large enough. Proposition \ref{prop:high-dim}
therefore applies with $\epsilon=a/2$, uniformly over all
torus modes of $E$ in those types.
Restrict to a disk contained in both continuation regions,
and take a common larger Sobolev order and polynomial exponent.
The two sets of types are independent of $z$ on this disk,
as required by Lemma \ref{lem:compact-gluing}.
That lemma combines their estimates into the bound for the full centered transform.

After centering, Proposition \ref{prop:localstrip}
supplies the required continuation at bounded imaginary frequencies.
Combining it with the continuation at large imaginary
frequencies gives a holomorphic continuation of the
centered resolvent to a neighborhood of a fixed closed
strip, with the stated polynomial operator bound.
Choose the Sobolev order sufficiently large to control
the finitely many generator derivatives required by
Proposition \ref{prop:strip-inversion}.
That proposition then yields the exponential correlation
estimate \eqref{mix}, completing the proof.
\end{proof}

We now consider circle fibers, for which every irreducible
representation is one-dimensional.
Proposition \ref{prop:circle-shift} treats all characters when the
speed is not of contact type. The following direct calculation
instead gives a norm gain for the horospherical averages on $L^2$
at large angular frequency, without a condition on the mixed
derivatives of the speed. It therefore also applies in the
contact case.

\begin{proposition}[Large circle characters]\label{prop:circle-outer}
Let $G$ be a connected, noncompact, simple real group of real rank one
and finite center. Let $M=\Gamma\backslash G$ for a cocompact lattice,
and write $m$ for Haar probability. Choose a nonzero split element $A$
and a maximal compact subgroup $K_{\max}$ compatible with $A$
(the Cartan involution sends $A$ to $-A$). Set
$K=Z_{K_{\max}}(A)^0$, choose $E\in\operatorname{Lie}(K)$, and set
$X=A+E$. Assume $G$ is locally isomorphic to $\mathrm{SO}_0(3,1)$ and $\tau$ is smooth, strictly
positive and right $K$-invariant. The group $K$ is a circle.
Fix $\delta>0$ and a primitive angular coordinate, and denote its
integer characters by $\mathsf m\in\mathbb Z$ (to distinguish them
from Haar probability $m$). there exist
$d,b_*,C_\delta>0$ and fixed orders $r,q,p\ge0$ such that, for each
$|b_0|\geq b_*$, the physical resolvent of $X/\tau$ on the sum of
circle characters with $|\mathsf m|\ge(2+|b_0|)^{1+\delta}$ extends
holomorphically from $\Re z>0$ to $|z-ib_0|<d$, with
$H^r\to H^{-q}$ norm at most $C_\delta(2+|b_0|)^p$.
The projection onto these characters is fixed on the whole disk,
and the constants are independent of the character. The probability
for physical correlations is $\mu=\tau m/m(\tau)$.
\end{proposition}
\begin{proof}
For a circle character a small rotation acts by a known scalar.
We turn the same rotation into a change of variables in the kernel
of $TT^*$. Comparing the two expressions gives decay as
$|\mathsf m|$ grows.

Work in local $\mathrm{SL}_2(\mathbb C)$ coordinates, valid also on the finite central covers. Take
smooth symmetric conjugation-invariant small probability densities on the full lower and upper
complex horospherical groups. Here it is convenient to write
the unstable group as lower triangular. Conjugate the coordinates
of Section \ref{sec:circle-shift} by the Weyl element and divide
$A,E,\tau$ by two, so the split flow is
$\operatorname{diag}(e^{t/2},e^{-t/2})$. This leaves the physical
flow unchanged and gives root weights $\pm1$. The sign of the
angular coordinate has no effect on the estimate for $|\mathsf m|$.
The signed phases agree with the physical ones because $K$-invariance gives
$\tau(x\exp(t(A+E)))=\tau(x\exp(tA))$, which identifies the
elapsed-time integrals in \eqref{eq:time-change}. On the imaginary axis, put
$T=H_{u,ib}H_{s,ib}$. The product $TT^*$ is a signed three-leg integral on the complex lower, upper
and lower horospheres. To see this, the cocycle identity
\eqref{core:eq:cocycle-identity} makes the signed translations a
unitary representation at $z=ib$. Symmetry of each density makes its
average self-adjoint. Thus, $TT^*=H_{u,ib}H_{s,ib}^{\,2}H_{u,ib}$,
and the two middle stable legs combine by convolution. In particular,
on writing these legs as $u_r,s_y,u_p$ for $r,y,p\in\mathbb C$, it has the form
\begin{align}
 (TT^*h)(x)=\int a(r,y,p)e^{ib\beta(x;r,y,p)}h(xu_rs_yu_p)\,d^2r\,d^2y\,d^2p .
\end{align}
Here $a$ is smooth with fixed small compact support and $\beta$ is the sum of the three signed leg
phases. Both horospherical averages are circle equivariant since their underlying densities are
invariant under conjugation and the split flow and its speed commute with circle translations.

We first record the regularity of the phase used in the change
of parameters. For a stable leg the integrand is
$R_{a_t}(R_{n_t}-I)\tau$, where
$n_t=a_{-t}na_t$ and $\|\log n_t\|\leq Ce^{-t}$ for $t\geq0$.
Its absolute value is at most $Ce^{-t}$.
A homogeneous base derivative transported through $R_{a_t}$
has size at most $Ce^t$, while the $C^1$ norm of
$(R_{n_t}-I)\tau$ is at most $Ce^{-t}$.
The difference at base points a distance $l$ apart is therefore
bounded both by $Cl$ and by $Ce^{-t}$.
Integration gives
\begin{align}\label{eq:frame-circle-phase-modulus}
\int_0^\infty C\min\{l,e^{-t}\}\,\rd t
\leq C\left(l\int_0^{\log(1/l)}\rd t
            +\int_{\log(1/l)}^\infty e^{-t}\,\rd t\right)
\leq Cl\log(e/l),\quad 0<l<1/2.
\end{align}
A derivative in the original leg parameter itself has the
integrable bound $Ce^{-t}$. Time reversal gives the same
estimates for an unstable leg. The preceding legs act by smooth
translations with uniformly bounded derivatives on a fixed
compact parameter set. Consequently the three-leg phase
$\beta(x;r,y,p)$ has modulus
$C_{k_s,k_u}l\log(e/l)$ in its parameters, uniformly in $x$,
on the fixed enlargement of the kernel supports used below.
Write $d_\theta=\operatorname{diag}(e^{i\theta},e^{-i\theta})$. In a small interval of $\theta$,
right multiplication of $u_rs_yu_p$ by $d_\theta$ corresponds for $y\ne0$ to changing its parameters
to
\begin{align}
y'=e^{-i\theta}y,\quad r'=r+(1-e^{i\theta})/y,\quad
p'=e^{2i\theta}p+(e^{2i\theta}-e^{i\theta})/y .
\end{align}
This follows from the two diagonal entries $1+yp,1+ry$ and the upper-right entry $y$. For $|y|\ge
C|\theta|$ the changes stay in a fixed coordinate enlargement on either of the original and shifted
supports, and the local equality lifts continuously along the angular path. 
Ordering the complex variables as $(y,r,p)$, the derivative
of this parameter change is triangular with diagonal
$e^{-i\theta},1,e^{2i\theta}$. The real Jacobian is the
squared modulus of its complex determinant, hence equals one.
Also $|y'|=|y|$, so the cutoff on $y$ is preserved.
Because the amplitude has bounded compact support in $r,p$
and the complex disk $|y|<C|\theta|$ has area
$O(|\theta|^2)$, integration of its absolute amplitude
bounds that discarded part in $L^2(m)\to L^2(m)$ norm by
$C_{k_s,k_u}|\theta|^2$. Unitarity gives the same bound after right rotation. 
On the retained part, changing variables in $TT^*R_{d_\theta}$ gives the same homogeneous endpoint as
in $TT^*$, with the coefficient evaluated at the inverse change of parameters. Its difference from
the original coefficient has sup norm in $x$ bounded by
\begin{align}
C_{k_s,k_u}(1+|b|)\frac{|\theta|}{|y|}
       \log\!\left(\frac{e C}{|\theta|}\right)
\end{align}
on the union of the supports, which has bounded $r,p$ sections. This uses the preceding modulus and
the smooth compactly supported $a$, extending it by zero. Take $C$ in the cutoff sufficiently large,
and shrink the original supports if needed. 
On a fixed complex disk, polar coordinates give
\begin{align}
\int_{|y|\leq R}\frac{\rd^2y}{|y|}
=\int_0^{2\pi}\int_0^R\rd r\,\rd\theta=2\pi R.
\end{align}
Thus the coefficient difference is integrable uniformly over
the retained parameters. For an integral of multiplication
operators followed by right translations, its $L^2(m)$
operator norm is at most the integral of the coefficient's
$L^\infty(m)$ norm. Applying this fact and adding the discarded
part proves
\begin{align}\label{eq:frame-circle-difference}
 \|TT^*(R_{d_\theta}-I)\|_{L^2(m)\to L^2(m)}
 \leq C_{k_s,k_u}(1+|b|)|\theta|\log(e/|\theta|).
\end{align}
In the fixed primitive circle coordinate there is a nonzero
constant $c_K$ such that the character $\mathsf m$ takes
$d_\theta$ to $e^{ic_K\mathsf m\theta}$ for small $\theta$.
For sufficiently large $|\mathsf m|$, choose
$\theta=\pi/(c_K\mathsf m)$, so that
$R_{d_\theta}=-I$ on that character space.
Since $T$ commutes with the circle, this space is invariant
under both $T$ and $T^*$. Restricting
\eqref{eq:frame-circle-difference} to it gives
\begin{align}
2\|TT^*|_{\mathsf m}\|_{L^2(m)\to L^2(m)}
&\leq C_{k_s,k_u}(1+|b|)|\theta|\log(e/|\theta|).
\end{align}
On this reducing subspace,
$\|TT^*|_{\mathsf m}\|=\|T|_{\mathsf m}\|^2$.
It follows that
\begin{align}\label{eq:frame-circle-saving}
\|T|_{\mathsf m}\|_{L^2(m)\to L^2(m)}^2
\leq C_{k_s,k_u}(1+|b|)
\frac{\log(2+|\mathsf m|)}{|\mathsf m|},\quad \mathsf m\ne0.
\end{align}
The finitely many remaining nonzero characters satisfy the
same estimate after increasing the constant, since $T$ is
an $L^2(m)$ contraction on the imaginary axis.
This bound is uniform even over unbounded circle weights. Put
$B=2+|b|$. Since $x\mapsto\log(2+x)/x$ is decreasing for $x>0$,
for $|\mathsf m|\geq B^{1+\delta}$ we obtain
\begin{align}
 \|T|_{\mathsf m}\|_{L^2(m)\to L^2(m)}^2
 \leq C_{\delta,k_s,k_u} B^{-\delta}\log B
 \leq C_{\delta,k_s,k_u} B^{-\delta/2}.
\end{align}
Thus, $\|T|_{\mathsf m}\|\leq C_{\delta,k_s,k_u} B^{-\delta/4}$.
With the mode fixed, the estimate holds on an interval of heights
about $b$ of length comparable to $|b|$, with constants changed
by fixed factors. No upper bound on $|\mathsf m|$ is needed.

The rotation-invariant averages, the full evolution, and the
reconstruction operators all commute with the circle.
Fix $b_0$ and the orthogonal projection onto the characters
$|\mathsf m|\geq B_0^{1+\delta}$, where $B_0=2+|b_0|$.
For $|b-b_0|\leq|b_0|/2$, the quantities $2+|b|$ and $B_0$
are comparable. Equation \eqref{eq:frame-circle-saving}
therefore bounds $T_{ib}$ on this fixed sum by
$C_{\delta,k_s,k_u}B_0^{-\delta/4}$.
The imaginary-axis evolution $E_{ib}(D)$ is unitary, so
\begin{align}
\|(T_{ib}E_{ib}(D))^2\|
\leq\|T_{ib}\|^2
\leq C_{\delta,k_s,k_u}B_0^{-\delta/2},
\end{align}
where all norms in this display are $L^2(m)\to L^2(m)$
norms on that fixed sum.

Take $D=D_*+L\log B_0$, held fixed as $z$ varies.
The weighted integral formulas bound the same return operator
off the imaginary axis by $C_{k_s,k_u}e^{C_{k_s,k_u}|\Re z|(D+1)}$.
The Gaussian three-lines argument following \eqref{physreturn}
therefore gives a strict contraction on a smaller strip of
width independent of $b_0$ and of the selected character.
Here the available interval $|b-b_0|\leq|b_0|/2$ contains
every fixed-radius disk about $ib_0$ for large $|b_0|$.
Equation \eqref{approx}, with $L$ enlarged if necessary,
then gives $\|L_z^2\|<1/2$ at large heights on the fixed sum.
The inverse is obtained from
\begin{align}
(I-L_z)^{-1}=(I+L_z)\sum_{j=0}^\infty L_z^{2j}.
\end{align}
This series is holomorphic in operator norm and has a
polynomial bound in $B_0$. Equations \eqref{rec1}--\eqref{rec2}
then give the asserted Sobolev bound for the resolvent.
They also identify it with the physical resolvent when
$\Re z>0$. All constants are uniform over the fixed sum
of characters, completing the proof.
\end{proof}

\begin{corollary}[The real hyperbolic three-dimensional base]\label{cor:circle-all}
Let $G$ be a connected group locally isomorphic to
$\mathrm{SO}_0(3,1)$, $\Gamma<G$ a cocompact lattice, and $m$ Haar
probability on $M=\Gamma\backslash G$. Let $X\in\Lie(G)$ have
nonzero hyperbolic Jordan component and
$\tau\in C^\infty(M,(0,\infty))$. The flow generated by $X/\tau$
satisfies \eqref{mix} for $d\mu=\tau\,dm/m(\tau)$, with some
$C,\gamma>0$ and finite Sobolev order depending on $G,\Gamma,X,\tau$.
\end{corollary}
\begin{proof}
By Corollary \ref{cor:lorentz-basic} and Lemma \ref{lem:speedconj}
it suffices to treat a $K$-invariant speed. As in
Proposition \ref{prop:fiber-tests}, pass to a torsion-free base
cover and lift the observables. Normalized correlations are
unchanged by this operation. If the projected speed
is of contact type, apply \eqref{eq:frame-contact-lift} and
Theorem \ref{thm:closedcase}.

Otherwise Proposition \ref{prop:circle-shift} supplies a common
high-frequency disk and bound for every character, including
zero. The full Sobolev norms are orthogonal across characters,
so Lemma \ref{lem:compact-gluing} gives the same estimate for
their sum.
Proposition \ref{prop:localstrip} gives the bounded-frequency
continuation after centering, and Proposition \ref{prop:strip-inversion} gives \eqref{mix}.
\end{proof}

\section{Multiple mixing and proofs of the main results}
\label{sec:multiple-mixing}

We pass from two-point exponential mixing to mixing of arbitrary
order, and then assemble the proofs of the main results.
We first control the center-stable and unstable foliations and
derive equidistribution on unstable plaques. Placing time zero
at the midpoint of the final observation gap then separates the
last observable from the preceding ones.

This is the midpoint argument of
\cite[Section 8]{Dolgopyat04}; see also
\cite[Theorem A.3]{DFL}.
We derive the plaque estimate from two-point mixing and keep track
of the constants so that the decay exponent is independent of the
number of observations and the multiplicative constant grows at
most linearly with that number. All observation times may be real.

\subsection{Unstable plaques and equidistribution}

Throughout this section, $E^s,E^c,E^u$ denote the homogeneous
invariant distributions. More precisely, for $V\in\g$ and $x\in M$,
write
\begin{align}\label{eq:mm-homogeneous-frame}
V_x=\left.\frac{\rd}{\rd r}\right|_{r=0}x\exp(rV).
\end{align}
The map $V\mapsto V_x$ identifies $\g$ with $T_xM$.
Under this identification, $E^s_x,E^c_x,E^u_x$ correspond
respectively to the real subspaces obtained by grouping the
generalized eigenspaces of $\ad X$ according to whether the
real parts of their eigenvalues are positive, zero, or negative.
In particular, $E^c$ includes all the generalized eigenspaces
with zero real part, not only the flow direction.
Put $E^{cs}=E^s\oplus E^c$.
We denote the strong stable and unstable foliations of $\phi_t$
by $W^s_\tau$ and $W^u_\tau$, and their tangent distributions
by $E^s_\tau$ and $E^u_\tau$.
All distances and tangent-vector norms are taken with respect to
a fixed smooth Riemannian metric on $M$.

\begin{lemma}[Center-stable growth and unstable plaques]
\label{lem:mm-cs-growth}
Let $G$ be a connected real semisimple Lie group,
$\Gamma<G$ a cocompact lattice, and
$g_t(x)=x\exp(tX)$ on $M=\Gamma\backslash G$.
Assume that $\ad X$ has eigenvalues with both positive and
negative real parts, and let
$\tau\in C^\infty(M,(0,\infty))$.
Let $\phi_t$ be the time change defined in \eqref{eq:time-change}.
Then $E^{cs}$ integrates to a smooth foliation $W^{cs}$ whose
leaves are preserved by $\phi_t$.
there exist constants $C,Q>0$ such that
\begin{align}\label{eq:mm-cs-growth}
\sup_{x\in M}\|D_x\phi_t|_{E^{cs}_x}\|
\leq C(1+t)^Q,\quad t\geq0.
\end{align}
The flow $\phi_t$ has strong stable and unstable foliations with
uniformly smooth local plaques, and
\begin{align}\label{eq:mm-changed-splitting}
TM=E^s_\tau\oplus E^c\oplus E^u_\tau,
\quad E^s_\tau\oplus E^c=E^{cs}.
\end{align}
For some $C,\lambda>0$,
\begin{align}\label{eq:mm-unstable-contraction}
\sup_{x\in M}\|D_x\phi_{-t}|_{E^u_{\tau,x}}\|
+\sup_{x\in M}\|D_x\phi_t|_{E^s_{\tau,x}}\|
\leq Ce^{-\lambda t},\quad t\geq0.
\end{align}
In particular, $W^u_\tau$ is uniformly transverse to $W^{cs}$,
and every sufficiently large positive time map of $\phi_t$ is
partially hyperbolic with center bundle $E^c$.
\end{lemma}

\begin{proof}
The sum of the generalized eigenspaces of $\ad X$ with
nonnegative real parts is a real Lie subalgebra: brackets of
generalized eigenvectors with eigenvalues $\lambda_1,\lambda_2$
belong to the generalized eigenspace for $\lambda_1+\lambda_2$.
Thus $E^{cs}$ is a smooth involutive distribution, and its local
integral manifolds are the local orbits of the corresponding
connected subgroup. This gives a smooth foliation even when that
subgroup is not closed.
Since $X_x\in E^c_x$ for every $x\in M$, the vector field
$Y=X/\tau$ is tangent to
$W^{cs}$, so $\phi_t$ preserves each leaf.

In the identification \eqref{eq:mm-homogeneous-frame},
$Dg_v$ acts by $\Ad(a_{-v})$. Indeed,
\begin{align}\label{eq:mm-homogeneous-differential}
D_xg_v(V_x)
=\left.\frac{\rd}{\rd r}\right|_{r=0}x\exp(rV)a_v
=\left.\frac{\rd}{\rd r}\right|_{r=0}
xa_v\exp\bigl(r\Ad(a_{-v})V\bigr)
=\bigl(\Ad(a_{-v})V\bigr)_{g_vx}.
\end{align}
The norms induced by this frame and the fixed Riemannian
metric are uniformly equivalent, since $M$ is compact.
The Jordan bounds therefore give an integer $Q_0\geq0$ such that
\begin{align}\label{eq:mm-original-cs}
\sup_{x\in M}\|D_xg_v|_{E^{cs}_x}\|
\leq C(1+v)^{Q_0},\quad v\geq0.
\end{align}
Indeed, the stable blocks contract exponentially, and the center
blocks have at most polynomial growth.
For $t\geq0$, put $\theta=\vartheta(x,t)$.
The clock equation and the bounds on $\tau$ imply
\begin{align}
\frac{t}{\tau_{\max}}\leq\theta\leq\frac{t}{\tau_{\min}}.
\end{align}
Recall that $\Theta_s(x)=\int_0^s\tau(g_ux)\,\rd u$ and
$\phi_t x=g_{\vartheta(x,t)}x$.
For fixed $t$, differentiate
$\Theta_{\vartheta(x,t)}(x)=t$ in the direction $v\in E^{cs}_x$.
The derivative of the integrand and the derivative of the
upper integration limit give, respectively,
\begin{align}
0
&=\int_0^{\vartheta(x,t)}
 d\tau_{g_ux}(D_xg_u v)\,\rd u
 +\tau(\phi_t x)\,d_x\vartheta(x,t)v,
\end{align}
and hence
\begin{align}\label{eq:mm-clock-derivative}
d_x\vartheta(x,t)v
=-\frac{1}{\tau(\phi_t x)}
\int_0^{\vartheta(x,t)}d\tau_{g_ux}(D_xg_u v)\,\rd u.
\end{align}
Using \eqref{eq:mm-original-cs}, we obtain
\begin{align}
|d_x\vartheta(x,t)v|
\leq C\|v\|\int_0^\theta(1+u)^{Q_0}\,\rd u
\leq C(1+t)^{Q_0+1}\|v\|.
\end{align}
Applying the chain rule to $\phi_t x=g_{\vartheta(x,t)}x$
and using $\partial_sg_sx=X_{g_sx}$ gives
\begin{align}\label{eq:mm-changed-differential}
D_x\phi_t v
&=D_xg_\theta v+X_{\phi_t x}\,d_x\vartheta(x,t)v,\\
\|D_x\phi_t v\|
&\leq C(1+\theta)^{Q_0}\|v\|
 +\sup_{y\in M}\|X_y\|\,|d_x\vartheta(x,t)v|
\leq C(1+t)^{Q_0+1}\|v\|.
\end{align}
This proves \eqref{eq:mm-cs-growth} with $Q=Q_0+1$.
For $v\in E^c_x$, both terms in
\eqref{eq:mm-changed-differential} belong to $E^c_{\phi_t x}$.
For $t<0$, the clock satisfies
$|t|/\tau_{\max}\leq|\vartheta(x,t)|\leq|t|/\tau_{\min}$.
The Jordan bounds on $E^c$ hold for both signs of the
homogeneous time, so the integral in
\eqref{eq:mm-clock-derivative}, taken with its usual orientation,
has absolute value at most $C(1+|t|)^{Q_0+1}\|v\|$.
Applying the chain rule again gives the center estimate for
negative time. Applying the inclusion
$D_x\phi_t(E^c_x)\subseteq E^c_{\phi_t x}$ also to $\phi_{-t}$
shows that it is an equality. Thus
\begin{align}\label{eq:mm-center-growth}
D_x\phi_t(E^c_x)=E^c_{\phi_t x},\quad
\sup_{x\in M}\|D_x\phi_t|_{E^c_x}\|
\leq C(1+|t|)^Q,\quad t\in\R.
\end{align}

For $n\in N^u$ near the identity, define
\begin{align}\label{eq:mm-unstable-chart}
\Psi_x^u(n)=\phi_{b_n^u(x)}(xn),
\end{align}
where $b_n^u$ is the canonical cocycle in
\eqref{core:eq:stable unstable-cocycle}.
By Lemma \ref{core:lem:cocycle-regularity}, these maps are smooth
in $n$, with bounds for every fixed number of derivatives that
are uniform in $x$.
The local map $(n,v)\mapsto\phi_v(xn)$ is a smooth embedding
for sufficiently small $n$ and $v$, uniformly in $x$, because
the flow direction is transverse to $E^u$.
In these coordinates $\Psi_x^u$ is the graph
$v=b_n^u(x)$, and hence is an embedded disk.
At $n=e$ its differential is
\begin{align}\label{eq:mm-unstable-tangent}
D_e\Psi_x^u(V)
=V_x+Y_x\left.\frac{\rd}{\rd v}
 b_{\exp(vV)}^u(x)\right|_{v=0},\quad V\in\nuu.
\end{align}
Since $Y_x\in E^c_x$, this tangent space is a graph over
$E^u_x$ in the flow direction.
Its graph map is uniformly bounded, so these disks are
uniformly transverse to $E^{cs}$.

To check invariance and contraction, fix $t\in\R$ and set
\begin{align}
s=\vartheta(x,t),\quad n_s=a_{-s}na_s.
\end{align}
Equation \eqref{eq:hol-cov} gives
\begin{align}
b_{n_s}^u(xa_s)+\Theta_s(xn)=b_n^u(x)+\Theta_s(x).
\end{align}
Since $(xa_s)n_s=xna_s$ and $\Theta_s(x)=t$, it follows that
\begin{align}\label{eq:mm-unstable-covariance}
\Psi_{\phi_t x}^u(n_s)
=\phi_{b_{n_s}^u(xa_s)}(xna_s)
=\phi_{b_{n_s}^u(xa_s)+\Theta_s(xn)}(xn)
=\phi_{t+b_n^u(x)}(xn)
=\phi_t\bigl(\Psi_x^u(n)\bigr).
\end{align}
The identity holds whenever the displayed local coordinates are
used; the cocycle formula also defines the same maps for larger
parameters when needed.
For $t\leq0$, the unstable parameter contracts:
\begin{align}
\|\Ad(a_{-s})|_{\nuu}\|
\leq Ce^{-\chi|s|}
\leq Ce^{-\chi|t|/\tau_{\max}}
\end{align}
for a fixed $\chi>0$.
For the moment, denote the tangent image
$D_e\Psi_x^u(\nuu)$ by $E^u_{\tau,x}$.
The graph description \eqref{eq:mm-unstable-tangent} gives
\begin{align}
C^{-1}\|V\|\leq\|D_e\Psi_x^u(V)\|\leq C\|V\|,
\quad V\in\nuu.
\end{align}
Differentiating \eqref{eq:mm-unstable-covariance} at $n=e$
therefore gives
\begin{align}\label{eq:mm-unstable-tangent-covariance}
D_x\phi_t\bigl(D_e\Psi_x^u(V)\bigr)
&=D_e\Psi_{\phi_t x}^u\bigl(\Ad(a_{-s})V\bigr),\\
\bigl\|D_x\phi_t\bigl(D_e\Psi_x^u(V)\bigr)\bigr\|
&\leq Ce^{-\chi|t|/\tau_{\max}}\|V\|
\leq Ce^{-\chi|t|/\tau_{\max}}\|D_e\Psi_x^u(V)\|, \quad t\leq0.
\end{align}
The first identity holds for all $t$ and proves invariance
of these tangent spaces; the inequalities prove their
exponential backward contraction.
The cocycle identity \eqref{core:eq:cocycle-identity} also gives
\begin{align}
\Psi_x^u(n_0n_1)
=\phi_{b_{n_0}^u(x)}\bigl(\Psi_{xn_0}^u(n_1)\bigr).
\end{align}
To express this disk using a point on it as the base point, put
$y=\Psi_x^u(n_0)$, $t_0=b_{n_0}^u(x)$, and
$s_0=\vartheta(xn_0,t_0)$.
Then $y=\phi_{t_0}(xn_0)$, so
\eqref{eq:mm-unstable-covariance}, applied with base point
$xn_0$, gives
\begin{align}\label{eq:mm-unstable-rebase}
\Psi_x^u(n_0n_1)
&=\phi_{t_0}\bigl(\Psi_{xn_0}^u(n_1)\bigr)
=\Psi_y^u(a_{-s_0}n_1a_{s_0}).
\end{align}
Conjugation by $a_{s_0}$ is a smooth invertible change of
coordinates on $N^u$. Thus the disk through $x$, near $y$,
agrees with the disk constructed with base point $y$.
In particular, intersecting disks agree locally.
Their dependence on the base point, including their leafwise
derivatives, is continuous by
Lemma \ref{core:lem:cocycle-regularity}.
Together with their local transversality, this gives an
invariant foliation with uniformly smooth plaques.

For $n\in N^s$, define instead
$\Psi_x^s(n)=\phi_{b_n^s(x)}(xn)$.
The stable cocycle satisfies the same cocycle and covariance
identities. Thus the tangent formula
\eqref{eq:mm-unstable-tangent}, the covariance identity
\eqref{eq:mm-unstable-covariance}, and the change of base point
in \eqref{eq:mm-unstable-rebase} hold with $u$ replaced by $s$.
For $t\geq0$, $s=\vartheta(x,t)\geq t/\tau_{\max}$ and
$\|\Ad(a_{-s})|_{\ns}\|\leq Ce^{-\chi s}$.
Consequently, the stable tangent spaces contract at rate
$Ce^{-\chi t/\tau_{\max}}$ in forward time.
Both tangent distributions are graphs over the corresponding
homogeneous distributions in the flow direction, proving
\eqref{eq:mm-changed-splitting} and
\eqref{eq:mm-unstable-contraction}.
This is the canonical description of time-changed strong leaves;
see also \cite{Dong}.

Finally, \eqref{eq:mm-center-growth} bounds both the center
map and its inverse polynomially, whereas
\eqref{eq:mm-unstable-contraction} gives exponential stable
contraction and unstable expansion.
More explicitly, after increasing $C$, every unit vector in
$E^c_x$ satisfies
\begin{align}
C^{-1}(1+T)^{-Q}\leq\|D_x\phi_T v\|\leq C(1+T)^Q,
\quad T\geq0.
\end{align}
The lower bound follows by applying
\eqref{eq:mm-center-growth} to the inverse map $\phi_{-T}$.
Likewise, backward contraction on $E^u_\tau$ gives a lower
bound $C^{-1}e^{\lambda T}$ for forward expansion there.
Choose $T$ sufficiently large that
\begin{align}
Ce^{-\lambda T}<C^{-1}(1+T)^{-Q},\quad
C(1+T)^Q<C^{-1}e^{\lambda T},\quad
Ce^{-\lambda T}<1.
\end{align}
These inequalities compare stable contraction, center growth,
and unstable expansion and prove partial hyperbolicity.
The constructed foliations are the strong stable and unstable
foliations of $\phi_t$.
\end{proof}

If $p,z$ are joined by a piecewise smooth path
$\gamma:[0,1]\to W^{cs}(p)$ of length at most $\varepsilon$,
then \eqref{eq:mm-cs-growth} gives
\begin{align}
\operatorname{length}(\phi_t\circ\gamma)
=\int_0^1\|D_{\gamma(s)}\phi_t\,\gamma'(s)\|\,\rd s
\leq C(1+t)^Q\operatorname{length}(\gamma)
\leq C(1+t)^Q\varepsilon.
\end{align}
The distance between the endpoints is no larger than this
length, so
\begin{align}\label{eq:mm-cs-shadow}
d(\phi_t p,\phi_t z)
\leq C(1+t)^Q\varepsilon,\quad t\geq0.
\end{align}
The estimate controls the length of the image path and does not
require that the image remain in the original coordinate chart.
Likewise, write $d_u(p,p')$ for the infimum of the lengths of
piecewise smooth paths joining $p$ and $p'$ within a strong
unstable leaf. Apply \eqref{eq:mm-unstable-contraction} to
each such path and then take the infimum. This gives
\begin{align}\label{eq:mm-unstable-distance}
d(\phi_{-t}p,\phi_{-t}p')
\leq Ce^{-\lambda t}d_u(p,p'),\quad t\geq0,
\end{align}
for points $p,p'$ in that leaf.

We now use these geometric estimates to derive equidistribution
on unstable plaques from two-point exponential mixing. 
We first replace a measure on an unstable plaque by a smooth
measure supported in a thin center-stable neighborhood.
Equation \eqref{eq:mm-cs-shadow} controls the effect of this
replacement after applying the flow.

Fix a sufficiently small plaque size, with uniform smooth
coordinate bounds as in Lemma \ref{lem:mm-cs-growth}.
A domain $D$ will mean a relatively open subset of one such
unstable plaque, whose closure lies a fixed positive distance
inside a larger plaque chart $\widehat D$.
We assume a fixed positive lower bound for its leaf volume and
fixed constants $b,C_b,\varepsilon_0>0$ such that
\begin{align}\label{eq:mm-boundary-layer}
\operatorname{vol}_u
\{p\in\widehat D:d_u(p,\partial D)<\varepsilon\}
\leq C_b\varepsilon^b,
\quad 0<\varepsilon<\varepsilon_0.
\end{align}
Here the boundary and distance are taken within the unstable
leaf, and $\operatorname{vol}_u$ is its induced Riemannian volume. 
For all domains $D$ considered below, the plaque charts
and their inverses have derivative bounds, at each fixed
order, independent of $D$.
The plaque sizes and these coordinate bounds are fixed
once for each underlying system.
There is a common positive lower bound for
$\operatorname{vol}_u(D)$ and for the leafwise distance
from $\overline D$ to the boundary of the larger plaque
chart $\widehat D$.
Moreover, \eqref{eq:mm-boundary-layer} holds for every
such $D$ with the same constants $b,C_b,\varepsilon_0$.
The domains used below are images of fixed coordinate balls;
for these domains \eqref{eq:mm-boundary-layer} holds with $b=1$.
The $C^\alpha(D)$ norm uses $d_u$, with the Lipschitz
interpretation when $\alpha=1$. 

\begin{lemma}[Uniform smooth thickening]\label{lem:mm-thickening}
Under the assumptions of Lemma \ref{lem:mm-cs-growth}, let
$\mu$ be as in \eqref{eq:measure}.
Fix an integer $r\geq1$, $0<\alpha\leq1$, and a family of
domains satisfying the uniform bounds just specified. 
For each domain $D$ and each nonnegative
$\rho\in C^\alpha(D,\R)$ with
$\int_D\rho\,\rd\operatorname{vol}_u=1$, there exist
$H_\varepsilon\in C^\infty(M,[0,\infty))$ such that
\begin{align}
\|H_\varepsilon\|_{C^r(M)}
&\leq C_r\varepsilon^{-N}\|\rho\|_{C^\alpha(D)},
\label{eq:mm-thick-norm}\\
|\mu(H_\varepsilon)-1|
&\leq C_{\alpha,b,C_b}\varepsilon^\eta\|\rho\|_{C^\alpha(D)},
\label{eq:mm-thick-mass}
\end{align}
where $\eta=\min\{\alpha,b\}$ and one may take
$N=\dim E^{cs}+2r$. 
For $f\in C^1(M,\mathbb C)$ and $t\geq0$,
\begin{align}
&\left|\int_D f(\phi_t p)\rho(p)\,\rd\operatorname{vol}_u(p)
-\mu\bigl(H_\varepsilon(f\circ\phi_t)\bigr)\right|\notag\\
\leq{}& C_{\alpha,b,C_b}\bigl(\varepsilon^\eta+\varepsilon(1+t)^Q\bigr)
\|\rho\|_{C^\alpha(D)}\|f\|_{C^1(M)}.
\label{eq:mm-thick-error}
\end{align}
These estimates hold for $0<\varepsilon<\varepsilon_0$,
after decreasing the fixed $\varepsilon_0$ if necessary.
The constants are independent of $D,\rho,\varepsilon,f,t$.
\end{lemma}

\begin{proof}
We work in a fixed larger plaque chart containing $\overline D$.
Its coordinate and leaf distances are uniformly equivalent.
Extend $\rho$ to a nonnegative H\"older function on that chart
with norm at most $C_\alpha\|\rho\|_{C^\alpha(D)}$.
More explicitly, if $L=[\rho]_{C^\alpha(D)}$, set
\begin{align}
\widetilde\rho(q)
:=\min\left\{\|\rho\|_{C^0(D)},
\inf_{p\in D}\bigl(\rho(p)+L d_u(p,q)^\alpha\bigr)\right\}.
\end{align}
For $q\in D$, the H\"older inequality and the choice $p=q$
show that $\widetilde\rho(q)=\rho(q)$.
The inequality
$$
|d_u(p,q)^\alpha-d_u(p,q')^\alpha|\leq d_u(q,q')^\alpha
$$
shows that this extension has H\"older constant at most $L$.
It also takes values in $[0,\|\rho\|_{C^0(D)}]$.
Smooth the extension with a nonnegative mollifier at scale
comparable to $\varepsilon$ in plaque coordinates.
To cut off near the boundary, let $D'$ be the coordinate
image of $D$ and put
$$
D'_{2\varepsilon}:=\{y\in D':
\operatorname{dist}(y,(D')^c)>2\varepsilon\},
$$
where we use the Euclidean distance. 
Convolve $\mathbf1_{D'_{2\varepsilon}}$ with a nonnegative
mollifier of integral one supported in the ball of radius $\varepsilon/2$.
The resulting cutoff takes values in $[0,1]$, is supported
inside $D'$, and equals one when the distance to the boundary
exceeds $3\varepsilon$.
Its derivatives of order $j$ are bounded by
$C_j\varepsilon^{-j}$.
Transport this cutoff to $D$ and multiply it by the smoothed
extension. Uniform comparison of coordinate and leaf distances
shows that the cutoff differs from one only in a
$C\varepsilon$ boundary layer.
We decrease $\varepsilon_0$ so that all convolutions take place
inside the fixed larger plaque chart and
\eqref{eq:mm-boundary-layer} applies at this scale.
The resulting function $\rho_\varepsilon\in C_c^\infty(D)$
is nonnegative.
Away from the boundary layer, its difference from $\rho$
is bounded by $C_\alpha\varepsilon^\alpha\|\rho\|_{C^\alpha(D)}$.
On the boundary layer both functions are bounded by
$C\|\rho\|_{C^\alpha(D)}$, and
\eqref{eq:mm-boundary-layer} bounds its volume by
$C_{b,C_b}\varepsilon^b$.
Consequently,
\begin{align}\label{eq:mm-plaque-mollify}
\|\rho_\varepsilon-\rho\|_{L^1(D,\operatorname{vol}_u)}
&\leq C_{\alpha,b,C_b}\varepsilon^\eta\|\rho\|_{C^\alpha(D)},\\
\|\rho_\varepsilon\|_{C^r(D)}
&\leq C_r\varepsilon^{-r}\|\rho\|_{C^\alpha(D)},\quad 
\|\rho_\varepsilon\|_{L^1(D,\operatorname{vol}_u)}
\leq C\|\rho\|_{C^\alpha(D)}.
\end{align}
We do not normalize $\rho_\varepsilon$; the first estimate
controls the change in its total mass.

Let $d_{cs}=\dim E^{cs}$ and fix a basis
$Z_1,\ldots,Z_{d_{cs}}$ of the center-stable Lie algebra.
On the larger plaque chart define
\begin{align}
\Phi_D(p,z)
=p\exp\left(\sum_{j=1}^{d_{cs}}z_jZ_j\right),
\quad z\in B_{\R^{d_{cs}}}(0,\varepsilon_0).
\end{align}
At $(p,0)$, the differential is
\begin{align}
D_{(p,0)}\Phi_D(v,w)
=v+\sum_{j=1}^{d_{cs}}w_j(Z_j)_p,
\quad v\in E^u_{\tau,p},\quad w\in\R^{d_{cs}}.
\end{align}
The two summands belong to the complementary spaces
$E^u_{\tau,p}$ and $E^{cs}_p$.
Uniform transversality therefore gives a uniform bound for
the inverse of this differential.
The inverse function theorem, together with the uniform
smooth bounds for the plaque parametrizations, allows us
to fix the plaque size and $\varepsilon_0$ so that $\Phi_D$
is a diffeomorphism onto its image.
Its derivatives and inverse derivatives of each fixed order
are uniformly bounded in these coordinates.
This construction uses only derivatives along the individual
unstable plaque and the smooth center-stable distribution.
It does not require transverse differentiability of
$W^u_\tau$.

Write the coordinate density of $\mu$ as
\begin{align}
\Phi_D^*(\rd\mu)
=J_D(p,z)\,\rd\operatorname{vol}_u(p)\,\rd z.
\end{align}
The functions $J_D$ are uniformly bounded away from zero,
and $J_D$ and $J_D^{-1}$ have uniform derivative bounds
of every fixed order.
Choose a nonnegative
$\kappa\in C_c^\infty(B_{\R^{d_{cs}}}(0,1),\R)$
with integral one, and put
\begin{align}
\kappa_\varepsilon(z)
=\varepsilon^{-d_{cs}}\kappa(z/\varepsilon).
\end{align}
Define
\begin{align}\label{eq:mm-thick-density}
H_\varepsilon(\Phi_D(p,z))
=\frac{\rho_\varepsilon(p)\kappa_\varepsilon(z)}{J_D(p,z)}
\end{align}
and extend by zero outside this coordinate neighborhood.
Its support is compactly contained in the neighborhood, so the
extension is smooth and nonnegative.
Since
$\|\kappa_\varepsilon\|_{C^r}\leq C_r\varepsilon^{-d_{cs}-r}$
for $0<\varepsilon<1$, the product and chain rules give
\begin{align}
\|H_\varepsilon\|_{C^r(M)}
&\leq C_r\|\rho_\varepsilon\|_{C^r(D)}
             \|\kappa_\varepsilon\|_{C^r}\notag\\
&\leq C_r\varepsilon^{-d_{cs}-2r}\|\rho\|_{C^\alpha(D)}.
\end{align}
Here the bounds for $J_D^{-1}$ and $\Phi_D^{-1}$ are absorbed
into $C_r$. This proves \eqref{eq:mm-thick-norm} with $N=d_{cs}+2r$.
Moreover,
\begin{align}
\mu(H_\varepsilon)
=\int_D\int_{\R^{d_{cs}}}\rho_\varepsilon(p)\kappa_\varepsilon(z)
\,\rd z\,\rd\operatorname{vol}_u(p)
=\int_D\rho_\varepsilon(p)\,\rd\operatorname{vol}_u(p),
\end{align}
which proves \eqref{eq:mm-thick-mass}. 
For $z$ in the kernel support, the path
$v\mapsto p\exp(v\sum_jz_jZ_j)$, $0\leq v\leq1$,
lies in $W^{cs}(p)$ and has length at most $C\|z\|$,
where $\|z\|$ is the Euclidean norm.
By \eqref{eq:mm-cs-shadow},
\begin{align}
|f(\phi_t\Phi_D(p,z))-f(\phi_t p)|
\leq C\varepsilon(1+t)^Q\|f\|_{C^1(M)}.
\end{align}
By \eqref{eq:mm-thick-density}, the mixed integral is
\begin{align}
\mu\bigl(H_\varepsilon(f\circ\phi_t)\bigr)
=\int_D\int_{\R^{d_{cs}}}
f(\phi_t\Phi_D(p,z))\rho_\varepsilon(p)\kappa_\varepsilon(z)
\,\rd z\,\rd\operatorname{vol}_u(p).
\end{align}
Subtract $\int_D f(\phi_t p)\rho_\varepsilon(p)
\,\rd\operatorname{vol}_u(p)$ from this expression and use
$\int\kappa_\varepsilon\,\rd z=1$.
The preceding pointwise estimate controls this difference,
while \eqref{eq:mm-plaque-mollify} controls the replacement
of $\rho$ by $\rho_\varepsilon$. Thus
\begin{align}
&\left|
\int_D f(\phi_t p)\rho(p)\,\rd\operatorname{vol}_u(p)
-\mu\bigl(H_\varepsilon(f\circ\phi_t)\bigr)
\right|\notag\\
\leq{}&
\|f\|_\infty\|\rho-\rho_\varepsilon\|_{L^1(D,\operatorname{vol}_u)}
+C\varepsilon(1+t)^Q\|f\|_{C^1(M)}
\|\rho_\varepsilon\|_{L^1(D,\operatorname{vol}_u)}\notag\\
\leq{}& C_{\alpha,b,C_b}\bigl(\varepsilon^\eta+\varepsilon(1+t)^Q\bigr)
\|\rho\|_{C^\alpha(D)}\|f\|_{C^1(M)}.
\end{align}
Thus, we complete the proof of this lemma. 
\end{proof}

\begin{proposition}[Exponential equidistribution of unstable plaques]
\label{prop:mm-plaque-equid}
Under the assumptions of Lemma \ref{lem:mm-cs-growth}, let
$\mu$ be as in \eqref{eq:measure}.
Assume that there exist an integer $r\geq1$ and constants
$C_0,\gamma>0$ such that
\begin{align}\label{eq:mm-two-point-input}
\left|
\mu\bigl(h(f\circ\phi_t)\bigr)-\mu(h)\mu(f)
\right|
\leq C_0e^{-\gamma t}\|h\|_{C^r(M)}\|f\|_{C^r(M)},
\quad t\geq0,
\end{align}
for all $f,h\in C^r(M,\mathbb C)$.
Fix $0<\alpha\leq1$ and a family of domains satisfying
the coordinate and volume bounds preceding
Lemma \ref{lem:mm-thickening}, as well as
\eqref{eq:mm-boundary-layer}.
Then there exist constants
$C_{\alpha,r,b,C_b,\varepsilon_0,C_0,\gamma}>0$ and
$c_{\alpha,r,b,\gamma}>0$ such that
\begin{align}\label{eq:mm-plaque-equid}
\left|
\int_D(f\circ\phi_t-\mu(f))\rho\,\rd\operatorname{vol}_u
\right|
\leq C_{\alpha,r,b,C_b,\varepsilon_0,C_0,\gamma}
e^{-c_{\alpha,r,b,\gamma}t}\|f\|_{C^r(M)}\|\rho\|_{C^\alpha(D)}
\end{align}
for every domain $D$ in this family, every nonnegative
$\rho\in C^\alpha(D,\R)$, every
$f\in C^r(M,\mathbb C)$, and every $t\geq0$.
The constants are independent of $D,\rho,f,t$.
\end{proposition}

\begin{proof}
First assume $\int_D\rho\,\rd\operatorname{vol}_u=1$,
and use $H_\varepsilon$ from Lemma \ref{lem:mm-thickening}.
Adding and subtracting its mixed integral and its mean gives
\begin{align}
\left|\int_D(f\circ\phi_t-\mu(f))\rho\,\rd\operatorname{vol}_u\right|
\leq{}&
\left|\int_D(f\circ\phi_t)\rho\,\rd\operatorname{vol}_u
-\mu\bigl(H_\varepsilon(f\circ\phi_t)\bigr)\right|\notag\\
&\quad{}+
\left|\mu\bigl(H_\varepsilon(f\circ\phi_t)\bigr)
-\mu(H_\varepsilon)\mu(f)\right|
+|\mu(H_\varepsilon)-1|\,|\mu(f)|.
\end{align}
By \eqref{eq:mm-thick-error}, \eqref{eq:mm-two-point-input},
\eqref{eq:mm-thick-norm}, and \eqref{eq:mm-thick-mass},
respectively, the right-hand side is at most
\begin{align}\label{eq:mm-balance}
C_{\alpha,r,b,C_b,C_0}\left(
\varepsilon^\eta+\varepsilon(1+t)^Q
+e^{-\gamma t}\varepsilon^{-N}
\right)\|f\|_{C^r(M)}\|\rho\|_{C^\alpha(D)}.
\end{align}
Here we used $r\geq1$ to control the $C^1$ norm of $f$
by its $C^r$ norm.
Set
\begin{align}
a=\frac{\gamma}{2N},\quad
\varepsilon=\frac{\varepsilon_0}{2}e^{-at}.
\end{align}
With this choice, the three terms in \eqref{eq:mm-balance}
take the forms
\begin{align}
\varepsilon^\eta
=(\varepsilon_0/2)^\eta e^{-a\eta t},\quad 
\varepsilon(1+t)^Q
=(\varepsilon_0/2)(1+t)^Qe^{-at},\quad 
e^{-\gamma t}\varepsilon^{-N}
=(\varepsilon_0/2)^{-N}e^{-\gamma t/2}.
\end{align}
Set
\begin{align}\label{eq:mm-plaque-rate}
c_{\alpha,r,b,\gamma}
=\frac12\min\{a\eta,a,\gamma/2\}>0.
\end{align}
The first and third terms decay at least at this rate.
For the second, $a-c_{\alpha,r,b,\gamma}\geq a/2$, and
\begin{align}
(1+t)^Qe^{-at}
\leq\left(\sup_{s\geq0}(1+s)^Qe^{-as/2}\right)e^{-c_{\alpha,r,b,\gamma}t}
\leq C_{r,\gamma}e^{-c_{\alpha,r,b,\gamma}t}.
\end{align}
Substitution into \eqref{eq:mm-balance} proves
\eqref{eq:mm-plaque-equid} for normalized densities, with
the stated parameter dependence.
For a general nonnegative density of mass
$m_D=\int_D\rho\,\rd\operatorname{vol}_u>0$, apply this
estimate to $\rho/m_D$ and multiply the result by $m_D$.
Since
\begin{align}
m_D\|\rho/m_D\|_{C^\alpha(D)}=\|\rho\|_{C^\alpha(D)},
\end{align}
the same constant works independently of its mass.
If $m_D=0$, continuity and nonnegativity imply $\rho=0$
on $D$, and the conclusion is immediate.
\end{proof}

\subsection{Separating the last observation}

\begin{proposition}[From two-point to multiple mixing]
\label{prop:mm-upgrade}
Under the assumptions of Lemma \ref{lem:mm-cs-growth}, let
$\mu$ be as in \eqref{eq:measure} and assume
\eqref{eq:mm-two-point-input}.
For every $0<\alpha\leq1$, there exist constants
$C_{\alpha,r,C_0,\gamma},\gamma_{\alpha,r,\gamma}>0$ such that, for every $k\geq2$,
all real times $t_1<\cdots<t_k$, and all
$f_j\in C^\alpha(M,\mathbb C)$,
\begin{align}\label{eq:mm-smooth-conclusion}
\left|
\mu\left(\prod_{j=1}^k f_j\circ\phi_{t_j}\right)
-\prod_{j=1}^k\mu(f_j)
\right|
\leq C_{\alpha,r,C_0,\gamma}(k-1)e^{-\gamma_{\alpha,r,\gamma}}\Delta
\prod_{j=1}^k\|f_j\|_{C^\alpha(M)},
\end{align}
where $\Delta=\min_{1\leq j<k}(t_{j+1}-t_j)$.
The constants are independent of $k$, the observation times,
and the functions. For $\alpha=1$ we use the Lipschitz norm.
\end{proposition}

\begin{proof}
For $1\leq j\leq k$, put
\begin{align}
I_j=\mu\left(\prod_{i=1}^j f_i\circ\phi_{t_i}\right).
\end{align}
We first construct a fixed family of unstable plaque measures
whose integrals recover $\mu$.
We then estimate $I_k-\mu(f_k)I_{k-1}$ with a constant
independent of $k$.

Since $[X,\nuu]\subseteq\nuu$ and $\nuu$ is a Lie subalgebra,
$\nuu\oplus\R X$ is also a Lie subalgebra.
Choose a small smooth submanifold $\Sigma$ whose tangent
space complements the tangent spaces to its local orbits.
At $(z,e,0)$, the differential of $(z,n,s)\mapsto zna_s$
has image
$T_z\Sigma\oplus E^u_z\oplus\R X_z=T_zM$.
The inverse function theorem therefore gives product coordinates
\begin{align}
x=zna_s,\quad z\in\Sigma,\quad n\in D_0,
\end{align}
with $s$ in a small interval and $D_0$ a fixed small coordinate
ball about $e$ in $N^u$.
The map $x\mapsto xa_t$ acts in these coordinates by
$(z,n,s)\mapsto(z,n,s+t)$ whenever both points remain in
the chart. Write the smooth coordinate density initially as
$J(z,n,s)$. Since $m$ is invariant under $x\mapsto xa_t$
and translation in $s$ has Jacobian one, we have
$J(z,n,s+t)=J(z,n,s)$ for all sufficiently small $t$.
Thus $J$ is independent of $s$, and we may write
\begin{align}
\rd m=J(z,n)\,\rd z\,\rd n\,\rd s,
\end{align}
where $J$ is smooth and strictly positive, $\rd n$ is Haar
measure on $N^u$, and $\rd z$ denotes coordinate Lebesgue
measure on the transversal.

For fixed $(z,n)$, make the one-dimensional change of variable
\begin{align}\label{eq:mm-plaque-clock}
v=\Theta_s(zn)-b_n^u(z),\quad
\frac{\rd v}{\rd s}=\tau(zna_s)>0.
\end{align}
By \eqref{eq:mm-unstable-chart}, we have 
\begin{align}\label{eq:mm-plaque-parametrization}
zna_s
=\phi_{\Theta_s(zn)}(zn)
=\phi_{v+b_n^u(z)}(zn)
=\phi_v\bigl(\Psi_z^u(n)\bigr)
=:p_{z,v}(n).
\end{align}
Equations \eqref{eq:measure} and \eqref{eq:mm-plaque-clock}
then give
\begin{align}
\rd\mu
=\frac{\tau(zna_s)J(z,n)}{m(\tau)}
\,\rd z\,\rd n\,\rd s
=\frac{J(z,n)}{m(\tau)}\,\rd z\,\rd n\,\rd v.
\end{align}
For each fixed $(z,n)$, the function of $s$ in
\eqref{eq:mm-plaque-clock} is smooth and strictly increasing.
The ordinary one-dimensional change-of-variables formula
therefore cancels the factor $\tau(zna_s)$ in the density
of $\mu$. We then integrate in $(z,n)$ using Fubini's theorem.
This argument uses the continuity, hence measurability, of
$b_n^u(z)$ and does not differentiate it in $z$.

Choose finitely many such charts, with smaller boxes whose
closures lie in the original charts, and a smooth nonnegative
partition of unity subordinate to the smaller boxes.
In each chart fix $V>0$ sufficiently small.
By shrinking $D_0$ and the smaller box, we can arrange that
$|v|<V$ wherever its partition function $\chi$ is nonzero
and that $p_{z,v}(n)$ lies in the larger coordinate chart
for $n\in D_0$ and $|v|\leq V$.
Indeed, $b_e^u(z)=0$, its dependence on $(z,n)$ is continuous,
and $\tau$ is bounded above and below by positive constants.
Thus the density vanishes outside a fixed $v$ interval;
there is no moving integration boundary.
For every bounded Borel function $F$ on $M$,
\begin{align}\label{eq:plaque-disintegration}
\int_M\chi F\,\rd\mu
=\int_\Sigma\int_{-V}^V\int_{D_0}
F(p_{z,v}(n))
\frac{\chi(p_{z,v}(n))J(z,n)}{m(\tau)}
\,\rd n\,\rd v\,\rd z.
\end{align}

For fixed $(z,v)$, set $D_{z,v}=p_{z,v}(D_0)$.
For $s_z(v)=\vartheta(z,v)$,
\eqref{eq:mm-unstable-covariance} gives the more explicit formula
\begin{align}\label{eq:mm-plaque-leaf-identification}
p_{z,v}(n)
=\phi_v\bigl(\Psi_z^u(n)\bigr)
=\Psi_{\phi_vz}^u\bigl(a_{-s_z(v)}na_{s_z(v)}\bigr).
\end{align}
Thus $D_{z,v}$ lies in the strong unstable leaf through
$\phi_vz$.
Because $|v|\leq V$, the maps $\phi_v$ and their inverses
have uniform bounds for every fixed number of derivatives.
Together with the plaque bounds in
Lemma \ref{lem:mm-cs-growth}, this proves uniform smooth
bounds for $p_{z,v}$ and its inverse onto its image.
Its leaf-volume Jacobian, denoted by $\mathcal J_{z,v}$,
is defined by
\begin{align}
p_{z,v}^*(\rd\operatorname{vol}_u)
=\mathcal J_{z,v}(n)\,\rd n.
\end{align}
The functions $\mathcal J_{z,v}$ are uniformly bounded away
from zero and have uniform derivatives of each fixed order in $n$.
Enlarging $D_0$ slightly gives the larger plaque charts required
in \eqref{eq:mm-boundary-layer}.
The lower bound for $\mathcal J_{z,v}$ gives a fixed positive
lower bound for the leaf volume of $D_{z,v}$.
Moreover, the coordinate changes compare intrinsic distances
and leaf volume uniformly with coordinate distances and volume.
A boundary layer of width $\varepsilon$ is therefore contained
in the image of a $C\varepsilon$ neighborhood of the smooth
boundary of the fixed ball $D_0$.
The latter has volume at most $C\varepsilon$.
Hence \eqref{eq:mm-boundary-layer} holds uniformly with $b=1$.
Define the plaque density by
\begin{align}\label{eq:mm-plaque-density}
\rho_{z,v}(p_{z,v}(n))
=\frac{\chi(p_{z,v}(n))J(z,n)}
 {m(\tau)\mathcal J_{z,v}(n)}.
\end{align}
This density is nonnegative. Its derivatives along the plaque
are obtained by differentiating the right-hand side of
\eqref{eq:mm-plaque-density} in $n$ and composing with
$p_{z,v}^{-1}$.
The uniform bounds for $p_{z,v}^{-1}$, $\mathcal J_{z,v}^{-1}$,
$J$, and the fixed function $\chi$ therefore give
\begin{align}\label{eq:mm-plaque-density-bound}
\|\rho_{z,v}\|_{C^1(D_{z,v})}\leq C,\quad
\int_{D_{z,v}}\rho_{z,v}\,\rd\operatorname{vol}_u\leq C.
\end{align}
Only derivatives in $n$ are used here.
In particular, no transverse differentiability of the
unstable foliation has been assumed.
Equation \eqref{eq:plaque-disintegration} becomes
\begin{align}\label{eq:mm-plaque-measures}
\int_M\chi F\,\rd\mu
=\int_\Sigma\int_{-V}^V
\left(\int_{D_{z,v}}F\rho_{z,v}\,\rd\operatorname{vol}_u\right)
\rd v\,\rd z.
\end{align}
Summing \eqref{eq:mm-plaque-measures} over the fixed partition
of unity recovers the integral of $F$ against $\mu$.
In particular, taking $F=1$ gives
\begin{align}\label{eq:mm-plaque-total-mass}
\sum_{\chi}\int_\Sigma\int_{-V}^V
\left(\int_{D_{z,v}}\rho_{z,v}\,\rd\operatorname{vol}_u\right)
\rd v\,\rd z=1.
\end{align}
Here each term uses the chart and parameter domains belonging
to $\chi$; their indices are suppressed in the integrand.
The individual plaque masses may be arbitrarily small.
We retain these unnormalized densities, since their
$C^1$ bounds in \eqref{eq:mm-plaque-density-bound} are uniform.
there exist finitely many fixed charts, and all the transverse
parameter domains have finite volume.

Apply Proposition \ref{prop:mm-plaque-equid} with density
exponent $1$ and boundary exponent $b=1$.
Write $c_{r,\gamma}=c_{1,r,1,\gamma}>0$ for the rate in
\eqref{eq:mm-plaque-rate}. 
Since the bounds imposed on the domains are fixed once
for each underlying system,
\eqref{eq:mm-plaque-density-bound} gives 
\begin{align}\label{eq:mm-smooth-plaque-uniform}
\left|\int_{D_{z,v}}(f\circ\phi_t-\mu(f))
\rho_{z,v}\,\rd\operatorname{vol}_u\right|
\leq C_{r,C_0,\gamma}e^{-c_{r,\gamma}t}\|f\|_{C^r(M)},
\quad t\geq0.
\end{align}
This application does not require the plaque masses to be
bounded away from zero, because
Proposition \ref{prop:mm-plaque-equid} allows unnormalized
nonnegative densities.
For $f\in C^\alpha(M,\mathbb C)$ and $0<h\leq1$, a smoothing
operator in a fixed finite atlas gives
$f_h\in C^\infty(M,\mathbb C)$ with
\begin{align}\label{eq:mm-observable-smoothing}
\|f-f_h\|_\infty
\leq C_\alpha h^\alpha\|f\|_{C^\alpha(M)},\quad
\|f_h\|_{C^r(M)}
\leq C_{\alpha,r} h^{-r}\|f\|_{C^\alpha(M)}.
\end{align}
Write
$f\circ\phi_t-\mu(f)
=f_h\circ\phi_t-\mu(f_h)
 +(f-f_h)\circ\phi_t-\mu(f-f_h)$.
Each of the last two terms is bounded in absolute value by
$\|f-f_h\|_{C^0(M)}$.
Apply \eqref{eq:mm-smooth-plaque-uniform} to $f_h$ and
\eqref{eq:mm-plaque-density-bound} to these two error terms.
Using \eqref{eq:mm-observable-smoothing}, we obtain
\begin{align}
&\left|
\int_{D_{z,v}}(f\circ\phi_t-\mu(f))
\rho_{z,v}\,\rd\operatorname{vol}_u
\right|\notag\\
\leq{}&
\left|
\int_{D_{z,v}}(f_h\circ\phi_t-\mu(f_h))
\rho_{z,v}\,\rd\operatorname{vol}_u
\right|
+2\|f-f_h\|_\infty
\int_{D_{z,v}}\rho_{z,v}\,\rd\operatorname{vol}_u\notag\\
\leq{}&
C_{\alpha,r,C_0,\gamma}\bigl(e^{-c_{r,\gamma}t}h^{-r}+h^\alpha\bigr)
\|f\|_{C^\alpha(M)}.
\end{align}
Choose
\begin{align}
h=\exp\left(-\frac{c_{r,\gamma}t}{r+\alpha}\right),\quad
c_{\alpha,r,\gamma}=\frac{\alpha c_{r,\gamma}}{r+\alpha}.
\end{align}
Then $0<h\leq1$ and both $e^{-c_{r,\gamma}t}h^{-r}$
and $h^\alpha$ equal $e^{-c_{\alpha,r,\gamma}t}$.
This gives the uniform estimate
\begin{align}\label{eq:mm-holder-plaque}
\left|
\int_{D_{z,v}}(f\circ\phi_t-\mu(f))
\rho_{z,v}\,\rd\operatorname{vol}_u
\right|
\leq C_{\alpha,r,C_0,\gamma} e^{-c_{\alpha,r,\gamma} t}\|f\|_{C^\alpha(M)},
\quad t\geq0.
\end{align}

Now assume $\Delta\geq1$ and write
\begin{align}
g=t_k-t_{k-1},\quad a=\frac{t_k+t_{k-1}}2,\quad
F_{k-1}=\prod_{j=1}^{k-1}f_j\circ\phi_{t_j-a}.
\end{align}
Since $\mu$ is invariant under $\phi_a$, replacing $x$ by
$\phi_{-a}x$ in the integrals defining $I_k$ and $I_{k-1}$
gives
\begin{align}
I_k=\mu\bigl(F_{k-1}(f_k\circ\phi_{g/2})\bigr),\quad
I_{k-1}=\mu(F_{k-1}).
\end{align}
Here $t_k-a=g/2>0$ and $t_j-a\leq-g/2$ for every $j<k$.
This change of variables is valid for any real observation
times. Subtracting $\mu(f_k)I_{k-1}$ yields
\begin{align}\label{eq:mm-midpoint-identity}
I_k-\mu(f_k)I_{k-1}
=\mu\left(F_{k-1}
 (f_k\circ\phi_{g/2}-\mu(f_k))\right).
\end{align}
For $p,p'$ in any disk $D=D_{z,v}$, the time $t_j-a$ is
negative when $j<k$.
Apply \eqref{eq:mm-unstable-distance} with positive time
$a-t_j$ and use the uniform bound for the intrinsic diameter
of $D$. The H\"older inequality then gives
\begin{align}
|f_j(\phi_{t_j-a}p)-f_j(\phi_{t_j-a}p')|
\leq [f_j]_{C^\alpha(M)}
 d(\phi_{t_j-a}p,\phi_{t_j-a}p')^\alpha
\leq C_\alpha e^{-\alpha\lambda(a-t_j)}
 \|f_j\|_{C^\alpha(M)},\quad j<k,
\end{align}
where $[f_j]_{C^\alpha(M)}$ is the H\"older seminorm.
Expanding the difference of the two products one factor at a
time therefore yields
\begin{align}
|F_{k-1}(p)-F_{k-1}(p')|
&\leq
\sum_{j=1}^{k-1}
|f_j(\phi_{t_j-a}p)-f_j(\phi_{t_j-a}p')|
\prod_{\substack{1\leq i<k\\i\ne j}}\|f_i\|_\infty\notag\\
&\leq
C_\alpha\prod_{j=1}^{k-1}\|f_j\|_{C^\alpha(M)}
\sum_{j=1}^{k-1}e^{-\alpha\lambda(a-t_j)}.
\end{align}
Since
\begin{align}
a-t_j
=\frac g2+\sum_{i=j}^{k-2}(t_{i+1}-t_i)
\geq\frac g2+(k-1-j)\Delta,
\end{align}
the sum is bounded independently of $k$:
\begin{align}
\sum_{j=1}^{k-1}e^{-\alpha\lambda(a-t_j)}
\leq e^{-\alpha\lambda g/2}
\sum_{j=0}^{k-2}e^{-\alpha\lambda j\Delta}
\leq\frac{e^{-\alpha\lambda g/2}}
 {1-e^{-\alpha\lambda\Delta}}
\leq\frac{e^{-\alpha\lambda g/2}}
 {1-e^{-\alpha\lambda}}.
\end{align}
Thus, with
$\operatorname{osc}_D F_{k-1}
=\sup_{p,p'\in D}|F_{k-1}(p)-F_{k-1}(p')|$,
\begin{align}\label{eq:mm-past-oscillation}
\operatorname{osc}_D F_{k-1}
\leq C_\alpha e^{-\alpha\lambda g/2}
\prod_{j=1}^{k-1}\|f_j\|_{C^\alpha(M)}.
\end{align}
The denominator in the preceding geometric series has been
absorbed into $C_\alpha$, which depends on $\alpha$ and the
fixed flow but not on $k$.

On each disk $D=D_{z,v}$, choose $p_*=p_{z,v}(e)$ and
split the integral as
\begin{align}
&\int_D F_{k-1}(f_k\circ\phi_{g/2}-\mu(f_k))
\rho_{z,v}\,\rd\operatorname{vol}_u\notag\\
={}&
F_{k-1}(p_*)
\int_D(f_k\circ\phi_{g/2}-\mu(f_k))
\rho_{z,v}\,\rd\operatorname{vol}_u\notag\\
&\quad{}+
\int_D(F_{k-1}-F_{k-1}(p_*))
(f_k\circ\phi_{g/2}-\mu(f_k))
\rho_{z,v}\,\rd\operatorname{vol}_u.
\end{align}
Apply \eqref{eq:mm-holder-plaque} with $f=f_k$ and $t=g/2$,
and use $|F_{k-1}(p_*)|\leq\prod_{j<k}\|f_j\|_{C^0(M)}$.
The absolute value of the first term is at most
\begin{align}
C_{\alpha,r,C_0,\gamma}e^{-c_{\alpha,r,\gamma}g/2}
\prod_{j=1}^k\|f_j\|_{C^\alpha(M)}.
\end{align}
By \eqref{eq:mm-past-oscillation} and
$|f_k\circ\phi_{g/2}-\mu(f_k)|\leq2\|f_k\|_{C^0(M)}$,
the absolute value of the second term is at most
\begin{align}
2\|f_k\|_\infty\operatorname{osc}_D F_{k-1}
\int_D\rho_{z,v}\,\rd\operatorname{vol}_u
\leq
C_\alpha e^{-\alpha\lambda g/2}
\prod_{j=1}^k\|f_j\|_{C^\alpha(M)}
\int_D\rho_{z,v}\,\rd\operatorname{vol}_u.
\end{align}
Integrate the two bounds in $(z,v)$ and sum over the fixed
partition of unity using \eqref{eq:mm-plaque-measures}.
The first bound is independent of $(z,v)$, so its integral
is multiplied only by the fixed total volume of the parameter
domains.
The second bound contains the plaque mass; the integral of
these masses is exactly one by \eqref{eq:mm-plaque-total-mass}.
Together with \eqref{eq:mm-midpoint-identity}, this gives
\begin{align}\label{eq:mm-one-step}
|I_k-\mu(f_k)I_{k-1}|
\leq C_{\alpha,r,C_0,\gamma} e^{-\gamma_{\alpha,r,\gamma} g}
\prod_{j=1}^k\|f_j\|_{C^\alpha(M)},\quad
\gamma_{\alpha,r,\gamma}=\frac12\min\{\alpha\lambda,c_{\alpha,r,\gamma}\}.
\end{align}
Both decay rates in this formula are positive and independent
of $k$. The constant is also independent of $k$, since the
only sum over the preceding observations was bounded by the
geometric series used in \eqref{eq:mm-past-oscillation}.

For every $2\leq\ell\leq k$, the initial segment
$f_1,\ldots,f_\ell$ at times $t_1,\ldots,t_\ell$ has all
gaps at least $\Delta$.
Thus \eqref{eq:mm-one-step} applies to
$I_\ell-\mu(f_\ell)I_{\ell-1}$ with final gap
$t_\ell-t_{\ell-1}$ and with the same constant.
Since $I_1=\mu(f_1)$ by invariance of $\mu$, cancellation
of successive terms in the following sum gives
\begin{align}
I_k-\prod_{j=1}^k\mu(f_j)
=\sum_{\ell=2}^k
\bigl(I_\ell-\mu(f_\ell)I_{\ell-1}\bigr)
\prod_{j=\ell+1}^k\mu(f_j),
\end{align}
where the empty product is one.
Apply \eqref{eq:mm-one-step} to each initial segment and use
$|\mu(f_j)|\leq\|f_j\|_\infty$ to obtain
\begin{align}
\left|I_k-\prod_{j=1}^k\mu(f_j)\right|
&\leq
C_{\alpha,r,C_0,\gamma}\sum_{\ell=2}^k
 e^{-\gamma_{\alpha,r,\gamma}(t_\ell-t_{\ell-1})}
\prod_{j=1}^k\|f_j\|_{C^\alpha(M)}\notag\\
&\leq C_{\alpha,r,C_0,\gamma}(k-1)e^{-\gamma_{\alpha,r,\gamma}\Delta}
\prod_{j=1}^k\|f_j\|_{C^\alpha(M)}.
\end{align}
This proves \eqref{eq:mm-smooth-conclusion} when $\Delta\geq1$.
If $0<\Delta<1$, then
\begin{align}
\left|I_k-\prod_{j=1}^k\mu(f_j)\right|
\leq2\prod_{j=1}^k\|f_j\|_\infty
\leq2e^{\gamma_{\alpha,r,\gamma}}(k-1)e^{-\gamma_{\alpha,r,\gamma}\Delta}
\prod_{j=1}^k\|f_j\|_{C^\alpha(M)}.
\end{align}
Thus, we complete the proof by increasing $C_{\alpha,r,C_0,\gamma}$.
\end{proof}

\subsection{Proofs of the main results}
\label{sec:remaining} 

We first combine the estimates established for the higher-rank
and rank-one cases to prove Theorem \ref{main}.
We then apply Proposition \ref{prop:mm-upgrade} to deduce
Corollary \ref{cor:multiple-mixing}. 

\begin{proof}[Proof of Theorem \ref{main}]
We divide the proof into two cases.

\smallskip\noindent
\textbf{Case 1: $\operatorname{rank}_{\R}G\ge2$.}
Exponential mixing \eqref{mix} follows directly from Theorem \ref{thm:higher-rank}.

\smallskip\noindent
\textbf{Case 2: $\operatorname{rank}_{\R}G=1$.}
By Lemma \ref{lem:active-factors}, replacing $G$ by
$G/(\Gamma\cap Z(G))$ preserves both the quotient and the flow.
We may therefore assume that $G$ has finite center.
Since $G$ has no compact factors, every simple ideal of $\g$
has positive real rank.
Because real rank is additive over these ideals,
$\operatorname{rank}_{\R}G=1$ implies that $\g$ is simple.

By \cite[(6.109)]{Knapp},
every simple real Lie algebra of real rank one is isomorphic to one of
\[
\mathfrak{su}(n,1)\quad(n\ge1),\quad
\mathfrak{so}(n,1)\quad(n\ge3),\quad
\mathfrak{sp}(n,1)\quad(n\ge2),\quad
F\,\mathrm{II}.
\]
Here Knapp's $F\,\mathrm{II}$ is the exceptional real form
denoted by $\mathfrak f_{4(-20)}$ in this paper;
its maximal compact subalgebra is $\mathfrak{so}(9)$
(see \cite[Appendix C, Section 4, p. 717]{Knapp}).

The low-dimensional isomorphisms in \cite[(6.110)]{Knapp} give
\begin{align}
\mathfrak{su}(1,1) \cong\mathfrak{sl}_2(\R)\cong\mathfrak{so}(2,1),\quad 
\mathfrak{sl}_2(\C)_{\R} \cong\mathfrak{so}(3,1),\quad
\mathfrak{sp}(1,1)\cong\mathfrak{so}(4,1).
\end{align}
Thus, it suffices to consider $\mathfrak{so}(n,1)$ for
$n\ge2$, $\mathfrak{su}(n,1)$ and $\mathfrak{sp}(n,1)$
for $n\ge2$, and $\mathfrak f_{4(-20)}$.

The centralizer of the nonzero split part $A=X_h$ has
Lie algebra $\R A\oplus\mathfrak k$ with $\mathfrak k$ compact,
and hence contains no nonzero element that is nilpotent in the
adjoint representation.
Since $X_n$ commutes with $A$, we obtain $X_n=0$, so
$X=A+E$ with $E=X_e\in\mathfrak k$.
We now obtain \eqref{mix} in each of the following subcases:

\begin{enumerate}[label=(\roman*),leftmargin=*,itemsep=3pt,topsep=4pt]
\item
$\g\cong\mathfrak{su}(n,1)$ or $\mathfrak{sp}(n,1)$
with $n\ge2$, or $\g\cong\mathfrak f_{4(-20)}$.
Their restricted root systems are of type $BC_1$ by
\cite[(6.107)--(6.108)]{Knapp}.
These are precisely the nonreduced rank-one cases,
so Corollary \ref{cor:bc-complete} gives \eqref{mix}.

\item
$\g\cong\mathfrak{so}(2,1)$.
Proposition \ref{prop:dimensionthree} gives \eqref{mix}.

\item
$\g\cong\mathfrak{so}(3,1)$.
Corollary \ref{cor:circle-all} gives \eqref{mix}.

\item
$\g\cong\mathfrak{so}(n,1)$ with $n\ge4$.
Corollary \ref{cor:real-large-dim-all} gives \eqref{mix}.
\end{enumerate}

\smallskip
It suffices to establish the estimate for $t>0$, since
invariance of $\mu$ gives
\[
\Corr_\mu(f,g;-t)=\overline{\Corr_\mu(g,f;t)},
\]
so the same bound holds for all $t\in\R$ (the case $t=0$ being immediate).
The extension from $C^\infty(M)$ to $H^r(M)$ follows by density
and continuity of the Koopman operators on $L^2(\mu)$.

Finally, fix $0<\alpha\le1$ and let $f,g\in C^\alpha(M)$.
Using a finite atlas and a smooth partition of unity,
we apply a standard mollification operator with radius
$0<h\le1$ to obtain smooth approximations $f_h,g_h\in C^\infty(M)$
satisfying
\[
\|f-f_h\|_\infty\leq Ch^\alpha\|f\|_{C^\alpha},
\quad
\|f_h\|_{H^r}\leq Ch^{-r}\|f\|_{C^\alpha},
\quad
\|f_h\|_\infty\leq C\|f\|_\infty,
\]
along with the analogous bounds for $g$.
Decomposing the correlation and applying the triangle
inequality yields (with $C'>0$ depending only on $C$ and the
constants in \eqref{mix})
\begin{align}
|\Corr_\mu(f,g;t)|
&\leq |\Corr_\mu(f_h,g_h;t)|
+|\Corr_\mu(f-f_h,g;t)|
+|\Corr_\mu(f_h,g-g_h;t)|\\
&\leq Ce^{-\gamma|t|}\|f_h\|_{H^r}\|g_h\|_{H^r}
+2\|f-f_h\|_\infty\|g\|_\infty
+2\|f_h\|_\infty\|g-g_h\|_\infty\\
&\leq C'\bigl(e^{-\gamma|t|}h^{-2r}+h^\alpha\bigr)
\|f\|_{C^\alpha}\|g\|_{C^\alpha},
\end{align}
where we used \eqref{mix} for the smooth approximations.
Choosing
\[
h=\exp\left(-\frac{\gamma|t|}{2r+\alpha}\right)\in(0,1]
\]
so that $e^{-\gamma|t|}h^{-2r}=h^\alpha$, we obtain
\[
|\Corr_\mu(f,g;t)|
\leq C_\alpha e^{-\gamma_\alpha|t|}
\|f\|_{C^\alpha}\|g\|_{C^\alpha},
\quad
\gamma_\alpha=\frac{\alpha\gamma}{2r+\alpha},
\]
with $C_\alpha=2C'$, which proves the H\"older assertion.
\end{proof}

\begin{proof}[Proof of Corollary \ref{cor:multiple-mixing}]
This corollary follows from 
Theorem \ref{main} and Proposition \ref{prop:mm-upgrade}.
\end{proof}

\section*{AI methodology}

The results of this paper were obtained by the authors on
November 25, 2026, with the assistance of AI. 
The present manuscript was obtained by revising the original 114-page draft prepared by the authors. 
While the present manuscript gives complete proofs of the main results,
it is not yet the final version: we have omitted several
secondary results and details in order to make the main
findings available promptly. 
Interested readers are encouraged
to await a forthcoming, more complete and detailed version,
in which we also plan to improve the exposition and readability. 
We used ChatGPT (Astra 6.0 and Sol 6.1) to assist
with mathematical arguments, literature searches, and manuscript
preparation. Its roles are described below. 

\begin{itemize}

\item[(1)] \emph{Developing the proof strategy and arguments.}
In \cite{Dong}, first circulated in 2020, the first author
proved that smooth time changes of accessible partially
hyperbolic homogeneous flows have the $K$-property (and
hence mix of all orders) and that their time-one maps are
stably ergodic. While developing that work, he also sought
to establish exponential mixing and the Bernoulli property
for these time changes.
By the results of Kanigowski \cite{Kan18} and Dolgopyat,
Kanigowski, and Rodriguez Hertz \cite{DKRH24}, proving
exponential mixing suffices to deduce the Bernoulli property
for every nonzero time map.

In \cite{DQ}, the authors combined directional exponential
mixing, cohomological obstructions along cycles of stable
and unstable paths, and estimates for twisted resolvents to
establish mixing local limit theorems and Edgeworth
expansions. Those results treat smooth centered observables
with positive definite asymptotic covariance for ergodic
automorphisms of compact nilmanifolds and, under suitable
arithmetic hypotheses, partially hyperbolic homogeneous
flows and their time-one maps. The present paper carries
these cohomological and resolvent methods further to
prove exponential mixing of all orders for smooth time changes of
partially hyperbolic homogeneous flows.

\item[(2)] \emph{Identifying relevant literature and methods.}
We used ChatGPT to assist in searching for relevant prior
results and mathematical methods, with the aim of identifying
existing work and avoiding inadvertent rediscovery. In the
same spirit as \cite{DQ}, ChatGPT helped us identify the
finite-type averaging method in \cite{CNSW99}, which became
an essential part of the argument. We also used ChatGPT to
navigate Knapp's monograph \cite{Knapp} when recalling
standard facts about Lie groups.

\item[(3)] \emph{Reviewing arguments and references.}
After completing the first draft, we used ChatGPT to
examine proof details, identify possible gaps, and compare our
use of cited results with their original statements. We
independently checked the mathematical arguments and the relevant
literature, including the applicability of the cited results.

\item[(4)] \emph{Editing the manuscript.}
We used ChatGPT to assist with proofreading and language editing.
\end{itemize}

The authors have read and understood the entire manuscript,
verified its mathematical claims, and rewritten the proofs themselves. 
AI-assisted literature searches supplemented the
authors' independent examination of relevant prior work.
The authors take full responsibility for the originality,
accuracy, and integrity of this article.

\bigskip
\noindent\textsc{Chern Institute of Mathematics and LPMC, Nankai University, Tianjin 300071 China}\\
Email: \texttt{dongchg@nankai.edu.cn}

\medskip
\noindent\textsc{Chern Institute of Mathematics and LPMC, Nankai University, Tianjin 300071 China}\\
Email: \texttt{qiujieqiao@mail.nankai.edu.cn}

\end{document}